\documentclass[pdflatex,sn-mathphys-num]{sn-jnl}

\usepackage{amssymb}

\usepackage{mathtools}

\usepackage{color,xcolor,ucs}
\usepackage{mathtools}   \usepackage{tikz} 
\usepackage{ amssymb }
\usepackage{extarrows} 
\usepackage{pgf,tikz}
\usepackage{float}
\usetikzlibrary{positioning}
\usetikzlibrary{shapes.geometric}
\usetikzlibrary{shapes.misc}
\usetikzlibrary{arrows}
\usepackage{caption}
\usepackage{mathrsfs}
\usetikzlibrary{arrows,shapes,automata,backgrounds,petri,positioning}
\usetikzlibrary{decorations.pathmorphing}
\usetikzlibrary{decorations.shapes}
\usetikzlibrary{decorations.text}
\usetikzlibrary{decorations.fractals}
\usetikzlibrary{decorations.footprints}
\usetikzlibrary{shadows}
\usetikzlibrary{calc}
\usetikzlibrary{spy}
\usepackage{amsmath}
\usepackage{array}
\usepackage{ amssymb }
\usepackage{braket}
\usepackage{qcircuit}
\usepackage{soul}
\usepackage{braket} 
\usepackage{relsize}

\usepackage{amsmath}
\usepackage{ amssymb }
\usepackage{braket}
\usepackage{qcircuit}
\usepackage{soul}
\usepackage{braket}
\usepackage{amsmath}
\usepackage{graphicx}%
\usepackage{multirow}%
\usepackage{amsmath,amssymb,amsfonts}%
\usepackage{amsthm}%
\usepackage{mathrsfs}%
\usepackage[title]{appendix}%
\usepackage{xcolor}%
\usepackage{textcomp}%
\usepackage{manyfoot}%
\usepackage{booktabs}%
\usepackage{algorithm}%
\usepackage{algorithmicx}%
\usepackage{algpseudocode}%
\usepackage{listings}%

\theoremstyle{thmstyleone}%
\theoremstyle{thmstyletwo}%

\theoremstyle{thmstylethree}%

\begin{document}

\title[Article Title]{Scaling relations of dynamical elliptic percolation under the bootstrap and of Glauber dynamics of the Ising model}


\author[1]{\fnm{Pete} \sur{Rigas}}\email{pbr43@cornell.edu}

\affil[1]{Newport Beach, CA, United States 92625}


\abstract{We obtain scaling relations for the near-critical and critical regimes of dynamical elliptic percolation under the bootstrap and of Glauber dynamics of the Ising model. Prompted by a recent work of Alves, Amir, Baldasso and Teixeira, the authors ask whether a method due to Duminil-Copin and Manolescu for generalizing scaling relations for independent Bernoulli bond percolation can be leveraged to characterize crossing probabilities, and corresponding scaling relations, for other dependent percolation models of interest. To demonstrate how arguments previously formulated by Duminil-Copin and Manolescu regarding crossing probabilities across so-called flower domains can be generalized in the presence of time-dependent dependencies we: (1) contrast how the update rule in the bootstrap percolation setting fundamentally differs from the dependencies obtained in percolation configurations of the FK-Ising model; (2) express how graphical representations, before and after a suitably defined thinning procedure, can be related to a time-dependent exploration process of various crossing probabilities across $+$ and $-$ connected components between primal and dual petals of suitably defined domains for bootstrap percolation; (3) crucially, how the observation that the characteristic and correlation lengths not being of the same scale for the bootstrap percolation setting, unlike for the setting of the planar Random-Cluster model, is related to connections between a homogenization of the influence, the derivative of a nondecreasing event and up to constants estimates for the derivative of a nondecreasing event, the logarithm of the derivative of a nondecreasing event, as well as the covariance between two spins; (4) how the four arm event in Bernoulli bond percolation being replaced by the mixing rate of the planar Random-Cluster model parallels the replacement of the mixing rate with a ratio of homogenized influence terms through various probabilistic statements related to quasimultiplicativity of crossing probabilities for the bootstrap percolation model; (5) several implications related to stability properties, the 1-arm, 2-arm and 4-arm events, covariance structure, the probability that a site is, or becomes, pivotal, amongst several related consequences related to a modification of the standard OSSS inequality.}

\keywords{Scaling relations; planar Random-Cluster model; bootstrap percolation; Russo-Seymour-Welsh theory; graphical representation}


\pacs[MSC Classification]{60K35}

\maketitle

\tableofcontents

\section{Introduction}

\subsection{Overview}

\noindent Scaling relations for planar models of Statistical Physics have garnered significant attention, particularly with regards to being a collection of relations which simultaneously capture critical, and near-critical, phenomena, [11]. As an object of purely Mathematical interest, being able to obtain such relations is of tremendous value not only for being able to formulate crossing probability estimates similar to those that have been obtained in the Russo-Seymour-Welsh (RSW) vein, [16,17,19,28,33], but also for characterizing novel dichotomies of possible behaviors for models in the same or different universality classes, [8,9,10,16,17,19,28,33]. While previous work of the author, [], sought to leverage arguments for crossing events across flower domains which were initially used to generalize scaling relations of Bernoulli percolation, [11], through the inclusion of an exponent corresponding to the influence of an edge ${\tiny e}$ exponent ${\tiny i \big( q \big)}$,

{\small 

\begin{align*}
   \textit{Prob. of an edge $e$ being open} -     \textit{Prob. of an edge $e$ being closed}  =     n^{{\tiny -i \big( q \big)} }  ,  
\end{align*}

}

\noindent to self-organizing mechanisms of macroscopic clouds in the near critical FK-Ising model, [20], other possibilities of research interest remain. One possible direction of research at the intersection of Probability theory, Statistical Physics and Mathematical Physics remains to determine how alternatives to the Russo's formula for Bernoulli percolation are related to the derivative of increasing events for dependent percolation models. While the Russo's formula that has long been known for Bernoulli percolation provides a simple decomposition for the derivative of an increasing event in terms of a summation over the probability that an edge over $\textbf{Z}^2$ is pivotal, the alternative for dependent percolation models is undoubtedly more complicated. Albeit the fact that more complicated expressions for the derivative of an increasing event can depend upon whether an edge in the percolation configuration is pivotal, whether one can make use of other probabilistic techniques as replacements (or alternatively, even as proxies) for the Russo's formula for deducing that scaling relations hold is of great interest to formulate. For one model besides Bernoulli percolation, namely the Ashkin-Teller model that is a coupling of two Ising models with respective coupling constants $U$ and $J$, expressions for the derivative of an increasing event, and also of the covariance, have been obtained depending upon whether ${\tiny J \geq U}$ or ${\tiny J < U}$, [2]. The fact that the derivative of an increasing event for the Ashkin-Teller model depends upon which coupling constant is larger raises several implications for closely related settings, including: (1) the quantification of the number of pivotal points; (2) nonlinear behaviors associated with the mixing rate; (3) formulations of discretely holomorphic observables (ie, the parafermionic observable) which can satisfy the property of strong-holomorphicity (s-holomorphicity); (4) relations between the parafermionic observable and connectivity events; (5) up to constants estimates for the logarithm of the covariance function, and hence for the derivatives of increasing events with respect to the probability ${\tiny p>0}$ that an edge of a percolation configuration is open; (6) potential adaptations to percolation models under the bootstrap, [1]; (7) comparisons between percolation models without, and with, dependence. 

While percolation models under the bootstrap, as analyzed in [1], can be analyzed with the OSSS inequality and Russo's formula the authors state that obtaining scaling relations, similar to those formulated in [11], would be of great interest to explore. Specifically, for Glauber dynamics of the Ising model and dynamical bootstrap percolation that are considered, the authors conclude that a sharp phase transition occurs under minimal assumptions, that is, only through positive association in the Fortuin-Kestelyn-Ginibre (FKG) inequality and invariance under reflections and $\frac{\pi}{2}$ rotations. This minimalistic set of assumptions significantly differs from that of other works in the Probability theory literature, which establish that RSW results hold not only from assumptions of the FKG inequality, but also from Comparison Between Boundary Conditions (CBC) and the Spatial Markov Property (SMP), [9.10,11,12,16,28,33,36,37]. Indeed, while one may initially anticipate that assumptions surrounding CBC and SMP are essential for concluding that RSW-type results hold one can nevertheless still obtain RSW results independently of crossing estimates with the CBC and SMP properties. In the case of configurations for the dilute Potts model, denote,

{\small

\begin{align*}
   \sigma^{\prime}_{\mathcal{I }} \equiv     \sigma^{\prime} \big|_{\mathcal{I }}  := \textit{The restriction of $\sigma^{\prime}$ over $\big\{ {\tiny  \mathcal{I} \subsetneq } \textbf{T}\big\}$} ,  \\ \\     \sigma^{\prime}_{\mathcal{O }} \equiv   \sigma^{\prime} \big|_{\mathcal{O }} := \textit{The restriction of $\sigma^{\prime}$ over $\big\{ {\tiny \mathcal{O} \subsetneq }\textbf{T}\big\}$}  ,  
\end{align*}

}

\noindent where ${\tiny \mathcal{I} \subsetneq \mathcal{O}}$, given a high-temperature configuration ${\tiny \sigma^{\prime}}$. Such collections of properties have been widely documented in the Probability theory and Statistical Physics literature, stating:

{\small \begin{align*} 
\big\{ \forall \text{ increasing functions } F \big( h \big) \big\}   \text{ }  \Rightarrow \text{ }  \big\{ \textbf{P}^{\xi^{\prime}} {\tiny \big[ F \big(h \big)  \big] }   \geq \textbf{P}^{\xi} {\tiny \big[ F \big(h \big) \big] }   \Longleftrightarrow  \textbf{E}^{\xi^{\prime}} {\tiny \big[ F \big(h \big)  \big]}    \geq \textbf{E}^{\xi} {\tiny \big[ F\big(h \big) \big]  } \big\} ,  \\ \\ \tag{$\mathrm{CBC}$} \end{align*}

\begin{align*} \textbf{P}^{\xi}  \big[   \cdot   | \text{ }   h = \xi \text{ } \mathrm{ on } \text{ }  D^c \cup \partial D      \big] =     \textbf{P}^{\xi_{\partial D}} {\tiny \big[    \cdot   \big] }                                \text{, }  \\ \\ \tag{$\mathrm{SMP}$}  
    \end{align*}

\begin{align*}
 \big\{  \forall \text{ increasing functions } f, g    \big\}  \text{ }  \Rightarrow \text{ }  \big\{ \mathcal{P}^{\xi\xi }_{\Lambda} {\tiny \big[ f  g \big] }  \geq \mathcal{P}^{\xi\xi }_{\Lambda} {\tiny \big[ f \big] }  \text{ }   \mathcal{P}^{\xi\xi }_{\Lambda} {\tiny \big[ g \big] }  \big\}   \text{, }   \\ \\         \tag{$\mathrm{Marginal \text{ } (FKG)}$} \end{align*}

\begin{align*} 
 \big\{  \forall \text{ } \xi^{\prime} \xi^{\prime} \geq \xi\xi \big\}  \Rightarrow       \big\{ \mathcal{P}^{\xi^{\prime}\xi^{\prime}}_{\Lambda} {\tiny \big[ f \big] }       \geq \mathcal{P}^{\xi\xi }_{\Lambda} {\tiny \big[ f \big] }  \big\}  \text{, }  \\ \\     \tag{$\mathrm{Marginal \text{ } (CBC)}$}  
\end{align*}

\begin{align*}
       \mu^{\tau}_{G,n,x,h,h^{\prime}}{\tiny \big[A \big]  \leq } \mu^{\tau^{\prime}}_{G,n,x,h,h^{\prime}} {\tiny \big[A \big] }  \text{, } \\ \\ \tag{$\mathcal{S}- \mathrm{CBC}$} 
\end{align*}

\begin{align*}
    \mu^{\tau}_{\mathcal{I}} \big[ {\tiny    \cdot |_{\mathcal{I}} | \sigma^{\prime}_{\mathcal{I}} \equiv \sigma^{\prime}_{\mathcal{O}}}  \textit{ for } {\tiny \mathcal{I} \cap \mathcal{O}    }  \big] {\tiny \equiv  }    \mu^{\tau\cup \tau^{\prime}}_{\mathcal{O}} {\tiny \big[ \cdot \big] }        \text{, }  \\ \\ \tag{$\mathcal{S}-\mathrm{SMP}$}
\end{align*}

}

\noindent given configurations from the following sample spaces,

{\small

\begin{align*}
  \omega_1 \sim \Omega_{6V}  , \\ \\  \omega \sim \Omega_{20V}  ,  \\ \\ \omega_2 \sim \Omega_{\mathrm{AT}} , \\ \\  \sigma^{\prime} \sim \Omega_{\mathrm{DP}} , \\ \\ \sigma \sim \Omega_{O ( n )} , \\ 
\end{align*}

}

\noindent corresponding to the 6-vertex, 20-vertex, Ashkin-Teller, Dilute Potts and Loop $O \big( n \big)$ models, respectively, with probability measures,

{\small

\begin{align*}
      \textbf{P}^{\xi}_{\textbf{T}_N} {\tiny \big[      \omega_1          \big]}   \equiv \textbf{P} {\tiny \big[   \omega     \big]   }  =  \frac{ {\tiny w_{\mathrm{6V}}\big(\omega\big)}}{Z^{\xi}_{\textbf{T}_N}} =    \frac{ {\tiny  a_1^{n_1} a_2^{n_2} b_1^{n_3} b_2^{n_4} c_1^{n_5} c_2^{n_6} } }{{\tiny Z_{\textbf{T}_N}}} \underset{ \{ c_1 \equiv c_2 \equiv c \} }{\underset{ \{ b_1 \equiv b_2 \equiv b\} }{\underset{ \{ a_1 \equiv a_2 \equiv a\} }{\overset{\mathrm{Isotropic}}{\Longleftrightarrow}} }}          \frac{{\tiny a^{n_1+n_2}  b^{n_3+n_4}  c^{n_5+n_6}}}{{\tiny Z_{\textbf{T}_N}}}    , \\ \\  \tag{\textbf{6-vertex Probability Measure}}
\end{align*}

\begin{align*}
\textbf{P}^{20V,\xi^{\prime}}_{\textbf{T}} {\tiny \big[      \omega         \big]   \equiv }\textbf{P}^{20V,\xi^{\prime}} {\tiny  \big[   \omega     \big]     =  \frac{w_{20V}\big(\omega\big)}{Z^{20V}_{\textbf{T}}} \equiv \frac{1}{Z^{20V}_{\textbf{T}}}  \times } 
{\tiny \left\{\!\begin{array}{ll@{}>{{}}l}
        w_0 \equiv   a_1 a_2 a_3  \\ 
\\
    w_1 \equiv   b_1 a_2 b_3  \\ \\    w_2    \equiv   b_1 a_2 c_3    \\ \\ 
   w_3 \equiv       a_1 b_2 b_3 + c_1 c_2 c_3 \\  \\     w_4 \equiv    c_1 a_2 a_3  \\    \\               w_5 \equiv   b_1 c_2 a_3  \\  \\  w_6 \equiv  b_1 b_2 a_3          , 
\end{array}\right. }  , 
   \\ \\ \tag{\textbf{20-vertex Probability measure}}
\end{align*}

\begin{align*}
       {\tiny \mathcal{P}^{\xi\xi}_{\Lambda} [ \omega_2  ] \equiv \frac{\mathrm{exp} \big[  - \mathcal{H} \big] }{Z^{\mathrm{AT},\xi} \big( i , j , \tau(i) , \tau(j) , \tau^{\prime}(i) , \tau^{\prime}(j) ,  \Lambda         \big) }   \equiv \frac{\mathrm{exp} \big[  - \mathcal{H} \big] }{Z^{\mathrm{AT}} \big( \Lambda         \big) } }  = 1 \big/  {\tiny Z^{\mathrm{AT}} \big( \Lambda         \big) } \end{align*}
       
       \begin{align*} \times   \mathrm{exp} \bigg[ {\tiny - } \bigg\{   {\tiny {\underset{i \sim j}{\sum}}  \big\{      J \big(      \tau(i) \tau(j)    + \tau^{\prime} ( i ) \tau^{\prime} (j)   \big) }  + {\tiny U \big(   \tau(i) \tau(j)  \tau^{\prime} ( i )   \tau^{\prime} (j)  \big)      \big\}   }     \bigg\}  \bigg]      , \\ \\ \tag{\textbf{Ashkin-Teller probability measure}}
\end{align*}

\begin{align*}
    {\tiny \mu_{G, x , n}^{\tau} \big( \sigma^{\prime} \big) = } \frac{ {\LARGE n^{k(\sigma^{\prime})} x^{e(\sigma^{\prime})} \text{ } \mathrm{exp} \big[   h \cdot r(\sigma^{\prime}) + \frac{h^{\prime}}{2} \cdot  r^{\prime}(\sigma^{\prime})  \big]  } }{Z_{G,x,n}^{\tau}} \text{ , } \\ \\ \tag{\textbf{Spin Probability Measure of the Loop O(n) model}} 
\end{align*}

\begin{align*}
    {\textbf{P}}_{\Lambda,x,n}^{\xi\xi \xi }{\tiny \big(\sigma \big) } = {\tiny \frac{x^{e \big(\sigma \big)} n^{l \big(\sigma \big)}}{Z_{\Lambda, x,n}^{\xi}}}  \text{ , } \\ \\ \tag{\textbf{Loop O(n) Probability measure}} \\ 
\end{align*}

}

\noindent under the collection of boundary conditions,

{\small

\begin{align*}
    \xi \in \big\{ \textit{Boundary conditions for the 6-vertex model with zero, and rational, slope} \\ \textit{ of the height function over $\textbf{Z}^2$} \big\}     , \end{align*}

    \begin{align*}
    \xi^{\prime} \in \big\{ \textit{Boundary conditions for the 20-vertex model with zero, and rational, slope} \\ \textit{ of the height function over $\textbf{T}$} \big\}     , \end{align*}
    
    \begin{align*} \xi \xi \in \big\{         \textit{Boundary conditions for the Ashkin-Teller model over $\textbf{Z}^2$}  \big\}  ,  \end{align*}
    
    \begin{align*} \tau \in \big\{ \textit{Boundary conditions for the high-temperature expansion of the Loop O(n) } \\ \textit{model over $\textbf{T} = \big( \textbf{H} \big)^{*}$}    \big\}  , \end{align*}
    
    \begin{align*}  \xi \xi \xi  \in \big\{    \textit{Boundary conditions for the Loop O(n) model over $\textbf{H}$}       \big\}  , \\ 
\end{align*}

}

\noindent for,

{\small

\begin{align*}
  {\tiny h^{\prime} > h \equiv } \textit{Two external fields supported over $\textbf{T}$}  ,  \end{align*}
    
    \begin{align*}  {\tiny k \big( \sigma^{\prime} \big) \equiv } \textit{Number of connected components in the high-temperature spin configuration $\sigma^{\prime}$}    , \end{align*}
    
    \begin{align*} {\tiny l \big( \sigma^{\prime} \big) \equiv } \textit{Number of loops in the high-temperature spin configuration $\sigma^{\prime}$}    , \end{align*}
    
    \begin{align*}  {\tiny r\big(\sigma^{\prime}\big) }= \sum_{u \in G} {\tiny \sigma^{\prime}_u}    , \end{align*}
    
    \begin{align*} {\tiny r^{\prime}\big(\sigma^{\prime}\big)} = \sum_{\{u,v,w\} \in G} {\tiny \sigma^{\prime}_u } \textbf{1}_{\{ \sigma^{\prime}_u = \sigma^{\prime}_v = \sigma^{\prime}_w \} } , \end{align*}
    
    \begin{align*}  n_1 \equiv \textit{Number of 6-vertex configurations that are of Type 1} ,  \\ \vdots \\ n_6 \equiv \textit{Number of 6-vertex configurations that are of Type 6} ,  \end{align*}
    
    \begin{align*}  a \equiv \textit{Isotropic weight parameter for the weights $a_1, a_2$ of the 6-vertex model}   , \end{align*}
    
    \begin{align*}  b \equiv \textit{Isotropic weight parameter for the weights $b_1, b_2$ of the 6-vertex model}   , \end{align*}
    
    \begin{align*}  c \equiv \textit{Isotropic weight parameter for the weights $c_1, c_2$ of the 6-vertex model}   , \end{align*}
    
    \begin{align*}  {\tiny \tau \big( i \big) \equiv  }  \textit{ at site ${\tiny i \in V \big(} \textbf{Z}^2 {\tiny \big)}$}          , \\ \\ {\tiny \tau \big( j \big) \equiv  }   \textit{ at site ${\tiny j \in V \big(} \textbf{Z}^2 {\tiny \big)} $}              ,    \end{align*}
    
     \begin{align*}  {\tiny \tau^{\prime} \big( i \big) \equiv  }  \textit{ at site ${\tiny i \in V \big(} \textbf{Z}^2 {\tiny \big)} $}          , \\ \\ {\tiny \tau^{\prime} \big( j \big) \equiv }   \textit{ at site ${\tiny j \in V \big(} \textbf{Z}^2 {\tiny \big)} $}         ,    \end{align*}

    }

    \noindent from the partition functions,

    {\small 
    \begin{align*} {{\tiny Z^{\xi}_{\textbf{T}_{N,M}}}} \equiv  Z_{\textbf{T}_N} \equiv \textit{Partition function for the 6-vertex model over the Torus} \\ \textit{  $\big\{ \textbf{T} \equiv \textbf{T}_{N,M} \big\}$ with side length $N$, where $N \equiv 0 \cdot \mathrm{mod}2$ and $M \neq N$} , \end{align*}
    
    \begin{align*} {{\tiny Z^{\mathrm{AT},\xi\xi}}} \equiv  Z^{\mathrm{AT}} \equiv \textit{Partition function for the Ashkin-Teller model} ,   
\end{align*}

 \begin{align*}  {{\tiny Z^{\tau}_{G,x,n}}} \equiv Z_{G,x,n} \equiv \textit{Partition function for the high-temperature expansion } \end{align*}

 \begin{align*} \textit{ of the Loop O(n) model, given parameters $x$ $\bigg($for which $x < x_c\big( n \big)$} \end{align*}

 \begin{align*}  \textit{$ {\tiny \equiv}  \big\{{\tiny \sqrt{2-\sqrt{2-n}}}\big\}^{-1} \bigg)$, $0 < n  < 2$, $G \subsetneq \textbf{T}$} ,   
\end{align*}

 \begin{align*}    {{\tiny Z^{\xi\xi\xi}_{\Lambda,x,n}}} \equiv  Z_{\Lambda,x,n} \equiv \textit{Partition function for the Loop O(n) model, given the} \\ \textit{ same parameters indicated above for the high-temperature expansion,} \\  \textit{$\Lambda \subsetneq \textbf{H}$}      .     
\end{align*} }

\noindent for the 6-vertex, Ashkin-Teller, dilute Potts, and Loop $O \big( n \big)$, models, respectively, along with the finite volumes,

{\small
\begin{align*}   {\tiny \mathcal{I} \subsetneq \mathcal{O} \subsetneq}  \big( \textbf{T}  \big)^{*} = \textbf{H}      ,   
\end{align*}

}

\noindent as appearing in the statement of the (SMP) property for probability measure $\mu {\tiny \big[ \cdot \big]}$. The absence of the above properties for the 6-vertex, Ashkin-Teller, dilute Potts, and Loop $O\big( n \big)$ models raises large implications not only for intermediate crossing estimates, and results, that one could hope to establish for an RSW result, but also for decoupling interactions across larger scales of the lattice in terms of interactions across smaller scales. That is, while previous arguments due to the author in the literature, [33], have made use of the SMP property to conclude that RSW crossing estimates hold, which hence raise great implications regarding a swath of critical and near-critical phenomena in Statistical Physics, being able to instead rely upon the OSSS inequality coupled with a Russo's formula are also of great interest to explore. However, when approaching various critical points of interest corresponding to phase diagrams of the planar Random-Cluster, Dilute Potts, and 6-vertex models, one has that,

{\small \[
\left\{\!\begin{array}{ll@{}>{{}}l}
  \textit{RC}:   \phi_{ \{ q>4 \}  } \big[ \omega|_{G} = \cdot \big| \chi \big( \omega\big)    \equiv \xi \big] \neq \phi^{\xi}_{ \{ q>4\}  }   {\tiny \big[ \cdot \big]}   ,  \\ \\  \textit{DP}: \mu^{\tau}_{\mathcal{I}, \{ \sqrt{2-\sqrt{2-n}} \}^{-1} } \big[   \cdot |_{\mathcal{I}} | {\tiny \sigma^{\prime}_{\mathcal{I}} \equiv \sigma^{\prime}_{\mathcal{O}} } \text{ for } {\tiny \mathcal{I} \cap \mathcal{O} }     \big] \neq      \mu^{\tau\cup \tau^{\prime}}_{\mathcal{O},  \{ \sqrt{2-\sqrt{2-n}} \}^{-1}    } {\tiny \big[ \cdot \big]}    , \\ \\  \textit{6V}: \textbf{P}^{\xi}_{\{ a^2+ b^2 = c^2            \}     }  \big[ \text{ }  \cdot \text{ }  | \text{ }  {\tiny  h = \xi } \text{ } \mathrm{ on } \text{ }  {\tiny D^c \cup \partial D   }    ] \neq      \textbf{P}^{\xi_{\partial D}}_{ \{ a^2+ b^2 = c^2     \}    } {\tiny \big[     \cdot     \big]   }                            ,                                                                                            
\end{array}\right.
\]}

\noindent at the critical points of clusters ${\tiny q}$, number of loops ${\tiny n}$ such that ${\tiny 0 \leq n < 2}$, and the free-fermion point of the planar Random-Cluster, Dilute Potts, and 6-vertex, models respectively, where,

{\small

\begin{align*}
  \phi_{ \{ q>4 \}  } {\tiny \big[ \cdot \big]} \equiv  \phi \big[ \cdot \text{ } \textit{with $q > 4$} \big]    , \end{align*}

  \begin{align*} \mu_{\{ \sqrt{2-\sqrt{2-n}} \}^{-1} } {\tiny \big[   \cdot \big]}  \equiv  \mu \big[   \cdot \text{ } \textit{with $x_c \big( n \big) =   \big\{ \sqrt{2-\sqrt{2-n}} \big\}^{-1} $} \big]  , \end{align*}

  \begin{align*}    \textbf{P}_{ \{ a^2+ b^2 = c^2     \}    } {\tiny \big[     \cdot   \big] }   \equiv   \textbf{P} \big[  \text{ }   \cdot   \text{ }  \textit{with $c^2 = a^2 + b^2$}  \big]        . \\ 
\end{align*}

}

\noindent The exact manner in which the Russo's formula complements the upper bound obtained in the OSSS inequality raises several implications for the sharpness of the phase transition for Glauber dynamics of the Ising model, as well as for dynamical elliptic percolation under the bootstrap.

Intuitively, while one could expect that the crossing probability estimates across flower domains introduced by Duminil-Copin and Manolescu for the conclusion that scaling relations of the planar Random-Cluster model hold, [11], could be adapted to the dynamical bootstrap setting for elliptic percolation analyzed in [1], several complications emerge. As a naive starting point, clearly the fact that the OSSS inequality is used in tandem with exponential decay of the covariance structure, signal that the geometry underlying percolation clusters near, and at, criticality differ. More specifically, for dynamical elliptic percolation under the bootstrap, as well as for Glauber dynamics of the Ising model, [1], sharpness in the phase transition is shown to hold through arguments significantly appealing to homogenizing the influence. In essence, this substitution is related to several works in the Probability theory literature appearing after, and a few even before, which have obtained RSW results under strong assumptions than those of the (SMP) and (CBC) properties (specifically, through rotational and/or translational invariance, similar to adaptations of ${\tiny {2 \pi} \big/ {3}}$ rotational invariance in crossing events of the dilute Potts, or 6-vertex, models across symmetric domains, [33]). Table 1 and Table 2 below provide an overview of the figures and tables associated with such observations of the covariance structure for another dependent percolation model of interest.

In place of the ordinary influence term appearing in the upper bound of the OSSS inequality, in the dependent percolation setting the homogenized term is important for several possible behaviors of Statistical Physics models near, and at, criticality, including: (1) the coalescence of more than one probability measure depending upon encoding of boundary conditions, such as $+$ or $-$ boundary conditions for the Ising model, into

\bigskip

\begin{tabular}{|l|l|l|} \hline
\parbox[t]{0.5\textwidth}{ 
  \begin{itemize} 
  \item[$\bullet$] \underline{Figure}

  \bigskip 
    \item[$\bullet$] Fig. 1
    \bigskip 

\bigskip 

    \bigskip 
    
    \item[$\bullet$] Fig. 2

       \bigskip 

             \bigskip

       \bigskip  
    \item[$\bullet$] Fig. 3

       \bigskip 

       \bigskip

           \bigskip

   \item[$\bullet$] Fig. 4 

\bigskip 

       \bigskip 

           \bigskip  

            \bigskip 
    \item[$\bullet$] Fig. 5

     \bigskip  

            \bigskip  

       \bigskip  
    \item[$\bullet$] Fig. 6

       \bigskip

           \bigskip     
    \item[$\bullet$] Fig. 7

       \bigskip  

            \bigskip

              \bigskip    
    \item[$\bullet$] Fig. 8

    \bigskip

 \bigskip

     \bigskip   

    \item[$\bullet$] Fig. 9

   \end{itemize}
} &  
\parbox[t]{0.4\textwidth}{ 
  \begin{itemize} 

   \item[$\bullet$] \underline{Description}

  \bigskip 
   \item[$\bullet$] Symmetric domains from configurations of the Loop $O(n)$ model

\bigskip

    \item[$\bullet$] The arrangement of two disjoint boxes within a larger box for the bootstrap percolation model

       \bigskip 
    \item[$\bullet$] A depiction of the connected components between inner and outer petals of flower domains      

       \bigskip 
       
    \item[$\bullet$] A depiction of the overlap between the inner and outer petals of two double-petal flower domains

       \bigskip 
   \item[$\bullet$] A depiction of connectivity events between primal and dual petals

    \bigskip

  \item[$\bullet$] Primal and dual petals of a flower domain 
  
    \bigskip   
     
   \item[$\bullet$] Primal and dual petals of a flower domain 
   
 \bigskip   
    
 \bigskip  
       
    \item[$\bullet$] A depiction of inner and outer flower domains of the Loop $O(n)$ model

 \bigskip 

  \bigskip  
   \item[$\bullet$] A depiction of pivotal paths

  \end{itemize}
} \\ \hline 
\end{tabular}

\bigskip 
\noindent \textit{Table 1A}. The figures related to arguments on the dynamical elliptic percolation model under the bootstrap, and also for Glauber dynamics of the Ising model. 

\bigskip

\begin{tabular}{|l|l|l|} \hline
\parbox[t]{0.5\textwidth}{ 
  \begin{itemize} 
  \item[$\bullet$] \underline{Figure}

  \bigskip 
    \item[$\bullet$] Fig. 10
    \bigskip 

\bigskip 

    \bigskip 
    
    \item[$\bullet$] Fig. 11

       \bigskip 

             \bigskip

       \bigskip  
    \item[$\bullet$] Fig. 12

       \bigskip 

       \bigskip

           \bigskip

   \item[$\bullet$] Fig. 13 

\bigskip 

       \bigskip 

           \bigskip  

               \bigskip   

            \bigskip 
    \item[$\bullet$] Fig. 14

     \bigskip  

            \bigskip

    \bigskip 
 
    \item[$\bullet$] Fig. 15

       \bigskip 

            \bigskip 

           \bigskip     
    \item[$\bullet$] Fig. 16

       \bigskip  

            \bigskip  

             \bigskip   

              \bigskip    
    \item[$\bullet$] Fig. 17

    \bigskip

 \bigskip  

     \bigskip

    \item[$\bullet$] Fig. 18 

\bigskip 

    \bigskip 

    \item[$\bullet$] Fig. 19

   \end{itemize}
} &  
\parbox[t]{0.4\textwidth}{ 
  \begin{itemize} 

   \item[$\bullet$] \underline{Description}

  \bigskip 
   \item[$\bullet$] Annuli for the Loop $O(n)$ model

\bigskip

\bigskip 
    
       \bigskip 
    \item[$\bullet$] A depiction of a bootstrap percolation configuration     

       \bigskip 
       
   \bigskip

   \item[$\bullet$] A depiction of a bootstrap percolation configuration 
   
    \bigskip   

        \bigskip

  \item[$\bullet$] A depiction of a $+$ connected component for thed bootstrap percolation model given $+$ and $-$ boundary encodings of primal and dual petals

    \bigskip

   \item[$\bullet$] A depiction of 3 finite volumes

 \bigskip   
    
 \bigskip  
       
    \item[$\bullet$] Flowchart diagram of the arguments for the first twelve results

 \bigskip 

  \bigskip  
   \item[$\bullet$] A depiction of $+$ and $-$ connected components within the intersection of an inner and outer flower domain

 \bigskip

   \item[$\bullet$] A depiction of $+$ and $-$ connected components between an inner and outer flower domain

    \bigskip

    \item[$\bullet$] A depiction of three bootstrap percolation configurations

    \bigskip

    \item[$\bullet$] A depiction of a bootstrap percolation configuration

  \end{itemize}
} \\ \hline 
\end{tabular}

\bigskip 
\noindent \textit{Table 1B}. An overview of the figures for obtaining the desired results on the dynamical elliptic percolation model under the bootstrap, and also for Glauber dynamics of the Ising model.

\bigskip

 \noindent a single probability measure; (2) symmetry-breaking and the indistinguishability, as related to the concept of indistinguishability from Quantum information theory, which vaguely shares similarities with conditionally defined crossing events formulated across double-petal flower domains formulated by Duminil-Copin and Manolescu in [11]; (3) possible combinatorial quantifications of the number of pivotal points, which are essential input for the Russo's formula and also for their replacements; (4) reformulations, either through the number of suitable contours appearing in Peierls-type arguments for demonstrating that lower-dimensional phase transitions are sharp, [34], or through the computations relying on the residual free entropy, as first obtained over the torus, [25]; (5) connections with self-organizing mechanisms, from geometric properties of macroscopic clouds for the planar Random-Cluster model that is of future interest to explore. As a two-dimensional planar model, the Random-Cluster model is insightful into analogous critical phenomena occurring for other models. From several research directions mentioned in [1], we find that dynamical elliptic percolation under the bootstrap is of the upmost interest to further explore, as this model presents striking differences between, one the one hand, making use of the OSSS inequality and Russo's formula for computing derivatives of increasing events, and on the other hand, analogues of self-organization mechanisms in the Ashkin-Teller model from those alluded to for the planar Random-Cluster model, [11].

For $++$ or $--$ boundary conditions of the Ashkin-Teller model previously considered by the author for obtaining marginalizations of crissing probabilities, [33], while the nonlinearity of local interactions (akin spins over sites of the lattice for the Ising model), and hence of the model, is expected to differ between regions of the phase diagram, from the objects, [2],

{\small

\begin{align*}
 w_{\tau} \equiv  \mathrm{exp} {\tiny \big[    2 \beta U     \big] }  \cdot   \big( \mathrm{exp} {\tiny \big[ 2 \beta J  \big] -  \mathrm{exp} \big[  - 2 \beta J  \big] }   \big)         , \end{align*}

 \begin{align*} w_{\tau\tau^{\prime}} \equiv          \mathrm{exp} {\tiny \big[ 2 \beta \big( U - J \big)  \big] }   - 1     , \end{align*} 

}

 {\small \begin{align*}   \gamma_{\tau} \equiv   \big\{  \big( J , U \big) \in  \textbf{R}^2 :  0 < J < U , \beta^{\tau}_c {\tiny \big( J , U \big) = 1   }  \big\}        , \\ \\ \gamma_{\tau \tau^{\prime}} \equiv         \big\{ \big( J , U \big) \in \textbf{R}^2 :  0 < J < U , \beta^{\tau\tau^{\prime}}_c {\tiny \big( J , U \big) = 1  }   \big\}           ,   
\end{align*}

}

\noindent where,

{\small

\begin{align*}
{\tiny \beta^{\tau}_c \big( J , U \big)  > 0    , }\\ \\  {\tiny  \beta^{\tau \tau^{\prime}}_c \big( J , U \big)  > 0  , }  
\end{align*}

}

\noindent which one obtains from the correspondence ${\tiny \big( J , U \big) \longleftrightarrow \big( J^* , U^* \big)}$ between original and dual coupling constants,

{\small \begin{align*}
       {\tiny \frac{\mathrm{exp} \big( - 2 J + 2 U \big) -1}{\mathrm{exp} \big( - 2 J^{*} + 2U^{*} \big)-1}  = \mathrm{exp} \big( 2 U \big) \mathrm{sinh} \big( 2 J \big) = 1 / \big\{ \mathrm{exp} \big( 2 U^{*} \big) \mathrm{sinh} \big( 2 J^{*} \big) \big\}   } \text{, }  
\end{align*}}

\noindent corresponding to the curves along, below, and above, the self-dual line of the Ashkin-Teller model, respectively. The fact that the covariance structure of the Ashkin-Teller model was shown to differ depending upon $w_{\tau}$ and $w_{\tau\tau^{\prime}}$, [2], raises the following additional implications between self-organization and scaling relations. That is, besides the fact that the encoding of boundary conditions for $\tau$ and $\tau\tau^{\prime}$ as appearing in the weights of the Ashkin-Teller model are related to whether ${\tiny J \geq U}$, and ${\tiny J < U}$, respectively, it continues to remain of great interest to formula how alternative notions of pivotality relate to crossing probabilities near criticality.

Albeit the fact that previous approaches through the Renormalization Group (RG) formalism have discussed how cascading mechanisms can be used for arguing that the probability of 'bad' events are exponentially small several difficulties remain for rigorously developing the approach for other models in Statistical Physics. Along these lines mathematical difficulties include: (1) defining crossing events corresponding to critical, and near critical, phenomena; (2) tailoring said crossing events to geometric properties of self-organization; (3) determining quantitative tradeoffs between 'bad' events for one model versus those for other models; (4) determining whether conditions surrounding the derivatives of increasing events can be related to events that are nondecreasing, as demonstrated through time-dependent formulations of percolation thresholds (as reproduced from [11] with the objects defined in $\textbf{Definition}$ $\textit{16}$, $\textbf{Definition}$ $\textit{17}$ and $\textbf{Definition}$ $\textit{22}$, which can be used to construct possible critical windows of parameters given the form indicated in $\textbf{Definition}$ $\textit{27}$); (5) relationships between time-dependent percolation thresholds, and the correlation versus characteristic lengths; (6) abrupt changes in behavior when approaching critical parameters, which in the case for the Ashkin-Teller model arise through lines of critical temperatures.

\bigskip

\begin{tabular}{|l|l|l|} \hline
\parbox[t]{0.5\textwidth}{ 
  \begin{itemize} 
  \item[$\bullet$] \underline{Figure}

  \bigskip

    \item[$\bullet$] Fig. 20
    \bigskip  

  \bigskip

       \bigskip 
    \item[$\bullet$] Fig. 21

       \bigskip 

   \bigskip

       \bigskip 
       
   \item[$\bullet$] Fig. 22

   \end{itemize}
} &  
\parbox[t]{0.4\textwidth}{ 
  \begin{itemize} 

   \item[$\bullet$] \underline{Description}

     \bigskip

\item[$\bullet$] A depiction of a blocking, macroscopic $+$ connected component

  \bigskip

    \item[$\bullet$] A depiction of connectivity events between primal and dual petals over the hexagonal lattice

       \bigskip 
    \item[$\bullet$] A concluding figure

  \end{itemize}
} \\ \hline 
\end{tabular}

\bigskip 
\noindent \textit{Table 1C}. An overview of the figures related to arguments for obtaining the desired results on the dynamical elliptic percolation model under the bootstrap, and also for Glauber dynamics of the Ising model. 

\bigskip

\begin{tabular}{|l|l|l|} \hline
\parbox[t]{0.5\textwidth}{ 
  \begin{itemize} 
  \item[$\bullet$] \underline{Table}

  \bigskip 
    \item[$\bullet$] Table 1
    \bigskip

    \item[$\bullet$] Table 3

       \bigskip 
       
   \item[$\bullet$] Table 4

\bigskip 
 
    \item[$\bullet$] Table 5

       \bigskip  
    \item[$\bullet$] Table 6

       \bigskip

    \item[$\bullet$] Table 7

       \bigskip  

 \bigskip  

  \bigskip

    \item[$\bullet$] Table 8

    \bigskip

     \bigskip  

    \item[$\bullet$] Table 9 

    \bigskip  

    \bigskip 

    \item[$\bullet$] Table 10

    \bigskip

    \bigskip

    \item[$\bullet$] Table 11

    \bigskip

    \bigskip

   \item[$\bullet$] Table 12

   \end{itemize}
} &  
\parbox[t]{0.4\textwidth}{ 
  \begin{itemize} 

   \item[$\bullet$] \underline{Description}

  \bigskip 
   \item[$\bullet$] List of figures

    \bigskip

    \item[$\bullet$] Objects from Statistical Physics

       \bigskip 
    \item[$\bullet$] Continuation of Table 3      

       \bigskip 
       
    \item[$\bullet$] Continuation of Table 4

       \bigskip 
   \item[$\bullet$] Continuation of Table 5
    \bigskip

  \item[$\bullet$] Objects associated with scaling exponents of dependent percolation models

    \bigskip   
     
   \item[$\bullet$] Objects used in the argument of \textbf{Theorem} \textit{3.3.1.6}
   
 \bigskip

    \item[$\bullet$] Objects used in the argument of \textbf{Corollary} \textit{3.3.1.1}

\bigskip

\item[$\bullet$] Objects used in the argument of \textbf{Proposition} \textit{3.3.1.1}

 \bigskip

\item[$\bullet$] Objects used in the argument of \textbf{Proposition} \textit{3.3.1.2}   

  \bigskip  
   \item[$\bullet$] Objects used in the argument of \textbf{Proposition} \textit{3.3.1.2}

  \end{itemize}
} \\ \hline 
\end{tabular}

\bigskip 
\noindent \textit{Table 2}. An overview of the tables related to arguments for obtaining the desired results on the dynamical elliptic percolation model under the bootstrap, and also for Glauber dynamics of the Ising model. 

\bigskip

While the phase diagram for the Askin-Teller model differs from that of the planar Random-Cluster model from the fact that there exists a line of critical temperatures as opposed to a single value of cluster weight ${\tiny q}$ of a configuration equaling ${\tiny 4}$, the aforementioned difference in whether the covariance of the Ashkin-Teller model is dependent upon ${\tiny w_{\tau}}$, or upon ${\tiny w_{\tau\tau^{\prime}}}$, [2], raises profound implications for the derivative of non-decreasing events for other models. In place of stronger assumptions that an event corresponding to a percolation configuration is increasing, the classical Russo's formula for Bernoulli percolation is intimately related to critical exponents, geometrically from arguments surrounding crossing events. Generally speaking, while the crossing events for the 6-vertex model, as one setting in which RSW results have been obtained, include the strip, cylinder and torus, [33], the possible settings for other models can rely on rotational and/or translation invariance, [28]. The scales across which crossings occur with high probability (for example, ${\tiny \rho >0}$ in RSW results of the planar Random-Cluster model, $\textbf{Theorem}$ \textit{2.1}, [11]), of the form $   {\tiny  \rho + \rho \big/ {\sqrt{3}} }$ for the dilute Potts model have been used for formulating crossing events across suitably defined domains, [28]. For self-organizing mechanisms of the planar Random-Cluster model, [20], related to the blow up of the specific heat as ${\tiny p} \longrightarrow \big( {\tiny \sqrt{q} \big/ \big( \sqrt{q}+1 \big)} \big)$ one could look for other manifestations in other settings, including: the emergence of ordered states from disordered states; the degeneration to the 4-state Potts model when the coupling constant of one Ising model is set to zero; connections with other models, possibly through the cluster representation of the Ashkin-Teller model [27,33].

Previous work within the literature that has supplanted the need for the OSSS inequality in other dependent percolation models of interest, [1], has relied upon defining suitably defined crossing events. Such events not only determine how different connectivity events defined over a finite volume overlap, but also how implications of the Poisson-Boolean variant of percolation relate to other dependent percolation models. Despite the fact that the notion of dependence in the Poisson-Boolean setting is expressed through the overlap between balls whose radii are independently chosen according to the intensity parameter dependence could be measured from more complicated Mathematical structures, including: generalizations of Poisson Point processes; collections of parameters which incorporate constraints on geometrical properties of vacant, and of occupied, regions of the lattice; correlations between the spatial overlap of two spheres; key aspects of previous arguments that have either made sole use of the OSSS inequality, Russo's formula, or both; existence, and well-posedness of the phase diagram from a neighborhood of the self-dual point, [2].

Besides the above directions of research it is also important to observe that previous formulations of scaling relations, such as for the planar Random-Cluster model, [11], have strongly relied on the quasimultiplicativity property of crossing probabilities. This property states that crossing probabilities are quasimultiplicativative in the sense that they can be expressed from the observation that the mixing rate across a larger scale can be decomposed in terms of a product of the mixing rates across a series of smaller scales. As another Mathematical structure besides the covariance, quasimultiplicativity for dependent percolation models is expected to not satisfy the quasimultiplicative property for independent percolation models; the difference between crossing probabilities of dependent, versus independent, percolation models could experience long-range interactions that could be tractable in the future given large changes to the classical Renormalization Group (RG) approach. Significant difficulties from adapting the RG approach, besides those previously developed by the author through novel contour systems and spin-flipping procedures, [34], continue to remain of interest to formulate for models with long-range interactions. Short-range interactions, as opposed to long-range interactions, are helpful to make use of for percolation models that are independent, and dependent, respectively.

To generalize how arguments surrounding quasimultiplicativity from [11] were leveraged to obtain bounds on the Covariance, and hence on the derivative of increasing events, for the planar Random-Cluster model we contextualize results in the literature related to: (1) the notion of self-duality in the planar Random-Cluster model; (2) scaling relations for the planar Random-Cluster model, specifically through the inclusion of the novel 'influence of an edge' scaling exponent $i$ which serves to generalize the scaling relations obtained in seminal work for Bernoulli percolation; (3) the equivalence between correlation and characteristic lengths; (4) microscopic, and macroscopic, mixing rates; (5) derivatives of increasing events for the Ashkin-Teller model, from its representation that has connections with the so called 

\bigskip

\begin{tabular}{|l|l|l|} \hline
\parbox[t]{0.5\textwidth}{ 
  \begin{itemize} 
  \item[$\bullet$] \underline{Definitions}

  \bigskip 
    \item[$\bullet$]  \textbf{Definition} \textit{1}
    \bigskip

    \bigskip 
    
    \item[$\bullet$] \textbf{Definition} \textit{2}

       \bigskip 
    \item[$\bullet$] \textbf{Definition} \textit{3}

       \bigskip 

       \bigskip 
       
   \item[$\bullet$] \textbf{Definition} \textit{4}

\bigskip 

       \bigskip 
    \item[$\bullet$] \textbf{Definition} \textit{5} 

       \bigskip  
    \item[$\bullet$]  \textbf{Definition} \textit{6}

       \bigskip 

            \bigskip

    \item[$\bullet$]  \textbf{Definition} \textit{7}

       \bigskip  

            \bigskip

    \item[$\bullet$] \textbf{Definition} \textit{8}

    \bigskip

 \bigskip  

    \item[$\bullet$] \textbf{Definition} \textit{9}

    \bigskip 

    \item[$\bullet$] \textbf{Definition} \textit{10}

    \bigskip

    \item[$\bullet$] \textbf{Definition} \textit{11}

    \bigskip

   \item[$\bullet$] \textbf{Definition} \textit{12} 

    \bigskip

    \bigskip

    \item[$\bullet$] \textbf{Definition} \textit{13}

   \end{itemize}
} &  
\parbox[t]{0.4\textwidth}{ 
  \begin{itemize} 

   \item[$\bullet$] \underline{Objects}

  \bigskip 
   \item[$\bullet$] Random-Field Potts model (RFPM) Hamiltonian
    \bigskip

    \item[$\bullet$] RFPM probability meaasure

       \bigskip 
    \item[$\bullet$] RFPM measure under a quenched field         

       \bigskip 
       
    \item[$\bullet$] RFPM spontaneous magnetization    

       \bigskip 
   \item[$\bullet$] RFPM correlation length   
    \bigskip

  \item[$\bullet$] Planar Random-Cluster (PRC) correlation length

    \bigskip   
     
   \item[$\bullet$] PRC characteristic length

 \bigskip   
    
 \bigskip  
       
    \item[$\bullet$] PRC quads

 \bigskip 

  \bigskip  
   \item[$\bullet$] PRC derivative of increasing events

    \bigskip

    \item[$\bullet$] PRC mixing rate

    \bigskip

    \item[$\bullet$] PRC decision trees and stopping times
    
       \bigskip

       \bigskip

   \item[$\bullet$] PRC flower domains

   \bigskip

  \end{itemize}
} \\ \hline 
\end{tabular}

\bigskip 
\noindent \textit{Table 3}. An overview of the definitions and objects provided for a few models of Statistical Physics in future sections of the paper, focusing on Duminil-Copin-Manolescu framework of the planar Random-Cluster model and the Alves-Amir-Baldasso-Teixeira framework for Glauber dynamics of the Ising model and dynamical elliptic percolation under the bootstrap. 

\bigskip

\noindent generalized Random-Cluster model; (6) homogenization of the influence term (via thinning) in the OSSS inequality; (7) derivatives of events in dependent percolation that are not necessarily monotone. At the interface of the aforementioned objects in independent and dependent percolation lies several differences in how the quasimultiplicative property of crossing probabilities is related to scaling exponents and near-critical phenomena. Simply put, how would one expect for scaling relations of dependent percolation models to behave, as in the case for elliptic percolation under the bootstrap, given scaling relations for independent models such as Bernoulli percolation? Albeit the fact that Duminil-Copin and Manolescu discuss how scaling relations for dependent percolation models can be generalized from those of independent percolation models, [11], the above discussion mentions several possible research directions which the authors acknowledge could extend beyond the scope of their work. We further detail how such observations can be related to scaling relations of dependent percolation models below through a summary of the main contributions of this paper.

\subsection{This paper's contributions}

\subsubsection{Motivation}

\noindent This paper obtains scaling relations for dynamical elliptic percolation under the bootstrap. From a suggestion of the authors in [1], it is posited that similar expressions for scaling relations such as those obtained for the planar Random-Cluster model could also be obtained, predominantly from insights of pivotality near and at the critical threshold. In  [1], Alves, Amir, Baldasso and Teixeira formulate an alternative notion of pivotality that is intriguing, as it depends conditionally upon a graphical representation over $\textbf{Z}^2$, as well as upon a thinned representation of the graphical representation. Straightforwardly, for the mixing rate and related quantities one makes use of the fact that the elliptic percolation model under the bootstrap is dependent upon time updates that are Poisson distributed random variables. Moreover, in  [1] Alves, Amir, Baldasso and Teixeira formulate the notion of a bad crossing event relateed to the Aizenman-Grimmett framework; specifically, given the choice of a thinned graphical representation over $\textbf{Z}^2$, 'bad events' are related to an influence term conditionally upon the graphical representation under thinning. To make these notions more mathematically precise, we demonstrate how dependence in the planar Random-Cluster model is related to the one arm crossing probability, mixing rate and, ultimately, the covariance function. It is imperative to state these results first which will demonstrate how dependencies with respect to time are related to scaling and hyperscaling phenomena.

Before providing further detail on the revealment process, along with how random algorithms are used to study connectivity properties of single and double petal flower domains, we reiterate the following results from [11].

\bigskip

\noindent \textbf{Theorem} (\textbf{Theorem} \textit{1.4}, [11]: \textit{crossing probabilities for the planar Random-Cluster model, specifically through the 1-arm event, are stable}). Fix some ${\tiny R>0}$ and ${\tiny p>0}$ with ${\tiny R > p}$. Denote the 1-arm event as the probability, under the Random-Cluster measure, that there is a path to distance ${\tiny R}$ from the origin ${\tiny o}$, ${\tiny o \equiv 0}$, of $\textbf{Z}^2$. ${\tiny \pi_1 \big( R \big)}$ is said to satisfy the \textit{stability} property if,

{\small

\begin{align*}
{\tiny \pi_1 \big( R \big) \asymp \pi_1 \big( p ,  R \big)  }   ,  
\end{align*}

}

\noindent where where the notation "$\asymp$" in '${\tiny \pi_1 \big( R \big) \asymp \pi_1 \big( p ,  R \big)}$' means that the ratio ${\tiny \frac{\pi_1 \big( R \big)}{\pi_1 \big( p ,  R \big) }}$ is bounded by a constant (ie, 'bounded ratio').

\bigskip

\begin{tabular}{|l|l|l|} \hline
\parbox[t]{0.5\textwidth}{ 
  \begin{itemize} 
  \item[$\bullet$] \underline{Definitions (Continued)}

  \bigskip 

   \item[$\bullet$] \textbf{Definition} \textit{14}   

 \bigskip

  \bigskip 

    \item[$\bullet$] \textbf{Definition} \textit{15}

    \bigskip 

     \bigskip

        \bigskip 

   \item[$\bullet$] \textbf{Definition} \textit{16}    
 \bigskip

       \bigskip 

   \item[$\bullet$] \textbf{Definition} \textit{17}

   \bigskip

 \bigskip

    \item[$\bullet$] \textbf{Definition} \textit{18}

    \bigskip

   \item[$\bullet$] \textbf{Definition} \textit{19}

 \bigskip

    \item[$\bullet$] \textbf{Definition} \textit{20}

    \bigskip

   \item[$\bullet$] \textbf{Definition} \textit{21}

\bigskip

      \bigskip  

 \item[$\bullet$] \textbf{Definition} \textit{22}  

      \bigskip  

\item[$\bullet$] \textbf{Definition} \textit{23}  
 
\bigskip

\bigskip  

   \item[$\bullet$] \textbf{Definition} \textit{24}   
 
\bigskip 

   \item[$\bullet$] \textbf{Definition} \textit{25}

   \end{itemize}
} &  
\parbox[t]{0.4\textwidth}{ 
  \begin{itemize} 

   \item[$\bullet$] \underline{Objects (Continued)}

  \bigskip 
   \item[$\bullet$] PRC double petal flower domains 
    \bigskip

    \item[$\bullet$] PRC boosting pairs of boundary conditions, revealment algorithm 

       \bigskip 
    \item[$\bullet$] Glauber dynamics for the Ising model (GD)         

       \bigskip 
       
    \item[$\bullet$] Dynamical elliptic percolation under the bootstrap (EP)     

       \bigskip 
   \item[$\bullet$] Time-dependent GD threshold  
    \bigskip

  \item[$\bullet$] Alternative formulation of the EP time-dependent threshold

   \item[$\bullet$] the update rule 
   
  \bigskip

    \item[$\bullet$] the update function at infinite temperature

 \bigskip

   \item[$\bullet$] $+$ connectivity events 

 \bigskip 

    \item[$\bullet$] $+$ infinite connected components

    \bigskip

    \item[$\bullet$] GD percolation probability

       \bigskip

   \item[$\bullet$] GD arm events

  \end{itemize}
} \\ \hline 
\end{tabular}

\bigskip 
\noindent \textit{Table 4}. A continuation of Table 3.

\bigskip

\noindent \textbf{Theorem} (\textbf{Theorem} \textit{1.6}, [11]: \textit{the mixing rate associated with the Planar Random-Cluster model satisfies the Mixing rate/covariance connection, quasimultiplicativity, stability below the characteristic length, comparison to pivotality, and mixing interpretation properties}). Denote,

{\small

\begin{align*}
       {\tiny  \Delta_p \big( R \big) \equiv         \phi^1_{\Lambda_R,p} \big[ \omega_e  \big] - \phi^0_{\Lambda_R,p} \big[ \omega_e  \big]  , } \end{align*}

        \begin{align*} {\tiny \Delta_p \big( r,  R \big) \equiv   \phi^1_{\Lambda_R,p} \big[ \mathscr{C} \big( \Lambda_r \big)  \big] - \phi^0_{\Lambda_R,p} \big[ \mathscr{C} \big( \Lambda_r \big)  \big]        , }  
\end{align*}

\noindent corresponding to the mixing rates of the planar Random-Cluster model, where ${\tiny r >0}$, ${\tiny R>0}$ with ${\tiny R > r}$, random variable ${\tiny \omega_e}$ corresponding to the probability that ${\tiny e \in E \big(} \textbf{Z}^2 {\tiny \big)}$ is open and ${\tiny \mathscr{C} \big( \Lambda_r \big)}$ corresponding to the crossing event across the box ${\tiny \Lambda_r \subsetneq F \big(} \textbf{Z}^2 {\tiny \big)}$. The above mixing rates satisfy the following collection of properties:

{\small

\begin{itemize}
    \item[$\bullet$] \textit{The mixing rate for the planar Random-Cluster model is related to its Covariance function}. For every ${\tiny \eta > 0}$, every ${\tiny p \in \big( 0 , 1 \big)}$, ${\tiny \eta}$-regular quad $\big( \eta-\mathrm{QUAD} \big)  \sim   \big( \eta - \mathcal{Q}_{\mathrm{RC}, \textbf{Z}^2}\big)$ where,

{\small

\begin{align*}
 \big(  \eta-  \mathcal{Q}_{\mathrm{RC}, \textbf{Z}^2} \big) \equiv \mathcal{Q}_{\mathrm{RC}} = \underset{\textit{quad} \text{ }  \cap F ( \textbf{Z}^2  ) \neq \emptyset }{\bigcup }  \big\{   \textit{quad}   :   \textit{distance between each neighboring point on} \end{align*}
 
 \begin{align*} \textit{the boundary of quad equals $\eta$}     \big\} \subsetneq F {\tiny \big( } \textbf{Z}^2 {\tiny \big) }     ,  
\end{align*}

}

\noindent at scale ${\tiny R \leq L \big( p \big)}$, ie the correlation length at ${\tiny p}$, 

{\small
\begin{align*}
 {\tiny L_{\mathrm{RC}} \big( p \big) \equiv  L \big( p \big) =      {\mathrm{inf}}  }    \big\{    {\tiny p } :  \phi   \big[ \textit{Horizontal crossing across the scale ${\tiny R > 0}$}  \big] {\tiny \not\in   \big[ \delta , 1 - \delta \big]    }   \big\}            {\tiny \in \big[ 1 , + \infty \big]}   ,  
\end{align*} }

\noindent one has that,

{\small

\begin{align*}
      {\tiny \mathrm{Cov}_p }\big[ {\tiny \omega_e ; \mathscr{C} \big( \eta-\mathrm{QUAD}  \big)}   \big]    {\tiny \asymp         \Delta_p } {\tiny \big( {\tiny R}  \big)  }     ,  
\end{align*}

}

\noindent for the Covariance function of the planar Random-Cluster model, at parameter $p$.

    \bigskip

    \item[$\bullet$] \textit{Quasimultiplicativity of crossing probabilities up to the correlation length}. Under the same choice of $p$ in the previous item abovem and $1 \leq r \leq R \leq L \big( p \big)$, one has that,

{\small

\begin{align*}
     {\tiny \Delta_p \big( r \big)   \Delta_p \big( r  , R \big)   \asymp      \Delta_p \big( R \big) }         .  
\end{align*}

}

 \item[$\bullet$] \textit{The mixing rate of the planar Random-Cluster model exhibits stability below its characteristic length}. At $p_c$, one has that,

{\small

\begin{align*}
     {\tiny \Delta_{p_c} \big( R \big)      \asymp      \Delta_{p} \big( R \big)  }       ,  
\end{align*}

}

\noindent given the same choice of $R$ above.

\bigskip

     \item[$\bullet$] \textit{The comparison to pivotality for configurations of the planar Random-Cluster model implies that the mixing rate can be lower bounded, up to constants, with a ratio of 4-arm events}. Denote $\pi_4$ as the 4-arm event, ie the probability from the Random-Cluster measure that there exists a configuration for which there are four connected components. Straightforwardly, denote ${\tiny \pi_4 \big( r \big)}$ and ${\tiny \pi_4 \big( R \big)}$ as two 4-arm events at scales $r$ and $R$, respectively, where ${\tiny R> r}$ and, clearly, ${\tiny R>0}$ and ${\tiny r>0}$. There exists an ${\tiny \epsilon > 0}$ such that for every ${\tiny 1 \leq R \leq L \big( p \big)}$, one has that,

     {\small

\begin{align*}
  {\tiny  \Delta_p \big( r , R \big)          \succcurlyeq   \bigg( {R} \big/ {r} \bigg)^{\epsilon} \cdot  {\pi_4 \big( R \big)} \big/ {\pi_4 \big( r \big) }   }          ,  
\end{align*}

}

\noindent where "$\succcurlyeq$" in the above up to constants estimate denotes that the ratio of the LHS to the RHS is bounded up to a constant (ie, 'bounded ratio'). 

\bigskip 

 \item[$\bullet$] \textit{The planar Random-Cluster model admits a convenient mixing interpretation: the mixing rate can be bounded, up to constants, above and below through a suitably defined ratio of crossing probabilities}. For every ${\tiny 1 \leq 2r \leq R \leq L \big( p \big)}$, one has that,

     {\small

\begin{align*}
     {\tiny \Delta_p \big( r , R \big)       \asymp   \mathrm{max}}  \bigg\{  {\tiny \bigg|  \frac{\phi_p   \big[ A \cap B  \big]       }{\phi_p   \big[ A \big]  \phi_p   \big[ B  \big]   }  - 1   \bigg|       : A \in F \big( \Lambda_r \big) , B \in F \big( } \textbf{Z}^2 {\tiny \backslash \Lambda_R  \big)   }  \bigg\}   .  
\end{align*}

}

\end{itemize}

}

\subsubsection{Description}

\noindent In the statement of the Main Results, \textit{3.3}, we quantify how the impact of dependencies not only relates to the study of pivotal events near and at criticality, but also to a mixing rate that is dependent upon the so-called update rule. To this end, the primary contribution of this paper is centered around determining:

\begin{itemize}
    \item[$\bullet$] \textit{Critical and near-critical scaling relations for Statistical Physics models other than for the planar Random-Cluster model}. Do relations of the form,

{\small

\begin{align*}
                 \left\{\!\begin{array}{ll@{}>{{}}l}
     \theta_T  \equiv \textbf{P}_T {\tiny \big[} 0 \overset{+}{\longleftrightarrow} + \infty {\tiny \big]}      , \\               \chi_T        ,  \\               \Delta_T {\tiny \big(}  R_1 , R_2 , R_3 {\tiny \big) }   ,  
\end{array}\right.    , \end{align*}

\begin{align*}          \left\{\!\begin{array}{ll@{}>{{}}l}
             \theta_{T^{\prime}}   \equiv \textbf{P}_{T^{\prime}}  {\tiny \big[} 0 \overset{+}{\longleftrightarrow} + \infty {\tiny \big]}      , \\               \chi_{T^{\prime}}         ,  \\               \Delta_{T^{\prime}} {\tiny \big(} R_1 , R_2 , R_3 {\tiny \big) }  ,  
\end{array}\right.     , \end{align*}

\begin{align*}       \left\{\!\begin{array}{ll@{}>{{}}l}
         \theta_{t_c}   \equiv \textbf{P}_{t_c}  {\tiny \big[} 0 \overset{+}{\longleftrightarrow} + \infty {\tiny \big]}      , \\               \chi_{t_c}         ,  \\               \Delta_{t_c} {\tiny \big(}  R_1 , R_2 , R_3 {\tiny \big) }    ,  
\end{array}\right.             ,  \end{align*}

\begin{align*}                \left\{\!\begin{array}{ll@{}>{{}}l}
           \theta_{T^{\prime\prime}}   \equiv \textbf{P}_{T^{\prime\prime}}  {\tiny \big[} 0 \overset{+}{\longleftrightarrow} + \infty {\tiny \big]}      , \\               \chi_{T^{\prime\prime}}         ,  \\               \Delta_{T^{\prime\prime}} {\tiny \big(}  R_1 , R_2 , R_3 {\tiny \big) }    ,   
\end{array}\right.       ,
\end{align*}

\begin{align*}         \left\{\!\begin{array}{ll@{}>{{}}l}
           \theta_{T^{\prime\prime\prime}}   \equiv \textbf{P}_{T^{\prime\prime\prime}}  {\tiny \big[} 0 \overset{+}{\longleftrightarrow} + \infty {\tiny \big]}      , \\               \chi_{T^{\prime\prime\prime}}         ,  \\               \Delta_{T^{\prime\prime\prime}} {\tiny \big(}  R_1 , R_2 , R_3 {\tiny \big) }    ,   
\end{array}\right.       ,
\end{align*}

}

    \noindent exist given the choice of times $T$, $T^{\prime}$, $t_c$, $T^{\prime\prime}$ and $T^{\prime\prime\prime}$? $t_c$ is associated with the critical threshold of dynamical elliptic percolation under the bootstrap that is formally introduced with \textbf{Definition} \textit{19}. Moreover, are such relations for the critical point, susceptibility and mixing rate of the planar Random-Cluster model (as reiterated through \textbf{Definition} \textit{6}, \textbf{Definition} \textit{7}, \textbf{Definition} \textit{9} and \textbf{Definition} \textit{10} below) are well-posed for dynamical elliptic percolation under the bootstrap? We define the objects associated with the above relations formally with \textbf{Definition} \textit{47}. 

    \bigskip 

    \item[$\bullet$] \textit{How can critical and near-critical scaling relations of the above form be leveraged to obtain scaling relations for Glauber dynamics of the Ising model, given the fact that the update function for bootstrap percolation prevents one from obtaining an exact expression for the computation of a derivative of an increasing event?} Relatedly, do scaling relations of the form,

   {\small  \begin{align*} \left\{\!\begin{array}{ll@{}>{{}}l}
          \theta_{\rho_1} {\tiny \big( } R_1 {\tiny \big)} \equiv     \textbf{P}_{\rho_1} {\tiny \big[} 0 \overset{+}{\longleftrightarrow}  R_1  {\tiny \big]}   , \\     \theta_{\rho_2} {\tiny \big( } R_1 {\tiny \big)} \equiv   \textbf{P}_{\rho_2} {\tiny \big[} 0 \overset{+}{\longleftrightarrow} R_1 {\tiny \big]}               , \\  \theta_{\rho^{\prime}} {\tiny \big( } R_1 {\tiny \big)} \equiv   \textbf{P}_{\rho^{\prime}} {\tiny \big[} 0 \overset{+}{\longleftrightarrow} R_1  {\tiny \big]}  , \\           \theta_{\rho_3} {\tiny \big( } R_1 {\tiny \big)} \equiv      \textbf{P}_{\rho_3} {\tiny \big[} 0 \overset{+}{\longleftrightarrow} R_1  {\tiny \big]}    , \\              \theta_{\rho_4} {\tiny \big( } R_1 {\tiny \big)} \equiv    \textbf{P}_{\rho_4} {\tiny \big[} 0 \overset{+}{\longleftrightarrow}  R_1 {\tiny \big]}     ,  
\end{array}\right. \textit{for $1 \leq R_1 < \chi_{\mathrm{GD}}$} , \end{align*}
 
  \begin{align*} \left\{\!\begin{array}{ll@{}>{{}}l}
             \chi_{\rho_1} {\tiny \big(} R_1 {\tiny \big)} =  \textbf{P}_{\rho_1} \big[ \textit{there exists a cluster at scale $R_1$} \big] , \\ \\   \chi_{\rho_2} {\tiny \big(} R_1 {\tiny \big)} =         \textbf{P}_{\rho_2} \big[ \textit{there exists a cluster at scale $R_1$} \big]   ,
       \\ \\  \chi_{\rho^{\prime}} {\tiny \big(} R_1 {\tiny \big)} =         \textbf{P}_{\rho^{\prime}} \big[ \textit{there exists a cluster at scale $R_1$} \big]  , \\ \\           \chi_{\rho_3} {\tiny \big(} R_1 {\tiny \big)} =  \textbf{P}_{\rho_3} \big[ \textit{there exists a cluster at scale $R_1$} \big]   ,  \\   \\                   \chi_{\rho_4} {\tiny \big(} R_1 {\tiny \big)} =   \textbf{P}_{\rho_4} \big[ \textit{there exists a cluster at scale $R_1$} \big]  ,   
\end{array}\right. \textit{for $1 \leq R_1 < \chi_{\mathrm{GD}}$} , \end{align*}
 
  \begin{align*}     \left\{\!\begin{array}{ll@{}>{{}}l}
        \Delta^{\mathrm{GD}}_{\rho_1} {\tiny \big(} R_1 {\tiny \big)} \equiv \Delta_{\rho_1}  {\tiny \big(} R_1   {\tiny \big)}  =    \textbf{P}^+_{\rho_1} {\tiny \big[}  \sigma^{\rho_1}_{\tau} {\tiny \big(} R_1 {\tiny \big)}   {\tiny \big]}  -   \textbf{P}^-_{\rho_1} {\tiny \big[}   \sigma^{\rho_1}_{\tau} {\tiny \big(} R_1 {\tiny \big)}    {\tiny \big]}               , \\  \\       \Delta^{\mathrm{GD}}_{\rho_2}  {\tiny \big(} R_1  {\tiny \big)} \equiv   \Delta_{\rho_2}  {\tiny \big(} R_1   {\tiny \big)}   =    \textbf{P}^+_{\rho_2} {\tiny \big[}   \sigma^{\rho_2}_{\tau} {\tiny \big(} R_1 {\tiny \big)}    {\tiny \big]}  -   \textbf{P}^-_{\rho_2} {\tiny \big[}  \sigma^{\rho_2}_{\tau} {\tiny \big(} R_1 {\tiny \big)}    {\tiny \big]}            , \\ \\ \Delta^{\mathrm{GD}}_{\rho^{\prime}}   {\tiny \big(} R_1  {\tiny \big)} \equiv   \Delta_{\rho^{\prime}}  {\tiny \big(} R_1   {\tiny \big)} =  \textbf{P}^+_{\rho^{\prime}} {\tiny \big[}  \sigma^{\rho^{\prime}}_{\tau} {\tiny \big(} R_1 {\tiny \big)}    {\tiny \big]}  -   \textbf{P}^-_{\rho^{\prime}} {\tiny \big[}  \sigma^{\rho^{\prime}}_{\tau} {\tiny \big(} R_1 {\tiny \big)}     {\tiny \big]}   , \\ \\ \Delta^{\mathrm{GD}}_{\rho_3}  {\tiny \big(} R_1  {\tiny \big)} \equiv   \Delta_{\rho_3}  {\tiny \big(} R_1   {\tiny \big)}   = \textbf{P}^+_{\rho_3} {\tiny \big[}   \sigma^{\rho_3}_{\tau} {\tiny \big(} R_1 {\tiny \big)}   {\tiny \big]}  -   \textbf{P}^-_{\rho_3} {\tiny \big[}  \sigma^{\rho_3}_{\tau} {\tiny \big(} R_1 {\tiny \big)}    {\tiny \big]}    ,  \\ \\    \Delta^{\mathrm{GD}}_{\rho_4}  {\tiny \big(} R_1   {\tiny \big)} \equiv    \Delta_{\rho_4}  {\tiny \big(} R_1   {\tiny \big)} =     \textbf{P}^+_{\rho_4} {\tiny \big[}  \sigma^{\rho_4}_{\tau} {\tiny \big(} R_1 {\tiny \big)}    {\tiny \big]}  -   \textbf{P}^-_{\rho_4} {\tiny \big[}  \sigma^{\rho_4}_{\tau} {\tiny \big(} R_1 {\tiny \big)}    {\tiny \big]}             ,    
        \end{array}\right. \textit{for $1 \leq R_1 < \chi_{\mathrm{GD}}$} 
        \end{align*}

    }

    \noindent hold? The characteristic and correlation lengths ($\chi_{\mathrm{GD}}$ and $L_{\mathrm{GD}}$, respectively) associated with Glauber dynamics of the Ising model are formally introduced in \textbf{Corollary} \textit{3.3.1}, while the underlying probability measure $\textbf{P}_{\rho} {\tiny \big[ \cdot \big]}$ given some density $\rho \in {\tiny \big[0,1 \big]}$ associated with Glauder dynamics of the Ising model is formally introduced in \textbf{Definition} \textit{16}.

\bigskip

 \bigskip

\begin{tabular}{|l|l|l|} \hline
\parbox[t]{0.5\textwidth}{ 
  \begin{itemize} 
  \item[$\bullet$] \underline{Definitions (Continued)}

 \bigskip

  \bigskip 

   \item[$\bullet$] \textbf{Definition} \textit{26}

  \bigskip 

    \item[$\bullet$] \textbf{Definition} \textit{27}

    \bigskip

   \item[$\bullet$] \textbf{Definition} \textit{28}   
 \bigskip

   \item[$\bullet$] \textbf{Definition} \textit{29}

   \bigskip

    \bigskip

    \item[$\bullet$] \textbf{Definition} \textit{30} 

    \bigskip

   \item[$\bullet$] \textbf{Definition} \textit{31}

 \bigskip

    \item[$\bullet$] \textbf{Definition} \textit{32}

    \bigskip

   \item[$\bullet$] \textbf{Definition} \textit{33}

\bigskip

\bigskip

 \item[$\bullet$] \textbf{Definition} \textit{34}

      \bigskip  

\item[$\bullet$] \textbf{Definition} \textit{35}

   \end{itemize}
} &  
\parbox[t]{0.4\textwidth}{ 
  \begin{itemize} 

   \item[$\bullet$] \underline{Objects (Continued)} 
   
 \bigskip 

  \bigskip 
   \item[$\bullet$] EP random algorithm

    \bigskip

    \item[$\bullet$] GD critical window 

     \bigskip  

    \item[$\bullet$] GD graphical representation

       \bigskip 
       
    \item[$\bullet$] truncation of GD graphical representations

        \bigskip  

   \item[$\bullet$] GD connectivity event

    \bigskip

  \item[$\bullet$] OSSS inequality
  
    \bigskip    
     
   \item[$\bullet$] death marks

  \bigskip

    \item[$\bullet$] test functions for the OSSS inequality

 \bigskip

   \item[$\bullet$] objective function

 \bigskip 

    \item[$\bullet$] the OSSS inequality under time-dependent, Aizenman-Grimmett 'bad' arm events

  \end{itemize}
} \\ \hline 
\end{tabular}

\bigskip 
\noindent \textit{Table 5}. A continuation of Table 4. 

\bigskip     

    \item[$\bullet$] \textit{Relation between the derivative of a nondecreasing event for dynamical elliptic percolation under the bootstrap and the covariance function, in comparison to Grimmett's classical differential formula for the derivative of crossing events (ie, of an increasing event) for the planar Random-Cluster model}. Lastly, given the covariance function, $\mathrm{Cov}_{\textbf{P}_t} {\tiny \big( \cdot , \cdot \big)}$, with respect to the bootstrap percolation probability measure $\textbf{P}_t {\tiny \big[ \cdot \big]}$ introduced in \textbf{Definition} \textit{17}, how would Grimmett's differential formula, as extensively manipulated in [11],

 {\small

\begin{align*}
    \frac{\mathrm{d}}{\mathrm{d} p } \phi_p {\tiny \big[ }\textit{Crossing event across a quad, as introduced in $\textbf{Definition}$ \textit{8}} {\tiny \big]}  = \frac{1}{p \big( 1 - p \big)} \end{align*}

 \begin{align*} \times \underset{e \in E ( \textbf{Z}^2 )}{\sum}    \mathrm{Cov}_p \bigg({\tiny   \omega_e  }      ,     \textit{Crossing event across a quad, as introduced in $\textbf{Definition}$ \textit{8}}    \bigg)    ,
\end{align*} 

}
 
\noindent with respect to the probability $p$ that an edge is open in a configuration under the covariance function $\mathrm{Cov}_p {\tiny \big( \cdot , \cdot \big)}$ of the planar Random-Cluster model relate to the time-dependnent covariance,

{\small

\begin{align*}
    \mathrm{Cov}^{\beta}_{\textbf{P}_t} {\tiny \big( \cdot , \cdot \big)} \equiv  \mathrm{Cov}_{t} {\tiny \big( \cdot , \cdot \big)}     ,
\end{align*} 

}

\noindent at inverse temperature $\beta$? We demonstrate that an up to constants estimate of the form,

{\small

\begin{align*}
    \frac{\mathrm{d} }{\mathrm{d} t } \bigg\{      \frac{\mathrm{d} }{\mathrm{d} \rho  } \textbf{P}_t {\tiny \big[}   \textit{Analogue of the crossing events for the planar Random-Cluster model}     {\tiny \big]}     \bigg\}    \end{align*}

    \begin{align*} \asymp  \underset{x \in V ( \textbf{Z}^2 ) }{\sum} \mathrm{Cov}_{t} \bigg( {\tiny                \sigma_{\tau} {\tiny \big( x \big)}      } \cdot \textbf{1} \bigg\{    \textit{the update rule for the bootstrap percolation model at inverse temp-}  \end{align*}

    \begin{align*}  \textit{erature $\beta$ of the Ising model updates a state with a '$-1$' label to a '$+1$' label}         \bigg\}                     \end{align*}

    \begin{align*}  ,            \textit{Analogue of the crossing events for the planar Random-Cluster model}             \bigg)     , 
\end{align*} 

}

\noindent can be used to further build upon observations established by Duminil-Copin and Manolescu in [11], where the crossing events of interest defined in the bootstrap percolation setting that are subject to the update rule $\lambda$ are introduced in \textbf{Definition} \textit{40}. Importantly, one should notice that besides the above covariance function for the bootstrap percolation model being dependent upon time, there are also completely different inputs provided to the function that are related to the statement of subcritical, near-critical, critical and supercritical phenomena provided in the results of \textit{3.3}; the first input to the time-dependent covariance function is a spin at the site $x$ of $\textbf{Z}^2$, as opposed to a random variable associated with an edge $e$ of an FK-Ising percolation configuration while the second input is an analogue of the crossing event across a quad adapted from those of the planar Random-Cluster model. Further rammifications of the above expression for the time-dependent covariance function are stated in $\textbf{Corollary}$ $\textit{3.3.1.1}$ for the derivative of increasing events across multiple scales. Related to the derivative of an increasing event we are interested in characterizing how the indicator $    \textbf{1} \big\{  \textit{the bootstrap update rule $\lambda$ reduces the number of   connected components for per-}$ $\textit{colation configurations in an event $A$}               \big\}$ behaves, as the update rule for dynamical elliptic percolation under the bootstrap alters configurations throughout time, unlike static percolation configurations for the planar Random-Cluster model that are fixed throughout all times (and hence are time-independent). Albeit the fact that this effect of the update rule on the macroscopic features of connected components is straightforward to state, it has significant rammifications for scaling and hyperscaling relations that have not yet been investigated in the literature, related to an open question raised by Alves, Amir, Baldasso and Teixeira in [1].

\end{itemize}

\section{Objects from Statistical Physics}

\subsection{Correlation lengths of other models in Statistical Physics}

\noindent A primary difference that will guide the forthcoming arguments for obtaining scaling and hyperscaling relations of the dynamical elliptic percolation model under the bootstrap is dependent upon the relationship between the correlation and characteristic lengths. In [11], Duminil-Copin and Manolescu make significant use of the fact that the correlation and characteristic lengths are of the same order. This observation is crucial for the scaling and hyperscaling relations, in addition to the corresponding exponents, near and at criticality; essentially, quantitative information about the mixing rate, susceptibility and several related objects at the correlation length can be immediately related to behavior of those objects at the characteristic length. The elliptic bootstrap percolation and Glauber dynamics of the Ising model, as opposed to the planar Random-Cluster model, exhibits different behaviors at these two length scales of interest. Before highlighting how the behavior of the mixing rate, covariance function, and pivotality behave at the characteristic and correlation lengths, we provide an overview of the correlation length for a more classical model of Statistical Physics, namely the Ising model under the influence of a random field. Under such assumptions one could encounter long range order, as examined in [22], or several other related aspects of percolaiton models, [21].

\bigskip

\noindent To this end we discuss the random-field Potts model (RFPM), behaves from a previous work of the author, [29].

\bigskip

\noindent \textbf{Definition} \textit{1} (\textit{q-state, Random-field Potts model Hamiltonian}). Introduce, for nearest-neighbors ${\tiny u , v \in V \big(} \textbf{Z}^2 {\tiny \big)}$, 

{\small \begin{align*}
 \mathcal{H}^{\mathrm{RFPM}, \mathrm{w} \backslash \mathrm{f} } {\tiny \big( s , \Lambda_N ,      q  , h   \big) \equiv }   \mathcal{H}^{\mathrm{w}  \backslash \mathrm{f}} {\tiny \big(   s , \Lambda_N ,      q  ,h  \big)   \equiv  } \text{ }     \beta  \cdot   \underset{i ,j \in \Lambda_N}{\underset{i \sim j}
{\sum}}  \big\{   \delta_{s_i , s_j}     \big\}    +  \beta 
 \cdot \underset{i \in \Lambda_N , j \notin \Lambda_N}{\underset{i \sim j }{\sum}}  \big\{ 
 \overset{q-1}{\underset{\alpha=0}{\sum}}   \epsilon h^{\alpha}_i \delta_{s_i,\alpha}   \big\}      \text{, } 
\end{align*} }

\noindent corresponding to the Hamiltonian of the model under the spin space $\big\{ {\tiny  0 , \cdots , q-1 } \big\}^{\Lambda_N} $ with wired, or free, boundary conditions, for inverse temperature ${\tiny \beta > 0}$, ${\tiny q, \epsilon >0}$, and Kronecker delta, with,

{\small \begin{align*}
      \big\{ {\tiny \delta_{s_i , s_j} \equiv 1 }  \big\}  \Longleftrightarrow \big\{ {\tiny s_i \equiv s_j }   \big\}  \text{, }  \end{align*}

      \begin{align*} \big\{ {\tiny \delta_{s_i,\alpha} \equiv 1 } \big\}  \Longleftrightarrow  \big\{ {\tiny \big\{ s_i \equiv \alpha \big\} \in \big\{ 0 , \cdots , q-1 \big\} }    \big\}       \text{, } 
\end{align*} } 

\noindent for the quenched field,

{\small \begin{align*}
h_i \delta_{s_i,\alpha}  \equiv \underset{\alpha \in \{ 0 , \cdots , q-1 \}}{\bigcup}       h^{\alpha}_i \delta_{s_i,\alpha}   \text{, }  
\end{align*} }

\noindent given by the collection,

{\small \begin{align*}
  h \equiv \underset{i \in \Lambda_N}{\bigcup} h_i \equiv  \underset{\alpha \in \{ 0 , \cdots , q-1 \}}{\underset{i \in \Lambda_N}{\bigcup}}  
h^{\alpha}_i    \equiv \big\{ {\tiny \forall  i \in \Lambda_N  , \exists  \text{ } {0 \leq \alpha \leq q-1} \text{ }  : \text{ }      h^{\alpha}_i \sim } \textbf{N} {\tiny \big(     0 , \epsilon^{-2} \big)  }     \big\}  \text{.  }
\end{align*} } 

\bigskip

\noindent \textbf{Definition} \textit{2} (\textit{Random-field Potts model probability measure, and expectation, from the Hamiltonian}). Introduce,

{\small \begin{align*}
    \textbf{P}^{\mathrm{w} \backslash \mathrm{f}}_{\beta, \Lambda_N, h} {\tiny \big[            s      \big]   \equiv}  \text{ } \textbf{P}^{\mathrm{w} \backslash \mathrm{f}}_{\Lambda_N} {\tiny \big[            s      \big] \equiv   } \text{ } \mathcal{Z}^{-1} \cdot \mathrm{exp} \big[ {\tiny - \beta \mathcal{H}^{\mathrm{w}  \backslash \mathrm{f}} \big( s  , \Lambda_N , q      , h    \big)  }   \big]       \text{, }  
\end{align*} }

\noindent corresponding to the probability measure of sampling the spin configuration $s$ from the random-field Potts model, at inverse temperature ${\tiny \beta >0}$, with partition function ${\tiny \mathcal{Z}} $ so that $ \textbf{P}_{\Lambda_N} {\tiny \big[ \cdot \big]}$ is a probability measure. From this base probability measure, we denote the expectation of RFPM with, 

{\small \begin{align*}
    < \cdot >^{\mathrm{w}}   \equiv   < \cdot >_{\textbf{P}^{\mathrm{w}}_{\beta , \Lambda_N , h }}    \text{, }  
\end{align*} } 

\noindent corresponding to the wired boundary condition expectation, and,

{\small \begin{align*}
    < \cdot >^{\mathrm{f}}   \equiv   < \cdot >_{\textbf{P}^{\mathrm{f}}_{\beta , \Lambda_N , h }}   \text{, }   
\end{align*} }

\noindent corresponding to the free boundary condition expectation.

\bigskip 

\noindent \textbf{Definition} \textit{3} (\textit{probability measure and expectation for the quenched field}). From the quantity ${\tiny h}$ introduced above with \textbf{Definition} \textit{1}, denote the probability measure, and expectation, with respect to ${\tiny h}$ with $\mathscr{P}$ and $\mathscr{E}$, respectively.

\bigskip

\noindent \textbf{Definition} \textit{4} (\textit{spontaneous magnetization of the random-field Potts model}). Introduce,

{\small \begin{align*}
 \mathscr{M}_{\beta , \Lambda_N , h} \equiv   \mathscr{M} \equiv \frac{1}{2}   \mathscr{E} {\tiny \big[  }  <     s^{\mathrm{w}}_{0}    >^{\mathrm{w}} - <   s^{\mathrm{f}}_0    >^{\mathrm{f}}      {\tiny   \big] }  \text{, }
\end{align*} }

\noindent corresponding to the RFPM spontaneous magnetization, for spins ${\tiny s_0}$ located at the origin.

\bigskip

\noindent \textbf{Definition} \textit{5} (\textit{correlation length}). Introduce, for some ${\tiny \mathscr{L} \in} \textbf{R}$,

{\small \begin{align*}
\mathscr{L} {\tiny \big(           \beta , N  , \mathcal{M} , h   \big) }  \equiv   \mathscr{L} \equiv     \underset{N > 0}{\mathrm{min}} \big\{ {\tiny \forall   N  , \exists \mathcal{M} \in \big( 0 ,1 \big) :   \mathscr{M}_{\beta , \Lambda_N , h}  \leq \mathcal{M}  }   \big\}      \text{, } 
\end{align*} }

\noindent corresponding to the RFPM \textit{correlation length}.

\subsection{Objects from the planar Random-Cluster model}

\noindent We provide an overview of the objects, and accompanying scaling and hyperscaling relations, for the planar Random-Cluster model obtained in [11]. 

\subsubsection{Configurations and their boundary conditions over finite volume}

\noindent We provide a brief overview of properties of the Random-Cluster and Ising models from [2]. Fix ${\tiny G \equiv \big( V , E \big)}$. Over the support of this graph, denote the random cluster measure as,

{\small \begin{align*}
  \phi^{\xi}_{p,q,G} {\tiny \big( \omega \big)}  = {\tiny \frac{p^{\mathrm{o}(\omega)} \big( 1 - p \big)^{\mathrm{c}(\omega)} q^{k ( \omega)}}{Z^{\xi} \big( p , q , G \big)}  }  \text{, } 
\end{align*}} 

\noindent in which the probability of sampling a \textit{random cluster configuration}, $\omega$, under $\phi$ with boundary conditions $\xi$ is dependent upon the product of the $p$, $1-p$, and the number of clusters $q$.  under boundary conditions $\xi$, where,

{\small \begin{align*}
 {\tiny p^{o \big( \omega \big)} \equiv } \text{ } \textit{the probability $p$ raised to the number of open edges of $\omega$}  , \end{align*}

 \begin{align*}  {\tiny 1 -   p^{c \big( \omega \big)} \equiv } \text{ } \textit{the probability $1-p$ raised to the number of closed edges of $\omega$}  , \end{align*}

 \begin{align*} {\tiny q^{k \big(\omega \big)} \equiv}  \text{ } \textit{the number of clusters contained within $\omega$} ,   
\end{align*} }

\noindent and normalizing constant ${\tiny Z^{\chi}_{\Lambda} \big( \omega \big)}$, the partition function, so that the probabilities distributed under the law ${\tiny \phi^{\xi}_{\Lambda} \big[ \cdot \big]}$ sum to ${\tiny 1}$. The boundary conditions, ${\tiny \xi \in \big\{0,1, 0/ 1 \big\}} $, are assigned to partitions of vertices on the boundary of some finite volume according to the following conventions,

{\small \[
\left\{\!\begin{array}{ll@{}>{{}}l}
  0 \equiv \textit{Boundary conditions for the Random-Cluster measure where edges of the boundary} \\ \textit{ of a finite volume of $\textbf{Z}^2$  are left open, ie unoccupied}  , \\ \\  1 \equiv \textit{Boundary conditions for the Random-Cluster measure where edges of the boundary } \\ \textit{of a finite  volume of $\textbf{Z}^2$ are left closed, ie occupied}   , \\ \\ 0 \backslash 1 \equiv \textit{Boundary conditions for the Random-Cluster measure where a partition of } \\ \textit{boundary of a finite volume of $\textbf{Z}^2$ are left closed, ie occupied}   , 
\end{array}\right.
\]}

\begin{figure}
\begin{align*}
\includegraphics[width=0.7\columnwidth]{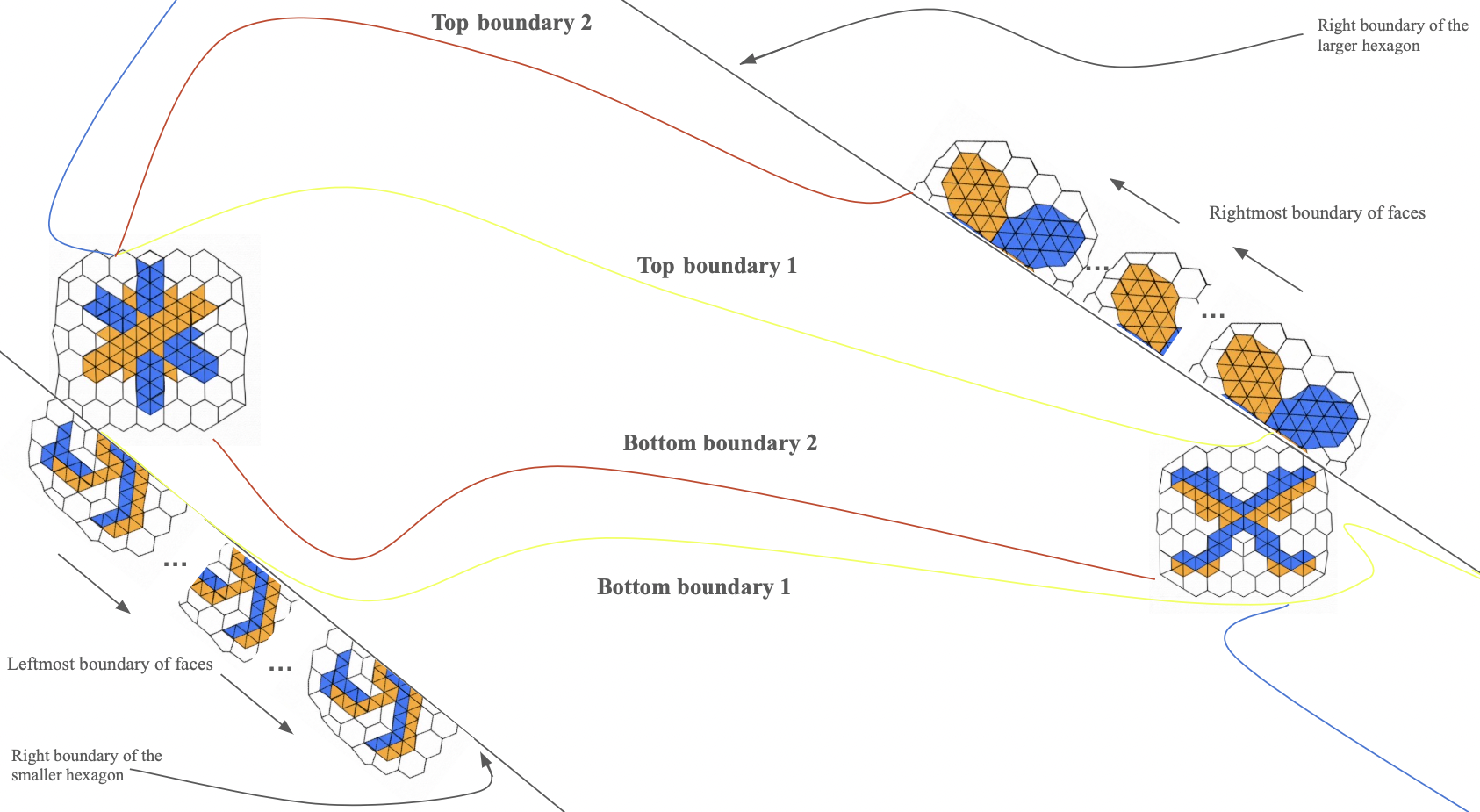}
\end{align*}
\caption{\textit{A depiction of domains along with top and bottom boundaries for crossing probabilities across domains of the Loop $\mathrm{O} \big(n \big)$ model.}}
\end{figure}

\noindent respectively denote the measures with free, wired and Dobrushin boundary conditions in which all vertices at the bottom of the strip are wired.

In the denominator of the probability measure above, the partition function $Z$ ensures that $\phi^{\xi}_{p,q,G} {\tiny \big[ \cdot \big]}$ is a probability measure. From the random cluster measure, there exists a bijection to Eulerian loop configurations, in which the probability measure, under such a transformation, instead takes the form,

{\small \begin{align*}
    \phi^{a,b}_{p,\sqrt{2},G} {\tiny \big[ \omega \big]    = } {\tiny \frac{\sqrt{2}^{|\mathrm{loops}|} x \cdot  \big( p \big)^{|\mathrm{open \text{ } bonds }|}}{\widetilde{Z}^{a,b} \big( p , G \big) }  }  \text{, } 
\end{align*} }

\noindent which can be obtained by Euler's formula, for the normalizing constant $\widetilde{Z}$, and for,

{\small \begin{align*}
  {\tiny x \big( p \big) \equiv}  {\tiny \frac{p}{\sqrt{2} \cdot  \big( 1 - p \big)}  }  \text{. } 
\end{align*} }

\noindent Aside from introducing the Random-Cluster model and its probability measure, the Ising model is another celebrated model of statistical mechanics, which can be defined first with the Hamiltonian,

{\small \begin{align*}
     {\tiny \mathcal{H} \big( \sigma , \Lambda \big) \equiv \mathcal{H} \big( \sigma \big) \equiv } \underset{i,j\in \Lambda}{\underset{i \sim j}{\sum}}  \big\{ {\tiny J_{ij} \cdot \sigma_i \sigma_j }  \big\} + \underset{i \in \partial \Lambda}{\sum}  \big\{  {\tiny h_i \cdot \sigma_i }  \big\}   \text{, }  
\end{align*} }

\noindent with the corresponding probability measure,

{\small \begin{align*}
  \textbf{P}^{\chi}_{G}  {\tiny \big[ \sigma \big] \equiv  }   {\tiny \frac{\mathrm{exp} \big[ - \beta \cdot \mathcal{H} \big( \sigma \big) \big] }{Z^{\chi} \big( \sigma , G \big) } }      \text{, }   
\end{align*}}

\noindent for boundary conditions $\chi$ at inverse temperature $\beta$, and partition function $Z$ so that the expression above is a probability measure. With respect to $\textbf{P}^{\chi}_{G} {\tiny \big[ \cdot \big]}$, there exists a relation between the probability measures of the Ising and Random-Cluster models, in which,

{\small \begin{align*}
  \textbf{E}^{\mathrm{free}}_G  \big[  {\tiny \sigma \big( 0 \big) \sigma \big( a \big)    } \big] = \phi^0_{p,2,G} {\tiny \big( 0 \longleftrightarrow a  \big)  }  \text{, }  
\end{align*} }

\noindent under free boundary conditions, in which the spin-spin correlations at the origin and point $a$ under the expectation of the Ising model are equivalent to the probability of a connectivity event, ${\tiny \big\{ 0 \longleftrightarrow a \big\}}$, between the points ${\tiny 0}$ and ${\tiny a}$, occurring under free boundary conditions in the Random-Cluster model.

\bigskip

\noindent The notion of duality has played a significant role in several models of statistical physics. For the Random-Cluster model, the self-dual point, ${\tiny p_{\mathrm{sd}} \big( q \big)}$, takes the form,

{\small \begin{align*}
    {\tiny p_{\mathrm{sd}} \big( q \big) \equiv  \frac{\sqrt{q}}{\sqrt{q}+1} }  \text{, } 
\end{align*} }

\noindent arises from the conditions,

{\small \begin{align*}
   {\tiny  p^{*} \big( p , q \big) \equiv \frac{\big( 1 - p \big) \cdot q}{\big( 1 - p \big) \cdot  q + p } } \text{, } 
\end{align*} }

\noindent and,

{\small \begin{align*}
 {\tiny   \frac{ p^{*} p }{\big(1 - p^{*} \big) \big( 1 - p \big) } = q  }   \text{, } 
\end{align*} }

\noindent being satisfied. As $q \longrightarrow q_c$, it is of interest to study the behavior of a sequence of self-dual points up to $q_c$, namely through,

{\small

\begin{align*}
  \big\{  {\tiny  p_{\mathrm{sd}} \big( q \big)}  \big\}_{q \leq q_c } \equiv  \bigg\{ {\tiny \frac{\sqrt{q}}{\sqrt{q}+1} } \bigg\}_{q \leq q_c}   . 
\end{align*}

}

\noindent Under the assumption that $q \equiv 2$ in the Random-Cluster model, the fermionic observable takes the form,

{\small \begin{align*}
 {\tiny  F \big( e \big) \equiv}  \phi^{a,b}_{p,G} \big[ {\tiny \mathrm{exp} \big( {i} \big/ {2} \cdot  W_{\gamma} \big( e , e_b \big) \big) \textbf{1}_{e \in \gamma} } \big] \text{, } 
\end{align*} } 

\noindent where the quantity ${\tiny W_{\gamma} \big( \cdot , \cdot \big)}$ in the exponential denotes the winding number of the path $\gamma$, namely the number of left and right turns of the exploration path, ie the total rotation of the path measured in radians between ${\tiny e}$ and ${\tiny e_b}$.

\bigskip

\noindent Observables of the form, and similar forms, above have many applications. In [6], it was shown that the correlation length diverges as ${\tiny p} \longrightarrow {\tiny p_c \big( q \big)}$ from above, which is given by the reciprocal of the infimum,

{\small \begin{align*}
{\tiny \xi \big( p \big)^{-1} \equiv  - } \underset{n > 0 }{\mathrm{inf}}   \bigg\{ {\tiny \frac{1}{n}} \cdot   {\tiny \mathrm{log} }    \text{ }      \phi^0_{\textbf{Z}^2,p,q} \big[ 0 \longleftrightarrow {\tiny \big( n , 0 \big) } \big]         \bigg\}      \longrightarrow 0  \text{, } 
\end{align*} }

\noindent and hence, for which,

{\small \begin{align*}
 {\tiny \xi \big( p \big) }   \longrightarrow  + \infty  \text{, }  
\end{align*} }

\noindent On the other hand, in the Ising model, an observable can be defined (akin to formulations of discrete holomorphicity that have been provided for similar observables in [1]), which shares connections with massive, and massless strong-holomorphicity (s-holomorphicity), [13], which is a function of the form,

{\small \begin{align*}
     {\tiny f \big( a, z \big) \equiv }  {\tiny \frac{1}{Z^{\chi}} } \cdot  \bigg\{ \underset{\gamma : a \longrightarrow z}{\sum} \big\{  \mathrm{exp} \big[   {\tiny - 2 \beta } \cdot \big|  \mathrm{edges} {\tiny \big( \gamma \big)  }      \big| - {\tiny {i} \big/ {2} } \cdot  {\tiny W_{\gamma} \big( a , z \big)   }    \big] \big\}  \bigg\}   \text{, } 
\end{align*} }

\noindent over a discrete domain ${\tiny \Omega}$, the union of faces of $\textbf{Z}^2$, for the midpoints of edges ${\tiny a}$ and ${\tiny z}$. In addition to the observables ${\tiny F \big( e \big)}$ and ${\tiny f \big( a , z \big)}$ introduced above, it continues to remain of interest to determine properties of observables for other models [6]. Next, we describe connections between a few properties that are satisfied by the Random-Cluster model, as well as several other models.

\subsubsection{Spatial Markov Property, Comparison between Boundary Conditions, and the Fortuin-Kestelyn-Ginibre lattice condition}

\noindent There are a variety of mixing properties for several models in Statistical Physics, which share similarities with the following properties of the Random-Cluster model. The probability measure for the Random-Cluster model, given the restriction of the number of clusters ${\tiny q}$ such that ${\tiny 1 \leq q \leq 4}$, satisfies the following collection of relations, [11],

{\small \[
\left\{\!\begin{array}{ll@{}>{{}}l} 
       \boxed{R1}:  \eta = 2 \xi_1   ,  \\    \\  \boxed{R2}:  \chi = {\tiny \frac{\xi_1}{2 - \xi_1 }  }  , 
  \\ \\  \boxed{R3}: \delta = \frac{2 - \xi_1}{\xi_1 }  ,      \end{array}\right.
\] }

{\small \[
\left\{\!\begin{array}{ll@{}>{{}}l}              \boxed{R4}:    \beta = \nu \xi_1      , \\ \\ \boxed{R5}:    \gamma = {\tiny \big( 2 - 2 \xi_1 \big)}  \nu      , \\ \\ \boxed{R6}:    2 - 2 \nu      , \\  \\ \boxed{R7}: \nu {\tiny \big( 2 - i \big)}  = 1  , \\ 
\end{array}\right.
\] }

\bigskip

\noindent It remains an area of great research interest as to whether the closed form expression for $\alpha$ can be obtained through assumptions relating to integrability, as mentioned in [11].

\subsection{Grimmett's monotone coupling and the the derivative of increasing events in the planar Random-Cluster model from the Duminil-Copin-Manolescu approach}

\noindent We reiterate several components previously provided in [11] pertaining to the planar Random-Cluster model and the corresponding set of scaling relations.

\bigskip

\noindent \textbf{Definition} \textit{6} (\textit{correlation length for the planar Random-Cluster model}, [11]). Fix ${\tiny 1 \leq q \leq 4}$ and ${\tiny p \in \big( 0 ,1 \big)}$. Introduce,

{\small
\begin{align*}
 {\tiny L_{\mathrm{RC}} \big( p \big) \equiv  L \big( p \big) =      {\mathrm{inf}}  }    \big\{    {\tiny p } :  \phi   \big[ \textit{Horizontal crossing across the scale ${\tiny R > 0}$}  \big] {\tiny \not\in   \big[ \delta , 1 - \delta \big]    }   \big\}            {\tiny \in \big[ 1 , + \infty \big]}   , 
\end{align*} }

\noindent corresponding to the correlation length.

\bigskip

\noindent \textbf{Definition} \textit{7} (\textit{characteristic length for the planar Random-Cluster model}, [11]). Fix ${\tiny 1 \leq q \leq 4}$ and ${\tiny p \in \big( 0 ,1 \big)}$. Introduce,

{\small \begin{align*}
{\tiny \xi_{\mathrm{RC}}  \big( p \big)^{-1} \equiv  - } \underset{n > 0 }{\mathrm{inf}}   \bigg\{ {\tiny \frac{1}{n}} \cdot   {\tiny \mathrm{log} }  \text{ }          \phi^0_{\textbf{Z}^2,p,q} \big[ 0 \longleftrightarrow {\tiny \big( n , 0 \big) }  \big]     \bigg\}   , 
\end{align*} } 

\noindent corresponding to the characteristic length.

\bigskip

\noindent \textbf{Definition} \textit{8} (\textit{boxes, ordinary quads and $\eta$-regular, quads from the separatedness assumption}). Introduce the box of side length ${\tiny R > 0} $ about the origin of ${\tiny 0 \in V \big( }\textbf{Z}^2 {\tiny\big)}$ with ${\tiny \Lambda_R \equiv \big[ - R , R \big]^2}$. Also, introduce the ordinary and ${\tiny\eta}$-regular quads with,

{\small

\begin{align*}
   \mathcal{Q}_{\mathrm{RC}, \textbf{Z}^2} \equiv \mathcal{Q}_{\mathrm{RC}} = \underset{\textit{quad} \text{ }  \cap F ( \textbf{Z}^2  ) \neq \emptyset }{\bigcup }  \big\{   \textit{quad}   :   \textit{distance between each neighboring point on the} \end{align*}
   
   \begin{align*} \textit{boundary of quad equals 1}     \big\} \subsetneq F {\tiny \big( } \textbf{Z}^2 {\tiny \big) }     ,  
\end{align*}

}

\noindent and with,

{\small

\begin{align*}
  \big( \eta -  \mathcal{Q}_{\mathrm{RC}, \textbf{Z}^2} \big) \equiv \big( \eta - \mathcal{Q}_{\mathrm{RC}} \big)  =\underset{\textit{quad} \text{ }  \cap F ( \textbf{Z}^2  ) \neq \emptyset }{\bigcup }  \big\{   \textit{quad}   :   \textit{distance between each neighboring} \end{align*}
   
   \begin{align*}   \textit{point on the boundary of quad equals $\eta$}      \big\}    \subsetneq F {\tiny \big( } \textbf{Z}^2 {\tiny \big) }      ,  
\end{align*}

} 

\noindent respectively.

\bigskip

\noindent \textbf{Theorem} (\textbf{Theorem} \textit{1.3}, [11]: \textit{the correlation and characteristic lengths for the planar Random-Cluster model are equivalent}). Fix ${\tiny 1 \leq q \leq 4}$. For ${\tiny p \in \big( 0 , 1 \big)}$,

\begin{align*}
  {\tiny L \big( p \big)   \asymp    \xi \big( p \big) } ,
\end{align*}

\noindent where the notation "$\asymp$" in '$ {\tiny L \big( p \big)   \asymp    \xi \big( p \big)} $' means that the ratio ${\tiny \frac{L \big( p \big)}{\xi \big( p \big)}}$ is bounded by a constant (ie, 'bounded ratio').

\bigskip

\noindent \textbf{Theorem} (\textbf{Theorem} \textit{1.4}, [11]: \textit{crossing probabilities for the planar Random-Cluster model below the characteristic length exhibit stability}). Under the same assumptions on ${\tiny q}$ as in the previous result above, there exists ${\tiny \epsilon > 0}$ such that for every ${\tiny \eta }$-regular discrete quad ${\tiny \big( \mathscr{D}, a, b , c , d \big)}$ at scale ${\tiny R \geq 1}$ and every ${\tiny p \in \big( 0 , 1 \big)}$,

{\small
\begin{align*}
    \big| \phi_p \big[ \mathscr{C} {\tiny \big( \mathscr{D} \big)}  \big] -    \phi_{p_c} \big[ \mathscr{C} {\tiny \big( \mathscr{D} \big)}  \big]  \big|  \preccurlyeq {\tiny \bigg(          {R} \big/ {L \big( p \big) }   \bigg)^{\epsilon} }  ,
\end{align*}}

\noindent where the notation "$\preccurlyeq$" in the above inequality denotes that the constant in the upper bound depends on $\eta$ only and not on ${\tiny \epsilon}$. Furthermore, given the same choice of ${\tiny p}$, ${\tiny p \in \big( 0 ,1 \big)}$ and every ${\tiny R \leq L \big( p \big)}$, the stability of the 1-arm event ${\tiny \pi_1 \big( \cdot \big)}$ stipulates,

{\small

\begin{align*}
{\tiny  \pi_1 \big( R \big)   \asymp   \pi_1 \big( p , R \big) }   , 
\end{align*}

}

\noindent ie, the fact that the one-arm probability up to a finite volume of length ${\tiny R}$ is bounded up to constants with the one-arm probability between finite volumes of length ${\tiny r}$ and ${\tiny R}$, where ${\tiny r< R}$.

\bigskip

\noindent \textbf{Definition} \textit{9} (\textit{the derivative of increasing events for the planar Random-Cluster model from the covariance structure}). Introduce,

{\small

\begin{align*}
    {\tiny \frac{\mathrm{d}}{\mathrm{d}p} \phi_p } \big[ {\tiny \mathscr{C} \big( \mathscr{D} \big)}  \big]  =      {\tiny \frac{1}{p ( 1 - p )} \cdot \underset{e \in E}{\sum} \mathrm{Cov}_p \big( \omega_e , \mathscr{C} \big( \mathscr{D} \big) \big) }        ,
\end{align*}

}

\noindent corresponding to the derivative of increasing events, ie of crossing probabilities across the quad ${\tiny \mathscr{D}}$, in the planar Random-Cluster model with respect to ${\tiny p}$ and ${\tiny \mathrm{Cov}_p \big( \cdot , \cdot \big)}$ denotes the covariance of the planar Random-Cluster model with respect to $\phi_p {\tiny \big[ \cdot \big]}$.

\bigskip

\noindent We introduce an alternative to the above equality for the derivative of an increasing event in terms of the covariance through the form indicated in \textit{2.2.2}. In particular, to provide up to constants estimates we make use of the thinned influence terms that are dependent upon time. Up to the characteristic length of the bootstrap percolation model one contribution to the up to constant estimate is dependent upon the ratio of thinned influence terms; at, and above, the correlation length of the bootstrap percolation model another contribution is dependent upon the multiplication of thinned influence terms.

\bigskip

\noindent \textbf{Definition} \textit{10} (\textit{the mixing rate over microscopic and macroscopic scales}, [11]). For ${\tiny 1 < q \leq 4}$, ${\tiny q \leq r < R}$, ${\tiny p \in \big( 0 ,1 \big)}$ and an edge ${\tiny e}$ that is incident to the origin, denote,

{\small

\begin{align*}
      {\tiny  \Delta_p \big( R \big) \equiv         \phi^1_{\Lambda_R,p} \big[ \omega_e  \big] - \phi^0_{\Lambda_R,p} \big[ \omega_e  \big]  , }\end{align*}

        \begin{align*} {\tiny \Delta_p \big( r,  R \big) \equiv   \phi^1_{\Lambda_R,p} \big[ \mathscr{C} \big( \Lambda_r \big)  \big] - \phi^0_{\Lambda_R,p} \big[ \mathscr{C} \big( \Lambda_r \big)  \big]        , } 
\end{align*}    

}

\noindent corresponding to the mixing rates of $\omega_e$ and of $\mathscr{C} {\tiny \big(} \Lambda_r {\tiny \big)}$, respectively.

\bigskip

\noindent \textbf{Corollary} (\textbf{Corollary} \textit{1.7}, [11]: \textit{up to constants estimates for the derivative of an increasing event supported over the square lattice}). Fix $1 <q \leq 4$ and $\eta >0$. At scale $R \leq L {\tiny \big(} p {\tiny \big)}$, for every $p \in {\tiny \big(} 0 , 1 {\tiny \big)}$ and $\eta$-regular quad,

{\small

\begin{align*}
     {\tiny   \frac{\mathrm{d}}{\mathrm{d}p} \phi_p } \big[ {\tiny \mathscr{C} \big( \mathscr{D}}  \big)  \big]     {\tiny \asymp       R^2 \Delta_p \big( R \big) + \underset{R \leq l \leq L ( p ) }{\sum} l \Delta_p \big( l \big) \Delta_p \big( R , l \big)    }        ,
\end{align*}

}

\noindent where,

{\small

\begin{align*}
     {\tiny \frac{\mathrm{d}}{\mathrm{d}p} \phi_p } \big[ {\tiny \mathscr{C} \big( \mathscr{D} \big)}   \big] { \bigg/ } \bigg\{ {\tiny  \big( R^2 \Delta_p \big( R \big) + \underset{R \leq l \leq L ( p ) }{\sum} l \Delta_p \big( l \big) \Delta_p \big( R , l \big) \big)     } \bigg\}      , 
\end{align*}

}

\noindent is bounded by a constant depending on $\eta$.

\bigskip

\noindent We introduce an alternative to the above up to constants statement for the covariance function of the bootstrap percolation setting in \textit{3.3.1}, specifically \boxed{\textbf{Proposition} \text{ } \textit{3.3.1.2}}. The inequalities corresponding to each of the three length scales of interest are dependent upon the differentiation of the covariance function with respect to a suitably defined threshold.

\bigskip 

\noindent \textbf{Theorem} (\textbf{Theorem} \textit{2.1}, [11]: \textit{crossing estimates below the characteristic length}). For ${\tiny \rho, \epsilon > 0}$, there exists ${\tiny c^{\prime} > 0}$ and ${\tiny c^{\prime\prime} = c^{\prime\prime} \big( \rho, \epsilon \big) > 0 }$ such that for every ${\tiny p}$, ever ${\tiny q \leq n \leq L \big( p \big)}$, every graph ${\tiny G \subsetneq }\textbf{Z}^2$ containing ${\tiny \big[ - \epsilon n , \big( \rho + \epsilon \big) n \big] \times \big[ - \epsilon n , \big( 1 + \epsilon \big) n \big]}$ and every boundary conditions ${\tiny \xi}$,

{\small

\begin{align*}
  {\tiny c^{\prime\prime} \leq \phi^{\xi}_{G,p} } \big[ {\tiny \mathscr{C} \big( \big[ 0 , \rho n \big] \times \big[ 0 , n \big] \big) }  \big] {\tiny \leq  1 - c^{\prime\prime} }  . \\ \\    \tag{RSW}  
\end{align*}

}

\noindent We introduce an alternative to the above RSW statement for the bootstrap percolation model in \textit{3.3.1}, specifically \boxed{\textbf{Theorem} \text{ } \textit{3.3.1.7}}.

\bigskip 

\noindent \textbf{Proposition} (\textbf{Proposition} \textit{2.2}, [11]: \textit{estimates on the one, and two, arm events in the planar Random-Cluster model}). Fix ${\tiny 1 \leq q \leq 4}$. There exists ${\tiny c > 0}$ such that, for ${\tiny p \in \big( 0 , 1 \big)}$ and ${\tiny 1 \leq r \leq R \leq L \big( p \big)}$,

{\small \begin{align*}
 {\tiny \pi_2 \big( p , r , R \big)  \succcurlyeq      \bigg( {r} \big/ {R} \bigg)^{1-c^{\prime\prime}} }  , \end{align*}

 \begin{align*} {\tiny \bigg( {r} \big/ {R} \bigg)^{\frac{1}{2} - c^{\prime\prime}}        \preccurlyeq       \pi_1 \big( p ,r , R \big)    \preccurlyeq     \bigg( {r} \big/ {R} \bigg)^{c^{\prime\prime}}  }  . \\ 
\end{align*} }

 \begin{figure}[H]
\begin{center}
\includegraphics[width=0.7\columnwidth]{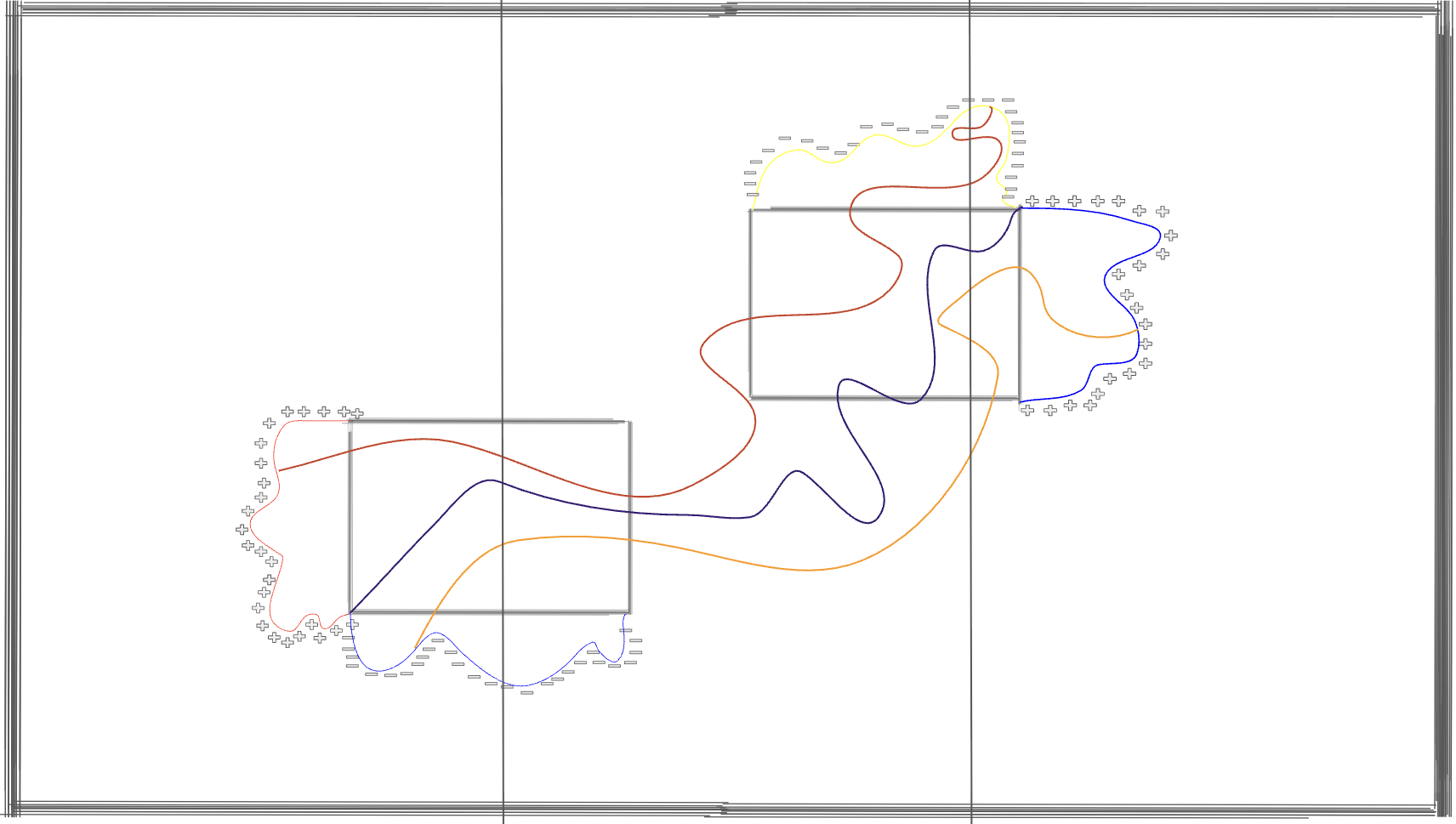}
\end{center}
\caption{\textit{A depiction of a bootstrap percolation configuration with three connected components between the primal and dual petals of two disjoint flower domains.}}
\end{figure}

\noindent \textbf{Definition} \textit{11} (\textbf{Definition} \textit{2.4}, [11]: \textit{decision trees and their stopping times}). Define a decision tree $\textbf{T}$ with the pair ${\tiny \big( e_1 , \big( \psi_t \big)_{2 \leq t \leq n} \big)}$ where ${\tiny e_1 \in E}$ and for each ${\tiny 2 \leq t \leq n}$ the function ${\tiny \psi_t}$ takes a pair ${\tiny \big( e_{[t-1]} , U_{[t-1]}\big)} \equiv \big( {\tiny \big( e_1 , \cdots , e_{t-1} \big) , \big( U_1 , \cdots , U_{t-1} \big)} \big)$ as an input and returns the element ${\tiny e_t \in E \backslash \big\{ e_1 , \cdots , e_{t-1} \big\}}$. Besides the construction of the decision tree define its stopping time as the random variable $\tau$ which takes values in $\big\{ {\tiny 1 , \cdots , n , + \infty} \big\}$ which is taken such that $\big\{ {\tiny \tau \leq t} \big\}$ is measurable in terms of ${\tiny \big( e_{[t]}, U_{[t]} \big)} \equiv \big( {\tiny \big( e_1 , \cdots , e_t \big) , \big( U_1 , \cdots , U_t \big)} \big)$.

\bigskip

\noindent \textbf{Definition} \textit{12} (\textbf{Definition} \textit{3.1}, [11]: \textit{inner and outer constructions of the flower domain}). An \textit{inner} domain, ie an inner flower domain, on $\Lambda_R $ is a simply connected finite domain $\mathscr{F}$ containing $\Lambda_R$, whose boundary is formed by a sequence of arcs ${\tiny \big( a_j a_{j+1} \big)_{j=1, \cdots , 2k}}$ (under the convention that ${\tiny a_{2k+1}=a_1}$) and each ${\tiny a_j}$ is on ${\tiny \partial \Lambda_R}$. An \textit{outer} domain, ie an outer flower domain, on ${\tiny \Lambda_R}$ is a simply connected finite domain with ${\tiny \Lambda^c_R \subset \mathscr{F}}$ and whose boundary is formed by a sequence of primal arcs ${\tiny \big( a_j a_{j+1} \big)_{j=1,\cdots,2k}}$ (under the convention that ${\tiny a_{2k+1}=a_1}$) and each ${\tiny a_j}$ is on ${\tiny \partial \Lambda_R}$.

\bigskip

\noindent \textbf{Definition} \textit{13} (\textbf{Definition} \textit{3.1}, [11]: \textit{petals of the inner and outer flower domains, $\eta$ separatedness and boundary conditions}). The petals of an inner domain are said to be primal (resp. dual) depending upon whether $j$ is even (resp. odd). In either case we identify $\mathscr{F}$ with the graph formed by the edges that are strictly contained within $\Lambda_R$, as well as the edges contained on the dual petals. From each such $\mathscr{F}$ we say that the petals of the domain are $\eta$-separated if the distance between distinct $a_i$ and $a_j$ is strictly larger than $\eta R$. Lastly, we denote the boundary conditions over each such $\mathscr{F}$ as the partition of vertices along the primal (resp. dual) petals that are either all left wired (resp. open) with probability $p$ (resp. $1-p$). Each such boundary condition along edges of dual (resp. primal) petals are not wired to any edges of the primal (resp. dual) petals.

\bigskip

\noindent \textbf{Proposition} (\textbf{Proposition} \textit{2.6}, [11]: \textit{stopping times and conditional probability measures}). Fix a finite subgraph ${\tiny G = \big( V, E \big)}$ of $\textbf{Z}^2$. Consider parameters ${\tiny p \neq p^{\prime}}$ such that ${\tiny 0 \leq p \leq p^{\prime} \leq 1}$, ${\tiny q \geq 1}$ and boundary conditions ${\tiny \xi \leq \xi^{\prime}}$ (two pairs of boundary conditions ${\tiny \xi}$ and ${\tiny \xi^{\prime}}$ are said to be ordered with ${\tiny \xi \leq \xi^{\prime}}$ if every edge that is closed in ${\tiny \xi}$ is also closed in ${\tiny \xi^{\prime}}$). Let $\textbf{T} {\tiny = \big( e_1 , \big( \psi_t \big)_{2 \leq t \leq n} \big)}$ be a decision tree and ${\tiny \big( U_e \big)_{e \in E}}$ be a set of iid uniform random variables under some probability measure $\textbf{P}_{\textbf{T}}$. Define the two configurations ${\tiny \omega, \omega^{\prime} \in \big\{ 0 , 1 \big\}^E}$ by the following inductive procedure: for every ${\tiny 0 \leq t \leq n}$,

{\small

\begin{align*}
      \omega_{e_{t+1}} =  \textbf{1} \big\{        U_{e_t}  \geq \phi^{\xi_t}_{G_t, p } \big[ e_t \text{ }  \textit{closed} \big]             \big\}                        , \\ \\          \omega^{\prime}_{e_{t+1}} =  \textbf{1} \big\{          U_{e_t}  \geq \phi^{\xi^{\prime}_t}_{G_t, p } \big[ e_t \text{ }  \textit{closed} \big]                      \big\}                          ,  
\end{align*}        

}

\noindent where $\xi_t$ and $\xi^{\prime}_t$ denote the boundary conditions induced by $\omega^{\xi}_{[t]} \equiv {\tiny \big(} \omega^{\xi}_1 , \cdots , \omega^{\xi}_t {\tiny \big)}$ and $\omega^{\xi^{\prime}}_{[t]} \equiv {\tiny \big(} \omega^{\xi^{\prime}}_1 , \cdots , \omega^{\xi^{\prime}}_t {\tiny \big)}$, respectively (for the time $t \equiv 0$ the boundary conditions are denoted with $\xi$ and $\xi^{\prime}$). Then, $\textbf{P}_{\textbf{T}}$-almost surely, for every stopping time $\tau$ of a decision tree $\textbf{T}$, one has that:

{\small \begin{itemize}
    \item[$\bullet$] $\omega_{[t]} \equiv {\tiny \big( \omega_1 , \cdots , \omega_t \big) } < \omega_{[t^{\prime}]} \equiv {\tiny \big( \omega_1 , \cdots , \omega_{t^{\prime}} \big) }$, 

\bigskip

        \item[$\bullet$] conditionally upon the tuple ${\tiny \big( \tau , \omega_{[\tau]}, \omega^{\prime}_{[\tau]} \big)} \equiv \big( {\tiny \tau , \big( \omega_1 , \cdots ,  \omega_t \big) , \big( \omega^{\prime}_1 , \cdots ,  \omega^{\prime}_t   \big)   } \big)$, $\omega$ and $\omega^{\prime}$ on $G_{\tau}$ have laws $\phi^{\xi_{\tau}}_{G_{\tau},p}$ and $\phi^{\xi^{\prime}_{\tau}}_{G_{\tau},p^{\prime}}$, respectively. 
\end{itemize} }

\noindent One can straightforwardly introduce an alternative formulation of the above properties to the bootstrap percolation setting. With respect to a modification to the OSSS inequality (formally introduced in \textbf{Definition} \textit{34}) and the thinning procedure associated to graphical representations of Glauber dynamics of the Ising model (formally introduced in \textbf{Definition} \textit{29}), given a stopping time that is taken sufficiently large a coupling exists with positive probability. The statement is provided in \textit{3.3.1}, specifically \boxed{\textbf{Proposition} \text{ } \textit{3.3.1.3}}.

\bigskip

\noindent \textbf{Definition} \textit{14} (\textbf{Definition} \textit{3.3}, [11]: \textit{double petal flower domains from single petal flower domains}). Fix $1 \leq r \leq R$. A domain that is said to be a \textit{double} petal flower domain between $\Lambda_r$ and $\Lambda_R$ consists of the following components:

{\small \begin{itemize}
    \item[$\bullet$] \textit{Outer part}. The outer part of the double petal flower domain, $\mathscr{F}_{\mathrm{out}}$, explored from $\Lambda_{(rR)^{{\tiny {1} \big/ {2}}}}$ to $\Lambda_R$ exists, is ${\tiny 1 \big/ {2}}$-well-separated and has four petals $\mathscr{P}^{\mathrm{out}}_1, \cdots, \mathscr{P}^{\mathrm{out}}_4$. 

\bigskip

        \item[$\bullet$] \textit{Inner part}. The inner part of the double petal flower domain, $\mathscr{F}_{\mathrm{in}}$, explored from $\Lambda_{(rR)^{{\tiny {1} \big/ {2}}}}$ to $\Lambda_r$ exists, is $ {\tiny {1} \big/ {2}}$-well-separated and has four petals $\mathscr{P}^{\mathrm{in}}_1, \cdots, \mathscr{P}^{\mathrm{in}}_4$. 

\bigskip

          \item[$\bullet$] \textit{Connectivity between primal petals}. The first petal of the inner flower domain, $\mathscr{P}^{\mathrm{in}}_1$ is connected to the first petal of the outer flower domain, $\mathscr{P}^{\mathrm{out}}_1$ and the third petal of the inner flower domain, $\mathscr{P}^{\mathrm{in}}_3$ is connected to the third petal of the outer flower domain, $\mathscr{P}^{\mathrm{out}}_3$ in $\omega \cap \mathscr{F}^{\mathrm{c}}_{\mathrm{in}} \cap \mathscr{F}^{\mathrm{c}}_{\mathrm{out}}$. 

\bigskip

        \item[$\bullet$] \textit{Connectivity between dual petals}. The second petal of the inner flower domain, $\mathscr{P}^{\mathrm{in}}_2$ is connected to the first petal of the outer flower domain, $\mathscr{P}^{\mathrm{out}}_2$ and the fourth petal of the inner flower domain, $\mathscr{P}^{\mathrm{in}}_4$ is connected to the third petal of the outer flower domain, $\mathscr{P}^{\mathrm{out}}_4$ in $\omega^{*} \cap \mathscr{F}^{\mathrm{c}}_{\mathrm{in}} \cap \mathscr{F}^{\mathrm{c}}_{\mathrm{out}}$.

\end{itemize} }

\noindent Crucially, several properties of single, or double, petal flowers domains in the bootstrap percolation setting are related to the probabilistic coupling of the dynamical elliptic percolation model under the bootstrap. Given the associated revealment algorithm formally stated in \textbf{Definition} \textit{43}, one is interested in determining whether monotonicity, encoding of boundary conditions and Markov type properties are related to petal connectivity events. Such properties underlying the probability measure of the bootstrap percolation model are stated at the end of \textit{3.2.3}.

\bigskip

\noindent \textbf{Definition} \textit{15} (\textbf{Definition} \textit{3.5}, [11]: \textit{boosting pairs of boundary conditions and the associated revealment process for the planar Random-Cluster model over $\textbf{Z}^2$}). Denote a pair of boundary conditions ${\tiny \big( \xi , \xi^{\prime} \big)}$ for the planar Random-Cluster model over a choice of some $\mathscr{F}$ as a \textit{boosting} pair if,

{\small \begin{itemize}
    \item[$\bullet$] \textit{Compatibility}. The boundary conditions $\xi$ and $\xi^{\prime}$ are \textit{compatible} with $\mathscr{F}$,

    \bigskip

    \item[$\bullet$] \textit{Domination between boundary conditions}. $\xi \leq \xi^{\prime}$,

    \bigskip

    \item[$\bullet$] \textit{Connectivity between petals under $\xi^{\prime}$ but not under $\xi$}. There exists two primal petals of $\mathscr{F}$ that are connected under $\xi^{\prime}$ but not under $\xi$.

\end{itemize}}

\noindent The revealment algorithm consists of the following steps:

{\small

\begin{itemize}
    \item[$\bullet$] \textit{(1)}. Initialization. Reveal the petals $\mathscr{P}_1$ and $\mathscr{P}_3$ inside the configuration $\omega \cap \Lambda^c_R$. At this first stage denote $\tau_0$ as the corresponding stopping time.

\bigskip

    \item[$\bullet$] \textit{(2)}. Steps $j+1$. Fix $j \geq 0$. Given the revealment of the primal petals $P_1$ and $P_3$ described above, for each $j$ the revealment algorithm is defined for times $T > \tau_j$, in which there exists a flower domain each each time $T$, given the choice of parameters in the revealment of $\omega^{\prime}_{[\tau_j]} \equiv {\tiny  \big( \omega^{\prime}_1 , \cdots , \omega^{\prime}_{\tau_j}  \big)}$:
        \begin{itemize}
              \item[$\bullet$] \textit{A strictly positive parameter $\rho$}. Set $\rho = 4^{k-j-1} \cdot  r$, 

\bigskip

             \item[$\bullet$] \textit{Primal petals of the flower domain}. Denote the primal petals of a flower domain with $P^{k,j}_1$ and $P^{k,j}_3$ situated along the boundary $\partial \Lambda_{4 \rho}$,

             \bigskip

             \item[$\bullet$] \textit{Dual petals of the flower domain}. Denote the dual petals of a flower domain with $P^{k,j}_2$ and $P^{k,j}_4$ situated along the boundary $\partial \Lambda_{4 \rho}$,

\bigskip

        \item[$\bullet$] \textit{Connectivity events across the flower domain}. An event (ie, a connectivity event) is determined by the connectivity between points on primal petals, ie to $p_1 \in P_1$ to the first primal petal or $p_3 \in P_3$ corresponding to the second primal petal through the events ${\tiny \big\{    p_1                       \longleftrightarrow  P_1  \big\}}$, or ${\tiny \big\{     p_3      \longleftrightarrow  P_3  \big\}}$, respectively,

        \bigskip

        \item[$\bullet$] \textit{Boundary conditions along the primal petals of the flower domain}. Denote an encoding of boundary conditions along the primal petals of the flower domain, through wiring along the edges of each $p_1 \in P_1$ and $p_3 \in P_3$,

        \bigskip

        \item[$\bullet$] \textit{The cardinality of vertices revealed at the stopping time $T$ of the revealment algorithm}. Denote the cardinality of the number of wired vertices at $T$, which has not yet occurred at $\tau_j$ is one.

        \end{itemize}

        \bigskip

        \item[$\bullet$] \textit{(3)}. Revealment at the time $\tau_j$. Reveal all interfaces over $\omega \cap \mathscr{F}_{\tau_j} \cap \Lambda^c_{2 \rho}$ from a wired vertex along $p_1$, or along $p_3$, of the primal petals. Straightforwardly this revealment can be achieved by determining any of the edges touching wired vertices from the boundary conditions encoded on the primal petals $P_1$ and $P_3$. Beyond the stopping time $\tau_j$, each cluster sharing a connected component with the wired boundary conditions from $P_1$ and $P_3$ would either intersect with the petals of the flower domain revealed at $\tau_j$ or would intersect the boundary of $\Lambda_{2 \rho}$. Denote $\tau_{{\tiny j+{1} \big/ {2}}} > \tau_j$ as the stopping time associated with the revealment of all such $\omega \cap \mathscr{F}_{\tau_j} \cap \Lambda^c_{2 \rho}$. If there exists stopping times $T$ for which $T$ occurs before $\tau_{{\tiny j+ {1} \big/ {2}}}$ set $\tau_{{\tiny j+ {1} \big/ {2}}} = + \infty$.

        \bigskip

        \item[$\bullet$] \textit{(4)}. Exploration of the clusters intersecting the primal petals of the flower domain. Over $\omega^{\prime} \cap \Lambda^c_{\rho}$, reveal the clusters intersecting $P_1$ and $P_3$. As in the previous case, if $T$ occurs before $\tau_j$ set $\tau_j = + \infty$.

 \bigskip

        \item[$\bullet$] \textit{(5)}. Revealment after step $k$. For $T$ such that $T > \tau_k$, ie the stopping time of the $k$ th step, reveal all remaining edges in lexicographical order.

\end{itemize}

}

\noindent In the bootstrap percolation setting wired boundary conditions (and their associated connected components) are not static and can occupy an entire finite volume with high probability if the time scale during under which bootstrap percolation configurations are sampled is taken large enough. We incorporate temporal cutoffs for quantitatively characterizing how the update rule is related to the stochastic geometry of the bootstrap percolation model, and also for Glauder dynamics of the Ising model. 

\bigskip 

\noindent \textbf{Proposition} (\textbf{Proposition} \textit{5.1}, [11]: \textit{up to constants upper and lower bounds for the derivative of an increasing event for the planar Random-Cluster model, as well as for the natural logarithm of the derivative}). Fix a separatedness parameter $\eta >0$ and ${\tiny \sigma \in \big\{ 0 , 1 \big\}^k}$. Denote the annulus crossing event ${\tiny A_{\sigma} \big( r, R \big)}$ as the crossing between alternating arms with pattern ${\tiny \sigma}$ between ${\tiny \Lambda_r}$ and ${\tiny \Lambda_R}$, in addition to ${\tiny \mathscr{C} \big( \mathscr{D} \big)}$ as the crossing event across the quad $\mathscr{D}$. Furthermore, for ${\tiny p \in \big( 0 , 1 \big)}$ and every ${\tiny \eta}$-regular quad ${\tiny \big( \mathscr{D} , a , b , c , d \big)}$ (ie, the quad $\mathscr{D}$ along with the four demarcated points ${\tiny a,b,c,d}$ along its boundary) at scale ${\tiny R \leq  L \big( p \big)}$,

{\small

\begin{align*}
   {\tiny R^2 \Delta_p \big( R \big)   + \underset{R \leq l \leq L ( p ) }{\sum} l \Delta_p \big( R , l \big) }    \preccurlyeq      {\tiny    \frac{\mathrm{d}}{\mathrm{d}  p} } \phi_p \big[ {\tiny \mathscr{C} \big( \mathscr{D} \big)      }   \big]          \preccurlyeq      {\tiny  \underset{1 \leq l \leq R}{\sum} l \Delta_p \big( l \big)                   + \underset{R \leq l \leq L ( p ) }{\sum} l \Delta_p \big( R , l \big)     }               , \\  \end{align*}

    \begin{align*}     {\tiny  R^2 \Delta_p \big( R \big)   + \underset{R \leq l \leq L ( p ) }{\sum} l \Delta_p \big( R , l \big)  }  \preccurlyeq         {\tiny \frac{\mathrm{d}}{\mathrm{d}  p} \mathrm{log} }  \phi_p \big[  {\tiny A_{\sigma} \big( r , R \big)    }    \big]          \preccurlyeq       {\tiny \underset{1 \leq l \leq R}{\sum} l \Delta_p \big( l \big)                   + \underset{R \leq l \leq L ( p ) }{\sum} l \Delta_p \big( R , l \big)        }            ,    
\end{align*}

}

\noindent where each of the constants appearing in "$ \preccurlyeq  $" from the derivative ${\tiny \frac{\mathrm{d}}{\mathrm{d}q} \phi_p } \big[ {\tiny \mathscr{C} \big( \mathscr{D} \big) } \big] $ depends on ${\tiny \eta}$ and each of the constants appearing in "$ \preccurlyeq  $" from the derivative ${\tiny \frac{\mathrm{d}}{\mathrm{d}q} \mathrm{log}  \phi_p} \big[ {\tiny \mathscr{C} \big( \mathscr{D} \big) } \big] $ depends on ${\tiny \sigma}$.

\bigskip

\noindent Counterpart up to constants estimates for the covariance function in the bootstrap percolation setting are provided in \textit{3.3.1} and \textit{3.3.2}, respectively, with \boxed{\textbf{Corollary} \text{ } \textit{3.3.1.1}}, \boxed{\textbf{Proposition} \text{ } \textit{3.3.1.1}}, \boxed{\textbf{Proposition} \text{ } \textit{3.3.1.2}}, and \boxed{\textbf{Corollary} \text{ } \textit{3.3.2.6}}, \boxed{\textbf{Proposition} \text{ } \textit{3.3.2.1}}, \boxed{\textbf{Proposition} \text{ } \textit{3.3.2.2}}.

\bigskip

\noindent \textbf{Proposition} (\textbf{Proposition} \textit{5.6}, [11]: \textit{up to constants estimate for the natural logarithm of the covariance function for the planar Random-Cluster model}). For every ${\tiny p}$ and two edges ${\tiny e}$ and ${\tiny f}$ at distance ${\tiny R \leq L \big( p \big)}$ of each other,

{\small

\begin{align*}
  \big| {\tiny \frac{\mathrm{d}}{\mathrm{d} p }  \mathrm{log} \mathrm{Cov}}  \big( {\tiny \omega_e , \omega_f}  \big)        \big|  \preccurlyeq     {\tiny \underset{1 \leq l \leq R}{\sum} l \Delta_p  \big( l \big) + \underset{R \leq l \leq L ( p ) }{\sum} l \Delta_p \big(l \big) \Delta_p \big( R , l \big)     }    , 
\end{align*}

} 
\noindent corresponding to the up to constants estimate for the natural logarithm of the covariance.

 \bigskip

 \noindent Counterpart up to constants estimates for the relationships between the derivative of a nondecreasing event and differential inequalities defined up to the critical point $\rho_c {\tiny \big( t \big)}$ (the critical point corresponding to the dynamical elliptic percolation model under the bootstrap provided in \textbf{Definition} \textit{24}, which is related to a temporal threshold associated with Glauber dynamics provided in \textbf{Definition} \textit{16}, \textit{17}) are related to the statement of \boxed{\textbf{Proposition} \text{ } \textit{3.3.1.2}} in \textit{3.3.1}.

\subsection{Previous crossing probability results and RSW theory}

\noindent \textbf{Theorem} (\textbf{Theorem} $\textit{1.1}$, [17]: \textit{delocalization phase of the height function with a tight logarithmic bound on the balanced expectation}): For ${\tiny c \in \big[1,2 \big]}$, and the balanced probability measure,

{\small \begin{align*}
         \textbf{P}^{Bal}_{\textbf{T}_N} {\tiny \big[  \cdot \big]}  = \textbf{P}^{\mathrm{B}} \big[  \cdot  | \text{ }  \omega \in \Omega^{\mathrm{Bal}} \big]         \text{ , } 
    \end{align*}}

\noindent where the sample space ${\tiny \Omega^{\mathrm{Bal}}}$ denotes the configurations of the 6-vertex model with the same number of up and down arrows, with the corresponding expectation,

{\small

\begin{align*}
  \textbf{E}^{Bal} {\tiny \big[  \cdot   \big]  } \equiv     \textbf{E}^{\mathrm{B}} {\tiny \big[  \cdot   \big]  } \equiv   \textbf{E} \big[  \cdot  | \text{ }  \omega \in \Omega^{\mathrm{Bal}} \big]            , 
\end{align*}

}

\noindent satisfying,

{\small  \begin{align*}
      \textbf{E}^{\mathrm{B}} \big[   {\tiny \big(h \big(x \big) - h \big(y \big) \big)^2  }    \big]  = \mathrm{Var}^{\mathrm{B}} \big[   {\tiny  h\big(x\big) - h \big(y\big)}   \big] \text{, } 
    \end{align*} }

\noindent given the balance variance $\mathrm{Var}^{\mathrm{B}} {\tiny \big[ \cdot \big]}$ of the 6-vertex model there exits constants ${\tiny c,C > 0}$ such that the following expectation of balanced six-vertex configurations satisfies,
    
   {\small \begin{align*}
    c \cdot  \mathrm{log} \big( {\tiny d \big(x,y  \big) } \big)   \leq  \textbf{E}^{\mathrm{B}} \big[  {\tiny \big(h \big(x \big) - h\big( y \big) \big)^2   }   \big]  \leq  C \cdot   \mathrm{log}\big( {\tiny d \big(x,y \big) }  \big) \text{, } 
    \end{align*} }

    \noindent where $N$ is even, ${\tiny x,y \in  F \big( }\textbf{T}_N {\tiny \big)}$, and ${\tiny d \big(x,y \big) \geq 2}$, for the graph distance $d$ of the dual $\textbf{T}^{*}_N$ of $\textbf{T}_N$.

    \bigskip
    
    \noindent \textbf{Theorem} (\textbf{Theorem} $\textit{1.2}$, [17]: \textit{localiztion phase of the height function}): For $c >2$, there exists some ${\tiny C \in \big(0,\infty \big)}$ such that the six-vertex height function under the balanced expectation satisfies,
    
    {\small \begin{align*}
         \textbf{E}^{\mathrm{B}}\big[    {\tiny \big(h \big(x \big) - h \big(y \big) \big)^2 }  \big]     \leq C \text{, } 
    \end{align*} }

    \noindent for ${\tiny N}$ even and, ${\tiny x,y \in F \big(}\textbf{T}_N {\tiny\big)} $.

\bigskip

\noindent Next we provide an overview of the relation between the phase diagram and covariance structure of the Ashkin-Teller model.

\bigskip

\noindent \textbf{Proposition} (\textbf{Proposition} \textit{5.6}, [2]: \textit{an infinite connected component under wired boundary conditions of the Ashkin-Teller model exists with strictly positive probability}). Let $0 < J < U$ which satisfy ${\tiny \mathrm{sinh} \big[ 2 J \big]  = \mathrm{exp} \big[ - 2 U \big]}$. Then,

{\small

\begin{align*}
  \mathrm{ATRC}^{1,1}_{J,U} {\tiny \big[} 0 \overset{\omega^{*}_{\tau}}{\longleftrightarrow} + \infty  {\tiny \big]}  > 0   ,  
\end{align*}

}

\noindent where $\big\{ \cdot \overset{\omega^{*}_{\tau}}{\longleftrightarrow } \cdot \big\}  $ denotes a connectivity event occurring in $\omega^{*}_{\tau}$.

\bigskip

\noindent \textbf{Lemma} (\textbf{Lemma} \textit{A.1}, [2]: \textit{a differential inequality for the derivative of the Random-Cluster representation for the Ashkin-Teller model when $0 < J < U$}). Let ${\tiny 0 < J < U}$ and ${\tiny \epsilon >0}$. Then there exists a constant ${\tiny c^{\prime} \equiv c^{\prime} \big( \epsilon , J , U \big) >0}$ such that, for any finite subgraph ${\tiny \Omega}$, any increasing event ${\tiny \mathscr{A}}$ and any ${\tiny \beta_0 \in \big[ \epsilon , \epsilon^{-1} \big]}$,

{\small

\begin{align*}
 \bigg\{  \frac{\mathrm{d}}{\mathrm{d} \beta} \big\{ \mathrm{ATRC}^{1,1}_{\beta} {\tiny \big[ }  \mathscr{A} {\tiny \big] } \big\}  \bigg\}  \bigg|_{\beta = \beta_0} \geq   c^{\prime} \cdot  \underset{e \in E}{\sum} \big\{   {\tiny \mathrm{COV} \big(}     \textbf{1}_{\mathscr{A}}    {\tiny,  w_{\tau} \big( e \big)      \big)  }  +   {\tiny \mathrm{COV} \big( }  \textbf{1}_{\mathscr{A}}    ,  {\tiny w_{\tau \tau^{\prime}} \big( e \big)     \big) }      \big\}             , 
\end{align*}

}

\noindent where $\mathrm{COV} {\tiny \big( \cdot , \cdot \big)}$ denotes the covariance function with respect to the probability measure for the Random-Cluster representation of the Ashkin-Teller model.

\bigskip

\noindent It is important to distinguish how the above differential inequality which relates to the derivative of an increasing event for the ATRC probability measure and covariance function is related to the choice of $J,U$.

\bigskip

\noindent \textbf{Lemma} (\textbf{Lemma} \textit{A.3}, [2]: \textit{the differential inequality for the derivative of an increasing event when $J \geq U$}). Let ${\tiny J \geq U \geq 0}$ and ${\tiny \epsilon > 0}$. Then there exists ${\tiny c^{\prime} \equiv c^{\prime} \big( J , U , \epsilon \big) > 0}$ such that, for any finite subgraph ${\tiny \Omega}$, an increasing event ${\tiny \mathscr{A}}$ and any ${\tiny \beta_0 \in  \big[ \epsilon , \epsilon^{-1} \big]}$,

{\small

\begin{align*}
 \bigg\{  \frac{\mathrm{d}}{\mathrm{d} \beta} \big\{ \mathrm{ATRC}^{1,1}_{\beta} {\tiny \big[}  \mathscr{A} {\tiny \big] } \big\} \bigg\}  \bigg|_{\beta = \beta_0} \geq   c^{\prime} \cdot  \underset{e \in E}{\sum} \big\{ {\tiny  \mathrm{COV} \big(    }\textbf{1}_{\mathscr{A}}    {\tiny ,  w_{\tau} \big( e \big)      \big) }  +   {\tiny\mathrm{COV} \big(  } \textbf{1}_{\mathscr{A}}    , {\tiny  w_{\tau } \big( e \big)     \big)  }     \big\}             ,  
\end{align*}

}

\noindent where ${\tiny \mathrm{COV} \big( \cdot , \cdot \big)}$ denotes the covariance function with respect to the probability measure for the Random-Cluster representation of the Ashkin-Teller model.

\subsection{Glauber dynamics for the Ising model and dynamical elliptic percolation under the bootstrap}

\noindent Before concluding the section with an overview of the organization of this paper we describe the results from [1] on Glauber dynamics of the Ising model and dynamical elliptic percolation.

\bigskip

\noindent \textbf{Definition} \textit{16} (\textit{Glauber dynamics for the Ising model}). To formally define Glauber dynamics of the Ising model denote,

{\small \[
\left\{\!\begin{array}{ll@{}>{{}}l}
 \mathcal{P}^X \equiv \underset{x \in V ( \textbf{Z}^2)}{\bigcup} \mathcal{P}^x = \big\{ {\tiny T^x_0 , T^x_1 , \cdots }  \big\} \sim \mathrm{Poiss} {\tiny \big( 1 \big) }  , \\ \\ \delta_X \equiv \underset{x \in V ( \textbf{Z}^2 )}{\bigcup} \delta_{x} \subset \delta_{\{ \pm 1\}^{V(\textbf{Z}^2)}}, \\ \\    R^X_i \equiv  \underset{x \in V ( \textbf{Z}^2 )}{\bigcup} R^x_i =  \underset{x \in V ( \textbf{Z}^2 )}{\bigcup} \big\{ R_0 , R_1 , \cdots \big\}^x   \sim      \mathrm{Poiss} {\tiny \big( 1 \big) }  ,          \\   \\ {\tiny \varphi : T } \longrightarrow {\tiny V \big( } \textbf{Z}^2 {\tiny \big)  :   T^X_I  \mapsto  v^X_I       }  , 
\end{array}\right.
\]} 

\bigskip 

\noindent corresponding to Poisson distributed clock ticks with rate $1$, Dirac delta masses over all vertices of the plane, the collection of time marks $T$ which are independent to $\mathcal{P}^x$ for each $x$ (ie, for the covariance function of Poisson distributed random variables $\mathrm{Cov} {\tiny \big\{ \mathcal{P}^X , R^X_i \big\} } = 0$) and the assignment of vertices ${\tiny \varphi}$ belonging to paths over the plane for the superset,

    {\small
    
    \begin{align*}
     {\tiny I \big( \mathscr{A}  \big)}  \equiv \underset{i \in \textbf{N} \cup \{ 0 \}}{\bigcup} \big\{ i , x \neq i  :   i \text{ } \textit{is } \rho-\textit{pivotal}           \big\}    , 
    \end{align*}
    
    }

\noindent of thinning variables. To exhibit how the thinning variables are used to homogenize the influence term of a modified OSSS inequality, introduce the stochastic process corresponding to Glauber dynamics of the Ising model, consisting of the following setup:

\begin{itemize}

\item[$\bullet$] \textit{Initialization of the opinions from spins over sites of the plane}. Denote the opinions of a vertex over the plane before initializing $\sigma_0 {\tiny \big( x \big)}$ as the value of the spin in ${\tiny \big\{ \pm 1 \big\}}$. To initialize the set of opinions over the plane set all spins to be ${\tiny -1}$.

\bigskip

\item[$\bullet$] \textit{Determination of the spin at time zero from a uniformly distributed random variable}. Fix a uniformly distributed random variable over ${\tiny \big[ 0 , 1 \big]}$ corresponding to the site $x$ of the plane with $U^x$. For some $\rho > 0$ one obtains the spin at time zero located at the origin of the plane, ${\tiny \sigma_{\rho,0} \big( x \big)}$, from $\textbf{1} {\tiny \big\{ }     U^x <  \rho      {\tiny \big\} } - \textbf{1} {\tiny \big\{ }  U^x \geq  \rho {\tiny \big\} }$. Clearly ${\tiny \sigma_{\rho,0} \big( x \big) \sim } \mathrm{Ber} {\tiny \big( \rho \big)}$.

\bigskip

    \item[$\bullet$] \textit{Initialization of the random environment through a spin defined at time zero}. Denote ${\tiny \sigma_0 \big( x\big)}$ as the spin at time $t \equiv 0$ for some ${\tiny x \in V \big( } \textbf{Z}^2 {\tiny \big)}$.

\bigskip

\item[$\bullet$] \textit{Spreading of the initial spin of the random environment at time zero over the neighboring $\pm 1$ vertices of $\textbf{Z}^2$ for times after $0$}. Denote the spins at ${\tiny \pm 1 \in V \big( } \textbf{Z}^2 {\tiny \big)}$ through the equality ${\tiny \sigma_0 \big( x \big) \equiv  \rho \cdot \delta_1 + \big( 1 - \rho \big) \cdot  \delta_{-1} }$ for the Dirac masses ${\tiny \delta_{\pm 1}}$ at $\pm 1$, respectively.

\bigskip

    \item[$\bullet$] \textit{Evolution of the spin over the random environment for strictly positive times conditionally upon the distribution of ${\tiny \sigma_0 \big( x \big)}$ at time zero}. Denote the series of spins $\big\{ {\tiny \sigma_t \big( x \big)  } \big\}_{t}$ for the random environment for $t>0$ as the random environment obtained by making use of the initialization and update rules (corresponding to the functions ${\tiny S_{\beta}}$ and ${\tiny g_{\beta}}$, respectively) provided in $\textbf{Definition}$ $\textit{16}$ and $\textbf{Definition}$ $\textit{17}$ below.

    \bigskip

    \item[$\bullet$] \textit{Quantification of the percolation probability}. Given configurations distributed according to the Ising model that are obtained from choice of functions ${\tiny S_{\beta}}$ and ${\tiny g_{\beta}}$ described above the percolation probability, corresponding to the time-dependent threshold,

{\small

\begin{align*}
  {\tiny \rho_c \big( \tau \big) \equiv {\mathrm{inf}} } \big\{ {\tiny \rho \in \big[ 0 , 1 \big] :} \textbf{P}_{\rho} {\tiny \big[ 0 \overset{+}{\longleftrightarrow} + \infty \big]  > 0}  \big\}  ,  
\end{align*}

}

    \noindent formally introduced in \textbf{Definition} \textit{14} below is related to the coexistence of countably many $+$ spins over $\textbf{Z}^2$.

    \bigskip

    \item[$\bullet$] \textit{The thinning procedure and its associated homogenization of the influence}. The thinning procedure is used to obtain a stochastic process from Glauber dynamics of the Ising model (ie, a Poisson Point process from the Poisson Point process for Glauber dynamics), through enforcing that countably many times,

{\small

\begin{align*}
\big\{   {\tiny  T_i  \in \big[ 0 , + \infty \big)      :   \big( x , T_i , R_i \big) \in \mathrm{supp} \big\{ \mu \big\}        }  \big\}   , 
\end{align*}

}

    \noindent are set to zero. This requirement is formally encoded through the definitions of the stochastic processes $\mu$ and $\mu^{\prime}$ provided in \textbf{Definition} \textit{28} and \textbf{Definition} \textit{29}, respectively. Intuitively speaking, the fact that the two Poisson Point processes, $\mu$ and $\mu^{\prime}$, are related from the fact that the thinning procedure can be decomposed into a summation over an initial site $i$ at which the thinning procedure is first applied, followed by the remaining vertices over the lattice through the summation over ${\tiny x \in } \textbf{Z}^2$. The above choice of $i$ and $x$ are stated in the modified OSSS inequality provided in \textbf{Definition} \textit{34} conditionally upon the existence of $\mu^{\prime}$. Finally, for an event $\mathscr{A}$ that is measurable with respect to $\big\{ \sigma_{\rho,t} {\tiny \big(} x {\tiny \big)} \big\}_{t \in \textbf{R}}$, observe that the $i$ associated with the thinning procedure belong to the above superset ${\tiny I}$ of the so called \textit{thinning} variables from the notion of $\rho$-pivotality formally introduced after \textbf{Definition} \textit{27}.

\end{itemize}

\noindent \textbf{Properties of $\textbf{P}_{\rho} {\tiny \big[ \cdot \big]}$}. The above definition for introducing Glauber dynamics of the Ising model, similar to a few properties of the planar Random-Cluster model, satisfies the following properties:

\begin{itemize}
    \item[$\bullet$] (i): \textit{Positive association through the Fortuin-Kestelyn-Ginibre lattice condition (ie, the FKG inequality)}. Fix . Fix two increasing events $A,B$. One has,

    {\small

    \begin{align*}
      \textbf{P}^{\xi}_{\rho} {\tiny \big[ A \cap B \big]}  \geq    \textbf{P}^{\xi}_{\rho} {\tiny \big[ A \big] } \textbf{P}^{\xi}_{\rho} {\tiny  \big[ B \big]}  , \\ \tag{FKG} \\ 
    \end{align*}
    
    }

    \noindent namely that the positive association inequality, Fortuin-Kestelyn-Ginibre (FKG) inequality holds, for $\xi  \in {\tiny \big\{ 0 , 1 , 0 \big/ 1 \big\}} \equiv {\tiny \big\{ + , - ,} \textit{Mixed} {\tiny\big\}}$. 

    \bigskip 

\item[$\bullet$] (ii): \textit{Comparison between boundary conditions at a fixed density $\rho>0$}. One has the following stochastic domination between boundary conditions of Glauber dynamics of the Ising model that are all under boundary conditions in which all of the spins are $+$, in comparison to the boundary conditions in which all of the spins are $-$,

    {\small

    \begin{align*}
     \textbf{P}^+_{\rho} {\tiny \big[ A \big]}  \geq \textbf{P}^-_{\rho} {\tiny \big[ A \big]} , \\ \tag{$\rho$-CBC}  \\  
    \end{align*}
    
    }

    \noindent for the same increasing event $A$ introduced in the previous item above.

    \bigskip 

\item[$\bullet$] (iii): \textit{Monotonicity with respect to the density}. Under the same choice of objects introduced for the two previous items above, for the densities $\rho_1 > \rho_0$,

    {\small

    \begin{align*}
    \textbf{P}^{\xi}_{\rho_1} {\tiny \big[ A \big]}  \geq \textbf{P}^{\xi}_{\rho_0} {\tiny \big[ A \big]} .  \\  \tag{$\rho$-MON}  \\  
    \end{align*}
    
    }
    
\end{itemize}

\noindent \textbf{Remark} \textit{2.5.1}. In comparison to arguments for the planar Random-Cluster model, [11], Duminil-Copin and Manolescu make use of the Spatial Markov Property, abbreviated (SMP) for short, in order to conclude that a wide variety of convenient properties of the exploration process hold. As demonstrated through the properties above for Glauber dynamics of the Ising model, no such analogous property holds. As a result, similar to previous work of the author, [33], in which crossing probabilities for the planar Ashkin-Teller and its random-cluster representation were obtained in the absence of (SMP) the forthcoming arguments for Glauber dynamics of the Ising model and dynamical elliptic percolation under the bootstrap are independent of any Markov property. For the convenience of the reader, we reiterate the points of the Duminil-Copin-Manolescu framework that make use of (SMP) in \textit{3.1}.

\bigskip

\noindent As another stochastic process over the plane which is of interest, we define the dynamical elliptic percolation under the bootstrap. In comparison to the previous stochastic process above the elliptic bootstrap percolation process imposes the constraint that whenever the opinion of a vertex over the plane is set to $+1$ the opinion cannot be flipped to $-1$ through the action of the update function ${\tiny S_{\beta}} {\tiny \big( \cdot , \cdot , \cdot , \cdot \big)}$.

\bigskip

\noindent \textbf{Definition} \textit{17} (\textit{dynamical elliptic percolation under the bootstrap}, [1]). The stochastic process corresponding to dynamical elliptic percolation under the bootstrap consists of the following setup:

\begin{itemize}
    \item[$\bullet$] \textit{Initialization of the opinions from spins over sites of the plane}. Denote the opinions of a vertex over the plane before initializing $\sigma_0 {\tiny \big( x \big)}$ as the value of the spin in ${\tiny \big\{ \pm 1 \big\}}$. To initialize the set of opinions over the plane set all spins to be ${\tiny -1}$.

    \bigskip

      \item[$\bullet$] \textit{Choice of the rate function over the plane}. Denote the rate function, ${\tiny \lambda}$, where,

      {\small
      
      \begin{align*}
          {\tiny  \lambda :   \big\{ \pm 1 \big\}^{B ( 0 , 1)} }\longrightarrow \textbf{R}_{+}    , 
      \end{align*}

      }

      \noindent for the unit ball over the plane, ${\tiny B \big( 0 , 1 \big)}$ of unit radius centered about the origin ${\tiny 0}$.

      \bigskip

        \item[$\bullet$] \textit{Rotational invariance and monotonicity of the rate function}. The previously defined rate function in the item above is said to be rotationally invariant (ie, that the update rule given an angle of rotation in the plane is equal to the update function absent of the rotation) and monotone.  

        \bigskip

 \item[$\bullet$] \textit{Explicit definition of the image of the rate function}. The image ${\tiny \lambda \big( \tau_x \big( \sigma_t \big)    \big) }$ of the translation ${\tiny  \tau_x \big( \sigma_t \big) = \sigma_t - x }$ of the opinion of a spin $\sigma_t$ at time $t$ takes the form,

{\small \[
     {\tiny \lambda \big( \tau_x \big( \sigma_t \big)    \big) }   \equiv \left\{\!\begin{array}{ll@{}>{{}}l}
      \big\{ {\tiny \lambda \big( \tau_x \big( \sigma_t \big)    \big) = \lambda \big( \sigma_t - x    \big) = +  1   } \big\} \Longleftrightarrow   \big\{  {\tiny \sigma_t \equiv -1  }      \big\}   , \\ \\     \big\{ {\tiny \lambda \big( \tau_x \big( \sigma_t \big)    \big) = \lambda \big( \sigma_t - x    \big) = + 1   } \big\} \Longleftrightarrow   \big\{  {\tiny \sigma_t \equiv  + 1   }      \big\}       .  
\end{array}\right.
\]}

\bigskip 

 \item[$\bullet$] \textit{Time evolution through the choice of an infinitesimal generator}. Fix a local function ${\tiny f \equiv f \big( \sigma \big) : \big\{ \pm 1 \big\}}^{\textbf{Z}^2} \longrightarrow \textbf{R}$. Denote an infinitesimal generator, ${\tiny \mathcal{L}}$, of the dynamical elliptic bootstrap percolation process with the action,

{\small

\begin{align*}
  {\tiny \mathcal{L} \cdot \big( f \big( \sigma \big) \big)  \equiv  }  \underset{x \in \textbf{Z}^2}{\sum}     {\tiny \lambda \big( \tau_x \big( \sigma \big) \big) \cdot}  \big\{  {\tiny f \big( \sigma^x \big)  -   f \big( \sigma \big)   } \big\}      , 
\end{align*}

}

 \noindent on ${\tiny f}$, where ${\tiny \big\{ \sigma^x \big( y \big) = 1  \big\} \Longleftrightarrow \big\{ y =x\big\}}$ and ${\tiny \big\{  \sigma^x \big( y \big) = \sigma \big( y \big) \big\} }$ otherwise.

 \bigskip

 \item[$\bullet$] \textit{Quantification of the time dependent percolation probability}. Introduce the time-dependent threshold,

{\small

\begin{align*}
  {\tiny t_c \equiv {\mathrm{inf}} }\big\{ {\tiny t \in \big[ 0 , \infty \big) : } \textbf{P}_t {\tiny \big[ 0  \overset{+}{\longleftrightarrow} \infty            \big] > 0   }    \big\}  ,  
\end{align*}

}

 \noindent corresponding to a quantification of the percolation threshold for dynamical elliptic bootstrap percolation.

\end{itemize}

 \begin{figure}[H]
\begin{center}
\includegraphics[width=0.6\columnwidth]{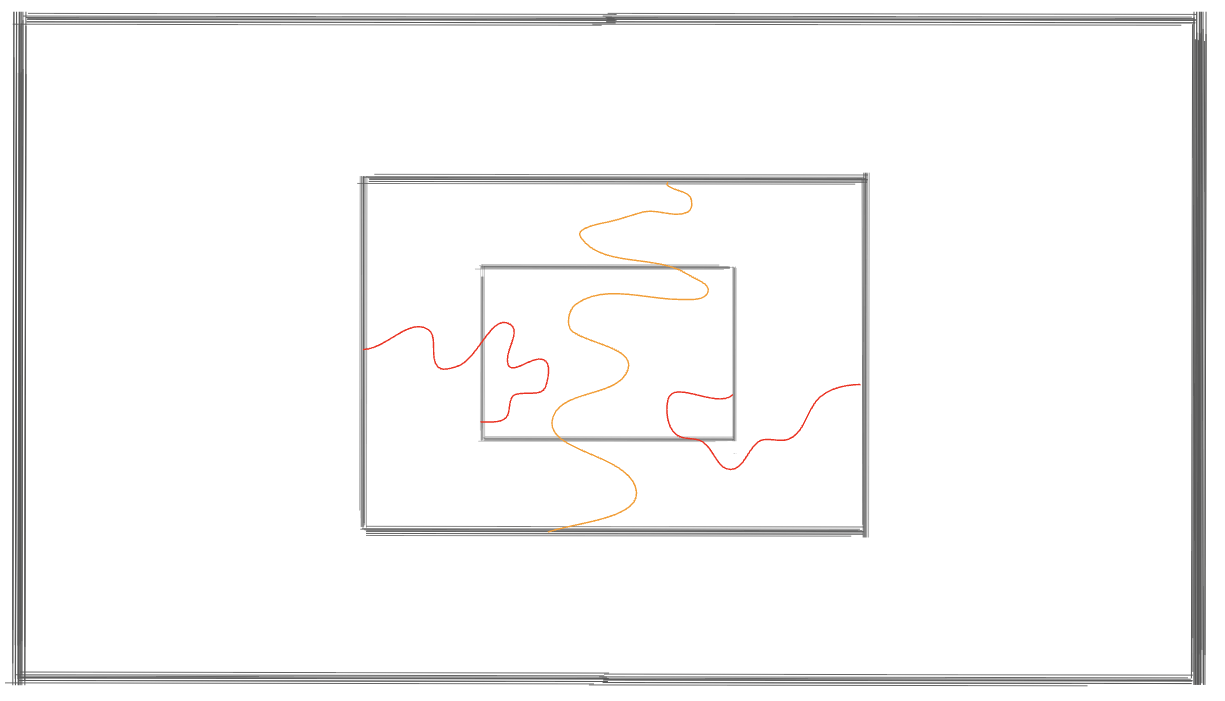}
\end{center}
\caption{\textit{A depiction of a bootstrap percolation configuration for which the connectivity event between the primal petals of an outer flower domain is $t$ (formally, time $t$) pivotal for the connectivity event between the primal petaL of the outer flower domain to the primal petal of the inner flower domain. The connected components, relative to the finite volumes highlighted in black are depicted in red and orange, respectively. Such an arrangement of finite volumes is considered when arguing that up to constants estimates for the quasimultiplicativity of crossing probabilities, in addition to up to constants estimates corresponding to other crossing events, is established.}}
\end{figure}

 \bigskip

\noindent \textbf{Definition} \textit{18} (\textit{time-dependent formulation of the critical value}, \textit{1.1} in [1]). Fix ${\tiny \tau \geq 0}$ as some fixed finite time and ${\tiny x \in V \big(} \textbf{Z}^2 {\tiny \big)}$. For the probability measure $\textbf{P}_{\rho} {\tiny \big[ \cdot \big]}$ over spin configurations ${\tiny \sigma^{\rho}_0 \big[ x \big]}$ which can take values ${\tiny +1}$ with probability $\rho$ and ${\tiny -1}$ with probability ${\tiny 1-\rho}$, respectively, denote the time-dependent formulation of the critical value of $\textbf{P}_{\rho} {\tiny \big[ \cdot \big]}$ with,

{\small

\begin{align*}
  {\tiny \rho_c \big( \tau \big) \equiv {\mathrm{inf}} } \big\{ {\tiny \rho \in \big[ 0 , 1 \big] :} \textbf{P}_{\rho} {\tiny \big[ 0 \overset{+}{\longleftrightarrow} + \infty \big]  > 0}  \big\}  ,  
\end{align*}

}

\noindent where the connectivity event ${\tiny \big\{0 \overset{+}{\longleftrightarrow} + \infty\big\}}$ denotes the existence of a infinite connected component of ${\tiny +}$ spins. Given the notion of duality from the fact that,

{\small

\begin{align*}
 \bigg\{  {\tiny   \cdot , \cdot^{\prime} \in     }    \textit{Crossing events over $\textbf{Z}^2$}                :    {\tiny \big\{\cdot  \overset{+}{\longleftrightarrow} \cdot^{\prime} \big\}}  \bigg\}    \Longleftrightarrow  \bigg\{  {\tiny   \cdot , \cdot^{\prime} \in }  \textit{Crossing events over $\textbf{Z}^2$}                  : {\tiny \big\{\cdot  \overset{-,*}{\longleftrightarrow} \cdot^{\prime} \big\}} \bigg\} , 
\end{align*}

}

\noindent one can straightforwardly introduce the threshold,

{\small

\begin{align*}
  {\tiny \widetilde{\rho_c} \big( \tau \big) \equiv {\mathrm{inf}} } \big\{ {\tiny \rho \in \big[ 0 , 1 \big] :} \textbf{P}_{\rho} {\tiny \big[ 0 \overset{-,*}{\longleftrightarrow} + \infty \big]  > 0}  \big\}  ,  
\end{align*}

}

\noindent corresponding to that of the dual configuration of Glauber dynamics of the Ising model.

\bigskip

\noindent \textbf{Theorem} (\textbf{Theorem} \textit{1.1}, [1]: \textit{the phase transition for Glauber dyanmics of the Ising model is dependent upon whether the inverse temperature is infinite or finite}). Under one of the following conditions:

{\small

\begin{itemize}
    \item[$\bullet$] \textit{Infinite inverse temperature}. Fix $\beta = \infty$ as the inverse temperature corresponding to Glauber dynamics of the Ising model.

    \bigskip

    \item[$\bullet$] \textit{Finite inverse temperature}. Fix ${\tiny\beta \in \big( 0 ,  \infty\big)}$ as the inverse temperature corresponding to Glauber dynamics of the Ising model.

\end{itemize}

}

\noindent The system undergoes a nontrivial phase transition, namely that the time-dependent formulation of the critical value satisfies ${\tiny \rho_c \big( \tau \big) \in \big( 0 , 1 \big)}$.

\bigskip

\noindent \textbf{Definition} \textit{19} (\textit{an equivalent formulation of the critical threshold introduced in $\textbf{Definition}$ $\textit{12}$ associated with the time-dependent percolation threshold}, \textit{1.7} in [1]). The time-dependent critical value can be equivalently formulated as the following percolation threshold,

{\small

\begin{align*}
  {\tiny t_c \equiv {\mathrm{inf}} }\big\{ {\tiny t \in \big[ 0 , \infty \big) : } \textbf{P}_t {\tiny \big[ 0  \overset{+}{\longleftrightarrow} \infty            \big] > 0   }    \big\}   ,  
\end{align*}

}

\noindent where $\textbf{P}_t {\tiny \big[ \cdot \big]}$ denotes the probability measure over opinions ${\tiny \sigma_t \big( x \big)}$ of ${\tiny x}$ at time ${\tiny t > 0}$. Similarly, given the above duality notion corresponding to dynamical elliptic percolation under the bootstrap one can introduce the threshold,

{\small

\begin{align*}
  {\tiny \widetilde{t_c} \equiv {\mathrm{inf}} }\big\{ {\tiny t \in \big[ 0 , \infty \big) : } \textbf{P}_t {\tiny \big[ 0  \overset{-,*}{\longleftrightarrow} \infty            \big] > 0   }    \big\}   ,  
\end{align*}

}

\noindent corresponding to that of the dual configuration of dynamical elliptic percolation under the bootstrap. 

\bigskip

\noindent \textbf{Definition} \textit{20} (\textit{the update rule ${\tiny g}$ associated with a collection of time ticks distributed according to the Poisson distribution}, [1]). For a Poisson Point Process (PPP) the update rule over the vertices of the stochastic process is defined through the function,

{\small

\begin{align*}
  {\tiny S_{\beta} \big( z_1 , \cdots , z_4 \big)  \equiv    }   \frac{ \mathrm{exp} \big\{   {\tiny  \beta \underset{1 \leq i \leq 4}{\sum} z_i   }    \big\}  }{\mathrm{exp} \big\{   {\tiny   \beta \underset{1 \leq i \leq 4}{\sum} z_i    } \big\}  + \mathrm{exp} \big\{   {\tiny    -  \beta \underset{1 \leq i \leq 4}{\sum} z_i }  \big\}    }            ,  
\end{align*}

}
 
\noindent where ${\tiny \big\{ z_1, \cdots , z_4\big\}}$ denote the collection of four points in the lattice surrounding each ${\tiny z}$, at inverse temperature ${\tiny \beta}$, through ${\tiny g_{\beta} : \big\{ - 1 , 1 \big\}^4 \times \big[ 0 , 1 \big] }  \longrightarrow {\tiny \big\{ - 1 , 1 \big\} }$ which has the image,

{\small

\begin{align*}
    {\tiny g_{\beta} \big( z_1 , \cdots , z_4 , u  \big) \equiv     }  \begin{cases} 
   \big\{  {\tiny   1 } \big\} {\tiny \Longleftrightarrow  \big\{ u  \leq S_{\beta}  \big( z_1 , \cdots , z_4 \big)        \big\}  }  ,  \\ \\  \big\{  {\tiny-  1 } \big\} {\tiny \Longleftrightarrow  } \big\{\textit{otherwise} \big\}   . 
   \end{cases}      
\end{align*}

}

\noindent \textbf{Definition} \textit{21} (\textit{the infinite temperature limit as ${\tiny \beta^{-1}} \longrightarrow {\tiny + \infty}$ of the update function $g$ introduced in $\textbf{Definition}$ $\textit{14}$}, [1]). As ${\tiny \beta} \longrightarrow  {\tiny \infty}$,

{\small

\begin{align*}
  {\tiny S_{\infty} \big( z_1 , \cdots , z_4 \big)  \equiv }  \begin{cases} 
 \big\{  {\tiny 1 \big/ 2 } \big\} {\tiny \Longleftrightarrow \bigg\{  \underset{1 \leq i \leq 4}{\sum} z_i = 0  \bigg\} } , \\  \\  \big\{   {\tiny 0 }   \big\}  {\tiny \Longleftrightarrow \bigg\{  \underset{1 \leq i \leq 4}{\sum} z_i <  0  \bigg\}}  , 
     \\ \\  \big\{ {\tiny 1 } \big\} {\tiny \Longleftrightarrow \bigg\{  \underset{1 \leq i \leq 4}{\sum} z_i >   0  \bigg\}}  , 
   \end{cases} 
\end{align*}

}

\noindent hence implying that the expression for the update rule at ${\tiny \beta = \infty}$, through ${\tiny g_{\infty} : \big\{ - 1 , 1 \big\}^4 \times \big[ 0 , 1 \big]}   \longrightarrow {\tiny \big\{ - 1 , 1 \big\}}$ which has the image,

{\small

\begin{align*}
    {\tiny g_{\infty} \big( z_1 , \cdots , z_4 , u  \big) \equiv    }  \begin{cases} 
  \big\{   {\tiny  1 }  \big\}   \Longleftrightarrow  \big\{{\tiny  u  \leq S_{\infty}  \big( z_1 , \cdots , z_4 \big)    }     \big\}  ,  \\   \\  \big\{ {\tiny -  1 } \big\} {\tiny \Longleftrightarrow}  \big\{ \textit{otherwise} \big\}  . 
   \end{cases}      
\end{align*}

}

\noindent \textbf{Definition} \textit{22} (\textit{$+$ connectivity events between two subsets of $\textbf{Z}^2$}, [1]). Denote,

{\small

\begin{align*}
    {\tiny \big\{ A \overset{+}{\longleftrightarrow} B \big\}   }   ,  
\end{align*}

}

\noindent corresponding to the ${\tiny +}$-connectivity event between the sets ${\tiny A,B}$, where ${\tiny A \neq B \subsetneq }\textbf{Z}^2$. Similarly, denote,

{\small

\begin{align*}
    {\tiny \big\{ A \overset{+, C}{\longleftrightarrow} B \big\}   } \equiv   \bigg\{  {\tiny \big\{ A \overset{+}{\longleftrightarrow} B \big\} } \textit{ contained within $C$} \bigg\}     ,  
\end{align*}

}

\noindent corresponding to the ${\tiny +}$-connectivity event between the sets ${\tiny A,B}$, where ${\tiny A \neq B \subsetneq} \textbf{Z}^2$ that is contained within ${\tiny C \subsetneq }\textbf{Z}^2$ for which ${\tiny C \supsetneq A}$, ${\tiny C \supsetneq B}$. For convenience, denote,

{\small

\begin{align*}
     {\tiny \big\{  A \overset{+, \textbf{Z}^2}{\longleftrightarrow} B \big\} }  \equiv   {\tiny \big\{  A \overset{+ }{\longleftrightarrow} B  \big\}  }   .  
\end{align*}

}

\noindent Along similar lines, denote,

{\small

\begin{align*}
 \big\{     {\tiny  A \overset{ \{ -,* \} , \textbf{Z}^2}{\longleftrightarrow} B  } \big\}  \equiv    \big\{ {\tiny A \overset{-,* }{\longleftrightarrow} B}  \big\}    .  
\end{align*}

} 

\noindent corresponding to the dual ${\tiny -}$ connectivity event between the sets ${\tiny A,B}$.

\bigskip 

\noindent \textbf{Definition} \textit{23} (\textit{the existence of a ${\tiny +}$ infinite connected component over $\textbf{Z}^2$ can be expressed in terms of a disjoint union of connectivity events}, [1]). Fix some ${\tiny n>0}$. One has that,

{\small

\begin{align*}
   \bigg\{    {\tiny A \overset{+, \textbf{Z}^2}{\longleftrightarrow}  + \infty  } \bigg\}  \equiv   {\tiny \underset{n \geq 0}{\bigcap}  \big\{ A \overset{+, \textbf{Z}^2}{\longleftrightarrow} \partial B \big( 0 , n \big)   \big\}   }  ,  
\end{align*}

} 

\noindent where ${\tiny \partial B \big( 0 , n \big)}$ denotes the boundary of the box centered at ${\tiny 0 \in V \big( }\textbf{Z}^2 {\tiny \big)}$ of length ${\tiny n}$. Along similar lines, denote,

{\small

\begin{align*}
\bigg\{     {\tiny  A \overset{\{ - , * \} , \textbf{Z}^2}{\longleftrightarrow} +  \infty }   \bigg\}  \equiv   \underset{n \geq 0}{\bigcap}  \big\{ {\tiny A \overset{\{ -,* \} ,  \textbf{Z}^2}{\longleftrightarrow} \partial B \big( 0 , n \big) }   \big\}     ,  
\end{align*}

}

\noindent corresponding to the dual event corresponding to the dual ${\tiny -}$ connectivity event between ${\tiny A}$ and ${\tiny + \infty}$, an infinite connected component of the percolation configuration obtained from Glauber dynamics of the Ising model from $A$.

\bigskip

\noindent \textbf{Definition} \textit{24} (\textit{the percolation probability of the origin of $\textbf{Z}^2$ in Glauber dynamics of the Ising model}, [1]). Denote,

{\small

\begin{align*}
 {\tiny \theta \big( p \big) \equiv } \text{ } \textbf{P}_{\rho} {\tiny \big[ 0 \overset{+}{\longleftrightarrow} + \infty  \big] }  ,  
\end{align*}

}

\noindent corresponding to the probability of obtaining an infinite ${\tiny +}$ connected component from the origin, with the corresponding critical parameter,

{\small

\begin{align*}
 {\tiny  \rho_c \equiv \mathrm{sup} }\big\{ {\tiny \rho \in \big[ 0 , 1 \big] : \theta \big( \rho \big) = 0}  \big\}   .  
\end{align*}

}

\noindent Along similar lines, denote,

{\small

\begin{align*}
 {\tiny  \widetilde{\rho_c} \equiv \mathrm{sup} }\big\{ {\tiny \widetilde{\rho} \in \big[ 0 , 1 \big] : \theta \big( \widetilde{\rho} \big) = 0}  \big\}   .  
\end{align*}

}

\noindent corresponding to the dual critical parameter.

\bigskip 

\noindent \textbf{Definition} \textit{25} (\textit{arm events}, [1]). Fix ${\tiny m < n \in } \textbf{N}$, and the same choice of ${\tiny x}$ from previous definitions above. Denote the following arm events with,

{\small

\begin{align*}
     \mathrm{Arm}_0  {\tiny \big( m , n \big) =  } \mathrm{Arm}  {\tiny \big( m , n \big) \equiv}  \big\{  {\tiny \partial B \big( 0 , m \big) \overset{+}{\longleftrightarrow}  \partial B \big( 0 , n \big)   }  \big\}    ,  \end{align*}

     \begin{align*} \mathrm{Arm}_x {\tiny \big( m , n \big) \equiv }  \big\{      {\tiny \partial B \big( x , m \big) \overset{+}{\longleftrightarrow}  \partial B \big( x , n \big)  }  \big\}   ,  
\end{align*}

}

\noindent corresponding to the arm events around the point $0$ between the boxes ${\tiny B \big( 0 , m \big)}$ and ${\tiny B \big( 0 , n \big)}$, as well as the arm events around the point $x$ between the boxes ${\tiny B \big( 0 , m \big)}$ and ${\tiny B \big( 0 , n \big)}$, respectively. 

\bigskip

\noindent \textbf{Lemma} (\textbf{Lemma} \textit{3.1}, [1]: \textit{the covariance between spins at two locations ${\tiny x \neq y}$ of the square lattice at the same time is upper bounded by an exponentially small quantity in the distance}). There exists ${\tiny \beta_0 > 0}$ (ie, an initial inverse temperature at time ${\tiny t \equiv 0}$), there exists ${\tiny \tau_0 \equiv \tau_0 \big( \beta_0 \big)}$ and a strictly positive constant ${\tiny c_{12} \equiv c_{12} \big( \beta_0  \big)}$,

{\small

\begin{align*}
    \mathrm{Cov}^{\beta}_{\rho} \big[   {\tiny \sigma_{\tau} \big( x \big)      ,     \sigma_{\tau} \big( y \big)    }   \big]         {\tiny \leq c_{12} \cdot \mathrm{exp}} \big[ {\tiny -    c^{-1}_{12}  \cdot  \big| x - y \big|_1     }   \big] ,  
\end{align*}

} 

 \noindent where ${\tiny \big| \cdot \big|_1}$ denotes the distance with respect to the standard absolute value over $\textbf{R}$ (ie, the standard absolute value norm).

 \bigskip

\noindent \textbf{Definition} \textit{26} (\textit{random algorithms in the context of the bootstrap, as opposed to the revealment process for the planar Random-Cluster model}, [1]). Denote the filtration at time ${\tiny t}$ with ${\tiny \mathcal{F}_t \equiv \sigma \big( X_1 , \omega \big( X_1 \big)  , \cdots , X_j , \omega \big( X_j \big) \big)}$ for ${\tiny j}$ taken sufficiently large. Define a random algorithm $\mathcal{A} \equiv \big\{ {\tiny \big( X_j \big)_{j \geq 0} , T } \big\} $ as a protocol consisting of the following steps:

{\small

\begin{itemize}
    \item[$\bullet$] \textit{Independence of the filtation at time zero with the random variables $\omega$ for each ${\tiny j}$}. The filtration at time zero, ${\tiny \mathcal{F}_0}$, is independent of each $\omega_j$ (ie, $\mathrm{Cov} {\tiny \big(} {\tiny \mathcal{F}_0 , \omega_j}  {\tiny \big) }  = 0$).          

    \bigskip

     \item[$\bullet$] \textit{For each ${\tiny j}$, ${\tiny X_j}$ belongs to the filtration at time ${\tiny j}$}. ${\tiny X_j \in} \mathcal{F}_j$.           

     \bigskip

      \item[$\bullet$] \textit{For every ${\tiny T}$ there exists a ${\tiny t < T}$ for which ${\tiny t}$ is a stopping time of $\mathcal{F}_j$}. Denote the stopping time of ${\tiny \mathcal{F}_j}$ with ${\tiny t \equiv}  \text{ } \mathrm{inf} \big\{ {\tiny \big\{  T , t < t \big\}  :  X_t \in } \mathcal{F}_j \big\}$.

\bigskip

\item[$\bullet$] \textit{Measurability with respect to ${\tiny\mathcal{F}_j}$}. For test functions ${\tiny f}$, ${\tiny f}$ is measurable with respect to $\mathcal{F}_j$ if ${\tiny f \in \sigma }{\tiny \big(  X_j \big)} {\tiny \subsetneq \sigma} {\tiny\big( \omega \big( {\tiny X_j} \big) \big)}  \subsetneq \sigma {\tiny \big( \mathcal{F}_j \big)}$.

\end{itemize}

}

\noindent \textbf{Theorem} (\textit{Theorem} \textit{4.1}, [1]: \textit{the OSSS inequality}). Fix some ${\tiny n > 0}$ and ${\tiny T}$ sufficiently large. Let ${\tiny f}$ be a function where ${\tiny f : \big\{ -1 , 1 \big\}^{n} }\longrightarrow {\tiny \big\{ - 1 , 1 \big\}}$ and $\mathscr{A}$ a random algorithm as defined above for determining ${\tiny f}$. Over a uniform measure over the hybercube ${\tiny \big\{ - 1 , 1 \big\}^k}$, the OSSS inequality states,

{\small

\begin{align*}
 \mathrm{Var} {\tiny \big[ { f} \big]}   \leq \underset{1 \leq i \leq n }{\sum} {\tiny \delta_i}  {\tiny \big( \mathscr{A} \big) } \cdot {\tiny \mathrm{Inf}_i}  {\tiny \big( f \big)  }   ,  
\end{align*}
}

\noindent with respect to the variance from the probability measure $\textbf{P}_{\rho} \big[ {\tiny \cdot} \big]$ over $\rho$,

{\small

\begin{align*}
  \mathrm{Var}_{ \textbf{P}_{\rho} { {\tiny \big[ \cdot \big]}}  }  {\tiny \big[ \cdot \big]} \equiv   \mathrm{Var} {\tiny \big[ \cdot \big]}     \propto    \mathrm{Var}_{\rho} {\tiny \big[\cdot \big]  }                  ,  
\end{align*}

}

\noindent where each $\delta_i$ factor in the above summation denotes the revealment,

{\small

\begin{align*}
  \delta_i {\tiny \big( \mathscr{A} \big) }  \equiv \textbf{P} \big[      {\tiny \big\{ X_j = i  \big\}    }  \text{ for some ${\tiny j \leq T}$}              \big]  ,  
\end{align*}

}

\noindent and each $\mathrm{Inf}_i$ denotes the influence,

{\small

\begin{align*}
    \mathrm{Inf}_i {\tiny \big( f   \big) } \equiv   \textbf{P} \big[                    {\tiny \big\{ }  {\tiny f \big(   \omega_1       , \cdots ,   \omega_i  , \omega_{i+1}     , \cdots ,     \omega      \big)      \neq     f \big(  \omega_1       , \cdots ,  -   \omega_i  , \omega_{i+1}     , \cdots ,     \omega        \big)   }   {\tiny  \big\}   }            \big]    , 
\end{align*}

}

\noindent ie, the probability that a function $f$ obtained by the revealment algorithm differs on the $i$th bit, in which $\big\{ {\tiny \omega_i \neq - \omega_i} \big\}$, where each ${\tiny \omega_i}$ denotes a random variable obtained through the revealment process for each ${\tiny i \leq T}$.

\bigskip

\noindent \textbf{Definition} \textit{27} (\textit{the critical window}, [1]). Fix some ${\tiny c_{13}}$ taken sufficiently small. The critical window associated with the model introduced above is an open interval of the form ${\tiny \big[ p_{-} \big( n  \big) , p_{+} \big( n  \big)  \big]}$, where,

{\small

\begin{align*}
   {\tiny p_{-} \big( n  \big) \equiv } \text{ }  \mathrm{sup} \big\{ {\tiny p \in \big[ 0 , 1 \big] :   } \textbf{P}_p \big[ {\tiny \mathcal{C} \big( n , n \big)  } \big]   {\tiny < c_{13} }    \big\}       , \\ \\  {\tiny p_{+} \big( n  \big) \equiv } \text{ }   \mathrm{sup} \big\{ {\tiny  p \in \big[ 0 , 1 \big] : }     \textbf{P}_p \big[  {\tiny \mathcal{C} \big( n , n \big) } \big]   {\tiny > 1 - c_{13}  }     \big\}      ,  
\end{align*}

}

\noindent from the crossing events,

{\small

\begin{align*}
 {\tiny \mathcal{C} \big( n , n \big) }  \equiv  \bigg\{     {\tiny \big\{ 0 \big\} \times \big[ 0 , m \big]      \overset{+,      [ 0 , n ] \times [ 0, m ]           }{\longleftrightarrow }            \big\{ n  \big\} \times \big[ 0 , m \big]        }         \bigg\}   , 
\end{align*}

}

\noindent corresponding to the $+$ connectivity event in the above finite volume, with dual,

{\small

\begin{align*}
 {\tiny \mathcal{C}^{*} \big( n , n \big) } \equiv  \bigg\{     {\tiny    \big\{ 0 \big\} \times \big[ 0 , m \big]                      \overset{-,  * , [ 0 , n ] \times [ 0, m ]     \{ n \} \times [ 0 , m ]     }{\longleftrightarrow }            \big\{ n \big\} \times \big[ 0 , m \big]                           }                    \bigg\}   .  
\end{align*}

}

\noindent The above notion of duality between ${\tiny \mathcal{C} \big( n , n \big)}$ and ${\tiny \mathcal{C}^{*} \big( n , n \big)}$ should be understood as a relation ${\tiny *}$ for which,

{\small

\begin{align*}
* \equiv \underset{\textit{test functions $f$}}{\bigcup} \textit{CE} {\tiny \big( f \big)}      \equiv  \textit{Crossing events} \longrightarrow \textit{Dual Crossing events}  :  \big\{ \cdot \overset{+}{\longleftrightarrow  } \cdot^{\prime} \big\} \end{align*}

\begin{align*} \mapsto \bigg\{  \big\{ \cdot \overset{-,*}{\longleftrightarrow  } \cdot^{\prime}  \big\} =  \big\{ \cdot \overset{-}{\longleftrightarrow  } \cdot^{\prime} \big\}  \bigg\}  ,  
\end{align*}

}

\noindent as introduced through the previously defined objects,

{\small

\begin{align*}
  \bigg\{     {\tiny \rho_c \big( \tau \big) \equiv {\mathrm{inf}} } \big\{ {\tiny \rho \in \big[ 0 , 1 \big] :} \textbf{P}_{\rho} {\tiny \big[ 0 \overset{+}{\longleftrightarrow} + \infty \big]  > 0}  \big\}      \bigg\}     \overset{(\textbf{Definition}\text{ }  \textit{16})}{\Longleftrightarrow }\bigg\{          {\tiny \widetilde{\rho_c} \big( \tau \big) \equiv {\mathrm{inf}} } \big\{ {\tiny \rho \in \big[ 0 , 1 \big] :} \\ \textbf{P}_{\rho} {\tiny \big[ 0 \overset{-,*}{\longleftrightarrow} + \infty \big]  > 0}  \big\}        \bigg\}        , \end{align*}
  
  \begin{align*} \bigg\{     {\tiny t_c \equiv {\mathrm{inf}} }\big\{ {\tiny t \in \big[ 0 , \infty \big) : } \textbf{P}_t {\tiny \big[ 0  \overset{+}{\longleftrightarrow} + \infty            \big] > 0   }    \big\}      \bigg\}    \overset{(\textbf{Definition}\text{ }  \textit{18})}{\Longleftrightarrow } \bigg\{            {\tiny \widetilde{t_c} \equiv {\mathrm{inf}} }\big\{ {\tiny t \in \big[ 0 , \infty \big) : } \textbf{P}_t {\tiny \big[ 0  \overset{-,*}{\longleftrightarrow}}  \\ {\tiny + \infty            \big] > 0   }    \big\}       \bigg\}      , \end{align*}
  
  \begin{align*}       \bigg\{  {\tiny  \rho_c \equiv \mathrm{sup} }\big\{ {\tiny \rho \in \big[ 0 , 1 \big] : \theta \big( \rho \big) = 0}  \big\}  \bigg\} \overset{(\textbf{Definition}\text{ }  \textit{24})}{\Longleftrightarrow} \bigg\{      {\tiny  \widetilde{\rho_c} \equiv \mathrm{sup} }\big\{ {\tiny \widetilde{\rho} \in \big[ 0 , 1 \big] : \theta \big( \widetilde{\rho} \big) = 0}  \big\}     \bigg\}   ,   
\end{align*}

}

\noindent where $\textit{CE} {\tiny \big( f \big)}$ denotes the space of all crossing events defined from a test function $f$. In the above mapping for the duality relation between events of the type $\mathcal{C}$ and $\mathcal{C}^{*}$ it is also understood implicitly that $\big\{ \cdot \overset{+,*}{\longleftrightarrow} \cdot^{\prime} \big\} \equiv \big\{ \cdot \overset{*}{\longleftrightarrow} \cdot^{\prime} \big\}  $, and also that $\big\{ \cdot \overset{-,*}{\longleftrightarrow} \cdot^{\prime} \big\} \equiv \big\{ \cdot \overset{*}{\longleftrightarrow} \cdot^{\prime} \big\}  $. Such a notion of duality resulting from the correspondence,

{\small

\begin{align*}
      \big\{ \cdot \overset{+,*}{\longleftrightarrow} \cdot^{\prime} \big\}    \Longleftrightarrow  \big\{ \cdot \overset{-,*}{\longleftrightarrow} \cdot^{\prime} \big\}  , 
\end{align*}

}

\noindent is put to further use after the introduction of the correlation and characteristics lengths for the dynamical elliptic percolation model under the bootstrap in \textbf{Definition} \textit{40}. Furthermore to demonstrate how the influence terms described above can be related to scaling relations (and exponents) of interest, we also formally define the graphical representation of Glauber dynamics for the Ising model is related to the Poisson point process over the plane.

\bigskip

\noindent \textbf{Definition} \textit{28} (\textit{the graphical representation of Glauber dynamics for the Ising model}, [1]). The graphical representation $\mu$ of Glauber dynamics for the Ising model is a Poisson Point process which is dependent upon the summation,

{\small

\begin{align*}
   \mu \equiv \underset{i \geq 0 }{\sum} \delta_{{\tiny \big( X_i, T_i , R_i , D_i  \big) }}  , 
\end{align*}

}

\noindent of Dirac masses $\delta$ given the choice of lattice sites ${\tiny \big\{  X_i \big\}_i }$, time marks ${\tiny \big\{ T_i \big\}_i}$ of a Poisson Point process, ${\tiny \big\{ R_i \big\}_i}$ another collection of time marks that are independent from the collection ${\tiny \big\{ T_i \big\}_i}$ and ${\tiny  \big\{ D_i \big\}_i}$ the collection of \textit{thinning} variables which are used to perform a truncation of the above graphical representation ${\tiny \mu}$ with the homogenized influence term. Straightforwardly, as formally defined with the truncation of the graphical representation defined below one sets countably many thinning variables, represented as $D$, to zero.

\bigskip

\noindent \textbf{Definition} \textit{29} (\textit{truncation of the graphical representation of Glauber dynamics for the Ising model}, [1]). The truncation of the above representation $\mu$, $\mu^{\prime}$, takes the form,

{\small

\begin{align*}
   \mu^{\prime} \equiv \underset{i \geq 0 }{\sum} \delta_{{\tiny \big( X_i, T_i , R_i  \big) }}  , 
\end{align*}

}

\noindent given the same choice of parameters for $\mu$ introduced in the previous definition above for every $i \geq 0$.

\bigskip

\noindent \textbf{Definition} \textit{30} (\textit{the connectivity event in the time-dependent stochastic process for Glauber dynamics of the Ising model}, [1]). Denote,

{\small

\begin{align*}
  {\tiny \big\{ x \overset{k,t}{\rightarrow} y \big\} }   ,
\end{align*}

}

\noindent as the connectivity event of Glauber dynamics of the Ising model, in which,

{\small

\begin{align*}
  {\tiny \big\{ x \overset{k,t}{\rightarrow} y \big\} }  \equiv \underset{\tau \leq t}{\bigcup } \bigg\{  {\tiny \big\{ x \overset{k,\tau }{\rightarrow} y \big\} } \bigg\}   = \underset{\tau \leq t}{\bigcup } \bigg\{  {\tiny \big\{ x \overset{k}{\rightarrow} y \big\} } \textit{over the support of $\mu^{\prime}$} \bigg\}   ,
\end{align*}

}

\noindent in which the points $x$ and $y$ over the plane are connected to each other (namely, that there exists a series of sites in the lattice, explored through the time $t$ of the stochastic process formally introduced in \textbf{Definition} \textit{16}).

\bigskip

\noindent \textbf{Definition} \textit{31} (\textit{the modified OSSS inequality conditionally upon the existence of a truncated graphical representation obtained from a thinning the influence}, [1]). Given a choice of $\mu^{\prime}$ and the parameters denoted in the ordinary OSSS inequality stated in $\textbf{Theorem}$ above, the modified OSSS inequality takes the form,

{\small

\begin{align*}
  \mathrm{Var} {\tiny \big( f \big| \mu^{\prime} \big)} \leq \underset{1 \leq i \leq n}{\sum} \delta_i {\tiny \big( \mathcal{A} \big| \mu^{\prime}\big) } \cdot \mathrm{Inf}_i {\tiny \big( f \big| \mu^{\prime} \big) } \leq {\tiny \underset{x \in \textbf{Z}^2 }{\sum}  \mathrm{Inf}_{\rho} \big[ {\tiny x , F \big| \mu^{\prime}}  \big] \cdot \delta_{\rho}  {\tiny \big[  A , x  , \mu^{\prime}  \big]}  + \underset{1 \leq i \leq n }{\sum}    \mathrm{Inf}_{\rho}  \big[ {\tiny i , F \big| \mu^{\prime}}  \big]          } \\ \times  \delta_{\rho} {\tiny \big[  A , i , \mu^{\prime}  \big]}    . 
\end{align*}

}

\noindent \textbf{Definition} \textit{32} (\textit{death marks of the stochastic process are expressed through an independence property between the opinion of one vertex with the opinions of all of its neighboring vertices}, [1]). Death marks of Glauber dynamics for the Ising model are obtained by the time marks ${\tiny T_i }$, as appearing in the graphical representations $\mu$ and $\mu^{\prime}$ for which the opinion at $T^0_i$ is independent of the opinions at any of the four neighboring vertices in the lattice surrounding $i$.

\bigskip

\noindent \textbf{Definition} \textit{33} (\textit{test functions for the modified OSSS inequality}, [1]). Denote the indicator function (alternatively, the following Boolean function for the randomized algorithm whose variance is characterized through the modified OSSS inequality),

{\small

\begin{align*}
  f \equiv  \textbf{1} \bigg\{ {\tiny \big\{\sigma_{\rho,0} \big( x \big)  }        {\tiny \big\}}_{x \in \textbf{Z}^2}, {\tiny \big\{ D_i \big\}_{i \geq 0} } , \mu^{\prime}   \bigg\}  , 
\end{align*}

}

\noindent as the test function, given an initial choice of the spin $\sigma$ at time $t \equiv 0$ of the stochastic process introduced in \textbf{Definition} \textit{12},  the collection of marks ${\tiny \big\{ D_i \big\}_{i \geq 0}}$ and truncated graphical representation $\mu^{\prime}$ introduced in \textbf{Definition} \textit{24}.

\bigskip

\noindent \textbf{Description of the Proof strategy appearing in [1]}

{\small

\begin{itemize}
    \item[$\bullet$] \textit{(1). Further upper bounding the revealment of the random algorithm from the OSSS inequality}. Fix an algorithm $\mathcal{A}$ determining whether a test function of interest occurs with strictly positive probability. To upper bound the variance on crossing probabilities of the above form, by the OSSS inequality,

{\small

\begin{align*}
  \mathrm{Var} \big[ {\tiny \mathcal{C} \big( n , n \big)}  \big]  \leq                  \underset{1 \leq i \leq n^2}{\sum}    \delta_i  {\tiny \big( \mathcal{A} \big) }  \cdot \mathrm{Inf}_i {\tiny \big( f \big) }                      ,  
\end{align*}

}

 \noindent can be upper bounded with,

{\small

\begin{align*}
    \underset{1 \leq i \leq n^2}{\sum}   \textbf{P}_p \big[ {\tiny  i           \longleftrightarrow  } \big\{   \big\{ Z \big\} \times \big\{ 1 , \cdots , n \big\}    \big\}       \big]    \cdot     \mathrm{Inf}_i {\tiny \big( f \big)     }                ,  
\end{align*}

}

 \noindent hence implying,

 \begin{figure}[H]
\begin{center}
\includegraphics[width=0.65\columnwidth]{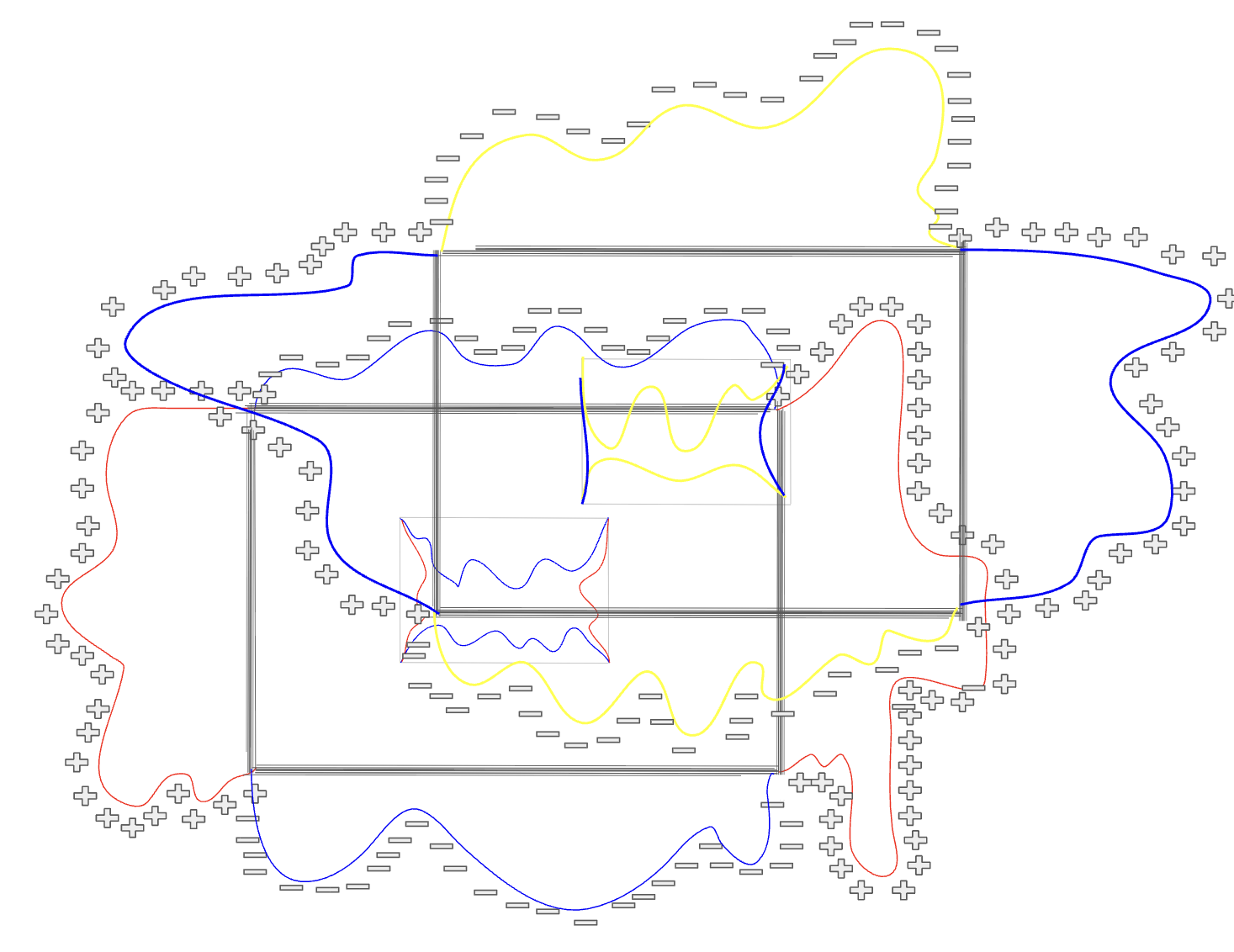}
\end{center}
\caption{\textit{A depiction of two translations of double-petal flower domains, which are introduced relative to the critical threshold of the bootstrap percolation model, in addition to being crucially connected to arguments for obtaining the estimates on the four-arm event. The primal and dual petals of the first double-petal domain are colored in red and blue, respectively, while the petals of the second domain are colored in yellow and purple. The boundaries of the two boxes around which the primal and dual petals of the outer flower domains are situated are highlighted in black.}}
\end{figure}  

{\small

\begin{align*}
    \delta_i \big( \mathcal{A} \big)     \leq  \textbf{P}_p \big[ {\tiny   i           \longleftrightarrow  }    \big\{ Z \big\} \times \big\{ 1 , \cdots , n \big\}         \big]    ,   
\end{align*}

}

\noindent for every $i$ such that ${\tiny 1 \leq i \leq n^2 = \big\{ 1  , \cdots , n \big\}^2}$, where the cartesian product $  \big\{ Z \big\} \times \big\{ 1 , \cdots , n \big\}$ denotes the product of the integer line $Z$ with the set of points $\big\{ 1 , \cdots , n \big\}$.
 
\bigskip

    \item[$\bullet$] \textit{(2). Homogenization of the influence term via the following thinning procedure}. Suppose that ${\tiny A}$ is an event depending upon finitely many edges that is nondecreasing. Given $x \in \textbf{Z}^2$, denote,

    {\small
    
    \begin{align*}
      \mathrm{Inf}^{\mathrm{Init}}_{\rho} \big[ {\tiny x , A \big| \mu^{\prime}}  \big]  =    \textbf{P} \big[ \textit{the site $x$ is $\rho$-pivotal for the event $A$} \big| \mu^{\prime} \big]                ,  
    \end{align*}
    
    }

\noindent corresponding to the initial influence conditionally upon ${\tiny \mu^{\prime}}$, and,

    {\small
    
    \begin{align*}
         \mathrm{Inf}^{\mathrm{Init}}_{\rho} \big[ {\tiny i , A \big| \mu^{\prime} } \big]    =     \textbf{P} \big[ \textit{the site $i$ is $\rho$-pivotal for the event $A$} \big| \mu^{\prime} \big]             ,  
    \end{align*}
    
    }

 \noindent corresponding to the homogenized influence at intensity ${\tiny \rho}$, where the notion of ${\tiny \rho}$-pivotality dictates,

    {\small
    
    \begin{align*}
   \rho-\textit{PIV}  {\tiny \big( f \big) }  \equiv  \underset{i \geq 0}{\bigcup}  \bigg\{ \big\{  \textit{the test function $f$ is $\rho$-pivotal for the event $A$} \big\} \Longleftrightarrow         \big\{  \textit{$f$, for the event}  \\ \textit{ $A$, has a different probability for occurring, when $f \equiv \sigma_{\rho,0} {\tiny \big( x \big) } $ or $f \equiv \sigma_{\rho,1} {\tiny \big( x \big) } $ } \\ \textit{where ${\tiny \sigma_{\rho,1} \big( x \big)}$ is obtained from ${\tiny \sigma_{\rho,0} \big( x \big)}$ by setting countably many ${\tiny D_i }$ to ${\tiny 0}$}    \big\}    \bigg\}        ,  
    \end{align*}
    
    }

\noindent from the set of ${\tiny \rho}$-pivotal objects, ${\tiny\rho}-\textit{PIV}$.

\end{itemize} }

\noindent We illustrate how test functions of the form indicated in \textbf{Definition} \textit{26} are related to objective functions of the OSSS inequality given the above modifications to the influence.

\bigskip

\noindent \textbf{Definition} \textit{34} (\textit{the objective function for the random algorithm used to determine crossing events of the form indicated in \textbf{Definition} \textit{27} for Glauber dynamics of the Ising model}, [1]). The objective function for the crossing event, through the indicator function,

{\small

\begin{align*}
 f \equiv   \textbf{1} \big\{  {\tiny \mathcal{C} \big( 3n , n  \big) }     \big\}  , 
\end{align*}

}

\noindent for crossing events of the type formally defined in \textbf{Definition} \textit{21} are used to determine, by making use of the modified OSSS inequality,

{\small

\begin{align*}
   \mathrm{Var} \big[ {\tiny f \big| \mu^{\prime}}  \big] \leq 4 \cdot \bigg\{   {\tiny \underset{x \in \textbf{Z}^2}{\sum}  \mathrm{Inf}_{\rho} \big[ {\tiny x , F \big| \mu^{\prime}}  \big] \cdot \delta_{\rho}  {\tiny \big[  A , x  , \mu^{\prime}  \big]}  +  \underset{i \geq 0}{\sum}  \mathrm{Inf}_{\rho}  \big[ {\tiny i , F \big| \mu^{\prime}}  \big]          } \cdot \delta_{\rho} {\tiny \big[  A , i , \mu^{\prime}  \big]}    \bigg\}  , 
\end{align*}

}

\noindent conditioned upon $\mu^{\prime}$, given a choice of an algorithm $A$ determining $F$ the behavior of the indicator function,

{\small

\begin{align*}
   \textbf{1} \big\{   {\tiny \big\{ x \overset{k,t}{\rightarrow} y \big\} }     \big\}  . 
\end{align*}

}

\noindent Besides the thinning procedure described in the second item above, it is of great significance to describe how modifications to the influence of the function revealed by the OSSS inequality are related to derivatives of events that are not necessarily increasing.

\bigskip

\noindent \textbf{Lemma} (\textbf{Lemma} \textit{5.1}, [1]: \textit{the derivative of a nondecreasing event can be expressed in terms of a summation over the initial influence before applying the thinning procedure}). Fix ${\tiny \tau \geq 0}$, ${\tiny \rho \geq 0}$ and let ${\tiny A}$ be a nondecreasing event that is dependent upon the spin configuration at ${\tiny \tau}$ with density ${\tiny \rho}$, ie $\sigma_{\rho , \tau } \big( x \big)$, for some ${\tiny K \subsetneq } \textbf{Z}^2$, one has that,

{\small

\begin{align*}      
      \frac{\mathrm{d}  \textbf{P} \big[  {\tiny \sigma_{\rho, \tau} \in A  \big| \mu^{\prime} }  \big]    }{\mathrm{d}   \rho      } =    \underset{x \in \textbf{Z}^2}{\sum} \mathrm{Inf}^{\mathrm{Init}}_{\rho} {\tiny \big[}  {\tiny x , A \big| \mu^{\prime} } {\tiny \big]  }     .   
\end{align*}

}

\noindent \textbf{Remark} \textit{2.5.2}. The above definition for the derivative of a nondecreasing event, conditionally upon the existence of a thinned graphical representation, fails to hold for the dynamical elliptic percolation model under the bootstrap. Instead, an expression for the derivative of a nondecreasing event is dependent upon the generator of the bootstrap percolation process, in addition to the translation operator. We demonstrate how such a difference in expressions for the derivative of a nondecreasing event for Glauber dynamics of the Ising model, and dynamical elliptic percolation under the bootstrap, is related to the statement of Main Results provided in \textit{3.3}.

\bigskip

\noindent \textbf{Definition} \textit{35} (\textit{time-dependent influence terms in the OSSS inequality for dependent percolation models given graphical representations of the form indicated above in addition to the left and right time-dependent boundaries of the critical window}, [1]). Define,

{\small

\begin{align*}
 \mathrm{Inf}_t \equiv \big\{ \textit{Influence term from the OSSS inequality given a choice of the thinned graphical repre-} \\ \textit{sentation $\mu^{\prime}$ from the action of $\lambda$ up to time $t$}  \big\}  =  \mathrm{Inf}_i {\tiny \big( f  \big| \lambda , t  \big) } \equiv  \\ \textbf{P}_t   {\tiny  \big[                    {\tiny \big\{ }  {\tiny f \big(   \omega_1 {\tiny \big( } t {\tiny \big) }      , \cdots ,   \omega_i {\tiny \big( } t {\tiny \big) }  , \omega_{i+1}   }    {\tiny \big( } t {\tiny \big) }   , \cdots ,     \omega {\tiny \big( } t {\tiny \big) }      \big)    \neq     f \big(  \omega_1  {\tiny \big( } t {\tiny \big) }      , \cdots ,  -   \omega_i {\tiny \big( } t {\tiny \big) }  , \omega_{i+1}  {\tiny \big( } t {\tiny \big) }    , \cdots ,     \omega   {\tiny \big( } t {\tiny \big) }      \big)   }   {\tiny  \big\}   }            \big]   , \end{align*}
 
 \begin{align*} t_+ \equiv            {\mathrm{inf}}   \big\{ t \in \textbf{R}_{+} : \textbf{P}_t \big[ \mathcal{C} {\tiny \big( } 3 n , n {\tiny \big) } \big]     > 1 - c_{10} \textit{ for some $n \geq 1$}     \big\}       \equiv   {\mathrm{sup}}   \big\{ t \in \textbf{R}_{+} : \textbf{P}_t \big[ \mathcal{C}^*  {\tiny \big( } 3 n , n {\tiny \big) } \big]     \geq  c_{10} \end{align*}

 \begin{align*} \textit{ for some $n \geq 1$}     \big\}       , \end{align*}
 
 \begin{align*}    t_- \equiv    {\mathrm{sup}}   \big\{ t \in \textbf{R}_{+} : \textbf{P}_t \big[ \mathcal{C}^*  {\tiny \big( } 3 n , n {\tiny \big) } \big]     > 1 -   c_{10} \textit{ for some $n \geq 1$}     \big\}        =    {\mathrm{inf}}   \big\{ t \in \textbf{R}_{+} : \textbf{P}_t \big[ \mathcal{C}  {\tiny \big( } 3 n , n {\tiny \big) } \big]     \geq     c_{10} \end{align*}

 \begin{align*}   \textit{ for some $n \geq 1$}     \big\}       , 
\end{align*}

}

\noindent corresponding to the time-dependent influence term, $t_+$ and $t_-$ (ie, the left and right boundaries of the interval of the critical window ${\tiny \big[ t_- , t_+ \big]}$, akin to the quantities introduced in \textbf{Definition} \textit{27} for Glauber dynamics of the Ising model), respectively. The above time-dependent quantities of the critical window for the dynamical elliptic percolation model under the bootstrap are used to establish several quantitative observations from the correspondence,

{\small

\begin{align*}
 E_1 {\tiny \big(} \mu^{\prime} {\tiny \big)} \equiv  \bigg\{ \mu^{\prime} :           \mathcal{B} {\tiny \big(} x {\tiny \big)} \subset B    \big(  x ,     \lceil  \alpha \cdot \mathrm{log} n \big/ \mathrm{log} \mathrm{log} n            \rceil   \big)  , \mu^{\prime} \big(         \partial B \big(        x ,     \lceil  \alpha \cdot \mathrm{log} n \big/ \mathrm{log} \mathrm{log} n            \rceil      \big)  \times {\tiny \big[}  0 , \tau {\tiny \big]} \times {\tiny \big[} 0 , 1 {\tiny \big]}    \big)          \end{align*}

   \begin{align*}    \leq \mathrm{log} \text{ } n^{\chi}             \bigg\} \overset{(\mathrm{Aizenman-Grimmett})}{\Longleftrightarrow}
   \bigg\{ \mu^{\prime} :     \mathcal{B} {\tiny \big(} x {\tiny \big)} \subset B    \big(  x ,     \lceil  \alpha \cdot \mathrm{log} n \big/ \mathrm{log} \mathrm{log} n            \rceil   \big) ,    {\tiny \big|}   J_x {\tiny \big(} l {\tiny \big)}      {\tiny \big|} \leq \mathrm{log} \text{ } n^{\chi} \text{ } \textit{for }         \end{align*}

  \begin{align*}     l \equiv     \lceil  \alpha \cdot \mathrm{log} n \big/ \mathrm{log} \mathrm{log} n            \rceil   - 1 ,     \lceil  \alpha \cdot \mathrm{log} n \big/ \mathrm{log} \mathrm{log} n            \rceil ,    \lceil  \alpha \cdot \mathrm{log} n \big/ \mathrm{log} \mathrm{log} n            \rceil    +  1         \bigg\} \equiv  E_2 {\tiny \big(} \mu^{\prime} {\tiny \big)}    , 
\end{align*}

}

\noindent between 'good' arm events that are independent, and dependent, on Poisson distributed times, where,

{\small

\begin{align*}
   J_x {\tiny \big(} l {\tiny \big)} \equiv   \big\{ j \in \textbf{N} : {\tiny \big(}  X_j , T_j {\tiny \big)} \in \partial B {\tiny \big(} x , l {\tiny \big)} \times {\tiny \big[}  0 , \tau {\tiny \big]} \big\}                                     , \end{align*}
   \begin{align*} \mathcal{B} {\tiny \big(} x {\tiny \big)} \equiv  {\tiny \big\{} y :   y \overset{\tau,k}{\rightarrow} x   {\tiny \big\} }     , \end{align*}
   \begin{align*}  B    \big(  x ,     \lceil  \alpha \cdot \mathrm{log} n \big/ \mathrm{log} \mathrm{log} n            \rceil   \big) \equiv        \big\{ \textit{Ball centered at $x$ with radius $\lceil  \alpha \cdot \mathrm{log} n \big/ \mathrm{log} \mathrm{log} n            \rceil $} \big\}    ,
\end{align*}

}

\noindent which was first introduced for $E_1 {\tiny \big(} \mu^{\prime} {\tiny \big)}$, and subsequently for $E_2 {\tiny \big(} \mu^{\prime} {\tiny \big)}$, given an $\alpha > 0$, for Glauber dynamics of the Ising model and the dynamical elliptic percolation model under the bootstrap, respectively. 

\bigskip

\noindent \textbf{Properties of $\textbf{P}_t {\tiny \big[ \cdot \big]}$}. As does Glauber dynamics of the Ising model, it is important to emphasize that the dynamical elliptic percolation model under the bootstrap also satisfies a similar collection of properties which will also come into play for the statement of the Main Results. Specifically, the bootstrap percolation model satisfies the following properties:

\begin{itemize}
    \item[$\bullet$] (i): \textit{Positive association through the Fortuin-Kestelyn-Ginibre lattice condition (ie, the FKG inequality)}. Fix two increasing events $A,B$. One has,

    {\small

    \begin{align*}
     \textbf{P}_t {\tiny \big[ A \cap B \big]} \geq  \textbf{P}_t {\tiny \big[ A \big]} \textbf{P}_t {\tiny \big[  B]}  . \\ \tag{FKG} \\  
    \end{align*}
    
    }

\item[$\bullet$] (ii): \textit{Comparison between boundary conditions at fixed $t>0$}. One has the following stochastic domination between boundary conditions of dynamical elliptic percolation under the bootstrap that are all under boundary conditions in which all of the spins are $+$, in comparison to the boundary conditions in which all of the spins are $-$,

    {\small

    \begin{align*}
     \textbf{P}^+_{t} {\tiny \big[ A \big]}  \geq \textbf{P}^-_{t} {\tiny \big[ A \big]} . \\ \tag{$t$-CBC}  \\  
    \end{align*}
    
    }

\item[$\bullet$] (iii): \textit{Monotonicity with respect to time iff the times over which the bootstrap probability measure is supported belong to the rings of a Poissonian clock at which the update rule flips $-$ signs to $+$ signs}. Recall the increasing event introduced with the previous items above. Denote,

 {\small

    \begin{align*}
      \mathscr{T} \equiv       \big\{ t \in \textbf{R} : \textit{the time $t$ is a Poisson distributed variable for some $\lambda >0$} \big\}   , 
    \end{align*}
    
    }

\noindent corresponding to the set of Poisson distributed times at which the update rule $\lambda$ (ie, $\lambda$ flips a site labeled with a $-$ sign to a $+$ sign after which the site is immutable) is activated from which one has,

    {\small

    \begin{align*}
     \textbf{P}^{\xi}_{\mathscr{T} / t} {\tiny \big[     A   \big]} \geq  \textbf{P}^{\xi}_{ t} {\tiny \big[  A   \big]}   , \\ \tag{$t$-MON} \\ 
    \end{align*}
    
    }

\noindent where $\xi \in {\tiny \big\{ 0 , 1 , 0 \big/ 1 \big\}} \equiv {\tiny \big\{ + , - ,} \textit{Mixed} {\tiny\big\}}$.

\end{itemize}

\subsection{Paper organization}

\begin{tabular}{|l|l|l|} \hline
\parbox[t]{0.5\textwidth}{ 
  \begin{itemize} 
  \item[$\bullet$] \underline{Definitions}

 \bigskip

  \bigskip 

   \item[$\bullet$] \textbf{Definition} \textit{40}

 \bigskip 

  \bigskip 

   \bigskip 

    \item[$\bullet$] \textbf{Definition} \textit{41}

    \bigskip 

     \bigskip 

  \bigskip 

 \bigskip

    \bigskip

   \item[$\bullet$] \textbf{Definition} \textit{42}

 \bigskip

  \bigskip 

 \bigskip

   \item[$\bullet$] \textbf{Definition} \textit{43}

   \bigskip 

       \bigskip 

              \bigskip 
    
    \bigskip

    \item[$\bullet$] \textbf{Definition} \textit{44} 

    \bigskip

             \bigskip

   \item[$\bullet$] \textbf{Definition} \textit{45}

   \bigskip

             \bigskip 

        \bigskip

             \bigskip 
       
    \bigskip

   \item[$\bullet$] \textbf{Definition} \textit{46}

   \bigskip

             \bigskip

   \item[$\bullet$] \textbf{Definition} \textit{47}   

  \bigskip

             \bigskip

            \bigskip 

    \bigskip

   \item[$\bullet$] \textbf{Definition} \textit{48}, \textit{49}

   \end{itemize}
} &  
\parbox[t]{0.4\textwidth}{ 
  \begin{itemize} 

   \item[$\bullet$] \underline{Objects} 
   
 \bigskip 

  \bigskip 
   \item[$\bullet$] EP correlation and characteristic lengths, connectivity event, ordinary quad, $\eta$-quad

    \bigskip

    \item[$\bullet$] EP decision trees, decision tree superset, inner and outer petals, inner and outer flower domains, connectivity events between primal and dual petals

     \bigskip  

    \item[$\bullet$] EP boosting pairs of boundary conditions, revealment, one arm and four arm events

       \bigskip

   \item[$\bullet$] Coupling for the EP revealment algorithm, stopping times for exploring inner and outer flower domains

    \bigskip

  \item[$\bullet$] EP probability measure under the influence of an external field
  
    \bigskip    
     
   \item[$\bullet$] The microscopic mixing rate below the characteristic length, between the characteristic and correlation lengths and above the correlation length

  \bigskip

    \item[$\bullet$] Bootstrap 'influence of an edge' exponent

 \bigskip

   \item[$\bullet$] Bootstrap scaling and hyperscaling relations below, within and outside of the critical scaling window  

 \bigskip 

    \item[$\bullet$] Bootstrap susceptibility, critical exponents

  \end{itemize}
} \\ \hline 
\end{tabular}

\bigskip 
\noindent \textit{Table 6}. A continuation of Table 5.

 \bigskip   

\noindent Given the background provided in previous sections on the planar Random-Cluster model, [11], in addition to elliptic percolation under the bootstrap, [1], in the remainder of the paper we demonstrate the key difference involved in defining the mixing rate which is central to many of the estimates for crossing probabilities across flower domains, and hence for the accompanying scaling relations. Quantitatively characterizing how differences in microscopic, and macroscopic, behaviors of the mixing rate for other dependent percolation models rather than for the planar Random-Cluster model is connected to scaling relations raises several fascinating implications that have not yet been explored in the discrete probabilistic literature. Given the fact that dependent percolation models can significantly differ from Bernoulli percolation, the cornerstone of independent percolation, obtaining scaling relations for other dependent percolation models from arguments provided for elliptic percolation under the bootstrap remains of interest to further explore. Crucially the fact that the arguments provided by Duminil-Copin and Manolescu are dependent upon not only stability below the characteristic length but also upon an equivalence between the characteristic and correlation lengths significantly impacts scaling and hyperscaling relations near, and at, criticality. For the case of elliptic percolation under the boostrap, in addition to Glauber dynamics for the Ising model, such an equivalence between the characteristic and correlation lengths fails to hold. As a result, the failure of such an equivalence across length scales not only impacts arguments for obtaining estimates across crossing probabilities for counterparts to flower domains for the planar Random-Cluster model, but also raises implications for other percolation models in which spatial dependencies can dynamically change with respect to time. Consequentially, the lack of a direct analogue for the parafermionic observable of the planar Random-Cluster model for elliptic percolation under the boostrap impacts the arguments for obtaining the desired collections of scaling relations. Underlying such a collection of relations are several intricate aspects of percolation theory previously studied in the works of Teixeira, [38,39,40,41,42].

To highlight how the above said differences in microscopic and macroscopic behaviors depend upon the mixing rate below in the next section below we compare how the mixing rates for the Ashkin-Teller model compare with those of elliptic percolation under the bootstrap. Albeit the fact that scaling and hyperscaling relations from critical exponents of the Ashkin-Teller model have already been obtained from perspectives of conformal field theory and the Coulomb gas formalism, demonstrating broader implications of the Duminil-Copin-Manolescu framework is worthwhile to further motivate before providing arguments for the main results.

\section{Critical and near-critical Statistical Physics objects for analysis of the scaling exponents}

\noindent We describe how Markov properties, particularly that of the planar Random-Cluster model, are employed in previous efforts to obtain the scaling relations, [11].

\subsection{An overview of the portions from the Duminil-Copin-Manolescu approach which rely on (SMP), a quantification of the number of pivotal points, and monotonicity through increasing events ${\tiny A}$}

\noindent In [11], (SMP) of the Random-Cluster probability measure, the set of pivotal points and increasing events, interact with scaling relations and their corresponding exponents in the following:

{\small

\begin{itemize}
    \item[$\bullet$] \textit{First application of planar (SMP): Obtaining the laws on configurations obtained by the revealment algorithm over decision trees}. The representations, (\textbf{Proposition} \textit{2.6}, [11]),

{\small

\begin{align*}
      \omega_{e_{t+1}} =  \textbf{1} \big\{        U_{e_t}  \geq \phi^{\xi_t}_{G_t, p } \big[ e_t \text{ }  \textit{closed} \big]             \big\}                        , \\ \\          \omega^{\prime}_{e_{t+1}} =  \textbf{1} \big\{          U_{e_t}  \geq \phi^{\xi^{\prime}_t}_{G_t, p } \big[ e_t \text{ }  \textit{closed} \big]                      \big\}                          ,  
\end{align*}        

}

\noindent for the random variables $ \omega_{e_{t+1}},  \omega^{\prime}_{e_{t+1}}$ associated with the revealment process are shown to hold from an application of (SMP) for the planar Random-Cluster model.

\bigskip

 \item[$\bullet$] \textit{Second application of planar (SMP): Upper bound for the mixing rate under the boundary conditions $\psi$, $\xi$}. The probability measure for the planar Random-Cluster model satisfies an estimate dependent upon the mixing rate, (\textbf{Proposition} \textit{2.9}, [11]),

        \bigskip

{\small

\begin{align*}
  {\tiny  \big|  \phi^{\psi}_{G,p} \big[ A \big]    -   \phi^{\xi}_{G,p} \big[ A \big]      \big|   \leq \big( r \big/ R \big)^{c_{\mathrm{Mix}}} \cdot      \phi^{\psi}_{G,p} \big[ A \big]     } , 
\end{align*}

}

\noindent for $c_{\mathrm{Mix}}$ taken sufficiently small and boundary conditions ${\tiny \psi,\xi}$ so that ${\tiny \psi \geq \xi}$.

 \bigskip 
 
 \item[$\bullet$] \textit{Third application of planar (SMP): the probability that a new configuration belongs to the increasing event at the critical point}. Besides the previous application of (SMP) which implied the above inequality through the mixing rate, the probability that a new configuration $\omega^{\prime}$ still belongs to an increasing event is related to, (\textbf{Proposition} \textit{2.9}, [11]),

{\small

\begin{align*}
   {\tiny \phi^1_{\Omega \backslash \Lambda_r, p_c} }  \big[   {\tiny \big\{ \omega^{\prime} \in A \big\} , \big\{    \partial \Lambda_r \overset{\omega^*}{\longleftrightarrow}  G   \big\} }     \big]    , 
\end{align*}

}

        \noindent where ${\tiny \Omega}$ in the support of the above wired probability measure denotes a domain which is a subgraph of $G$.

\bigskip

      {\small

        \begin{align*}
            {\tiny \phi_p \big[      \Lambda_L \longleftrightarrow \Lambda_L \big( x \big) \big]   \lesssim   \underset{N : N \geq | x | / L}{\sum} \phi_{\Lambda_{4L},p} \big[    \Lambda_L \longleftrightarrow          \partial \Lambda_{2L}      \big]^{N / 49}           }     , 
        \end{align*}

        }

        \bigskip for the finite volumes $\Lambda \supset \Lambda_{4L} \supset \Lambda_{2L}$.

 \bigskip

   \item[$\bullet$] \textit{Fourth application of planar (SMP): upper bounding the probability of a connectivity event occurring depending on a site of the plane}. Union bounding the probability that , (\textbf{Proposition} \textit{2.12}, [11]),

\bigskip

  \item[$\bullet$] \textit{Fifth application of planar (SMP): up to constants estimates for the upper and lower bound of the mixing rate}. One has that, (\textbf{Theorem} \textit{1.6}, [11]), for every ${\tiny 1 \leq 2r \leq R \leq L \big( p \big)}$, one has that,

     {\small

\begin{align*}
     {\tiny \Delta_p \big( r , R \big)       \asymp   \mathrm{max}}  \bigg\{  {\tiny \bigg|  \frac{\phi_p   \big[ A \cap B  \big]       }{\phi_p   \big[ A \big]  \phi_p   \big[ B  \big]   }  - 1   \bigg|       : A \in F \big( \Lambda_r \big) , B \in F \big( } \textbf{Z}^2 \backslash \Lambda_R {\tiny \big)   }  \bigg\}   .  
\end{align*}

}

\noindent from an application of (SMP). 

 \bigskip

\item[$\bullet$] \textit{Sixth application of planar (SMP): derivation of the scaling relations in the near-critical regime, specifically of the up to constants upper and lower bounds for the susceptibility}. One has that, (\textbf{Theorem} \textit{1.11}, [11]),

        {\small

            \begin{align*}
                 {\tiny \chi \big( p \big)   \asymp   \xi \big( p \big)^2  \cdot     \pi \big( \xi \big( p \big) \big)^2  }        , 
            \end{align*}

        }

\noindent holds from an application of (SMP) to the occurrence of the joint crossing event $\big\{ {\tiny \big\{ 0 \longleftrightarrow x  \big\}    , \big\{  0 \not\longleftrightarrow + \infty  \big\}} \big\}$. 

 \bigskip 

\item[$\bullet$] \textit{Seventh application of planar (SMP): separating the probabilities that a connectivity event occurs with the ghost vertex, and the occurrence of a cluster}. Denote $\textbf{g}$ as the ghost vertex of some finite volume supported over the plane. 
One has that, (\textbf{Lemma} \textit{8.5}, [11]),

{\small

\begin{align*}
     {\tiny  \phi_p \big[    \omega_{y \textbf{g}} = 1     \big]  \cdot   \phi_p}  \big[  {\tiny       \big\{ 0 \longleftrightarrow \partial \Lambda_r \big\} , \big\{ C \equiv \mathscr{C} \big\}          }  \big]    \equiv          {\tiny \phi_p \big[ C_1  \big]    \cdot    \phi_b \big[   C_2 , C_3   \big]    }             , 
\end{align*}

}

\noindent is an upper bound for ${\tiny \phi_p \big[  C_1 ,  C_2 , C_3  \big]}$, where the random variable $\omega_{y \textbf{g}}$ equals $1$ iff ${\tiny \big\{ y \longleftrightarrow} \textbf{g} {\tiny \big\}}$ occurs with positive probability and is otherwise equal to ${\tiny 0}$, $C$ is the collection of all clusters for the planar Random-Cluster with support over the plane and a realization $\mathscr{C}$ so that ${\tiny \mathscr{C} \sim C}$, from an application of (SMP).

 \bigskip

\item[$\bullet$] \textit{Eighth application of planar (SMP): The final application of the Spatial Markov property to the probability of another connectivity event with the ghost vertex occurring}. Conditionally one has that, (\textbf{Lemma} \textit{8.5}, [11]),

{\small

\begin{align*}
        {\tiny \phi_p}  \big[ {\tiny \omega_{v \textbf{g}} = 1 \big|  \big\{ 0 \longleftrightarrow    y    \big\} , \big\{  0 \longleftrightarrow \partial \Lambda_r      \big\}  }        \big]                       , 
\end{align*}

}

\noindent where, similar to the objects defined in the previous item above, the random variable $\omega_{v \textbf{g}}$ equals $1$ iff ${\tiny \big\{ v \longleftrightarrow} \textbf{g} {\tiny \big\}}$ occurs with positive probability and otherwise is equal to ${\tiny 0}$, and the events between the origin ${\tiny 0}$, ${\tiny y}$ and ${\tiny \partial \Lambda_r}$, respectively.

\end{itemize}

}

\subsection{Objects associated with other dependent percolation models over $\textbf{Z}^2$}

\subsubsection{the Ashkin-Teller model}

\noindent Intuitively, given the fact that one is interested in determining how scaling and hyperscaling relations interact for other models we first describe which parts of the framework provided in [11] are applicable to the setting of another dependent percolation model (please refer to \textit{Table 5} below for a direct comparison of objects used to characterize the scaling and

 \bigskip

\begin{tabular}{|l|l|l|} \hline
\parbox[t]{0.25\textwidth}{ 
  \begin{itemize} 
  \item \underline{Objects}

  \bigskip 
    \item[$\bullet$]  \textit{One arm event}

    \bigskip

    \item[$\bullet$] \textit{Four arm event}

       \bigskip 
    \item[$\bullet$] \textit{Susceptibility}

       \bigskip 
       
   \item[$\bullet$]  \textit{Correlation length}

       \bigskip 
    \item[$\bullet$]  \textit{Characteristic length}

       \bigskip  
    \item[$\bullet$] \textit{Mixing rate}

       \bigskip 
    \item[$\bullet$]  \textit{Mixing rate at the correlation length }

       \bigskip  
    \item[$\bullet$]  \textit{Mixing rate at the characteristic length }

    \bigskip

    \item[$\bullet$]  \textit{One arm exponent}

    \bigskip

    \item[$\bullet$]  \textit{Four arm exponent}

    \bigskip

    \item[$\bullet$] \textit{Influence of an edge exponent}

    \bigskip

   \item[$\bullet$]   \textit{Difference between the correlation and characteristic lengths}
  \end{itemize}
} &  
\parbox[t]{0.4\textwidth}{ 
  \begin{itemize} 
   \item \underline{Random-Cluster model}

  \bigskip 
   \item[$\bullet$]  $\pi^{\mathrm{RC}}_1 {\tiny \big( } p {\tiny \big)} $

    \bigskip

    \item[$\bullet$]  $\pi^{\mathrm{RC}}_4 {\tiny \big( } p {\tiny \big)}  $

       \bigskip 
    \item[$\bullet$]    $\chi^{\mathrm{RC}} {\tiny \big( } p {\tiny \big)} $           

       \bigskip 
       
    \item[$\bullet$]     $L^{\mathrm{RC}} {\tiny \big( } p {\tiny \big)} $  

       \bigskip 
   \item[$\bullet$]   $\xi^{\mathrm{RC}} {\tiny \big( } p {\tiny \big)} $  
    \bigskip   
       \bigskip  
  \item[$\bullet$]  $\Delta^{\mathrm{RC}} {\tiny \big( } p {\tiny \big)}  $
    \bigskip   
     
   \item[$\bullet$]  $\Delta^{\mathrm{RC}} {\tiny \big( } L^{\mathrm{RC}} {\tiny \big( }  p {\tiny \big)} {\tiny \big)}  $ 
  \bigskip  
      \bigskip  
       
    \item[$\bullet$]  $\Delta^{\mathrm{RC}} {\tiny \big( } \xi^{\mathrm{RC}} {\tiny \big( }  p {\tiny \big)} {\tiny \big)}  $  

        \bigskip 

 \bigskip 

  \bigskip  
   \item[$\bullet$]  $\xi^{\mathrm{RC}}_1 {\tiny \big(} p {\tiny \big)} $

    \bigskip

    \item[$\bullet$]  $\xi^{\mathrm{RC}}_4 {\tiny \big(} p {\tiny \big)} $

    \bigskip

    \item[$\bullet$] $i^{\mathrm{RC}}{\tiny \big(} p {\tiny \big)} $

    \bigskip

       \bigskip

   \item[$\bullet$]  $L^{\mathrm{RC}} {\tiny \big( } p {\tiny \big)} - \xi^{\mathrm{RC}} {\tiny \big( } p {\tiny \big)} \equiv \bigg( L^{\mathrm{RC}}  - \xi^{\mathrm{RC}} \bigg) {\tiny \big( } p {\tiny \big)} $

  \end{itemize}
} &  
\parbox[t]{0.4\textwidth}{ 
  \begin{itemize} 
    \item \underline{Elliptic bootstrap percolation}

  \bigskip 
    \item[$\bullet$]  $\pi^{\mathrm{BP}}_1 {\tiny \big( } t {\tiny \big)} $

    \bigskip

    \item[$\bullet$]  $\pi^{\mathrm{BP}}_4 {\tiny \big( } t {\tiny \big)}  $

       \bigskip 
    \item[$\bullet$]    $\chi^{\mathrm{BP}} {\tiny \big( } t {\tiny \big)} $           

       \bigskip 
       
    \item[$\bullet$]     $L^{\mathrm{BP}} {\tiny \big( } t {\tiny \big)} $  

       \bigskip 
    \item[$\bullet$]  $\xi^{\mathrm{BP}} {\tiny \big( } t {\tiny \big)} $  
    \bigskip   
       \bigskip  
   \item[$\bullet$] $\Delta^{\mathrm{BP}} {\tiny \big( } t {\tiny \big)}  $
    \bigskip   
     
    \item[$\bullet$]  $\Delta^{\mathrm{BP}} {\tiny \big( } L^{\mathrm{BP}} {\tiny \big( }  t {\tiny \big)} {\tiny \big)}  $ 
  \bigskip  
      \bigskip  
       
    \item[$\bullet$]  $\Delta^{\mathrm{BP}} {\tiny \big( } \xi^{\mathrm{BP}} {\tiny \big( }  t {\tiny \big)} {\tiny \big)}  $  

        \bigskip 

 \bigskip 

  \bigskip  
   \item[$\bullet$]  $\xi^{\mathrm{BP}}_1 {\tiny \big(} t {\tiny \big)} $

    \bigskip

   \item[$\bullet$] $\xi^{\mathrm{BP}}_4 {\tiny \big(} t {\tiny \big)} $

    \bigskip

   \item[$\bullet$] $i^{\mathrm{BP}}{\tiny \big(} t {\tiny \big)} $

    \bigskip

       \bigskip

    \item[$\bullet$]  $L^{\mathrm{BP}} {\tiny \big( } t {\tiny \big)} - \xi^{\mathrm{BP}} {\tiny \big( } t {\tiny \big)} \equiv \bigg( L^{\mathrm{BP}}  - \xi^{\mathrm{BP}} \bigg) {\tiny \big( } t {\tiny \big)} $

  \end{itemize}
} \\ \hline 
\end{tabular}

\bigskip 
\noindent \textit{Table 7}. An overview of the objects for other dependent percolation models rather than the planar Random-Cluster model previously examined by Duminil-Copin and Manolescu. Each object associated with the elliptic bootstrap percolation model presented in the rightmost side of the above table is defined in the next section after emphasizing differences compared with the mixing rate and related objects from the Ashkin-Teller model, another model of Statistical Physics whose scaling exponents have already been obtained from other methods independently of the framework proposed by Duminil-Copin and Manolescu.

 \bigskip

 \noindent hyperscaling relations at, and near criticality for the dynamical elliptic percolation model under the bootstrap, as the comparison of the above quantities is also directly applicable for Glauber dynamics of the Ising model). That is, one expects for a straightforward adaptation of the revealment algorithm to express connectivity between petals 

\bigskip

\noindent \textbf{Definition} \textit{36} (\textit{a counterpart to the objects provided in \textbf{Definition} \textit{6}}). Define the correlation, and the characteristic, lengths for the Ashkin-Teller model, from an adaptation of those for the planar Random-Cluster model, with $\mathcal{L}_{\mathrm{AT}} \equiv \mathcal{L}$ and $\chi^{\prime}_{\mathrm{AT}} \equiv \chi^{\prime}$.

\bigskip

\noindent As further discussed below for the dynamical elliptic percolation model under bootstrap, one would like to examine whether:

\begin{itemize}
    \item[$\bullet$] \textit{$\mathcal{L}$ and $\chi$ are comparable}. Would the above length scales for the Ashkin-Teller model satisfy,

{\small

\begin{align*}
   \mathcal{L} \big/ \chi \approx 1 ? 
\end{align*}

}

  \item[$\bullet$] \textit{$\mathcal{L}$ is of a larger scale than $\chi$}. Would the above length scales for the Ashkin-Teller model satisfy,

{\small

\begin{align*}
    \mathcal{L} \big/ \chi > >  1  ? 
\end{align*}

}

   \item[$\bullet$] \textit{$\mathcal{L}$ is of a smaller scale than $\chi$}. Would the above length scales for the Ashkin-Teller model satisfy,

{\small

\begin{align*}
   \mathcal{L} \big/ \chi < <  1   ? 
\end{align*}

}

\end{itemize}

\noindent For dependent percolation models which do not satisfy marginalized positive association inequalities as the Ashkin-Teller model does, below we formalize how the dynamical elliptic percolation model under the bootstrap behaves on scales of the correlation and characteristic lengths.

\bigskip

\noindent \textbf{Definition} \textit{37} (\textit{a counterpart to the objects provided in \textbf{Definition} \textit{8}}). Fix some $R>0$. Define boxes, ordinary, and $\eta$-regular quads for the Ashkin-Teller model, from an adaptation of those for the planar Random-Cluster model, with $\Lambda_{\mathrm{AT}, \textbf{Z}^2} \equiv {\Lambda_{\mathrm{AT}}} = {\tiny \big[ R , R \big]^2 \subsetneq F \big(} \textbf{Z}^2 {\tiny \big)}$, $\mathcal{Q}_{\mathrm{AT}, \textbf{Z}^2} \equiv \mathcal{Q}_{\mathrm{AT}} \subsetneq {\tiny F \big( }\textbf{Z}^2 {\tiny \big)}$, and $ \big( \eta-\mathcal{Q}_{\mathrm{AT}, \textbf{Z}^2} \big) \equiv \big( \eta-\mathcal{Q}_{\mathrm{AT}} \big)  \subsetneq {\tiny F \big( }\textbf{Z}^2 {\tiny \big)}$, respectively.

\bigskip

\noindent \textbf{Definition} \textit{38} (\textit{a counterpart to the objects provided in \textbf{Definition} \textit{10}}). Fix some $r > 0$ with $r < R$. Define the microscopic, and macroscopic, mixing rates of the Ashkin-Teller model with,

{\small

\begin{align*}
 \left\{\!\begin{array}{ll@{}>{{}}l}    {\tiny  \Delta^{\mathrm{AT}} \big(  R \big)}   \equiv  \mathcal{P}^{++}_{\Lambda_R, J , U }  \big[        \textit{${\tiny \big\{ \omega_f \equiv +\big\}}$ for ${\tiny f \in F \big(} \Lambda_R {\tiny \big)}$}     \big]    -   \mathcal{P}^{--}_{\Lambda_R, J , U } \big[    \textit{${\tiny \big\{\omega_f \equiv -\big\}}$ for ${\tiny f \in F \big(}\Lambda_R {\tiny \big)}$}           \big] , \\   \\  {\tiny \Delta^{\mathrm{AT}}  \big( r , R \big) }  \equiv  \mathcal{P}^{++}_{\Lambda_R, J , U }   \big[        \textit{Crossing event across $\Lambda_r$}   \big]      -   \mathcal{P}^{--}_{\Lambda_R, J , U }   \big[      \textit{Crossing event across $\Lambda_r$}         \big]  ,  \end{array}\right.  
\end{align*}

}

\noindent where $ \Delta^{\mathrm{AT}} {\tiny \big(  R \big) }  \equiv \Delta^{\mathrm{AT}}_{J,U} {\tiny \big(  R \big)}$ and $\Delta^{\mathrm{AT}}  {\tiny \big( r , R \big)}  \equiv  \Delta^{\mathrm{AT}}_{J,U}  {\tiny \big( r , R \big)}$.

\bigskip

\noindent Given the duality notion through the correspondence ${\tiny \big( J , U \big)} \longleftrightarrow {\tiny \big( J^* , U^* \big)}$, one would expect for,

{\small

\begin{align*}
 \frac{\Delta^{\mathrm{AT}}_{J,U}    }{\Delta^{\mathrm{AT}}_{J^*,U^*}   }  = \frac{ \mathcal{P}^{++}_{\Lambda_R, J , U }  \big[        \textit{${\tiny \big\{\omega_f \equiv +\big\}}$ for ${\tiny f \in F \big(} \Lambda_R {\tiny \big)}$}     \big]    -   \mathcal{P}^{--}_{\Lambda_R, J , U } \big[    \textit{${\tiny \big\{\omega_f \equiv -\big\}}$ for ${\tiny f \in F \big(}\Lambda_R {\tiny\big)}$}           \big] }{ \mathcal{P}^{--}_{\Lambda_R, J ^*, U^* }  \big[        \textit{${\tiny \big\{\omega_f \equiv +\big\}}$ for ${\tiny f \in F \big(} \Lambda_R {\tiny \big)}$}     \big]    -   \mathcal{P}^{++}_{\Lambda_R, J^* , U^* } \big[    \textit{${\tiny \big\{\omega_f \equiv -\big\}}$ for ${\tiny f \in F \big(}\Lambda_R {\tiny \big)}$}           \big] }  \\ \\  \propto  \bigg\{   \frac{ \mathcal{P}^{++}_{\Lambda_R, J , U }  \big[   {\tiny \big\{ w_f = + \big\} , \big\{ w_f \overset{+, \cdot }{\longleftrightarrow}   \Lambda_R \big\} }      \big]   }{ \mathcal{P}^{--}_{\Lambda_R, J ^*, U^* }  \big[   {\tiny  \big\{ w_f = + \big\} , \big\{ w_f \overset{-, * }{\longleftrightarrow}   \Lambda_R \big\}   }      \big]   }  \bigg\}    ,   
\end{align*}

}

\noindent corresponding to the fact that the ratio of mixing factors for the coupling constants ${\tiny \big(J , U \big)}$ and ${\tiny \big( J^{\mathrm{AT},*}, U^{\mathrm{AT},*} \big) \equiv \big( J^*, U^* \big)}$, respectively, where,

{\small 

\begin{align*}
 \mathrm{AT}, * \equiv \underset{\textit{test functions $f$}}{\bigcup}  \textit{CE} {\tiny \big( f \big)}      \equiv  \textit{Crossing events} \longrightarrow \textit{Dual Crossing events}  :  \big\{ \cdot \overset{+, \cdot }{\longleftrightarrow  } \cdot^{\prime} \big\} \end{align*}
 
 \begin{align*} \mapsto \bigg\{  \big\{ \cdot \overset{-,*}{\longleftrightarrow  } \cdot^{\prime} \big\} =  \big\{ \cdot \overset{-}{\longleftrightarrow  } \cdot^{\prime} \big\}  \bigg\}     . 
\end{align*}

}

\begin{figure}
\begin{center}
\includegraphics[width=0.8\columnwidth]{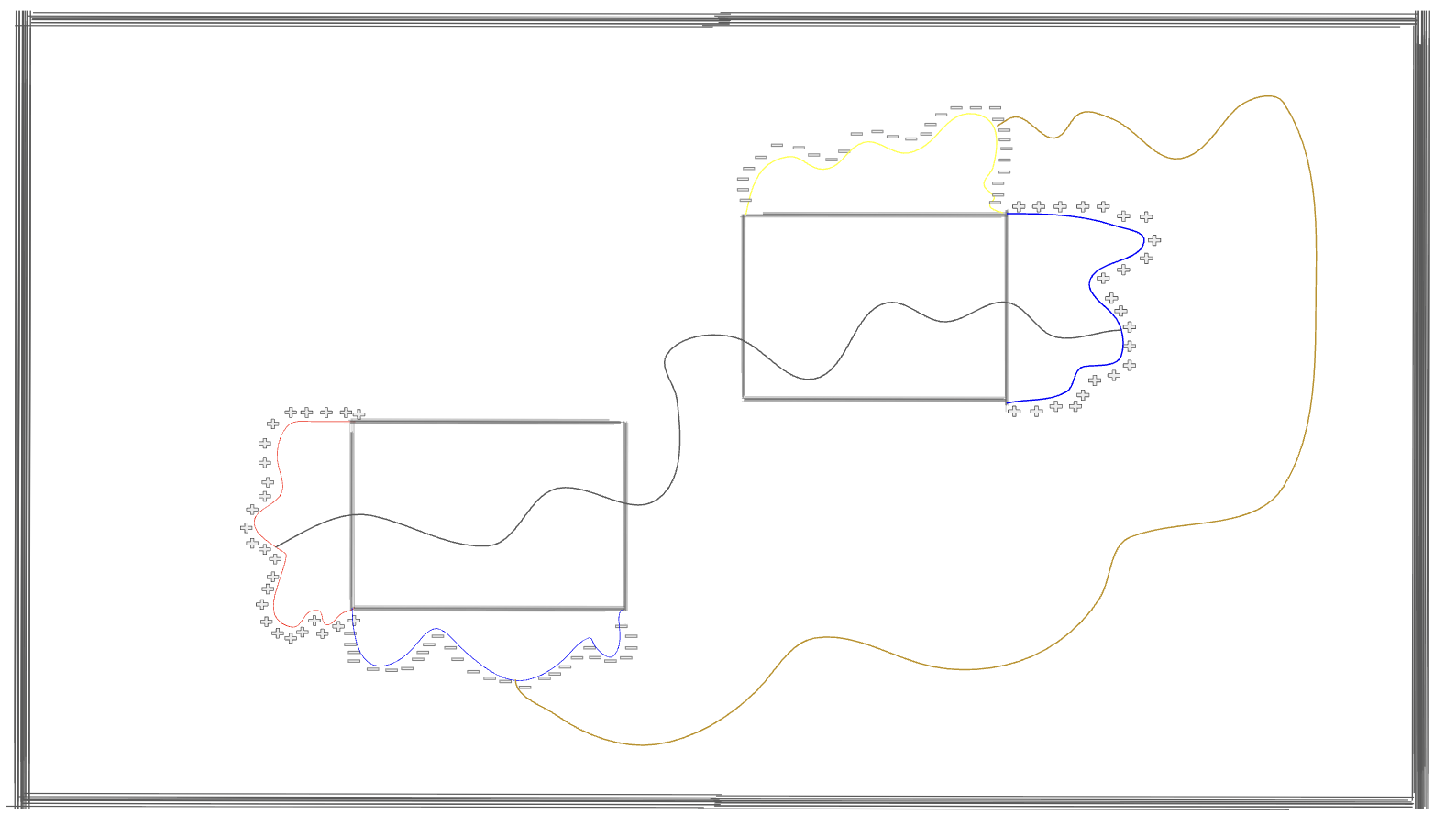}
\end{center}
\caption{\textit{A depiction of the connectivity event between two disjoint translates of a box with one primal petal and one dual petal. Such connectivity events are related to the arguments presented in the next section. To ensure that connectivity events between the petals of inner and outer flower domains remain strictly within an annulus, one must enforce several constraints not only upon $\lambda$ but also upon the cascading property of bootstrap percolation which dictates that a neighbor can flip from a '$-1$' label to a '$+1$' label depending on whether any of its neighbors have '$+1$' labels.}}
\end{figure}

\noindent \textbf{Proposition} 
(\textbf{Proposition} \textit{AT 1} [33]: \textit{Mixed Ashkin-Teller analog of upper bound for connectivity event occurring in the strip}). Fix $c^{\prime\prime\prime}$ so that $0<c^{\prime\prime\prime}< 1$.WLOG suppose that the connectivity event below occurs over $F^{\mathrm{even}}$. Introduce the same choice of parameters mentioned in \textbf{Proposition} \textit{1.2}, including, $\delta , \delta^{\prime\prime}, n >0$ such that $\lfloor{}\delta n\rfloor{}> \lfloor{}\delta^{\prime\prime} n\rfloor{} \in \textbf{Z}$. For any $k \geq {c^{\prime\prime\prime}}^{-1}$ and $i  \in \textbf{Z}$, the crossing probability,

{\small \begin{align*}
  \mathcal{P}^{\xi}_{\Lambda} \bigg[  {\tiny   \big[ 0, \lfloor \delta^{\prime\prime} n \rfloor \big] \times \big\{ 0 \big\} \underset{F^{\mathrm{even}}}{\longleftrightarrow}  \big[i , i+ \lfloor \delta^{\prime\prime}n \rfloor   \big]  \times \big\{n \big\} }  \bigg]  \equiv \mathcal{P}^{\xi}_{\Lambda} \bigg[    {\tiny \big[ 0, \lfloor \delta^{\prime\prime} n \rfloor \big] \times \big\{ 0 \big\} {\longleftrightarrow}  \big[i , i+ \delta^{\prime\prime}n  \big]  \times \big\{n \big\} }   \bigg]  \leq 1 - c^{\prime\prime\prime}   \text{. }  
\end{align*} }

\noindent \textbf{Definition} \textit{39} (\textit{coupling the distinct probability measures of the Ashkin-Teller model}). For the definition of the exploration process for flower domains of the Ashkin-Teller model below, there exists a unique coupling, $\mathcal{P}\mathcal{P}^{\pm,\pm } {\tiny \big[ \cdot , \cdot \big]}$, between the measures $\mathcal{P}^{++} {\tiny \big[ \cdot \big]}$ and $\mathcal{P}^{--} {\tiny \big[ \cdot \big]}$.

\noindent admits an upper bound proportional to $c^{\prime\prime\prime}$.

\subsubsection{the Random-Cluster representation of the Ashkin-Teller model}

\noindent The above result is not only important for generalizing crossing probability estimates for the 6-vertex model over the strip under sufficiently flat boundary conditions first introduced in [17], but also for establishing connections with the Ashkin-Teller model (with possible boundary conditions depicted in $\textbf{Figure}$ \textit{9} above) and its Random-Cluster representation through the generalized Random-Cluster model. The \textit{generalized Random-Cluster model measure}, obtained through the percolation bond measure and the \textit{Ashkin-Teller measure}, such as, [33],

{\small \begin{align*}
    {\nu}^{+}_{\Lambda} {\tiny \big[ i}  \overset{\sigma}{\longleftrightarrow}    {\tiny \Lambda^c \big]}  \equiv  \mathcal{P}^{++} {\tiny \big[      \sigma_i          \big] }    \text{, } \\  \\   {\nu}^{+}_{\Lambda} {\tiny \big[ i}  \overset{\sigma}{\longleftrightarrow} {\tiny j  \big] }               \equiv       \mathcal{P}^{++} {\tiny \big[      \sigma_i        \sigma_j   \big]}    \text{, }  
\end{align*} }

\noindent where,

{\small \begin{align*}
    \nu^{+}_{\Lambda} {\tiny\big( \underline{n} \big| q_{\sigma} , q_{\tau} \big) }   \equiv  \nu^{+} {\tiny\big( \underline{n} \big| q_{\sigma} , q_{\tau} \big)  }  \equiv  \frac{\lambda_{\mathcal{B}^{+}{ (\Lambda )}} {\tiny \big(\underline{n} \big)} q_{\sigma}^{N_{\sigma}( \underline{n} | \Lambda)} q_{\tau}^{N_{\tau}(\underline{n} | \Lambda )}  } {\underset{\underline{n} : \underline{n}|_{\partial \Lambda} ++}{\underset{\underline{n} \equiv (\underline{n}_{\sigma} , \underline{n}_{\tau})}{\sum} } \lambda_{\mathcal{B}^{+}(\Lambda)} {\tiny \big(\underline{n} \big)} q_{\sigma}^{N_{\sigma}( \underline{n} | \Lambda)} q_{\tau}^{N_{\tau}(\underline{n} | \Lambda )}  }                         \text{ , } 
\end{align*} } 

\noindent for the generalized bond percolation measure (formerly introduced as 'ATRC' as an acronym for the 'Ashkin-Teller-Random-Cluster' representation in the previous section),

{\small

\begin{align*}
 \left\{\!\begin{array}{ll@{}>{{}}l}    \lambda_{\mathcal{B}}{\tiny \big(\underline{n} \big)}  \equiv \underset{n_b \equiv (0,0)}{\underset{ b \in \mathcal{B}}{\prod}}              \lambda_b({\tiny \big(0,0\big)})      \underset{n_b \equiv (1,0)}{\underset{b \in \mathcal{B}}{ \prod }}            \lambda_b({\tiny \big(1,0 \big)})     \underset{n_b \equiv (0,1)}{\underset{b \in \mathcal{B}}{\prod} }          \lambda_b({\tiny \big(1,1 \big)})      \underset{n_b \equiv (1,1)}{\underset{b \in \mathcal{B}}{\prod }} \lambda_b({\tiny \big(0,1 \big)})     \equiv   \underset{n_b \equiv (0,0)}{\underset{ b \in \mathcal{B}}{\prod}}          a_0{\tiny \big(b \big)}  \\ \\  \times    \underset{n_b \equiv (1,0)}{\underset{b \in \mathcal{B}}{ \prod }}          a_{\sigma}{\tiny \big(b \big)}     \underset{n_b \equiv (0,1)}{\underset{b \in \mathcal{B}}{\prod} }          a_{\sigma\tau}{\tiny \big(b \big)}     \underset{n_b \equiv (1,1)}{\underset{b \in \mathcal{B}}{\prod }} a_{\tau}{\tiny \big(b \big)}       , 
   \\ \\  \lambda_b ({\tiny \big( 0,0 \big)}) \equiv a_0{\tiny \big(b \big)}         ,  \\ \\  \lambda_b({\tiny \big(1,0 \big)} ) \equiv  a_{\sigma}{\tiny \big(b \big)}    ,  
\\ \\        \lambda_b({\tiny \big(1,1\big) } ) \equiv       a_{\sigma \tau} {\tiny \big(b \big)}  ,   \\       \\     \lambda_b((0,1)) \equiv a_{\tau} {\tiny \big(b \big)}  , \\ \\ 
  \lambda_{\mathcal{B}}{\tiny \big(  \underline{n}  \big) } \equiv    \lambda_{\mathcal{B}}\big( {\tiny \big( \underline{n}_{\sigma}   , \underline{n}_{\tau} \big) }  \big)   \equiv     \lambda_{\mathcal{B}}\big( {\tiny \big( n_{\sigma} (b)   , n_{\tau} (b) \big) } \big)      \equiv     \lambda_{\mathcal{B}} \big(   {\tiny \big(   n_{\sigma,b} , n_{\tau,b} \big)   }   \big)          , \\ \\   \underline{n}_{\sigma}  \equiv \big\{  \textit{$\sigma$-bond percolation configuration} \big\}  , \\ \\     \underline{n}_{\tau}  \equiv  \big\{ \textit{$\tau$-bond percolation configuration} \big\}  ,  \\ \\ \underline{n}  \equiv  \big\{ \textit{generalized-bond percolation configuration} \big\}  ,  
  \end{array}\right.
\end{align*}

}

\noindent which denotes the probability measure for the generalized Random-Cluster model can be leveraged to demonstrate that similar crossing probability estimates hold from the Ashkin-Teller model (the above measure is often times referred to as a Random-Cluster representation of the Ashkin-Teller model, in comparison to the ordinary planar Random-Cluster model discussed in previous sections). In each equality above the probability, under the \textit{Ashkin-Teller measure}, of sampling $\sigma_i$, for $i \in \Lambda$ under $++$ boundary conditions, is in correspondence with the probability of the connectivity event ${\tiny \big\{ i \longleftrightarrow \Lambda^c \big\}}$ occurring under the \textit{generalized Random-Cluster measure}. In the second equality, the spin-spin correlation ${\tiny \sigma_i \sigma_j}$, for ${\tiny j \in \Lambda}$ under $++$ boundary conditions, is equal to the probability of the connectivity event ${\tiny \big\{ i \longleftrightarrow j \big\}}$ occurring under the \textit{generalized Random-Cluster measure}.

\subsubsection{the Dynamical Elliptic percolation model under the boostrap}

\noindent We demonstrate how the notion of dependencies in a percolation configuration from the bootstrap percolation setting is fundamentally rooted in the notion of characteristic and correlation lengths. We define such scales below.

\bigskip

\noindent \textbf{Definition} \textit{40} (\textit{counterparts to the objects provided in \textbf{Definitions} \textit{6},\textit{7},\textit{8},\textit{10}, for the time dependent percolation model appearing in the dynamical bootstrap setting over $\textbf{Z}^2$ from the Alves-Amir-Baldasso-Teixeira framework}, [1]). Define the following objects,

{\small

\begin{align*}
      \textbf{L} {\tiny \big(} t   {\tiny \big)}    \equiv \textbf{L}   =     \underset{t > 0 }{\mathrm{inf}}   \big\{  t    :       \textbf{P}_t {\tiny \big[}     {\tiny \big\{ }    0                   \overset{+}{\longleftrightarrow }     \partial \Lambda_R  {\tiny \big\}} , {\tiny \big\{ }    \textit{none of the update rules dictated by $\lambda$ for any times $t^{\prime} $} \end{align*}
        
        \begin{align*}  \textit{$\leq t$ impacts  the  connectivity event up to scale $R$ from $0$}     {\tiny \big\} }                        {\tiny \big] }         \not\in    {\tiny \big[}  \delta_t , 1 - \delta_t  {\tiny \big]}     \big\}   \in {\tiny \big[ 0 , +\infty \big]}                                  , \end{align*}

        \begin{align*}  \underline{\chi} {\tiny \big(} t   {\tiny \big)}^{-1}   \equiv  \underline{\chi}^{-1}    =         -     \underset{t>0}{\underset{n > 0 }{\mathrm{inf}}}    \bigg\{             \frac{1}{nt} \cdot \mathrm{log} \text{ } \textbf{P}_t {\tiny \big[}    {\tiny \big\{ }    0 \overset{+}{\longleftrightarrow }  {\tiny \big( } 0 , n  {\tiny \big) }_t {\tiny \big] }     {\tiny \big\} } , {\tiny \big\{ }          \textit{none of the update rules dictated by $\lambda$ for} \end{align*}
        
        \begin{align*} \textit{   any times $t^{\prime} \leq t$ impacts the connectivity event between $0$ and ${\tiny \big( } 0 , n  {\tiny \big) }$}     {\tiny \big\} }      \bigg\}                                     , \end{align*}

 \bigskip

\noindent where,

\begin{figure}
\begin{center}
\includegraphics[width=0.4\columnwidth]{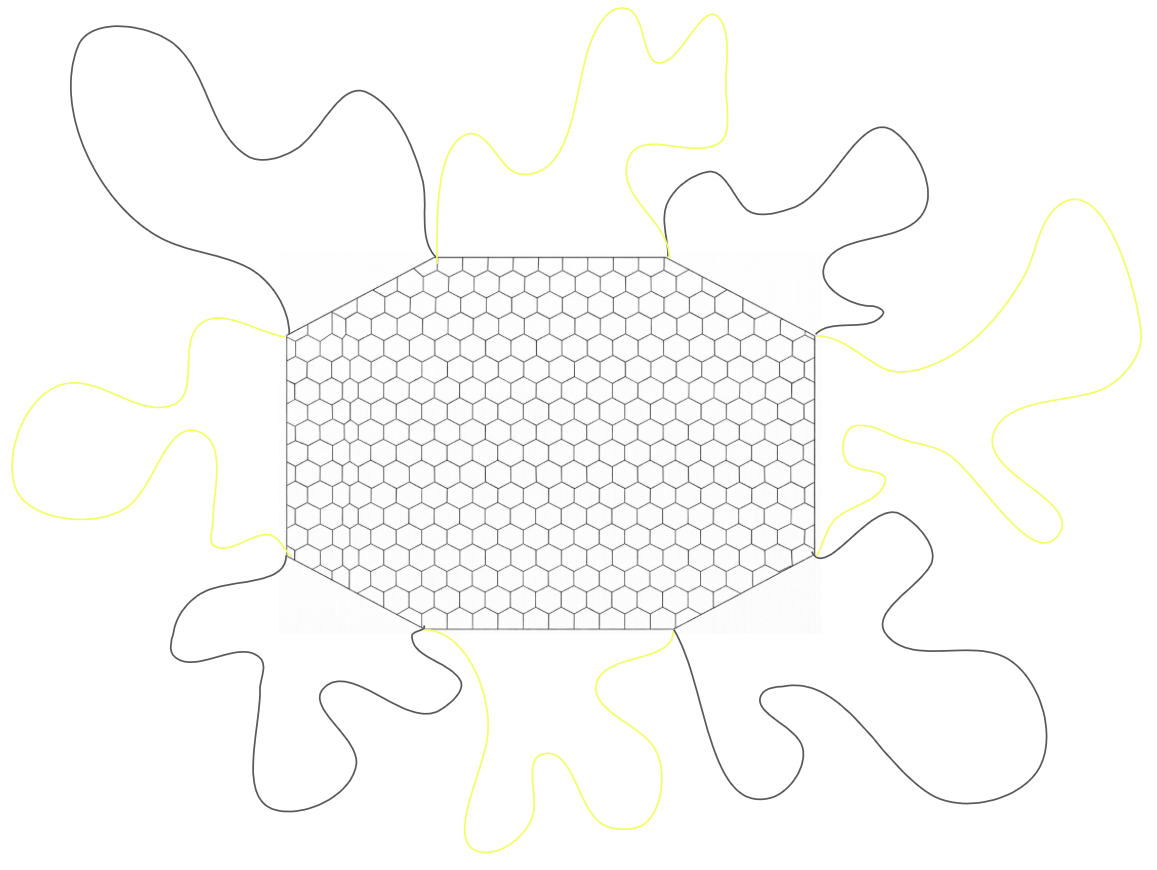}
\end{center}
\caption{\textit{A depiction of a flower domain over the hexagonal lattice that is $\eta$-separated, with primal petals depicted in black and dual petals depicted in yellow, for some ${\tiny \eta \approx 1 \big/ 4}$. Quantifying the tradeoff between the probability of a connectivity event occurring from the arrangement of primal and dual petals and the separatedness parameter $\eta$ is of great significance in obtaining scaling and hyperscaling relations for dependent percolation models besides those formulated by Duminil-Copin and Manolescu for the planar Random-Cluster model.}}
\end{figure}

{\small

\begin{align*}
  {\tiny \big\{ }    0 \overset{+}{\longleftrightarrow }  {\tiny \big( } 0 , n  {\tiny \big) }_t {\tiny \big\} } \equiv \bigg\{   {\tiny \big\{ }    0 \overset{+}{\longleftrightarrow }  {\tiny \big( } 0 , n  {\tiny \big) }         {\tiny \big\} }   \textit{ happens, where any of the sites over $\textbf{Z}^2$ for which the above $+$ con-} \\ \textit{nectivity event occurs is updated according to $\lambda$ at some $t^{\prime} \leq t$}      \bigg\}           , 
\end{align*}

}

   \noindent denotes how the standard connectivity event ${\tiny \big\{  }  0 \longleftrightarrow {\tiny \big( } n , 0 {\tiny \big)}  {\tiny \big\} }$ over $\textbf{Z}^2$ of $+$ spins, similar to the event previously considered for the planar Random-Cluster model, which is dependent upon the update rules dictated by $\lambda$ up to some $t > 0$,     
        
        
        \begin{align*}       \mathcal{Q}_{\mathrm{EP}, \textbf{Z}^2} \equiv \mathcal{Q}_{\mathrm{EP}} = \underset{\textit{quad} \text{ }  \cap F ( \textbf{Z}^2  ) \neq \emptyset }{\bigcup }  \big\{   \textit{quad}   :   \textit{distance between each neighboring point on the } \end{align*}
        
        \begin{align*} \textit{boundary of quad equals 1}     \big\}  \subsetneq F {\tiny \big( } \textbf{Z}^2 {\tiny \big) }        , \end{align*}

        \begin{align*}      \big( \eta -  \mathcal{Q}_{\mathrm{EP}, \textbf{Z}^2} \big) \equiv \big( \eta - \mathcal{Q}_{\mathrm{EP}} \big)  =\underset{\textit{quad} \text{ }  \cap F ( \textbf{Z}^2  ) \neq \emptyset }{\bigcup }  \big\{   \textit{quad}   :   \textit{distance between each neighboring } \end{align*}
        
        \begin{align*}  \textit{point on the boundary of quad equals $\eta$}      \big\}  \subsetneq F {\tiny \big( } \textbf{Z}^2 {\tiny \big) }    ,            
\end{align*}

     \begin{align*}        \Delta^{\mathrm{EP}}_t {\tiny \big(} R     {\tiny \big)}  \equiv   \Delta_t {\tiny \big(} R     {\tiny \big)}  \equiv   \textbf{P}^+_{\Lambda_R , t} \big[  \omega_x {\tiny \big( } \lambda    {\tiny \big) }       \big| \mu^{\prime}         \big] -   \textbf{P}^-_{\Lambda_R , t}  \big[  \omega_x {\tiny \big( } \lambda    {\tiny \big) }       \big| \mu^{\prime}         \big]                    , \end{align*}
     
     \begin{align*} \Delta^{\mathrm{EP}}_t {\tiny \big(} r , R     {\tiny \big)}  \equiv       \Delta_t {\tiny \big(} r , R     {\tiny \big)}  \equiv       \textbf{P}^+_{\Lambda_R , t} \big[   \mathscr{C}       {\tiny \big( } \Lambda_r  , \lambda    {\tiny \big) }         \big| \mu^{\prime}       \big] -   \textbf{P}^-_{\Lambda_R , t}  \big[       \mathscr{C}       {\tiny \big( } \Lambda_r  , \lambda    {\tiny \big) }  \big| \mu^{\prime}    \big]              ,   \end{align*}

}

\noindent for $x \in V {\tiny \big( } \textbf{Z}^2 {\tiny \big)}$ where,

{\small

\begin{align*}
    {\tiny   \omega_x {\tiny \big( } \lambda    {\tiny \big) }        \equiv    }  \begin{cases} 
  \big\{  \omega_x {\tiny \big( } \lambda    {\tiny \big) }    \equiv    \text{ }  '+ 1'      \big\}   \Longleftrightarrow  \big\{ {\tiny \lambda } \text{ } \textit{updates a '$-1$' label at the site  $x$ to '$+1$'}          \big\}  ,  \\   \\  \big\{  \omega_x {\tiny \big( } \lambda    {\tiny \big) }    \equiv \text{ }   '+ 1'     \big\} {\tiny \Longleftrightarrow}  \big\{ \textit{otherwise (ie, if a label corresponding to the site is} \\ \textit{ already marked with '$+1$')} \big\}  , 
   \end{cases}      
\end{align*}

}

\bigskip

{\small

\begin{align*}
    {  \mathscr{C}  {\tiny \big( } \Lambda_r , \lambda    {\tiny \big) }        \equiv  \big\{     \mathscr{C}  {\tiny \big( } \Lambda_r   {\tiny \big) } \text{ } } \textit{subject to the update rules of $\lambda$ for any times $t^{\prime} \leq t$}         { \big\}  }           ,          
\end{align*}

}

\noindent denote the state of the random variables $\omega$ and the crossing event under the action of $\lambda$, corresponding to the correlation length for some $\delta_t > 0$, the characteristic length, ordinary quads, $\eta$-regular quads, the microscopic mixing rate and macroscopic mixing rate, for the elliptic percolation model under the bootstrap, respectively.

 \bigskip

\noindent Besides the above objects which demonstrate how $\lambda$ can impact the state of ${\tiny \big\{ }    0                   \overset{+}{\longleftrightarrow }     \partial \Lambda_R  {\tiny \big\}} $, $ {\tiny \big\{ }    0 \overset{+}{\longleftrightarrow }  {\tiny \big( } 0 , n  {\tiny \big) }_t $, $\omega_x {\tiny \big( \lambda \big)}$ and $\mathscr{C}       {\tiny \big( } \Lambda_r  , \lambda    {\tiny \big) }  $, respectively, we introduce the following objects. 

\bigskip

\noindent \textbf{Definition} \textit{41} (\textit{counterparts to the objects provided in $\textbf{Definitions}$ \textit{11},\textit{12},\textit{13},\textit{14} for quantifying how the exploration processes over decision trees for the time-dependent elliptic bootstrap percolation process behave below, above and between $\textbf{L}$ and $\underline{\chi}^{-1}$}). Define the following objects,

 \begin{figure}
\begin{center}
\includegraphics[width=0.4\columnwidth]{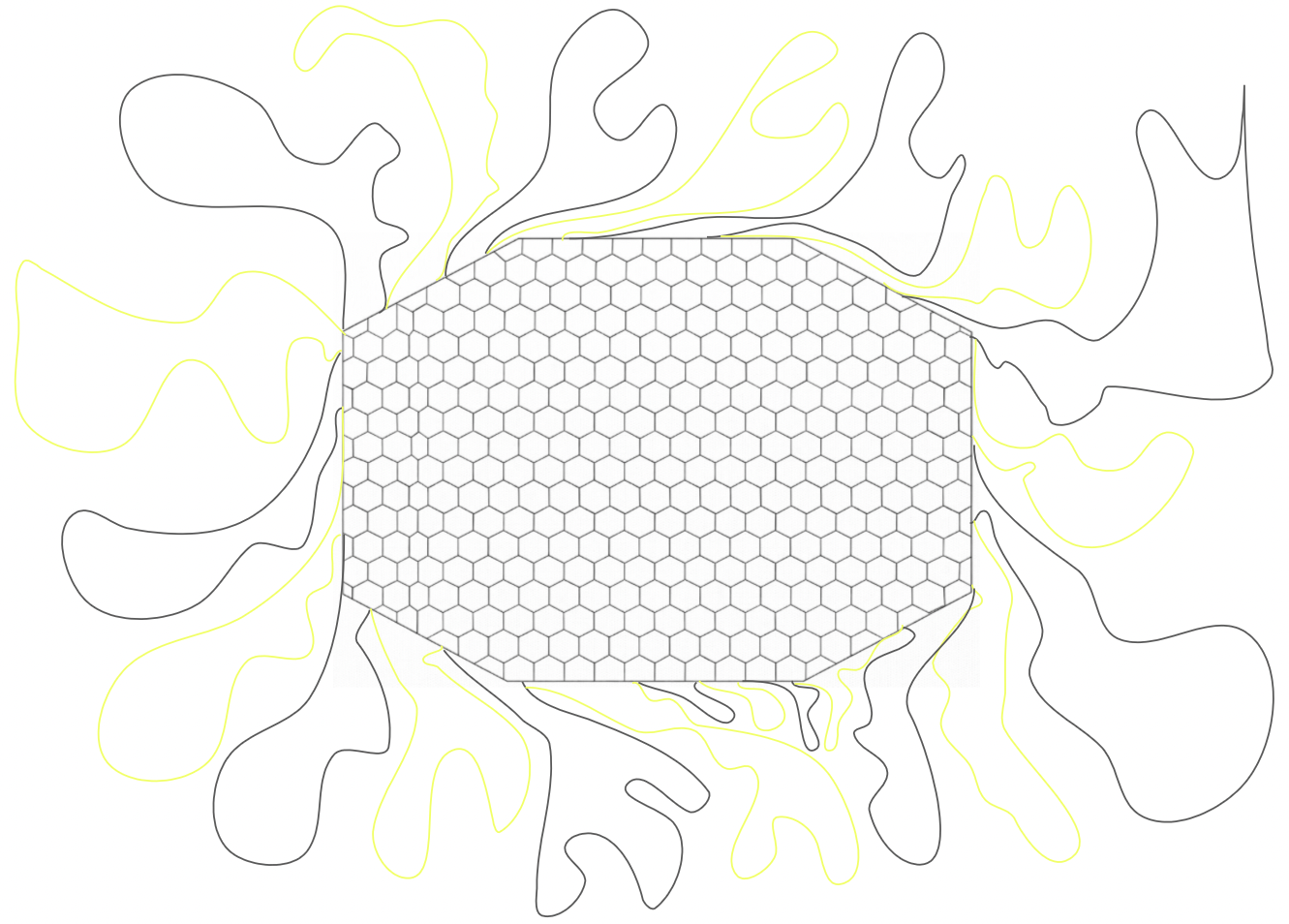}
\end{center}
\caption{\textit{A depiction of a flower domain over the hexagonal lattice that is $\eta$-separated, with primal petals depicted in black and dual petals depicted in yellow, for some $\eta$ taken close to the cardinality of vertices on the boundary. Under such a geometric configuration of the primal and dual petals as depicted for an $\eta$ parameter taken sufficiently small, the probability of obtaining a connectivity event, as analyzed for the planar Random-Cluster model by Duminil-Copin and Manolescu, for other dependent percolation models of interest, decreases significantly.}}
\end{figure}

{\small

\begin{align*}
   \textbf{T}_t \equiv \big\{ \textit{Decision trees up to times $t^{\prime}\leq t$} \big\}  = {\tiny \big(     v_1 }   ,  \textit{Decision rule as a funciton of $t$}     {\tiny   \big)} , \end{align*}
   
   \begin{align*} \underset{t \in \textbf{R}}{\bigcup} \textbf{T}_t  , \end{align*}
   
   \begin{align*}          \bigg\{  { \big( }  \mathscr{P}^{1,t}_{\mathrm{in}} , \mathscr{P}^{2,t}_{\mathrm{in}} ,  \big( \mathscr{P}^{\prime} \big)^{1,t}_{\mathrm{in}} , \big( \mathscr{P}^{\prime} \big)^{2,t}_{\mathrm{in}} {\big)} ,  { \big( }  \mathscr{P}^{1,t}_{\mathrm{out}} , \mathscr{P}^{2,t}_{\mathrm{out}} ,  \big( \mathscr{P}^{\prime} \big)^{1,t}_{\mathrm{out}} , \big( \mathscr{P}^{\prime} \big)^{2,t}_{\mathrm{out}} {\big)}   \bigg\}      , 
\end{align*}

  \begin{align*}      {\tiny \big(} \mathscr{F}^{\mathrm{in}}_t ,  \mathscr{F}^{\mathrm{out}}_t {\tiny\big) }             , 
\end{align*} 

}

\noindent corresponding to a decision tree, the decision tree superset, inner and outer petals of flower domains dependent upon $t$ that are formed over the union,

{\small 

\begin{align*}
\mathscr{F}^{\mathrm{in}}_t  \equiv      \big\{  \mathscr{P}^{1,t}_{\mathrm{in}}   \cup   \mathscr{P}^{2,t}_{\mathrm{in}}   \big\}        \cup  \big\{  \big(  \mathscr{P}^{\prime} \big)^{1,t}_{\mathrm{in}}   \cup   \big(  \mathscr{P}^{\prime} \big)^{2,t}_{\mathrm{in}}  \big\}        , \\ \\  \mathscr{F}^{\mathrm{out}}_t  \equiv  \big\{  \mathscr{P}^{1,t}_{\mathrm{out}}   \cup   \mathscr{P}^{2,t}_{\mathrm{out}}   \big\}        \cup  \big\{  \big(  \mathscr{P}^{\prime} \big)^{1,t}_{\mathrm{out}}   \cup   \big(  \mathscr{P}^{\prime} \big)^{2,t}_{\mathrm{out}}  \big\}          , 
\end{align*}

}

\noindent of petals where denote boundary conditions for which,

{\small 

\begin{align*}
 \bigg\{   { \bigg( }  \mathscr{P}^{1,t}_{\mathrm{in}} \equiv  \mathscr{P}^{1,t}_{\mathrm{in}} \big( \xi^{\mathrm{in}} \big)  , \mathscr{P}^{2,t}_{\mathrm{in}} \equiv  \mathscr{P}^{2,t}_{\mathrm{in}} \big( \xi^{\mathrm{in}} \big)   ,  \big( \mathscr{P}^{\prime} \big)^{1,t}_{\mathrm{in}} \equiv  \big( \mathscr{P}^{\prime} \big)^{1,t}_{\mathrm{in}} \big( \xi^{\prime,\mathrm{in}} \big)   , \big( \mathscr{P}^{\prime} \big)^{2,t}_{\mathrm{in}}  \equiv \big( \mathscr{P}^{\prime} \big)^{2,t}_{\mathrm{in}} \big( \xi^{\prime,\mathrm{in}} \big) \bigg)  ,      { \bigg( }  \mathscr{P}^{1,t}_{\mathrm{out}} \\ \equiv  \mathscr{P}^{1,t}_{\mathrm{out}} \big( \xi^{\mathrm{out}} \big) ,    \mathscr{P}^{2,t}_{\mathrm{out}} \equiv  \mathscr{P}^{2,t}_{\mathrm{out}} \big( \xi^{\mathrm{out}} \big) ,  \big( \mathscr{P}^{\prime} \big)^{1,t}_{\mathrm{out}}  \equiv \big( \mathscr{P}^{\prime} \big)^{1,t}_{\mathrm{out}} \big( \xi^{\prime,\mathrm{out}} \big)    , \big( \mathscr{P}^{\prime} \big)^{2,t}_{\mathrm{out}} {\big)}  \equiv          \big( \mathscr{P}^{\prime} \big)^{2,t}_{\mathrm{out}} \big( \xi^{\prime,\mathrm{out}} \big)         \bigg)       \bigg\}    , 
\end{align*}

}

\noindent over the inner and outer flower domain ${\tiny \big(} \mathscr{F}^{\mathrm{in}}_t ,  \mathscr{F}^{\mathrm{out}}_t {\tiny\big) }$, respectively. Straightforwardly given the above construction of the inner and outer flower domains one introduces the respective connectivity events,

{\small

\begin{align*}
\big\{  \mathscr{P}^{1,t}_{\mathrm{in}}     \overset{+}{\longleftrightarrow}  \mathscr{P}^{1,t}_{\mathrm{out}}  \big\} \equiv     \big\{  \mathscr{P}^{1}_{\mathrm{in}}     \overset{+}{\longleftrightarrow}  \mathscr{P}^{1}_{\mathrm{out}}  \big\}   , \end{align*}

\begin{align*}  \big\{ \big(  \mathscr{P}^{\prime} \big)^{1,t}_{\mathrm{in}}     \overset{-,*}{\longleftrightarrow}  \big( \mathscr{P}^{\prime} \big)^{1,t}_{\mathrm{out}}  \big\} \equiv       \big\{ \big(  \mathscr{P}^{\prime} \big)^{1}_{\mathrm{in}}     \overset{-,*}{\longleftrightarrow}  \big( \mathscr{P}^{\prime} \big)^{1}_{\mathrm{out}}  \big\}    , \end{align*}

\begin{align*}    \big\{  \mathscr{P}^{2,t}_{\mathrm{in}}     \overset{+}{\longleftrightarrow}  \mathscr{P}^{2,t}_{\mathrm{out}}  \big\} \equiv     \big\{  \mathscr{P}^{1}_{\mathrm{in}}     \overset{+}{\longleftrightarrow}  \mathscr{P}^{2}_{\mathrm{out}}  \big\}   , \end{align*}

\begin{align*}  \big\{ \big(  \mathscr{P}^{\prime} \big)^{2,t}_{\mathrm{in}}     \overset{-,*}{\longleftrightarrow}  \big( \mathscr{P}^{\prime} \big)^{2,t}_{\mathrm{out}}  \big\} \equiv       \big\{ \big(  \mathscr{P}^{\prime} \big)^{2}_{\mathrm{in}}     \overset{-,*}{\longleftrightarrow}  \big( \mathscr{P}^{\prime} \big)^{2}_{\mathrm{out}}  \big\}      ,
\end{align*}

}

\noindent between primal and dual petals of $\mathscr{F}^{\mathrm{in}}_t$ and $\mathscr{F}^{\mathrm{out}}_t$.

\bigskip

\noindent \textbf{Definition} \textit{42} (\textit{counterparts to the objects provided in $\textbf{Definitions}$ \textit{15}, [11], for boosting pairs of boundary conditions, the time-dependent exploration process for revealment of single and double petal flower domains for the dependent elliptic percolation model under the bootstrap, one arm events and four arm events}). To enforce boundary conditions for the time-dependent percolation process and the accompanying revealment of single, or double, petal flower domains define the following objects,

{\small

\begin{align*}
  \xi_t \equiv \big\{  \textit{A boundary condition for a flower domain associated with the time-dependent bootstrap percolation} \big\} \end{align*}

  \begin{align*} \xi^{\prime}_t \equiv  \big\{ \textit{A boosting boundary condition over $\textbf{Z}^2$ of $\xi_t$} \big\}   , 
\end{align*}

}

\noindent corresponding to the the boundary condition $\xi_t$, as well as its boost $\xi^{\prime}_t$, subject to the conditions,

{\small

\begin{align*}
  \big\{  \xi^{\prime}_t \geq \xi_t \big\} \Longleftrightarrow \bigg\{   \xi^{\prime}_t \textit{ dominates } \xi_t, \textit{ie iff there exists countably many vertices on the boundary of a flower} \\ \textit{ domain over $\textbf{Z}^2$ that can be wired in the boundary condition $\xi^{\prime}_t $ which are not already wi-} \\ \textit{red in the boundary condition $\xi_t$, subject to the update rule stipulated by $\lambda$ for any times} \\ \textit{ $t^{\prime} \leq t$}         \bigg\}  , 
\end{align*}

}

\noindent in addition to,

{\small

\begin{align*}
  \mathrm{Rev}_t {\tiny \big( }       \omega         {\tiny \big) }       \equiv    \big\{  \textit{The procedure described in Steps 1-5 of \textbf{Definition} 15 for the revealment process of the planar } \\ \textit{Random-Cluster model, with the exception that configurations situated within the primal and du-} \\ \textit{al petals of the flower domain are distributed according to $\textbf{P}_t {\tiny \big[ \cdot \big]}$ and are revealed according to} \\ \textit{the modified OSSS inequality stated in $\textbf{Definition}$ \textit{31}}        \big\}              , \end{align*}

\noindent corresponding to the revealment algorithm ('$ \mathrm{Rev}_t {\tiny \big( }       \omega         {\tiny \big) }$' is an abbreviation for '$ \mathrm{Revealment}_t {\tiny \big( }       \omega         {\tiny \big) }$') of time-dependent configurations drawn uniformly at random from the sample space,

{\small

\begin{align*}
    \Omega_{\mathrm{EP}} \equiv \big\{       \omega   :   \omega \textit{ is distributed according to the probability measure for the time-dependent bootstrap} \\ \textit{ percolation model, $\textbf{P}_t {\tiny \big[ \cdot \big]}$, subject to the update rule $\lambda$ for all times $t^{\prime} \leq t$} \big\} , 
\end{align*}    

}

\noindent and, lastly,

  \begin{align*}        \pi^t_{1}  {\tiny \big(}  R {\tiny \big)}  \equiv \textbf{P}^+_t {\tiny \big[}    0 \overset{+}{\longleftrightarrow}  \partial \Lambda_R \textit{ using one arm, ie one connected component}  {\tiny \big] }  , 
  \end{align*}
  
  \begin{align*} \pi^t_{4}  {\tiny \big(}  R {\tiny \big)}  \equiv  \textbf{P}^+_t {\tiny \big[}    0 \overset{+}{\longleftrightarrow}   \partial \Lambda_R \textit{ using four arms, ie four connected components}  {\tiny \big] }   , 
\end{align*}

}

\noindent corresponding to the one and four arm events for dynamical elliptic percolation under the bootstrap, respectively.

 \begin{figure}[H]
\begin{center}
\includegraphics[width=0.6\columnwidth]{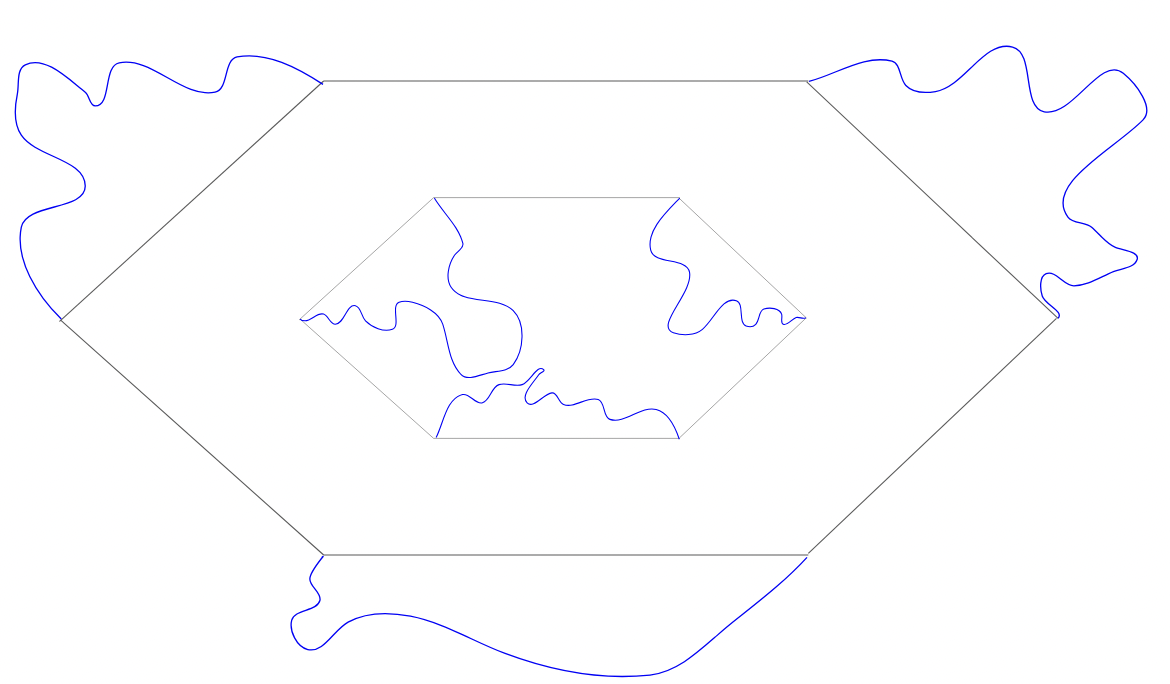}
\end{center}
\caption{\textit{A depiction of a double petal flower domain situated between two boxes of the hexagon lattice, with primal petals colored in blue. The connectivity properties of crossing events (ie, crossing probabilities) between primal and dual petals such as those depicted above is of interest to further characterize in temporal dependencies for other Statistical Physics models rather than solely for the planar Random-Cluster model.}}
\end{figure}

\bigskip

\noindent \textbf{Definition} \textit{43} (\textit{coupling between the probability measures for the bootstrap, dynamical elliptic, percolation process}). Define,

{\small

\begin{align*}
  \big(  \textbf{P} \cdot \textbf{P}^+_t    \big)     {\tiny \big[ \cdot \big] }   ,  \\   \big(  \textbf{P} \cdot \textbf{P}^-_t \big)  {\tiny \big[ \cdot \big] }     , 
\end{align*}

}

\noindent corresponding to the coupling under $+$ and $-$ boundary conditions, of the bootstrap percolation model. When revealing configurations associated with single and double petal flower domains as defined above in \textbf{Definitions} \textit{40} and \textit{41}, namely,

{\small \begin{align*}
      \tau_{\mathrm{in}} \equiv        \tau_{\mathscr{F}^{\mathrm{in}}_t}    ,       \tau_{\mathrm{out}} \equiv        \tau_{\mathscr{F}^{\mathrm{out}}_t}   , 
\end{align*} }

\noindent under two possible choices of boundary conditions one considers the probabilities,

{\small

\begin{align*}
\begin{cases} 
 \big(  \textbf{P} \cdot \textbf{P}^+_t    \big)     {\tiny \big[  \tau_{\mathrm{in}} < + \infty \big] }    , \\  \big(  \textbf{P} \cdot \textbf{P}^+_t    \big)     {\tiny \big[  \tau_{\mathrm{in}} = + \infty \big] }   , \\      \big(  \textbf{P} \cdot \textbf{P}^-_t    \big)     {\tiny \big[  \tau_{\mathrm{in}} < + \infty \big] }    , \\  \big(  \textbf{P} \cdot \textbf{P}^-_t    \big)     {\tiny \big[  \tau_{\mathrm{in}} = + \infty \big] }   ,   
   \end{cases} 
  \end{align*}

} 

{\small

\begin{align*}
\begin{cases} 
   \big(  \textbf{P} \cdot \textbf{P}^+_t    \big)     {\tiny \big[  \tau_{\mathrm{out}} < + \infty \big] }    , \\  \big(  \textbf{P} \cdot \textbf{P}^+_t    \big)     {\tiny \big[  \tau_{\mathrm{out}} = + \infty \big] }   , \\      \big(  \textbf{P} \cdot \textbf{P}^-_t    \big)     {\tiny \big[  \tau_{\mathrm{out}} < + \infty \big] }    , \\  \big(  \textbf{P} \cdot \textbf{P}^-_t    \big)     {\tiny \big[  \tau_{\mathrm{out}} = + \infty \big] }   ,  
   \end{cases} 
  \end{align*}

}

\noindent corresponding to whether the stopping time is infinite or finite. In the former, regarding $\mathscr{F}^t_{\mathrm{in}}$ if the stopping time is finite (resp. infinite), necessarily,

{\small

\begin{align*}
   \big(  \textbf{P} \cdot \textbf{P}^+_t    \big)     {\tiny \big[ \tau_{\mathrm{in}} < + \infty \big] }  \Longleftrightarrow   \bigg\{  \big(  \textbf{P} \cdot \textbf{P}^+_t    \big)     {\tiny \big[ }   \mathscr{P}^{1}_{\mathrm{in}}     \overset{+}{\longleftrightarrow}  \mathscr{P}^{2}_{\mathrm{in}}              {\tiny \big] }   > 0  , \big(  \textbf{P} \cdot \textbf{P}^+_t    \big)    \big[    \big( \mathscr{P}^{\prime}\big)^{1}_{\mathrm{in}}     \overset{+}{\longleftrightarrow}  \big( \mathscr{P}^{\prime}\big)^{2}_{\mathrm{in}}              \big]    > 0    \bigg\}      , \\ \\ \big(  \textbf{P} \cdot \textbf{P}^+_t    \big)     {\tiny \big[ \tau_{\mathrm{in}}  = + \infty \big] } \Longleftrightarrow               \bigg\{  \big(  \textbf{P} \cdot \textbf{P}^+_t    \big)     {\tiny \big[ }   \mathscr{P}^{1}_{\mathrm{in}}     \overset{+}{\longleftrightarrow}  \mathscr{P}^{2}_{\mathrm{in}}              {\tiny \big] }   = \big(  \textbf{P} \cdot \textbf{P}^+_t    \big)    \big[    \big( \mathscr{P}^{\prime}\big)^{1}_{\mathrm{in}}     \overset{+}{\longleftrightarrow}  \big( \mathscr{P}^{\prime}\big)^{2}_{\mathrm{in}}              \big]    \equiv  0    \bigg\}         ,  \\ \\  \big(  \textbf{P} \cdot \textbf{P}^-_t    \big)     {\tiny \big[ \tau_{\mathrm{in}} < + \infty \big] }  \Longleftrightarrow   \bigg\{  \big(  \textbf{P} \cdot \textbf{P}^-_t    \big)     {\tiny \big[ }   \mathscr{P}^{1}_{\mathrm{in}}     \overset{-,*}{\longleftrightarrow}  \mathscr{P}^{2}_{\mathrm{in}}              {\tiny \big] }   > 0  , \big(  \textbf{P} \cdot \textbf{P}^-_t    \big)    \big[    \big( \mathscr{P}^{\prime}\big)^{1}_{\mathrm{in}}     \overset{-,*}{\longleftrightarrow}  \big( \mathscr{P}^{\prime}\big)^{2}_{\mathrm{in}}              \big]    > 0    \bigg\}      , \\ \\ \big(  \textbf{P} \cdot \textbf{P}^-_t    \big)     {\tiny \big[ \tau_{\mathrm{in}}  = + \infty \big] } \Longleftrightarrow               \bigg\{  \big(  \textbf{P} \cdot \textbf{P}^-_t    \big)     {\tiny \big[ }   \mathscr{P}^{1}_{\mathrm{in}}     \overset{-,*}{\longleftrightarrow}  \mathscr{P}^{2}_{\mathrm{in}}              {\tiny \big] }   = \big(  \textbf{P} \cdot \textbf{P}^-_t    \big)    \big[    \big( \mathscr{P}^{\prime}\big)^{1}_{\mathrm{in}}     \overset{-,*}{\longleftrightarrow}  \big( \mathscr{P}^{\prime}\big)^{2}_{\mathrm{in}}              \big]    \equiv  0    \bigg\}    
\end{align*}

}

\noindent while in the later,  regarding $\mathscr{F}^t_{\mathrm{out}}$ if the stopping time is finite (resp. infinite), necessarily,

{\small

\begin{align*}
   \big(  \textbf{P} \cdot \textbf{P}^+_t    \big)     {\tiny \big[ \tau_{\mathrm{out}} < + \infty \big] }  \Longleftrightarrow   \bigg\{  \big(  \textbf{P} \cdot \textbf{P}^+_t    \big)     {\tiny \big[ }   \mathscr{P}^{1}_{\mathrm{out}}     \overset{+}{\longleftrightarrow}  \mathscr{P}^{2}_{\mathrm{out}}              {\tiny \big] }   > 0  , \big(  \textbf{P} \cdot \textbf{P}^+_t    \big)    \big[    \big( \mathscr{P}^{\prime}\big)^{1}_{\mathrm{out}}     \overset{+}{\longleftrightarrow}  \big( \mathscr{P}^{\prime}\big)^{2}_{\mathrm{out}}              \big]    > 0    \bigg\}      , \\ \\ \big(  \textbf{P} \cdot \textbf{P}^+_t    \big)     {\tiny \big[ \tau_{\mathrm{out}}  = + \infty \big] } \Longleftrightarrow               \bigg\{  \big(  \textbf{P} \cdot \textbf{P}^+_t    \big)     {\tiny \big[ }   \mathscr{P}^{1}_{\mathrm{out}}     \overset{+}{\longleftrightarrow}  \mathscr{P}^{2}_{\mathrm{out}}              {\tiny \big] }   = \big(  \textbf{P} \cdot \textbf{P}^+_t    \big)    \big[    \big( \mathscr{P}^{\prime}\big)^{1}_{\mathrm{out}}     \overset{+}{\longleftrightarrow}  \big( \mathscr{P}^{\prime}\big)^{2}_{\mathrm{out}}              \big]    \equiv  0    \bigg\}         ,  \\ \\  \big(  \textbf{P} \cdot \textbf{P}^-_t    \big)     {\tiny \big[ \tau_{\mathrm{out}} < + \infty \big] }  \Longleftrightarrow   \bigg\{  \big(  \textbf{P} \cdot \textbf{P}^-_t    \big)     {\tiny \big[ }   \mathscr{P}^{1}_{\mathrm{out}}     \overset{-,*}{\longleftrightarrow}  \mathscr{P}^{2}_{\mathrm{out}}              {\tiny \big] }   > 0  , \big(  \textbf{P} \cdot \textbf{P}^-_t    \big)    \big[    \big( \mathscr{P}^{\prime}\big)^{1}_{\mathrm{out}}     \overset{-,*}{\longleftrightarrow}  \big( \mathscr{P}^{\prime}\big)^{2}_{\mathrm{out}}              \big]    > 0    \bigg\}      , \\ \\ \big(  \textbf{P} \cdot \textbf{P}^-_t    \big)     {\tiny \big[ \tau_{\mathrm{out}}  = + \infty \big] } \Longleftrightarrow               \bigg\{  \big(  \textbf{P} \cdot \textbf{P}^-_t    \big)     {\tiny \big[ }   \mathscr{P}^{1}_{\mathrm{out}}     \overset{-,*}{\longleftrightarrow}  \mathscr{P}^{2}_{\mathrm{out}}              {\tiny \big] }   = \big(  \textbf{P} \cdot \textbf{P}^-_t    \big)    \big[    \big( \mathscr{P}^{\prime}\big)^{1}_{\mathrm{out}}     \overset{-,*}{\longleftrightarrow}  \big( \mathscr{P}^{\prime}\big)^{2}_{\mathrm{out}}              \big]    \equiv  0    \bigg\}  .   
\end{align*}

}

\noindent Along similar lines, if one introduces stopping times akin to $\tau_{\mathrm{in}}$ and $\tau_{\mathrm{out}}$ above subject to the conditions that the primal and dual petals of the inner (resp. outer) flower domains satisfy a separatedness condition, one can formulate probabilities with respect to $\big(  \textbf{P} \cdot \textbf{P}^-_t    \big)     {\tiny \big[ \cdot \big] }$ which are closely related to those stated above.

\bigskip

 \begin{figure}
\begin{center}
\includegraphics[width=0.6\columnwidth]{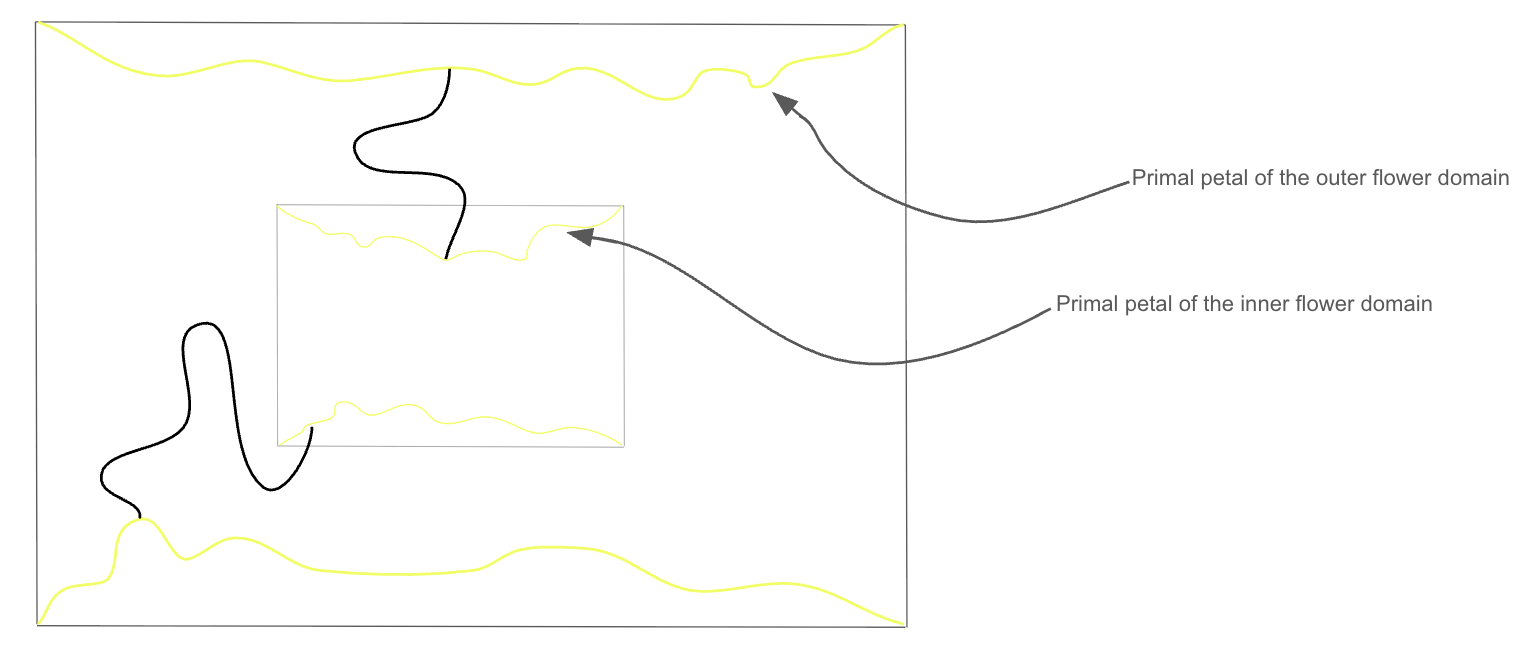}
\end{center}
\caption{\textit{A depiction of the connectivity event between the primal petals of inner and outer flower domains (depicted above in yellow) over $\textbf{Z}^2$ provided through the stopping times $\tau_{\mathrm{in}}$ and $\tau_{\mathrm{out}}$ of the revealment process introduced in \textbf{Definition} \textit{43}.}}
\end{figure}

\noindent To demonstrate how scaling relations can be formulated under the influence of an external field below we also straightforwardly demonstrate how connectivity events between ghost vertices can be formulated for $\textbf{P}_t {\tiny \big[} \cdot {\tiny \big]}$.

\bigskip

\noindent \textbf{Definition} \textit{44} (\textit{the probability measure for the dynamical, elliptic bootstrap percolation under the influence of an external field}). Define,

{\small

\begin{align*}
 \textbf{P}_{t, h} {\tiny \big[} \cdot {\tiny \big]}     \equiv  \big\{     \textbf{P}_{t} {\tiny \big[} \cdot {\tiny \big]}   \text{ } \textit{under the influence of an external field $h$}    \big\}       , 
\end{align*}

}

\noindent corresponding to the probability measure of the dynamical elliptic percolation model under the bootstrap under the influence of an external field $h$. Concretely, the probability measure is defined in the same manner as provided in \textbf{Definition} \textit{17}. Explicitly, the dynamical elliptic percolation model under the bootstrap under $h$ is defined through the objects (related to those introduced in [1] for the bootstrap percolation measure independently of an external field):

\begin{itemize}
    \item[$\bullet$] \textit{Initialization of the opinions from spins over sites of the plane in the presence of $h$}. Denote the opinions of a vertex over the plane before initializing $\sigma_0 {\tiny \big( x \big)}$ as the value of the spin in ${\tiny \big\{ \pm 1 \big\}}$. To initialize the set of opinions over the plane set all spins to be ${\tiny -1}$.

    \bigskip

      \item[$\bullet$] \textit{Choice of the rate function over the plane in the presence of $h$}. Denote the rate function, ${\tiny \lambda}$, where,

      {\small
      
      \begin{align*}
          {\tiny  \lambda \big( h \big)  :   \big\{ \pm 1 \big\}^{B ( 0 , 1)} }\longrightarrow \textbf{R}_{+}    , 
      \end{align*}

      }

      \noindent for the unit ball over the plane, ${\tiny B \big( 0 , 1 \big)}$ of unit radius centered about the origin ${\tiny 0}$.

      \bigskip

        \item[$\bullet$] \textit{Rotational invariance and monotonicity of the rate function}. The previously defined rate function in the item above is said to be rotationally invariant under the influence of the external field $h$ (ie, that the update rule given an angle of rotation in the plane is equal to the update function absent of the rotation) and monotone.  

        \bigskip

 \item[$\bullet$] \textit{Explicit definition of the image of the rate function}. The image ${\tiny \lambda \big( \tau_x \big( \sigma_t  \big( h \big) \big)    \big) }$ of the translation ${\tiny  \tau_x \big( \sigma_t \big( h \big)  \big) = \sigma_t \big( h \big)  - x }$ of the opinion of a spin $\sigma_t {\tiny \big( h \big)}$ at time $t$ takes the form,

{\small \[
     {\tiny \lambda \big( \tau_x \big( \sigma_t \big( h \big) \big)    \big) }   \equiv \left\{\!\begin{array}{ll@{}>{{}}l}
      \big\{ {\tiny \lambda \big( \tau_x \big( \sigma_t \big( h \big)  \big)    \big) = \lambda \big( \sigma_t \big( h \big)  - x    \big) = +  1   } \big\} \Longleftrightarrow   \big\{  {\tiny \sigma_t {\tiny \big( h \big) }   \equiv -1  }      \big\}   , \\ \\     \big\{ {\tiny \lambda \big( \tau_x \big( \sigma_t \big( h \big) \big)    \big) = \lambda \big( \sigma_t \big( h \big)  - x    \big) = + 1   } \big\} \Longleftrightarrow   \big\{  {\tiny \sigma_t   {\tiny \big( h \big) }  \equiv  + 1   }      \big\}       .  
\end{array}\right.
\]}

\bigskip 

 \item[$\bullet$] \textit{Time evolution through the choice of an infinitesimal generator}. Fix a local function ${\tiny f \equiv f \big( \sigma  , h \big) : \big\{ \pm 1 \big\}}^{\textbf{Z}^2} \longrightarrow \textbf{R}$. Denote an infinitesimal generator, ${\tiny \mathcal{L}}$, of the dynamical elliptic bootstrap percolation process with the action,

{\small

\begin{align*}
  {\tiny \mathcal{L} \cdot \big( f \big( \sigma \big(  h \big)   \big) \big)  \equiv  }  \underset{x \in \textbf{Z}^2}{\sum}     {\tiny \lambda \big( \tau_x \big( \sigma  , h \big) \big) \cdot}  \big\{  {\tiny f \big( \sigma^x , h  \big)  -   f \big( \sigma , h  \big)   } \big\}      , 
\end{align*}

}

 \noindent on ${\tiny f}$, where ${\tiny \big\{ \sigma^x \big( y , h  \big) = 1  \big\} \Longleftrightarrow \big\{ y =x\big\}}$ and ${\tiny \big\{  \sigma^x \big( y \big) = \sigma \big( y \big) \big\} }$ otherwise.

 \bigskip

 \item[$\bullet$] \textit{Quantification of the time dependent percolation probability}. Introduce the time-dependent threshold,

{\small

\begin{align*}
  {\tiny t_{c,h} \equiv {\mathrm{inf}} }\big\{ {\tiny t \in \big[ 0 , \infty \big) : } \text{ } \textbf{P}_{t,h} {\tiny \big[ 0  \overset{+}{\longleftrightarrow} \infty            \big] > 0   }    \big\}  ,  
\end{align*}

}

 \noindent corresponding to a quantification of the percolation threshold for dynamical elliptic bootstrap percolation under the influence of $h$.

\end{itemize}

\noindent \textbf{Properties of $\textbf{P}_{t,h} {\tiny \big[ \cdot \big]}$}. In addition to the properties that have previously been stated for $\textbf{P}_t {\tiny \big[ \cdot \big]}$, under the influence of an external field the above probability measure satisfies the following properties which straightforwardly relate the probability measures without, and with, the influence of an external field, respectively:

\begin{itemize}
    \item[$\bullet$] (i): \textit{Positive association through the Fortuin-Kestelyn-Ginibre lattice condition (ie, the FKG inequality)}. Fix two increasing events $A {\tiny \big( h \big)} \equiv A,B{\tiny \big( h \big)} \equiv B$ that are dependent upon the choice of an external field. One has,

    {\small

    \begin{align*}
     \textbf{P}_{t,h} {\tiny \big[ A \cap B \big]} \geq  \textbf{P}_{t,h} {\tiny \big[ A \big]} \textbf{P}_{t,h} {\tiny \big[  B]}  . \\ \tag{FKG-$h$} \\  
    \end{align*}
    
    }

\item[$\bullet$] (ii): \textit{Comparison between boundary conditions at fixed $t>0$}. One has the following stochastic domination between boundary conditions of dynamical elliptic percolation under the bootstrap that are all under boundary conditions in which all of the spins are $+$, in comparison to the boundary conditions in which all of the spins are $-$,

    {\small

    \begin{align*}
     \textbf{P}^+_{t,h} {\tiny \big[ A \big]}  \geq \textbf{P}^-_{t,h} {\tiny \big[ A \big]} . \\ \tag{$t,h$-CBC}  \\  
    \end{align*}
    
    }

\item[$\bullet$] (iii): \textit{Monotonicity with respect to time iff the times over which the bootstrap probability measure is supported belong to the rings of a Poissonian clock at which the update rule flips $-$ signs to $+$ signs}. Recall the increasing event introduced with the previous items above. Denote,

 {\small

    \begin{align*}
      \mathscr{T} \equiv       \big\{ t \in \textbf{R} : \textit{the time $t$ is a Poisson distributed variable for some $\lambda >0$} \big\}   , 
    \end{align*}
    
    }

\noindent corresponding to the set of Poisson distributed times at which the update rule $\lambda {\tiny \big( h \big)} \equiv \lambda_h$ (ie, $\lambda_h$ flips a site labeled with a $-$ sign to a $+$ sign after which the site is immutable) is activated from which one has,

    {\small

    \begin{align*}
     \textbf{P}^{\xi}_{\mathscr{T} / t,h} {\tiny \big[     A   \big]} \geq  \textbf{P}^{\xi}_{t,h} {\tiny \big[  A   \big]}   , \\ \tag{$t,h$-MON} \\ 
    \end{align*}
    
    }

\noindent where $\xi \in {\tiny \big\{ 0 , 1 , 0 \big/ 1 \big\}} \equiv {\tiny \big\{ + , - ,} \textit{Mixed} {\tiny\big\}}$.

\end{itemize}

\noindent \textbf{Definition} \textit{45} (\textit{a function for characterizing the microscopic mixing rate of the dynamical, elliptic bootstrap percolation model below $\underline{\chi}$, between $\underline{\chi}$ and $\textbf{L}$, and above $\textbf{L}$}). Due to the fact that there does not exist a constant for which,

{\small

\begin{align*}
  \textbf{L} \asymp \underline{\chi}   , 
\end{align*}

}

\noindent for characterizing scaling behavior of the mixing rate at multiple scales of interest for the dynamical elliptic percolation model under the bootstrap, introduce,

 \begin{figure}
\begin{center}
\includegraphics[width=0.5\columnwidth]{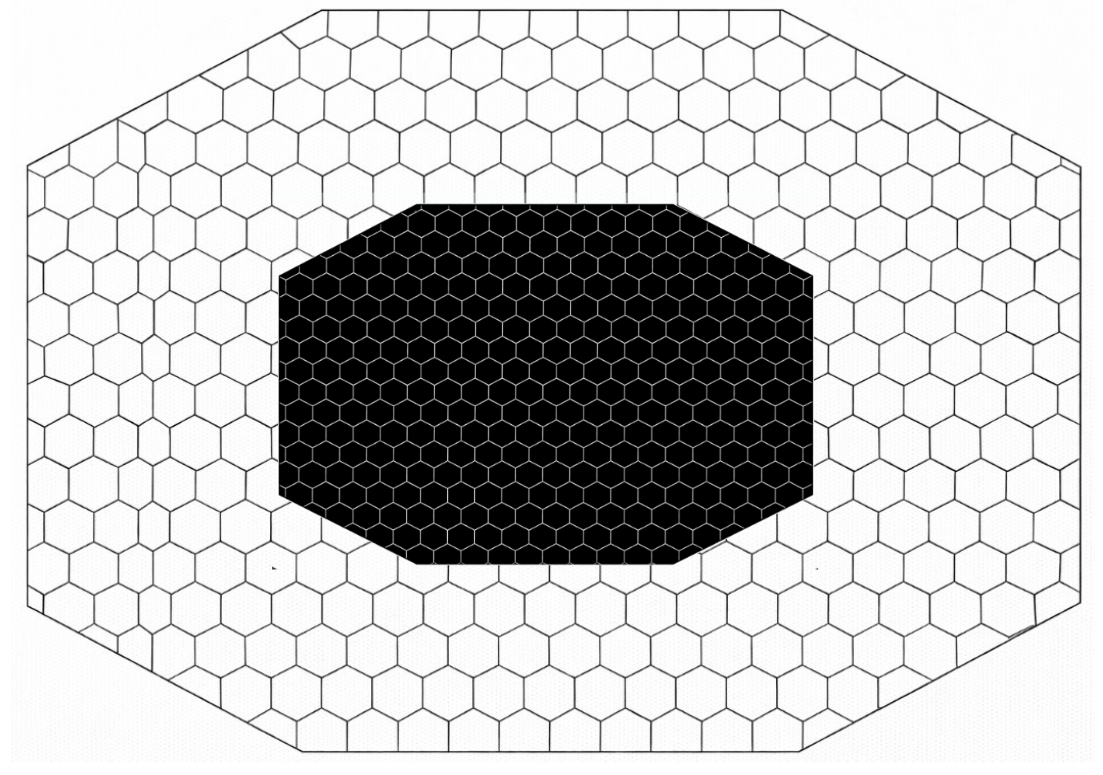}
\end{center}
\caption{\textit{A depiction of the finite volumes over which the petals of inner and outer flower domains, as stated in the next section, are considered.}}
\end{figure}

\bigskip 

{\small

\begin{align*}
      f_1 {\tiny \big(} t , R_1 , R_2 , R_3 {\tiny \big) }  \equiv           \left\{\!\begin{array}{ll@{}>{{}}l}
 \Delta_t {\tiny \big( }      R_1  {\tiny \big) } \textit{ for $1 \leq R_1 \leq \underline{\chi}$}, \\   \Delta_t {\tiny \big( }  R_2      {\tiny \big) } \textit{ for $\underline{\chi}  <  R_2 \leq \textbf{L}$} , \\   \Delta_t {\tiny \big( }    R_3    {\tiny \big) } \textit{ for $\textbf{L} <  R_3  $} . 
\end{array}\right.     
\end{align*}

}

\noindent To demonstrate ramifications of the above function for scaling and hyperscaling relations of bootstrap percolation that are not applicable in the dependent percolation setting for the planar Random-Cluster model that has been previously examined by Duminil-Copin and Manolescu, [11], specifically regarding the novel scaling relation (as a generalization of the exponents obtained from Kesten's scaling relations for independent Bernoulli percolation, [24]), 

{\small 

\begin{align*}
   \textit{Prob. of an edge $e$ being open} -     \textit{Prob. of an edge $e$ being closed}  =     n^{{\tiny -i \big( q \big)} }  ,  
\end{align*}

}

\noindent below we demonstrate how the 'influence of an edge' exponent  can be formulated across disparate length scales. As one could expect, the fact that the correlation and characteristic lengths for the bootstrap percolation setting are not equivalent to each other (ie, one scale can be upper and lower bounded up to a constant of the other scale), implies that there should exist additional scaling and hyperscaling behavior for the mixing rate. Beyond the mixing rate we also demonstrate how properties of the above $f_1$ can be leveraged for deducing that other scaling and hyperscaling behaviors of interest hold for the susceptibility, critical point, derivatives of the free energy, one arm events and four arm events.

\bigskip

\noindent \textbf{Definition} \textit{46} (\textit{formulation of the 'influence of an edge'
 exponents given the function $f$ in the previous definition for the macroscopic mixing rate}). Denote $N$ as the total number of edges in a bootstrap p percolation configuration distributed according to $\textbf{P}_t {\tiny \big[ } \cdot {\tiny \big]}$. For the events, 

 {\small
 
 \begin{align*}
 \bigg\{   \mathcal{E}_1 \equiv \big\{ \textit{the edge $e$ remains open up to time $t$} \big\}   ,  \mathcal{E}_2 \equiv  \big\{  \textit{updates from $\lambda$ up to time $t$}        \big\} \bigg\}  , 
 \end{align*}
 
 }

 \noindent introduce,

 {\small
 
 \begin{align*}
   \textbf{P}_t \big[  \mathcal{E}_1    \big| \mathcal{E}_2  \big]  - \textbf{P}_t \big[ \mathcal{E}^c_1    \big| \mathcal{E}_2 \big] \equiv           \left\{\!\begin{array}{ll@{}>{{}}l}
     N^{-i_1 {\tiny \big(} t {\tiny \big)}}  \textit{ for $1 \leq R_1 \leq \underline{\chi}$}   , \\      N^{-i_2 {\tiny \big(} t {\tiny \big)}}           \textit{ for $\underline{\chi}  <  R_2 \leq \textbf{L}$}         ,  \\    N^{-i_3 {\tiny \big(} t {\tiny \big)}}         \textit{ for $\textbf{L} <  R_3  $}    ,  
\end{array}\right.
 \end{align*}

 }

 \noindent corresponding to the 'influence of an edge' exponents $i_1$, $i_2$, $i_3$ for $1 \leq R_1 \leq \underline{\chi}$, $\underline{\chi}  <  R_2 \leq \textbf{L}$ and $\textbf{L} <  R_3  $, respectively.

 \bigskip

 \noindent \textbf{Definition} \textit{47} (\textit{formulation of the bootstrap scaling and hyperscaling relations outside of the critical window in the subcritical regime, within the critical window in the subcritical regime, within the critical window in the critical regime, and outside of the critical window in the supercritical regime}). For the critical window $\mathcal{W}$,
 
{\small

\begin{align*}
   \bigg[  {\mathrm{sup}}   \big\{ t \in \textbf{R}_{+} : \textbf{P}_t \big[ \mathcal{C}^*  {\tiny \big( } 3 n , n {\tiny \big) } \big]     > 1 -   c_{10} \textit{ for some $n \geq 1$}     \big\}       ,            {\mathrm{inf}}   \big\{ t \in \textbf{R}_{+} : \textbf{P}_t \big[ \mathcal{C} {\tiny \big( } 3 n , n {\tiny \big) } \big]     > 1 - c_{10} \end{align*}

   \begin{align*}
\textit{ for some $n \geq 1$}     \big\}      \bigg]  =  {\tiny \big[ }        \mathcal{W}_- {\tiny \big( } t {\tiny \big)}  , \mathcal{W}_+ {\tiny \big( } t {\tiny \big)}    {\tiny \big]}  \equiv   {\tiny \big[ }        \mathcal{W}_-   , \mathcal{W}_+  {\tiny \big]}
\end{align*}

}

\noindent and the following four piece-wise defined functions,

{\small

\begin{align*}
  f_{2,1} {\tiny \big(} T , R_1 , R_2 , R_3 {\tiny \big) }  = f_{2,2} {\tiny \big(} T , R_1 , R_2 , R_3 {\tiny \big) }  = f_{2,3} {\tiny \big(} T , R_1 , R_2 , R_3 {\tiny \big) }  \equiv                   \left\{\!\begin{array}{ll@{}>{{}}l}
     \theta_T  \equiv \textbf{P}_T {\tiny \big[} 0 \overset{+}{\longleftrightarrow} + \infty {\tiny \big]}      , \\               \chi_T        ,  \\               \Delta_T {\tiny \big(}  R_1 , R_2 , R_3 {\tiny \big) }   ,  
\end{array}\right.    , \end{align*}

\begin{align*} f_{3,1} {\tiny \big(} T^{\prime} , R_1 , R_2 , R_3 {\tiny \big) }  = f_{3,2} {\tiny \big(} T^{\prime} , R_1 , R_2 , R_3 {\tiny \big) }  = f_{3,3} {\tiny \big(} T^{\prime}  , R_1 , R_2 , R_3 {\tiny \big) }  \equiv                        \left\{\!\begin{array}{ll@{}>{{}}l}
             \theta_{T^{\prime}}   \equiv \textbf{P}_{T^{\prime}}  {\tiny \big[} 0 \overset{+}{\longleftrightarrow} + \infty {\tiny \big]}      , \\               \chi_{T^{\prime}}         ,  \\               \Delta_{T^{\prime}} {\tiny \big(} R_1 , R_2 , R_3 {\tiny \big) }  ,  
\end{array}\right.     , \end{align*}

\begin{align*} f_{4,1} {\tiny \big(} t_c  , R_1 , R_2 , R_3 {\tiny \big) }  = f_{4,2} {\tiny \big(} t_c  , R_1 , R_2 , R_3 {\tiny \big) }  = f_{4,3} {\tiny \big(} t_c  , R_1 , R_2 , R_3 {\tiny \big) }  \equiv             \left\{\!\begin{array}{ll@{}>{{}}l}
         \theta_{t_c}   \equiv \textbf{P}_{t_c}  {\tiny \big[} 0 \overset{+}{\longleftrightarrow} + \infty {\tiny \big]}      , \\               \chi_{t_c}         ,  \\               \Delta_{t_c} {\tiny \big(}  R_1 , R_2 , R_3 {\tiny \big) }    ,  
\end{array}\right.             ,  \end{align*}

\begin{align*}       f_{5,1} {\tiny \big(} T^{\prime\prime} , R_1 , R_2 , R_3 {\tiny \big) }  = f_{5,2} {\tiny \big(} T^{\prime\prime} , R_1 , R_2 , R_3 {\tiny \big) }  = f_{5,3} {\tiny \big(} T^{\prime\prime}  , R_1 , R_2 , R_3 {\tiny \big) }  \equiv               \left\{\!\begin{array}{ll@{}>{{}}l}
           \theta_{T^{\prime\prime}}   \equiv \textbf{P}_{T^{\prime\prime}}  {\tiny \big[} 0 \overset{+}{\longleftrightarrow} + \infty {\tiny \big]}      , \\               \chi_{T^{\prime\prime}}         ,  \\               \Delta_{T^{\prime\prime}} {\tiny \big(}  R_1 , R_2 , R_3 {\tiny \big) }    ,   
\end{array}\right.       ,
\end{align*}

\begin{align*}       f_{6,1} {\tiny \big(} T^{\prime\prime\prime} , R_1 , R_2 , R_3 {\tiny \big) }  = f_{6,2} {\tiny \big(} T^{\prime\prime\prime} , R_1 , R_2 , R_3 {\tiny \big) }  = f_{6,3} {\tiny \big(} T^{\prime\prime\prime}  , R_1 , R_2 , R_3 {\tiny \big) }  \equiv               \left\{\!\begin{array}{ll@{}>{{}}l}
           \theta_{T^{\prime\prime\prime}}   \equiv \textbf{P}_{T^{\prime\prime\prime}}  {\tiny \big[} 0 \overset{+}{\longleftrightarrow} + \infty {\tiny \big]}      , \\               \chi_{T^{\prime\prime\prime}}         ,  \\               \Delta_{T^{\prime\prime\prime}} {\tiny \big(}  R_1 , R_2 , R_3 {\tiny \big) }    ,   
\end{array}\right.       ,
\end{align*}

}

 \noindent introduce,

{\small

\begin{align*}
      f_2 {\tiny \big(} T , R_1 , R_2 , R_3 {\tiny \big) }  \equiv           \left\{\!\begin{array}{ll@{}>{{}}l}
f_{2,1} {\tiny \big(} T , R_1 , R_2 , R_3 {\tiny \big) } \textit{ for $1 \leq R_1 \leq \underline{\chi}$},  \\                f_{2,2} {\tiny \big(} T , R_1 , R_2 , R_3 {\tiny \big) } \textit{ for $\underline{\chi}  <  R_2 \leq \textbf{L}$} , \\        f_{2,3}  {\tiny \big(} T , R_1 , R_2 , R_3 {\tiny \big) }           \textit{ for $\textbf{L} <  R_3  $} , 
\end{array}\right.          \asymp             \left\{\!\begin{array}{ll@{}>{{}}l}
F_{2,1} {\tiny \big(} T , R_1 , R_2 , R_3 {\tiny \big) } \textit{ for $1 \leq R_1 \leq \underline{\chi}$},  \\                F_{2,2} {\tiny \big(} T , R_1 , R_2 , R_3 {\tiny \big) } \textit{ for $\underline{\chi}  <  R_2 \leq \textbf{L}$} , \\         F_{2,3}  {\tiny \big(} T , R_1 , R_2 , R_3 {\tiny \big) }           \textit{ for $\textbf{L} <  R_3  $} , 
\end{array}\right.          
\end{align*}

\begin{align*}
  \equiv F_2   {\tiny \big(} T  , R_1 , R_2 , R_3 {\tiny \big) }  ,
\end{align*}

}

{\small

\begin{align*}
      f_3 {\tiny \big(} T^{\prime} , R_1 , R_2 , R_3 {\tiny \big) }  \equiv           \left\{\!\begin{array}{ll@{}>{{}}l}
  f_{3,1} {\tiny \big(} T^{\prime} , R_1 , R_2 , R_3 {\tiny \big) }   \textit{ for $1 \leq R_1 \leq \underline{\chi}$},  \\             f_{3,2} {\tiny \big(} T^{\prime} , R_1 , R_2 , R_3 {\tiny \big) }    \textit{ for $\underline{\chi}  <  R_2 \leq \textbf{L}$} , \\    f_{3,3} {\tiny \big(} T^{\prime} , R_1 , R_2 , R_3 {\tiny \big) }                  \textit{ for $\textbf{L} <  R_3  $} , 
\end{array}\right.      \asymp     \left\{\!\begin{array}{ll@{}>{{}}l}
  F_{3,1} {\tiny \big(} T^{\prime} , R_1 , R_2 , R_3 {\tiny \big) }   \textit{ for $1 \leq R_1 \leq \underline{\chi}$},  \\             F_{3,2} {\tiny \big(} T^{\prime} , R_1 , R_2 , R_3 {\tiny \big) }    \textit{ for $\underline{\chi}  <  R_2 \leq \textbf{L}$} , \\    F_{3,3} {\tiny \big(} T^{\prime} , R_1 , R_2 , R_3 {\tiny \big) }                  \textit{ for $\textbf{L} <  R_3  $} , 
\end{array}\right.       
\end{align*}

\begin{align*}
  \equiv F_3   {\tiny \big(} T^{\prime} , R_1 , R_2 , R_3 {\tiny \big) }  ,
\end{align*}

}

{\small

\begin{align*}
     f_4 {\tiny \big(} t_c  , R_1 , R_2 , R_3 {\tiny \big) }  \equiv           \left\{\!\begin{array}{ll@{}>{{}}l}
   f_{4,1} {\tiny \big(} t_c  , R_1 , R_2 , R_3 {\tiny \big) }  \textit{ for $1 \leq R_1 \leq \underline{\chi}$},  \\     f_{4,2} {\tiny \big(} t_c  , R_1 , R_2 , R_3 {\tiny \big) }           \textit{ for $\underline{\chi}  <  R_2 \leq \textbf{L}$} ,  \\     f_{4,3} {\tiny \big(} t_c  , R_1 , R_2 , R_3 {\tiny \big) }               \textit{ for $\textbf{L} <  R_3  $} , 
\end{array}\right.     \asymp    \left\{\!\begin{array}{ll@{}>{{}}l}
   F_{4,1} {\tiny \big(} t_c  , R_1 , R_2 , R_3 {\tiny \big) }  \textit{ for $1 \leq R_1 \leq \underline{\chi}$},  \\      F_{4,2} {\tiny \big(} t_c  , R_1 , R_2 , R_3 {\tiny \big) }           \textit{ for $\underline{\chi}  <  R_2 \leq \textbf{L}$} ,  \\     F_{4,3} {\tiny \big(} t_c  , R_1 , R_2 , R_3 {\tiny \big) }               \textit{ for $\textbf{L} <  R_3  $} , 
\end{array}\right.    
\end{align*}

\begin{align*}
  \equiv F_4   {\tiny \big(} t_c  , R_1 , R_2 , R_3 {\tiny \big) }  ,
\end{align*}

}

{\small

\begin{align*}
     f_5 {\tiny \big(} T^{\prime\prime} , R_1 , R_2 , R_3 {\tiny \big) }  \equiv           \left\{\!\begin{array}{ll@{}>{{}}l}
   f_{5,1} {\tiny \big(} T^{\prime\prime} , R_1 , R_2 , R_3 {\tiny \big) }  \textit{ for $1 \leq R_1 \leq \underline{\chi}$},  \\     f_{5,2} {\tiny \big(} T^{\prime\prime} , R_1 , R_2 , R_3 {\tiny \big) }           \textit{ for $\underline{\chi}  <  R_2 \leq \textbf{L}$} ,  \\     f_{5,3} {\tiny \big(} T^{\prime\prime} , R_1 , R_2 , R_3 {\tiny \big) }               \textit{ for $\textbf{L} <  R_3  $} , 
\end{array}\right.     \asymp    \left\{\!\begin{array}{ll@{}>{{}}l}
   F_{5,1} {\tiny \big(} T^{\prime\prime} , R_1 , R_2 , R_3 {\tiny \big) }  \textit{ for $1 \leq R_1 \leq \underline{\chi}$},  \\      F_{5,2} {\tiny \big(}T^{\prime\prime}  , R_1 , R_2 , R_3 {\tiny \big) }           \textit{ for $\underline{\chi}  <  R_2 \leq \textbf{L}$} ,  \\     F_{5,3} {\tiny \big(} T^{\prime\prime}  , R_1 , R_2 , R_3 {\tiny \big) }               \textit{ for $\textbf{L} <  R_3  $} , 
\end{array}\right.   
\end{align*}

\begin{align*}
  \equiv F_5   {\tiny \big(} T^{\prime\prime} , R_1 , R_2 , R_3 {\tiny \big) }  ,
\end{align*}

}

{\small

\begin{align*}
     f_6 {\tiny \big(} T^{\prime\prime\prime} , R_1 , R_2 , R_3 {\tiny \big) }  \equiv           \left\{\!\begin{array}{ll@{}>{{}}l}
   f_{6,1} {\tiny \big(} T^{\prime\prime\prime} , R_1 , R_2 , R_3 {\tiny \big) }  \textit{ for $1 \leq R_1 \leq \underline{\chi}$},  \\     f_{6,2} {\tiny \big(} T^{\prime\prime\prime} , R_1 , R_2 , R_3 {\tiny \big) }           \textit{ for $\underline{\chi}  <  R_2 \leq \textbf{L}$} ,  \\     f_{6,3} {\tiny \big(} T^{\prime\prime\prime} , R_1 , R_2 , R_3 {\tiny \big) }               \textit{ for $\textbf{L} <  R_3  $} , 
\end{array}\right.     \asymp    \left\{\!\begin{array}{ll@{}>{{}}l}
   F_{6,1} {\tiny \big(} T^{\prime\prime\prime} , R_1 , R_2 , R_3 {\tiny \big) }  \textit{ for $1 \leq R_1 \leq \underline{\chi}$},  \\      F_{6,2} {\tiny \big(}T^{\prime\prime\prime}  , R_1 , R_2 , R_3 {\tiny \big) }           \textit{ for $\underline{\chi}  <  R_2 \leq \textbf{L}$} ,  \\     F_{6,3} {\tiny \big(} T^{\prime\prime\prime}  , R_1 , R_2 , R_3 {\tiny \big) }               \textit{ for $\textbf{L} <  R_3  $} , 
\end{array}\right.   
\end{align*}

\begin{align*}
  \equiv F_6   {\tiny \big(} T^{\prime\prime\prime} , R_1 , R_2 , R_3 {\tiny \big) }  ,
\end{align*}

}

\noindent corresponding to functions for the scaling relations given $T < \mathcal{W}_-$, the scaling relations given $T^{\prime} \in {\tiny \big[} \mathcal{W}_- , \mathcal{W}_+ {\tiny \big]}$, the scaling relations given $t_c \in {\tiny \big[} \mathcal{W}_-, \mathcal{W}_+ {\tiny \big]}$, the scaling relations given $T^{\prime\prime} > t_c$ so that $T^{\prime\prime} \cap {\tiny \big[} \mathcal{W}_-, \mathcal{W}_+ {\tiny \big]} \neq \emptyset$ and the scaling relations given $T^{\prime\prime\prime} > \mathcal{W}_+$, respectively, with each above piecewise defined function having support over the three length scales provided in \textbf{Definition} \textit{45} (recall that "$\asymp$" is understood as being used in the same way as in previous statements). Below we illustrate how the susceptibility (denoted above with $\chi$), from properties of the cluster in bootstrap percolation, differs from the cluster encounters in FK percolation.

\bigskip

\noindent To distinguish how the connectivity events,

{\small

\begin{align*}
  \textbf{P}_t {\tiny \big[}   0 \longleftrightarrow \Lambda_{\underline{\chi}}      {\tiny \big]}  , \\  \\  \textbf{P}_t {\tiny \big[}  0 \longleftrightarrow \Lambda_{\textbf{L}}     {\tiny \big]}   , 
\end{align*}

}

\noindent at the respective scales of the characteristic and correlation lengths differ, from the boxes $\Lambda_{\underline{\chi}}$ and $\Lambda_{\textbf{L}}$ situated at $\underline{\chi}$ and $\textbf{L}$, in addition to the intermediate scale,

{\small

\begin{align*}
    \textbf{P}_t {\tiny \big[}  \Lambda_{\underline{\chi}}  \longleftrightarrow \Lambda_{\textbf{L}}     {\tiny \big]}   , 
\end{align*}

}

\noindent between $\underline{\chi}$ and $\textbf{L}$ we define the following objects before stating the Main Results. Besides demonstrating, as above with \textbf{Definition} \textit{47}, how the scaling and hyperscaling relations are expected to behave to the left (resp. right) regions, corresponding to the subcritical (resp. supercritical) points of the critical window it is essential to also distinguish how the scaling relation corresponding to the susceptibility for bootstrap percolation differs from that of the planar Random-Cluster model.

The remaining definitions in this section before stating the main results are oriented towards characterizing how time-dependent behaviors in the bootstrap percolation setting are related to the ratios,

{\small

\begin{align*}
\mathscr{R}_{2,4} \equiv  \underset{t \longrightarrow t_c}{\mathrm{lim}} \bigg\{ \frac{F_2 {\tiny \big(} t , R_1 , R_2 , R_3 {\tiny \big)}}{F_4 {\tiny \big(} t_c, R_1 , R_2 , R_3 {\tiny \big)}} \bigg\} \propto \frac{F_2}{F_4} , \\ \\ \mathscr{R}_{3,4} \equiv  \underset{t^{\prime} \longrightarrow t_c}{\mathrm{lim}} \bigg\{ \frac{ F_3   {\tiny \big(} t^{\prime} , R_1 , R_2 , R_3 {\tiny \big) }  }{F_4 {\tiny \big(} t_c, R_1 , R_2 , R_3 {\tiny \big)}} \bigg\} \propto \frac{F_3}{F_4} , \\ \\  \mathscr{R}_{5,4} \equiv  \underset{t^{\prime\prime} \longrightarrow t_c}{\mathrm{lim}} \bigg\{ \frac{ F_5   {\tiny \big(} t^{\prime\prime} , R_1 , R_2 , R_3 {\tiny \big) } }{F_4 {\tiny \big(} t_c, R_1 , R_2 , R_3 {\tiny \big)}} \bigg\}  \propto \frac{F_5}{F_4} , \\ \\ \mathscr{R}_{6,4} \equiv \underset{t^{\prime\prime\prime} \longrightarrow t_c}{\mathrm{lim}} \bigg\{ \frac{ F_6   {\tiny \big(} t^{\prime\prime\prime} , R_1 , R_2 , R_3 {\tiny \big) } }{F_4 {\tiny \big(} t_c, R_1 , R_2 , R_3 {\tiny \big)}} \bigg\} \propto \frac{F_6}{F_4} ,  
\end{align*}

}

\noindent of the scaling relations outside or near ${\tiny \big[ } \mathcal{W}_- , \mathcal{W}_+ {\tiny \big]}$ defined in terms of the $F_2, F_3, F_4, F_5, F_6$ provided in \textbf{Definition} \textit{47}.

\bigskip

\noindent \textbf{Definition} \textit{48} (\textit{the susceptibility of a cluster in dynamical elliptic percolation under the bootstrap, unlike the cluster of dependent percolation for the planar Random-Cluster model, depends upon the state of neighboring vertices}). Introduce,

{\small

\begin{align*}
   \chi_t \equiv         \textbf{P}_t \big[  \big| C \big|    \cdot   \textbf{1} \big\{ \big| C \big| < + \infty \text{ } \textit{after all updates dictated by $\lambda$ up to time $t$} \big\}   \big]      , 
\end{align*}

}

\noindent corresponding to the susceptibility of the bootstrap percolation process.  

\noindent Lastly, we define the critical exponents associated with the systems of scaling relations at $T$, $T^{\prime}$, $t_c$, $T^{\prime\prime}$ and $T^{\prime\prime\prime}$ from \textbf{Definition} \textit{47}.

\bigskip

\noindent \textbf{Definition} \textit{49} (\textit{scaling exponents for dynamical elliptic percolation under the bootstrap}). At the critical threshold $t_c$ of the dynamical elliptic percolation model under the bootstrap introduce,

{\small

\begin{align*}
   \pi^t_{1}  {\tiny \big(}  R {\tiny \big)} = R^{-\xi_1 ( t ) + o (1) } \text{ } \textit{as $t^+ \longrightarrow t_c$} , \end{align*}

   \begin{align*}    \pi^t_{4}  {\tiny \big(}  R {\tiny \big)}  = R^{-\xi_4 ( t )  + o (1)  }   \text{ } \textit{as $t^+ \longrightarrow t_c$} , \end{align*}

\begin{align*} \underline{\chi} {\tiny \big(} t {\tiny \big)} =    {\tiny \big|     } t - t_c     {\tiny \big|}^{\gamma_1  + o (1)  }    \text{ } \textit{as $t^+ \longrightarrow t_c$}      , 
\end{align*} 

\begin{align*} \textbf{L} {\tiny \big(} t {\tiny \big)} =    {\tiny \big|     } t - t_c     {\tiny \big|}^{\gamma_2  + o (1)  }  \text{ } \textit{as $t^+ \longrightarrow t_c$}   , 
\end{align*} 

      \begin{align*} \theta_t = {\tiny \big(} t - t_c {\tiny \big)}^{\beta ( t )  + o (1)  } \text{ } \textit{as $t^+ \longrightarrow t_c$}   , 
\end{align*}

 \begin{figure}
\begin{center}
\includegraphics[width=0.7\columnwidth]{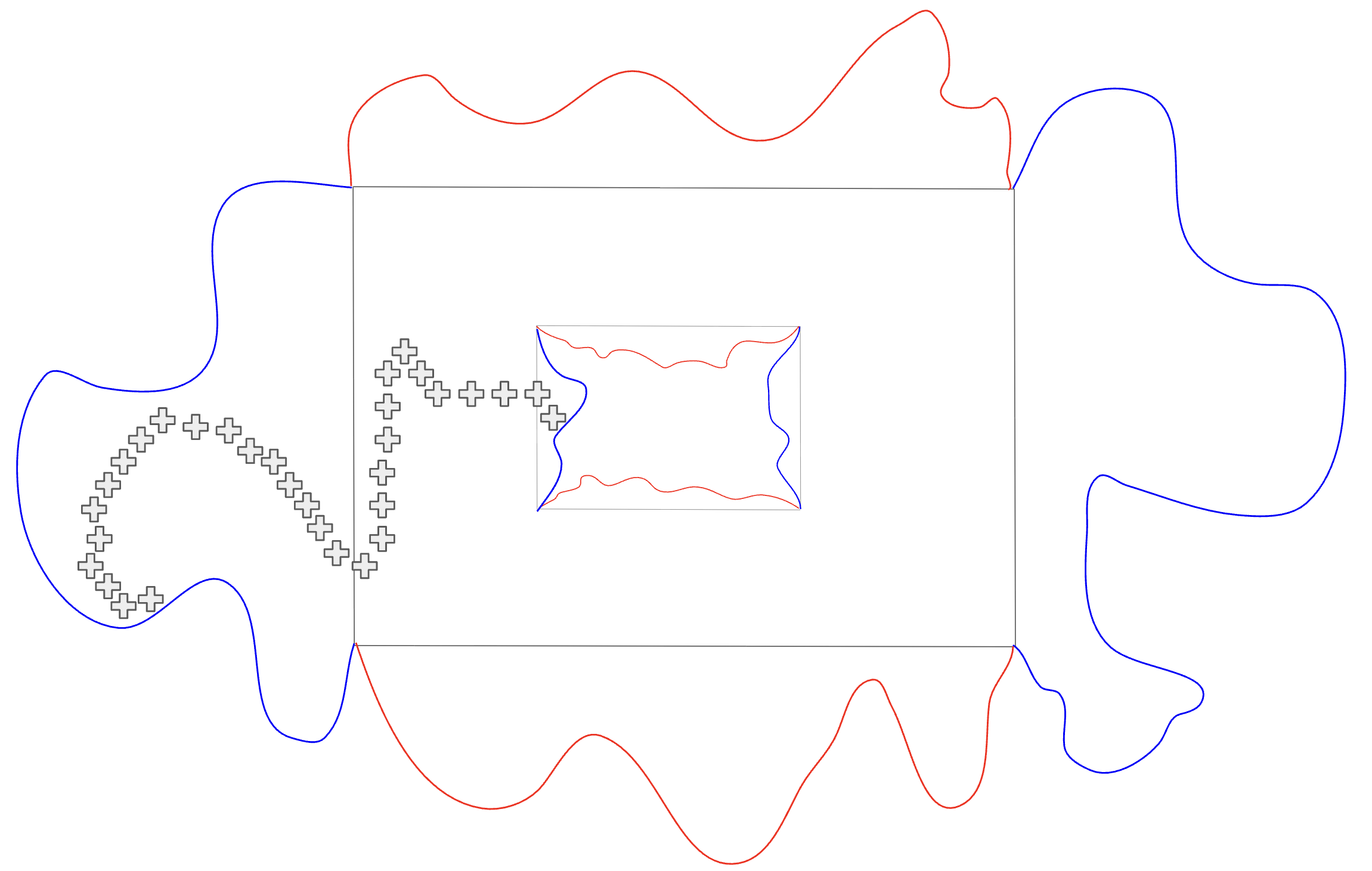}
\end{center}
\caption{\textit{A depiction of a bootstrap percolation configuration consisting of a $+$ connected component between the primal petals of an inner and outer flower domain, as considered through the statement of the Main Results in the next section.}}
\end{figure}

   \begin{align*}  \Delta_{t_c} {\tiny \big(} R {\tiny \big)} =  \left\{\!\begin{array}{ll@{}>{{}}l}
     N^{-i_1 {\tiny \big(} t_c {\tiny \big)}}  \textit{ for $1 \leq R_1 \leq \underline{\chi}$}   , \\      N^{-i_2 {\tiny \big(} t_c  {\tiny \big)}}           \textit{ for $\underline{\chi}  <  R_2 \leq \textbf{L}$}         ,  \\    N^{-i_3 {\tiny \big(} t_c  {\tiny \big)}}         \textit{ for $\textbf{L} <  R_3  $}    ,  
\end{array}\right.     , \\ \tag{$\textbf{Definition} \text{ } \textit{46}$}\end{align*}

   \begin{align*} \chi_{t} = {\tiny \big(} t - t_c {\tiny \big)}  \text{ } \textit{as $t^+ \longrightarrow t_c$}  , \end{align*}
   
\begin{align*} \textbf{P}_t {\tiny \big[}   0 \overset{+}{\longleftrightarrow}  \textbf{g}  {\tiny \big]} =  h \text{ } \textit{as $t^+ \longrightarrow t_c$}  , \end{align*}

}

\noindent corresponding to the \textit{critical} exponents for a ghost vertex $\textbf{g}$.

\subsection{Statement of Main Results}

\noindent We first state main results concerning the bootstrap percolation model, after which similar results removing time-dependent defects introduced by the update rule hold for Glauber dynamics of the Ising model.

\subsubsection{Dynamical elliptic percolation under the bootstrap}

\noindent We formulate the following results on scaling relations on the three scales of interest identified in the previous section. The fact that there is a discrepancy between the characteristic and correlation lengths for the bootstrap percolation model raises several implications for the derivatives of increasing events, and several related quantities, considered by Duminil-Copin and Manolescu in [11,12].

\bigskip

\noindent \boxed{\textbf{Theorem}\text{ }  \textit{3.3.1.0}}  (\textit{there does not exist two constants, one of which is used for an upper bound and the second for a lower bound, for which the characteristic and correlation lengths of dynamical elliptic percolation under the bootstrap constitute a bounded ratio}). There does not exist a constant for which,

 {\small
 
\begin{align*}
    \textbf{L} \asymp  \underline{\chi} . 
\end{align*}

 }

\bigskip

\noindent \boxed{\textbf{Theorem}\text{ }  \textit{3.3.1.1}}  (\textit{properties of the time-dependent covariance function for dynamical elliptic percolation under the bootstrap, specifically from the perspective of the mixing rate, quasimultiplicativity, stability and pivotality}). Recall the following respective critical windows for dynamical elliptic percolation under the bootstrap and Glauber dynamics of the Ising model, respectively: 
 
\begin{itemize}

\item[$\bullet$] \underline{\text{Alves, Amir, Baldasso and Teixeira's first critical window}}

{\small \begin{align*}
   \bigg[  {\mathrm{sup}}   \big\{ t \in \textbf{R}_{+} : \textbf{P}_t \big[ \mathcal{C}^*  {\tiny \big( } 3 n , n {\tiny \big) } \big]     > 1 -   c_{10} \textit{ for some $n \geq 1$}     \big\}       ,            {\mathrm{inf}}   \big\{ t \in \textbf{R}_{+} : \textbf{P}_t \big[ \mathcal{C} {\tiny \big( } 3 n , n {\tiny \big) } \big]     > 1 - c_{10} \end{align*}

   \begin{align*}
\textit{ for some $n \geq 1$}     \big\}      \bigg]  =  {\tiny \big[ }        \mathcal{W}_- {\tiny \big( } t {\tiny \big)}  , \mathcal{W}_+ {\tiny \big( } t {\tiny \big)}    {\tiny \big]}  \equiv   {\tiny \big[ }        \mathcal{W}_-   , \mathcal{W}_+  {\tiny \big]} , 
\end{align*}

\item[$\bullet$] \underline{\text{Alves, Amir, Baldasso and Teixeira's second critical window}}
 
\begin{align*}
 \bigg[  \mathrm{sup} \big\{ {\tiny p \in \big[ 0 , 1 \big] :   } \textbf{P}_p \big[ {\tiny \mathcal{C} \big( n , n \big)  } \big]   {\tiny < c_{13} }    \big\}        ,    \mathrm{sup} \big\{ {\tiny  p \in \big[ 0 , 1 \big] : }     \textbf{P}_p \big[  {\tiny \mathcal{C} \big( n , n \big) } \big]   {\tiny > 1 - c_{13}  }     \big\}        \bigg]  
  =   {\tiny \big[} \mathscr{W}_- {\tiny \big(} n {\tiny \big)} ,  \mathscr{W}_+ {\tiny \big(} n {\tiny \big)} {\tiny \big]}  \end{align*}

 \begin{align*} \equiv  {\tiny \big[} \mathscr{W}_- , \mathscr{W}_+  {\tiny \big]}      . 
\end{align*}

}

 \end{itemize} } 
 
 \noindent Fix the nondecreasing events $A_t \equiv  \mathscr{C} {\tiny \big( \mathscr{D} {\tiny \big( R \big)}  , \lambda \big)}$, $A_{\rho} \equiv  \mathscr{C} {\tiny \big( \mathscr{D} {\tiny \big( R \big)} \big)} $ corresponding to the crossing events across a quad $\mathscr{D}$ at scale $R$ with four demarcated boundary points $a,b,c,d$ subject to the update rule $\lambda$ for the dynamical elliptic percolation model under the bootstrap, and for Glauber dynamics of the Ising model independently of $\lambda$, respectively. The covariance function $\mathrm{Cov}^{\beta}_t {\tiny \big[ \cdot , \cdot \big]} \equiv \mathrm{Cov}_t {\tiny \big[ \cdot , \cdot \big]}$ at inverse temperature $\beta >0$,

 {\small
 
 \begin{align*} 
     \mathrm{Cov}_t  \big[     \Sigma {\tiny  \big( t \big) } ,         A_t       \big] \equiv    \mathrm{Cov}_t  \bigg[  \bigg\{ \underset{x \in V ( \textbf{Z}^2 )}{\prod} \sigma_{\rho,x } {\tiny \big( \tau  \big)} \bigg\}  \cdot  \textbf{1} \big\{    \textit{$x$ does not already have a '$+1$' label at any} \\ \textit{of the times $t$ of the update rule $\lambda$}         \big\}  ,         A_t      \bigg]     ,
 \end{align*}

 }

 \noindent between the set of spins $\Sigma {\tiny \big( t \big)}$ for each $t \geq 0$ and $A_t$ for the dynamical elliptic percolation model under the bootstrap, as well as the covariance function $\mathrm{Cov}^{\beta}_{\rho} {\tiny \big[ \cdot , \cdot \big]} \equiv \mathrm{Cov}_{\rho} {\tiny \big[ \cdot , \cdot \big]}$ at inverse temperature $\beta >0$, 
 
{\small

\begin{align*}
     \mathrm{Cov}_{\rho}  \big[     \Sigma ,         A_{\rho}      \big] \equiv    \mathrm{Cov}_{\rho}  \bigg[  \underset{x \in V ( \textbf{Z}^2 )}{\prod} \sigma_{\rho} {\tiny \big( x \big)}  ,         A_{\rho}       \bigg]         , 
\end{align*}

}

 \noindent between the set of spins $\Sigma$ and $A_{\rho}$ for Glauber dynamics of the Ising model satisfy the following properties:

 \begin{itemize}
 
 \item[$\bullet$] \textbf{(i)}: \textit{Time-dependent relation between the covariance function and the macroscopic mixing rate}. Take some $\mathcal{C}>0$ sufficiently small. For $\rho {\tiny \big( t \big)} \in {\tiny \big[ \mathcal{W}_- , \mathcal{W}_+ \big]}$ and $1 \leq \textbf{L} \leq R$, one has that,

 {\small

\begin{align*}
    \mathrm{Cov}_t  \big[   \sigma_{\rho,x} {\tiny \big( \tau  \big)}   \cdot  \textbf{1} \big\{    \textit{$x$ does not already have a '$+1$' label at any of the times $t$ of the}     \end{align*}

    \begin{align*}     \textit{update rule $\lambda$}                \big\}  ,         A_t       \big]  \asymp             \mathrm{Cov}_{\rho}  \big[  \underset{x \in V ( \textbf{Z}^2 )}{\prod} \sigma_{\rho} {\tiny \big( x \big)}  ,         A_{\rho}       \big]   \asymp           \mathrm{exp} \bigg( - \mathcal{C} \cdot    \mathrm{inf} \bigg\{     \omega_{\underline{\chi}} \cdot \textbf{1} \big\{ \omega_{\underline{\chi}} \in   \mathscr{C} \big(  \mathscr{D} {\tiny \big(}   \underline{\chi} {\tiny \big) } , \lambda  \big)  \big\}  ,  \end{align*}

  \begin{align*}   \omega_{\textbf{L} / \underline{\chi}}  \cdot \textbf{1} \big\{ \omega \in   \mathscr{C} \big(  \mathscr{D} {\tiny \big(}     \textbf{L} \big/ \underline{\chi} {\tiny \big) } , \lambda    \big)         \big\}   \big) ,  \omega_{\textbf{L} \cdot \underline{\chi}} \cdot  \textbf{1} \big\{ \omega \in   \mathscr{C} \big(  \mathscr{D} {\tiny \big(}     \textbf{L} \cdot \underline{\chi}   {\tiny \big)} , \lambda   \big)       \big\}   \big)         \bigg\}^3            \bigg)         ,
\end{align*} 

}

\noindent where,

{\small

\begin{align*}
  \left\{\!\begin{array}{ll@{}>{{}}l}
       \omega_{\underline{\chi}}        \equiv   \textit{Bootstrap percolation with support over the scale $\underline{\chi}$}  , \\ \\   \omega_{\textbf{L} / \underline{\chi}}       \equiv     \textit{Bootstrap percolation with support over the scale $\textbf{L} \big/ \underline{\chi}$}       , \\ \\   \omega_{\textbf{L} \cdot \underline{\chi}}            \equiv   \textit{Bootstrap percolation with support over the scale $\textbf{L} \cdot  \underline{\chi}$}   . 
 \end{array}\right.  
\end{align*}

}

  \item[$\bullet$] \textbf{(ii)}: \textit{The quasimultiplicativity property of the bootstrap percolation model can be expressed as a factorization of the microscopic and macroscopic mixing rates given the choice of a density parameter within the critical window}. For $\rho {\tiny \big( t \big)} \in {\tiny \big[ \mathcal{W}_- , \mathcal{W}_+ \big]}$ and $1 \leq r  \leq \textbf{L} \leq R$,  

{\small

\begin{align*}
      \Delta_{\rho ( t )} {\tiny \big(} r     {\tiny \big)}   \Delta_{\rho ( t )}  {\tiny \big(} r  , R    {\tiny \big)}  \asymp    \Delta_{\rho } {\tiny \big(} r     {\tiny \big)}   \Delta_{\rho }  {\tiny \big(} r  , R    {\tiny \big)}    \asymp     \Delta_{\rho}  {\tiny \big(}  R    {\tiny \big)}    \asymp     \Delta_{\rho ( t )}  {\tiny \big(}  R    {\tiny \big)}    .
\end{align*} 

}

 \item[$\bullet$] \textbf{(iii)}: \textit{The stability property above the characteristic length of dynamical elliptic percolation under the bootstrap, as opposed to stability property below the characteristic length for FK percolation of the planar Random-Cluster model}. Fix $\rho_1 {\tiny \big( t \big)} \neq \rho_2 {\tiny \big( t \big)} \in {\tiny \big[ \mathcal{W}_- , \mathcal{W}_+ \big]}$ so that $\rho_2 {\tiny \big(t \big)} \equiv \rho {\tiny \big(t \big)}$ and $1 \leq \textbf{L} \leq R$. One has that,

 {\small

\begin{align*}
   \Delta_{ t } {\tiny \big( R \big)}  \asymp     \Delta_{ t} {\tiny \big( R \big)}     , \Delta_{\rho_1 ( t ) } {\tiny \big( R \big)}  \asymp     \Delta_{\rho_2 ( t ) } {\tiny \big( R \big)}    .
\end{align*} 

}

 \item[$\bullet$] \textbf{(iv)}: \textit{Comparison with pivotality through the influence of clock ticks, as a proxy for the ratio of 4-arm events for the planar Random-Cluster model}. Fix $1 \leq r \leq \textbf{L} \leq R$, $\rho  {\tiny \big( t \big)} \in {\tiny \big[ \mathcal{W}_- , \mathcal{W}_+ \big]}$, $\epsilon \equiv \epsilon {\tiny \big( t \big)}$ for some $t>0$ and the graphical representations $\mu^{\prime}_1, \mu^{\prime}_2$ corresponding to dynamical elliptic percolation under the bootstrap and Glauber dynamics of the Ising mode, respectively. Furthermore, for the influence terms,

{\small

\begin{align*}
  \mathrm{Inf}^{\mathrm{Thinned}}_t {\tiny \big[ i_1  , \mathscr{C} {\tiny \big( \mathscr{D} {\tiny \big( r \big)}  , \lambda \big)}   \big| \mu^{\prime} \big]}  \equiv     \mathrm{Inf}{\tiny \big[ i_1  , \mathscr{C} {\tiny \big( \mathscr{D} {\tiny \big( r \big)}  , \lambda \big)}   \big| \mu^{\prime} \big]}    ,  \\ \\      \mathrm{Inf}^{\mathrm{Thinned}}_t {\tiny \big[ i_2  , \mathscr{C} {\tiny \big( \mathscr{D} {\tiny \big( R  \big)}  , \lambda \big)}   \big| \mu^{\prime} \big]}  \equiv  \mathrm{Inf}{\tiny \big[ i_2 , \mathscr{C} {\tiny \big( \mathscr{D} {\tiny \big( R  \big)}  , \lambda \big)}   \big| \mu^{\prime} \big]}     , \\ \\  \mathrm{Inf}^{\mathrm{Thinned}}_{\rho} {\tiny \big[ i_1  , \mathscr{C} {\tiny \big( \mathscr{D} {\tiny \big( r \big)}  \big)}   \big| \mu^{\prime} \big]}  \equiv     \mathrm{Inf}{\tiny \big[ i_1  , \mathscr{C} {\tiny \big( \mathscr{D} {\tiny \big( r \big)} \big)}   \big| \mu^{\prime} \big]}    ,  \\ \\ \mathrm{Inf}^{\mathrm{Thinned}}_{\rho} {\tiny \big[ i_2  , \mathscr{C} {\tiny \big( \mathscr{D} {\tiny \big( R  \big)}  \big)}   \big| \mu^{\prime}  \big]}  \equiv  \mathrm{Inf}{\tiny \big[ i_2 , \mathscr{C} {\tiny \big( \mathscr{D} {\tiny \big( R  \big)}  \big)}   \big| \mu^{\prime} \big]}   
\end{align*}

}

\noindent corresponding to the thinned (ie, homogenized) influence terms at the scales $r< R$, for $i_1 \in \Lambda_r$ and $i_2 \in \Lambda_R$ respectively, conditionally upon the existence of the graphical representation $\mu^{\prime}$, one has that,

{\small

\begin{align*}
        \Delta_{\rho ( t ) } {\tiny \big(} r , R     {\tiny \big)}  \asymp \big( R \big/ r \big)^{\epsilon} \cdot  \underset{i_2 \in \Lambda_R}{\underset{i_1 \in \Lambda_r}{\sum}} \mathrm{Inf}{\tiny \big[ i_2 , \mathscr{C} {\tiny \big( \mathscr{D} {\tiny \big( R  \big)}  , \lambda \big)}   \big| \mu^{\prime} \big]}    \big/ \mathrm{Inf}{\tiny \big[ i_1  , \mathscr{C} {\tiny \big( \mathscr{D} {\tiny \big( r \big)}  , \lambda \big)}   \big| \mu^{\prime}  \big]}           ,
\end{align*} 

}

\noindent for dynamical elliptic percolation under the bootstrap and,

{\small

\begin{align*}
        \Delta_{\rho } {\tiny \big(} r , R     {\tiny \big)}  \asymp \big( R \big/ r \big)^{\epsilon} \cdot  \underset{i_2 \in \Lambda_R}{\underset{i_1 \in \Lambda_r}{\sum}}   \mathrm{Inf}{\tiny \big[ i_2 , \mathscr{C} {\tiny \big( \mathscr{D} {\tiny \big( R  \big)} \big)}   \big| \mu^{\prime}  \big]}    \big/ \mathrm{Inf}{\tiny \big[ i_1  , \mathscr{C} {\tiny \big( \mathscr{D} {\tiny \big( r \big)} \big)}   \big| \mu^{\prime}  \big]}           ,
\end{align*} 

}

\noindent for Glauber dynamics of the Ising model.

\bigskip

\item[$\bullet$] \textbf{(v)}: \textit{The mixing interpretation of dynamical elliptic percolation under the bootstrap and Glauber dynamics of the Ising model, as related to the mixing property underlying the probability measure $\textbf{P}_t {\tiny \big[ \cdot \big]}$ provided in \boxed{\textbf{Proposition} \text{ } \textit{3.1.3}} below, are related to the impact of the update rule on the number of connected components of a percolation configuration}. Fix $\rho {\tiny \big( t \big)} \in {\tiny \big[ \mathcal{W}_- , \mathcal{W}_+ \big]}$ corresponding to the first parameter in the dynamical elliptic percolation critical window, $\rho  \in {\tiny \big[ \mathscr{W}_- , \mathscr{W}_+ \big]}$ corresponding to the second parameter in the Glauber dynamics of the Ising model critical window, and $1 \leq r \leq \textbf{L} \leq R$. The mixing interpretation underlying $\textbf{P}_t {\tiny \big[ \cdot \big]}$ (and, consequentially, of $\textbf{P}_{\rho} {\tiny \big[ \cdot \big]}$) is encapsulated through an up to constants estimate of the form,  

{\small

\begin{align*}
 \Delta_{\rho (t )} {\tiny \big( r , R \big)}  \asymp  \bigg\{    \# \big\{  t :  \textit{at the time $t$, $\lambda$ flips a spin with a '$-1$' label to a '$+1$' label in $A {\tiny \big( \lambda \big)} \cap B {\tiny \big( \lambda \big)} $}           \big\}  \\  \cdot \# \big\{ t : \textit{at the time $t$, a newly formed '$+1$' spin connects two connected components} \\ \textit{that were previously disjoint in $A {\tiny \big( \lambda \big)} \cap B {\tiny \big( \lambda \big)} $} \big\}      \cdot     \big| \frac{\textbf{P}^{\pm}_t {\tiny \big[  A {\tiny \big( \lambda \big)} \cap B {\tiny \big( \lambda \big)}  \big| \mu^{\prime}  \big]}}{\textbf{P}^{\pm }_t {\tiny \big[  A {\tiny \big( \lambda \big)}  \big| \mu^{\prime}  \big] } \textbf{P}^{\pm }_t  {\tiny \big[ B {\tiny \big( \lambda \big)}  \big| \mu^{\prime}  \big]}}  -1  \big|  :   A {\tiny \big( \lambda \big)}   \\ \in E {\tiny \big(} \Lambda_r    {\tiny\big)}  ,   B {\tiny \big( \lambda \big)}   \in    E {\tiny \big(} \textbf{Z}^2 \big/  \Lambda_R {\tiny\big)}              \bigg\} \end{align*}

 \begin{align*}
    \asymp  \bigg\{    \# \big\{  t :  \textit{at the time $t$, $\lambda$ flips a spin with a '$-1$' label to a '$+1$' label in $A {\tiny \big( \lambda \big)} \cap B {\tiny \big( \lambda \big)}  $}           \big\} \cdot \# \big\{ t :     \textit{at the} \\ \textit{time $t$, a newly formed '$+1$' spin connects two connected components that were previously} \\ \textit{disjoint in $A {\tiny \big( \lambda \big)} \cap B {\tiny \big( \lambda \big)} $} \big\}      \cdot     \big| \frac{\textbf{P}^{\pm}_t {\tiny \big[ A {\tiny \big( \lambda \big)} \cap B {\tiny \big( \lambda \big)} \big| \mu^{\prime}  \big]}}{\textbf{P}^{\mp }_t {\tiny \big[  A {\tiny \big( \lambda \big)} \big| \mu^{\prime}  \big] } \textbf{P}^{\mp }_t  {\tiny \big[ B {\tiny \big( \lambda \big)}  \big| \mu^{\prime} \big]}}  -1  \big|  : A {\tiny \big( \lambda \big)}  \in E {\tiny \big(} \Lambda_r    {\tiny\big)} ,  B  {\tiny \big( \lambda \big)}  \in    E {\tiny \big(} \textbf{Z}^2   \big/  \Lambda_R {\tiny\big)}              \bigg\}  
 \end{align*}
 
 \begin{align*} \asymp  \bigg\{    \# \big\{  t :  \textit{at the time $t$, a site in which the nondecreasing event $A \cap B$ occurs with positive} \\ \textit{probability has a '$+1$' label}           \big\}      \cdot     \big| \frac{\textbf{P}^{\pm}_{\rho} {\tiny \big[  A \cap B \big| \mu^{\prime}  \big]}}{\textbf{P}^{\pm }_{\rho} {\tiny \big[  A  \big| \mu^{\prime} \big] } \textbf{P}^{\pm }_{\rho}  {\tiny \big[ B \big| \mu^{\prime} \big]}}  -1  \big|  : A \in E {\tiny \big(} \Lambda_r    {\tiny\big)} ,  B \in    E {\tiny \big(} \textbf{Z}^2 \big/  \Lambda_R {\tiny\big)}                         \bigg\} \end{align*}

 \begin{align*} \asymp  \bigg\{    \# \big\{  t :  \textit{at the time $t$, a site in which the nondecreasing event $A \cap B$ occurs with positive pr-} \\ \textit{obability has a '$+1$' label}           \big\}      \cdot     \big| \frac{\textbf{P}^{\pm}_{\rho} {\tiny \big[  A \cap B \big| \mu^{\prime} \big]}}{\textbf{P}^{\mp  }_{\rho} {\tiny \big[  A \big| \mu^{\prime}  \big] } \textbf{P}^{\mp  }_{\rho}  {\tiny \big[ B \big| \mu^{\prime}  \big]}}  -1  \big|  : A \in E {\tiny \big(} \Lambda_r    {\tiny\big)} ,  B \in    E {\tiny \big(} \textbf{Z}^2 \big/  \Lambda_R {\tiny\big)}                         \bigg\}  \asymp      \Delta_{t} {\tiny \big( r , R \big)}      .
\end{align*} 

}

\end{itemize}

\noindent \textbf{Remark} \textit{3.3.1.1}. In comparison to \textbf{Theorem} \textit{1.6} in [11] which provides a result on the mixing rate and covariance of the planar Random-Cluster model, the result above is of interest as it relates similar collections of properties to the dynamical elliptic percolation model under the bootstrap and to Glauber dynamics of the Ising model simultaneously (essentially, the covariance function and mixing rate of the bootstrap percolation model encode additional time-dependent defects through $\lambda$ on top of macroscopic $+$ connected components of planar spin systems obtained from Glauber dynamics of the Ising model whose phase transition has been characterized as discontinuous in a lower-dimensional setting, [34]). Furthermore, while the quasimultiplicative property stated above is expected to be similar to that of the planar Random-Cluster model, as another dependent percolation model of interest for which scaling and hyperscaling relations have already been obtained, in the bootstrap percolation model the notion of pivotality is completely different. Crucially, the notion of pivotality, as related to an open question raised by Alves, Amir, Baldasso and Teixeira in [1], is related to the influence terms \textit{away} from the influence of an initial opinion.

 \begin{figure}[H]
\begin{center}
\includegraphics[width=0.5\columnwidth]{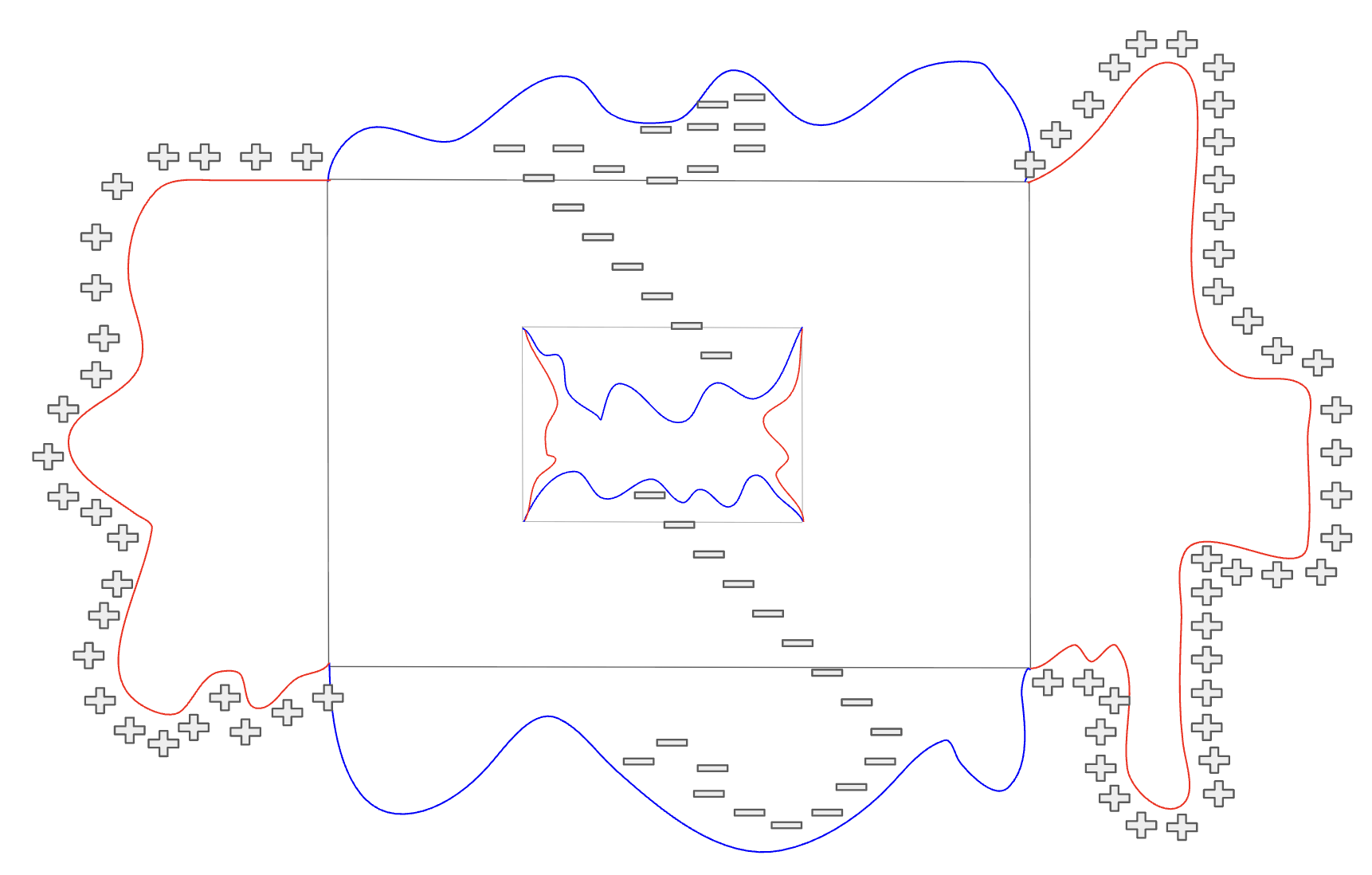}
\end{center}
\caption{\textit{A depiction of a bootstrap percolation configuration with $-$ connected components between the dual petals of a double-petal flower domain. As demonstrated through the forthcoming results stated in this section, it is of interest to determine how the update rule associated with dynamical elliptic percolation under the bootstrap differs from the dependencies obtained from connected components between petals of flower domains for the planar Random-Cluster model.}}
\end{figure}

\bigskip

\noindent Below, we further demonstrate how the statement of other scaling relations can be provided in the bootstrap percolation setting, given the decoupling of the characteristic and correlation lengths.

\bigskip 

\noindent \boxed{\textbf{Theorem}\text{ }  \textit{3.3.1.2}}  (\textit{the composition of scaling relations for dynamical elliptic percolation under the bootstrap below the characteristic length}). Recall the objects introduced through \textbf{Definition} \textit{47}. One has that the following three scenarios hold.

\begin{itemize}
    \item[$\bullet$] \textbf{(1)}, \textit{The critical point scaling relation at times $T,T^{\prime},t_c,T^{\prime\prime}, T^{\prime\prime\prime}$}:  
\end{itemize}

{\small

\begin{align*}
          \left\{\!\begin{array}{ll@{}>{{}}l}
     \theta_T  \equiv \textbf{P}_T {\tiny \big[} 0 \overset{+}{\longleftrightarrow} + \infty \big| \mu^{\prime}   {\tiny \big]}      , \\           \theta_{T^{\prime}}   \equiv \textbf{P}_{T^{\prime}}  {\tiny \big[} 0 \overset{+}{\longleftrightarrow} + \infty \big| \mu^{\prime}  {\tiny \big]}    , \\   \theta_{t_c}   \equiv \textbf{P}_{t_c}  {\tiny \big[} 0 \overset{+}{\longleftrightarrow} + \infty \big| \mu^{\prime}   {\tiny \big]}  , \\ \theta_{T^{\prime\prime}}   \equiv \textbf{P}_{T^{\prime\prime}}  {\tiny \big[} 0 \overset{+}{\longleftrightarrow} + \infty \big| \mu^{\prime}   {\tiny \big]}      ,  \\  \theta_{T^{\prime\prime\prime}}   \equiv \textbf{P}_{T^{\prime\prime\prime}}  {\tiny \big[} 0 \overset{+}{\longleftrightarrow} + \infty \big| \mu^{\prime}   {\tiny \big]}            ,   
\end{array}\right.  \textit{for $1 \leq R_1 \leq \underline{\chi}$}   \asymp    \left\{\!\begin{array}{ll@{}>{{}}l}
        F_{2,1} {\tiny \big(} T , R_1 , R_2 , R_3 {\tiny \big) }    , \\   F_{3,1} {\tiny \big(} T^{\prime} , R_1 , R_2 , R_3 {\tiny \big) }    , \\  F_{4,1} {\tiny \big(} t_c , R_1 , R_2 , R_3 {\tiny \big) }  , \\      F_{5,1} {\tiny \big(} T^{\prime\prime} , R_1 , R_2 , R_3 {\tiny \big) } ,  \\   F_{6,1} {\tiny \big(} T^{\prime\prime\prime} , R_1 , R_2 , R_3 {\tiny \big) }    ,   
\end{array}\right.   \textit{ for $1 \leq R_1 \leq \underline{\chi}$}  
\end{align*}

\begin{align*}
    \equiv   \left\{\!\begin{array}{ll@{}>{{}}l}
     \pi^{\mathrm{EP}}_{T,1} {\tiny \big( \underline{\chi} \big)}  , \\   \pi^{\mathrm{EP}}_{T^{\prime},1}   {\tiny \big( \underline{\chi} \big)}           , \\      \pi^{\mathrm{EP}}_{t_c ,1}   {\tiny \big( \underline{\chi} \big)}      , \\     \pi^{\mathrm{EP}}_{T^{\prime\prime},1}  {\tiny \big( \underline{\chi} \big)}        ,  \\       \pi^{\mathrm{EP}}_{T^{\prime\prime\prime},1}     {\tiny \big( \underline{\chi} \big)}             ,      
\end{array}\right.   \textit{ for $1 \leq R_1 \leq \underline{\chi}$} .  
\end{align*}

}

\begin{itemize}
    \item[$\bullet$] \textbf{(2)},\textit{The susceptibility scaling relation at times $T,T^{\prime},t_c,T^{\prime\prime}, T^{\prime\prime\prime}$}:  
\end{itemize}

{\small

\begin{align*}
      \left\{\!\begin{array}{ll@{}>{{}}l}
       \chi_T   , \\  \chi_{T^{\prime}}   , \\ \chi_{t_c}   , \\  \chi_{T^{\prime\prime}}   ,  \\ \chi_{T^{\prime\prime\prime}}       ,   
\end{array}\right.  \textit{for $1 \leq R_1 \leq \underline{\chi}$}   \asymp   \left\{\!\begin{array}{ll@{}>{{}}l}
         F_{2,2} {\tiny \big(} T , R_1 , R_2 , R_3 {\tiny \big) }    , \\   F_{3,2} {\tiny \big(} T^{\prime} , R_1 , R_2 , R_3 {\tiny \big) }    , \\  F_{4,2} {\tiny \big(} t_c , R_1 , R_2 , R_3 {\tiny \big) }  , \\      F_{5,2} {\tiny \big(} T^{\prime\prime} , R_1 , R_2 , R_3 {\tiny \big) } ,  \\   F_{6,2} {\tiny \big(} T^{\prime\prime\prime} , R_1 , R_2 , R_3 {\tiny \big) }    , 
\end{array}\right.  \textit{for $1 \leq R_1 \leq \underline{\chi}$} \end{align*}

   \begin{align*}
    \equiv   \left\{\!\begin{array}{ll@{}>{{}}l}
      {\tiny \big( \underline{\chi} \big)}^{-2} \cdot    \mathrm{Var}_T     \big[    x , \mathscr{C} {\tiny \big(} \textit{distance corresponding to $\underline{\chi}$} {\tiny \big)}  {\tiny \big| \mu^{\prime}     }                         \big]     , \\   \\    {\tiny \big( \underline{\chi} \big)}^{-2} \cdot         \mathrm{Var}_{T^{\prime}}     \big[    x , \mathscr{C} {\tiny \big(} \textit{distance corresponding to $\underline{\chi}$} {\tiny \big)}  {\tiny \big| \mu^{\prime}     }                         \big]            , \\   \\  {\tiny \big( \underline{\chi} \big)}^{-2} \cdot            \mathrm{Var}_{t_c }     \big[    x , \mathscr{C} {\tiny \big(} \textit{distance corresponding to $\underline{\chi}$} {\tiny \big)}  {\tiny \big| \mu^{\prime}     }                         \big]        , \\  \\   {\tiny \big( \underline{\chi} \big)}^{-2} \cdot        \mathrm{Var}_{T^{\prime\prime}}     \big[    x , \mathscr{C} {\tiny \big(} \textit{distance corresponding to $\underline{\chi}$} {\tiny \big)}  {\tiny \big| \mu^{\prime}     }                         \big]           ,  \\    \\     {\tiny \big( \underline{\chi} \big)}^{-2} \cdot           \mathrm{Var}_{T^{\prime\prime\prime}}     \big[    x , \mathscr{C} {\tiny \big(} \textit{distance corresponding to $\underline{\chi}$} {\tiny \big)}  {\tiny \big| \mu^{\prime}     }                         \big]                ,      
\end{array}\right.  \textit{for $1 \leq R_1 \leq \underline{\chi}$}   .  
\end{align*}

}

\begin{itemize}
    \item[$\bullet$] \textbf{(3)}, \textit{The mixing rate scaling relation at times $T,T^{\prime},t_c,T^{\prime\prime}, T^{\prime\prime\prime}$}:  
\end{itemize}

{\small

\begin{align*}
      \left\{\!\begin{array}{ll@{}>{{}}l}
     \Delta_{T} {\tiny \big(}  R_1 , R_2 , R_3 {\tiny \big) }      , \\  \Delta_{T^{\prime}} {\tiny \big(}  R_1 , R_2 , R_3 {\tiny \big) }   , \\ \Delta_{t_c } {\tiny \big(}  R_1 , R_2 , R_3 {\tiny \big) }    , \\  \Delta_{T^{\prime\prime}} {\tiny \big(}  R_1 , R_2 , R_3 {\tiny \big) }     ,  \\ \Delta_{T^{\prime\prime\prime}} {\tiny \big(}  R_1 , R_2 , R_3 {\tiny \big) }    ,  
\end{array}\right.  \textit{for $1 \leq R_1 \leq \underline{\chi}$}   \asymp   \left\{\!\begin{array}{ll@{}>{{}}l}
         F_{2,3} {\tiny \big(} T , R_1 , R_2 , R_3 {\tiny \big) }    , \\   F_{3,3} {\tiny \big(} T^{\prime} , R_1 , R_2 , R_3 {\tiny \big) }    , \\  F_{4,3} {\tiny \big(} t_c , R_1 , R_2 , R_3 {\tiny \big) }  , \\      F_{5,3} {\tiny \big(} T^{\prime\prime} , R_1 , R_2 , R_3 {\tiny \big) } ,  \\   F_{6,3} {\tiny \big(} T^{\prime\prime\prime} , R_1 , R_2 , R_3 {\tiny \big) }    , 
\end{array}\right.  \textit{for $1 \leq R_1 \leq \underline{\chi}$}    
    \equiv  \end{align*}

 \begin{align*} \left\{\!\begin{array}{ll@{}>{{}}l}
       \big\{ \chi_{\mathrm{GD}} \big\}^{-2} \cdot       \textbf{P}_{T  } \big[    \textit{Crossing corresponding to $\rho_0$}           {\tiny \big| \mu^{\prime} }  \big]       , \\   \big\{ \chi_{\mathrm{GD}} \big\}^{-2} \cdot       \textbf{P}_{T^{\prime}  } \big[    \textit{Crossing corresponding to $\rho_0$}           {\tiny \big| \mu^{\prime} }  \big]             , \\       \big\{ \chi_{\mathrm{GD}} \big\}^{-2} \cdot       \textbf{P}_{t_c  } \big[    \textit{Crossing corresponding to $\rho_0$}           {\tiny \big| \mu^{\prime} }  \big]         , \\    \big\{ \chi_{\mathrm{GD}} \big\}^{-2} \cdot       \textbf{P}_{T^{\prime\prime}  } \big[    \textit{Crossing corresponding to $\rho_0$}           {\tiny \big| \mu^{\prime} }  \big]           ,  \\    \big\{ \chi_{\mathrm{GD}} \big\}^{-2} \cdot       \textbf{P}_{T^{\prime\prime\prime} } \big[    \textit{Crossing corresponding to $\rho_0$}           {\tiny \big| \mu^{\prime} }  \big]              ,        
\end{array}\right. \textit{for $1 \leq R_1 \leq \underline{\chi}$}   .  
\end{align*}

}

\bigskip 

\noindent \boxed{\textbf{Theorem}\text{ }  \textit{3.3.1.3} }(\textit{the composition of scaling relations for dynamical elliptic percolation under the bootstrap above the characteristic length but less than, or equal to, the correlation length}). Recall the objects introduced through \textbf{Definition} \textit{47}. One has that the following three scenarios hold.

\begin{itemize}
    \item[$\bullet$] \textbf{(1)}, \textit{The critical point scaling relation at times $T,T^{\prime},t_c,T^{\prime\prime}, T^{\prime\prime\prime}$}:  
\end{itemize}

{\small

\begin{align*}
          \left\{\!\begin{array}{ll@{}>{{}}l}
     \theta_T  \equiv \textbf{P}_T {\tiny \big[} 0 \overset{+}{\longleftrightarrow} + \infty \big| \mu^{\prime}   {\tiny \big]}      , \\           \theta_{T^{\prime}}   \equiv \textbf{P}_{T^{\prime}}  {\tiny \big[} 0 \overset{+}{\longleftrightarrow} + \infty \big| \mu^{\prime}  {\tiny \big]}    , \\   \theta_{t_c}   \equiv \textbf{P}_{t_c}  {\tiny \big[} 0 \overset{+}{\longleftrightarrow} + \infty \big| \mu^{\prime}   {\tiny \big]}  , \\ \theta_{T^{\prime\prime}}   \equiv \textbf{P}_{T^{\prime\prime}}  {\tiny \big[} 0 \overset{+}{\longleftrightarrow} + \infty  \big| \mu^{\prime}  {\tiny \big]}      ,  \\  \theta_{T^{\prime\prime\prime}}   \equiv \textbf{P}_{T^{\prime\prime\prime}}  {\tiny \big[} 0 \overset{+}{\longleftrightarrow} + \infty \big| \mu^{\prime}   {\tiny \big]}            ,   
\end{array}\right.  \textit{ for $\underline{\chi}  <  R_2 \leq \textbf{L}$}    \asymp    \left\{\!\begin{array}{ll@{}>{{}}l}
        F_{2,1} {\tiny \big(} T , R_1 , R_2 , R_3 {\tiny \big) }    , \\   F_{3,1} {\tiny \big(} T^{\prime} , R_1 , R_2 , R_3 {\tiny \big) }    , \\  F_{4,1} {\tiny \big(} t_c , R_1 , R_2 , R_3 {\tiny \big) }  , \\      F_{5,1} {\tiny \big(} T^{\prime\prime} , R_1 , R_2 , R_3 {\tiny \big) } ,  \\   F_{6,1} {\tiny \big(} T^{\prime\prime\prime} , R_1 , R_2 , R_3 {\tiny \big) }    ,   
\end{array}\right.  \textit{ for $\underline{\chi}  <  R_2 \leq \textbf{L}$}    
\end{align*}

\begin{align*}
    \equiv  \left\{\!\begin{array}{ll@{}>{{}}l}
       \pi^{\mathrm{EP}}_{T,1 }   {\tiny \big(} \textbf{L} \big/ \underline{\chi}  {\tiny \big)}  , \\       \pi^{\mathrm{EP}}_{T^{\prime} , 1}  {\tiny \big(} \textbf{L} \big/ \underline{\chi}   {\tiny \big)}         , \\       \pi^{\mathrm{EP}}_{ t_c  , 1 }    {\tiny \big(} \textbf{L}  \big/ \underline{\chi}  {\tiny \big)}    , \\      \pi^{\mathrm{EP}}_{T^{\prime\prime} , 1 }  {\tiny \big(} \textbf{L}  \big/ \underline{\chi}  {\tiny \big)}        ,  \\          \pi^{\mathrm{EP}}_{T^{\prime\prime\prime} , 1 }      {\tiny \big(} \textbf{L}  \big/ \underline{\chi}   {\tiny \big)}             ,         
\end{array}\right.   \textit{ for $\underline{\chi}  <  R_2 \leq \textbf{L}$}   .  
\end{align*}

}

\begin{itemize}
    \item[$\bullet$] \textbf{(2)}, \textit{The susceptiblity scaling relation at times $T,T^{\prime},t_c,T^{\prime\prime}, T^{\prime\prime\prime}$}:  
\end{itemize}

{\small

\begin{align*}
      \left\{\!\begin{array}{ll@{}>{{}}l}
       \chi_T   , \\  \chi_{T^{\prime}}   , \\ \chi_{t_c}   , \\  \chi_{T^{\prime\prime}}   ,  \\ \chi_{T^{\prime\prime\prime}}       ,   
\end{array}\right.  \textit{ for $\underline{\chi}  <  R_2 \leq \textbf{L}$}    \asymp   \left\{\!\begin{array}{ll@{}>{{}}l}
         F_{2,2} {\tiny \big(} T , R_1 , R_2 , R_3 {\tiny \big) }    , \\   F_{3,2} {\tiny \big(} T^{\prime} , R_1 , R_2 , R_3 {\tiny \big) }    , \\  F_{4,2} {\tiny \big(} t_c , R_1 , R_2 , R_3 {\tiny \big) }  , \\      F_{5,2} {\tiny \big(} T^{\prime\prime} , R_1 , R_2 , R_3 {\tiny \big) } ,  \\   F_{6,2} {\tiny \big(} T^{\prime\prime\prime} , R_1 , R_2 , R_3 {\tiny \big) }    , 
\end{array}\right. \textit{ for $\underline{\chi}  <  R_2 \leq \textbf{L}$} \end{align*}

\begin{align*} 
    \equiv   \left\{\!\begin{array}{ll@{}>{{}}l}
          {\tiny \big(}  \textbf{L} \big/  \underline{\chi}    {\tiny \big)}^2          \cdot \mathrm{Var}_{T}  \big[    x , \mathscr{C} {\tiny \big(} \textit{distance corresponding to $\textbf{L}$} {\tiny \big)}  {\tiny \big| \mu^{\prime}     }                         \big] \\ \times \mathrm{Var}_{T}    \big[    x , \mathscr{C} {\tiny \big(} \textit{distance corresponding to $\underline{\chi}$} {\tiny \big)}  {\tiny \big| \mu^{\prime}     }                         \big]^{-1}                      \\   \\       {\tiny \big(}  \textbf{L} \big/  \underline{\chi}    {\tiny \big)}^2          \cdot \mathrm{Var}_{T^{\prime}}  \big[    x , \mathscr{C} {\tiny \big(} \textit{distance corresponding to $\textbf{L}$} {\tiny \big)}  {\tiny \big| \mu^{\prime}     }                         \big] \\ \times \mathrm{Var}_{T^{\prime}}    \big[    x , \mathscr{C} {\tiny \big(} \textit{distance corresponding to $\underline{\chi}$} {\tiny \big)}  {\tiny \big| \mu^{\prime}     }                         \big]^{-1}                      , \\     \\     {\tiny \big(}  \textbf{L} \big/  \underline{\chi}    {\tiny \big)}^2          \cdot \mathrm{Var}_{t_c }  \big[    x , \mathscr{C} {\tiny \big(} \textit{distance corresponding to $\textbf{L}$} {\tiny \big)}  {\tiny \big| \mu^{\prime}     }                         \big] \\ \times \mathrm{Var}_{t_c }    \big[    x , \mathscr{C} {\tiny \big(} \textit{distance corresponding to $\underline{\chi}$} {\tiny \big)}  {\tiny \big| \mu^{\prime}     }                         \big]^{-1}           ,      \\ \vdots 
\end{array}\right. \textit{ for $\underline{\chi}  <  R_2 \leq \textbf{L}$}    .  
\end{align*}

\begin{align*} 
    \equiv   \left\{\!\begin{array}{ll@{}>{{}}l}
        \vdots  \\   {\tiny \big(}  \textbf{L} \big/  \underline{\chi}    {\tiny \big)}^2          \cdot \mathrm{Var}_{T^{\prime\prime}}  \big[    x , \mathscr{C} {\tiny \big(} \textit{distance corresponding to $\textbf{L}$} {\tiny \big)}  {\tiny \big| \mu^{\prime}     }                         \big] \\ \times \mathrm{Var}_{T^{\prime\prime}}    \big[    x , \mathscr{C} {\tiny \big(} \textit{distance corresponding to $\underline{\chi}$} {\tiny \big)}  {\tiny \big| \mu^{\prime}     }                         \big]^{-1}              ,  \\     \\         {\tiny \big(}  \textbf{L} \big/  \underline{\chi}    {\tiny \big)}^2          \cdot \mathrm{Var}_{T^{\prime\prime\prime}}  \big[    x , \mathscr{C} {\tiny \big(} \textit{distance corresponding to $\textbf{L}$} {\tiny \big)}  {\tiny \big| \mu^{\prime}     }                         \big] \\ \times \mathrm{Var}_{T^{\prime\prime\prime}}    \big[    x , \mathscr{C} {\tiny \big(} \textit{distance corresponding to $\underline{\chi}$} {\tiny \big)}  {\tiny \big| \mu^{\prime}     }                         \big]^{-1}           ,  
\end{array}\right. \textit{ for $\underline{\chi}  <  R_2 \leq \textbf{L}$}    .  
\end{align*}

}

\begin{itemize}
    \item[$\bullet$] \textbf{(3)}, \textit{The mixing rate scaling relation at times $T,T^{\prime},t_c,T^{\prime\prime}, T^{\prime\prime\prime}$}:  
\end{itemize}

{\small

\begin{align*}
      \left\{\!\begin{array}{ll@{}>{{}}l}
      \Delta_{T} {\tiny \big(}  R_1 , R_2 , R_3 {\tiny \big) }      , \\  \Delta_{T^{\prime}} {\tiny \big(}  R_1 , R_2 , R_3 {\tiny \big) }   , \\ \Delta_{t_c } {\tiny \big(}  R_1 , R_2 , R_3 {\tiny \big) }    , \\  \Delta_{T^{\prime\prime}} {\tiny \big(}  R_1 , R_2 , R_3 {\tiny \big) }     ,  \\ \Delta_{T^{\prime\prime\prime}} {\tiny \big(}  R_1 , R_2 , R_3 {\tiny \big) }    ,   
\end{array}\right.  \textit{ for $\underline{\chi}  <  R_2 \leq \textbf{L}$}   \asymp   \left\{\!\begin{array}{ll@{}>{{}}l}
         F_{2,3} {\tiny \big(} T , R_1 , R_2 , R_3 {\tiny \big) }    , \\   F_{3,3} {\tiny \big(} T^{\prime} , R_1 , R_2 , R_3 {\tiny \big) }    , \\  F_{4,3} {\tiny \big(} t_c , R_1 , R_2 , R_3 {\tiny \big) }  , \\      F_{5,3} {\tiny \big(} T^{\prime\prime} , R_1 , R_2 , R_3 {\tiny \big) } ,  \\   F_{6,3} {\tiny \big(} T^{\prime\prime\prime} , R_1 , R_2 , R_3 {\tiny \big) }    , 
\end{array}\right. \textit{ for $\underline{\chi}  <  R_2 \leq \textbf{L}$}      
\end{align*}

\begin{align*}
    \equiv   \left\{\!\begin{array}{ll@{}>{{}}l}
         \big\{ \textbf{L}  \big/ \underline{\chi}   \big\}^{-2} \cdot                   \textbf{P}_{T  } \big[    \textit{$\mathscr{C} \big( \textbf{L}  \big/ \underline{\chi}  \big) $}           {\tiny \big| \mu^{\prime} }  \big]      ,    \\     \big\{\textbf{L}  \big/ \underline{\chi}   \big\}^{-2} \cdot                   \textbf{P}_{T^{\prime}  } \big[    \textit{$\mathscr{C} \big( \textbf{L}  \big/ \underline{\chi} \big) $}           {\tiny \big| \mu^{\prime} }  \big]         , \\        \big\{ \textbf{L}  \big/ \underline{\chi}   \big\}^{-2} \cdot                   \textbf{P}_{t_c  } \big[    \textit{$\mathscr{C} \big( \textbf{L} \big/ \underline{\chi}  \big) $}           {\tiny \big| \mu^{\prime} }  \big]              ,       \\   \big\{ \textbf{L}  \big/ \underline{\chi}   \big\}^{-2} \cdot                   \textbf{P}_{T^{\prime\prime}  } \big[    \textit{$\mathscr{C} \big( \textbf{L}  \big/ \underline{\chi}   \big) $}           {\tiny \big| \mu^{\prime} }  \big]        ,  \\      \big\{ \textbf{L}  \big/ \underline{\chi}   \big\}^{-2} \cdot                   \textbf{P}_{T^{\prime\prime\prime}  } \big[    \textit{ $\mathscr{C} \big( \textbf{L}  \big/ \underline{\chi} \big)$}           {\tiny \big| \mu^{\prime} }  \big]    ,   
\end{array}\right. \textit{ for $\underline{\chi}  <  R_2 \leq \textbf{L}$}     . 
\end{align*}

}

\noindent \boxed{\textbf{Theorem}\text{ }  \textit{3.3.1.4}} (\textit{the composition of scaling relations for dynamical elliptic percolation under the bootstrap above the correlation length}). Recall the objects introduced through \textbf{Definition} \textit{47}. One has that the following three scenarios hold.

\begin{itemize}
    \item[$\bullet$] \textbf{(1)}, \textit{The critical point scaling relation at times $T,T^{\prime},t_c,T^{\prime\prime}, T^{\prime\prime\prime}$}:  
\end{itemize}

{\small

\begin{align*}
          \left\{\!\begin{array}{ll@{}>{{}}l}
     \theta_T  \equiv \textbf{P}_T {\tiny \big[} 0 \overset{+}{\longleftrightarrow} + \infty \big| \mu^{\prime}   {\tiny \big]}      , \\           \theta_{T^{\prime}}   \equiv \textbf{P}_{T^{\prime}}  {\tiny \big[} 0 \overset{+}{\longleftrightarrow} + \infty \big| \mu^{\prime} {\tiny \big]}    , \\   \theta_{t_c}   \equiv \textbf{P}_{t_c}  {\tiny \big[} 0 \overset{+}{\longleftrightarrow} + \infty  \big| \mu^{\prime}  {\tiny \big]}  , \\ \theta_{T^{\prime\prime}}   \equiv \textbf{P}_{T^{\prime\prime}}  {\tiny \big[} 0 \overset{+}{\longleftrightarrow} + \infty \big| \mu^{\prime}   {\tiny \big]}      ,  \\  \theta_{T^{\prime\prime\prime}}   \equiv \textbf{P}_{T^{\prime\prime\prime}}  {\tiny \big[} 0 \overset{+}{\longleftrightarrow} + \infty \big| \mu^{\prime}  {\tiny \big]}            ,   
\end{array}\right.   \textit{ for $\textbf{L} <  R_3  $}   \asymp    \left\{\!\begin{array}{ll@{}>{{}}l}
        F_{2,1} {\tiny \big(} T , R_1 , R_2 , R_3 {\tiny \big) }    , \\   F_{3,1} {\tiny \big(} T^{\prime} , R_1 , R_2 , R_3 {\tiny \big) }    , \\  F_{4,1} {\tiny \big(} t_c , R_1 , R_2 , R_3 {\tiny \big) }  , \\      F_{5,1} {\tiny \big(} T^{\prime\prime} , R_1 , R_2 , R_3 {\tiny \big) } ,  \\   F_{6,1} {\tiny \big(} T^{\prime\prime\prime} , R_1 , R_2 , R_3 {\tiny \big) }    ,   
\end{array}\right.   \textit{ for $\textbf{L} <  R_3  $} 
\end{align*}

\begin{align*}
    \equiv  \left\{\!\begin{array}{ll@{}>{{}}l}
        \pi^{\mathrm{EP}}_{T , 1 }  {\tiny \big(} \textbf{L} \cdot \underline{\chi}  {\tiny \big)}  , \\       \pi^{\mathrm{EP}}_{T^{\prime} ,1 }  {\tiny \big(} \textbf{L}  \cdot \underline{\chi} {\tiny \big)}         , \\        \pi^{\mathrm{EP}}_{t_c,1 }    {\tiny \big(} \textbf{L} \cdot \underline{\chi} {\tiny \big)}    , \\       \pi^{\mathrm{EP}}_{T^{\prime\prime} ,1}  {\tiny \big(} \textbf{L} \cdot \underline{\chi} {\tiny \big)}        ,    \\       \pi^{\mathrm{EP}}_{T^{\prime\prime\prime} ,1}         {\tiny \big(} \textbf{L} \cdot \underline{\chi} {\tiny \big)}             ,     
\end{array}\right.     \textit{ for $\textbf{L} <  R_3  $}  .  
\end{align*}

}

\begin{itemize}
    \item[$\bullet$] \textbf{(2)}, \textit{The susceptibility scaling relation at times $T,T^{\prime},t_c,T^{\prime\prime}, T^{\prime\prime\prime}$}:  
\end{itemize}

{\small

\begin{align*}
      \left\{\!\begin{array}{ll@{}>{{}}l}
       \chi_T   , \\  \chi_{T^{\prime}}   , \\ \chi_{t_c}   , \\  \chi_{T^{\prime\prime}}   ,  \\ \chi_{T^{\prime\prime\prime}}       ,   
\end{array}\right.   \textit{ for $\textbf{L} <  R_3  $}    \asymp   \left\{\!\begin{array}{ll@{}>{{}}l}
         F_{2,2} {\tiny \big(} T , R_1 , R_2 , R_3 {\tiny \big) }    , \\   F_{3,2} {\tiny \big(} T^{\prime} , R_1 , R_2 , R_3 {\tiny \big) }    , \\  F_{4,2} {\tiny \big(} t_c , R_1 , R_2 , R_3 {\tiny \big) }  , \\      F_{5,2} {\tiny \big(} T^{\prime\prime} , R_1 , R_2 , R_3 {\tiny \big) } ,  \\   F_{6,2} {\tiny \big(} T^{\prime\prime\prime} , R_1 , R_2 , R_3 {\tiny \big) }    , 
\end{array}\right.   \textit{ for $\textbf{L} <  R_3  $}     \end{align*}

\begin{align*} 
    \equiv   \left\{\!\begin{array}{ll@{}>{{}}l}
             {\tiny \big( {L_{\mathrm{GD}}} \cdot  \chi_{\mathrm{GD}}      \big)}^2               \cdot \mathrm{Var}_{T} \big[    x , \mathscr{C} {\tiny \big(} \textit{At $t^{\prime}$, the distance is $\textbf{L} \cdot \underline{\chi}$} {\tiny \big)}  {\tiny \big| \mu^{\prime}     }                         \big]    , \\  \\     {\tiny \big( {L_{\mathrm{GD}}} \cdot  \chi_{\mathrm{GD}}      \big)}^2               \cdot \mathrm{Var}_{T^{\prime}} \big[    x , \mathscr{C} {\tiny \big(} \textit{At $t^{\prime}$, the distance is $\textbf{L} \cdot \underline{\chi}$} {\tiny \big)}  {\tiny \big| \mu^{\prime}     }                         \big]         , \\    \\    {\tiny \big( {L_{\mathrm{GD}}} \cdot  \chi_{\mathrm{GD}}      \big)}^2               \cdot \mathrm{Var}_{t_c } \big[    x , \mathscr{C} {\tiny \big(} \textit{At $t^{\prime}$, the distance is $\textbf{L} \cdot \underline{\chi}$} {\tiny \big)}  {\tiny \big| \mu^{\prime}     }                         \big]        , \\    \\    {\tiny \big( {L_{\mathrm{GD}}} \cdot  \chi_{\mathrm{GD}}      \big)}^2               \cdot \mathrm{Var}_{T^{\prime\prime}} \big[    x , \mathscr{C} {\tiny \big(} \textit{At $t^{\prime}$, the distance is $\textbf{L} \cdot \underline{\chi}$} {\tiny \big)}  {\tiny \big| \mu^{\prime}     }                         \big]             ,  \\  \\     {\tiny \big( {L_{\mathrm{GD}}} \cdot  \chi_{\mathrm{GD}}      \big)}^2               \cdot \mathrm{Var}_{T^{\prime\prime\prime}} \big[    x , \mathscr{C} {\tiny \big(} \textit{At $t^{\prime}$, the distance is $\textbf{L} \cdot \underline{\chi}$} {\tiny \big)}  {\tiny \big| \mu^{\prime}     }                         \big]              ,           
\end{array}\right.   \textit{ for $\textbf{L} <  R_3  $}   .  
\end{align*}

}

\begin{itemize}
    \item[$\bullet$] \textbf{(3)}, \textit{The mixing rate scaling relation at times $T,T^{\prime},t_c,T^{\prime\prime}, T^{\prime\prime\prime}$}:  
\end{itemize}

{\small

\begin{align*}
      \left\{\!\begin{array}{ll@{}>{{}}l}
     \Delta_{T} {\tiny \big(}  R_1 , R_2 , R_3 {\tiny \big) }      , \\  \Delta_{T^{\prime}} {\tiny \big(}  R_1 , R_2 , R_3 {\tiny \big) }   , \\ \Delta_{t_c } {\tiny \big(}  R_1 , R_2 , R_3 {\tiny \big) }    , \\  \Delta_{T^{\prime\prime}} {\tiny \big(}  R_1 , R_2 , R_3 {\tiny \big) }     ,  \\ \Delta_{T^{\prime\prime\prime}} {\tiny \big(}  R_1 , R_2 , R_3 {\tiny \big) }    , 
\end{array}\right.   \textit{ for $\textbf{L} <  R_3  $}    \asymp   \left\{\!\begin{array}{ll@{}>{{}}l}
         F_{2,3} {\tiny \big(} T , R_1 , R_2 , R_3 {\tiny \big) }    , \\   F_{3,3} {\tiny \big(} T^{\prime} , R_1 , R_2 , R_3 {\tiny \big) }    , \\  F_{4,3} {\tiny \big(} t_c , R_1 , R_2 , R_3 {\tiny \big) }  , \\      F_{5,3} {\tiny \big(} T^{\prime\prime} , R_1 , R_2 , R_3 {\tiny \big) } ,  \\   F_{6,3} {\tiny \big(} T^{\prime\prime\prime} , R_1 , R_2 , R_3 {\tiny \big) }    , 
\end{array}\right.    \textit{ for $\textbf{L} <  R_3  $}    
\end{align*}

\begin{align*}
    \equiv   \left\{\!\begin{array}{ll@{}>{{}}l}
     \big\{ \textbf{L} \cdot \underline{\chi} \big\}^{-2} \cdot   \textbf{P}_{T } \big[    \textit{$\mathscr{C} \big(   \textbf{L} \cdot \underline{\chi}     \big)$}           {\tiny \big| \mu^{\prime} }  \big]   , \\   \big\{ \textbf{L} \cdot \underline{\chi} \big\}^{-2} \cdot   \textbf{P}_{T_1  } \big[    \textit{$\mathscr{C} \big(   \textbf{L} \cdot \underline{\chi}     \big)$}           {\tiny \big| \mu^{\prime} }  \big]           , \\         \big\{ \textbf{L} \cdot \underline{\chi} \big\}^{-2} \cdot   \textbf{P}_{t_c  } \big[    \textit{$\mathscr{C} \big(   \textbf{L} \cdot \underline{\chi}     \big)$}           {\tiny \big| \mu^{\prime} }  \big]       , \\    \big\{ \textbf{L} \cdot \underline{\chi} \big\}^{-2} \cdot   \textbf{P}_{T^{\prime\prime} } \big[    \textit{$\mathscr{C} \big(   \textbf{L} \cdot \underline{\chi}     \big)$}           {\tiny \big| \mu^{\prime} }  \big]       ,  \\      \big\{ \textbf{L} \cdot \underline{\chi} \big\}^{-2} \cdot   \textbf{P}_{T^{\prime\prime\prime} } \big[    \textit{$\mathscr{C} \big(   \textbf{L} \cdot \underline{\chi}     \big)$}           {\tiny \big| \mu^{\prime} }  \big]                ,   
\end{array}\right.    \textit{ for $\textbf{L} <  R_3  $}   . 
\end{align*}

}

\noindent \boxed{\textbf{Theorem} \text{ } \textit{3.3.1.5} }(\textit{the composition of scaling relations for the dynamical elliptic percolation model under the bootstrap in the presence of an external field and ghost vertices, akin to the scaling relations obtained for the planar Random-Cluster model at criticality for $p \equiv p_c$ by Duminil-Copin and Manolescu}). Fix an external field and ghost vertex for $\textbf{P}_t {\tiny \big[ \cdot \big]}$ as introduced through \textbf{Definition} \textit{44}, and  $\varphi^{\mathrm{EP}} {\tiny \big( n \big)} \equiv   \mathrm{inf} \big\{ r \in \textbf{N}  : r^2 \cdot  \pi^{\mathrm{EP}}_{t,h,1} {\tiny \big(} r {\tiny \big)}   \geq n \big\}$. There exists functions $F^{\prime}$ defined below for which one has that the following three scenarios hold:

{\small

\begin{itemize}
    \item[$\bullet$] \textbf{(1)}, \textit{The influence of an external field and connectivity events from the origin to a ghost vertex below the characteristic length at times $T,T^{\prime},t_c,T^{\prime\prime},T^{\prime\prime\prime}$}:

\begin{align*}
   \left\{\!\begin{array}{ll@{}>{{}}l}
         \textbf{P}_T {\tiny \big[}   0 \overset{+}{\longleftrightarrow}  \textbf{g} \big| \mu^{\prime}   {\tiny \big]} \equiv  \textbf{P}_T {\tiny \big[}   0 \overset{-,*}{\longleftrightarrow}  \textbf{g} \big| \mu^{\prime}   {\tiny \big]}   ,   \\  
         \textbf{P}_{T^{\prime}} {\tiny \big[}   0 \overset{+}{\longleftrightarrow}  \textbf{g}  \big| \mu^{\prime}  {\tiny \big]}    \equiv  \textbf{P}_{T^{\prime}} {\tiny \big[}   0 \overset{-,*}{\longleftrightarrow}  \textbf{g}  \big| \mu^{\prime}  {\tiny \big]}    , \\          \textbf{P}_{t_c} {\tiny \big[}   0 \overset{+}{\longleftrightarrow}  \textbf{g}  \big| \mu^{\prime}  {\tiny \big]}     \equiv  \textbf{P}_{t_c} {\tiny \big[}   0 \overset{-,*}{\longleftrightarrow}  \textbf{g}  \big| \mu^{\prime}  {\tiny \big]}      , \\   \textbf{P}_{T^{\prime\prime}} {\tiny \big[}   0 \overset{+}{\longleftrightarrow}  \textbf{g} \big| \mu^{\prime}   {\tiny \big]}    \equiv  \textbf{P}_{T^{\prime\prime}} {\tiny \big[}   0 \overset{-,*}{\longleftrightarrow}  \textbf{g}  \big| \mu^{\prime}  {\tiny \big]}     , \\ \textbf{P}_{T^{\prime\prime\prime}} {\tiny \big[}   0 \overset{+}{\longleftrightarrow}  \textbf{g}  \big| \mu^{\prime}  {\tiny \big]}    \equiv  \textbf{P}_{T^{\prime\prime\prime}} {\tiny \big[}   0 \overset{-,*}{\longleftrightarrow}  \textbf{g}  \big| \mu^{\prime}  {\tiny \big]}    ,
\end{array}\right.   \textit{ for $1 \leq R_1 \leq \underline{\chi}$} \asymp   \left\{\!\begin{array}{ll@{}>{{}}l}
   F^{\prime}_1  {\tiny \big(} T , R_1 , R_2 , R_3 {\tiny \big) }     ,   \\  F^{\prime}_2 {\tiny \big(} T^{\prime} , R_1 , R_2 , R_3 {\tiny \big) }  
             , \\  F^{\prime}_3 {\tiny \big(} t_c  , R_1 , R_2 , R_3 {\tiny \big) }              , \\   F^{\prime}_4 {\tiny \big(} T^{\prime\prime} , R_1 , R_2 , R_3 {\tiny \big) }    , \\  F^{\prime}_5 {\tiny \big(} T^{\prime\prime\prime} , R_1 , R_2 , R_3 {\tiny \big) }    ,
\end{array}\right. \end{align*}

  \begin{align*} \textit{ for $1 \leq R_1 \leq \underline{\chi}$} 
\end{align*}

\begin{align*}
    \equiv  \left\{\!\begin{array}{ll@{}>{{}}l}
          \pi_{T,1, h} \big(  \varphi^{\mathrm{EP}} {\tiny \big( \underline{\chi}  \big)} \big)   , \\  \pi_{T^{\prime},1, h} \big(  \varphi^{\mathrm{EP}} {\tiny \big( \underline{\chi}  \big)}    \big)     , \\    \pi_{t_c , 1,h} \big(  \varphi^{\mathrm{EP}} {\tiny \big( \underline{\chi}  \big)}   \big)  , \\  \pi_{T^{\prime\prime},1,h} \big(  \varphi^{\mathrm{EP}} {\tiny \big( \underline{\chi}  \big)}   \big)      ,  \\    \pi_{T^{\prime\prime\prime},1,h} \big(  \varphi^{\mathrm{EP}} {\tiny \big( \underline{\chi}  \big)}    \big)       ,      
\end{array}\right.   \textit{ for $1 \leq R_1 \leq \underline{\chi}$} .  
\end{align*}

  \item[$\bullet$] \textbf{(2)}, \textit{The influence of an external field and connectivity events from the origin to a ghost vertex above the characteristic length, but less than or equal to the correlation length, at times $T,T^{\prime},t_c,T^{\prime\prime},T^{\prime\prime\prime}$}:

\begin{align*}
     \left\{\!\begin{array}{ll@{}>{{}}l}
         \textbf{P}_T {\tiny \big[}   0 \overset{+}{\longleftrightarrow}  \textbf{g}  \big| \mu^{\prime}  {\tiny \big]} ,   \\  
         \textbf{P}_{T^{\prime}} {\tiny \big[}   0 \overset{+}{\longleftrightarrow}  \textbf{g}  \big| \mu^{\prime}  {\tiny \big]}       , \\          \textbf{P}_{t_c} {\tiny \big[}   0 \overset{+}{\longleftrightarrow}  \textbf{g}  \big| \mu^{\prime}  {\tiny \big]}       , \\   \textbf{P}_{T^{\prime\prime}} {\tiny \big[}   0 \overset{+}{\longleftrightarrow}  \textbf{g}  \big| \mu^{\prime}  {\tiny \big]}    , \\ \textbf{P}_{T^{\prime\prime\prime}} {\tiny \big[}   0 \overset{+}{\longleftrightarrow}  \textbf{g}  \big| \mu^{\prime}  {\tiny \big]}    ,
\end{array}\right. \textit{ for $\underline{\chi}  <  R_2 \leq \textbf{L}$}      \asymp   \left\{\!\begin{array}{ll@{}>{{}}l}
       F^{\prime}_6  {\tiny \big(} T , R_1 , R_2 , R_3 {\tiny \big) }     ,   \\  F^{\prime}_7 {\tiny \big(} T^{\prime} , R_1 , R_2 , R_3 {\tiny \big) }  
             , \\  F^{\prime}_8 {\tiny \big(} t_c  , R_1 , R_2 , R_3 {\tiny \big) }              , \\   F^{\prime}_9 {\tiny \big(} T^{\prime\prime} , R_1 , R_2 , R_3 {\tiny \big) }    , \\  F^{\prime}_{10} {\tiny \big(} T^{\prime\prime\prime} , R_1 , R_2 , R_3 {\tiny \big) }    ,
\end{array}\right.   \textit{ for $\underline{\chi}  <  R_2 \leq \textbf{L}$}      
\end{align*}

\begin{align*}
    \equiv   \left\{\!\begin{array}{ll@{}>{{}}l}
     \pi_{ T ,1,h} \big(  \varphi^{\mathrm{EP}} {\tiny \big(} \textbf{L} \big/  \underline{\chi}  {\tiny \big)}   \big)   , \\  \pi_{T^{\prime},1 ,h} \big(  \varphi^{\mathrm{EP}} {\tiny \big(} \textbf{L} \big/  \underline{\chi}  {\tiny \big)}   \big)        , \\      \pi_{t_c , 1,h} \big(  \varphi^{\mathrm{EP}} {\tiny \big(} \textbf{L} \big/  \underline{\chi}  {\tiny \big)}   \big)     , \\    \pi_{T^{\prime\prime},1,h} \big(  \varphi^{\mathrm{EP}} {\tiny \big(} \textbf{L} \big/  \underline{\chi}  {\tiny \big)}   \big)   ,  \\   \pi_{T^{\prime\prime\prime },1, h} \big(  \varphi^{\mathrm{EP}} {\tiny \big(} \textbf{L} \big/  \underline{\chi}  {\tiny \big)}   \big)  ,    
\end{array}\right. \textit{ for $\underline{\chi}  <  R_2 \leq \textbf{L}$}     . 
\end{align*}

  \item[$\bullet$] \textbf{(3)}, \textit{The influence of an external field and connectivity events from the origin to a ghost vertex strictly above the correlation length, at times $T,T^{\prime},t_c,T^{\prime\prime},T^{\prime\prime\prime}$}:

\begin{align*}
     \left\{\!\begin{array}{ll@{}>{{}}l}
         \textbf{P}_T {\tiny \big[}   0 \overset{+}{\longleftrightarrow}  \textbf{g} \big| \mu^{\prime}   {\tiny \big]} ,   \\  
         \textbf{P}_{T^{\prime}} {\tiny \big[}   0 \overset{+}{\longleftrightarrow}  \textbf{g}  \big| \mu^{\prime}  {\tiny \big]}       , \\          \textbf{P}_{t_c} {\tiny \big[}   0 \overset{+}{\longleftrightarrow}  \textbf{g}  \big| \mu^{\prime}  {\tiny \big]}       , \\   \textbf{P}_{T^{\prime\prime}} {\tiny \big[}   0 \overset{+}{\longleftrightarrow}  \textbf{g} \big| \mu^{\prime}   {\tiny \big]}    , \\ \textbf{P}_{T^{\prime\prime\prime}} {\tiny \big[}   0 \overset{+}{\longleftrightarrow}  \textbf{g} \big| \mu^{\prime}   {\tiny \big]}    ,
\end{array}\right.  \textit{ for $\textbf{L} <  R_3  $}    \asymp   \left\{\!\begin{array}{ll@{}>{{}}l}
           F^{\prime}_{11}  {\tiny \big(} T , R_1 , R_2 , R_3 {\tiny \big) }     ,   \\  F^{\prime}_{12} {\tiny \big(} T^{\prime} , R_1 , R_2 , R_3 {\tiny \big) }  
             , \\  F^{\prime}_{13} {\tiny \big(} t_c  , R_1 , R_2 , R_3 {\tiny \big) }              , \\   F^{\prime}_{14} {\tiny \big(} T^{\prime\prime} , R_1 , R_2 , R_3 {\tiny \big) }    , \\  F^{\prime}_{15} {\tiny \big(} T^{\prime\prime\prime} , R_1 , R_2 , R_3 {\tiny \big) }     ,
\end{array}\right.   \textit{ for $\textbf{L} <  R_3  $}     
\end{align*}

\begin{align*}
    \equiv   \left\{\!\begin{array}{ll@{}>{{}}l}
     \pi_{T,1,h}   \big(  \varphi^{\mathrm{EP}} {\tiny \big(} \textbf{L} \cdot  \underline{\chi}  {\tiny \big)}   \big)     , \\     \pi_{T^{\prime},1,h}   \big(  \varphi^{\mathrm{EP}} {\tiny \big(} \textbf{L} \cdot  \underline{\chi}  {\tiny \big)}   \big)     , \\    \pi_{t_c,1,h}   \big(  \varphi^{\mathrm{EP}} {\tiny \big(} \textbf{L} \cdot  \underline{\chi}  {\tiny \big)}   \big)      , \\     \pi_{T^{\prime\prime},1,h}   \big(  \varphi^{\mathrm{EP}} {\tiny \big(} \textbf{L} \cdot  \underline{\chi}  {\tiny \big)}   \big)          ,  \\       \pi_{T^{\prime\prime\prime},1,h}   \big(  \varphi^{\mathrm{EP}} {\tiny \big(} \textbf{L} \cdot  \underline{\chi}  {\tiny \big)}   \big)    ,     
\end{array}\right.    \textit{ for $\textbf{L} <  R_3  $}   . 
\end{align*}

\end{itemize}

}

\noindent \boxed{\textbf{Theorem} \text{ } \textit{3.3.1.6} }(\textit{the stopping time associated with the exploration of a double-petal, inner or outer flower domain of the dynamical elliptic percolation model under the bootstrap is related through an up to constants estimate on the homogenization of the influence}). For the stopping time,

{\small

\begin{align*}
   T \equiv \mathrm{inf} \big\{   t :   \mathrm{Rev}_t {\tiny \big(   \omega_{\mathrm{EP}}                      \big) } \equiv 1                     \big\}      ,
\end{align*} 

}

\noindent where $\omega_{\mathrm{EP}}$ denotes a bootstrap percolation configuration with support over a double-petal flower domain, one has that the following up to constants estimates hold for,

{\small

\begin{align*}
    \big( \textbf{P} \cdot \textbf{P}_{t^{\prime}} \big)   {\tiny \big[ T < + \infty  \big]   }     , 
\end{align*}

}

\noindent with:

\begin{itemize}
    \item[$\bullet$] \textbf{(1)}: \textit{The coupling between probability measures of the dynamical elliptic percolation model under the bootstrap below the characteristic length is dependent upon a ratio of influence terms}. The above coupling is bounded above and below by,

{\small 

\begin{align*}
     \big( \textbf{P} \cdot \textbf{P}_{t^{\prime}} \big)   {\tiny \big[ T < + \infty  \big]   }  \asymp  
  \underset{i \in V ( \Lambda_{\underline{\chi}})}{\sum }  \bigg\{  { \frac{\mathrm{d}}{\mathrm{d} t}   \mathrm{Inf} {\tiny \big[ \underline{\chi}  , A  \big| \mu^{\prime} \big]}  } \big/ { \frac{\mathrm{d}}{\mathrm{d} t}  \mathrm{Inf} {\tiny \big[ i  , A  \big| \mu^{\prime} \big]}  }  \bigg\}  , 
\end{align*} 
}

\noindent over the scale up to $\underline{\chi}$

\bigskip 

 \item[$\bullet$] \textbf{(2)}: \textit{The coupling between probability measures of the dynamical elliptic percolation model under the bootstrap at the correlation length is dependent upon a ratio of influence terms from the previously indicated regime below the characteristic length, and also upon an additional ratio of influence terms up to the characteristic length}. The above coupling is bounded above and below by,

{\small \begin{align*} 
  \big( \textbf{P} \cdot \textbf{P}_{t^{\prime}} \big)   {\tiny \big[ T < + \infty  \big]   }    \asymp \underset{i \in V ( \Lambda_{\underline{\chi}})}{\sum }   \bigg\{ { \frac{\mathrm{d}}{\mathrm{d} t}   \mathrm{Inf} {\tiny \big[ \underline{\chi}  , A  \big| \mu^{\prime} \big]}  } \big/ { \frac{\mathrm{d}}{\mathrm{d} t}  \mathrm{Inf} {\tiny \big[ i  , A  \big| \mu^{\prime} \big]}  }  \bigg\} +  \underset{V ( \Lambda_{\textbf{L}} ) \supset V ( \Lambda_{\underline{\chi}})}{\underset{i \in V ( \Lambda_{\textbf{L}})}{\sum }} \bigg\{   { \frac{\mathrm{d}}{\mathrm{d} t}   \mathrm{Inf} {\tiny \big[} \textbf{L} {\tiny , A  \big| \mu^{\prime} \big]}  }  \end{align*}

 \begin{align*}  \big/ { \frac{\mathrm{d}}{\mathrm{d} t}  \mathrm{Inf} {\tiny \big[ i  , A  \big| \mu^{\prime} \big]}  }   \bigg\}  \end{align*}

}

\noindent over the scale up to $\textbf{L}$.

\bigskip

\item[$\bullet$] \textbf{(3)}: \textit{The coupling between probability measures of the dynamical elliptic percolation model under the bootstrap above the correlation length is dependent upon a ratio of influence terms from the previously indicated regimes below the characteristic length and up to the correlation length, in addition to the }. The above coupling is bounded above and below by,

{\small \begin{align*} 
  \big( \textbf{P} \cdot \textbf{P}_{t^{\prime}} \big)   {\tiny \big[ T < + \infty  \big]   }  \asymp   \underset{i \in V ( \Lambda_{\underline{\chi}})}{\sum }  \bigg\{  { \frac{\mathrm{d}}{\mathrm{d} t}   \mathrm{Inf} {\tiny \big[ \underline{\chi}  , A  \big| \mu^{\prime} \big]}  } \big/ { \frac{\mathrm{d}}{\mathrm{d} t}  \mathrm{Inf} {\tiny \big[ i  , A  \big| \mu^{\prime} \big]}  } \bigg\}  +  \underset{V ( \Lambda_{\textbf{L}} ) \supset V ( \Lambda_{\underline{\chi}})}{\underset{i \in V ( \Lambda_{\textbf{L}})}{\sum }}  \bigg\{  { \frac{\mathrm{d}}{\mathrm{d} t}   \mathrm{Inf} {\tiny \big[ } \textbf{L} {\tiny , A  \big| \mu^{\prime} \big]}  } \end{align*}

 \begin{align*} \big/ { \frac{\mathrm{d}}{\mathrm{d} t}  \mathrm{Inf} {\tiny \big[ i  , A  \big| \mu^{\prime} \big]}  } \bigg\}   \end{align*}

   \begin{align*}   +  \underset{V ( \Lambda_{R^{\prime}} ) \supset V ( \Lambda_{\textbf{L}} ) \supset V ( \Lambda_{\underline{\chi}})}{\underset{i \in V ( \Lambda_{R^{\prime}})}{\sum }}  \bigg\{ \frac{\mathrm{d}}{\mathrm{d} t}  \big\{       {\mathrm{Inf} {\tiny \big[ \underline{\chi}  , A  \big| \mu^{\prime} \big]}  } \big\}   \frac{\mathrm{d}}{\mathrm{d} t}  \big\{ {\mathrm{Inf} {\tiny \big[ } \textbf{L}  {\tiny , A  \big| \mu^{\prime} \big]}  }                  \big\}  \big/     { \frac{\mathrm{d}}{\mathrm{d} t}  \mathrm{Inf} {\tiny \big[ i  , A  \big| \mu^{\prime} \big]}  }   \bigg\}      ,  
\end{align*} 
}

\noindent over the scale larger than $\textbf{L}$.

\end{itemize}

\noindent \textbf{Remark} \textit{3.3.1.2}. The above up to constants estimates for the coupling introduce a modification to the connection between the coupling and mixing rate for the planar Random-Cluster model, [11]. Crucially, by conditioning that a suitably defined stopping time is finite the bootstrap percolation configurations obtained from the revealment process introduced in \textbf{Definition} \textit{42} one would be interested in characterizing the behavior of the above ratio of influence terms. In the following results below we make use of the fact that there does not exist an up to constants estimate for the characteristic length in terms of the correlation length to conclude that several closely related expressions hold for the derivative of a nondecreasing event. Such behaviors are related to arguments for demonstrating that crossing events hold with sufficiently high probability, in particular through the arguments in \textit{4.2}.

\bigskip

\noindent \boxed{\textbf{Corollary} \text{ } \textit{3.3.1.1} }(\textit{the derivative of a nondecreasing event for dynamical elliptic percolation under the bootstrap with respect to the intensity $\rho$ after a bootstrap percolation configuration is initialized at inverse temperature $\beta$, and with also respect to the times over which updates dictated by $\lambda$ over '$-1$' sites could possibly occur}). Fix a nondecreasing event $A {\tiny \big( r \big)} \equiv \mathscr{C} {\tiny \big( \mathscr{D} {\tiny \big( r \big)} , \lambda \big)}$ for some $r>0$, $\rho \in {\tiny \big[ 0 , 1 \big]}$, $t>0$, update rule $\lambda$, $\eta > 0$ and the $\eta$-regular quad $\mathscr{D}$ with four demarcated points $a,b,c,d$ on the boundary. For the influence terms,

{\small

\begin{align*}
  \mathrm{Inf}^{\mathrm{Init}}_t {\tiny \big[ i , A  \big| \mu^{\prime} \big]}  \equiv    \mathrm{Inf} {\tiny \big[ i , A  \big| \mu^{\prime} \big]}    ,  \\ \\      \mathrm{Inf}^{\mathrm{Thinned}}_t {\tiny \big[ x , A  \big| \mu^{\prime} \big]}  \equiv  \mathrm{Inf} {\tiny \big[ x , A  \big| \mu^{\prime} \big]}     , 
\end{align*}

}

\noindent corresponding to the initial influence at a site $i$ and the thinned (ie, homogenized) influence away from $i$ (namely for $x \in V \big\{ {\tiny \big(} \textbf{Z}^2 {\tiny \big)} \backslash i \big\}$, respectively, conditionally upon the existence of the graphical representation $\mu^{\prime}$ there exists the following collection of expressions for the second order mixed derivative of $A$ under $\textbf{P}_{t} {\tiny \big[ \cdot \big]}$:

\begin{itemize}
    \item[$\bullet$] \textit{Less than, or equal to, the characteristic length for $R^{\prime} >R > 0$ so that $1 \leq R^{\prime} \leq \underline{\chi}$}. There exists a $C{\tiny \big( \eta \big)}$ for which one has,

{\small

\begin{align*}
   \frac{\mathrm{d}}{\mathrm{d} t} \bigg\{   \frac{\mathrm{d}}{\mathrm{d} \rho }      \textbf{P}_{t} {\tiny \big[  A \big| \mu^{\prime} \big]}            \bigg\} \equiv        \underset{1 \leq R^{\prime\prime} \leq \underline{\chi}}{\sum}       \frac{\mathrm{d}}{\mathrm{d} t} \bigg\{   \frac{\mathrm{d}}{\mathrm{d} \rho }      \textbf{P}_{t} {\tiny \big[  A {\tiny \big( R^{\prime\prime} \big) } \big| \mu^{\prime}  \big]}            \bigg\}         \asymp     R^2 \cdot   \frac{\mathrm{d}}{\mathrm{d} t} \bigg\{    \mathrm{Inf} {\tiny \big[ i , A  \big| \mu^{\prime} \big]}    \bigg\}    +          \underset{i \in V ( \textbf{Z}^2)}{\underset{R \leq R^{\prime} \leq \underline{\chi}}{\sum}}   R^{\prime}  \end{align*}

       \begin{align*}
       \times    \bigg\{   \frac{ \frac{\mathrm{d}}{\mathrm{d} t}   \mathrm{Inf} {\tiny \big[ R^{\prime}  , A  \big| \mu^{\prime} \big]}  }{ \frac{\mathrm{d}}{\mathrm{d} t}  \mathrm{Inf} {\tiny \big[ i  , A  \big| \mu^{\prime} \big]}  }      \bigg\}       .  
\end{align*}

} 

 \item[$\bullet$] \textit{Less than or equal to the correlation length for $R^{\prime} >R > 0$ so that $1  <  R^{\prime} \leq \textbf{L}$}. There exists a $C^{\prime}{\tiny \big( \eta \big)}$ for which one has,

 {\small

\begin{align*}
     \frac{\mathrm{d}}{\mathrm{d} t} \bigg\{   \frac{\mathrm{d}}{\mathrm{d} \rho }      \textbf{P}_{t} {\tiny \big[  A \big| \mu^{\prime} \big]}            \bigg\}  \equiv        \underset{1 \leq R^{\prime\prime} \leq \textbf{L}}{\sum}       \frac{\mathrm{d}}{\mathrm{d} t} \bigg\{   \frac{\mathrm{d}}{\mathrm{d} \rho }      \textbf{P}_{t} {\tiny \big[  A {\tiny \big( R^{\prime\prime} \big) \big| \mu^{\prime}  } \big]}            \bigg\}           \asymp  R^2 \cdot   \frac{\mathrm{d}}{\mathrm{d} t} \bigg\{      \mathrm{Inf} {\tiny \big[ i , A  \big| \mu^{\prime} \big]} \bigg\}  +          \underset{i \in V ( \textbf{Z}^2)}{\underset{R \leq R^{\prime} <  \underline{\chi}}{\sum}}   R^{\prime}  \end{align*}

       \begin{align*}
       \times    \bigg\{      \frac{ \frac{\mathrm{d}}{\mathrm{d} t}   \mathrm{Inf} {\tiny \big[ R^{\prime}  , A  \big| \mu^{\prime} \big]}  }{ \frac{\mathrm{d}}{\mathrm{d} t}  \mathrm{Inf} {\tiny \big[ i  , A  \big| \mu^{\prime} \big]}  }      \bigg\}  +    \underset{i \in V ( \textbf{Z}^2)}{\underset{\underline{\chi}  \leq R^{\prime} \leq \textbf{L}}{\sum}} R^{\prime} \cdot              \bigg\{      \frac{ \frac{\mathrm{d}}{\mathrm{d} t}  \mathrm{Inf} {\tiny \big[ R^{\prime}  , A  \big| \mu^{\prime} \big]}  }{ \frac{\mathrm{d}}{\mathrm{d} t}  \mathrm{Inf} {\tiny \big[ i  , A  \big| \mu^{\prime} \big]}  }      \bigg\}      . 
\end{align*}

}

 \item[$\bullet$] \textit{Strictly above the correlation length for finite $R^{\prime} >R > 0$ under the assumption that there exists $R^{\prime\prime}$ taken sufficiently large so that $R^{\prime\prime} \geq R^{\prime} > \textbf{L}$}. There exists a $C^{\prime\prime}{\tiny \big( \eta \big)}$ for which one has,

 {\small

\begin{align*}
       \frac{\mathrm{d}}{\mathrm{d} t} \bigg\{   \frac{\mathrm{d}}{\mathrm{d} \rho }      \textbf{P}_{t} {\tiny \big[  A \big| \mu^{\prime}  \big]}            \bigg\}   \equiv        \underset{1 \leq R^{\prime\prime\prime} \leq R^{\prime\prime}}{\sum}       \frac{\mathrm{d}}{\mathrm{d} t} \bigg\{   \frac{\mathrm{d}}{\mathrm{d} \rho }      \textbf{P}_{t} {\tiny \big[  A {\tiny \big( R^{\prime\prime\prime} \big) } \big| \mu^{\prime}  \big]}            \bigg\}            \asymp   R^2 \cdot     \frac{\mathrm{d}}{\mathrm{d} t} \bigg\{         \mathrm{Inf} {\tiny \big[ i , A  \big| \mu^{\prime} \big]}     \bigg\}     +            \underset{i \in V ( \textbf{Z}^2)}{\underset{R \leq R^{\prime} <  \underline{\chi}}{\sum}}   R^{\prime}   \end{align*}

       \begin{align*}
       \times   \bigg\{      \frac{ \frac{\mathrm{d}}{\mathrm{d} t}  \mathrm{Inf} {\tiny \big[ R^{\prime}  , A  \big| \mu^{\prime} \big]}  }{ \frac{\mathrm{d}}{\mathrm{d} t}  \mathrm{Inf} {\tiny \big[ i  , A  \big| \mu^{\prime} \big]}  }      \bigg\}     \end{align*}

       \begin{align*} +    \underset{i \in V ( \textbf{Z}^2)}{\underset{\underline{\chi}  \leq R^{\prime} \leq \textbf{L} }{\sum}} R^{\prime} \cdot             \bigg\{      \frac{ \frac{\mathrm{d}}{\mathrm{d} t}  \mathrm{Inf} {\tiny \big[ R^{\prime}  , A  \big| \mu^{\prime} \big]}  }{ \frac{\mathrm{d}}{\mathrm{d} t}  \mathrm{Inf} {\tiny \big[ i  , A  \big| \mu^{\prime} \big]}  }      \bigg\}           +   \underset{i \in V ( \textbf{Z}^2 )}{\underset{\textbf{L} < R^{\prime} \leq R^{\prime\prime}}{\sum}}          R^{\prime} \cdot     \frac{\mathrm{d}}{\mathrm{d} t} \bigg\{       {\mathrm{Inf} {\tiny \big[ R^{\prime}  , A  \big| \mu^{\prime} \big]}  } \bigg\} \cdot  \frac{\mathrm{d}}{\mathrm{d} t}  \bigg\{ {\mathrm{Inf} {\tiny \big[ i  , A  \big| \mu^{\prime} \big]}  }                  \bigg\}     .  
\end{align*}

}

\end{itemize}

\noindent \textbf{Remark} \textit{3.3.1.3}. The three above expressions for up to constants estimates of the derivative of a nondecreasing event with respect to $\rho$, and then with respect to $t$, are related to the relation between the mixing rate and pivotality for the bootstrap percolation model (and hence, for Glauber dynamics of the Ising model) stated in \boxed{\textbf{Theorem} \text{ } \textit{3.3.1.1}}. In particular, at the scale $R^2$ one encounters a term from a single influence term at a single site $i \in V \big( \textbf{Z}^2 \big)$. However, beyond the scale $R^2$ at which a \textit{single} influencd term appears one encounters different possibilities for additional higher-order contributions to the derivative beyond the influence at $i$; such possibilities include: (1) at scales up to $\underline{\chi}$ one encounters contributions from the ratio of the homogenized (ie, thinned) influence terms at the scale $R^{\prime}$ in comparison to the influence at $i$; (2)  at scales strictly above $\underline{\chi}$ and up to $\textbf{L}$ one encounters a ratio between the two homogenized influence terms described in the previous item; (3) at scales strictly larger than $\textbf{L}$ one encounters contributions from the \textit{multiplication} of initial and homogenized influence terms as opposed to the \textit{ratio} between them.

\bigskip

\noindent In tandem with the above result on the derivatives of nondecreasing events we also demonstrate how the derivative of the alternating arm event can be related to the above up to constants estimates. 

 \bigskip

\noindent \boxed{\textbf{Proposition} \text{ } \textit{3.3.1.1} }(\textit{up to constants estimates for the derivative of an increasing event in terms of the homogenized influence terms}). Recall the event $A$ introduced in the previous item above. In addition to this crossing event, denote the alternating arm event,

 {\small
 
 \begin{align*}
    A_{\sigma} {\tiny \big( r , R , \lambda \big)} \equiv \big\{ \textit{There exists a bootstrap percolation configuration that is measurable wrt $\textbf{P}_t {\tiny \big[ \cdot \big]}$ so that} \\ \textit{$+$ and $-$ arms emanating from $\partial \Lambda_r$ not only intersect $\partial \Lambda_R$, but also alternate between} \\ \textit{$+$ and $-$ connected components}         \big\}      ,
 \end{align*}

 }

\noindent of $+$ and $-$ arms given a \textit{pattern} $\sigma$ (ie, $\sigma \equiv + - + - \cdots$ consists of finitely many $+$ and $-$ alternating arms, with special cases of the pattern $\sigma_{+-}$ and $\sigma_{-+}$ denoting two alternating arms that are $+$ and $-$, and $-$ and $+$, respectively). For two such crossing events one has:

{\small \begin{itemize}
\item[$\bullet$] \textit{Less than, or equal to, the characteristic length for $R^{\prime} > R > 0$ so that $1 \leq R^{\prime} \leq \underline{\chi}$}. Recall $C {\tiny \big( \eta \big)}$ provided in the first statement of the previous result. There exists $C^{\prime}_1  {\tiny \big( \eta \big)} \neq C^{\prime}_2  {\tiny \big( \eta \big)} \neq C {\tiny \big( \eta \big)}$, in addition to $C^{\prime}_1  {\tiny \big( \eta , \sigma \big)} \neq C^{\prime}_2  {\tiny \big( \eta , \sigma \big)} $ for which:

\begin{itemize}

\item[$\bullet$] \textbf{(i)}:

   {\small
   
   \begin{align*}
  C^{\prime}_1 {\tiny \big( \eta \big)}  \bigg(       R^2 \cdot   \frac{\mathrm{d}}{\mathrm{d} t} \bigg\{    \mathrm{Inf} {\tiny \big[ i , A  \big| \mu^{\prime} \big]}    \bigg\}    +          \underset{i \in V ( \textbf{Z}^2)}{\underset{R \leq R^{\prime} \leq \underline{\chi}}{\sum}}   R^{\prime} \cdot  \bigg\{   \frac{ \frac{\mathrm{d}}{\mathrm{d} t} \mathrm{Inf} {\tiny \big[ R^{\prime}  , A  \big| \mu^{\prime} \big]}  }{ \frac{\mathrm{d}}{\mathrm{d} t}  \mathrm{Inf} {\tiny \big[ i  , A  \big| \mu^{\prime} \big]}  }      \bigg\}      \bigg)      \leq       \underset{1 \leq R^{\prime\prime} \leq \underline{\chi}}{\sum}       \frac{\mathrm{d}}{\mathrm{d} t} \bigg\{   \frac{\mathrm{d}}{\mathrm{d} \rho }      \textbf{P}_{t} {\tiny \big[  A {\tiny \big( R^{\prime\prime} \big) } \big]}            \bigg\} \end{align*}

  \begin{align*} \leq C^{\prime}_2 {\tiny \big( \eta \big)} \bigg(        \underset{i \in V ( \textbf{Z}^2)}{\underset{1 \leq i \leq R}{\sum}}   i \cdot   \frac{\mathrm{d}}{\mathrm{d} t} \bigg\{    \mathrm{Inf} {\tiny \big[ i , A  \big| \mu^{\prime} \big]}    \bigg\}    +          \underset{i \in V ( \textbf{Z}^2)}{\underset{R \leq R^{\prime} \leq \underline{\chi}}{\sum}}   R^{\prime} \cdot   \bigg\{   \frac{ \frac{\mathrm{d}}{\mathrm{d} t}  \mathrm{Inf} {\tiny \big[ R^{\prime}  , A  \big| \mu^{\prime} \big]}  }{ \frac{\mathrm{d}}{\mathrm{d} t}  \mathrm{Inf} {\tiny \big[ i  , A  \big| \mu^{\prime} \big]}  }      \bigg\}           \bigg)      .  
   \end{align*}

   }

\item[$\bullet$] \textbf{(ii)}: An estimate of the above form holds upon replacing,

{\small

\begin{align*}
  C^{\prime}_1 {\tiny \big( \eta \big)} \longleftrightarrow   C^{\prime}_1 {\tiny \big( \eta , \sigma  \big)}  , \\  C^{\prime}_2 {\tiny \big( \eta \big)} \longleftrightarrow  C^{\prime}_2 {\tiny \big( \eta , \sigma  \big)}   , \end{align*}

 \begin{align*} \underset{1 \leq R^{\prime\prime} \leq \underline{\chi}}{\sum}     \frac{\mathrm{d}}{\mathrm{d} t} \bigg\{   \frac{\mathrm{d}}{\mathrm{d} \rho }      \textbf{P}_{t} {\tiny \big[  A {\tiny \big( R^{\prime\prime} \big) }  \big| \mu^{\prime} \big]}            \bigg\} \longleftrightarrow  \frac{\mathrm{d}}{\mathrm{d} t} \bigg\{   \frac{\mathrm{d}}{\mathrm{d} \rho }   \mathrm{log}   \textbf{P}_{t} {\tiny \big[  A_{\sigma} {\tiny \big( r, \underline{\chi} , \lambda  \big) }  \big| \mu^{\prime} \big]}            \bigg\}  . 
\end{align*} 

}

\end{itemize}

\item[$\bullet$] \textit{Less than or equal to the correlation length for $R^{\prime} >R > 0$ so that $1  <  R^{\prime} \leq \textbf{L}$}. Recall $C^{\prime} {\tiny \big( \eta \big)}$ provided in the second statement of the previous result. There exists $C^{\prime}_3 {\tiny \big( \eta \big)} \neq C^{\prime}_4 {\tiny \big( \eta \big)} \neq C^{\prime} {\tiny \big( \eta \big)}$, in addition to $C^{\prime}_3  {\tiny \big( \eta , \sigma \big)} \neq C^{\prime}_4  {\tiny \big( \eta , \sigma \big)} $ for which,

\begin{itemize}

\item[$\bullet$] \textbf{(i)}: 

{\small

\begin{align*}
 C^{\prime}_3  {\tiny \big( \eta \big)}  \bigg(       R^2 \cdot   \frac{\mathrm{d}}{\mathrm{d} t} \bigg\{      \mathrm{Inf} {\tiny \big[ i , A  \big| \mu^{\prime} \big]} \bigg\}  +          \underset{i \in V ( \textbf{Z}^2)}{\underset{R \leq R^{\prime} <  \underline{\chi}}{\sum}}   R^{\prime} \cdot   \bigg\{      \frac{ \frac{\mathrm{d}}{\mathrm{d} t}  \mathrm{Inf} {\tiny \big[ R^{\prime}  , A  \big| \mu^{\prime} \big]}  }{ \frac{\mathrm{d}}{\mathrm{d} t}  \mathrm{Inf} {\tiny \big[ i  , A  \big| \mu^{\prime} \big]}  }      \bigg\}   +          \underset{i \in V ( \textbf{Z}^2)}{\underset{\underline{\chi}  \leq R^{\prime} \leq \textbf{L}}{\sum}} R^{\prime} \end{align*}

    \begin{align*} \times           \bigg\{      \frac{ \frac{\mathrm{d}}{\mathrm{d} t}  \mathrm{Inf} {\tiny \big[ R^{\prime}  , A  \big| \mu^{\prime} \big]}  }{ \frac{\mathrm{d}}{\mathrm{d} t}  \mathrm{Inf} {\tiny \big[ i  , A  \big| \mu^{\prime} \big]}  }      \bigg\}       \bigg) \end{align*}

  \begin{align*}    \leq  \underset{1 \leq R^{\prime\prime} \leq \textbf{L}}{\sum}       \frac{\mathrm{d}}{\mathrm{d} t} \bigg\{   \frac{\mathrm{d}}{\mathrm{d} \rho }      \textbf{P}_{t} {\tiny \big[  A {\tiny \big( R^{\prime\prime} \big) } \big]}            \bigg\}           \leq  C^{\prime}_4  {\tiny \big( \eta \big)} \bigg(   \underset{i \in V ( \textbf{Z}^2)}{\underset{1 \leq i \leq R}{\sum}}   i \cdot   \frac{\mathrm{d}}{\mathrm{d} t} \bigg\{    \mathrm{Inf} {\tiny \big[ i , A  \big| \mu^{\prime} \big]}    \bigg\}       +     \underset{i \in V ( \textbf{Z}^2)}{\underset{R \leq R^{\prime} <  \underline{\chi}}{\sum}}   R^{\prime}  \end{align*}

       \begin{align*}
       \times     \bigg\{      \frac{ \frac{\mathrm{d}}{\mathrm{d} t}  \mathrm{Inf} {\tiny \big[ R^{\prime}  , A  \big| \mu^{\prime} \big]}  }{ \frac{\mathrm{d}}{\mathrm{d} t}  \mathrm{Inf} {\tiny \big[ i  , A  \big| \mu^{\prime} \big]}  }      \bigg\}    +          \underset{i \in V ( \textbf{Z}^2)}{\underset{\underline{\chi}  \leq R^{\prime} \leq \textbf{L}}{\sum}} R^{\prime} \cdot              \bigg\{      \frac{ \frac{\mathrm{d}}{\mathrm{d} t}  \mathrm{Inf} {\tiny \big[ R^{\prime}  , A  \big| \mu^{\prime} \big]}  }{ \frac{\mathrm{d}}{\mathrm{d} t}  \mathrm{Inf} {\tiny \big[ i  , A  \big| \mu^{\prime} \big]}  }      \bigg\}    \bigg)     .
\end{align*}

}

\item[$\bullet$] \textbf{(ii)}: An estimate of the above form holds upon replacing,

{\small

\begin{align*}
   C^{\prime}_3 {\tiny \big( \eta \big)} \longleftrightarrow   C^{\prime}_3 {\tiny \big( \eta , \sigma  \big)}  , \\  C^{\prime}_4 {\tiny \big( \eta \big)} \longleftrightarrow  C^{\prime}_4 {\tiny \big( \eta , \sigma  \big)}   , \end{align*}

 \begin{align*}  \underset{1 \leq R^{\prime\prime} \leq \textbf{L}}{\sum}    \frac{\mathrm{d}}{\mathrm{d} t} \bigg\{   \frac{\mathrm{d}}{\mathrm{d} \rho }      \textbf{P}_{t} {\tiny \big[  A {\tiny \big( R^{\prime\prime} \big)  \big| \mu^{\prime} } \big]}            \bigg\} \longleftrightarrow  \frac{\mathrm{d}}{\mathrm{d} t} \bigg\{   \frac{\mathrm{d}}{\mathrm{d} \rho }   \mathrm{log}   \textbf{P}_{t} {\tiny \big[  A_{\sigma}} {\tiny \big( r,} \textbf{L} {\tiny , \lambda  \big) } {\tiny \big| \mu^{\prime}  \big]  }           \bigg\}  .   
\end{align*} 

}

\end{itemize}

\item[$\bullet$] \textit{Strictly above the correlation length for finite $R^{\prime} >R > 0$ under the assumption that there exists $R^{\prime\prime}$ taken sufficiently large so that $R^{\prime\prime} \geq R^{\prime} > \textbf{L}$}. Recall $C^{\prime\prime} {\tiny \big( \eta \big)}$ provided in the third statement of the previous result. There exists $C^{\prime}_5 {\tiny \big( \eta \big)} \neq C^{\prime}_6 {\tiny \big( \eta \big)} \neq C^{\prime\prime} {\tiny \big( \eta \big)}$, in addition to $C^{\prime}_5  {\tiny \big( \eta , \sigma \big)} \neq C^{\prime}_6  {\tiny \big( \eta , \sigma \big)} $ for which,

\begin{itemize}

\item[$\bullet$] \textbf{(i)}:

{\small

\begin{align*}
 C^{\prime}_5 {\tiny \big( \eta \big)} \bigg(       R^2 \cdot     \frac{\mathrm{d}}{\mathrm{d} t} \bigg\{         \mathrm{Inf} {\tiny \big[ i , A  \big| \mu^{\prime} \big]}     \bigg\}     +            \underset{i \in V ( \textbf{Z}^2)}{\underset{R \leq R^{\prime} <  \underline{\chi}}{\sum}}   R^{\prime} \cdot   \frac{\mathrm{d}}{\mathrm{d} t} \bigg\{      \frac{\mathrm{Inf} {\tiny \big[ R^{\prime}  , A  \big| \mu^{\prime} \big]}  }{\mathrm{Inf} {\tiny \big[ i  , A  \big| \mu^{\prime} \big]}  }      \bigg\}                +    \underset{i \in V ( \textbf{Z}^2)}{\underset{\underline{\chi}  \leq R^{\prime} \leq \textbf{L} }{\sum}} R^{\prime} \cdot               \bigg\{      \frac{ \frac{\mathrm{d}}{\mathrm{d} t}  \mathrm{Inf} {\tiny \big[ R^{\prime}  , A  \big| \mu^{\prime} \big]}  }{ \frac{\mathrm{d}}{\mathrm{d} t}  \mathrm{Inf} {\tiny \big[ i  , A  \big| \mu^{\prime} \big]}  }      \bigg\}   \end{align*}
 
 \begin{align*} +   \underset{i \in V ( \textbf{Z}^2 )}{\underset{\textbf{L} < R^{\prime} \leq R^{\prime\prime}}{\sum}}          R^{\prime} \cdot     \frac{\mathrm{d}}{\mathrm{d} t} \bigg\{       {\mathrm{Inf} {\tiny \big[ R^{\prime}  , A  \big| \mu^{\prime} \big]}  } \bigg\}  \cdot \frac{\mathrm{d}}{\mathrm{d} t}  \bigg\{ {\mathrm{Inf} {\tiny \big[ i  , A  \big| \mu^{\prime} \big]}  }                  \bigg\}     \bigg)      \leq   \underset{1 \leq R^{\prime\prime\prime} \leq R^{\prime\prime}}{\sum}       \frac{\mathrm{d}}{\mathrm{d} t} \bigg\{   \frac{\mathrm{d}}{\mathrm{d} \rho }      \textbf{P}_{t} {\tiny \big[  A {\tiny \big( R^{\prime\prime\prime} \big) } \big]}            \bigg\}  \end{align*}
 
 \begin{align*}   \leq  C^{\prime}_6 {\tiny \big( \eta \big)} \bigg(    \underset{i \in V ( \textbf{Z}^2)}{\underset{1 \leq i \leq R}{\sum}}   i \cdot   \frac{\mathrm{d}}{\mathrm{d} t} \bigg\{    \mathrm{Inf} {\tiny \big[ i , A  \big| \mu^{\prime} \big]}    \bigg\}   +               \underset{i \in V ( \textbf{Z}^2)}{\underset{R \leq R^{\prime} <  \underline{\chi}}{\sum}}   R^{\prime} \cdot   \bigg\{      \frac{ \frac{\mathrm{d}}{\mathrm{d} t}  \mathrm{Inf} {\tiny \big[ R^{\prime}  , A  \big| \mu^{\prime} \big]}  }{ \frac{\mathrm{d}}{\mathrm{d} t}  \mathrm{Inf} {\tiny \big[ i  , A  \big| \mu^{\prime} \big]}  }      \bigg\}                +    \underset{i \in V ( \textbf{Z}^2)}{\underset{\underline{\chi}  \leq R^{\prime} \leq \textbf{L} }{\sum}} R^{\prime}  \end{align*}

       \begin{align*}
       \times              \bigg\{      \frac{ \frac{\mathrm{d}}{\mathrm{d} t}  \mathrm{Inf} {\tiny \big[ R^{\prime}  , A  \big| \mu^{\prime} \big]}  }{ \frac{\mathrm{d}}{\mathrm{d} t}  \mathrm{Inf} {\tiny \big[ i  , A  \big| \mu^{\prime} \big]}  }      \bigg\}     +   \underset{i \in V ( \textbf{Z}^2 )}{\underset{\textbf{L} < R^{\prime} \leq R^{\prime\prime}}{\sum}}          R^{\prime} \cdot     \frac{\mathrm{d}}{\mathrm{d} t} \bigg\{       {\mathrm{Inf} {\tiny \big[ R^{\prime}  , A  \big| \mu^{\prime} \big]}  }  \bigg\} \cdot  \frac{\mathrm{d}}{\mathrm{d} t}  \bigg\{ {\mathrm{Inf} {\tiny \big[ i  , A  \big| \mu^{\prime} \big]}  }                  \bigg\}                     \bigg)     . 
\end{align*}

}

\item[$\bullet$] \textbf{(ii)}: An estimate of the above form holds upon replacing,

{\small

\begin{align*}
  C^{\prime}_5 {\tiny \big( \eta \big)} \longleftrightarrow   C^{\prime}_5 {\tiny \big( \eta , \sigma  \big)}  , \\  C^{\prime}_6 {\tiny \big( \eta \big)} \longleftrightarrow  C^{\prime}_6 {\tiny \big( \eta , \sigma  \big)}   , \end{align*}

 \begin{align*}  \underset{1 \leq R^{\prime\prime\prime} \leq R^{\prime\prime}}{\sum}    \frac{\mathrm{d}}{\mathrm{d} t} \bigg\{   \frac{\mathrm{d}}{\mathrm{d} \rho }      \textbf{P}_{t} {\tiny \big[  A {\tiny \big( R^{\prime\prime} \big) \big| \mu^{\prime} } \big]}            \bigg\} \longleftrightarrow  \frac{\mathrm{d}}{\mathrm{d} t} \bigg\{   \frac{\mathrm{d}}{\mathrm{d} \rho }   \mathrm{log}   \textbf{P}_{t} {\tiny \big[  A_{\sigma} {\tiny \big( r, R^{\prime\prime} , \lambda  \big) \big| \mu^{\prime} } \big]}            \bigg\}  . 
\end{align*} 

}

\end{itemize}

\end{itemize} }

\noindent \textbf{Remark} \textit{3.3.1.4}. The above constants for which the derivatives of the nondecreasing events corresponding to the crossing events across $\mathscr{D}$, as well as for the alternating arm events given any possible $\sigma$ satisfy $C^{\prime}_6 > C^{\prime}_5 > \cdots > C^{\prime}_1$ for the constants appearing in the up to constants estimates for,

 \begin{figure}
\begin{center}
\includegraphics[width=0.65\columnwidth]{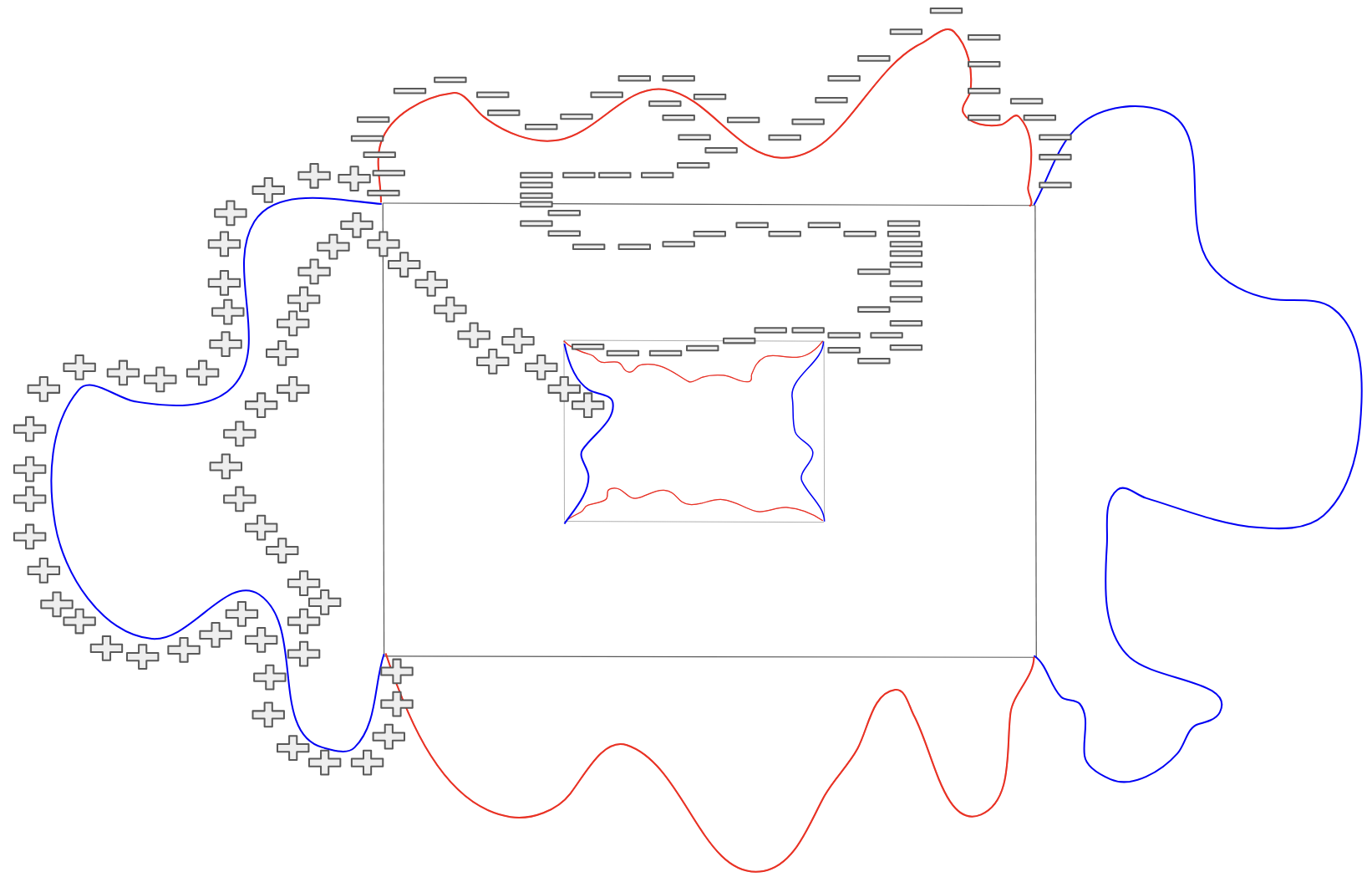}
\end{center}
\caption{\textit{A depiction of a $+$ connected component from a bootstrap percolation configuration for which two primal petals of the inner and outer flower domains are connected, in addition to a $-$ connected component from another bootstrap percolation configuration for which two dual petals of the inner and outer flower domains are connected. $+$ and $-$ boundary conditions are enforced through the sites that are incident to the boundaries of the primal and dual petals, respectively.}}
\end{figure}

 {\small \begin{align*} \underset{1 \leq R^{\prime\prime} \leq \underline{\chi}}{\sum}     \frac{\mathrm{d}}{\mathrm{d} t} \bigg\{   \frac{\mathrm{d}}{\mathrm{d} \rho }      \textbf{P}_{t} {\tiny \big[  A {\tiny \big( R^{\prime\prime} \big) } \big| \mu^{\prime} \big]}            \bigg\} , \\     \underset{1 \leq R^{\prime\prime} \leq \textbf{L}}{\sum}    \frac{\mathrm{d}}{\mathrm{d} t} \bigg\{   \frac{\mathrm{d}}{\mathrm{d} \rho }      \textbf{P}_{t} {\tiny \big[  A {\tiny \big( R^{\prime\prime} \big) \big| \mu^{\prime} } \big]}            \bigg\}       , \\      \underset{1 \leq R^{\prime\prime\prime} \leq R^{\prime\prime}}{\sum}    \frac{\mathrm{d}}{\mathrm{d} t} \bigg\{   \frac{\mathrm{d}}{\mathrm{d} \rho }      \textbf{P}_{t} {\tiny \big[  A {\tiny \big( R^{\prime\prime\prime} \big) \big| \mu^{\prime} } \big]}            \bigg\}              , \end{align*}
}

\noindent and for, 

{\small

\begin{align*}
 \frac{\mathrm{d}}{\mathrm{d} t} \bigg\{   \frac{\mathrm{d}}{\mathrm{d} \rho }   \mathrm{log}   \textbf{P}_{t} {\tiny \big[  A_{\sigma} {\tiny \big( r, \underline{\chi} , \lambda  \big) \big| \mu^{\prime} } \big]}            \bigg\}  , \\ \frac{\mathrm{d}}{\mathrm{d} t} \bigg\{   \frac{\mathrm{d}}{\mathrm{d} \rho }   \mathrm{log}   \textbf{P}_{t} {\tiny \big[  A_{\sigma}} {\tiny \big( r,} \textbf{L} {\tiny , \lambda  \big) } {\tiny \big]  \big| \mu^{\prime} }           \bigg\}   , \\      \frac{\mathrm{d}}{\mathrm{d} t} \bigg\{   \frac{\mathrm{d}}{\mathrm{d} \rho }   \mathrm{log}   \textbf{P}_{t} {\tiny \big[  A_{\sigma} {\tiny \big( r, R^{\prime\prime} , \lambda  \big) \big| \mu^{\prime} } \big]}            \bigg\}      , 
\end{align*}

}

\noindent respectively.

\bigskip

\noindent Besides up to constants estimates on the derivative of nondecreasing events, as well as for the alternating arm events, below we demonstrate how a fundamental difference in the mixing property in the bootstrap percolation setting is related to the following results. 

\bigskip

\noindent \boxed{\textbf{Proposition} \text{ } \textit{3.3.1.2} }(\textit{up to constants estimates of the derivative of the natural logarithm of the covariance underlying the dynamical elliptic percolation model under the bootstrap}). Fix the constants $C^{\prime\prime}_1, C^{\prime\prime}_2$, $C^{\prime\prime\prime}_1, C^{\prime\prime\prime}_2$, $C^{\prime\prime\prime\prime}_1, C^{\prime\prime\prime\prime}_2$. For two respective spins $\sigma_{\rho,x_1 } {\tiny \big( t  \big)}$, $\sigma_{\rho,x_2 } {\tiny \big( t  \big)}$ at the sites $x_1 \neq x_2 \in V {\tiny \big(} \textbf{Z}^2 {\tiny \big)}$ the time-dependent covariance function exhibits the following three possible behaviors:

{\small \begin{itemize}
\item[$\bullet$] \textit{Less than, or equal to, the characteristic length for $R^{\prime} > R > 0$ so that $1 \leq R^{\prime} \leq \underline{\chi}$}. One has that,

{\small

\begin{align*}
   C^{\prime\prime}_1             \bigg(     \underset{i \in V ( \textbf{Z}^2)}{\underset{1 \leq i \leq R}{\sum}}   i \cdot   \frac{\mathrm{d}}{\mathrm{d} t} \bigg\{    \mathrm{Inf} {\tiny \big[ i , A  \big| \mu^{\prime} \big]}    \bigg\}    +          \underset{i \in V ( \textbf{Z}^2)}{\underset{R \leq R^{\prime} \leq \underline{\chi}}{\sum}}   R^{\prime} \cdot  \bigg\{   \frac{ \frac{\mathrm{d}}{\mathrm{d} t}  \mathrm{Inf} {\tiny \big[ R^{\prime}  , A  \big| \mu^{\prime} \big]}  }{ \frac{\mathrm{d}}{\mathrm{d} t}  \mathrm{Inf} {\tiny \big[ i  , A  \big| \mu^{\prime} \big]}  }      \bigg\}     \bigg)     \leq    \bigg|        \frac{\mathrm{d}}{\mathrm{d} t} \bigg\{   \frac{\mathrm{d}}{\mathrm{d} \rho }      \mathrm{Cov}_{t} {\tiny \big[    \sigma_{\rho,x_1 } {\tiny \big( t  \big)} ,     }                     \end{align*}

  \begin{align*}                 {\tiny , \sigma_{\rho,x_2 } {\tiny \big( t  \big)}      \big]}            \bigg\}          \bigg|    \leq             C^{\prime\prime}_2 \bigg(       \underset{i \in V ( \textbf{Z}^2)}{\underset{1 \leq i \leq R}{\sum}}   i \cdot   \frac{\mathrm{d}}{\mathrm{d} t} \bigg\{    \mathrm{Inf} {\tiny \big[ i , A  \big| \mu^{\prime} \big]}    \bigg\}    +          \underset{i \in V ( \textbf{Z}^2)}{\underset{R \leq R^{\prime} \leq \underline{\chi}}{\sum}}   R^{\prime} \cdot \bigg\{   \frac{ \frac{\mathrm{d}}{\mathrm{d} t}  \mathrm{Inf} {\tiny \big[ R^{\prime}  , A  \big| \mu^{\prime} \big]}  }{ \frac{\mathrm{d}}{\mathrm{d} t}  \mathrm{Inf} {\tiny \big[ i  , A  \big| \mu^{\prime} \big]}  }      \bigg\}           \bigg)              .  
\end{align*}

}

\item[$\bullet$] \textit{Less than or equal to the correlation length for $R^{\prime} >R > 0$ so that $1  <  R^{\prime} \leq \textbf{L}$}. One has that,

{\small

\begin{align*}
   C^{\prime\prime\prime}_1 \bigg(     \underset{i \in V ( \textbf{Z}^2)}{\underset{1 \leq i \leq R}{\sum}}   i \cdot   \frac{\mathrm{d}}{\mathrm{d} t} \bigg\{    \mathrm{Inf} {\tiny \big[ i , A  \big| \mu^{\prime} \big]}    \bigg\}      +     \underset{i \in V ( \textbf{Z}^2)}{\underset{R \leq R^{\prime} <  \underline{\chi}}{\sum}}   R^{\prime} \cdot   \bigg\{      \frac{ \frac{\mathrm{d}}{\mathrm{d} t}  \mathrm{Inf} {\tiny \big[ R^{\prime}  , A  \big| \mu^{\prime} \big]}  }{ \frac{\mathrm{d}}{\mathrm{d} t}  \mathrm{Inf} {\tiny \big[ i  , A  \big| \mu^{\prime} \big]}  }      \bigg\}    +          \underset{i \in V ( \textbf{Z}^2)}{\underset{\underline{\chi}  \leq R^{\prime} \leq \textbf{L}}{\sum}} R^{\prime} \end{align*}

    \begin{align*} \times \bigg\{      \frac{ \frac{\mathrm{d}}{\mathrm{d} t}  \mathrm{Inf} {\tiny \big[ R^{\prime}  , A  \big| \mu^{\prime} \big]}  }{ \frac{\mathrm{d}}{\mathrm{d} t}  \mathrm{Inf} {\tiny \big[ i  , A  \big| \mu^{\prime} \big]}  }      \bigg\}                \bigg) \end{align*}

  \begin{align*}     \leq    \bigg|        \frac{\mathrm{d}}{\mathrm{d} t} \bigg\{   \frac{\mathrm{d}}{\mathrm{d} \rho }      \mathrm{Cov}_{t} {\tiny \big[   \sigma_{\rho,x_1 } {\tiny \big( t  \big)}  , \sigma_{\rho,x_2 } {\tiny \big( t  \big)}      \big]}            \bigg\}          \bigg|       \leq             C^{\prime\prime\prime}_2 \bigg(       \underset{i \in V ( \textbf{Z}^2)}{\underset{1 \leq i \leq R}{\sum}}   i \cdot   \frac{\mathrm{d}}{\mathrm{d} t} \bigg\{    \mathrm{Inf} {\tiny \big[ i , A  \big| \mu^{\prime} \big]}    \bigg\}    +     \underset{i \in V ( \textbf{Z}^2)}{\underset{R \leq R^{\prime} <  \underline{\chi}}{\sum}}   R^{\prime}  \end{align*}

  \begin{align*}  \times    \bigg\{      \frac{ \frac{\mathrm{d}}{\mathrm{d} t}  \mathrm{Inf} {\tiny \big[ R^{\prime}  , A  \big| \mu^{\prime} \big]}  }{ \frac{\mathrm{d}}{\mathrm{d} t}  \mathrm{Inf} {\tiny \big[ i  , A  \big| \mu^{\prime} \big]}  }      \bigg\}     +          \underset{i \in V ( \textbf{Z}^2)}{\underset{\underline{\chi}  \leq R^{\prime} \leq \textbf{L}}{\sum}} R^{\prime} \cdot             \bigg\{      \frac{ \frac{\mathrm{d}}{\mathrm{d} t}  \mathrm{Inf} {\tiny \big[ R^{\prime}  , A  \big| \mu^{\prime} \big]}  }{ \frac{\mathrm{d}}{\mathrm{d} t}  \mathrm{Inf} {\tiny \big[ i  , A  \big| \mu^{\prime} \big]}  }      \bigg\}             \bigg)      .  
\end{align*}

}

\item[$\bullet$] \textit{Strictly above the correlation length for finite $R^{\prime} >R > 0$ under the assumption that there exists $R^{\prime\prime}$ taken sufficiently large so that $R^{\prime\prime} \geq R^{\prime} > \textbf{L}$}. One has that,

{\small

\begin{align*}
   C^{\prime\prime\prime\prime}_1 \bigg(      \underset{i \in V ( \textbf{Z}^2)}{\underset{1 \leq i \leq R}{\sum}}   i \cdot   \frac{\mathrm{d}}{\mathrm{d} t} \bigg\{    \mathrm{Inf} {\tiny \big[ i , A  \big| \mu^{\prime} \big]}    \bigg\}   +               \underset{i \in V ( \textbf{Z}^2)}{\underset{R \leq R^{\prime} <  \underline{\chi}}{\sum}}   R^{\prime} \cdot   \bigg\{      \frac{ \frac{\mathrm{d}}{\mathrm{d} t}  \mathrm{Inf} {\tiny \big[ R^{\prime}  , A  \big| \mu^{\prime} \big]}  }{ \frac{\mathrm{d}}{\mathrm{d} t}  \mathrm{Inf} {\tiny \big[ i  , A  \big| \mu^{\prime} \big]}  }      \bigg\}                +    \underset{i \in V ( \textbf{Z}^2)}{\underset{\underline{\chi}  \leq R^{\prime} \leq \textbf{L} }{\sum}} R^{\prime} \end{align*}

            \begin{align*} \times \bigg\{      \frac{\frac{\mathrm{d}}{\mathrm{d} t}  \mathrm{Inf} {\tiny \big[ R^{\prime}  , A  \big| \mu^{\prime} \big]}  }{ \frac{\mathrm{d}}{\mathrm{d} t}  \mathrm{Inf} {\tiny \big[ i  , A  \big| \mu^{\prime} \big]}  }      \bigg\}       \end{align*}

  \begin{align*}  +   \underset{i \in V ( \textbf{Z}^2 )}{\underset{\textbf{L} < R^{\prime} \leq R^{\prime\prime}}{\sum}}          R^{\prime} \cdot     \frac{\mathrm{d}}{\mathrm{d} t} \bigg\{       {\mathrm{Inf} {\tiny \big[ R^{\prime}  , A  \big| \mu^{\prime} \big]}  } \bigg\}  \cdot \frac{\mathrm{d}}{\mathrm{d} t}  \bigg\{  {\mathrm{Inf} {\tiny \big[ i  , A  \big| \mu^{\prime} \big]}  }                  \bigg\}                               \bigg)    \leq    \bigg|        \frac{\mathrm{d}}{\mathrm{d} t} \bigg\{   \frac{\mathrm{d}}{\mathrm{d} \rho }      \mathrm{Cov}_{t} {\tiny \big[    \sigma_{\rho,x_1 } {\tiny \big( t  \big)}  , \sigma_{\rho,x_2 } {\tiny \big( t  \big)}         \big]}            \bigg\}          \bigg|      \end{align*}
  
  \begin{align*} \leq             C^{\prime\prime\prime\prime}_2   \bigg(     \underset{i \in V ( \textbf{Z}^2)}{\underset{1 \leq i \leq R}{\sum}}   i   \cdot   \frac{\mathrm{d}}{\mathrm{d} t} \bigg\{    \mathrm{Inf} {\tiny \big[ i , A  \big| \mu^{\prime} \big]}    \bigg\}    +               \underset{i \in V ( \textbf{Z}^2)}{\underset{R \leq R^{\prime} <  \underline{\chi}}{\sum}}   R^{\prime} \cdot   \bigg\{      \frac{ \frac{\mathrm{d}}{\mathrm{d} t}  \mathrm{Inf} {\tiny \big[ R^{\prime}  , A  \big| \mu^{\prime} \big]}  }{ \frac{\mathrm{d}}{\mathrm{d} t}  \mathrm{Inf} {\tiny \big[ i  , A  \big| \mu^{\prime} \big]}  }      \bigg\}            \end{align*}

  \begin{align*}        +    \underset{i \in V ( \textbf{Z}^2)}{\underset{\underline{\chi}  \leq R^{\prime} \leq \textbf{L} }{\sum}} R^{\prime} \cdot          \bigg\{      \frac{ \frac{\mathrm{d}}{\mathrm{d} t}  \mathrm{Inf} {\tiny \big[ R^{\prime}  , A  \big| \mu^{\prime} \big]}  }{ \frac{\mathrm{d}}{\mathrm{d} t}  \mathrm{Inf} {\tiny \big[ i  , A  \big| \mu^{\prime} \big]}  }      \bigg\}      +   \underset{i \in V ( \textbf{Z}^2 )}{\underset{\textbf{L} < R^{\prime} \leq R^{\prime\prime}}{\sum}}          R^{\prime}    \cdot     \frac{\mathrm{d}}{\mathrm{d} t} \bigg\{       {\mathrm{Inf} {\tiny \big[ R^{\prime}  , A  \big| \mu^{\prime} \big]}  } \bigg\} \cdot \frac{\mathrm{d}}{\mathrm{d} t}  \bigg\{ {\mathrm{Inf} {\tiny \big[ i  , A  \big| \mu^{\prime} \big]}  }                  \bigg\}                                \bigg)      .  
\end{align*}

}  

\end{itemize} }

\noindent Consequentially, there exists constants $\mathcal{C}_1 {\tiny \big( \eta , \sigma , \rho , \rho_c , t \big)} \equiv \mathcal{C}_1$, $\mathcal{C}_2 {\tiny \big( \eta , \sigma , \rho , \rho_c , t \big)} \equiv \mathcal{C}_2$ for which,

{\small

\begin{align*}
\mathcal{C}_1 \bigg(  \int_0^{t} \int_{\rho_c}^{\rho} \bigg[          \underset{i \in V ( \textbf{Z}^2)}{\underset{1 \leq i \leq R}{\sum}}   i \cdot   \frac{\mathrm{d}}{\mathrm{d} t} \bigg\{    \mathrm{Inf} {\tiny \big[ i , A  \big| \mu^{\prime} \big]}    \bigg\}   +               \underset{i \in V ( \textbf{Z}^2)}{\underset{R \leq R^{\prime} <  \underline{\chi}}{\sum}}   R^{\prime} \cdot \bigg\{      \frac{ \frac{\mathrm{d}}{\mathrm{d} t}  \mathrm{Inf} {\tiny \big[ R^{\prime}  , A  \big| \mu^{\prime} \big]}  }{ \frac{\mathrm{d}}{\mathrm{d} t}  \mathrm{Inf} {\tiny \big[ i  , A  \big| \mu^{\prime} \big]}  }      \bigg\}                +    \underset{i \in V ( \textbf{Z}^2)}{\underset{\underline{\chi}  \leq R^{\prime} \leq \textbf{L} }{\sum}} R^{\prime} \end{align*}

\begin{align*} \times \bigg\{      \frac{ \frac{\mathrm{d}}{\mathrm{d} t}  \mathrm{Inf} {\tiny \big[ R^{\prime}  , A  \big| \mu^{\prime} \big]}  }{ \frac{\mathrm{d}}{\mathrm{d} t}  \mathrm{Inf} {\tiny \big[ i  , A  \big| \mu^{\prime} \big]}  }      \bigg\}      \end{align*}

 \begin{align*} +   \underset{i \in V ( \textbf{Z}^2 )}{\underset{\textbf{L} < R^{\prime} \leq R^{\prime\prime}}{\sum}}          R^{\prime} \cdot     \frac{\mathrm{d}}{\mathrm{d} t} \bigg\{       {\mathrm{Inf} {\tiny \big[ R^{\prime}  , A  \big| \mu^{\prime} \big]}  } \bigg\}  \cdot \frac{\mathrm{d}}{\mathrm{d} t}  \bigg\{ {\mathrm{Inf} {\tiny \big[ i  , A  \big| \mu^{\prime} \big]}  }                  \bigg\}                                   \bigg]                \bigg)  \leq  \bigg|   \mathrm{log} \bigg[    \frac{\Delta_{\rho ( t )} {\tiny \big( R \big)}}{\Delta_{\rho_c ( t )}  {\tiny \big( R \big)} }     \bigg]          \bigg|  \leq      \mathcal{C}_2   \end{align*}

 \begin{align*} \times \bigg(  \int_0^{t} \int_{\rho_c}^{\rho}         \bigg[         \underset{i \in V ( \textbf{Z}^2)}{\underset{1 \leq i \leq R}{\sum}}   i   \frac{\mathrm{d}}{\mathrm{d} t} \bigg\{    \mathrm{Inf} {\tiny \big[ i } {\small , A  \big| \mu^{\prime} \big]}    \bigg\}     +               \underset{i \in V ( \textbf{Z}^2)}{\underset{R \leq R^{\prime} <  \underline{\chi}}{\sum}}   R^{\prime} \cdot    \bigg\{      \frac{ \frac{\mathrm{d}}{\mathrm{d} t}  \mathrm{Inf} {\tiny \big[ R^{\prime}  , A  \big| \mu^{\prime} \big]}  }{ \frac{\mathrm{d}}{\mathrm{d} t}  \mathrm{Inf} {\tiny \big[ i  , A  \big| \mu^{\prime} \big]}  }      \bigg\}                +    \underset{i \in V ( \textbf{Z}^2)}{\underset{\underline{\chi}  \leq R^{\prime} \leq \textbf{L} }{\sum}} R^{\prime} \end{align*}

             \begin{align*} \times \bigg\{      \frac{\frac{\mathrm{d}}{\mathrm{d} t}  \mathrm{Inf} {\tiny \big[ R^{\prime}  , A  \big| \mu^{\prime} \big]}  }{ \frac{\mathrm{d}}{\mathrm{d} t}  \mathrm{Inf} {\tiny \big[ i  , A  \big| \mu^{\prime} \big]}  }      \bigg\}         \end{align*}

 \begin{align*}   +   \underset{i \in V ( \textbf{Z}^2 )}{\underset{\textbf{L} < R^{\prime} \leq R^{\prime\prime}}{\sum}}          R^{\prime} \cdot     \frac{\mathrm{d}}{\mathrm{d} t} \bigg\{       {\mathrm{Inf} {\tiny \big[ R^{\prime}  , A  \big| \mu^{\prime} \big]}  } \bigg\} \cdot \frac{\mathrm{d}}{\mathrm{d} t}  \bigg\{ {\mathrm{Inf} {\tiny \big[ i  , A  \big| \mu^{\prime} \big]}  }                  \bigg\}                                     \bigg]            \bigg)  , 
\end{align*}

}

\noindent given $R > \textbf{L}$. Closely related expressions for the up to constants bound provided for the above natural logarithm of the mixing rates $\Delta_{\rho ( t )} {\tiny \big( R \big)}$, $\Delta_{\rho_c ( t )} {\tiny \big( R \big)}$ can be formulated given the scale of $R$, in light of the expressions provided in \boxed{\textbf{Corollary} \text{ } \textit{3.3.1.1} } and \boxed{\textbf{Proposition} \text{ } \textit{3.3.1.1} }.

\bigskip

\noindent \boxed{\textbf{Lemma} \text{ } \textit{3.3.1.0} }(\textit{single-petal flower domains in the bootstrap percolation setting are typically $\eta$ well-separated, in addition to double-petal flower domains being revealed with sufficiently high probability for a stopping time of the revealment process that is taken large enough}). Fix a single-petal flower domain $\mathscr{F}$ and a double-petal flower domain ${\tiny \big(}  \mathscr{F}_{\mathrm{in}} ,   \mathscr{F}_{\mathrm{out}}      {\tiny \big)}$ for the dynamical elliptic percolation model under the bootstrap in addition to $\epsilon {\tiny \big( \lambda , t)}  \equiv \epsilon$ taken sufficiently small, respective boundary conditions $\xi$, $\xi_{\mathrm{in}}$, $\xi_{\mathrm{out}}$ and $\rho {\tiny \big( t \big)} \in {\tiny \big[ \mathcal{W}_- , \mathcal{W}_+ \big]}$.

\begin{itemize}
    \item[$\bullet$] \textit{Single-petal flower domains are not $\eta$ well-separated with very small probability}. For a separatedness parameter $\eta {\tiny \big( \lambda , t)} \equiv \eta$ one has that,

{\small

\begin{align*}
  \left\{\!\begin{array}{ll@{}>{{}}l}
         \textbf{P}^{\xi}_{\underline{\chi},t} \big[   \mathscr{F}             \text{ } \textit{can be obtained from the revealment algorithm given a strictly positive stopping} \\ \textit{time but is not $\eta$ well-separated}       \big| \mu^{\prime}         \big] \leq \epsilon   , \\ \\     \textbf{P}^{\xi}_{\textbf{L},t} \big[   \mathscr{F}             \text{ } \textit{can be obtained from the revealment algorithm given a strictly positive stopping} \\ \textit{time but is not $\eta$ well-separated}     \big| \mu^{\prime}           \big] \leq \epsilon    ,  
\end{array}\right.   
\end{align*}

}

\noindent for the probability measures $\textbf{P}_{\underline{\chi},t} {\tiny \big[  \cdot \big]}$, $\textbf{P}_{\textbf{L},t} {\tiny \big[  \cdot \big]}$ supported over the characteristic and correlation lengths, respectively.

\bigskip

    \item[$\bullet$] \textit{With positive probability, double-petal flower domains have support over an annulus with suitably defined inner and outer radii}. Fix $\eta_{\mathrm{out}}>1$, $r_{\eta} \equiv r < R \equiv R_{\eta}$ and $c_{\mathrm{out}} \equiv c_{\mathrm{out}} {\tiny \big( R ,  \eta , \lambda , t \big)}$ so that $1 > c_{\mathrm{out}} > 0$ and $c_{\mathrm{out}} \equiv {\mathrm{inf}} \big\{ c_{\mathrm{out}} {\tiny \big( \underline{\chi} ,  \eta , \lambda , t \big)} , c_{\mathrm{out}} {\tiny \big(} \textbf{L} {\tiny ,\eta , \lambda , t \big)}  \big\}$. Denote the annulus over $\textbf{Z}^2$ with $\mathrm{Ann} {\tiny \big( r , R \big)} \equiv \mathrm{Ann} {\tiny \big( {\tiny \big( 1 - \eta_{\mathrm{out}} \big) }  R  ,   {\tiny \big( 1 + 3  \eta_{\mathrm{out}} \big) }    R         \big) }$, from which one has that,

{\small

\begin{align*}
  \left\{\!\begin{array}{ll@{}>{{}}l}
         \textbf{P}^{\xi_{\mathrm{out}}}_{\mathrm{Ann} {\tiny \big( r , R \big)},t} \big[                    {\tiny \big( } \mathscr{F}_{\mathrm{in}} , \mathscr{F}_{\mathrm{out}}     {\tiny \big) }   \text{ } \textit{has support over  $\Lambda_R \cap \Lambda_{ {\tiny \big( 1 + 3  \eta_{\mathrm{out}} \big) }    R } $}            \big| \mu^{\prime}     \big] > c_{\mathrm{out}}  \Longleftrightarrow R \leq \underline{\chi} , \\ \\     \textbf{P}^{\xi_{\mathrm{out}}}_{\mathrm{Ann} {\tiny \big( r , R \big)},t} \big[       {\tiny \big( } \mathscr{F}_{\mathrm{in}} , \mathscr{F}_{\mathrm{out}}     {\tiny \big) }    \text{ } \textit{has support over  $\Lambda_R \cap \Lambda_{ {\tiny \big( 1 + 3  \eta_{\mathrm{out}} \big) }    R } $}   \big| \mu^{\prime}              \big] >  c_{\mathrm{out}} \Longleftrightarrow  R  \leq \textbf{L} .  
\end{array}\right.   
\end{align*}

}

\end{itemize}

   \noindent In addition to the above result which further builds upon the distinct scales of the characteristic and correlation lengths for dynamical elliptic percolation under the bootstrap, it is also of the upmost importance to state the following box-crossing property.

\bigskip 
 
\noindent \boxed{\textbf{Theorem} \text{ } \textit{3.3.1.7} }(\textit{the bootstrap RSW box crossing property}). Fix,

 {\small \[ \left\{\!\begin{array}{ll@{}>{{}}l}
    c_{\underline{\chi}}    \equiv \textit{constant for the lower bound up to $\underline{\chi}$}  ,  \\ \\ 1 - c_{\underline{\chi}}  \equiv \textit{constant for the upper bound up to $\underline{\chi}$}   , \\ \\ c_{\textbf{L}}  \equiv \textit{constant for the lower bound up to $\textbf{L}$}  , \\ \\ 1 - c_{\textbf{L}} \equiv \textit{constant for the upper bound up to $\textbf{L}$}  , \\ \\  c_{R^{\prime\prime}}   \equiv \textit{constant for the lower bound up to $R^{\prime\prime}$}   , \\ \\ 1 -  c_{R^{\prime\prime}}  \equiv \textit{constant for the upper bound up to $R^{\prime\prime}$}   ,
\end{array}\right. \]   }

\noindent each of which are strictly positive, under the condition that neither constant equals $0$ or $1$, so that the following crossing probability estimates hold:

\begin{itemize}
    \item[$\bullet$] \textit{Less than, or equal to, the characteristic length for $R^{\prime}$ so that $1 \leq R^{\prime} \leq \underline{\chi}$}. One has,

{\small

\begin{align*}
c_{\underline{\chi}} \leq  \textbf{P}_{t} \big[ \textit{Crossing event at scale $R^{\prime}$} \big| \mu^{\prime}  \big]  \leq   1 - c_{\underline{\chi}}   .  
\end{align*}

} 

 \item[$\bullet$] \textit{Strictly larger than the characteristic length but less than or equal to the correlation length for $R^{\prime}$ so that $\underline{\chi}  <  R^{\prime} \leq \textbf{L}$}. One has,

 {\small

\begin{align*}
  c_{\textbf{L}} \leq   \textbf{P}_{t} \big[ \textit{Crossing event at scale $R^{\prime}$} \big| \mu^{\prime}  \big]  \leq  1 -   c_{\textbf{L}}  . 
\end{align*}

}

 \item[$\bullet$] \textit{Strictly above the correlation length for finite $R^{\prime}$ under the assumption that there exists $R^{\prime\prime}$ taken sufficiently large so that $R^{\prime\prime} \geq R^{\prime} > \textbf{L}$}. One has,

 {\small

\begin{align*}
   c_{R^{\prime\prime}}  \leq   \textbf{P}_{t} \big[ \textit{Crossing event at scale $R^{\prime}$} \big| \mu^{\prime}  \big]   \leq   1 - c_{R^{\prime\prime}}  .  
\end{align*}

}

\end{itemize}

\noindent \boxed{\textbf{Proposition} \text{ } \textit{3.3.1.3} }(\textit{the probabilistic coupling for the bootstrap percolation model with support over the vertices of $\textbf{Z}^2$ introduced through \textbf{Definition} \textit{43} satisfies two properties}). Fix two uniformly distributed random variables $U\neq U^{\prime}$ supported over the unit interval so that ${\tiny \big\{ U_{v,t} \big\}}_{v \in V ( \textbf{Z}^2 ),t \in \textbf{R}} \equiv {\tiny \big\{ U_{t} \big\}}_{v \in V ( \textbf{Z}^2 ),t \in \textbf{R}} $ and ${\tiny \big\{ U^{\prime}_{v,t^{\prime}} \big\}}_{v \in V ( \textbf{Z}^2 )} \equiv {\tiny \big\{ U_{t^{\prime}} \big\}}_{v \in V ( \textbf{Z}^2 )}$. Under the coupling of the probability measures $\textbf{P}^{\xi}_t {\tiny \big[ \cdot \big]}$ and $\textbf{P}^{\xi^{\prime}}_{t^{\prime}} {\tiny \big[ \cdot \big]}$ for $t^{\prime} > t > 0$ with $ \big( \textbf{P} \cdot \textbf{P}^{\xi} \big) {\tiny\big[  \cdot        \big]} \equiv \big( \textbf{P}^{\xi^{\prime}}_{t^{\prime}} \cdot \textbf{P}^{\xi}_{t} \big)  {\tiny\big[  \cdot        \big]}$ and,

 {\small

 \begin{align*}
       \textbf{T}_t \equiv {\tiny \big( v_1 ,       \big\{ \psi_{\textbf{Z}^2} \big\}_{2 \leq t \leq n}      \big)}  \in \underset{t \in \textbf{R}}{\bigcup} \textbf{T}_t  , \end{align*}
 
 \begin{align*}              {\tiny \big\{  \psi_{\textbf{Z}^2} \big\}_{2 \leq t \leq n} } \equiv \textbf{1} \big\{    \textit{A configuration at $t^{\prime}$ is obtained after the revealment algorithm has been ex-} \end{align*}

 \begin{align*} \textit{ecuted at time $t$}     \big\}   ,\end{align*}

 }

\begin{figure}
\begin{align*}
\includegraphics[width=0.4\columnwidth]{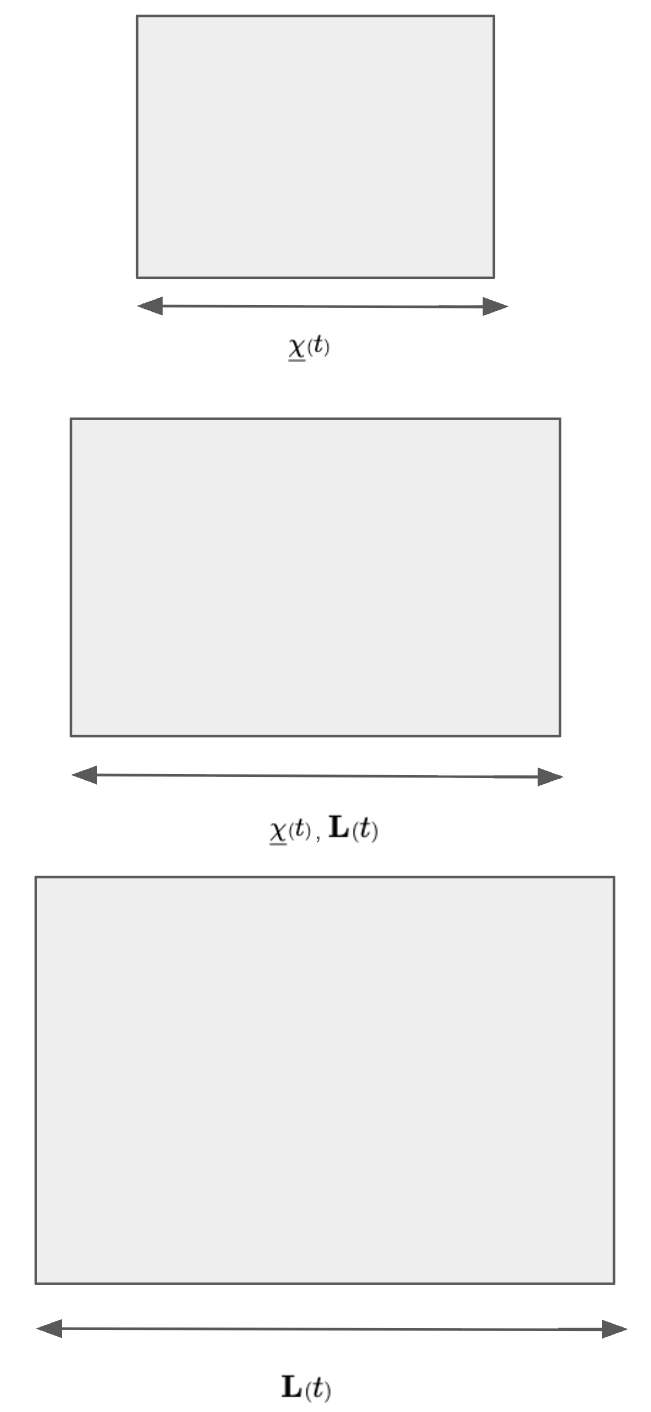}
\end{align*}
\caption{\textit{A depiction of the three scales of interest that are central not only to the statement of the RSW box crossing property provided in $\textbf{Theorem}$ $\textit{3.3.1.5}$, but also to the expressions for the derivatives of an increasing event provided in $\textbf{Corollary}$ $\textit{3.3.1.1}$.}}
\end{figure}

\noindent corresponding to the decision tree over arbitrary times with decision rule $\psi_{\textbf{Z}^2}$  which determines whether a bootstrap percolation configuration at time $t^{\prime}$ is revealed with probability $1$ under $\textbf{P}_t {\tiny \big[ \cdot \big]}$ given a configuration revealed at time $t$, respectively, in addition to the configurations $\omega,\omega^{\prime} \in {\tiny \big\{0,1 \big\}}^{V ( \textbf{Z}^2)}$,

{\small

\begin{align*}
 \omega  \equiv  \omega_{v_t} = \omega_t      =    \textbf{1}             \big\{                U_{t} \geq          \textbf{P}^{\xi}_t \big[ \textit{$v$ has a '$-1$' label}  \big]                    \big\}      , \end{align*}
    
    \begin{align*} \omega^{\prime} \equiv     \omega_{v_{t^{\prime}}}  = \omega_{t^{\prime}} =          \textbf{1} \big\{       U_{t} \geq            \textbf{P}^{\xi^{\prime}}_{t^{\prime}} \big[ \textit{$v$ has a '$-1$' label}  \big]                         \big\}    , 
\end{align*}

} 
 
\noindent one has that:

\begin{itemize}
\item[$\bullet$] \textbf{(1)}. \textit{$\big( \textbf{P} \cdot \textbf{P}^{\xi} \big) {\tiny\big[  \cdot    \big| \mu^{\prime}    \big]}$ almost-sure stochastic domination}. Almost-surely with respect to the coupling between $\textbf{P}^{\xi}_t {\tiny \big[ \cdot \big| \mu^{\prime} \big]}$ and $\textbf{P}^{\xi^{\prime}}_{t^{\prime}} {\tiny \big[ \cdot \big| \mu^{\prime} \big]}$,

{\small

\begin{align*}
 {\tiny \big( \omega_1 , \cdots , \omega_{t^{\prime}} \big)} =  \omega_{[ t^{\prime}]} \equiv  \omega^{\prime} \geq  \omega  \equiv \omega_{[ t]}  =  {\tiny \big( \omega_1 , \cdots , \omega_{t}  \big)}  .
\end{align*}

}

\item[$\bullet$] \textbf{(2)}. \textit{Distribution of $\omega$ and $\omega^{\prime}$ according to the bootstrap percolation probability measures under the boundary conditions $\xi$ and $\xi^{\prime}$, respectively}. For the stopping time,

{\small

\begin{align*}
   \tau \equiv \underset{t^{\prime\prime} >t^{\prime}>t>0}{\mathrm{inf}}  \big\{        t^{\prime\prime} : \textit{at $t^{\prime\prime}$ the bootstrap percolation configuration associated with the boundary con-} \\ \textit{ditions $\xi^{\prime}$ has been obtained from $\mathrm{Rev}_{t^{\prime}} {\tiny \big( \omega^{\prime} \big)}$}      \big\}    , 
\end{align*}

}

\noindent conditionally on ${\tiny \big( \tau , \omega , \omega^{\prime} \big)}$, $\big( \textbf{P} \cdot \textbf{P}^{\xi} \big) {\tiny\big[  \cdot     \big| \mu^{\prime}   \big]}$ almost-surely, the above random-variables associated with ${\tiny \big( t , \xi_t \big)}$ and ${\tiny \big( t^{\prime} , \xi_{t^{\prime}} \big)}$ satisfy,

{\small

\begin{align*}
    \omega   \sim   \textbf{P}^{\xi}_t {\tiny \big[ \cdot  \big| \mu^{\prime} \big]}     ,   \omega^{\prime} \sim          \textbf{P}^{\xi^{\prime}}_{t^{\prime}}  {\tiny \big[ \cdot \big| \mu^{\prime} \big]}      . 
\end{align*}

}

\end{itemize}

\noindent \boxed{\textbf{Proposition} \text{ } \textit{3.3.1.4} }(\textit{the mixing property of the probability measure underlying the dynamical elliptic percolation model under the bootstrap, in comparison to that of the planar Random-Cluster model, is dependent upon the number of times at which the update rule changes spins with a '$-1$' label to a '$+1$' label for an event of interest, in addition to the number of paths formed between disjoint $+$ connected components after the update rule is executed}). Fix two boundary conditions $\xi_1, \xi_2$ so that $\xi_1 < \xi_2$ and the events $A,B$ that are not necessarily nondecreasing subject to the conditions that each events depends upon finite many edges within a finite volumes $\Lambda_r, \Lambda_R$ with $r < R$. There exists a constant $C_{\mathrm{EP}}>0$ for which,

{\small

\begin{align*}
  \big|  \textbf{P}^{\xi_1}_t {\tiny \big[  A \big| \mu^{\prime} \big]} -  \textbf{P}^{\xi_2}_t {\tiny \big[  A \big| \mu^{\prime}  \big]}     \big| \leq \bigg\{  C_{\mathrm{EP}} \cdot      \# \big\{  t :  \textit{at the time $t$, $\lambda$ flips a spin with a '$-1$' label to a '$+1$' label in $A$}           \big\} \\   \times  \# \big\{ t :                   \textit{at the  time $t$, a newly formed '$+1$' spin connects two connected compo-} \\ \textit{nents that were previously disjoint in $A$}    \big\}        \bigg\} \cdot  \textbf{P}^{\xi_1}_t {\tiny \big[  A  \big| \mu^{\prime} \big]}    ,
\end{align*}

}

\noindent in addition to another constant $C_{\mathrm{EP}} \neq C^{\prime}_{\mathrm{EP}}>0$ for which,

{\small

\begin{align*}
    \big| \textbf{P}^{\xi_1}_t {\tiny \big[  A \cap B \big| \mu^{\prime} \big]}      -    \textbf{P}^{\xi_1}_t {\tiny \big[  A \big| \mu^{\prime}  \big]} \cdot \textbf{P}^{\xi_1}_t {\tiny \big[  B \big| \mu^{\prime}   \big]}     \big|   \leq \bigg\{ C^{\prime}_{\mathrm{EP}} \cdot \# \big\{  t :  \textit{at the time $t$, $\lambda$ flips a spin with a '$-1$' lab-}
   \\ 
 \textit{el to a '$+1$' label in $A \cap B$}           \big\}   \cdot \# \big\{ t : \textit{at the time $t$, a new-} \\ \textit{ly formed '$+1$' spin connects two connected components} \\ \textit{that were previously disjoint in $A \cap B$} \big\}    \bigg\} \cdot   \textbf{P}^{\xi_1}_t {\tiny \big[  A \big| \mu^{\prime}  \big]} \\ \times \textbf{P}^{\xi_1}_t {\tiny \big[  B \big| \mu^{\prime}  \big]}     .
\end{align*}

}

\noindent \boxed{\textbf{Theorem} \text{ } \textit{3.3.1.8} }(\textit{the existence of boosting pairs of boundary conditions for the bootstrap percolation model at three scales of interest}). Fix an update rule $\lambda$ and $t \in \textbf{R}$. Given a choice of the separatedness parameter $\eta > 0$ and an $\eta$-quad with four demarcated points on the boundary, there exists constants $\delta^{\prime\prime} \equiv \delta^{\prime\prime} {\tiny \big( \eta, \lambda , t \big)} > \delta^{\prime} \equiv \delta^{\prime} {\tiny \big( \eta, \lambda , t \big)}> \delta \equiv \delta {\tiny \big( \eta, \lambda , t \big)} $ so that:

\begin{itemize}
    \item[$\bullet$] \textit{Boosting boundary conditions $\xi^{\prime}$ exist, from the boundary conditions $\xi$, with the pair ${\tiny \big(  \xi , \xi^{\prime}\big)}$, at the scale $R$ below the characteristic length}. For $R \leq \underline{\chi}$, one has that,

{\small

\begin{align*}
      \left\{\!\begin{array}{ll@{}>{{}}l}
             \textbf{P}^{\xi^{\prime}}_{\mathscr{F},t} {\tiny \big[} \textit{Crossing event across a quad of size $R$} {\tiny \big| \mu^{\prime} \big]} \asymp   \textbf{P}^{\xi}_{\mathscr{F},t}  {\tiny \big[} \textit{Crossing event across a quad of} \\ \textit{ size $R$}  {\tiny  \big|}    {\tiny \mu^{\prime}   \big]} + \delta  , \\   \\ \textbf{P}^{\xi^{\prime}}_{\mathscr{F},t}  {\tiny \big[}    \textit{Annulus crossing event at scale $R$}     {\tiny  \big| \mu^{\prime}  \big]} \asymp   \textbf{P}^{\xi}_{\mathscr{F},t}  {\tiny \big[}     \textit{Annulus crossing event at scale} \\ \textit{$R$}   {\tiny  \big| \mu^{\prime}   \big]}  + \delta    ,   
\end{array}\right.    
\end{align*}

}

\noindent for the probability measure of the dynamical elliptic percolation model under the bootstrap supported over $\mathscr{F}$, $  \textbf{P}_{\mathscr{F},t} {\tiny \big[} \cdot {\tiny  \big| \mu^{\prime}   \big]}$.

\bigskip

      \item[$\bullet$] \textit{Boosting boundary conditions $\xi^{\prime}$ exist, from the boundary conditions $\xi$, with the pair ${\tiny \big(  \xi , \xi^{\prime}\big)}$, at the scale $R$ above the characteristic length but below the correlation length}. For $ \underline{\chi}< R \leq \textbf{L}$, one has that,

{\small

\begin{align*}
      \left\{\!\begin{array}{ll@{}>{{}}l}
           \textbf{P}^{\xi^{\prime}}_t {\tiny \big[} \textit{Crossing event across a quad of size $R$} {\tiny  \big| \mu^{\prime}  \big]} \asymp   \textbf{P}^{\xi}_t {\tiny \big[} \textit{Crossing event across a quad of size} \\ \textit{ $R$} {\tiny  \big| \mu^{\prime}  \big]} + \delta^{\prime}  , \\  \\ \textbf{P}^{\xi^{\prime}}_t {\tiny \big[}        \textit{Annulus crossing event at scale $R$}  {\tiny  \big| \mu^{\prime}  \big]} \asymp   \textbf{P}^{\xi}_t {\tiny \big[}    \textit{Annulus crossing event at scale $R$}   {\tiny  \big| \mu^{\prime}   \big]}  + \delta^{\prime}   ,  
\end{array}\right.    
\end{align*}

}

\noindent for the probability measure of the dynamical elliptic percolation model under the bootstrap supported over $\mathscr{F}$, $  \textbf{P}_{\mathscr{F},t} {\tiny \big[} \cdot {\tiny  \big| \mu^{\prime}   \big]}$.

\bigskip 

   \item[$\bullet$] \textit{Boosting boundary conditions $\xi^{\prime}$ exist, from the boundary conditions $\xi$, with the pair ${\tiny \big(  \xi , \xi^{\prime}\big)}$, at the scale $R$ above the the correlation length}. For $ R > \textbf{L}$, one has that,

{\small

\begin{align*}
      \left\{\!\begin{array}{ll@{}>{{}}l}
             \textbf{P}^{\xi^{\prime}}_t {\tiny \big[} \textit{Crossing event across a quad of size $R$} {\tiny  \big| \mu^{\prime}  \big]} \asymp   \textbf{P}^{\xi}_t {\tiny \big[} \textit{Crossing event across a quad of size} \\ \textit{$R$} {\tiny  \big| \mu^{\prime}  \big]} + \delta^{\prime\prime}    , \\    \\  \textbf{P}^{\xi^{\prime}}_t {\tiny \big[}    \textit{Annulus crossing event at scale $R$}    {\tiny  \big| \mu^{\prime}   \big]} \asymp  \textbf{P}^{\xi}_t {\tiny \big[}     \textit{Annulus crossing event at scale $R$}   {\tiny  \big| \mu^{\prime}   \big]}  + \delta^{\prime\prime}      , 
\end{array}\right.    
\end{align*}

}

\noindent for the probability measure of the dynamical elliptic percolation model under the bootstrap supported over $\mathscr{F}$, $  \textbf{P}_{\mathscr{F},t} {\tiny \big[} \cdot {\tiny  \big| \mu^{\prime}   \big]}$.

\end{itemize}

\noindent \textbf{Remark} \textit{3.3.1.5}. Crucially the above choice of the constants $\delta, \delta^{\prime}, \delta^{\prime\prime\prime}$ for which the above crossing estimates hold are dependent upon the separatedness parameter which determine the space between consecutive primal (resp. dual) petals of the flower domain. We remind the reader of the connection between the separatedness parameter and the crossing probability depicted in \textbf{Figure} \textit{13}.

\bigskip

\noindent \boxed{\textbf{Lemma} \text{ } \textit{3.3.1.1} }(\textit{there exists a pair of boosting boundary conditions for dynamical elliptic percolation under the bootstrap for quantifying the probability of a suitably defined crossing event occurring}). Recall the form provided for the pair ${\tiny \big( \xi_t , \xi^{\prime}_t \big)}$ of boundary conditions introduced through \textbf{Definition} \textit{42}. To formulate the impact of the boosted boundary conditions for $\mathscr{C} {\tiny \big( \Lambda_r , \lambda \big)}$ introduced in \textbf{Definition} \textit{40} with $\Lambda_r \equiv \mathscr{D}$ for two different update rules associated with the bootstrap percolation process, one has that,

{\small

\begin{align*}
    \textbf{P}^{\mathrm{mix}^{\prime}}_{t , \mathscr{D}}  {\tiny \big[   \mathscr{C} {\tiny \big( \mathscr{D} , \lambda^{\prime} \big)}   \big| \mu^{\prime}      \big]} \asymp  \end{align*}

   \begin{align*} \frac{    \mathrm{exp} \bigg[   J  J^{\prime}  \cdot \bigg(   \sigma^{\prime} {\tiny \big( u \big)} \cdot \underset{v \sim u}{\sum}  \sigma {\tiny \big( v \big)} -  \sigma^{\prime} {\tiny \big( u \big)} \cdot \underset{v \sim u}{\sum}  \sigma^{\prime} {\tiny \big( v \big)}   \bigg)  \bigg]      +    \mathrm{exp} \bigg[  -  J  J^{\prime}  \cdot \bigg(   \sigma^{\prime} {\tiny \big( u \big)} \cdot \underset{v \sim u}{\sum}  \sigma {\tiny \big( v \big)} -  \sigma^{\prime} {\tiny \big( u \big)} \cdot \underset{v \sim u}{\sum}  \sigma^{\prime} {\tiny \big( v \big)}   \bigg)  \bigg]             }{   \mathrm{exp} \bigg[  J  J^{\prime} \cdot \bigg( \underset{v \sim u}{\sum}  \sigma {\tiny \big( v \big)}          -  \underset{v \sim u}{\sum}  \sigma^{\prime} {\tiny \big( v \big)}    \bigg)   \bigg]       }            
      \end{align*}

      \begin{align*} \propto                       \frac{ \Lambda_1  \cdot                        \textbf{P}^{\mathrm{mix}}_{t, \mathscr{D}} {\tiny \big[   \mathscr{C} {\tiny \big( \mathscr{D}, \lambda \big)}      \big]} }{  \big[  \Lambda_2 - \Lambda_1    \big] \cdot                   \textbf{P}^{\mathrm{mix}}_{t, \mathscr{D}} {\tiny \big[  \mathscr{C} {\tiny \big( \mathscr{D}  , \lambda \big)}       \big]} + \textbf{P}^{\mathrm{mix}}_{t, \mathscr{D}} {\tiny \big[  \mathscr{C} {\tiny \big( \mathscr{D}  , \lambda \big)}       \big]}  }               , 
\end{align*}

}

\noindent for the boosting pair of boundary conditions ${\tiny \big( \mathrm{mix} , \mathrm{mix}^{\prime} \big)}$, the probability measure $\textbf{P}_{t, \mathscr{D}}  {\tiny \big[  \cdot \big] }$ supported over $\mathscr{D}$ and update rules $\lambda, \lambda^{\prime}$ such that,

{\small

\begin{align*}
       \big| \lambda^{\prime} \big/ \lambda \big| \equiv   \# \big\{ \textit{updates in } \lambda^{\prime} , \lambda : \textit{there exists countably many updates in $\lambda^{\prime}$ that are not present in $\lambda$} \big\}             . 
\end{align*}

}

\noindent where, necessarily,

{\small

\begin{align*}
  \big| \lambda^{\prime} \big/ \lambda \big| \equiv  \underset{t \in \textbf{R}}{\bigcup} \big\{   \big| \lambda^{\prime} \big/ \lambda \big|  {\tiny \big( t \big) }  \big\}   , 
\end{align*}

}

\noindent for,

{\small

\begin{align*}
  \Lambda_1 \equiv  \# \big\{        \textit{update} :   \textit{$\lambda$ performs the update}           \big\}  , \\ \\ \Lambda_2 \equiv   \# \big\{        \textit{update} :   \textit{$\lambda^{\prime}$ performs the update}           \big\}   , 
\end{align*}

\begin{align*}
  \big| \lambda^{\prime} \big/ \lambda \big| = \big| \Lambda_2 \big| - \big| \Lambda_1 \big|   > 0  , 
\end{align*}
 
}

\bigskip 

\noindent and coupling constants $J \equiv J {\tiny \big( t \big)}$, $J^{\prime} \equiv J^{\prime} {\tiny \big( t^{\prime} \big)}$, the spin $\sigma^{\prime}$ updated after some time $t>0$, the spin $\sigma$ at the time $t>0$, $V$ the vertex set over which $\sigma, \sigma^{\prime}$ have support and coupling constant $J, J^{\prime}$. 

\bigskip

\noindent \boxed{\textbf{Proposition} \text{ } \textit{3.3.1.5} }(\textit{the probability of one, two and four arm events occurring in the bootstrap percolation setting are dependent upon constants appearing in the up to constants lower bound for the mixing rate}). Recall the scaling exponents $\xi_1$ and $\xi_4$ introduced in \textbf{Definition} \textit{49}. For,

{\small

\begin{align*}
   \pi^1_{t} {\tiny \big( R \big)}  \equiv  \textbf{P}_{t} \big[ 0 \overset{+}{\longleftrightarrow} \Lambda_R \big| \mu^{\prime} \big]  , \end{align*}

  \begin{align*} \pi^2_{t} {\tiny \big( R \big)}  \equiv  \textbf{P}_{t} \big[  0 \overset{+,1}{\longleftrightarrow} \Lambda_R , 0 \overset{+,2}{\longleftrightarrow} \Lambda_R  \big| \mu^{\prime} \big]  ,  \end{align*}

  \begin{align*}    \pi^4_{t} {\tiny \big( R \big)}  \equiv  \textbf{P}_{t} \big[  0 \overset{+,1}{\longleftrightarrow} \Lambda_R , \cdots ,  0 \overset{+,4}{\longleftrightarrow} \Lambda_R  \big| \mu^{\prime} \big]  ,  \end{align*}

  \begin{align*}    \pi^1_{t} {\tiny \big( R \big)}  \equiv  \textbf{P}_{t} \big[ 0 \overset{+, \sigma}{\longleftrightarrow} \Lambda_R \big| \mu^{\prime} \big]   , \end{align*}

  \begin{align*}      \pi^2_{t} {\tiny \big( R \big)}  \equiv  \textbf{P}_{t} \big[  0 \overset{+,1,\sigma}{\longleftrightarrow} \Lambda_R , 0 \overset{+,2,\sigma }{\longleftrightarrow} \Lambda_R  \big| \mu^{\prime} \big]      ,   \end{align*}

  \begin{align*}   \pi^4_{t} {\tiny \big( R \big)}  \equiv  \textbf{P}_{t} \big[  0 \overset{+,1,\sigma}{\longleftrightarrow} \Lambda_R , \cdots ,  0 \overset{+,4,\sigma}{\longleftrightarrow} \Lambda_R  \big| \mu^{\prime} \big]  , 
\end{align*}

} 

\noindent one has that the followiung up to constants estimates hold:

\bigskip

\noindent \textbf{(1)} \underline{One arm event}

{\small

\begin{align*}
    \pi^1_t  {\tiny \big( R \big)}  \asymp  
     \big( R \big/ r \big)^{ C_{\mathrm{EP}} \cdot       \# \big\{  t :  \textit{at the time $t$, $\lambda$ flips a spin with a '$-1$' label to a '$+1$' label up to scale $R$}           \big\}   }   \end{align*}

   \begin{align*} \times     \mathrm{Inf}_t {\tiny \big[}  \textit{1-arm crossing up to scale $R$}     {\tiny \big| \mu^{\prime} \big]}      , 
\end{align*}  

\bigskip 

\noindent \textbf{(2)} \underline{Two arm event}

  \begin{align*} 
  \pi^2_t  {\tiny \big( R \big)}  \asymp                                 \bigg(   \big( R \big/ r \big)^{ C_{\mathrm{EP}} \cdot       \# \big\{  t :  \textit{at the time $t$, $\lambda$ flips a spin with a '$-1$' label to a '$+1$' label up to scale $R$}           \big\}  \dots  }   \end{align*}

   \begin{align*}  \dots \times  \# \big\{ t : \textit{at the time $t$, a newly formed '$+1$' spin connects two connected components} \\ \textit{that were previously disjoint in $A \cap B$} \big\}   \bigg) \cdot    \mathrm{Inf}_t {\tiny \big[}  \textit{2-arm crossing up to scale $R$}     {\tiny \big| \mu^{\prime} \big]} ,  \end{align*}

\noindent \textbf{(3)} \underline{Four arm event}

     \begin{align*}   \pi^4_t {\tiny \big( R \big)}  \asymp      \bigg(   \big( R \big/ r \big)^{ 2 \cdot C^{\prime}_{\mathrm{EP}} \cdot       \# \big\{  t :  \textit{at the time $t$, $\lambda$ flips a spin with a '$-1$' label to a '$+1$' label up to scale $R$}           \big\}  \dots  }   \end{align*}

   \begin{align*}  \dots \times  \# \big\{ t : \textit{at the time $t$, a newly formed '$+1$' spin connects two connected components} \\ \textit{that were previously disjoint in $A \cap B$} \big\}   \bigg)      \cdot \mathrm{Inf}_t {\tiny \big[}  \textit{1-arm crossing up to scale $R$}     {\tiny \big| \mu^{\prime} \big]}     \end{align*}

 \begin{align*} \times    \mathrm{Inf}_t {\tiny \big[}  \textit{2-arm crossing up to scale $R$}     {\tiny \big| \mu^{\prime} \big]}    ,  
\end{align*}

\noindent \textbf{(4)} \underline{One arm $\sigma$ event}

    \begin{align*}  \pi^1_t  {\tiny \big( \sigma , R \big)}   \asymp   \pi^1_t  {\tiny \big( R \big)}     \cdot     \mathrm{Inf}_t {\tiny \big[}  \textit{1-arm $\sigma$ crossing up to scale $R$}     {\tiny \big| \mu^{\prime} \big]}        , \end{align*}

\bigskip 
    
\noindent \textbf{(5)} \underline{Two arm $\sigma$ event}

    \begin{align*}  \pi^2_t  {\tiny \big( \sigma , R \big)}   \asymp   \pi^2_t  {\tiny \big( R \big)}     \cdot     \mathrm{Inf}_t {\tiny \big[}  \textit{2-arm $\sigma$ crossing up to scale $R$}     {\tiny \big| \mu^{\prime} \big]}        , \end{align*}

 \bigskip

\noindent \textbf{(6)} \underline{Four arm $\sigma$ event}

  \begin{align*}   \pi^4_t {\tiny \big( \sigma , R \big)}      \asymp   \pi^4_t {\tiny \big( R \big)}    \cdot    \mathrm{Inf}_t {\tiny \big[}  \textit{1-arm $\sigma$ crossing up to scale $R$}     {\tiny \big| \mu^{\prime} \big]}         \cdot    \mathrm{Inf}_t {\tiny \big[}  \textit{2-arm $\sigma$ crossing up to scale $R$}     {\tiny \big| \mu^{\prime} \big]}                 ,  \end{align*}

\bigskip 

  \noindent \textbf{(7)} \underline{Ratio of the one arm events independent, and dependent, of $\sigma$}
  
  \begin{align*}   \pi^1_{t}  {\tiny \big( R \big)}  \big/      \pi^1_{t}  {\tiny \big( \sigma , R \big)}      \asymp    \big( {R} \big/ {r} \big) \cdot    \mathrm{Inf}_t {\tiny \big[}  \textit{1-arm $\sigma$ crossing up to scale $R$}     {\tiny \big| \mu^{\prime} \big]}        \cdot   \mathrm{Inf}_t {\tiny \big[}  \textit{2-arm $\sigma$ crossing up to scale $R$}     {\tiny \big| \mu^{\prime} \big]}           , \end{align*}

\bigskip 
  
  \noindent \textbf{(8)} \underline{Ratio of the one arm, and four arm, events independent, and dependent, of $\sigma$} 
  
  \begin{align*}          \pi^1_{t}  {\tiny \big( R \big)}  \big/      \pi^4_{t}  {\tiny \big( \sigma , R \big)}      \asymp    \big( {R} \big/ {r} \big)^{ C_{\mathrm{EP}}   \cdot   \big\{     \# \big\{  t :  \textit{at the time $t$, $\lambda$ flips a spin with a '$-1$' label to a '$+1$' label up to scale $R$}           \big\}  \dots  }  \end{align*}

  \begin{align*}  \dots -       \# \big\{  t :  \textit{at the time $t$, $\lambda$ flips a spin with a '$-1$' label to a '$+1$' label up to scale} \end{align*}

 \begin{align*} \textit{$R$ under the pattern $\sigma$}           \big\}  \big\} \cdot  \mathrm{Inf}_t {\tiny \big[}  \textit{1-arm crossing up to scale $R$}     {\tiny \big| \mu^{\prime} \big]}     \end{align*}

 \begin{align*}  \big/ \big\{ \mathrm{Inf}_t {\tiny \big[}  \textit{1-arm $\sigma$ crossing up to scale $R$}     {\tiny \big| \mu^{\prime} \big]} \end{align*}

 \begin{align*} \times \mathrm{Inf}_t {\tiny \big[}  \textit{2-arm $\sigma$ crossing up to scale $R$}     {\tiny \big| \mu^{\prime} \big]}   \big\}          , \end{align*}

\bigskip

  \noindent \textbf{(9)} \underline{Ratio of the four arm, and one arm, events independent, and dependent, of $\sigma$}

  \begin{align*}   \pi^4_{t}  {\tiny \big( R \big)}  \big/      \pi^1_{t}  {\tiny \big( \sigma , R \big)}    \asymp    \bigg(   \big( R \big/ r \big)^{ ( C^{\prime}_{\mathrm{EP}} - C_{\mathrm{EP}} )  \cdot       \# \big\{  t :  \textit{at the time $t$, $\lambda$ flips a spin with a '$-1$' label to a '$+1$' label }     \dots  }   \end{align*}

   \begin{align*}  \dots \textit{up to scale $R$}       \big\}   \times  \# \big\{ t : \textit{at the time $t$, a newly formed '$+1$' spin connects two connected compo-} \end{align*}

 \begin{align*} \textit{nents that were previously disjoint in $A \cap B$} \big\}^{-1}   \bigg) \cdot \mathrm{Inf}_t {\tiny \big[}  \textit{1-arm crossing up to scale $R$}     {\tiny \big| \mu^{\prime} \big]}  \end{align*}

 \begin{align*}  \times  \mathrm{Inf}_t {\tiny \big[}  \textit{2-arm crossing up to scale $R$}     {\tiny \big| \mu^{\prime} \big]}   \big/ \mathrm{Inf}_t {\tiny \big[}  \textit{1-arm $\sigma$ crossing up to scale $R$}     {\tiny \big| \mu^{\prime} \big]}    , \end{align*}

   \bigskip 
   
   \noindent \textbf{(10)} \underline{Ratio of the four arm events independent, and dependent, of $\sigma$}

  \begin{align*} \pi^4_{t}  {\tiny \big( R \big)}  \big/      \pi^4_{t}  {\tiny \big( \sigma , R \big)}      \asymp     \big( {R} \big/ {r} \big)^{ C_{\mathrm{EP}}   \cdot   \big\{     \# \big\{  t :  \textit{at the time $t$, $\lambda$ flips a spin with a '$-1$' label to a '$+1$' label up to scale $R$}           \big\}  \dots  }  \end{align*}

  \begin{align*}  \dots -      \# \big\{  t :  \textit{at the time $t$, $\lambda$ flips a spin with a '$-1$' label to a '$+1$' label up to scale} \end{align*}

 \begin{align*} \textit{$R$ under the pattern $\sigma$}           \big\}  \big\} \cdot \mathrm{Inf}_t {\tiny \big[}  \textit{1-arm crossing up to scale $R$}     {\tiny \big| \mu^{\prime} \big]} \end{align*}

  \begin{align*} \big/ \mathrm{Inf}_t {\tiny \big[}  \textit{1-arm $\sigma$ crossing up to scale $R$}     {\tiny \big| \mu^{\prime} \big]}    .  
\end{align*} 

}

\subsubsection{Glauber dynamics of the Ising model}

\noindent \boxed{\textbf{Corollary}\text{ }  \textit{3.3.2.0}}  (\textit{there does not exist two constants, one of which is used for an upper bound and the second for a lower bound, for which the characteristic and correlation lengths of Glauber dynamics of the Ising model constitute a bounded ratio}). Denote,

{\small

 \begin{align*} L_{\mathrm{GD}}  {\tiny \big( \rho \big)} \equiv        L_{\mathrm{GD}}      =  \underset{n>0}{\underset{\rho > 0 , \rho \in [ 0 , 1 ]}{\mathrm{inf}}} \bigg\{  \rho :  \textbf{P}_{\rho}        {\tiny \big[}      0 \overset{+}{\longleftrightarrow} \partial \Lambda_R                                    {\tiny \big]}         \not\in {\tiny \big[}  \delta_{\rho} , 1 - \delta_{\rho} {\tiny \big]}      \bigg\}                \in {\tiny \big[} 0 , + \infty {\tiny \big]}    , 
\end{align*}

\begin{align*}
  \chi_{\mathrm{GD}} {\tiny \big( \rho \big)}^{-1} \equiv  \chi_{\mathrm{GD}}^{-1}      =  - \underset{\rho > 0, \rho \in [0,1 ] }{\mathrm{inf}}    \bigg\{       \frac{1}{\rho n } \cdot \mathrm{log}   \text{ }       \textbf{P}_{\rho} {\tiny \big[}    0 \overset{+}{\longleftrightarrow} {\tiny \big(} 0 , n {\tiny \big)}                    {\tiny \big]}               \bigg\}    , \end{align*}

}

\noindent corresponding to the correlation and characteristic lengths for Glauber dynamics of the Ising model, respectively for some $R > 0$. There does not exist a constant for which,

 {\small
 
\begin{align*}
        L_{\mathrm{GD}}   \asymp  \chi_{\mathrm{GD}} . 
\end{align*}

 }

 \bigskip 

\noindent \boxed{\textbf{Corollary} \text{ }  \textit{3.3.2.1} }(\textit{the scaling relations for the critical point of Glauber dynamics for the Ising model from those formulated for the dynamical elliptic percolation model under the bootstrap in \textbf{Theorem} \textit{3.3.2}, \textit{3.3.3}, \textit{3.3.4}}). Fix $\delta_{\rho}>0$. Recall the expressions provided in \boxed{\textbf{Corollary} \text{ } \textit{3.3.2.0}} above corresponding to the correlation and characteristic lengths for Glauber dynamics of the Ising model, respectively for some $R > 0$. For,

\begin{itemize}

\item[$\bullet$] \underline{\text{Alves, Amir, Baldasso and Teixeira's second critical window}}

{\small

\begin{align*}
 \bigg[  \mathrm{sup} \big\{ {\tiny p \in \big[ 0 , 1 \big] :   } \textbf{P}_p \big[ {\tiny \mathcal{C} \big( n , n \big)  } \big]   {\tiny < c_{13} }    \big\}        ,    \mathrm{sup} \big\{ {\tiny  p \in \big[ 0 , 1 \big] : }     \textbf{P}_p \big[  {\tiny \mathcal{C} \big( n , n \big) } \big]   {\tiny > 1 - c_{13}  }     \big\}        \bigg]   =   {\tiny \big[} \mathscr{W}_- {\tiny \big(} n {\tiny \big)} ,  \mathscr{W}_+ {\tiny \big(} n {\tiny \big)} {\tiny \big]} \end{align*}

  \begin{align*} \equiv  {\tiny \big[} \mathscr{W}_- , \mathscr{W}_+  {\tiny \big]}       , 
\end{align*}

}

\end{itemize}

\noindent to provide a statement of scaling relations for Glauber dynamics of the Ising model, there exists functions $G_1, G_2, \cdots , G_{15}$ for which one has that the following three collections of relations hold.

\begin{itemize}
    \item[$\bullet$] \textit{The critical point scaling relation at densities $\rho \equiv \rho_1, \rho_2, \rho_3, \rho_4$ so that $\rho_1 > 0 $, $\rho_2 < \rho_c{\tiny \big( \tau \big)}$, $\rho^{\prime} \equiv \rho_c{\tiny \big( \tau \big)}$, $\rho_3 > \rho_c{\tiny \big( \tau \big)}$, $\rho_4 > \mathscr{W}_+$ at scales below the characteristic length, between the characteristic and correlation lengths and above the correlation length}:
\end{itemize}

{\small

\begin{align*}
    (\textbf{Relations below the characteristic length})
\end{align*}

\begin{align*}
   \left\{\!\begin{array}{ll@{}>{{}}l}
          \theta_{\rho_1} {\tiny \big( } R_1 {\tiny \big)} \equiv     \textbf{P}_{\rho_1} {\tiny \big[} 0 \overset{+}{\longleftrightarrow}  R_1 \big| \mu^{\prime}  {\tiny \big]}   , \\     \theta_{\rho_2} {\tiny \big( } R_1 {\tiny \big)} \equiv   \textbf{P}_{\rho_2} {\tiny \big[} 0 \overset{+}{\longleftrightarrow} R_1  \big| \mu^{\prime} {\tiny \big]}               , \\  \theta_{\rho^{\prime}} {\tiny \big( } R_1 {\tiny \big)} \equiv   \textbf{P}_{\rho^{\prime}} {\tiny \big[} 0 \overset{+}{\longleftrightarrow} R_1  \big| \mu^{\prime} {\tiny \big]}  , \\           \theta_{\rho_3} {\tiny \big( } R_1 {\tiny \big)} \equiv      \textbf{P}_{\rho_3} {\tiny \big[} 0 \overset{+}{\longleftrightarrow} R_1  \big| \mu^{\prime} {\tiny \big]}    , \\              \theta_{\rho_4} {\tiny \big( } R_1 {\tiny \big)} \equiv    \textbf{P}_{\rho_4} {\tiny \big[} 0 \overset{+}{\longleftrightarrow}  R_1 \big| \mu^{\prime}  {\tiny \big]}     ,  
\end{array}\right. \textit{for $1 \leq R_1 < \chi_{\mathrm{GD}}$}   \asymp \left\{\!\begin{array}{ll@{}>{{}}l}
         G_1 {\tiny \big( }  \rho_1 , R_1 , R_2 , R_3  {\tiny \big)}      , \\         G_2 {\tiny \big( } \rho_2 , R_1 , R_2 , R_3  {\tiny \big)}      , \\      G_3 {\tiny \big( } \rho^{\prime} , R_1  , R_2 , R_3 {\tiny \big)}         , \\     G_4 {\tiny \big( } \rho_3 ,  R_1 , R_2 , R_3  {\tiny \big)}           ,  \\                      G_5 {\tiny \big( }  \rho_4 , R_1 , R_2 , R_3  {\tiny \big)}    ,   
\end{array}\right. \textit{for $1 \leq R_1 < \chi_{\mathrm{GD}}$}
\end{align*}

}

{\small

\begin{align*}
  \equiv  \left\{\!\begin{array}{ll@{}>{{}}l}
              \pi^{\mathrm{GD}}_{\rho_1,1}   {\tiny \big( \chi_{\mathrm{GD}}    \big)}  , \\     \pi^{\mathrm{GD}}_{\rho_2,1}  {\tiny \big( \chi_{\mathrm{GD}}       \big)}           , \\        \pi^{\mathrm{GD}}_{\rho^{\prime} ,1}   {\tiny \big( \chi_{\mathrm{GD}}      \big)}      , \\         \pi^{\mathrm{GD}}_{\rho_3,1} {\tiny \big( \chi_{\mathrm{GD}}      \big)}        ,  \\             \pi^{\mathrm{GD}}_{\rho_4,1}   {\tiny \big( \chi_{\mathrm{GD}}      \big)}             ,  
\end{array}\right.  \textit{for $1 \leq R_1 < \chi_{\mathrm{GD}}$}  .
\end{align*}

\begin{align*}
    (\textbf{Relations above the characteristic length but below the correlation length})
\end{align*}

\begin{align*}
   \left\{\!\begin{array}{ll@{}>{{}}l}
          \theta_{\rho_1} {\tiny \big( } R_2 {\tiny \big)} \equiv     \textbf{P}_{\rho_1} {\tiny \big[} 0 \overset{+}{\longleftrightarrow} R_2 \big| \mu^{\prime}  {\tiny \big]}   , \\     \theta_{\rho_2} {\tiny \big( } R_2 {\tiny \big)} \equiv   \textbf{P}_{\rho_2} {\tiny \big[} 0 \overset{+}{\longleftrightarrow} R_2 \big| \mu^{\prime}   {\tiny \big]}               , \\   \theta_{\rho^{\prime}} {\tiny \big( } R_2 {\tiny \big)}  \equiv   \textbf{P}_{\rho^{\prime}} {\tiny \big[} 0 \overset{+}{\longleftrightarrow} R_2 \big| \mu^{\prime}  {\tiny \big]} ,  \\          \theta_{\rho_3} {\tiny \big( } R_2 {\tiny \big)} \equiv      \textbf{P}_{\rho_3} {\tiny \big[} 0 \overset{+}{\longleftrightarrow} R_2   \big| \mu^{\prime} {\tiny \big]}    , \\              \theta_{\rho_4} {\tiny \big( } R_2 {\tiny \big)}  \equiv    \textbf{P}_{\rho_4} {\tiny \big[} 0 \overset{+}{\longleftrightarrow} R_2 \big| \mu^{\prime}  {\tiny \big]}     ,  
\end{array}\right. \textit{for $\chi_{\mathrm{GD}} \leq R_2 < L_{\mathrm{GD}}$}   \asymp \left\{\!\begin{array}{ll@{}>{{}}l}
              G_6 {\tiny \big( }  \rho_1 , R_1 , R_2 , R_3  {\tiny \big)}   , \\         G_7 {\tiny \big( }  \rho_2 , R_1 , R_2 , R_3  {\tiny \big)}       , \\      G_8 {\tiny \big( }  \rho^{\prime} , R_1 , R_2 , R_3  {\tiny \big)}          , \\     G_9 {\tiny \big( }  \rho_3 , R_1 , R_2 , R_3  {\tiny \big)}   ,  \\                      G_{10} {\tiny \big( }  \rho_4 , R_1 , R_2 , R_3  {\tiny \big)}  , 
\end{array}\right. \end{align*}

\begin{align*} \textit{for $\chi_{\mathrm{GD}} \leq R_2 < L_{\mathrm{GD}}$} 
\end{align*}

}

{\small

\begin{align*}
  \equiv  \left\{\!\begin{array}{ll@{}>{{}}l}
              \pi^{\mathrm{GD}}_{\rho_1,1}   {\tiny \big( {L_{\mathrm{GD}}} \big/ \chi_{\mathrm{GD}}     \big)}  , \\       \pi^{\mathrm{GD}}_{\rho_2,1}  {\tiny \big( {L_{\mathrm{GD}}} \big/ \chi_{\mathrm{GD}}       \big)}           , \\     \pi^{\mathrm{GD}}_{\rho^{\prime},1}       {\tiny \big( {L_{\mathrm{GD}}}  \big/ \chi_{\mathrm{GD}}     \big)}      , \\      \pi^{\mathrm{GD}}_{\rho_3,1}   {\tiny \big( {L_{\mathrm{GD}}} \big/ \chi_{\mathrm{GD}}      \big)}        ,  \\        \pi^{\mathrm{GD}}_{\rho_4,1}         {\tiny \big( {L_{\mathrm{GD}}} \big/ \chi_{\mathrm{GD}}      \big)}             ,           
\end{array}\right.  \textit{for $\chi_{\mathrm{GD}} \leq R_2 < L_{\mathrm{GD}}$}     .
\end{align*}

\begin{align*}
    (\textbf{Relations above the correlation length})
\end{align*}

\begin{align*}
   \left\{\!\begin{array}{ll@{}>{{}}l}
          \theta_{\rho_1} {\tiny \big( } R_3 {\tiny \big)} \equiv     \textbf{P}_{\rho_1} {\tiny \big[} 0 \overset{+}{\longleftrightarrow} R_3 \big| \mu^{\prime}  {\tiny \big]}   , \\     \theta_{\rho_2} {\tiny \big( } R_3 {\tiny \big)} \equiv   \textbf{P}_{\rho_2} {\tiny \big[} 0 \overset{+}{\longleftrightarrow} R_3  \big| \mu^{\prime}  {\tiny \big]}               , \\   \theta_{\rho^{\prime}} {\tiny \big( } R_3 {\tiny \big)} \equiv   \textbf{P}_{\rho^{\prime}} {\tiny \big[} 0 \overset{+}{\longleftrightarrow} R_3 \big| \mu^{\prime}  {\tiny \big]} ,  \\            \theta_{\rho_3} {\tiny \big( } R_3 {\tiny \big)} \equiv      \textbf{P}_{\rho_3} {\tiny \big[} 0 \overset{+}{\longleftrightarrow} R_3  \big| \mu^{\prime} {\tiny \big]}    , \\              \theta_{\rho_4} {\tiny \big( } R_3 {\tiny \big)} \equiv    \textbf{P}_{\rho_4} {\tiny \big[} 0 \overset{+}{\longleftrightarrow} R_3 \big| \mu^{\prime}  {\tiny \big]}     ,  
\end{array}\right. \textit{for $R_3 \geq L_{\mathrm{GD}}$}   \asymp \left\{\!\begin{array}{ll@{}>{{}}l}
              G_{11} {\tiny \big( }  \rho_1 , R_1 , R_2 , R_3  {\tiny \big)}   , \\         G_{12} {\tiny \big( }  \rho_2 , R_1 , R_2 , R_3  {\tiny \big)}   , \\      G_{13} {\tiny \big( }  \rho^{\prime} , R_1 , R_2 , R_3  {\tiny \big)}    , \\     G_{14} {\tiny \big( }  \rho_3 , R_1 , R_2 , R_3  {\tiny \big)}           ,  \\                      G_{15} {\tiny \big( }  \rho_4 , R_1 , R_2 , R_3  {\tiny \big)}     , 
\end{array}\right. \textit{for $R_3 \geq L_{\mathrm{GD}}$}  \end{align*}

\begin{align*} 
\equiv \left\{\!\begin{array}{ll@{}>{{}}l}
                    \pi^{\mathrm{GD}}_{\rho_1,1}   {\tiny \big( \chi_{\mathrm{GD}}    \cdot   {L_{\mathrm{GD}}} \big)}  , \\    \pi^{\mathrm{GD}}_{\rho_2,1}  {\tiny \big( \chi_{\mathrm{GD}}    \cdot {L_{\mathrm{GD}}}   \big)}           , \\       \pi^{\mathrm{GD}}_{\rho^{\prime} ,1}   {\tiny \big( \chi_{\mathrm{GD}}    \cdot   {L_{\mathrm{GD}}}  \big)}      , \\        \pi^{\mathrm{GD}}_{\rho_3,1} {\tiny \big( \chi_{\mathrm{GD}}    \cdot    {L_{\mathrm{GD}}}  \big)}        ,  \\            \pi^{\mathrm{GD}}_{\rho_4,1}   {\tiny \big( \chi_{\mathrm{GD}}    \cdot   {L_{\mathrm{GD}}}   \big)}             ,         
\end{array}\right. \end{align*}
  
  \begin{align*} \textit{for $R_3 \geq L_{\mathrm{GD}}$}   .
\end{align*}

}

\noindent \boxed{\textbf{Corollary} \text{ } \textit{3.3.2.2}} (\textit{the scaling relations for the susceptibility of Glauber dynamics for the Ising model from those formulated for the dynamical elliptic percolation model under the bootstrap in \textbf{Theorem} \textit{3.3.2}, \textit{3.3.3}, \textit{3.3.4}}). From the objects introduced in \textbf{Corollary} \textit{3.3.1}, there exists functions $G^{\prime}_1, G^{\prime}_2, \cdots , G^{\prime}_{15}$ for,

{\small

\begin{align*}
   \textit{Cluster} \equiv \big\{ \textit{Group of vertices that are all $+$ signs under $\textbf{P}_{\rho}{\tiny \big[ \cdot \big]}$} \big\} , 
\end{align*}

}

\noindent from which one has that the following three collections of relations hold. 

\begin{itemize}
    \item[$\bullet$] \textit{The susceptibility scaling relation at densities $\rho \equiv \rho_1, \rho_2, \rho_3, \rho_4$ so that $\rho_1 > 0 $, $\rho_2 < \rho_c{\tiny \big( \tau \big)}$, $\rho^{\prime} \equiv \rho_c{\tiny \big( \tau \big)}$, $\rho_3 > \rho_c{\tiny \big( \tau \big)}$, $\rho_4 > \mathscr{W}_+$ at scales above the characteristic length but below the correlation length}: 
\end{itemize}

{\small

\begin{align*}
    (\textbf{Relations below the characteristic length})
\end{align*}

\begin{align*}
   \left\{\!\begin{array}{ll@{}>{{}}l}
             \chi_{\rho_1} {\tiny \big(} R_1 {\tiny \big)} =  \textbf{P}_{\rho_1} \big[ \textit{there exists a cluster at scale $R_1$} \big| \mu^{\prime}  \big] , \\ \\   \chi_{\rho_2} {\tiny \big(} R_1 {\tiny \big)} =         \textbf{P}_{\rho_2} \big[ \textit{there exists a cluster at scale $R_1$} \big| \mu^{\prime} \big]   , \\  \\   \chi_{\rho^{\prime}} {\tiny \big(} R_1 {\tiny \big)} =         \textbf{P}_{\rho^{\prime}} \big[ \textit{there exists a cluster at scale $R_1$} \big| \mu^{\prime} \big]  , \\ \\          \chi_{\rho_3} {\tiny \big(} R_1 {\tiny \big)} =  \textbf{P}_{\rho_3} \big[ \textit{there exists a cluster at scale $R_1$} \big| \mu^{\prime}  \big]   ,  \\   \\                   \chi_{\rho_4} {\tiny \big(} R_1 {\tiny \big)} =   \textbf{P}_{\rho_4} \big[ \textit{there exists a cluster at scale $R_1$} \big| \mu^{\prime}  \big]  ,   
\end{array}\right. \textit{for $1 \leq R_1 < \chi_{\mathrm{GD}}$}   \asymp \left\{\!\begin{array}{ll@{}>{{}}l}
           G^{\prime}_1 {\tiny \big( }  \rho_1 , R_1 , R_2 , R_3  {\tiny \big)}      , \\ \\         G^{\prime}_2 {\tiny \big( }  \rho_2 , R_1 , R_2 , R_3  {\tiny \big)}   , \\ \\      G^{\prime}_3 {\tiny \big( }  \rho^{\prime} , R_1 , R_2 , R_3  {\tiny \big)}   ,\\  \\     G^{\prime}_4 {\tiny \big( }  \rho_3 , R_1 , R_2 , R_3  {\tiny \big)}        , \\  \\                      G^{\prime}_5 {\tiny \big( }  \rho_4 , R_1 , R_2 , R_3  {\tiny \big)}    , 
\end{array}\right. 
\end{align*}

 \begin{align*}
 \textit{for $1 \leq R_1 < \chi_{\mathrm{GD}}$}   \equiv  \left\{\!\begin{array}{ll@{}>{{}}l}
              \big\{   \chi_{\mathrm{GD}} \big\}^{-2}          \cdot \mathrm{Var}_{\rho_1 } \big[   \mathscr{C} {\tiny \big(}  \chi_{\mathrm{GD}} {\tiny \big)}  {\tiny \big| \mu^{\prime}     }                         \big]      , \\  \big\{   \chi_{\mathrm{GD}} \big\}^{-2}          \cdot \mathrm{Var}_{\rho_2 } \big[   \mathscr{C} {\tiny \big(}  \chi_{\mathrm{GD}} {\tiny \big)}  {\tiny \big| \mu^{\prime}     }                         \big]               , \\    \big\{   \chi_{\mathrm{GD}} \big\}^{-2}          \cdot \mathrm{Var}_{\rho^{\prime} } \big[   \mathscr{C} {\tiny \big(}  \chi_{\mathrm{GD}} {\tiny \big)}  {\tiny \big| \mu^{\prime}     }                         \big]          , \\   \big\{   \chi_{\mathrm{GD}} \big\}^{-2}          \cdot \mathrm{Var}_{\rho_3 } \big[   \mathscr{C} {\tiny \big(}  \chi_{\mathrm{GD}} {\tiny \big)}  {\tiny \big| \mu^{\prime}     }                         \big]           ,  \\    \big\{   \chi_{\mathrm{GD}} \big\}^{-2}          \cdot \mathrm{Var}_{\rho_4  } \big[   \mathscr{C} {\tiny \big(}  \chi_{\mathrm{GD}} {\tiny \big)}  {\tiny \big| \mu^{\prime}     }                         \big]   ,           
\end{array}\right.  \textit{for $1 \leq R_1 < \chi_{\mathrm{GD}}$}  .
\end{align*} 

\begin{align*}
    (\textbf{Relations above the characteristic length but below the correlation length})
\end{align*}

\begin{align*}
   \left\{\!\begin{array}{ll@{}>{{}}l}
            \chi_{\rho_1} {\tiny \big(} R_2 {\tiny \big)} , \\   \chi_{\rho_2} {\tiny \big(} R_2 {\tiny \big)}   , \\    \chi_{\rho^{\prime}} {\tiny \big(} R_2 {\tiny \big)}   , \\          \chi_{\rho_3} {\tiny \big(} R_2 {\tiny \big)}   ,  \\                     \chi_{\rho_4} {\tiny \big(} R_2 {\tiny \big)} ,   
\end{array}\right. \textit{for $\chi_{\mathrm{GD}} \leq R_2 < L_{\mathrm{GD}}$}    \asymp \left\{\!\begin{array}{ll@{}>{{}}l}
             G^{\prime}_6 {\tiny \big( }  \rho_1 , R_1 , R_2 , R_3  {\tiny \big)}       , \\         G^{\prime}_7 {\tiny \big( }  \rho_2 , R_1 , R_2 , R_3  {\tiny \big)}        , \\      G^{\prime}_8 {\tiny \big( }  \rho^{\prime} , R_1 , R_2 , R_3  {\tiny \big)}     , \\     G^{\prime}_9 {\tiny \big( }  \rho_3 , R_1 , R_2 , R_3  {\tiny \big)}        ,  \\                      G^{\prime}_{10} {\tiny \big( }  \rho_4 , R_1 , R_2 , R_3  {\tiny \big)}       , 
\end{array}\right. \textit{for $\chi_{\mathrm{GD}} \leq R_2 < L_{\mathrm{GD}}$}  
\end{align*}

 \begin{align*}
  \equiv  \left\{\!\begin{array}{ll@{}>{{}}l}
          {\tiny \big( {L_{\mathrm{GD}}} \big/ \chi_{\mathrm{GD}}      \big)}             \cdot \mathrm{Var}_{\rho_1} \big[    x , \mathscr{C} {\tiny \big(} \textit{distance corresponding to $L_{\mathrm{GD}} \big/ \chi_{\mathrm{GD}}$} {\tiny \big)}  {\tiny \big| \mu^{\prime}     }                         \big]           \\ \times \mathrm{Var}_{\rho_1} \big[    x , \mathscr{C} {\tiny \big(} \textit{distance corresponding to $L_{\mathrm{GD}} \big/ \chi_{\mathrm{GD}}$} {\tiny \big)}  {\tiny \big| \mu^{\prime}     }                         \big]   , \\    {\tiny \big( {L_{\mathrm{GD}}} \big/ \chi_{\mathrm{GD}}      \big)}             \cdot \mathrm{Var}_{\rho_2} \big[    x , \mathscr{C} {\tiny \big(} \textit{distance corresponding to $L_{\mathrm{GD}} \big/ \chi_{\mathrm{GD}}$} {\tiny \big)}  {\tiny \big| \mu^{\prime}     }                         \big]           \\ \times \mathrm{Var}_{\rho_2} \big[    x , \mathscr{C} {\tiny \big(} \textit{distance corresponding to $L_{\mathrm{GD}}$} {\tiny \big)}  {\tiny \big| \mu^{\prime}     }                         \big]      , \\    {\tiny \big( {L_{\mathrm{GD}}} \big/ \chi_{\mathrm{GD}}      \big)}             \cdot \mathrm{Var}_{\rho^{\prime}} \big[    x , \mathscr{C} {\tiny \big(} \textit{distance corresponding to $L_{\mathrm{GD}} \big/ \chi_{\mathrm{GD}}$} {\tiny \big)}  {\tiny \big| \mu^{\prime}     }                         \big]           \\ \times \mathrm{Var}_{\rho^{\prime}} \big[    x , \mathscr{C} {\tiny \big(} \textit{distance corresponding to $L_{\mathrm{GD}} \big/ \chi_{\mathrm{GD}} $} {\tiny \big)}  {\tiny \big| \mu^{\prime}     }                         \big]   , \\      {\tiny \big( {L_{\mathrm{GD}}} \big/ \chi_{\mathrm{GD}}      \big)}             \cdot \mathrm{Var}_{\rho_3} \big[    x , \mathscr{C} {\tiny \big(} \textit{distance corresponding to $L_{\mathrm{GD}} \big/ \chi_{\mathrm{GD}}$} {\tiny \big)}  {\tiny \big| \mu^{\prime}     }                         \big]           \\ \times \mathrm{Var}_{\rho_3} \big[    x , \mathscr{C} {\tiny \big(} \textit{distance corresponding to $L_{\mathrm{GD}} \big/ \chi_{\mathrm{GD}} $} {\tiny \big)}  {\tiny \big| \mu^{\prime}     }                         \big]     ,  \\        {\tiny \big( {L_{\mathrm{GD}}} \big/ \chi_{\mathrm{GD}}      \big)}             \cdot \mathrm{Var}_{\rho_4} \big[    x , \mathscr{C} {\tiny \big(} \textit{distance corresponding to $L_{\mathrm{GD}} \big/ \chi_{\mathrm{GD}}$} {\tiny \big)}  {\tiny \big| \mu^{\prime}     }                         \big]           \\ \times \mathrm{Var}_{\rho_4} \big[    x , \mathscr{C} {\tiny \big(} \textit{distance corresponding to $L_{\mathrm{GD}} \big/ \chi_{\mathrm{GD}} $} {\tiny \big)}  {\tiny \big| \mu^{\prime}     }                         \big]        ,            
\end{array}\right.  \textit{for $\chi_{\mathrm{GD}} \leq R_2 < L_{\mathrm{GD}}$}   .
\end{align*}

\begin{align*}
    (\textbf{Relations above the correlation length})
\end{align*}

\begin{align*}
   \left\{\!\begin{array}{ll@{}>{{}}l}
              \chi_{\rho_1} {\tiny \big(} R_3 {\tiny \big)} , \\   \chi_{\rho_2} {\tiny \big(} R_3 {\tiny \big)}   , \\    \chi_{\rho^{\prime}} {\tiny \big(} R_3 {\tiny \big)}   , \\          \chi_{\rho_3} {\tiny \big(} R_3 {\tiny \big)}   ,  \\                     \chi_{\rho_4} {\tiny \big(} R_3 {\tiny \big)} ,   
\end{array}\right. \textit{for $R_3 \geq L_{\mathrm{GD}}$} \asymp \left\{\!\begin{array}{ll@{}>{{}}l}
                 G^{\prime}_{11} {\tiny \big( }  \rho_1 , R_1 , R_2 , R_3  {\tiny \big)}      , \\         G^{\prime}_{12} {\tiny \big( }  \rho_2 , R_1 , R_2 , R_3  {\tiny \big)}       , \\      G^{\prime}_{13} {\tiny \big( }  \rho^{\prime} , R_1 , R_2 , R_3  {\tiny \big)}       , \\     G^{\prime}_{14} {\tiny \big( }  \rho_3 , R_1 , R_2 , R_3  {\tiny \big)}             ,  \\                      G^{\prime}_{15} {\tiny \big( }  \rho_4 , R_1 , R_2 , R_3  {\tiny \big)}      ,
\end{array}\right. \textit{for $R_3 \geq L_{\mathrm{GD}}$}
\end{align*}

  \begin{align*} \equiv  \left\{\!\begin{array}{ll@{}>{{}}l}
                {\tiny \big( {L_{\mathrm{GD}}} \cdot  \chi_{\mathrm{GD}}      \big)}             \cdot \mathrm{Var}_{\rho_1 } \big[    x , \mathscr{C} {\tiny \big(} \textit{distance corresponding to $\chi_{\mathrm{GD}}$} {\tiny \big)}  {\tiny \big| \mu^{\prime}     }                         \big]           \\ \times \mathrm{Var}_{\rho_1 } \big[    x , \mathscr{C} {\tiny \big(} \textit{distance corresponding to $L_{\mathrm{GD}}$} {\tiny \big)}  {\tiny \big| \mu^{\prime}     }                         \big]      , \\   {\tiny \big( {L_{\mathrm{GD}}} \cdot  \chi_{\mathrm{GD}}      \big)}             \cdot \mathrm{Var}_{\rho_2  } \big[    x , \mathscr{C} {\tiny \big(} \textit{distance corresponding to $\chi_{\mathrm{GD}}$} {\tiny \big)}  {\tiny \big| \mu^{\prime}     }                         \big]           \\ \times \mathrm{Var}_{\rho_2 } \big[    x , \mathscr{C} {\tiny \big(} \textit{distance corresponding to $L_{\mathrm{GD}}$} {\tiny \big)}  {\tiny \big| \mu^{\prime}     }                         \big]           , \\     {\tiny \big( {L_{\mathrm{GD}}} \cdot  \chi_{\mathrm{GD}}      \big)}             \cdot \mathrm{Var}_{\rho^{\prime}} \big[    x , \mathscr{C} {\tiny \big(} \textit{distance corresponding to $\chi_{\mathrm{GD}}$} {\tiny \big)}  {\tiny \big| \mu^{\prime}     }                         \big]           \\ \times \mathrm{Var}_{\rho^{\prime}} \big[    x , \mathscr{C} {\tiny \big(} \textit{distance corresponding to $L_{\mathrm{GD}}$} {\tiny \big)}  {\tiny \big| \mu^{\prime}     }                         \big]         , \\    {\tiny \big( {L_{\mathrm{GD}}} \cdot  \chi_{\mathrm{GD}}      \big)}             \cdot \mathrm{Var}_{\rho_3} \big[    x , \mathscr{C} {\tiny \big(} \textit{distance corresponding to $\chi_{\mathrm{GD}}$} {\tiny \big)}  {\tiny \big| \mu^{\prime}     }                         \big]           \\ \times \mathrm{Var}_{\rho_3 } \big[    x , \mathscr{C} {\tiny \big(} \textit{distance corresponding to $L_{\mathrm{GD}}$} {\tiny \big)}  {\tiny \big| \mu^{\prime}     }                         \big]          ,  \\       {\tiny \big( {L_{\mathrm{GD}}} \cdot  \chi_{\mathrm{GD}}      \big)}             \cdot \mathrm{Var}_{\rho_4 } \big[    x , \mathscr{C} {\tiny \big(} \textit{distance corresponding to $\chi_{\mathrm{GD}}$} {\tiny \big)}  {\tiny \big| \mu^{\prime}     }                         \big]           \\ \times \mathrm{Var}_{\rho_4} \big[    x , \mathscr{C} {\tiny \big(} \textit{distance corresponding to $L_{\mathrm{GD}}$} {\tiny \big)}  {\tiny \big| \mu^{\prime}     }                         \big]    ,               ,            
\end{array}\right.  \end{align*}

  \begin{align*} \textit{for $R_3 \geq L_{\mathrm{GD}}$}  .
\end{align*}

}

\noindent \boxed{\textbf{Corollary}\text{ }  \textit{3.3.2.3} }(\textit{the scaling relations for the mixing rate of Glauber dynamics for the Ising model from those formulated for the dynamical elliptic percolation model under the bootstrap in \textbf{Theorem} \textit{3.3.2}, \textit{3.3.3}, \textit{3.3.4}}). From the objects introduced in \textbf{Corollary} \textit{3.3.1}, there exists functions $G^{\prime\prime}_1, G^{\prime\prime}_2, \cdots , G^{\prime\prime}_{15}$ for which one has that the following three collections of relations hold. 

\begin{itemize}
    \item[$\bullet$] \textit{The mixing rate scaling relation at densities $\rho \equiv \rho_1, \rho_2, \rho_3, \rho_4$ so that $\rho_1 > 0 $, $\rho_2 < \rho_c{\tiny \big( \tau \big)}$, $\rho^{\prime} \equiv \rho_c{\tiny \big( \tau \big)}$, $\rho_3 > \rho_c{\tiny \big( \tau \big)}$, $\rho_4 > \mathscr{W}_+$ at scales above the characteristic length but below the correlation length}: 
\end{itemize}

{\small

\begin{align*}
    (\textbf{Relations below the characteristic length})
\end{align*}

\begin{align*}
   \left\{\!\begin{array}{ll@{}>{{}}l}
        \Delta^{\mathrm{GD}}_{\rho_1} {\tiny \big(} R_1 {\tiny \big)} \equiv \Delta_{\rho_1}  {\tiny \big(} R_1   {\tiny \big)}  =    \textbf{P}^+_{\rho_1} {\tiny \big[}  \sigma^{\rho_1}_{\tau} {\tiny \big(} R_1 {\tiny \big)}   \big| \mu^{\prime}  {\tiny \big]}  -   \textbf{P}^-_{\rho_1} {\tiny \big[}   \sigma^{\rho_1}_{\tau} {\tiny \big(} R_1 {\tiny \big)}  \big| \mu^{\prime}    {\tiny \big]}               , \\  \\       \Delta^{\mathrm{GD}}_{\rho_2}  {\tiny \big(} R_1  {\tiny \big)} \equiv   \Delta_{\rho_2}  {\tiny \big(} R_1   {\tiny \big)}   =    \textbf{P}^+_{\rho_2} {\tiny \big[}   \sigma^{\rho_2}_{\tau} {\tiny \big(} R_1 {\tiny \big)} \big| \mu^{\prime}     {\tiny \big]}  -   \textbf{P}^-_{\rho_2} {\tiny \big[}  \sigma^{\rho_2}_{\tau} {\tiny \big(} R_1 {\tiny \big)}  \big| \mu^{\prime}    {\tiny \big]}            , \\ \\ \Delta^{\mathrm{GD}}_{\rho^{\prime}}   {\tiny \big(} R_1  {\tiny \big)} \equiv   \Delta_{\rho^{\prime}}  {\tiny \big(} R_1   {\tiny \big)} =  \textbf{P}^+_{\rho^{\prime}} {\tiny \big[}  \sigma^{\rho^{\prime}}_{\tau} {\tiny \big(} R_1 {\tiny \big)}   \big| \mu^{\prime}   {\tiny \big]}  -   \textbf{P}^-_{\rho^{\prime}} {\tiny \big[}  \sigma^{\rho^{\prime}}_{\tau} {\tiny \big(} R_1 {\tiny \big)}  \big| \mu^{\prime}     {\tiny \big]}   , \\   \\  \Delta^{\mathrm{GD}}_{\rho_3}  {\tiny \big(} R_1  {\tiny \big)} \equiv   \Delta_{\rho_3}  {\tiny \big(} R_1   {\tiny \big)}   = \textbf{P}^+_{\rho_3} {\tiny \big[}   \sigma^{\rho_3}_{\tau} {\tiny \big(} R_1 {\tiny \big)}  \big| \mu^{\prime}   {\tiny \big]}  -   \textbf{P}^-_{\rho_3} {\tiny \big[}  \sigma^{\rho_3}_{\tau} {\tiny \big(} R_1 {\tiny \big)}  \big| \mu^{\prime}    {\tiny \big]}    ,  \\ \\    \Delta^{\mathrm{GD}}_{\rho_4}  {\tiny \big(} R_1   {\tiny \big)} \equiv    \Delta_{\rho_4}  {\tiny \big(} R_1   {\tiny \big)} =     \textbf{P}^+_{\rho_4} {\tiny \big[}  \sigma^{\rho_4}_{\tau} {\tiny \big(} R_1 {\tiny \big)}  \big| \mu^{\prime}    {\tiny \big]}  -   \textbf{P}^-_{\rho_4} {\tiny \big[}  \sigma^{\rho_4}_{\tau} {\tiny \big(} R_1 {\tiny \big)}  \big| \mu^{\prime}    {\tiny \big]}             ,    
\end{array}\right. \textit{for $1 \leq R_1 < \chi_{\mathrm{GD}}$} \end{align*}

\begin{align*} \asymp \left\{\!\begin{array}{ll@{}>{{}}l}  G^{\prime\prime}_1 {\tiny \big( }  \rho_1 , R_1 , R_2 , R_3  {\tiny \big)}     , \\ \\         G^{\prime\prime}_2 {\tiny \big( }  \rho_2 , R_1 , R_2 , R_3  {\tiny \big)}       , \\ \\      G^{\prime\prime}_3 {\tiny \big( }  \rho^{\prime} , R_1 , R_2 , R_3  {\tiny \big)}      ,\\  \\     G^{\prime\prime}_4 {\tiny \big( }  \rho_3 , R_1 , R_2 , R_3  {\tiny \big)}     , \\  \\                      G^{\prime\prime}_5 {\tiny \big( }  \rho_4 , R_1 , R_2 , R_3  {\tiny \big)}      , 
\end{array}\right. 
 \textit{for $1 \leq R_1 < \chi_{\mathrm{GD}}$}  \equiv  \left\{\!\begin{array}{ll@{}>{{}}l}
                \big\{ \chi_{\mathrm{GD}} \big\}^{-2} \cdot   \textbf{P}_{\rho_1  } \big[    \textit{$\mathscr{C} \big(   \underline{\chi_{\mathrm{GD}}} \big)$}           {\tiny \big| \mu^{\prime} }  \big]   , \\  \big\{ \chi_{\mathrm{GD}} \big\}^{-2} \cdot   \textbf{P}_{\rho_2  } \big[    \textit{$\mathscr{C} \big(   \underline{\chi_{\mathrm{GD}}} \big)$}           {\tiny \big| \mu^{\prime} }  \big]          , \\      \big\{ \chi_{\mathrm{GD}} \big\}^{-2} \cdot   \textbf{P}_{\rho^{\prime} } \big[    \textit{$\mathscr{C} \big(   \underline{\chi_{\mathrm{GD}}} \big)$}           {\tiny \big| \mu^{\prime} }  \big]       , \\      \big\{ \chi_{\mathrm{GD}} \big\}^{-2} \cdot   \textbf{P}_{\rho_3  } \big[    \textit{$\mathscr{C} \big(   \underline{\chi_{\mathrm{GD}}} \big)$}           {\tiny \big| \mu^{\prime} }  \big]        ,  \\      \big\{ \chi_{\mathrm{GD}} \big\}^{-2} \cdot   \textbf{P}_{\rho_4  } \big[    \textit{$\mathscr{C} \big(   \underline{\chi_{\mathrm{GD}}} \big)$}           {\tiny \big| \mu^{\prime} }  \big]             ,               
\end{array}\right. \end{align*}

 \begin{align*} \textit{for $1 \leq R_1 < \chi_{\mathrm{GD}}$}  .
\end{align*}

\begin{align*}
    (\textbf{Relations above the characteristic length but below the correlation length})
\end{align*}

\begin{align*}
   \left\{\!\begin{array}{ll@{}>{{}}l}   \Delta_{\rho_1}  {\tiny \big(} R_2   {\tiny \big)}                      , \\           \Delta_{\rho_2}  {\tiny \big(} R_2   {\tiny \big)}                , \\   \Delta_{\rho^{\prime}}  {\tiny \big(} R_2   {\tiny \big)}      , \\    \Delta_{\rho_3}  {\tiny \big(} R_2   {\tiny \big)}      ,  \\   \Delta_{\rho_4}  {\tiny \big(} R_2   {\tiny \big)}                 ,       
\end{array}\right. \textit{for $\chi_{\mathrm{GD}} \leq R_2 < L_{\mathrm{GD}}$}    \asymp \left\{\!\begin{array}{ll@{}>{{}}l}
             G^{\prime\prime}_6 {\tiny \big( }  \rho_1 , R_1 , R_2 , R_3  {\tiny \big)}           , \\         G^{\prime\prime}_7 {\tiny \big( }  \rho_2 , R_1 , R_2 , R_3  {\tiny \big)}           , \\      G^{\prime\prime}_8 {\tiny \big( }  \rho^{\prime} , R_1 , R_2 , R_3  {\tiny \big)}              , \\     G^{\prime\prime}_9 {\tiny \big( }  \rho_3 , R_1 , R_2 , R_3  {\tiny \big)}               ,  \\                      G^{\prime\prime}_{10} {\tiny \big( }  \rho_4 , R_1 , R_2 , R_3  {\tiny \big)}       , 
\end{array}\right. \textit{for $\chi_{\mathrm{GD}} \leq R_2 < L_{\mathrm{GD}}$}  
\end{align*}

 \begin{align*}
  \equiv  \left\{\!\begin{array}{ll@{}>{{}}l}
                \big\{ L_{\mathrm{GD}} \big\}^{-2} \cdot   \textbf{P}_{\rho_1  } \big[    \textit{$\mathscr{C} \big(   L_{\mathrm{GD}} \big)$}           {\tiny \big| \mu^{\prime} }  \big]   , \\  \big\{ L_{\mathrm{GD}} \big\}^{-2} \cdot   \textbf{P}_{\rho_2  } \big[    \textit{$\mathscr{C} \big(   L_{\mathrm{GD}} \big)$}           {\tiny \big| \mu^{\prime} }  \big]          , \\      \big\{ L_{\mathrm{GD}} \big\}^{-2} \cdot   \textbf{P}_{\rho^{\prime} } \big[    \textit{$\mathscr{C} \big(   L_{\mathrm{GD}} \big)$}           {\tiny \big| \mu^{\prime} }  \big]       , \\      \big\{ L_{\mathrm{GD}} \big\}^{-2} \cdot   \textbf{P}_{\rho_3  } \big[    \textit{$\mathscr{C} \big(   L_{\mathrm{GD}} \big)$}           {\tiny \big| \mu^{\prime} }  \big]        ,  \\      \big\{ L_{\mathrm{GD}}  \big\}^{-2} \cdot   \textbf{P}_{\rho_4  } \big[    \textit{$\mathscr{C} \big(   L_{\mathrm{GD}} \big)$}           {\tiny \big| \mu^{\prime} }  \big]             ,           
\end{array}\right.  \textit{for $\chi_{\mathrm{GD}} \leq R_2 < L_{\mathrm{GD}}$}   .
\end{align*}

\begin{align*}
    (\textbf{Relations above the correlation length})
\end{align*}

\begin{align*}
   \left\{\!\begin{array}{ll@{}>{{}}l}  \Delta_{\rho_1}  {\tiny \big(} R_3   {\tiny \big)}                      , \\           \Delta_{\rho_2}  {\tiny \big(} R_3   {\tiny \big)}                 , \\   \Delta_{\rho^{\prime}}  {\tiny \big(} R_3   {\tiny \big)}      , \\     \Delta_{\rho_3}  {\tiny \big(} R_3   {\tiny \big)}      ,  \\   \Delta_{\rho_4}  {\tiny \big(} R_3   {\tiny \big)}                ,   
\end{array}\right. \textit{for $R_3 \geq L_{\mathrm{GD}}$} \asymp \left\{\!\begin{array}{ll@{}>{{}}l}
              G^{\prime\prime}_{11} {\tiny \big( }  \rho_1 , R_1 , R_2 , R_3  {\tiny \big)}          , \\         G^{\prime\prime}_{12} {\tiny \big( }  \rho_2 , R_1 , R_2 , R_3  {\tiny \big)}        , \\      G^{\prime\prime}_{13} {\tiny \big( }  \rho^{\prime} , R_1 , R_2 , R_3  {\tiny \big)}          , \\     G^{\prime\prime}_{14} {\tiny \big( }  \rho_3 , R_1 , R_2 , R_3  {\tiny \big)}             ,  \\                      G^{\prime\prime}_{15} {\tiny \big( }  \rho_4 , R_1 , R_2 , R_3  {\tiny \big)}        ,
\end{array}\right. \textit{for $R_3 \geq L_{\mathrm{GD}}$}        
\end{align*}

\begin{align*} 
  \equiv  \left\{\!\begin{array}{ll@{}>{{}}l}
                \big\{ \chi_{\mathrm{GD}} \cdot L_{\mathrm{GD}} \big\}^{-2} \cdot  \textbf{P}_{\rho_1  } \big[    \textit{$ \mathscr{C} \big( \chi_{\mathrm{GD}} \cdot L_{\mathrm{GD}} \big)$}           {\tiny \big| \mu^{\prime} }  \big] , \\  \big\{ \chi_{\mathrm{GD}} \cdot L_{\mathrm{GD}} \big\}^{-2} \cdot  \textbf{P}_{\rho_2  } \big[    \textit{$ \mathscr{C} \big( \chi_{\mathrm{GD}} \cdot L_{\mathrm{GD}} \big)$}           {\tiny \big| \mu^{\prime} }  \big]          , \\        \big\{ \chi_{\mathrm{GD}} \cdot L_{\mathrm{GD}} \big\}^{-2} \cdot  \textbf{P}_{\rho_c   } \big[    \textit{$ \mathscr{C} \big( \chi_{\mathrm{GD}} \cdot L_{\mathrm{GD}} \big)$}           {\tiny \big| \mu^{\prime} }  \big]     , \\       \big\{ \chi_{\mathrm{GD}} \cdot L_{\mathrm{GD}} \big\}^{-2} \cdot  \textbf{P}_{\rho_3   } \big[    \textit{$ \mathscr{C} \big( \chi_{\mathrm{GD}} \cdot L_{\mathrm{GD}} \big)$}           {\tiny \big| \mu^{\prime} }  \big]       ,  \\            \big\{ \chi_{\mathrm{GD}} \cdot L_{\mathrm{GD}} \big\}^{-2} \cdot  \textbf{P}_{\rho_4   } \big[    \textit{$ \mathscr{C} \big( \chi_{\mathrm{GD}} \cdot L_{\mathrm{GD}} \big)$}           {\tiny \big| \mu^{\prime} }  \big]           ,               
\end{array}\right. \end{align*}

 \begin{align*} \textit{for $R_3 \geq L_{\mathrm{GD}}$}  .
\end{align*}

}

\noindent \boxed{\textbf{Corollary} \text{ }  \textit{3.3.2.4}} (\textit{scaling relations for Glauber dynamics of the Ising model in the presence of a ghost vertex and external field, akin to the statement provided above with $\textbf{Theorem}$ $\textit{3.3.1.5}$}. Fix an external field and ghost vertex for $\textbf{P}_{\rho} {\tiny \big[ \cdot \big]}$, similar to that introduced for the dynamical elliptic percoltion model under the bootstrap provided in \textbf{Definition} \textit{44}, in addition to the function $\varphi^{\mathrm{GD}} {\tiny \big( n \big)} \equiv   \mathrm{inf} \big\{ r \in \textbf{N}  : r^2 \cdot  \pi^{\mathrm{DG}}_{t,h,1} {\tiny \big(} r {\tiny \big)}   \geq n \big\}$. There exists functions $G^{\prime\prime\prime}$ defined below for which one has the the following three scenarios hold:

\begin{itemize}
    \item[$\bullet$] \textbf{(1)}, \textit{The influence of an external field and connectivity events from the origin to a ghost vertex below the characteristic length at the previously defined densities $\rho_1, \rho_2, \rho^{\prime}, \rho_3, \rho_4$}:

\begin{align*}
   \left\{\!\begin{array}{ll@{}>{{}}l}
          \textbf{P}_{\rho_1} {\tiny \big[}   0 \overset{+}{\longleftrightarrow}  \textbf{g} \big| \mu^{\prime}   {\tiny \big]} \equiv   \textbf{P}_{\rho_1} {\tiny \big[}   0 \overset{-,*}{\longleftrightarrow}  \textbf{g} \big| \mu^{\prime}  {\tiny \big]}   ,   \\  
         \textbf{P}_{\rho_2} {\tiny \big[}   0 \overset{+}{\longleftrightarrow}  \textbf{g} \big| \mu^{\prime}  {\tiny \big]}  \equiv  \textbf{P}_{\rho_2} {\tiny \big[}   0 \overset{-,*}{\longleftrightarrow}  \textbf{g} \big| \mu^{\prime}  {\tiny \big]}  , \\          \textbf{P}_{\rho^{\prime}} {\tiny \big[}   0 \overset{+}{\longleftrightarrow}  \textbf{g} \big| \mu^{\prime}  {\tiny \big]}   \equiv  \textbf{P}_{\rho^{\prime}} {\tiny \big[}   0 \overset{-,*}{\longleftrightarrow}  \textbf{g} \big| \mu^{\prime}  {\tiny \big]}  , \\   \textbf{P}_{\rho_3} {\tiny \big[}   0 \overset{+}{\longleftrightarrow}  \textbf{g}  \big| \mu^{\prime}  {\tiny \big]}   \equiv  \textbf{P}_{\rho_3} {\tiny \big[}   0 \overset{-,*}{\longleftrightarrow}  \textbf{g} \big| \mu^{\prime}  {\tiny \big]}  , \\ \textbf{P}_{\rho_4} {\tiny \big[}   0 \overset{+}{\longleftrightarrow}  \textbf{g} \big| \mu^{\prime}   {\tiny \big]} \equiv \textbf{P}_{\rho_4} {\tiny \big[}   0 \overset{-,*}{\longleftrightarrow}  \textbf{g} \big| \mu^{\prime}   {\tiny \big]}    ,
\end{array}\right.   \textit{ for $1 \leq R_1 \leq {\chi_{\mathrm{GD}}}$} \asymp   \left\{\!\begin{array}{ll@{}>{{}}l}
     G^{\prime\prime\prime}_1 {\tiny \big( }  \rho_1 , R_1 , R_2 , R_3  {\tiny \big)}   ,   \\  
       G^{\prime\prime\prime}_2  {\tiny \big( }  \rho_2 , R_1 , R_2 , R_3  {\tiny \big)}      , \\           G^{\prime\prime\prime}_3  {\tiny \big( }  \rho^{\prime} , R_1 , R_2 , R_3  {\tiny \big)}   , \\ G^{\prime\prime\prime}_4  {\tiny \big( }  \rho_3 , R_1 , R_2 , R_3  {\tiny \big)}  , \\  G^{\prime\prime\prime}_5  {\tiny \big( }  \rho_4 , R_1 , R_2 , R_3  {\tiny \big)}   ,
\end{array}\right.  
\end{align*}

\begin{align*}
  \textit{ for $1 \leq R_1 \leq {\chi_{\mathrm{GD}}}$}   \equiv  \left\{\!\begin{array}{ll@{}>{{}}l}       
    \pi_{\rho_1 ,1,h}  \big( \varphi^{\mathrm{GD}}   {\tiny \big( \chi_{\mathrm{GD}} \big)}   \big)   , \\  \pi_{\rho_2 ,1,h}  \big( \varphi^{\mathrm{GD}}   {\tiny \big( \chi_{\mathrm{GD}} \big)}   \big)    , \\     \pi_{\rho^{\prime} ,1,h}  \big( \varphi^{\mathrm{GD}}   {\tiny \big( \chi_{\mathrm{GD}} \big)}   \big)     , \\  \pi_{\rho_3 ,1,h}  \big( \varphi^{\mathrm{GD}}   {\tiny \big( \chi_{\mathrm{GD}} \big)}   \big) ,  \\    \pi_{\rho_4 ,1,h}  \big( \varphi^{\mathrm{GD}}   {\tiny \big( \chi_{\mathrm{GD}} \big)}   \big)           ,  
\end{array}\right.  \textit{ for $1 \leq R_1 \leq {\chi_{\mathrm{GD}}}$}  .  
\end{align*}

\item[$\bullet$] \textbf{(2)}, \textit{The influence of an external field and connectivity events from the origin to a ghost vertex above the characteristic length, but less than or equal to the correlation length, at the previously defined densities $\rho_1, \rho_2, \rho^{\prime}, \rho_3, \rho_4$}:

\begin{align*}
   \left\{\!\begin{array}{ll@{}>{{}}l}
         \textbf{P}_{\rho_1} {\tiny \big[}   0 \overset{+}{\longleftrightarrow}  \textbf{g} \big| \mu^{\prime} {\tiny \big]}  ,   \\  
         \textbf{P}_{\rho_2} {\tiny \big[}   0 \overset{+}{\longleftrightarrow}  \textbf{g} \big| \mu^{\prime}  {\tiny \big]}    , \\          \textbf{P}_{\rho^{\prime}} {\tiny \big[}   0 \overset{+}{\longleftrightarrow}  \textbf{g} \big| \mu^{\prime}  {\tiny \big]}     , \\   \textbf{P}_{\rho_3} {\tiny \big[}   0 \overset{+}{\longleftrightarrow}  \textbf{g} \big| \mu^{\prime}  {\tiny \big]}     , \\ \textbf{P}_{\rho_4} {\tiny \big[}   0 \overset{+}{\longleftrightarrow}  \textbf{g} \big| \mu^{\prime}   {\tiny \big]}    ,
\end{array}\right.   \textit{ for ${\chi}_{\mathrm{GD}}  <  R_2 \leq L_{\mathrm{GD}}$}     \asymp   \left\{\!\begin{array}{ll@{}>{{}}l}
        G^{\prime\prime\prime}_6 {\tiny \big( }  \rho_1 , R_1 , R_2 , R_3  {\tiny \big)}    ,   \\  
       G^{\prime\prime\prime}_7   {\tiny \big( }  \rho_2 , R_1 , R_2 , R_3  {\tiny \big)}      , \\           G^{\prime\prime\prime}_8  {\tiny \big( }  \rho^{\prime} , R_1 , R_2 , R_3  {\tiny \big)}    , \\ G^{\prime\prime\prime}_9  {\tiny \big( }  \rho_3 , R_1 , R_2 , R_3  {\tiny \big)}    , \\  G^{\prime\prime\prime}_{10} {\tiny \big( }  \rho_4 , R_1 , R_2 , R_3  {\tiny \big)}    ,
\end{array}\right.  \textit{ for ${\chi}_{\mathrm{GD}}  <  R_2 \leq L_{\mathrm{GD}}$}  
\end{align*}

\begin{align*}
    \equiv  \left\{\!\begin{array}{ll@{}>{{}}l} \pi_{\rho_1,1,h} \big( \varphi^{\mathrm{GD}} {\tiny \big( L_{\mathrm{GD}} {\tiny \big/ } \chi_{\mathrm{GD}} \big)} \big)        , \\   \pi_{\rho_2,1,h} \big( \varphi^{\mathrm{GD}} {\tiny \big( L_{\mathrm{GD}} {\tiny \big/ } \chi_{\mathrm{GD}} \big)} \big)                 , \\  \pi_{\rho^{\prime},1,h} \big( \varphi^{\mathrm{GD}} {\tiny \big( L_{\mathrm{GD}} {\tiny \big/ } \chi_{\mathrm{GD}} \big)} \big)          , \\      \pi_{\rho_3,1,h} \big( \varphi^{\mathrm{GD}} {\tiny \big( L_{\mathrm{GD}} {\tiny \big/ } \chi_{\mathrm{GD}} \big)} \big)             ,  \\  \pi_{\rho_4,1,h} \big( \varphi^{\mathrm{GD}} {\tiny \big( L_{\mathrm{GD}} {\tiny \big/ } \chi_{\mathrm{GD}} \big)} \big)       ,                      
\end{array}\right.  \textit{ for ${\chi}_{\mathrm{GD}}  <  R_2 \leq L_{\mathrm{GD}}$}    .  
\end{align*}

 \item[$\bullet$] \textbf{(3)}, \textit{The influence of an external field and connectivity events from the origin to a ghost vertex strictly larger than the correlation length, at the previously defined densities $\rho_1, \rho_2, \rho^{\prime}, \rho_3, \rho_4$}:

\begin{align*}
   \left\{\!\begin{array}{ll@{}>{{}}l}
         \textbf{P}_{\rho_1} {\tiny \big[}   0 \overset{+}{\longleftrightarrow}  \textbf{g} \big| \mu^{\prime}  {\tiny \big]}  ,   \\  
         \textbf{P}_{\rho_2} {\tiny \big[}   0 \overset{+}{\longleftrightarrow}  \textbf{g} \big| \mu^{\prime}  {\tiny \big]}    , \\          \textbf{P}_{\rho^{\prime}} {\tiny \big[}   0 \overset{+}{\longleftrightarrow}  \textbf{g} \big| \mu^{\prime}  {\tiny \big]}     , \\   \textbf{P}_{\rho_3} {\tiny \big[}   0 \overset{+}{\longleftrightarrow}  \textbf{g} \big| \mu^{\prime}  {\tiny \big]}     , \\ \textbf{P}_{\rho_4} {\tiny \big[}   0 \overset{+}{\longleftrightarrow}  \textbf{g} \big| \mu^{\prime}  {\tiny \big]}    ,
\end{array}\right.    \textit{for $R_3 \geq L_{\mathrm{GD}}$}  \asymp   \left\{\!\begin{array}{ll@{}>{{}}l}
      G^{\prime\prime\prime}_{11}  {\tiny \big( }  \rho_1 , R_1 , R_2 , R_3  {\tiny \big)}   ,   \\  
       G^{\prime\prime\prime}_{12}  {\tiny \big( }  \rho_2 , R_1 , R_2 , R_3  {\tiny \big)}       , \\           G^{\prime\prime\prime}_{13}  {\tiny \big( }  \rho^{\prime} , R_1 , R_2 , R_3  {\tiny \big)}    , \\ G^{\prime\prime\prime}_{14}  {\tiny \big( }  \rho_3 , R_1 , R_2 , R_3  {\tiny \big)}    , \\  G^{\prime\prime\prime}_{15} {\tiny \big( }  \rho_4 , R_1 , R_2 , R_3  {\tiny \big)}   ,
\end{array}\right.    \textit{for $R_3 \geq L_{\mathrm{GD}}$} \end{align*}

\begin{align*} 
    \equiv  \left\{\!\begin{array}{ll@{}>{{}}l}
        \pi_{\rho_1 ,1,h} \big(  \varphi^{\mathrm{GD}} {\tiny \big( \chi_{\mathrm{GD}}  \cdot L_{\mathrm{GD}} \big)}    \big)      , \\  \pi_{\rho_2 ,1,h} \big(  \varphi^{\mathrm{GD}} {\tiny \big( \chi_{\mathrm{GD}}  \cdot L_{\mathrm{GD}} \big)}    \big)         , \\    \pi_{\rho^{\prime} ,1,h} \big(  \varphi^{\mathrm{GD}} {\tiny \big( \chi_{\mathrm{GD}}  \cdot L_{\mathrm{GD}} \big)}    \big)          , \\   \pi_{\rho_3 ,1,h} \big(  \varphi^{\mathrm{GD}} {\tiny \big( \chi_{\mathrm{GD}}  \cdot L_{\mathrm{GD}} \big)}    \big)           ,  \\   \pi_{\rho_4 ,1,h} \big(  \varphi^{\mathrm{GD}} {\tiny \big( \chi_{\mathrm{GD}}  \cdot L_{\mathrm{GD}} \big)}    \big)      ,     
\end{array}\right. \end{align*}
   
   \begin{align*} \textit{for $R_3 \geq L_{\mathrm{GD}}$} .  
\end{align*}

\end{itemize}

\noindent \boxed{\textbf{Corollary} \text{ } \textit{3.3.2.5} }(\textit{the RSW box crossing property for Glauber dynamics of the Ising model}). Fix,

 {\small \[ \left\{\!\begin{array}{ll@{}>{{}}l}
    c_{{\chi}_{\mathrm{GD}}}    \equiv \textit{constant for the lower bound up to ${\chi}_{\mathrm{GD}}$}  ,  \\ \\ 1 -      c_{{\chi}_{\mathrm{GD}}}    \equiv \textit{constant for the upper bound up to ${\chi}_{\mathrm{GD}}$}   , \\ \\  c_{{{L}}_{\mathrm{GD}}}    \equiv \textit{constant for the lower bound up to ${{L}}_{\mathrm{GD}}$}  ,  \\ \\ 1 -      c_{{{L}}_{\mathrm{GD}}}    \equiv \textit{constant for the upper bound up to ${{L}}_{\mathrm{GD}}$}     , \\ \\  c_{R^{\prime\prime}}   \equiv \textit{constant for the lower bound up to $R^{\prime\prime}$}   , \\ \\ 1 -  c_{R^{\prime\prime}}  \equiv \textit{constant for the upper bound up to $R^{\prime\prime}$}   ,
\end{array}\right. \]   }

\noindent each of which are strictly positive, under the condition that neither constant equals $0$ or $1$, so that the following crossing probability estimates hold:

\begin{itemize}
    \item[$\bullet$] \textit{Less than, or equal to, the characteristic length for $R^{\prime}$ so that $1 \leq R^{\prime} \leq {\chi}_{\mathrm{GD}}$}. One has,

{\small

\begin{align*}
  c_{{\chi}_{\mathrm{GD}}} \leq  \textbf{P}_{\rho} \big[ \textit{Crossing event at scale $R^{\prime}$} \big| \mu^{\prime}  \big]  \leq   1 -   c_{{\chi}_{\mathrm{GD}}}  .  
\end{align*}

} 

 \item[$\bullet$] \textit{Strictly larger than the characteristic length but less than or equal to the correlation length for $R^{\prime}$ so that ${\chi}_{\mathrm{GD}}  <  R^{\prime} \leq {L}_{\mathrm{GD}}$}. One has,

 {\small

\begin{align*}
       c_{{{L}}_{\mathrm{GD}}}   \leq   \textbf{P}_{\rho} \big[ \textit{Crossing event at scale $R^{\prime}$} \big| \mu^{\prime} \big]  \leq 1 -      c_{{{L}}_{\mathrm{GD}}}    . 
\end{align*}

}

 \item[$\bullet$] \textit{Strictly above the correlation length for finite $R^{\prime}$ under the assumption that there exists $R^{\prime\prime}$ taken sufficiently large so that $R^{\prime\prime} \geq R^{\prime} > {L}_{\mathrm{GD}}$}. One has,

 {\small

\begin{align*}
 c_{R^{\prime\prime}}    \leq   \textbf{P}_{\rho} \big[ \textit{Crossing event at scale $R^{\prime}$} \big| \mu^{\prime}  \big]   \leq   1 -  c_{R^{\prime\prime}}    .  
\end{align*}

}

\end{itemize}

\noindent \boxed{\textbf{Corollary} \text{ }  \textit{3.3.2.6}}(\textit{the derivative of a nondecreasing event for Glauber dynamics of the Ising model given the expressions provided for the bootstrap percolation setting in \boxed{\textbf{Corollary} \text{ }  \textit{3.3.1.1}}}). Fix a nondecreasing event $A {\tiny \big( r \big)} \equiv \mathscr{C} {\tiny \big( \mathscr{D} {\tiny \big( r \big)} , \lambda \big)}$ for some $r>0$, $\rho \in {\tiny \big[ 0 , 1 \big]}$, $t>0$, update rule $\lambda$, $\eta > 0$ and the $\eta$-regular quad $\mathscr{D}$ with four demarcated points $a,b,c,d$ on the boundary. For the influence terms,

{\small

\begin{align*}
  \mathrm{Inf}^{\mathrm{Init}}_{\rho} {\tiny \big[ i , A  \big| \mu^{\prime} \big]}  \equiv    \mathrm{Inf} {\tiny \big[ i , A  \big| \mu^{\prime} \big]}    ,       \mathrm{Inf}^{\mathrm{Thinned}}_{\rho } {\tiny \big[ x , A  \big| \mu^{\prime} \big]}  \equiv  \mathrm{Inf} {\tiny \big[ x , A  \big| \mu^{\prime} \big]}     , 
\end{align*}

}

\noindent corresponding to the initial influence at a site $i$ and the thinned (ie, homogenized) influence away from $i$ (namely for $x \in V \big\{ {\tiny \big(} \textbf{Z}^2 {\tiny \big)} \backslash i \big\}$, respectively, conditionally upon the existence of the graphical representation $\mu^{\prime}$ there exists the following collection of expressions for the second order mixed derivative of $A$ under $\textbf{P}_{\rho} {\tiny \big[ \cdot \big]}$:

\begin{itemize}
    \item[$\bullet$] \textit{Less than, or equal to, the characteristic length for $R^{\prime} >R > 0$ so that $1 \leq R^{\prime} \leq \chi_{\mathrm{GD}}$}. There exists a $C{\tiny \big( \eta \big)}$ for which one has,

{\small

\begin{align*}
     \frac{\mathrm{d}}{\mathrm{d} \rho }      \big\{ \textbf{P}_{\rho} {\tiny \big[  A \big| \mu^{\prime} \big]}      \big\}    \equiv        \underset{1 \leq R^{\prime\prime} \leq \chi_{\mathrm{GD}}}{\sum}     \frac{\mathrm{d}}{\mathrm{d} \rho }      \textbf{P}_{\rho} {\tiny \big[  A {\tiny \big( R^{\prime\prime} \big) \big| \mu^{\prime}  } \big]}                   \asymp     R^2 \cdot      \mathrm{Inf} {\tiny \big[ i , A  \big| \mu^{\prime} \big]}       +          \underset{i \in V ( \textbf{Z}^2)}{\underset{R \leq R^{\prime} \leq \chi_{\mathrm{GD}}}{\sum}}   R^{\prime} \end{align*}

   \begin{align*} \times \bigg\{   \frac{\mathrm{Inf} {\tiny \big[ R^{\prime}  , A  \big| \mu^{\prime} \big]}  }{\mathrm{Inf} {\tiny \big[ i  , A  \big| \mu^{\prime} \big]}  }      \bigg\}       .  
\end{align*}

} 

 \item[$\bullet$] \textit{Less than or equal to the correlation length for $R^{\prime} >R > 0$ so that $1  <  R^{\prime} \leq L_{\mathrm{GD}}$}. There exists a $C^{\prime}{\tiny \big( \eta \big)}$ for which one has,

 {\small

\begin{align*}
  \frac{\mathrm{d}}{\mathrm{d} \rho }   \big\{    \textbf{P}_{\rho} {\tiny \big[  A \big| \mu^{\prime}  \big]}            \big\}  \equiv        \underset{1 \leq R^{\prime\prime} \leq L_{\mathrm{GD}}}{\sum}          \frac{\mathrm{d}}{\mathrm{d} \rho }      \textbf{P}_{\rho} {\tiny \big[  A {\tiny \big( R^{\prime\prime} \big) \big| \mu^{\prime} } \big]}                  \asymp  R^2 \cdot        \mathrm{Inf} {\tiny \big[ i , A  \big| \mu^{\prime} \big]}   +          \underset{i \in V ( \textbf{Z}^2)}{\underset{R \leq R^{\prime} <  \chi_{\mathrm{GD}} }{\sum}}   R^{\prime} \end{align*}

   \begin{align*} \times    \bigg\{      \frac{\mathrm{Inf} {\tiny \big[ R^{\prime}  , A  \big| \mu^{\prime} \big]}  }{\mathrm{Inf} {\tiny \big[ i  , A  \big| \mu^{\prime} \big]}  }      \bigg\} +    \underset{i \in V ( \textbf{Z}^2)}{\underset{\chi_{\mathrm{GD}}  \leq R^{\prime} \leq L_{\mathrm{GD}}}{\sum}} R^{\prime} \cdot      \bigg\{      \frac{\mathrm{Inf} {\tiny \big[ R^{\prime}  , A  \big| \mu^{\prime} \big]}  }{\mathrm{Inf} {\tiny \big[ i  , A  \big| \mu^{\prime} \big]}  }      \bigg\}      . 
\end{align*}

}

 \item[$\bullet$] \textit{Strictly above the correlation length for finite $R^{\prime} >R > 0$ under the assumption that there exists $R^{\prime\prime}$ taken sufficiently large so that $R^{\prime\prime} \geq R^{\prime} > L_{\mathrm{GD}}$}. There exists a $C^{\prime\prime}{\tiny \big( \eta \big)}$ for which one has,

 {\small

\begin{align*}
    \frac{\mathrm{d}}{\mathrm{d} \rho }  \big\{     \textbf{P}_{\rho} {\tiny \big[  A  \big| \mu^{\prime} \big]}            \big\}   \equiv        \underset{1 \leq R^{\prime\prime\prime} \leq R^{\prime\prime}}{\sum}        \frac{\mathrm{d}}{\mathrm{d} \rho }      \textbf{P}_{\rho} {\tiny \big[  A {\tiny \big( R^{\prime\prime\prime} \big) \big| \mu^{\prime}  } \big]}                    \asymp   R^2 \cdot              \mathrm{Inf} {\tiny \big[ i , A  \big| \mu^{\prime} \big]}         +            \underset{i \in V ( \textbf{Z}^2)}{\underset{R \leq R^{\prime} <  \chi_{\mathrm{GD}}}{\sum}}   R^{\prime} \end{align*}

   \begin{align*} \times    \bigg\{      \frac{\mathrm{Inf} {\tiny \big[ R^{\prime}  , A  \big| \mu^{\prime} \big]}  }{\mathrm{Inf} {\tiny \big[ i  , A  \big| \mu^{\prime} \big]}  }      \bigg\}      \end{align*}

       \begin{align*} +    \underset{i \in V ( \textbf{Z}^2)}{\underset{\underline{\chi}  \leq R^{\prime} \leq L_{\mathrm{GD}}  }{\sum}} R^{\prime} \cdot      \bigg\{      \frac{\mathrm{Inf} {\tiny \big[ R^{\prime}  , A  \big| \mu^{\prime} \big]}  }{\mathrm{Inf} {\tiny \big[ i  , A  \big| \mu^{\prime} \big]}  }      \bigg\}           +   \underset{i \in V ( \textbf{Z}^2 )}{\underset{L_{\mathrm{GD}}  < R^{\prime} \leq R^{\prime\prime}}{\sum}}          R^{\prime} \cdot     \bigg\{       {\mathrm{Inf} {\tiny \big[ R^{\prime}  , A  \big| \mu^{\prime} \big]}  } \cdot {\mathrm{Inf} {\tiny \big[ i  , A  \big| \mu^{\prime} \big]}  }                  \bigg\}     .  
\end{align*}

}

\end{itemize}

\noindent \boxed{\textbf{Proposition} \text{ } \textit{3.3.2.1} }(\textit{up to constants estimates for the derivative of an increasing event in terms of the homogenized influence terms, akin to the expressions provided for the bootstrap percolation setting provided in \boxed{\textbf{Proposition} \text{ } \textit{3.3.1.1} }}). Recall the event $A$ introduced in the previous item above. In addition to this crossing event, denote the alternating arm event,

 {\small
 
 \begin{align*}
    A_{\sigma} {\tiny \big( r , R  \big)} \equiv \big\{ \textit{There exists a bootstrap percolation configuration that is measurable wrt $\textbf{P}_{\rho} {\tiny \big[ \cdot \big]}$ so that} \\ \textit{$+$ and $-$ arms emanating from $\partial \Lambda_r$ not only intersect $\partial \Lambda_R$, but also alternate between} \\ \textit{$+$ and $-$ connected components}         \big\}      ,
 \end{align*}

 }

\noindent of $+$ and $-$ arms given a \textit{pattern} $\sigma$ (ie, $\sigma \equiv + - + - \cdots$ consists of finitely many $+$ and $-$ alternating arms, with special cases of the pattern $\sigma_{+-}$ and $\sigma_{-+}$ denoting two alternating arms that are $+$ and $-$, and $-$ and $+$, respectively). For two such crossing events, given the expressions provided for the derivative of increasing events one has that an analogous collection of properties provided for $\textbf{P}_t {\tiny \big[ \cdot \big]}$ holds for $\textbf{P}_{\rho} {\tiny \big[ \cdot \big]}$.

\bigskip

\noindent \boxed{\textbf{Proposition} \text{ } \textit{3.3.2.2} }(\textit{up to constants estimates of the derivative of the natural logarithm of the covariance underlying Glauber dynamics of the Ising model from those provided for the bootstrap percolation setting in \boxed{\textbf{Proposition} \text{ } \textit{3.3.1.2} }}). Fix the constants $C^{\prime\prime}_1, C^{\prime\prime}_2$, $C^{\prime\prime\prime}_1, C^{\prime\prime\prime}_2$, $C^{\prime\prime\prime\prime}_1, C^{\prime\prime\prime\prime}_2$. For two respective spins $\sigma_{\rho,x_1 } {\tiny \big( t  \big)}$, $\sigma_{\rho,x_2 } {\tiny \big( t  \big)}$ at the sites $x_1 \neq x_2 \in V {\tiny \big(} \textbf{Z}^2 {\tiny \big)}$ the time-dependent covariance function exhibits three possible behaviors for $\textbf{P}_{\rho} {\tiny \big[ \cdot \big]}$ akin to those provided for $\textbf{P}_{\rho} {\tiny \big[ \cdot \big]}$. 
 
\bigskip

\noindent 
\noindent \boxed{\textbf{Corollary} \text{ }  \textit{3.3.2.7}}(\textit{the mixing property associated with Glauber dynamics of the Ising model, from that of the dynamical elliptic percolation model under the bootstrap, in the absence of an update rule}). Recall the statement provided in \boxed{\textbf{Proposition} \text{ } \textit{3.3.1.4}}. That is, fix two boundary conditions $\xi^{\mathrm{GD}}_1 \equiv \xi_1, \xi^{\mathrm{GD}}_2, \xi_2$ so that $\xi_1 < \xi_2$ and the events $A_{\mathrm{GD}} \equiv A,B \equiv B_{\mathrm{GD}}$ that are not necessarily nondecreasing subject to the conditions that each events depends upon finite many edges within a finite volumes $\Lambda_r, \Lambda_R$ with $r < R$. There exists a constant $C_{\mathrm{GD}}>0$ for which,

{\small

\begin{align*}
  \big|  \textbf{P}^{\xi_1}_t {\tiny \big[  A \big| \mu^{\prime} \big]} -  \textbf{P}^{\xi_2}_t {\tiny \big[  A \big| \mu^{\prime}  \big]}     \big| \leq \bigg\{  C_{\mathrm{GD}} \cdot \# \big\{ t :                    \textit{at the  time $t$, a newly} \\ \textit{formed '$+1$' spin connects two connected components that were} \\ \textit{previously disjoint in $A$}    \big\}        \bigg\} \cdot  \textbf{P}^{\xi_1}_t {\tiny \big[  A  \big| \mu^{\prime} \big]}    ,
\end{align*}

}

\noindent in addition to another constant $C_{\mathrm{GD}} \neq C^{\prime}_{\mathrm{GD}}>0$ for which,

{\small

\begin{align*}
    \big| \textbf{P}^{\xi_1}_t {\tiny \big[  A \cap B \big| \mu^{\prime} \big]}      -    \textbf{P}^{\xi_1}_t {\tiny \big[  A \big| \mu^{\prime}  \big]} \cdot \textbf{P}^{\xi_1}_t {\tiny \big[  B \big| \mu^{\prime}   \big]}     \big|   \leq \bigg\{ C^{\prime}_{\mathrm{GD}}   \cdot \# \big\{ t : \textit{at the time $t$, a newly formed '$+1$' spin con-} \\ \textit{nects two connected components that were previously dis0-} \\ \textit{joint in $A \cap B$} \big\}    \bigg\} \cdot   \textbf{P}^{\xi_1}_t {\tiny \big[  A \big| \mu^{\prime}  \big]} \cdot  \textbf{P}^{\xi_1}_t {\tiny \big[  B \big| \mu^{\prime}  \big]}     .
\end{align*}

}

\bigskip

\noindent \boxed{\textbf{Proposition} \text{ } \textit{3.3.2.3} }(\textit{the probability of one, two and four arm events occurring in the setting associated with Glauber dynamics of the Ising model are dependent upon constants appearing in the up to constants lower bound for the mixing rate}). Recall the scaling exponents $\xi_1$ and $\xi_4$ introduced in \textbf{Definition} \textit{49} for the dynamical elliptic percolation model under the bootstrap, which can be straightforwardly adapted for Glauber dynamics of the Ising model. For,

{\small

\begin{align*}
   \pi^1_{\rho} {\tiny \big( R \big)}  \equiv  \textbf{P}_{\rho} \big[ 0 \overset{+}{\longleftrightarrow} \Lambda_R \big| \mu^{\prime} \big]  , \end{align*}

  \begin{align*} \pi^2_{\rho} {\tiny \big( R \big)}  \equiv  \textbf{P}_{\rho} \big[  0 \overset{+,1}{\longleftrightarrow} \Lambda_R , 0 \overset{+,2}{\longleftrightarrow} \Lambda_R  \big| \mu^{\prime} \big]  ,  \end{align*}

  \begin{align*}    \pi^4_{\rho} {\tiny \big( R \big)}  \equiv  \textbf{P}_{\rho} \big[  0 \overset{+,1}{\longleftrightarrow} \Lambda_R , \cdots ,  0 \overset{+,4}{\longleftrightarrow} \Lambda_R  \big| \mu^{\prime} \big]  ,  \end{align*}

  \begin{align*}    \pi^1_{\rho} {\tiny \big( R \big)}  \equiv  \textbf{P}_{\rho} \big[ 0 \overset{+, \sigma}{\longleftrightarrow} \Lambda_R \big| \mu^{\prime} \big]   , \end{align*}

  \begin{align*}      \pi^2_{\rho} {\tiny \big( R \big)}  \equiv  \textbf{P}_{\rho} \big[  0 \overset{+,1,\sigma}{\longleftrightarrow} \Lambda_R , 0 \overset{+,2,\sigma }{\longleftrightarrow} \Lambda_R  \big| \mu^{\prime} \big]      ,   \end{align*}

  \begin{align*}   \pi^4_{\rho} {\tiny \big( R \big)}  \equiv  \textbf{P}_{\rho} \big[  0 \overset{+,1,\sigma}{\longleftrightarrow} \Lambda_R , \cdots ,  0 \overset{+,4,\sigma}{\longleftrightarrow} \Lambda_R  \big| \mu^{\prime} \big]  , 
\end{align*}

}

\noindent underlying $\textbf{P}_t {\tiny \big[ \cdot \big]}$ one has that the following up to constants estimates hold:

\bigskip 

 \noindent \textbf{(1)} \underline{One arm event}

{\small

\begin{align*}
    \pi^1_{\rho}  {\tiny \big( R \big)}  \asymp   \end{align*}

  \begin{align*} 
     \big( R \big/ r \big)^{ C_{\mathrm{GD}} \cdot   \# \big\{ t :                    \textit{at the  time $t$, a newly formed '$+1$' spin connects two connected components that were $\dots$} }     \end{align*}

   \begin{align*} \textit{$\dots$ previously disjoint in $A$}    \big\}          \cdot     \mathrm{Inf}_{\rho} {\tiny \big[}  \textit{1-arm crossing up to scale $R$}     {\tiny \big| \mu^{\prime} \big]}      , 
\end{align*}  

\bigskip 

 \noindent \textbf{(2)} \underline{Two arm event}  

\begin{align*} \pi^2_{\rho}  {\tiny \big( R \big)}  \asymp  \big( R \big/ r \big)^{ C_{\mathrm{GD}} \cdot   \# \big\{ t :                    \textit{at the  time $t$, a newly formed '$+1$' spin connects two con- $\dots$} }     \end{align*}

   \begin{align*} \textit{$\dots$ nected components that were previously disjoint in $A$}    \big\}   \cdot    \mathrm{Inf}_{\rho}         {\tiny \big[}  \textit{2-arm crossing up to scale $R$}     {\tiny \big| \mu^{\prime} \big]} ,  \end{align*}     
   
   \bigskip 

 \noindent \textbf{(3)} \underline{Four arm event}

     \begin{align*}     \pi^4_{\rho} {\tiny \big( R \big)}  \asymp      \big( R \big/ r \big)^{ C_{\mathrm{GD}} \cdot   \# \big\{ t :                    \textit{at the  time $t$, a newly formed '$+1$' spin connects two con- $\dots$} }     \end{align*}

   \begin{align*} \textit{$\dots$ nected components that were previously disjoint in $A$}    \big\}   \cdot  \mathrm{Inf}_{\rho} {\tiny \big[}  \textit{1-arm crossing up to scale $R$}     {\tiny \big| \mu^{\prime} \big]}   \end{align*}
  
  \begin{align*} \times  \mathrm{Inf}_{\rho} {\tiny \big[}  \textit{2-arm crossing up to scale $R$}     {\tiny \big| \mu^{\prime} \big]}            ,    \end{align*}

\bigskip 

 \noindent \textbf{(4)} \underline{One arm $\sigma$ event}

   \begin{align*}   \pi^1_{\rho}  {\tiny \big( \sigma , R \big)}   \asymp \pi^1_{\rho}  {\tiny \big(  R \big)}      \cdot   \mathrm{Inf}_{\rho} {\tiny \big[}  \textit{1-arm $\sigma$ crossing up to scale $R$}     {\tiny \big| \mu^{\prime} \big]}          , \end{align*}

\bigskip 

 \noindent \textbf{(5)} \underline{Two arm $\sigma$ event}

   \begin{align*}   \pi^2_{\rho}  {\tiny \big( \sigma , R \big)}   \asymp \pi^2_{\rho}  {\tiny \big(  R \big)}      \cdot    \mathrm{Inf}_{\rho} {\tiny \big[}  \textit{2-arm $\sigma$ crossing up to scale $R$}     {\tiny \big| \mu^{\prime} \big]}                 , \end{align*}

\bigskip 

 \noindent \textbf{(6)} \underline{Four arm $\sigma$ event}

 \begin{align*} \pi^4_{\rho} {\tiny \big( \sigma , R \big)}      \asymp  \pi^4_{\rho} {\tiny \big(  R \big)}       \cdot      \mathrm{Inf}_{\rho} {\tiny \big[}  \textit{1-arm $\sigma$ crossing up to scale $R$}     {\tiny \big| \mu^{\prime} \big]}         \cdot  \mathrm{Inf}_{\rho} {\tiny \big[}  \textit{2-arm $\sigma$ crossing up} \end{align*}

 \begin{align*} \textit{to scale $R$}     {\tiny \big| \mu^{\prime} \big]}            ,   \end{align*}

\bigskip 

 \noindent \textbf{(7)} \underline{Ratio of the one arm events independent, and dependent, of $\sigma$}

   \begin{align*}        \pi^1_{\rho}  {\tiny \big( R \big)}  \big/      \pi^1_{\rho}  {\tiny \big( \sigma , R \big)}      \asymp    \big( R \big/ r \big)^{ C_{\mathrm{GD}} \cdot   \# \big\{ t :                    \textit{at the  time $t$, a newly formed '$+1$' spin connects two con- $\dots$} }     \end{align*}

   \begin{align*} \textit{$\dots$ nected components that were previously disjoint in $A$}    \big\} \cdot   \mathrm{Inf}_{\rho} {\tiny \big[}  \textit{1-arm crossing up to scale $R$}     {\tiny \big| \mu^{\prime} }   \end{align*}

    \begin{align*} \big/     \mathrm{Inf}_{\rho} {\tiny \big[}  \textit{1-arm $\sigma$ crossing up to scale $R$}     {\tiny \big| \mu^{\prime} }         , 
   \end{align*}

\bigskip 

 \noindent \textbf{(8)} \underline{Ratio of the one arm, and four arm, events independent, and dependent, of $\sigma$}

   \begin{align*}         \pi^1_{\rho}  {\tiny \big( R \big)}  \big/      \pi^4_{\rho}  {\tiny \big( \sigma , R \big)}      \asymp   \big( R \big/ r \big)^{ C_{\mathrm{GD}} \cdot   \# \big\{ t :                    \textit{at the  time $t$, a newly formed '$+1$' spin connects two con- $\dots$} }     \end{align*}

   \begin{align*} \textit{$\dots$ nected components that were previously disjoint in $A$}    \big\} \cdot  \big\{   \mathrm{Inf}_{\rho} {\tiny \big[}  \textit{1-arm crossing up to scale $R$}     {\tiny \big| \mu^{\prime} \big]}     \end{align*}

    \begin{align*}             \big/  \big\{   \mathrm{Inf}_{\rho} {\tiny \big[}  \textit{1-arm $\sigma$ crossing up to scale $R$}     {\tiny \big| \mu^{\prime} \big]}  \end{align*}

    \begin{align*} \times \mathrm{Inf}_{\rho} {\tiny \big[}  \textit{2-arm $\sigma$ crossing up to scale $R$}     {\tiny \big| \mu^{\prime} \big]}  \big\}     , \end{align*}

\bigskip 

 \noindent \textbf{(9)} \underline{Ratio of the four arm, and one arm, events independent, and dependent, of $\sigma$}

   \begin{align*} \pi^4_{\rho}  {\tiny \big( R \big)}  \big/      \pi^1_{\rho}  {\tiny \big( \sigma , R \big)}   \asymp   \big( R \big/ r \big)^{ C_{\mathrm{GD}} \cdot   \# \big\{ t :                    \textit{at the  time $t$, a newly formed '$+1$' spin connects two con- $\dots$} }     \end{align*}

   \begin{align*} \textit{$\dots$ nected components that were previously disjoint in $A$}    \big\} \cdot \mathrm{Inf}_{\rho} {\tiny \big[}  \textit{1-arm crossing up to scale $R$}     {\tiny \big| \mu^{\prime} \big]}  \end{align*}

   \begin{align*} \times \mathrm{Inf}_{\rho} {\tiny \big[}  \textit{2-arm crossing up to scale $R$}     {\tiny \big| \mu^{\prime} \big]}  \big/   \mathrm{Inf}_{\rho} {\tiny \big[}  \textit{1-arm $\sigma$ crossing up to scale $R$}     {\tiny \big| \mu^{\prime} \big]}    ,   \end{align*}

\bigskip 

 \noindent \textbf{(10)} \underline{Ratio of the four arm events independent, and dependent, of $\sigma$}

   \begin{align*}   \pi^4_{\rho}  {\tiny \big( R \big)}  \big/      \pi^4_{\rho}  {\tiny \big( \sigma , R \big)}      \asymp      \big( R \big/ r \big)^{ C_{\mathrm{GD}} \cdot   \# \big\{ t :                    \textit{at the  time $t$, a newly formed '$+1$' spin connects two con-$\dots$} }  \end{align*}

   \begin{align*} \textit{$\dots$ nected components that were previously disjoint in $A$}    \big\} \end{align*}

 \begin{align*} \times     \mathrm{Inf}_{\rho} {\tiny \big[}  \textit{1-arm crossing up to scale $R$}     {\tiny \big| \mu^{\prime} \big]}       \end{align*} 

 \begin{align*}
 \big/    \mathrm{Inf}_{\rho} {\tiny \big[}  \textit{1-arm $\sigma$ crossing up to scale $R$}     {\tiny \big| \mu^{\prime} \big]}  \cdot   \mathrm{Inf}_{\rho} {\tiny \big[}  \textit{2-arm crossing up to scale $R$}     {\tiny \big| \mu^{\prime} \big]}    \end{align*} 

 \begin{align*} \big/ \mathrm{Inf}_{\rho} {\tiny \big[}  \textit{2-arm $\sigma$ crossing up to scale $R$}     {\tiny \big| \mu^{\prime} \big]}     . 
\end{align*} 

}

\begin{figure}
\begin{align*}
\includegraphics[width=1.1\columnwidth]{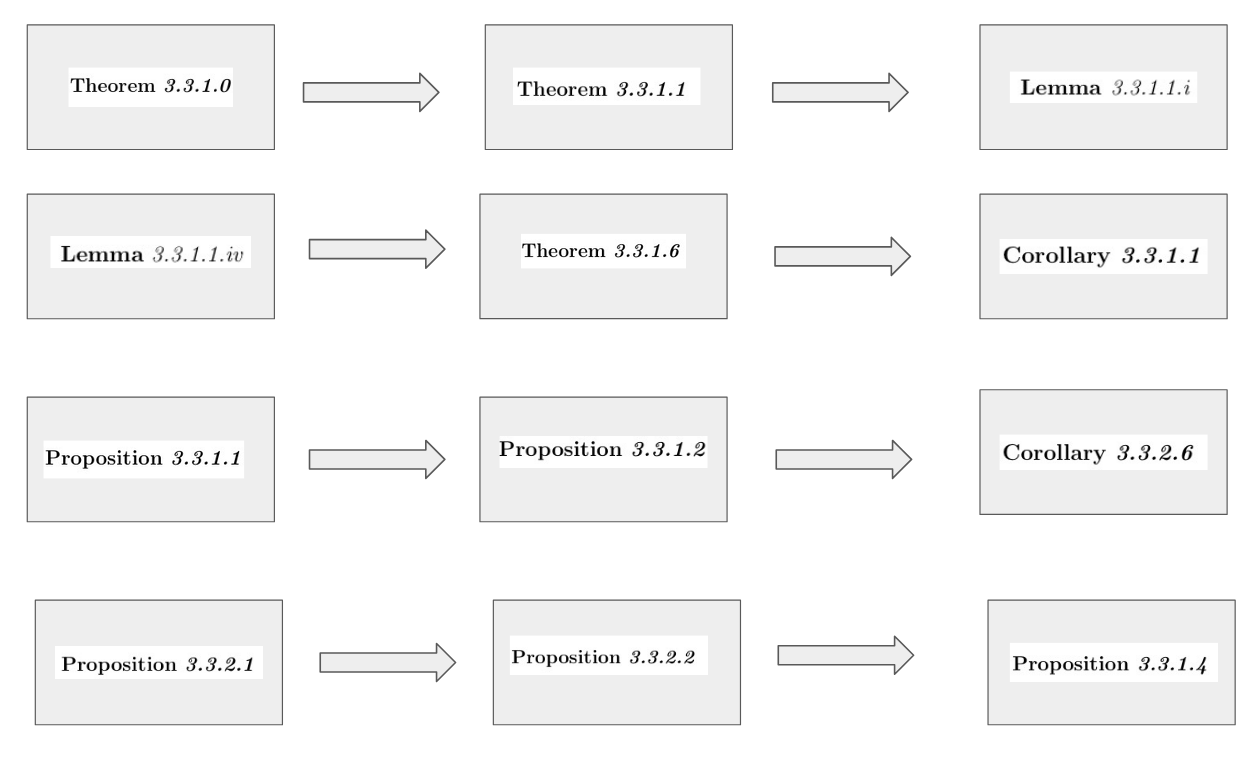}
\end{align*}
\caption{\textit{A flowchart diagram illustrating the sequence of arguments for the Main results stated above. The proofs for the above twelve results constitute several key relations used in the remaining proofs of the main results in the paper underlying near critical, and critical, phenomena associated with the dynamical elliptic percolation model under the bootstrap, and also with Glauber dynamics of the Ising model.}}
\end{figure}

\noindent \boxed{\textbf{Corollary} \text{ } \textit{3.3.2.8} }(\textit{there exists a pair of boosting boundary conditions of Glauber dynamics of the Ising model for quantifying the probability of a suitably defined crossing event occurring}). Recall the form provided for the pair ${\tiny \big( \xi_t , \xi^{\prime}_t \big)}$ of boundary conditions introduced through \textbf{Definition} \textit{42}. To formulate the impact of the boosted boundary conditions for $\mathscr{C} {\tiny \big( \Lambda_r  \big)}$ introduced in \textbf{Definition} \textit{40} with $\Lambda_r \equiv \mathscr{D}$ for two different update rules associated with the bootstrap percolation process, one has that,

{\small

\begin{align*}
    \textbf{P}^{\mathrm{mix}^{\prime}}_{\rho, \mathscr{D}}  {\tiny \big[   \mathscr{C} {\tiny \big( \mathscr{D}  \big)}  \big| \mu^{\prime}     \big]} \asymp     \frac{  {\tiny \frac{1}{\big| V \big| } } \cdot  \mathrm{exp} \bigg[    J \cdot   \sigma^{\prime} {\tiny \big( u \big)} \cdot \underset{v \sim u}{\sum}  \sigma {\tiny \big( v \big)}  \bigg]                   }{ {\tiny \frac{1}{\big| V \big| } } \cdot \bigg\{  \mathrm{exp} \bigg[    J \cdot \underset{v \sim u}{\sum}  \sigma {\tiny \big( v \big)}               \bigg]       +  \mathrm{exp} \bigg[    -    J \cdot \underset{v \sim u}{\sum}  \sigma {\tiny \big( v \big)}                        \bigg]   \bigg\}     }               \propto                       \frac{                        \textbf{P}^{\mathrm{mix}}_{\rho, \mathscr{D}} {\tiny \big[   \mathscr{C} {\tiny \big( \mathscr{D}  \big)}      \big]} }{                    \textbf{P}^{\mathrm{mix}}_{\rho, \mathscr{D}} {\tiny \big[  \mathscr{C} {\tiny \big( \mathscr{D}   \big)}       \big]} + \textbf{P}^{\mathrm{mix}}_{\rho, \mathscr{D}} {\tiny \big[  \mathscr{C} {\tiny \big( \mathscr{D}  \big)}       \big]}  } \end{align*}
  
  \begin{align*} \asymp   \rho \big/ \rho_c \big( t \big)                       , 
\end{align*}

}

\noindent for the boosting pair of boundary conditions ${\tiny \big( \mathrm{mix} , \mathrm{mix}^{\prime} \big)}$, the probability measure $\textbf{P}_{\rho, \mathscr{D}}  {\tiny \big[  \cdot \big] }$ supported over $\mathscr{D}$, the spin $\sigma^{\prime}$ updated after some time $t>0$, the spin $\sigma$ at the time $t>0$, $V$ the vertex set over which $\sigma, \sigma^{\prime}$ have support and coupling constant $J$.

\bigskip

\noindent \boxed{\textbf{Corollary} \text{ } \textit{3.3.2.9} } (\textit{a direct analog of } \boxed{\textbf{Lemma} \text{ } \textit{3.3.1.0} } \textit{holds for Glauber dynamics of the Ising model}). Along the lines of previously identified similarities between the dynamical elliptic percolation model under the bootstrap and Glauber dynamics of the Ising model, an analog of \boxed{\textbf{Lemma} \text{ } \textit{3.3.1.0} } holds.

\bigskip

\noindent \boxed{\textbf{Corollary} \text{ } \textit{3.3.2.10} } (\textit{a direct analog of } \boxed{\textbf{Proposition} \text{ } \textit{3.3.1.3}} \textit{holds for Glauber dynamics of the Ising model}). Along the lines of previously identified similarities between the dynamical elliptic percolation model under the bootstrap and Glauber dynamics of the Ising model, an analog of \boxed{\textbf{Proposition} \text{ } \textit{3.3.1.3}} holds.

\section{Argument of Main Results}

\subsection{Overview}

\noindent Please refer to \textbf{Figure} \textit{15} above for a flow diagram of several of the arguments presented in this section.

\subsection{Theorem \textit{3.3.1.0}, Corollary \textit{3.3.2.0} (the characteristic and correlation lengths, up to constants, are not equivalent)}

\noindent \textit{Proof of Theorem 3.3.1.0, Corollary 3.3.2.0}. Directly adapting the argument presented by Duminil-Copin and Manolescu from [11] (specifically \textbf{Proposition} \textit{2.12} in \textit{2.4}) to demonstrate that a contradiction is reached for both the dynamical elliptic percolation model under the bootstrap and Glauber dynamics of the Ising model alike, as opposed to the argument presented for the planar Random-Cluster model yields the desired result from which we conclude the argument. \boxed{}

\subsection{Theorem \textit{3.3.1.1} (the covariance structures of the dynamical elliptic percolation model under the bootstrap, and of Glauber dynamics of the Ising model)}

\noindent \textit{Proof of Theorem 3.3.1.1}. We demonstrate that each of the five desired items holds
through the following arguments.

\bigskip

\noindent \underline{Item \textbf{(i)}}: \textit{The up to constants estimates for the covariance function of the dynamical elliptic percolation model under the bootstrap are dependent upon the behavior of the homogenized influence across three scales}.

\bigskip

\noindent To establish that the first desired item holds we make use of the following result:

\bigskip

\noindent \textbf{Lemma} \textit{3.3.1.1.i} (\textit{the covariance function with time-dependence of the update rule is related to a lower bound of the homogenized influence term, in addition to an upper bound consisting of a rescale homogenized influence term and the probability of encountering a pivotal point, conditionally upon $\mu^{\prime}$}). Fix some $t>0$. Given the aforementioned choice of scale parameters $\underline{\chi}$ and $\textbf{L}$ one has,

  \[ \left\{\!\begin{array}{ll@{}>{{}}l}
 \mathrm{Cov} \big( \sigma_{\rho,x } {\tiny \big( t \big)}   ,   \mathscr{C} {\tiny \big( \mathscr{D} {\tiny \big( R \big)}  , \lambda \big)}  \big)              \asymp   \mathrm{Inf}_t {\tiny \big[} x ,  \mathscr{C} {\tiny \big( \mathscr{D} {\tiny \big(  \underline{\chi}   \big)}  , \lambda \big) \big|} \mu^{\prime}         {\tiny \big]}     \cdot    \textbf{P}_t {\tiny \big[   \mathscr{P}^{\mathrm{Piv}}       \big| \mu^{\prime} \big]}          \text{ } \textit{for $R \leq \underline{\chi}$}   , \\ \\     \mathrm{Cov} \big( \sigma_{\rho,x } {\tiny \big( t \big)}  ,   \mathscr{C} {\tiny \big( \mathscr{D} {\tiny \big( R \big)}  , \lambda \big)}  \big)   \asymp          \mathrm{Inf}_t \big[ x ,    \mathscr{C} {\tiny \big(}  \mathscr{D} {\tiny \big(} \textbf{L} \big/ \underline{\chi}  {\tiny  \big)}  , \lambda {\tiny \big)}         \big| \mu^{\prime} \big]           \text{ } \textit{for $R \leq\textbf{L}$}       , \\ \\     \mathrm{Cov} \big( \sigma_{\rho,x } {\tiny \big( t \big)}  ,   \mathscr{C} {\tiny \big( \mathscr{D} {\tiny \big( R \big)}  , \lambda \big)}  \big)   \asymp                                                          \mathrm{Inf}_t \big[ x ,     \mathscr{C} {\tiny \big( } \mathscr{D} {\tiny \big(}  \textbf{L}  {\tiny \big)}  , \lambda {\tiny \big)}           \big| \mu^{\prime} \big]  \cdot \mathrm{Inf}_t \big[ x ,     \mathscr{C} {\tiny \big( \mathscr{D} {\tiny \big(  \underline{\chi}   \big)}  , \lambda \big)}           \big| \mu^{\prime} \big]  \\ \\ \times  \mathrm{exp} \big[     -       \frac{R}{\textbf{L} \cdot \underline{\chi}}          \big] \text{ } \textit{for $R >  \textbf{L}$}      , 
\end{array}\right. \]

\noindent corresponding to upper and lower bounds for the bootstrap covariance function between a spin at $t$ and the crossing event $\mathscr{C} {\tiny \big( \mathscr{D} {\tiny \big( R \big)}  , \lambda \big)}$ where,

{\small

\begin{align*}
\mathscr{P}^{\mathrm{Piv}} \equiv  \mathscr{P}^{\mathrm{Piv}}  {\tiny \big( \lambda \big)}   =  \underset{t>0, t \sim \mathrm{Poiss} {\tiny \big( 1 \big) }  }{\underset{x \in V ( \textbf{Z}^2)}{\bigcup}} \big\{ x :\textit{$x$ is $t$-pivotal for $\mathscr{C} {\tiny \big( \mathscr{D} {\tiny \big( R \big)}  , \lambda \big)}$} \big\}      .
\end{align*} 

}

\noindent \textit{Proof of Lemma 3.3.1.1.i}. To perform the following computations we make use of the observation that,

{\small

\begin{align*}
\mathrm{Cov}_{\rho}  \bigg[  \underset{x \in V ( \textbf{Z}^2 )}{\prod} \sigma_{\rho} {\tiny \big( x \big)}  ,         A_{\rho}       \bigg]   \asymp   \mathrm{Cov}_t  \bigg[  \bigg\{ \underset{x \in V ( \textbf{Z}^2 )}{\prod} \sigma_{\rho,x } {\tiny \big( t  \big)} \bigg\} \cdot \textbf{1} \big\{ \lambda \text{ } \textit{flips $x$ at the time $t$} \big\}   ,         A_{\rho}      \bigg]  \end{align*}

\begin{align*}
\equiv   \mathrm{Cov}_t  \bigg[  \bigg\{ \underset{x \in V ( \textbf{Z}^2 )}{\prod} \sigma_{\rho,x } {\tiny \big( t  \big)} \bigg\}   ,         A_{t}    \cdot  \textbf{1} \big\{    \textit{$x$ does not already have a '$+1$' label at any of the} \\ \textit{times $t$ of the update rule $\lambda$}    \big\}   \bigg]  \end{align*}

      \begin{align*} \\  \asymp      \underset{t \in T}{\sum}                 \bigg\{        \big( \textbf{P} \cdot \textbf{P}_{\rho} \big) \bigg[   \underset{x \in V ( \textbf{Z}^2 )}{\prod} \sigma_{\rho,x } {\tiny \big( t  \big)}    \bigg] -  \big( \textbf{P} \cdot \textbf{P}_{\rho} \big) \big[         A_{\rho}     \big]               \bigg\}        \big( \textbf{P} \cdot \textbf{P}_{\rho} \big) \bigg[           A_{\rho}      \bigg|  \underset{x \in V ( \textbf{Z}^2 )}{\prod} \sigma_{\rho,x } {\tiny \big( t   \big)}   \bigg]                 \end{align*}

      \begin{align*}     \asymp      \underset{t \in T}{\sum}                 \bigg\{        \big( \textbf{P} \cdot \textbf{P}_t \big) \bigg[  \bigg\{ \underset{x \in V ( \textbf{Z}^2 )}{\prod} \sigma_{\rho,x } {\tiny \big( t   \big)} \bigg\}  \cdot  \textbf{1} \big\{    \textit{$x$ does not already have a '$+1$' label at any of the} \\ \textit{times $t$ of the update rule $\lambda$}    \bigg] -  \big( \textbf{P} \cdot \textbf{P}_t \big) \big[         A_t     \big]               \bigg\}        \big( \textbf{P} \cdot \textbf{P}_t \big) \bigg[           A_t      \bigg| \bigg\{ \underset{x \in V ( \textbf{Z}^2 )}{\prod} \sigma_{\rho,x } {\tiny \big( t   \big)} \bigg\}  \cdot  \textbf{1} \big\{    \textit{$x$} \\ \textit{does not already have a '$+1$' label at any of the times $t$ of the update rule $\lambda$}         \big\}   \big]                 , 
\end{align*}

\begin{align*}
\asymp    \underset{t \in T}{\sum}                 \bigg\{  \big( \textbf{P} \cdot \textbf{P}_t \big) \bigg[  \bigg\{ \underset{x \in V ( \textbf{Z}^2 )}{\prod} \sigma_{\rho,x } {\tiny \big( t   \big)} \bigg\}  \cdot  \textbf{1} \big\{    \textit{$x$ does not already have a '$+1$' label at any of the} \\ \textit{times $t$ of the update rule $\lambda$}    \bigg]  \cdot    \big( \textbf{P} \cdot \textbf{P}_t \big) \bigg[           A_t      \bigg| \bigg\{ \underset{x \in V ( \textbf{Z}^2 )}{\prod} \sigma_{\rho,x } {\tiny \big( t  \big)} \bigg\}  \cdot  \textbf{1} \big\{    \textit{$x$ does not alrea-} \\ \textit{dy have a '$+1$' label at any of the times $t$ of the update rule $\lambda$}         \big\}   \big]                                \bigg\}          \end{align*}

\begin{align*}
   \asymp      \underset{t \in T}{\sum}                 \bigg\{            \textbf{P}_t  \bigg[  \bigg\{ \underset{x \in V ( \textbf{Z}^2 )}{\prod} \sigma_{\rho,x } {\tiny \big( t  \big)} \bigg\}  \cdot  \textbf{1} \big\{    \textit{$x$ does not already have a '$+1$' label at any of the times} \\ \textit{$t$ of the update rule $\lambda$}    \bigg]   \cdot    \textbf{P}_t \bigg[           A_t      \bigg| \bigg\{ \underset{x \in V ( \textbf{Z}^2 )}{\prod} \sigma_{\rho,x } {\tiny \big( t   \big)} \bigg\}  \cdot  \textbf{1} \big\{    \textit{$x$ does not already have a} \\ \textit{ '$+1$' label at any of the times $t$ of the update rule $\lambda$}         \big\}   \big]            \end{align*}

\begin{align*}                             +          \textbf{P}_0  \bigg[  \bigg\{ \underset{x \in V ( \textbf{Z}^2 )}{\prod} \sigma_{\rho,x } {\tiny \big( 0  \big)} \bigg\}  \cdot  \textbf{1} \big\{    \textit{$x$ does not already have a '$+1$' label at any of the times} \\ \textit{$0$ of the update rule $\lambda$}    \bigg]   \cdot    \textbf{P}_0 \bigg[           A_0      \bigg| \bigg\{ \underset{x \in V ( \textbf{Z}^2 )}{\prod} \sigma_{\rho,x } {\tiny \big( 0    \big)} \bigg\}  \cdot  \textbf{1} \big\{    \textit{$x$ does not already have a} \\ \textit{ '$+1$' label at the time $0$ of the update rule $\lambda$}         \big\}   \big]                           \end{align*}

    \begin{align*}                  -      \textbf{P}_t  \bigg[  \bigg\{ \underset{x \in V ( \textbf{Z}^2 )}{\prod} \sigma_{\rho,x } {\tiny \big( t  \big)} \bigg\}  \cdot  \textbf{1} \big\{    \textit{$x$ does not already have a '$+1$' label at any of the times} \\ \textit{$t$ of the update rule $\lambda$}    \bigg]   \cdot    \textbf{P}_0 \bigg[           A_0      \bigg| \bigg\{ \underset{x \in V ( \textbf{Z}^2 )}{\prod} \sigma_{\rho,x } {\tiny \big( 0   \big)} \bigg\}  \cdot  \textbf{1} \big\{    \textit{$x$ does not already have a} \\ \textit{ '$+1$' label at the time $0$ of the update rule $\lambda$}         \big\}   \big]            
\end{align*}

  \begin{align*}                  -        \textbf{P}_0  \bigg[  \bigg\{ \underset{x \in V ( \textbf{Z}^2 )}{\prod} \sigma_{\rho,x } {\tiny \big( 0  \big)} \bigg\}  \cdot  \textbf{1} \big\{    \textit{$x$ does not already have a '$+1$' label at any of the times} \\ \textit{$0$ of the update rule $\lambda$}    \bigg]   \cdot    \textbf{P}_t \bigg[           A_t      \bigg| \bigg\{ \underset{x \in V ( \textbf{Z}^2 )}{\prod} \sigma_{\rho,x } {\tiny \big( t   \big)} \bigg\}  \cdot  \textbf{1} \big\{    \textit{$x$ does not already have a} \\ \textit{ '$+1$' label at any of the times $t$ of the update rule $\lambda$}         \big\}   \big] 
                     \bigg\}                       
\end{align*}

\begin{align*}
\asymp        \underset{t \in T}{\sum}                 \bigg\{            \textbf{P}_t  \bigg[  \bigg\{ \underset{x \in V ( \textbf{Z}^2 )}{\prod} \sigma_{\rho,x } {\tiny \big( t  \big)} \bigg\}  \cdot  \textbf{1} \big\{    \textit{$x$ does not already have a '$+1$' label at any of the times} \\ \textit{$t$ of the update rule $\lambda$}    \bigg]   \cdot    \textbf{P}_t \bigg[           A_t      \bigg| \bigg\{ \underset{x \in V ( \textbf{Z}^2 )}{\prod} \sigma_{\rho,x } {\tiny \big( t  \big)} \bigg\}  \cdot  \textbf{1} \big\{    \textit{$x$ does not already have a} \\ \textit{ '$+1$' label at any of the times $t$ of the update rule $\lambda$}         \big\}   \big]                                     \bigg\}                                  , \\ \\ \tag{\textit{$*-3.3.1.1$}}
\end{align*}

}

\noindent holds. To make use of an up to constants estimate of the form,

{\small

\begin{align*}
   \mathrm{Cov} \big( \sigma_{\rho,x } {\tiny \big( t \big)}   ,   \mathscr{C} {\tiny \big( \mathscr{D} {\tiny \big( R \big)}  , \lambda \big)}  \big)     \asymp   \underset{t_i \in \mathscr{T}}{\sum}    \mathrm{Cov} \big( \sigma_{\rho,x } {\tiny \big( t_i  \big)}   ,   \mathscr{C} {\tiny \big( \mathscr{D} {\tiny \big( R \big)}  , \lambda \big)}  \big) \asymp  \underset{t_i \in \mathscr{T}}{\sum} \bigg\{          \big( \textbf{P} \cdot  \textbf{P}^+_t \big)  \big[ \sigma_{\rho,x } {\tiny \big( t_i  \big)}   \big] \end{align*}

 \begin{align*} - \big( \textbf{P} \cdot  \textbf{P}^+_t \big)  \big[                \mathscr{C} {\tiny \big( \mathscr{D} {\tiny \big( R \big)}  , \lambda \big)}               \big]  \cdot  \big( \textbf{P} \cdot  \textbf{P}^+_t \big)  \big[ \mathscr{C} {\tiny \big( \mathscr{D} {\tiny \big( R \big)}  , \lambda \big)}  \big| \sigma_{\rho,x } {\tiny \big( t_i  \big)}  \big]  \bigg\}   \end{align*}

 \begin{align*} \equiv      \underset{t_i \in \mathscr{T}}{\sum} \bigg\{           \big( \textbf{P} \cdot  \textbf{P}_t \big)  \big[ \sigma_{\rho,x } {\tiny \big( t_i  \big)}   \big]  - \big( \textbf{P} \cdot  \textbf{P}_t \big)  \big[                \mathscr{C} {\tiny \big( \mathscr{D} {\tiny \big( R \big)}  , \lambda \big)}               \big]   \cdot   \big( \textbf{P} \cdot  \textbf{P}_t \big)  \big[ \mathscr{C} {\tiny \big( \mathscr{D} {\tiny \big( R \big)}  , \lambda \big)}  \big| \sigma_{\rho,x } {\tiny \big( t_i  \big)}  \big]  \bigg\}    \end{align*}

      \begin{align*}        \asymp                                \underset{t_i \in \mathscr{T}}{\sum} \bigg\{          \big( \textbf{P} \cdot  \textbf{P}_t \big)  \big[ \sigma_{\rho,x } {\tiny \big( t_i  \big)}   \big] \bigg\}  -   \underset{t_i \in \mathscr{T}}{\sum}  \bigg\{ \big( \textbf{P} \cdot  \textbf{P}_t \big)  \big[                \mathscr{C} {\tiny \big( \mathscr{D} {\tiny \big( R \big)}  , \lambda \big)}               \big] \cdot   \big( \textbf{P} \cdot  \textbf{P}_t \big)  \big[ \mathscr{C} {\tiny \big( \mathscr{D} {\tiny \big( R \big)}  , \lambda \big)}  \big| \sigma_{\rho,x } {\tiny \big( t_i  \big)}  \big]  \bigg\}      
\end{align*}

\begin{align*}
\asymp                           \underset{t_i \in \mathscr{T}}{\sum} \bigg\{          \big( \textbf{P} \cdot  \textbf{P}_t \big)  \big[ \sigma_{\rho,x } {\tiny \big( t_i  \big)}   \big] \bigg\}  -   \underset{t_i \in \mathscr{T}}{\sum}  \bigg\{ \big( \textbf{P} \cdot  \textbf{P}_t \big)  \big[                \mathscr{C} {\tiny \big( \mathscr{D} {\tiny \big( R \big)}  , \lambda \big)}               \big]    \cdot   \textbf{P}_t  \big[ \mathscr{C} {\tiny \big( \mathscr{D} {\tiny \big( R \big)}  , \lambda \big)}  \big| \sigma_{\rho,x } {\tiny \big( t_i  \big)}  \big]  \bigg\}                                                               
\end{align*}

\begin{align*}
\asymp     \underset{t_i \in \mathscr{T}}{\sum} \bigg\{        \big( \textbf{P} \cdot  \textbf{P}_t \big)  \big[ \sigma_{\rho,x } {\tiny \big( t_i  \big)}   \big] \bigg\}  -   \underset{t_i \in \mathscr{T}}{\sum}  \bigg\{ \big( \textbf{P} \cdot  \textbf{P}_t \big)  \big[                \mathscr{C} {\tiny \big( \mathscr{D} {\tiny \big( R \big)}  , \lambda \big)}               \big]    \cdot \bigg\{   \textbf{P}_t  \big[ \mathscr{C} {\tiny \big( \mathscr{D} {\tiny \big( R \big)}  , \lambda \big)}  \big| \sigma_{\rho,x } {\tiny \big( t_i  \big)}  \big]  \bigg\}     \end{align*}

    \begin{align*} -   \textbf{P}_t  \big[    \mathscr{C} {\tiny \big( \mathscr{D} {\tiny \big( R \big)}  , \lambda \big)}  \big| \sigma_{\rho,x } {\tiny \big( t  \big)}        \big]       \bigg\}  \bigg\}                                                               
\end{align*} 

\begin{align*}
\asymp     \underset{t_i \in \mathscr{T}}{\sum} \bigg\{        \big( \textbf{P} \cdot  \textbf{P}_t \big)  \big[ \sigma_{\rho,x } {\tiny \big( t_i  \big)}   \big]  -   \big( \textbf{P} \cdot  \textbf{P}_t \big)  \big[                \mathscr{C} {\tiny \big( \mathscr{D} {\tiny \big( R \big)}  , \lambda \big)}               \big]    \cdot    \textbf{P}_t  \big[ \mathscr{C} {\tiny \big( \mathscr{D} {\tiny \big( R \big)}  , \lambda \big)}  \big| \sigma_{\rho,x } {\tiny \big( t_i  \big)}  \big]       \end{align*}

    \begin{align*} -   \textbf{P}_t  \big[    \mathscr{C} {\tiny \big( \mathscr{D} {\tiny \big( R \big)}  , \lambda \big)}  \big| \sigma_{\rho,x } {\tiny \big( t  \big)}        \big]     \cdot \big( \textbf{P} \cdot  \textbf{P}_t \big)  \big[                \mathscr{C} {\tiny \big( \mathscr{D} {\tiny \big( R \big)}  , \lambda \big)}               \big]   \bigg\}  ,              \end{align*}

}

\noindent depending upon whether $R \leq \underline{\chi}$, $R \leq \textbf{L}$ and $R > \textbf{L}$ from the ordinary and conditionally defined probabilities, 

{\small

\begin{align*}
   \bigg\{  \big( \textbf{P} \cdot  \textbf{P}_t \big)  \big[ \sigma_{\rho,x } {\tiny \big( t_i  \big)}   \big]  ,  \big( \textbf{P} \cdot  \textbf{P}_t \big)  \big[                \mathscr{C} {\tiny \big( \mathscr{D} {\tiny \big( R \big)}  , \lambda \big)}               \big]  \equiv                     ,                \textbf{P}_t  \big[ \mathscr{C} {\tiny \big( \mathscr{D} {\tiny \big( R \big)}  , \lambda \big)}  \big| \sigma_{\rho,x } {\tiny \big( t_i  \big)}  \big]          ,  \textbf{P}_t  \big[    \mathscr{C} {\tiny \big( \mathscr{D} {\tiny \big( R \big)}  , \lambda \big)}  \big| \sigma_{\rho,x } {\tiny \big( t  \big)}        \big]  \bigg\}  ,  
\end{align*}

\noindent by direct computation, each of the three conditions provided in the statement of the result above follows by writing, 

\begin{align*}
 \mathrm{Cov} \big( \sigma_{\rho,x } {\tiny \big( t \big)}   ,   \mathscr{C} {\tiny \big( \mathscr{D} {\tiny \big( R \big)}  , \lambda \big)}  \big)          \big/ \big\{  \mathrm{Inf}_t {\tiny \big[} x ,  \mathscr{C} {\tiny \big( \mathscr{D} {\tiny \big(  \underline{\chi}   \big)}  , \lambda \big) \big|} \mu^{\prime}         {\tiny \big]}      \cdot    \textbf{P}_t {\tiny \big[   \mathscr{P}^{\mathrm{Piv}}       \big| \mu^{\prime} \big]}   \big\}       \end{align*}

  \begin{align*} \asymp                \big\{   \textbf{P}_t \big[     \mathscr{C} {\tiny \big( \mathscr{D} {\tiny \big( R \big)}  , \lambda \big)}       \big| \sigma_{\rho,x } {\tiny \big( t \big)}    \big]   \cdot \big\{    \textbf{P}_t \big[      \mathscr{C} {\tiny \big( \mathscr{D} {\tiny \big( R \big)}  , \lambda \big)}     \big]  -  \textbf{P}_t \big[ \sigma_{\rho,x } {\tiny \big( t \big)} \big]      \big\}       \big\}   \big/ \big\{  \mathrm{Inf}_t {\tiny \big[} x ,  \mathscr{C} {\tiny \big( \mathscr{D} {\tiny \big(  \underline{\chi}   \big)}  , \lambda \big) \big|} \mu^{\prime}         {\tiny \big]}      \cdot    \textbf{P}_t {\tiny \big[   \mathscr{P}^{\mathrm{Piv}}       \big| \mu^{\prime} \big]}   \big\}                
\end{align*}

  \begin{align*} \asymp    \big\{ \textbf{P}_t \big[     \mathscr{C} {\tiny \big( \mathscr{D} {\tiny \big( R \big)}  , \lambda \big)}       \big| \sigma_{\rho,x } {\tiny \big( t \big)}    \big]  \cdot         \textbf{P}_t \big[     \mathscr{C} {\tiny \big( \mathscr{D} {\tiny \big( R \big)}  , \lambda \big)}       \big]          \big\}            \big/ \big\{  \mathrm{Inf}_t {\tiny \big[} x ,  \mathscr{C} {\tiny \big( \mathscr{D} {\tiny \big(  \underline{\chi}   \big)}  , \lambda \big) \big|} \mu^{\prime}         {\tiny \big]}      \cdot    \textbf{P}_t {\tiny \big[   \mathscr{P}^{\mathrm{Piv}}       \big| \mu^{\prime} \big]}   \big\}                
\end{align*} 

 \begin{align*}   -   \big\{ \textbf{P}_t \big[     \mathscr{C} {\tiny \big( \mathscr{D} {\tiny \big( R \big)}  , \lambda \big)}       \big| \sigma_{\rho,x } {\tiny \big( t \big)}    \big]  \cdot                  \big\{ \textbf{P}_t \big[     \sigma_{\rho,x } {\tiny \big( t \big)}    \big]           \big\}           \big/ \big\{  \mathrm{Inf}_t {\tiny \big[} x ,  \mathscr{C} {\tiny \big( \mathscr{D} {\tiny \big(  \underline{\chi}   \big)}  , \lambda \big) \big|} \mu^{\prime}         {\tiny \big]}      \cdot    \textbf{P}_t {\tiny \big[   \mathscr{P}^{\mathrm{Piv}}       \big| \mu^{\prime} \big]}   \big\}                
\end{align*}

\begin{align*}
 \overset{(\textbf{Definition} \text{ } )}{\equiv} \big\{ \textbf{P}_t \big[     \mathscr{C} {\tiny \big( \mathscr{D} {\tiny \big( R \big)}  , \lambda \big)}       \big| \sigma_{\rho,x } {\tiny \big( t \big)}    \big]  \cdot         \textbf{P}_t \big[     \mathscr{C} {\tiny \big( \mathscr{D} {\tiny \big( R \big)}  , \lambda \big)}       \big]          \big\}            \bigg/ \bigg\{  \mathrm{Inf}_t {\tiny \big[} x ,  \mathscr{C} {\tiny \big( \mathscr{D} {\tiny \big(  \underline{\chi}   \big)}  , \lambda \big) \big|} \mu^{\prime}         {\tiny \big]}      \cdot   
 \frac{\mathrm{d}  \textbf{P} \big[  {\tiny \sigma_{\rho, \tau} \in \mathscr{P}^{\mathrm{Piv}}    \big| \mu^{\prime} }  \big]    }{\mathrm{d}   \rho      }   \bigg\}                
\end{align*} 

 \begin{align*}   -   \big\{ \textbf{P}_t \big[     \mathscr{C} {\tiny \big( \mathscr{D} {\tiny \big( R \big)}  , \lambda \big)}       \big| \sigma_{\rho,x } {\tiny \big( t \big)}    \big]  \cdot                  \big\{ \textbf{P}_t \big[     \sigma_{\rho,x } {\tiny \big( t \big)}    \big]           \big\}           \bigg/ \bigg\{  \mathrm{Inf}_t {\tiny \big[} x ,  \mathscr{C} {\tiny \big( \mathscr{D} {\tiny \big(  \underline{\chi}   \big)}  , \lambda \big) \big|} \mu^{\prime}         {\tiny \big]}   \cdot   
 \frac{\mathrm{d}  \textbf{P} \big[  {\tiny \sigma_{\rho, \tau} \in \mathscr{P}^{\mathrm{Piv}}    \big| \mu^{\prime} }  \big]    }{\mathrm{d}   \rho      }    \bigg\}                
\end{align*}

\begin{align*}
\underset{\big( 
\textbf{Lemma} \text{ } \textit{5.1}, [1]
 \big)}{\overset{\big(\textit{Modified OSSS inequality}, \text{ } \textbf{Definition} \text{ } \textit{31}, \text{ } \textit{33} \big)}{\asymp}}   \big\{ \textbf{P}_t \big[     \mathscr{C} {\tiny \big( \mathscr{D} {\tiny \big( R \big)}  , \lambda \big)}       \big| \sigma_{\rho,x } {\tiny \big( t \big)}    \big]  \cdot         \textbf{P}_t \big[     \mathscr{C} {\tiny \big( \mathscr{D} {\tiny \big( R \big)}  , \lambda \big)}       \big]          \big\}      \end{align*}

      \begin{align*}                                                         \bigg/ \bigg\{  \mathrm{Inf}_t {\tiny \big[} x ,  \mathscr{C} {\tiny \big( \mathscr{D} {\tiny \big(  \underline{\chi}   \big)}  , \lambda \big) \big|} \mu^{\prime}         {\tiny \big]}      \cdot           
  \underset{x \in \textbf{Z}^2}{\sum} \mathrm{Inf}^{\mathrm{Init}}_{\rho} {\tiny \big[}  {\tiny x , A \big| \mu^{\prime} } {\tiny \big]  }                                                 
  \bigg\}    -   \big\{ \textbf{P}_t \big[     \mathscr{C} {\tiny \big( \mathscr{D} {\tiny \big( R \big)}  , \lambda \big)}       \big| \sigma_{\rho,x } {\tiny \big( t \big)}    \big]  \cdot                  \big\{ \textbf{P}_t \big[     \sigma_{\rho,x } {\tiny \big( t \big)}    \big]           \big\}                        
\end{align*} 

 \begin{align*}                                                               \bigg/ \bigg\{  \mathrm{Inf}_t {\tiny \big[} x ,  \mathscr{C} {\tiny \big( \mathscr{D} {\tiny \big(  \underline{\chi}   \big)}  , \lambda \big) \big|} \mu^{\prime}         {\tiny \big]}   \cdot             
  \underset{x \in \textbf{Z}^2}{\sum} \mathrm{Inf}^{\mathrm{Init}}_{\rho} {\tiny \big[}  {\tiny x , A \big| \mu^{\prime} } {\tiny \big]  }                                                               
  \bigg\}                      \end{align*} 

\begin{align*}
\underset{A_t \equiv   \mathscr{C} {\tiny \big( \mathscr{D} {\tiny \big(    \underline{\chi}   \big)}  , \lambda \big)} }{\overset{\big( \textit{$*-3.3.1.1$} \big) }{\asymp}}       \underset{t \in T}{\sum}                 \bigg\{            \textbf{P}_t  \bigg[  \bigg\{ \underset{x \in V ( \textbf{Z}^2 )}{\prod} \sigma_{\rho,x } {\tiny \big( t  \big)} \bigg\}  \cdot  \textbf{1} \big\{    \textit{$x$ does not already have a '$+1$' label at any of the times} \\ \textit{$t$ of the update rule $\lambda$}    \bigg]   \cdot    \textbf{P}_t \bigg[     \mathscr{C} {\tiny \big( \mathscr{D} {\tiny \big(    \underline{\chi}   \big)}  , \lambda \big)}            \bigg| \bigg\{ \underset{x \in V ( \textbf{Z}^2 )}{\prod} \sigma_{\rho,x } {\tiny \big( t  \big)} \bigg\}  \cdot  \textbf{1} \big\{    \textit{$x$ does not already have a} \\ \textit{ '$+1$' label at any of the times $t$ of the update rule $\lambda$}         \big\}   \big]                                     \bigg\}     ,        
\end{align*}

  \begin{align*} \asymp              \textbf{P}_t \bigg[ \textit{times $t$:}  \# \big\{ t : t \in \mathrm{supp} \text{ } \lambda \big\} < + \infty , \big\{  \mathscr{C} {\tiny \big( \mathscr{D} {\tiny \big(    \underline{\chi}   \big)}  , \lambda \big)}    \text{ } \textit{occurs for each $t$}       \big\} \bigg]                                                         
\end{align*}

\begin{align*}
       \overset{(\textbf{Lemma} \text{ } \textit{3.1}, \text{ } [1])}{\asymp} \mathrm{exp} \bigg( - C_1 \cdot \underset{x \in V ( \textbf{Z}^2)}{\sum} l_1  \big(x  , \omega \cdot  \textbf{1} \big\{ \omega \in   \mathscr{C} \big(  \mathscr{D} {\tiny \big(}   \underline{\chi} {\tiny \big) } , \lambda   \big)         \big\}   \big) \bigg)         ,
\end{align*}

 } 

\noindent corresponding to $R \leq \textbf{L}$  

{\small

\begin{align*}
    \mathrm{Cov} \big( \sigma_{\rho,x } {\tiny \big( t \big)}   ,   \mathscr{C} {\tiny \big( \mathscr{D} {\tiny \big( R \big)}  , \lambda \big)}  \big)      \big/    \mathrm{Inf}_t {\tiny \big[} x ,  \mathscr{C} {\tiny \big(}  \mathscr{D} {\tiny \big( } \textbf{L} \big/  \underline{\chi}  {\tiny  \big)}  , \lambda {\tiny \big) \big|} \mu^{\prime}         {\tiny \big]}                             \asymp     \mathrm{Cov} \big( \sigma_{\rho,x } {\tiny \big( t \big)}   ,   \mathscr{C} {\tiny \big( \mathscr{D} {\tiny \big( R \big)}  , \lambda \big)}  \big)      \big/      \textbf{P}_t{\tiny \big[} x ,  \mathscr{C} {\tiny \big(}  \mathscr{D} {\tiny \big( } \textbf{L} \big/  \underline{\chi}  {\tiny  \big)}  , \lambda {\tiny \big) \big|} \mu^{\prime}         {\tiny \big]} \end{align*}

    \begin{align*} \asymp                \big\{   \textbf{P}_t \big[     \mathscr{C} {\tiny \big( \mathscr{D} {\tiny \big( R \big)}  , \lambda \big)}       \big| \sigma_{\rho,x } {\tiny \big( t \big)}    \big]   \cdot \big\{    \textbf{P}_t \big[      \mathscr{C} {\tiny \big( \mathscr{D} {\tiny \big( R \big)}  , \lambda \big)}     \big]  -  \textbf{P}_t \big[ \sigma_{\rho,x } {\tiny \big( t \big)} \big]      \big\}       \big\}   \big/   \textbf{P}_t{\tiny \big[} x ,  \mathscr{C} {\tiny \big(}  \mathscr{D} {\tiny \big( } \textbf{L} \big/  \underline{\chi}  {\tiny  \big)}  , \lambda {\tiny \big) \big|} \mu^{\prime}         {\tiny \big]}
\end{align*}

\begin{align*}
\asymp     \big\{   \textbf{P}_t \big[     \mathscr{C} {\tiny \big( \mathscr{D} {\tiny \big( R \big)}  , \lambda \big)}       \big| \sigma_{\rho,x } {\tiny \big( t \big)}    \big]   \cdot     \textbf{P}_t \big[      \mathscr{C} {\tiny \big( \mathscr{D} {\tiny \big( R \big)}  , \lambda \big)}     \big]     \textbf{P}_t \big[      \mathscr{C} {\tiny \big( \mathscr{D} {\tiny \big( R \big)}  , \lambda \big)}     \big]                        \big\}                                              \big/   \textbf{P}_t{\tiny \big[} x ,  \mathscr{C} {\tiny \big(}  \mathscr{D} {\tiny \big( } \textbf{L} \big/  \underline{\chi}  {\tiny  \big)}  , \lambda {\tiny \big) \big|} \mu^{\prime}         {\tiny \big]}      \end{align*}

                  \begin{align*}  - \big\{   \textbf{P}_t \big[     \mathscr{C} {\tiny \big( \mathscr{D} {\tiny \big( R \big)}  , \lambda \big)}       \big| \sigma_{\rho,x } {\tiny \big( t \big)}    \big]   \cdot    \textbf{P}_t \big[ \sigma_{\rho,x } {\tiny \big( t \big)} \big]                                        \big\}            \big/   \textbf{P}_t{\tiny \big[} x ,  \mathscr{C} {\tiny \big(}  \mathscr{D} {\tiny \big( } \textbf{L} \big/  \underline{\chi}  {\tiny  \big)}  , \lambda {\tiny \big) \big|} \mu^{\prime}         {\tiny \big]}                                                    
\end{align*}

\begin{align*}
\underset{A_t \equiv   \mathscr{C} {\tiny \big( \mathscr{D} {\tiny \big( \textbf{L} \big/  \underline{\chi}   \big)}  , \lambda \big)} }{\overset{\big( \textit{$*-3.3.1.1$} \big) }{\asymp}}          \underset{t \in T}{\sum}                 \bigg\{            \textbf{P}_t  \bigg[  \bigg\{ \underset{x \in V ( \textbf{Z}^2 )}{\prod} \sigma_{\rho,x } {\tiny \big( t  \big)} \bigg\}  \cdot  \textbf{1} \big\{    \textit{$x$ does not already have a '$+1$' label at any of the times} \\ \textit{$t$ of the update rule $\lambda$}    \bigg]   \cdot    \textbf{P}_t \bigg[     \mathscr{C} { \big( \mathscr{D} {\tiny \big(}     \textbf{L} {\tiny \big/  \underline{\chi}    \big)}  , \lambda \big)}            \bigg| \bigg\{ \underset{x \in V ( \textbf{Z}^2 )}{\prod} \sigma_{\rho,x } {\tiny \big( t  \big)} \bigg\}  \cdot  \textbf{1} \big\{    \textit{$x$ does not already have a} \\ \textit{ '$+1$' label at any of the times $t$ of the update rule $\lambda$}         \big\}   \big]                                     \bigg\}                                                                                                                                                    ,        
\end{align*}

  \begin{align*} \asymp              \textbf{P}_t \bigg[ \textit{times $t$:}  \# \big\{ t : t \in \mathrm{supp} \text{ } \lambda \big\} < + \infty , \big\{  \mathscr{C} {\tiny \big(}  \mathscr{D} {\tiny \big(}    \textbf{L} \big/ \underline{\chi}   {\tiny \big)}  , \lambda {\tiny \big)}   \text{ } \textit{occurs for each $t$}       \big\} \bigg]        \end{align*}

\begin{align*}
       \overset{(\textbf{Lemma} \text{ } \textit{3.1}, \text{ } [1])}{\asymp} \mathrm{exp} \bigg( - C_2 \cdot \underset{x \in V ( \textbf{Z}^2)}{\sum} l_1  \big(x  , \omega \cdot  \textbf{1} \big\{ \omega \in   \mathscr{C} \big(  \mathscr{D} {\tiny \big(}     \textbf{L} \big/ \underline{\chi} {\tiny \big) } , \lambda    \big)         \big\}   \big) \bigg)         ,
\end{align*}  

} 

\noindent corresponding to $R \leq \underline{\chi}$ and, 

{\small 

\begin{align*}
 \mathrm{Cov} \big( \sigma_{\rho,x } {\tiny \big( t \big)}   ,   \mathscr{C} {\tiny \big( \mathscr{D} {\tiny \big( R \big)}  , \lambda \big)}  \big)         \bigg/    \bigg\{     \mathrm{Inf}_t {\tiny \big[}  x ,     \mathscr{C} {\tiny \big( } \mathscr{D} {\tiny \big(}  \textbf{L}  {\tiny \big)}  , \lambda {\tiny \big)}           \big| \mu^{\prime} {\tiny \big]}   \cdot \mathrm{Inf}_t {\tiny \big[  } x ,     \mathscr{C} {\tiny \big( \mathscr{D} {\tiny \big(  \underline{\chi}   \big)}  , \lambda \big)}           \big| \mu^{\prime} {\tiny \big] }   \cdot   \mathrm{exp} \bigg[     -       \frac{R}{\textbf{L} \cdot \underline{\chi}}          \bigg]   \bigg\} \end{align*}

 \begin{align*}   \asymp      \mathrm{Cov} \big( \sigma_{\rho,x } {\tiny \big( t \big)}   ,   \mathscr{C} {\tiny \big( \mathscr{D} {\tiny \big( R \big)}  , \lambda \big)}  \big)         \bigg/    \bigg\{    \textbf{P}_t  {\tiny \big[ }  x ,     \mathscr{C} {\tiny \big( } \mathscr{D} {\tiny \big(}  \textbf{L}  {\tiny \big)}  , \lambda {\tiny \big)}           \big| \mu^{\prime} {\tiny \big] }   \cdot \textbf{P}_t {\tiny \big[ }  x ,     \mathscr{C} {\tiny \big( \mathscr{D} {\tiny \big(  \underline{\chi}   \big)}  , \lambda \big)}           \big| \mu^{\prime} {\tiny \big] }   \cdot   \mathrm{exp} \bigg[     -       \frac{R}{\textbf{L} \cdot \underline{\chi}}          \bigg]   \bigg\} \end{align*}

 \begin{align*} \asymp                  \mathrm{Cov} \big( \sigma_{\rho,x } {\tiny \big( t \big)}   ,   \mathscr{C} {\tiny \big( \mathscr{D} {\tiny \big( R \big)}  , \lambda \big)}  \big)         \bigg/    \bigg\{ \mathrm{sup} \big\{    \textbf{P}_t  {\tiny \big[ }  x ,     \mathscr{C} {\tiny \big( } \mathscr{D} {\tiny \big(}  \textbf{L}  {\tiny \big)}  , \lambda {\tiny \big)}           \big| \mu^{\prime} {\tiny \big] } ,  \textbf{P}_t {\tiny \big[ }  x ,     \mathscr{C} {\tiny \big( \mathscr{D} {\tiny \big(  \underline{\chi}   \big)}  , \lambda \big)}           \big| \mu^{\prime} {\tiny \big] }  \big\}  \cdot   \mathrm{exp} \bigg[     -       \frac{R}{\textbf{L} \cdot \underline{\chi}}          \bigg]   \bigg\}         
\end{align*}

    \begin{align*} \asymp               \mathrm{Cov} \big( \sigma_{\rho,x } {\tiny \big( t \big)}   ,   \mathscr{C} {\tiny \big( \mathscr{D} {\tiny \big( R \big)}  , \lambda \big)}  \big)         \bigg/    \bigg\{ \mathrm{sup} \big\{    \textbf{P}_t  {\tiny \big[ }  x ,     \mathscr{C} {\tiny \big( } \mathscr{D} {\tiny \big(}  \textbf{L}  {\tiny \big)}  , \lambda {\tiny \big)}           \big| \mu^{\prime} {\tiny \big] } ,  \textbf{P}_t {\tiny \big[ }  x ,     \mathscr{C} {\tiny \big( \mathscr{D} {\tiny \big(  \underline{\chi}   \big)}  , \lambda \big)}           \big| \mu^{\prime} {\tiny \big] }  \big\}  \bigg\}        
\end{align*}

\begin{align*}
\asymp     \big\{   \textbf{P}_t \big[     \mathscr{C} {\tiny \big( \mathscr{D} {\tiny \big( R \big)}  , \lambda \big)}       \big| \sigma_{\rho,x } {\tiny \big( t \big)}    \big]   \cdot \big\{    \textbf{P}_t \big[      \mathscr{C} {\tiny \big( \mathscr{D} {\tiny \big( R \big)}  , \lambda \big)}     \big]  -  \textbf{P}_t \big[ \sigma_{\rho,x } {\tiny \big( t \big)} \big]      \big\}       \big\}  \bigg/    \bigg\{ \mathrm{sup} \big\{    \textbf{P}_t  {\tiny \big[ }  x ,     \mathscr{C} {\tiny \big( } \mathscr{D} {\tiny \big(}  \textbf{L}  {\tiny \big)}  , \lambda {\tiny \big)}           \big| \mu^{\prime} {\tiny \big] } , \end{align*}

 \begin{align*} \textbf{P}_t {\tiny \big[ }  x ,     \mathscr{C} {\tiny \big( \mathscr{D} {\tiny \big(  \underline{\chi}   \big)}  , \lambda \big)}           \big| \mu^{\prime} {\tiny \big] }  \big\}  \bigg\}                                                               
\end{align*}

\begin{align*}
\asymp       \mathrm{Cov} \big( \sigma_{\rho,x } {\tiny \big( t \big)}   ,   \mathscr{C} {\tiny \big( \mathscr{D} {\tiny \big( R \big)}  , \lambda \big)}  \big)         \big/   \textbf{P}_t {\tiny \big[ }  x ,     \mathscr{C} {\tiny \big( \mathscr{D} {\tiny \big(  \underline{\chi}   \big)}  , \lambda \big)}           \big| \mu^{\prime} {\tiny \big] }   +   \mathrm{Cov} \big( \sigma_{\rho,x } {\tiny \big( t \big)}   ,   \mathscr{C} {\tiny \big( \mathscr{D} {\tiny \big( R \big)}  , \lambda \big)}  \big)         \big/      \textbf{P}_t {\tiny \big[ }  x ,     \mathscr{C} {\tiny \big( \mathscr{D} {\tiny \big(  \underline{\chi}   \big)}  , \lambda \big)}           \big| \mu^{\prime} {\tiny \big] }        
\end{align*}

\begin{align*}
\underset{A_t \equiv   \mathscr{C} {\tiny \big( \mathscr{D} {\tiny \big( \textbf{L} \cdot  \underline{\chi}   \big)}  , \lambda \big)} }{\overset{\big( \textit{$*-3.3.1.1$} \big) }{\asymp}}                                   \underset{t \in T}{\sum}                 \bigg\{            \textbf{P}_t  \bigg[  \bigg\{ \underset{x \in V ( \textbf{Z}^2 )}{\prod} \sigma_{\rho,x } {\tiny \big( t  \big)} \bigg\}  \cdot  \textbf{1} \big\{    \textit{$x$ does not already have a '$+1$' label at any of the times} \\ \textit{$t$ of the update rule $\lambda$}    \bigg]   \cdot    \textbf{P}_t \bigg[     \mathscr{C} { \big( \mathscr{D} {\tiny \big(}    \underline{\chi} {\tiny     \big)}  , \lambda \big)}            \bigg| \bigg\{ \underset{x \in V ( \textbf{Z}^2 )}{\prod} \sigma_{\rho,x } {\tiny \big( t  \big)} \bigg\}  \cdot  \textbf{1} \big\{    \textit{$x$ does not already have a} \\ \textit{ '$+1$' label at any of the times $t$ of the update rule $\lambda$}         \big\}   \big]                                     \bigg\}                                                                                                                                                                    
\end{align*}

  \begin{align*} \asymp              \textbf{P}_t \bigg[ \textit{times $t$:}  \# \big\{ t : t \in \mathrm{supp} \text{ } \lambda \big\} < + \infty , \big\{  \mathscr{C} {\tiny \big(}  \mathscr{D} {\tiny \big(}     \textbf{L} \cdot \underline{\chi}   {\tiny \big)}  , {\tiny \lambda \big)}    \text{ } \textit{occurs for each $t$}       \big\} \bigg]                                                         
\end{align*}

\begin{align*}
       \overset{(\textbf{Lemma} \text{ } \textit{3.1}, \text{ } [1])}{\asymp} \mathrm{exp} \bigg( - C_3 \cdot \underset{x \in V ( \textbf{Z}^2)}{\sum} l_1  \big(x  , \omega \cdot  \textbf{1} \big\{ \omega \in   \mathscr{C} \big(  \mathscr{D} {\tiny \big(}     \textbf{L} \cdot \underline{\chi}   {\tiny \big)} , \lambda   \big)       \big\}   \big) \bigg)         ,
\end{align*}

} 

\noindent \noindent corresponding to $R >  \textbf{L}$ for $C_1, C_2, C_3$ taken sufficiently small. Altogether, given the covariances,

{\small 

\begin{align*}
      \mathrm{Cov} \big( \sigma_{\rho,x } {\tiny \big( t \big)}   ,   \mathscr{C} {\tiny \big( \mathscr{D} {\tiny \big( \underline{\chi}  \big)}  , \lambda \big)}  \big)    , 
\end{align*}

\begin{align*}
      \mathrm{Cov} \big( \sigma_{\rho,x } {\tiny \big( t \big)}   ,   \mathscr{C} {\tiny \big(} \mathscr{D} {\tiny \big(} \textbf{L} \big/ \underline{\chi} {\tiny \big)}  , \lambda {\tiny \big)}  \big)    , 
\end{align*}

\begin{align*}
      \mathrm{Cov} \big( \sigma_{\rho,x } {\tiny \big( t \big)}   ,   \mathscr{C} {\tiny \big(} \mathscr{D} {\tiny \big(} \textbf{L} \cdot \underline{\chi} {\tiny \big)}  , \lambda {\tiny \big)}  \big)    , 
\end{align*}

}

\noindent one has that,

{\small 
\begin{align*}
   \mathrm{exp} \bigg( - C_1 \cdot \underset{x \in V ( \textbf{Z}^2)}{\sum} l_1  \big(x  , \omega \cdot  \textbf{1} \big\{ \omega \in   \mathscr{C} \big(  \mathscr{D} {\tiny \big(}   \underline{\chi} {\tiny \big) } , \lambda   \big)         \big\}   \big) \bigg)      \cdot     \mathrm{exp} \bigg( - C_2 \cdot \underset{x \in V ( \textbf{Z}^2)}{\sum} l_1  \big(x  , \omega \cdot  \textbf{1} \big\{ \omega \in   \mathscr{C} \big(  \mathscr{D} {\tiny \big(}     \textbf{L} \big/ \underline{\chi} {\tiny \big) } , \lambda    \big)         \big\}   \big) \bigg)   \end{align*}

   \begin{align*} \times        \mathrm{exp} \bigg( - C_3 \cdot \underset{x \in V ( \textbf{Z}^2)}{\sum} l_1  \big(x  , \omega \cdot  \textbf{1} \big\{ \omega \in   \mathscr{C} \big(  \mathscr{D} {\tiny \big(}     \textbf{L} \cdot \underline{\chi}   {\tiny \big)} , \lambda   \big)       \big\}   \big) \bigg)            \end{align*}

      \begin{align*} \\  \asymp   \mathrm{exp} \bigg(   - \mathrm{inf} {\tiny \big\{ C_1  ,  C_2 , C_3  \big\} }^3   \cdot   \bigg\{      l_1  \big(x  , \omega \cdot \textbf{1} \big\{ \omega \in   \mathscr{C} \big(  \mathscr{D} {\tiny \big(}   \underline{\chi} {\tiny \big) } , \lambda   \big)         \big\}   \big)   +   l_1  \big(x  , \omega \cdot  \textbf{1} \big\{ \omega \in   \mathscr{C} \big(  \mathscr{D} {\tiny \big(}     \textbf{L} \big/ \underline{\chi} {\tiny \big) } , \lambda    \big)         \big\}   \big)    \end{align*}

  \begin{align*} +      l_1  \big(x  , \omega \cdot  \textbf{1} \big\{ \omega \in   \mathscr{C} \big(  \mathscr{D} {\tiny \big(}     \textbf{L} \cdot \underline{\chi}   {\tiny \big)} , \lambda   \big)       \big\}   \big)  \bigg\}                \bigg)        
\end{align*} 

\begin{align*}
\\ \asymp      \mathrm{exp} \bigg(   - \mathrm{inf} {\tiny \big\{ C_1  ,  C_2 , C_3  \big\} }^3   \cdot   \bigg\{      l_1  \bigg(x  , \omega_{\underline{\chi}} \cdot \textbf{1} \big\{ \omega_{\underline{\chi}} \in   \mathscr{C} \big(  \mathscr{D} {\tiny \big(}   \underline{\chi} {\tiny \big) } , \lambda  \big)  \big\}      \times  \omega_{\textbf{L} / \underline{\chi}} \cdot  \textbf{1} \big\{ \omega \in   \mathscr{C} \big(  \mathscr{D} {\tiny \big(}     \textbf{L} \big/ \underline{\chi} {\tiny \big) } , \lambda    \big)         \big\}   \big)  \end{align*}

  \begin{align*}  \times \omega_{\textbf{L} \cdot \underline{\chi}} \cdot  \textbf{1} \big\{ \omega \in   \mathscr{C} \big(  \mathscr{D} {\tiny \big(}     \textbf{L} \cdot \underline{\chi}   {\tiny \big)} , \lambda   \big)       \big\}   \big)  \bigg\}                \bigg)         
\asymp        \mathrm{exp} \bigg( - \mathcal{C} \cdot    \mathrm{inf} \bigg\{     \omega_{\underline{\chi}} \cdot \textbf{1} \big\{ \omega_{\underline{\chi}} \in   \mathscr{C} \big(  \mathscr{D} {\tiny \big(}   \underline{\chi} {\tiny \big) } , \lambda  \big)  \big\}  ,   \omega_{\textbf{L} / \underline{\chi}} \end{align*}

  \begin{align*}   \times  \textbf{1} \big\{ \omega \in   \mathscr{C} \big(  \mathscr{D} {\tiny \big(}     \textbf{L} \big/ \underline{\chi} {\tiny \big) } , \lambda    \big)         \big\}   \big) ,  \omega_{\textbf{L} \cdot \underline{\chi}} \cdot  \textbf{1} \big\{ \omega \in   \mathscr{C} \big(  \mathscr{D} {\tiny \big(}     \textbf{L} \cdot \underline{\chi}   {\tiny \big)} , \lambda   \big)       \big\}   \big)         \bigg\}^3            \bigg) , 
\end{align*}

}

\noindent where $l^1$ denotes the standard absolute value norm, $l^1 {\tiny \big( \cdot , \cdot^{\prime} \big)}  \equiv \big| \cdot - \cdot^{\prime} \big|$, for which the desired up to constants expoonential bound holds with $\mathcal{C} \equiv \mathrm{inf} {\tiny \big\{ C_1  ,  C_2 , C_3  \big\} }^3$ from which we conclude the argument of Item (i). \boxed{}

\bigskip

\noindent \underline{Item \textbf{(ii)}}: \textit{Quasimultiplicativity of crossing probabilities from dependencies incorporated by $\lambda$ in the bootstrap percolation model imply that a similar property of crossing probabilities found in the planar Random-Cluster model is applicable to the dynamical elliptic percolation model}.

\bigskip

\noindent To demonstrate that the desired up to constants estimates between macroscopic and microscopic mixing rates holds write,

{\small

\begin{align*}
   \Delta_{\rho ( t )} {\tiny \big(} r     {\tiny \big)}   \Delta_{\rho ( t )}  {\tiny \big(} r  , R    {\tiny \big)}  \big/  \Delta_{t } {\tiny \big(} r     {\tiny \big)}   \Delta_{t }  {\tiny \big(} r  , R    {\tiny \big)}   \overset{(\textbf{Definition} \text{ } \textit{40})}{\asymp}   \bigg\{   
\big[ \textbf{P}^+_{\Lambda_r , \rho } \big[  \omega_x {\tiny \big( } \lambda    {\tiny \big) }       \big| \mu^{\prime}         \big] -   \textbf{P}^-_{\Lambda_r , \rho }  \big[  \omega_x {\tiny \big( } \lambda    {\tiny \big) }       \big| \mu^{\prime}         \big]    \big] \end{align*}

   \begin{align*} \times \big[  \textbf{P}^+_{\Lambda_R , \rho } \big[   \mathscr{C}       {\tiny \big( } \Lambda_r  , \lambda    {\tiny \big) }         \big| \mu^{\prime}       \big]   -   \textbf{P}^-_{\Lambda_R , \rho }  \big[       \mathscr{C}       {\tiny \big( } \Lambda_r  , \lambda    {\tiny \big) }  \big| \mu^{\prime}    \big]   \big]            \bigg\}  \bigg/ \bigg\{       
\big[ \textbf{P}^+_{\Lambda_R , t} \big[  \omega_x {\tiny \big( } \lambda    {\tiny \big) }       \big| \mu^{\prime}         \big] -   \textbf{P}^-_{\Lambda_R , t}  \big[  \omega_x {\tiny \big( } \lambda    {\tiny \big) }       \big| \mu^{\prime}         \big]    \big] \end{align*}
 
 \begin{align*} \times \big[  \textbf{P}^+_{\Lambda_R , t} \big[   \mathscr{C}       {\tiny \big( } \Lambda_r  , \lambda    {\tiny \big) }         \big| \mu^{\prime}       \big] -   \textbf{P}^-_{\Lambda_R , t}  \big[       \mathscr{C}       {\tiny \big( } \Lambda_r  , \lambda    {\tiny \big) }  \big| \mu^{\prime}    \big]   \big]           \bigg\}                              
\end{align*} 

\begin{align*}
\\ \asymp     \textbf{P}^+_{\Lambda_R , \rho } \big[  \omega_x {\tiny \big( } \lambda    {\tiny \big) }       \big| \mu^{\prime}         \big] \cdot  \textbf{P}^+_{\Lambda_R , \rho }  \big[       \mathscr{C}       {\tiny \big( } \Lambda_r  , \lambda    {\tiny \big) }  \big| \mu^{\prime}    \big]            \bigg/ \bigg\{       
\big[ \textbf{P}^+_{\Lambda_R , t} \big[  \omega_x {\tiny \big( } \lambda    {\tiny \big) }       \big| \mu^{\prime}         \big] -   \textbf{P}^-_{\Lambda_R , t}  \big[  \omega_x {\tiny \big( } \lambda    {\tiny \big) }       \big| \mu^{\prime}         \big]    \big] \end{align*}

  \begin{align*} \times \big[  \textbf{P}^+_{\Lambda_R , t} \big[   \mathscr{C}       {\tiny \big( } \Lambda_r  , \lambda    {\tiny \big) }         \big| \mu^{\prime}       \big] -   \textbf{P}^-_{\Lambda_R , t}  \big[       \mathscr{C}       {\tiny \big( } \Lambda_r  , \lambda    {\tiny \big) }  \big| \mu^{\prime}    \big]            \bigg\}                              
\end{align*} 

\begin{align*}
        -      \textbf{P}^+_{\Lambda_R , \rho } \big[  \omega_x {\tiny \big( } \lambda    {\tiny \big) }       \big| \mu^{\prime}         \big] \cdot       \textbf{P}^-_{\Lambda_R , \rho }  \big[       \mathscr{C}       {\tiny \big( } \Lambda_r  , \lambda    {\tiny \big) }  \big| \mu^{\prime}    \big]   \big]          \bigg/ \bigg\{       
\big[ \textbf{P}^+_{\Lambda_R , t} \big[  \omega_x {\tiny \big( } \lambda    {\tiny \big) }       \big| \mu^{\prime}         \big] -   \textbf{P}^-_{\Lambda_R , t}  \big[  \omega_x {\tiny \big( } \lambda    {\tiny \big) }       \big| \mu^{\prime}         \big]    \big]                   
\end{align*} 

  \begin{align*} \times  \big[  \textbf{P}^+_{\Lambda_R , t} \big[   \mathscr{C}       {\tiny \big( } \Lambda_r  , \lambda    {\tiny \big) }         \big| \mu^{\prime}       \big] -   \textbf{P}^-_{\Lambda_R , t}  \big[       \mathscr{C}       {\tiny \big( } \Lambda_r  , \lambda    {\tiny \big) }  \big| \mu^{\prime}    \big]   \big]           \bigg\}                              
\end{align*} 

\begin{align*}
-   \textbf{P}^-_{\Lambda_R , \rho }  \big[  \omega_x {\tiny \big( } \lambda    {\tiny \big) }       \big| \mu^{\prime}         \big]     \cdot  \textbf{P}^+_{\Lambda_R , \rho } \big[   \mathscr{C}       {\tiny \big( } \Lambda_r  , \lambda    {\tiny \big) }         \big| \mu^{\prime}       \big]  
  \bigg/ \bigg\{       
\big[ \textbf{P}^+_{\Lambda_R , t} \big[  \omega_x {\tiny \big( } \lambda    {\tiny \big) }       \big| \mu^{\prime}         \big] -   \textbf{P}^-_{\Lambda_R , t}  \big[  \omega_x {\tiny \big( } \lambda    {\tiny \big) }       \big| \mu^{\prime}         \big]    \big] \end{align*} 

  \begin{align*} \times  \big[  \textbf{P}^+_{\Lambda_R , t} \big[   \mathscr{C}       {\tiny \big( } \Lambda_r  , \lambda    {\tiny \big) }         \big| \mu^{\prime}       \big] -   \textbf{P}^-_{\Lambda_R , t}  \big[       \mathscr{C}       {\tiny \big( } \Lambda_r  , \lambda    {\tiny \big) }  \big| \mu^{\prime}    \big]   \big]           \bigg\}                              
\end{align*}

\begin{align*}
+  \textbf{P}^-_{\Lambda_R , \rho }  \big[  \omega_x {\tiny \big( } \lambda    {\tiny \big) }       \big| \mu^{\prime}         \big]     \cdot     \textbf{P}^-_{\Lambda_R , \rho } \big[   \mathscr{C}       {\tiny \big( } \Lambda_r  , \lambda    {\tiny \big) }         \big| \mu^{\prime}       \big]         
\end{align*}

 \begin{align*} \bigg/ \bigg\{       
\big[ \textbf{P}^+_{\Lambda_R , t} \big[  \omega_x {\tiny \big( } \lambda    {\tiny \big) }       \big| \mu^{\prime}         \big] -   \textbf{P}^-_{\Lambda_R , t}  \big[  \omega_x {\tiny \big( } \lambda    {\tiny \big) }       \big| \mu^{\prime}         \big]    \big] \cdot \big[  \textbf{P}^+_{\Lambda_R , t} \big[   \mathscr{C}       {\tiny \big( } \Lambda_r  , \lambda    {\tiny \big) }         \big| \mu^{\prime}       \big] -   \textbf{P}^-_{\Lambda_R , t}  \big[       \mathscr{C}       {\tiny \big( } \Lambda_r  , \lambda    {\tiny \big) }  \big| \mu^{\prime}    \big]   \big]           \bigg\}                              
\end{align*}

\begin{align*}
\\ \asymp     \underset{\pm}{\mathrm{sup}} \big\{    \textbf{P}^{\pm}_{\Lambda_R , \rho } \big[  \omega_x {\tiny \big( } \lambda    {\tiny \big) }       \big| \mu^{\prime}         \big]      ,    \textbf{P}^{\pm}_{\Lambda_R , \rho }  \big[       \mathscr{C}       {\tiny \big( } \Lambda_r  , \lambda    {\tiny \big) }  \big| \mu^{\prime}    \big]       \big\} \cdot \bigg\{      \textbf{P}^+_{\Lambda_R , \rho }  \big[       \mathscr{C}       {\tiny \big( } \Lambda_r  , \lambda    {\tiny \big) }  \big| \mu^{\prime}    \big]           \end{align*}

  \begin{align*} \bigg/ \bigg\{       
\big[ \textbf{P}^+_{\Lambda_R , t} \big[  \omega_x {\tiny \big( } \lambda    {\tiny \big) }       \big| \mu^{\prime}         \big] -   \textbf{P}^-_{\Lambda_R , t}  \big[  \omega_x {\tiny \big( } \lambda    {\tiny \big) }       \big| \mu^{\prime}         \big]    \big] \cdot \big[  \textbf{P}^+_{\Lambda_R , t} \big[   \mathscr{C}       {\tiny \big( } \Lambda_r  , \lambda    {\tiny \big) }         \big| \mu^{\prime}       \big] -   \textbf{P}^-_{\Lambda_R , t}  \big[       \mathscr{C}       {\tiny \big( } \Lambda_r  , \lambda    {\tiny \big) }  \big| \mu^{\prime}    \big]            \bigg\}                              
\end{align*} 

\begin{align*}
        -          \textbf{P}^-_{\Lambda_R , \rho }  \big[       \mathscr{C}       {\tiny \big( } \Lambda_r  , \lambda    {\tiny \big) }  \big| \mu^{\prime}    \big]   \big]                           
\end{align*} 

  \begin{align*} \bigg/ \bigg\{       
\big[ \textbf{P}^+_{\Lambda_R , t} \big[  \omega_x {\tiny \big( } \lambda    {\tiny \big) }       \big| \mu^{\prime}         \big] -   \textbf{P}^-_{\Lambda_R , t}  \big[  \omega_x {\tiny \big( } \lambda    {\tiny \big) }       \big| \mu^{\prime}         \big]    \big] \cdot \big[  \textbf{P}^+_{\Lambda_R , t} \big[   \mathscr{C}       {\tiny \big( } \Lambda_r  , \lambda    {\tiny \big) }         \big| \mu^{\prime}       \big] -   \textbf{P}^-_{\Lambda_R , t}  \big[       \mathscr{C}       {\tiny \big( } \Lambda_r  , \lambda    {\tiny \big) }  \big| \mu^{\prime}    \big]   \big]           \bigg\}                              
\end{align*} 

\begin{align*}
-    \textbf{P}^+_{\Lambda_R , \rho } \big[   \mathscr{C}       {\tiny \big( } \Lambda_r  , \lambda    {\tiny \big) }         \big| \mu^{\prime}       \big]  
\end{align*} 

  \begin{align*} \bigg/ \bigg\{       
\big[ \textbf{P}^+_{\Lambda_R , t} \big[  \omega_x {\tiny \big( } \lambda    {\tiny \big) }       \big| \mu^{\prime}         \big] -   \textbf{P}^-_{\Lambda_R , t}  \big[  \omega_x {\tiny \big( } \lambda    {\tiny \big) }       \big| \mu^{\prime}         \big]    \big] \cdot \big[  \textbf{P}^+_{\Lambda_R , t} \big[   \mathscr{C}       {\tiny \big( } \Lambda_r  , \lambda    {\tiny \big) }         \big| \mu^{\prime}       \big] -   \textbf{P}^-_{\Lambda_R , t}  \big[       \mathscr{C}       {\tiny \big( } \Lambda_r  , \lambda    {\tiny \big) }  \big| \mu^{\prime}    \big]   \big]           \bigg\}                              
\end{align*}

\begin{align*}
+     \textbf{P}^-_{\Lambda_R , \rho } \big[   \mathscr{C}       {\tiny \big( } \Lambda_r  , \lambda    {\tiny \big) }         \big| \mu^{\prime}       \big]         
\end{align*}

 \begin{align*} \bigg/ \bigg\{       
\big[ \textbf{P}^+_{\Lambda_R , t} \big[  \omega_x {\tiny \big( } \lambda    {\tiny \big) }       \big| \mu^{\prime}         \big] -   \textbf{P}^-_{\Lambda_R , t}  \big[  \omega_x {\tiny \big( } \lambda    {\tiny \big) }       \big| \mu^{\prime}         \big]    \big] \cdot \big[  \textbf{P}^+_{\Lambda_R , t} \big[   \mathscr{C}       {\tiny \big( } \Lambda_r  , \lambda    {\tiny \big) }         \big| \mu^{\prime}       \big] -   \textbf{P}^-_{\Lambda_R , t}  \big[       \mathscr{C}       {\tiny \big( } \Lambda_r  , \lambda    {\tiny \big) }  \big| \mu^{\prime}    \big]   \big]           \bigg\}                              
\end{align*}

\begin{align*}
\\ \asymp  \underset{\pm}{\mathrm{sup}} \big\{    \textbf{P}^{\pm}_{\Lambda_R , \rho } \big[  \omega_x {\tiny \big( } \lambda    {\tiny \big) }       \big| \mu^{\prime}         \big]      ,    \textbf{P}^{\pm}_{\Lambda_R , \rho }  \big[       \mathscr{C}       {\tiny \big( } \Lambda_r  , \lambda    {\tiny \big) }  \big| \mu^{\prime}    \big]       \big\} \cdot  \bigg\{   \textbf{E}^+_{\Lambda_R, t} \bigg[  \textbf{1} \big\{                   \tau \leq t^{\prime} : \tau < + \infty               \big\}  \cdot     \big(  \textbf{P}^+_{\Lambda_R , t^{\prime}} \big[          \mathscr{C}       {\tiny \big( } \Lambda_r  , \lambda    {\tiny \big) }             \big| \mu^{\prime} \big]   
\end{align*}

\begin{align*}
 -   \textbf{P}^+_{\Lambda_R ,t} \big[     \mathscr{C}       {\tiny \big( } \Lambda_r  , \lambda    {\tiny \big) }          \big| \mu^{\prime} \big]    \big)                                    \bigg]     \bigg/                            \bigg\{       
\big[ \textbf{P}^+_{\Lambda_R , t} \big[  \omega_x {\tiny \big( } \lambda    {\tiny \big) }       \big| \mu^{\prime}         \big] -   \textbf{P}^-_{\Lambda_R , t}  \big[  \omega_x {\tiny \big( } \lambda    {\tiny \big) }       \big| \mu^{\prime}         \big]    \big]  \end{align*}

\begin{align*} \times  \big[  \textbf{P}^+_{\Lambda_R , t} \big[   \mathscr{C}       {\tiny \big( } \Lambda_r  , \lambda    {\tiny \big) }         \big| \mu^{\prime}       \big] -   \textbf{P}^-_{\Lambda_R , t}  \big[       \mathscr{C}       {\tiny \big( } \Lambda_r  , \lambda    {\tiny \big) }  \big| \mu^{\prime}    \big]            \bigg\}                   -    \textbf{E}^-_{\Lambda_R, t} \bigg[  \textbf{1} \big\{                   \tau \leq t^{\prime} : \tau < + \infty               \big\}   \end{align*}

\begin{align*}    \times       \big(  \textbf{P}^-_{\Lambda_R , t^{\prime}} \big[          \mathscr{C}       {\tiny \big( } \Lambda_r  , \lambda    {\tiny \big) }             \big| \mu^{\prime} \big]  -    \textbf{P}^-_{\Lambda_R ,t} \big[     \mathscr{C}       {\tiny \big( } \Lambda_r  , \lambda    {\tiny \big) }          \big| \mu^{\prime} \big]            \big)                                              \bigg]    \end{align*}

\begin{align*}    \bigg/           \bigg\{       
\big[ \textbf{P}^+_{\Lambda_R , t} \big[  \omega_x {\tiny \big( } \lambda    {\tiny \big) }       \big| \mu^{\prime}         \big]  -   \textbf{P}^-_{\Lambda_R , t}  \big[  \omega_x {\tiny \big( } \lambda    {\tiny \big) }       \big| \mu^{\prime}         \big]    \big] \cdot \big[  \textbf{P}^+_{\Lambda_R , t} \big[   \mathscr{C}       {\tiny \big( } \Lambda_r  , \lambda    {\tiny \big) }         \big| \mu^{\prime}       \big] \end{align*}

\begin{align*}  -   \textbf{P}^-_{\Lambda_R , t}  \big[       \mathscr{C}       {\tiny \big( } \Lambda_r  , \lambda    {\tiny \big) }  \big| \mu^{\prime}    \big]   \big]           \bigg\}             \bigg\}    
\end{align*}

\begin{align*}
\\ \asymp   \textbf{E}^+_{\Lambda_R, t} \bigg[  \textbf{1} \big\{                   \tau \leq t^{\prime} : \tau < + \infty               \big\}  \cdot     \big(  \textbf{P}^+_{\Lambda_R , t^{\prime}} \big[          \mathscr{C}       {\tiny \big( } \Lambda_r  , \lambda    {\tiny \big) }             \big| \mu^{\prime} \big]   
 -   \textbf{P}^+_{\Lambda_R ,t} \big[     \mathscr{C}       {\tiny \big( } \Lambda_r  , \lambda    {\tiny \big) }          \big| \mu^{\prime} \big]    \big)                                    \bigg]   
    \end{align*}           
               
     \begin{align*}           -    \textbf{E}^-_{\Lambda_R, t} \bigg[  \textbf{1} \big\{                   \tau \leq t^{\prime} : \tau < + \infty               \big\}       \big(  \textbf{P}^-_{\Lambda_R , t^{\prime}} \big[          \mathscr{C}       {\tiny \big( } \Lambda_r  , \lambda    {\tiny \big) }             \big| \mu^{\prime} \big]  -    \textbf{P}^-_{\Lambda_R ,t} \big[     \mathscr{C}       {\tiny \big( } \Lambda_r  , \lambda    {\tiny \big) }          \big| \mu^{\prime} \big]            \big)                                              \bigg]    \end{align*}

\begin{align*}
    \asymp    C^+ - C^-      \asymp  \big|   C^+ - C^-  \big|        \asymp C^{\pm} \asymp 1         , 
\end{align*}

}

\noindent for strictly positive constants $C^+, C^-, C^{\pm}$ from which we conclude the argument for Item (ii). \boxed{}

 \bigskip 
 
 \noindent \underline{Item \textbf{(iii)}}: \textit{The notion of stability of the mixing rate for the dynamical elliptic percolation model under the bootstrap (resp. Glauber dynamics of the Ising model) entails that macroscopic mixing rates within the critical window of ${\tiny \big[ \mathscr{W}_-   , \mathscr{W}_+  \big]}$ (resp. of ${\tiny \big[ \mathcal{W}_-   , \mathcal{W}_+  \big]}$) are bounded up to constants}.

\bigskip

\noindent By direct computation,

{\small 

\begin{align*}
    \Delta_{\rho_1 ( t ) } {\tiny \big( R \big)} \big/     \Delta_{\rho_2 ( t ) } {\tiny \big( R \big)} \asymp   \big\{               \big[ \textbf{P}^+_{\Lambda_r , \rho_1 ( t ) } \big[  \omega_x {\tiny \big( } \lambda    {\tiny \big) }       \big| \mu^{\prime}         \big] -   \textbf{P}^-_{\Lambda_R , \rho_1 (t ) }  \big[  \omega_x {\tiny \big( } \lambda    {\tiny \big) }       \big| \mu^{\prime}         \big]    \big]                \big\} \big/ \big\{   \big[ \textbf{P}^+_{\Lambda_r , \rho_2  ( t ) } \big[  \omega_x {\tiny \big( } \lambda    {\tiny \big) }       \big| \mu^{\prime}         \big]  \end{align*}

\begin{align*} -   \textbf{P}^-_{\Lambda_R , \rho_2 (t ) }  \big[  \omega_x {\tiny \big( } \lambda    {\tiny \big) }       \big| \mu^{\prime}         \big]    \big]                                \big\}    
\asymp   \textbf{P}^+_{\Lambda_r , \rho_1 ( t ) } \big[  \omega_x {\tiny \big( } \lambda    {\tiny \big) }       \big| \mu^{\prime}         \big]             \big/ \big\{   \big[ \textbf{P}^+_{\Lambda_r , \rho_2  ( t ) } \big[  \omega_x {\tiny \big( } \lambda    {\tiny \big) }       \big| \mu^{\prime}         \big]   -   \textbf{P}^-_{\Lambda_R , \rho_2 (t ) }  \big[  \omega_x {\tiny \big( } \lambda    {\tiny \big) }       \big| \mu^{\prime}         \big]    \big]                                \big\}  \end{align*}

\begin{align*}    -   \textbf{P}^-_{\Lambda_R , \rho_1 (t ) }  \big[  \omega_x {\tiny \big( } \lambda    {\tiny \big) }       \big| \mu^{\prime}         \big]     \big/ \big\{   \big[ \textbf{P}^+_{\Lambda_r , \rho_2  ( t ) } \big[  \omega_x {\tiny \big( } \lambda    {\tiny \big) }       \big| \mu^{\prime}         \big]  -   \textbf{P}^-_{\Lambda_R , \rho_2 (t ) }  \big[  \omega_x {\tiny \big( } \lambda    {\tiny \big) }       \big| \mu^{\prime}         \big]    \big]                                \big\}                                                     
\end{align*}

\begin{align*}
\\ \asymp       \textbf{P}^+_{\Lambda_r , \rho_1 ( t ) } \big[  \omega_x {\tiny \big( } \lambda    {\tiny \big) }       \big| \mu^{\prime}         \big]             \big/      \big[ \textbf{P}^+_{\Lambda_r , \rho_2  ( t ) } \big[  \omega_x {\tiny \big( } \lambda    {\tiny \big) }       \big| \mu^{\prime}         \big]                                                                     -           \textbf{P}^-_{\Lambda_R , \rho_1 (t ) }  \big[  \omega_x {\tiny \big( } \lambda    {\tiny \big) }       \big| \mu^{\prime}         \big]    \big/   \big[ \textbf{P}^+_{\Lambda_r , \rho_2  ( t ) } \big[  \omega_x {\tiny \big( } \lambda    {\tiny \big) }       \big| \mu^{\prime}         \big]                                                     
\end{align*}

\begin{align*}
\\ \asymp        \textbf{P}^+_{\Lambda_r , \rho_1 ( t ) } \big[  \omega_x {\tiny \big( } \lambda    {\tiny \big) }       \big| \mu^{\prime}         \big]             \big/      \big[ \textbf{P}^+_{\Lambda_r , \rho_1  ( t ) } \big[  \omega_x {\tiny \big( } \lambda    {\tiny \big) }       \big| \mu^{\prime}         \big]                                                                     -           \textbf{P}^-_{\Lambda_R , \rho_1 (t ) }  \big[  \omega_x {\tiny \big( } \lambda    {\tiny \big) }       \big| \mu^{\prime}         \big]    \big/   \big[ \textbf{P}^+_{\Lambda_r , \rho_1  ( t ) } \big[  \omega_x {\tiny \big( } \lambda    {\tiny \big) }       \big| \mu^{\prime}         \big]                                                                                                      
\end{align*}

\begin{align*}
\asymp      \textbf{P}^+_{\Lambda_r , \rho_2 ( t ) } \big[  \omega_x {\tiny \big( } \lambda    {\tiny \big) }       \big| \mu^{\prime}         \big]             \big/      \big[ \textbf{P}^+_{\Lambda_r , \rho_2  ( t ) } \big[  \omega_x {\tiny \big( } \lambda    {\tiny \big) }       \big| \mu^{\prime}         \big]                                                                     -           \textbf{P}^-_{\Lambda_R , \rho_1 (t ) }  \big[  \omega_x {\tiny \big( } \lambda    {\tiny \big) }       \big| \mu^{\prime}         \big]    \big/   \big[ \textbf{P}^+_{\Lambda_r , \rho_1  ( t ) } \big[  \omega_x {\tiny \big( } \lambda    {\tiny \big) }       \big| \mu^{\prime}         \big]                                                                                                                                                                                                                                                                                                                                                                                                                                   
\end{align*}

\begin{align*}
\asymp    \textbf{P}^+_{\Lambda_r , \rho_2 ( t ) } \big[  \omega_x {\tiny \big( } \lambda    {\tiny \big) }       \big| \mu^{\prime}         \big]             \big/      \big[ \textbf{P}^+_{\Lambda_r , \rho_2  ( t ) } \big[  \omega_x {\tiny \big( } \lambda    {\tiny \big) }       \big| \mu^{\prime}         \big]                                                                     -           \textbf{P}^+_{\Lambda_R , \rho_1 (t ) }  \big[  \omega_x {\tiny \big( } \lambda    {\tiny \big) }       \big| \mu^{\prime}         \big]    \big/   \big[ \textbf{P}^+_{\Lambda_r , \rho_1  ( t ) } \big[  \omega_x {\tiny \big( } \lambda    {\tiny \big) }       \big| \mu^{\prime}         \big]              
\end{align*}

\begin{align*}
\asymp    \textbf{P}^+_{\Lambda_r , \rho_2 ( t ) } \big[  \omega_x {\tiny \big( } \lambda    {\tiny \big) }       \big| \mu^{\prime}         \big]             \big/      \big[ \textbf{P}^+_{\Lambda_r , \rho_2  ( t ) } \big[  \omega_x {\tiny \big( } \lambda    {\tiny \big) }       \big| \mu^{\prime}         \big]                      - \rho_1 {\tiny \big( t \big)}
\end{align*}

\begin{align*}
\asymp       \textbf{P}^+_{\Lambda_r , \rho_2 ( t ) } \big[  \omega_x {\tiny \big( } \lambda    {\tiny \big) }       \big| \mu^{\prime}         \big]             \big/      \big[ \textbf{P}^+_{\Lambda_r , \rho_1  ( t ) } \big[  \omega_x {\tiny \big( } \lambda    {\tiny \big) }       \big| \mu^{\prime}         \big]                      - \rho_2 {\tiny \big( t \big)}    
\end{align*}

\begin{align*}
\asymp   {\tiny  \rho_1 \big( t \big) \big/  \rho_2 \big( t \big)}  -  \rho_2 {\tiny \big( t \big)}      \asymp  {\tiny  \rho_1 \big( t \big) \big/  \rho_2 \big( t \big)}   \equiv      \big(    {\tiny   \rho_1  \big/  \rho_2} \big) {\tiny \big( t \big)} 
\asymp  \big|   {\tiny  \rho_1 \big( t \big)  - \rho_2 \big( t \big) }   \big| \end{align*}

\begin{align*} \equiv \big|  {\tiny  \big( \rho_1   - \rho_2  \big) \big( t \big) }  \big|  ,                                                                                                         
\end{align*}

}

\noindent from which we conclude the argument for Item (iii). \boxed{}

\bigskip 

\noindent \underline{Item \textbf{(iv)}}:  \textit{The notion of pivotality in the bootstrap percolation setting is related to time-dependent properties of double-petal flower domains under the update rule $\lambda$ whose petals remain separated given the choice of $\eta$ that is large enough}.

\bigskip

\noindent One notable difference associated with adapting the approach from [11] for the aforementioned bootstrap percolation setting introduced by Alves, Amir, Baldasso and Teixeira in [] lies in incorporating the impact that the update rule can have on connected components of crossings (along with the corresponding notion of time-dependnent 't'-pivotality for crossing events in the double-petal flower domain). Intuitively, before providing any of the statements of the results below one could anticipate that the homogenized influence terms could result in more arms connecting primal or dual petals of double-petal flower domains.
 
 To obtain the desired up to constants estimates for quasimultiplicativity of crossing probabilities for dynamical elliptic percolation under the bootstrap, we obtain estimates on,

{\small

 \begin{align*}
    \frac{   \big(  \textbf{P} \cdot \textbf{P}^+_{t^{\prime}}     \big)      \big[    {\tiny          C \big( t , t^{\prime} \big| \mu^{\prime} \big)                }     \big]    }{  \textbf{P}^+_{t}    \big[    {\tiny          C \big( t \big)         \big| \mu^{\prime}        }     \big]      }             ,
 \end{align*}

 \begin{align*}
       \frac{ \frac{\mathrm{d}}{\mathrm{d} \rho} \big\{    \big(  \textbf{P} \cdot \textbf{P}^+_{t^{\prime}}     \big)      \big[    {\tiny          C \big( t , t^{\prime} \big)              \big| \mu^{\prime}  }     \big]           \big\}     }{\frac{\mathrm{d}}{\mathrm{d} \rho}  \big\{ \textbf{P}^+_{t}    \big[    {\tiny          C \big( t \big)             \big| \mu^{\prime}    }     \big]           \big\}     }  ,
 \end{align*}

\begin{align*}
    \frac{ \frac{\mathrm{d}}{\mathrm{d} t}  \big\{ \frac{\mathrm{d}}{\mathrm{d} \rho} \big\{    \big(  \textbf{P} \cdot \textbf{P}^+_{t^{\prime}}     \big)      \big[    {\tiny          C \big( t , t^{\prime} \big)            \big| \mu^{\prime}     }     \big]           \big\}   \big\}   }{ \frac{\mathrm{d}}{\mathrm{d} t}   \big\{ \frac{\mathrm{d}}{\mathrm{d} \rho}  \big\{ \textbf{P}^+_{t}    \big[    {\tiny          C \big( t \big)        \big| \mu^{\prime}         }     \big]           \big\}  \big\}    }     , 
\end{align*}

}

 \noindent for the crossing events $C$ defined below. Through time-dependent disorder from $\lambda$ an increase in the number of arms for a crossing fundamentally breaks the estimates for quasimultiplicativity provided in [11]; to determine how modifications to the quasimultiplicativity property impact scaling relations for the critical point, susceptibility and mixing rate. Below we state additional results for proving that the desired expression between the mixing rate and pivotality (through the homogenized influence terms) holds. To further build upon the mixing property for dynamical elliptic percolation under the bootstrap provided in \boxed{\textbf{Proposition} \text{ } \textit{3.3.1.4} } we not only consider connectivity events between primal and dual petals of double-petal flower domains but also demonstrate how the notion of pivotality is related to time-dependent defects.

\bigskip

\noindent \textbf{Lemma} \textit{3.3.1.1.iv} (\textit{connectivity events between the primal and dual petals of double-petal flower domains in the bootstrap percolation setting have four connected components}). Fix the times $t^{\prime}>t$. Denote ${\tiny \big( \mathscr{F}_{\mathrm{in}} \big( t \big) , \mathscr{F} \big( t \big)  _{\mathrm{in}} \big)} \equiv {\tiny \big( \mathscr{F}_{\mathrm{in}}  , \mathscr{F} _{\mathrm{in}} \big)}$ as a double-petal flower domain for the bootstrap percolation model with inner and outer primal and dual petals that are $\eta \equiv 1 \big/ 2$ separated, $\omega_{1,+} \equiv \omega_+ {\tiny \big( t \big)}$, $\omega_{1,-} \equiv \omega_- {\tiny \big( t \big)}$, and $\omega_{2,+} \equiv \omega_+ {\tiny \big( t^{\prime} \big)}$, $\omega_{2,-} \equiv \omega_- {\tiny \big( t^{\prime} \big)}$ as four bootstrap percolation configurations of $+$ and $-$ connected components at the respective times $t, t^{\prime}$. To quantify the relation between the four-arm event and $\lambda$ we adopt the connectivity events,

{\small

\begin{align*}
\big\{  \mathscr{P}^{1,t}_{\mathrm{in}}     \overset{+}{\longleftrightarrow}  \mathscr{P}^{1,t}_{\mathrm{out}}  \big\} \equiv     \big\{  \mathscr{P}^{1}_{\mathrm{in}}     \overset{+}{\longleftrightarrow}  \mathscr{P}^{1}_{\mathrm{out}}  \big\}   , \end{align*}

\begin{align*}  \big\{ \big(  \mathscr{P}^{\prime} \big)^{1,t}_{\mathrm{in}}     \overset{-,*}{\longleftrightarrow}  \big( \mathscr{P}^{\prime} \big)^{1,t}_{\mathrm{out}}  \big\} \equiv       \big\{ \big(  \mathscr{P}^{\prime} \big)^{1}_{\mathrm{in}}     \overset{-,*}{\longleftrightarrow}  \big( \mathscr{P}^{\prime} \big)^{1}_{\mathrm{out}}  \big\}    , \end{align*}

\begin{align*}    \big\{  \mathscr{P}^{2,t}_{\mathrm{in}}     \overset{+}{\longleftrightarrow}  \mathscr{P}^{2,t}_{\mathrm{out}}  \big\} \equiv     \big\{  \mathscr{P}^{1}_{\mathrm{in}}     \overset{+}{\longleftrightarrow}  \mathscr{P}^{2}_{\mathrm{out}}  \big\}   , \end{align*}

\begin{align*}  \big\{ \big(  \mathscr{P}^{\prime} \big)^{2,t}_{\mathrm{in}}     \overset{-,*}{\longleftrightarrow}  \big( \mathscr{P}^{\prime} \big)^{2,t}_{\mathrm{out}}  \big\} \equiv       \big\{ \big(  \mathscr{P}^{\prime} \big)^{2}_{\mathrm{in}}     \overset{-,*}{\longleftrightarrow}  \big( \mathscr{P}^{\prime} \big)^{2}_{\mathrm{out}}  \big\}      ,
\end{align*}

}

\noindent between petals of the flower domain, as formulated in \textbf{Definition} \textit{41}, to quantify how connected components within the double-petal flower domain are dependent upon time. Specifically,

{\small

\begin{align*}
       \big(  \textbf{P} \cdot \textbf{P}^+_{t^{\prime}}    \big)   \big[           \textit{Primal and dual petals of the double-petal flower domain have more than four connected comp-} \\  \textit{onents, as formulated from the events in $\textbf{Definition}$ \textit{41}} \big| \mu^{\prime}  \big]     \end{align*}
       
       \begin{align*} \geq   \big(  \textbf{P} \cdot \textbf{P}^+_{t^{\prime}}    \big)   \big[           \textit{Primal and dual petals of the double-petal flower domain have four connected components, as} \\ \textit{formulated from the events in $\textbf{Definition}$ \textit{41}} \big| \mu^{\prime}  \big]     \end{align*}
       
       \begin{align*}  \geq   \big(  \textbf{P} \cdot \textbf{P}^+_{t^{\prime}}    \big)  \bigg[        \lambda , \textit{times $t^{\prime} > t$} : \text{ }    \textit{$\lambda$ has support at $t^{\prime}, t$, $\bigg\{ \big\{     \mathscr{P}^1_{\mathrm{in}}   \underset{\omega_+ {\tiny \big(t)}}{\overset{+}{\longleftrightarrow}}            \mathscr{P}^1_{\mathrm{out}}        \big\}$, $\big\{     \mathscr{P}^3_{\mathrm{in}}               \underset{\omega_+ {\tiny \big(t)}}{\overset{+}{\longleftrightarrow}}          \mathscr{P}^3_{\mathrm{out}}       \big\}$, $\big\{  \big(  \mathscr{P}^{\prime} \big)^1_{\mathrm{in}}   \underset{\omega_- {\tiny \big(t \big)}}{\overset{-}{\longleftrightarrow}}$} \\ \textit{$       \big(  \mathscr{P}^{\prime} \big) ^1_{\mathrm{out}}  \big\}$, $\big\{                 \big(  \mathscr{P}^{\prime} \big)^3_{\mathrm{in}}   \underset{\omega_- {\tiny \big(t \big)}}{\overset{-}{\longleftrightarrow}}            \big(  \mathscr{P}^{\prime} \big) ^3_{\mathrm{out}}        \big\} \bigg\}$ at $t$}, \textit{$\bigg\{ \big\{    \mathscr{P}^1_{\mathrm{in}}      \underset{\omega_+ {\tiny \big( t^{\prime} \big)}}{\overset{+}{\longleftrightarrow}}     \mathscr{P}^1_{\mathrm{out}}           \big\}$, $\big\{     \mathscr{P}^3_{\mathrm{in}}      \underset{\omega_+ {\tiny \big( t^{\prime} \big)}}{\overset{+}{\longleftrightarrow}}     \mathscr{P}^3_{\mathrm{out}}                 \big\}$, $\big\{  \big(  \mathscr{P}^{\prime} \big)^1_{\mathrm{in}}  $} \\ \textit{$ \underset{\omega_- {\tiny \big(t^{\prime}\big)}}{\overset{-}{\not\longleftrightarrow}} \big(  \mathscr{P}^{\prime} \big) ^1_{\mathrm{out}}  \big\} $, or $\big\{                 \big(  \mathscr{P}^{\prime} \big)^3_{\mathrm{in}}   \underset{\omega_- {\tiny \big(t^{\prime})}}{\overset{-}{\not\longleftrightarrow}}           \big(  \mathscr{P}^{\prime} \big) ^3_{\mathrm{out}}               \big\}, \big\{  \omega_+ {\tiny \big( t \big)} \underset{\mathscr{F}_{\mathrm{in}} \cap \mathscr{F}_{\mathrm{out}}}{\overset{+}{\longleftrightarrow}}    \omega_+ {\tiny \big( t^{\prime} \big)}    \big\} , \big\{       \omega_+ {\tiny \big( t^{\prime} \big)} $ \textit{occupies}} \\  \textit{$ \textit{a site over $\textbf{Z}^2$ with a '$+1$'}$ label at $t^{\prime}$ that previously had a '$-1$' label $\textit{at $t$ } \big\}  \bigg\}$ at $t^{\prime}$            }  \big| \mu^{\prime}       \bigg]                   , 
\end{align*}

}

\noindent \textit{Proof of Lemma 3.3.1.1.iv}. Denote,

{\small

\begin{align*}
   C {\tiny \big( t \big)} \equiv          \textit{$\bigg\{ \big\{     \mathscr{P}^1_{\mathrm{in}}   \underset{\omega_+ {\tiny \big(t)}}{\overset{+}{\longleftrightarrow}}            \mathscr{P}^1_{\mathrm{out}}        \big\}$, $\big\{     \mathscr{P}^3_{\mathrm{in}}               \underset{\omega_+ {\tiny \big(t)}}{\overset{+}{\longleftrightarrow}}          \mathscr{P}^3_{\mathrm{out}}       \big\}$, $\big\{  \big(  \mathscr{P}^{\prime} \big)^1_{\mathrm{in}}   \underset{\omega_- {\tiny \big(t)}}{\overset{-}{\longleftrightarrow}}           \big(  \mathscr{P}^{\prime} \big) ^1_{\mathrm{out}}  \big\}$,}  \textit{$\big\{                 \big(  \mathscr{P}^{\prime} \big)^3_{\mathrm{in}}   \underset{\omega_- {\tiny \big(t)}}{\overset{-}{\longleftrightarrow}}            \big(  \mathscr{P}^{\prime} \big) ^3_{\mathrm{out}}        \big\} \bigg\}$ at $t$}                                        , \end{align*}

      \begin{align*} C {\tiny \big( t , t^{\prime} \big)} \equiv \textit{$\bigg\{ \big\{    \mathscr{P}^1_{\mathrm{in}}      \underset{\omega_+ {\tiny \big( t^{\prime} \big)}}{\overset{+}{\longleftrightarrow}}     \mathscr{P}^1_{\mathrm{out}}           \big\}$, $\big\{     \mathscr{P}^3_{\mathrm{in}}      \underset{\omega_+ {\tiny \big( t^{\prime} \big)}}{\overset{+}{\longleftrightarrow}}     \mathscr{P}^3_{\mathrm{out}}                 \big\}$, $\big\{  \big(  \mathscr{P}^{\prime} \big)^1_{\mathrm{in}}   \underset{\omega_- {\tiny \big(t^{\prime})}}{\overset{-}{\not\longleftrightarrow}}           \big(  \mathscr{P}^{\prime} \big) ^1_{\mathrm{out}}  \big\} $,}  \textit{or $\big\{                 \big(  \mathscr{P}^{\prime} \big)^3_{\mathrm{in}}   \underset{\omega_- {\tiny \big(t^{\prime})}}{\overset{-}{\not\longleftrightarrow}}           \big(  \mathscr{P}^{\prime} \big) ^3_{\mathrm{out}}               \big\}, \big\{  \omega_+ {\tiny \big( t \big)} $} \\ \textit{$\underset{\mathscr{F}_{\mathrm{in}} \cap \mathscr{F}_{\mathrm{out}}}{\overset{+}{\longleftrightarrow}}      \omega_+ {\tiny \big( t^{\prime} \big)}    \big\} , \big\{       \omega_+ {\tiny \big( t^{\prime} \big)}  \textit{occupies a site over $\textbf{Z}^2$ with a '$+1$'}$ label at $t^{\prime}$ that previously had a '$-1$' label}         \end{align*}
 
 \begin{align*} \textit{ $\textit{at $t$ } \big\}  \bigg\}$}  \textit{at $t^{\prime}$}                , 
\end{align*}

\begin{align*}
  \mathcal{P}_1    \equiv  \big(  \textbf{P} \cdot \textbf{P}^+_{t^{\prime}}    \big)   \big[           \textit{Primal and dual petals of the double-petal flower domain have more than} \\  \textit{four connected components, as formulated from the events in $\textbf{Definition}$ \textit{41}} \\ \big| \mu^{\prime}  \big]   ,
\end{align*}

\begin{align*}
      \mathcal{P}_2    \equiv  \big(  \textbf{P} \cdot \textbf{P}^+_{t^{\prime}}    \big)   \big[           \textit{Primal and dual petals of the double-petal flower domain have four con-} \\ \textit{nected components, as formulated from the events in $\textbf{Definition}$ \textit{41}}  \\ \big| \mu^{\prime} \big]      ,
\end{align*}

}

\noindent for short. Before providing the following probabilistic statements with respect to the coupling $ \big(  \textbf{P} \cdot \textbf{P}^+_{t^{\prime}}    \big)    {\tiny   \big[    \cdot          \big]          }$ run the exploration process dictated by the conditionally defined OSSS inequality on the existence of $\mu^{\prime}$ as stated in \textbf{Definition} \textit{31}; specifically, to explore ${\tiny \big( \mathscr{F}_{\mathrm{in}} , \mathscr{F}_{\mathrm{out}} \big)}$ fix a deterministic ordering of all of the vertices contained within the primal and dual petals of $\mathscr{F}_{\mathrm{in}}$, after which all of the remaining vertices contained within the interior of $\textbf{Z}^2 \cap \mathscr{P}^1_{\mathrm{in}} \cup \mathscr{P}^3_{\mathrm{in}} \cup \big( \mathscr{P}^{\prime} \big)^1_{\mathrm{in}} \cup  \big( \mathscr{P}^{\prime} \big)^3_{\mathrm{in}}$ can be revealed. If ${\tiny \big( \mathscr{F}_{\mathrm{in}} , \mathscr{F}_{\mathrm{out}} \big)}$ exists with positive probability it suffices to provide estimates for,

{\small

\begin{align*}
        \textbf{P}^+_{t}    \big[    {\tiny          C \big( t \big)          \big| \mu^{\prime}       }     \big]          ,  \big(  \textbf{P} \cdot \textbf{P}^+_{t^{\prime}}     \big)      \big[    {\tiny          C \big( t , t^{\prime} \big)                \big| \mu^{\prime} }     \big]         ,  
\end{align*} 

}

\noindent corresponding to the couplings between the probability measures $\textbf{P}_t {\tiny \big[ \cdot \big]}$ and $\textbf{P}_{t^{\prime}} {\tiny \big[ \cdot \big]}$, respectively for the events ${\tiny          C \big( t \big)                }$ and ${\tiny          C \big( t , t^{\prime} \big)                }$. Indeed, to formulate the notion of pivotality for $C {\tiny \big( t \big)}$ observe,

{\small

\begin{align*}
    \big(  \textbf{P} \cdot \textbf{P}^+_{t^{\prime}}    \big)  \big[ \textit{A site that does not already have a '$+1$' label is pivotal for $C {\tiny \big( t \big)}$} \big| \mu^{\prime}  \big]     \end{align*}
 
 \begin{align*} =   {\underset{x \in V {\tiny \big( \textbf{Z}^2 \big)}}{\sum}}   \big(  \textbf{P} \cdot \textbf{P}^+_{t^{\prime}}    \big)  \big[ \textit{Site $x$ that does not already have a '$+1$' label is pivotal for $C {\tiny \big( t \big)}$} \big| \mu^{\prime}  \big]       
\end{align*}

 \begin{align*}            = {\underset{x \in V {\tiny \big( \textbf{Z}^2 \big)}}{\sum}}   \big(  \textbf{P} \cdot \textbf{P}^+_{t^{\prime}}    \big)  \bigg[              \big\{\textit{Site $x$ prevents a dual petal in $\mathscr{F}_{\mathrm{in}}$ from being connected to $\mathscr{F}_{\mathrm{out}}$}         \\ \textit{at $t^{\prime}$\big\},\big\{\textit{Site $x$ was previously part of a connected component from}}       \\ \textit{\textit{the dual petal in $\mathscr{F}_{\mathrm{in}}$ to $\mathscr{F}_{\mathrm{out}}$ at time $t$}\big\}} \big| \mu^{\prime} \bigg]  
\end{align*}

 \begin{align*}
 =   {\underset{x \in V {\tiny \big( \textbf{Z}^2 \big)}}{\sum}}   \big(  \textbf{P} \cdot \textbf{P}^+_{t^{\prime}}    \big)  \bigg[                \textit{Site $x$ for which $\big\{  \omega_{-} {\tiny \big( t^{\prime} \big)  }  \overset{-}{\not\longleftrightarrow } \mathscr{P}^1_{\mathrm{out}}\big\}$, and/or $\{  \omega_{-} {\tiny \big( t^{\prime} \big)  }  \overset{-}{\not\longleftrightarrow} \mathscr{P}^3_{\mathrm{out}} \}$,}   \\ \textit{and/or  $\{  \big(  \mathscr{P}^{\prime} \big)^1_{\mathrm{out}}  \underset{\omega_{-} {\tiny \big( t^{\prime} \big)  }  }{\overset{-}{\not\longleftrightarrow} } \mathscr{P}^1_{\mathrm{out}} \}, \{  \big(  \mathscr{P}^{\prime}\big)^3_{\mathrm{out}}  \underset{\omega_{-} {\tiny \big( t^{\prime} \big)  }  }{\overset{-}{\not\longleftrightarrow} }  \mathscr{P}^3_{\mathrm{out}} \}   $}   \big| \mu^{\prime}    \bigg]       
\end{align*}

\begin{figure}
\begin{align*}
\includegraphics[width=0.6\columnwidth]{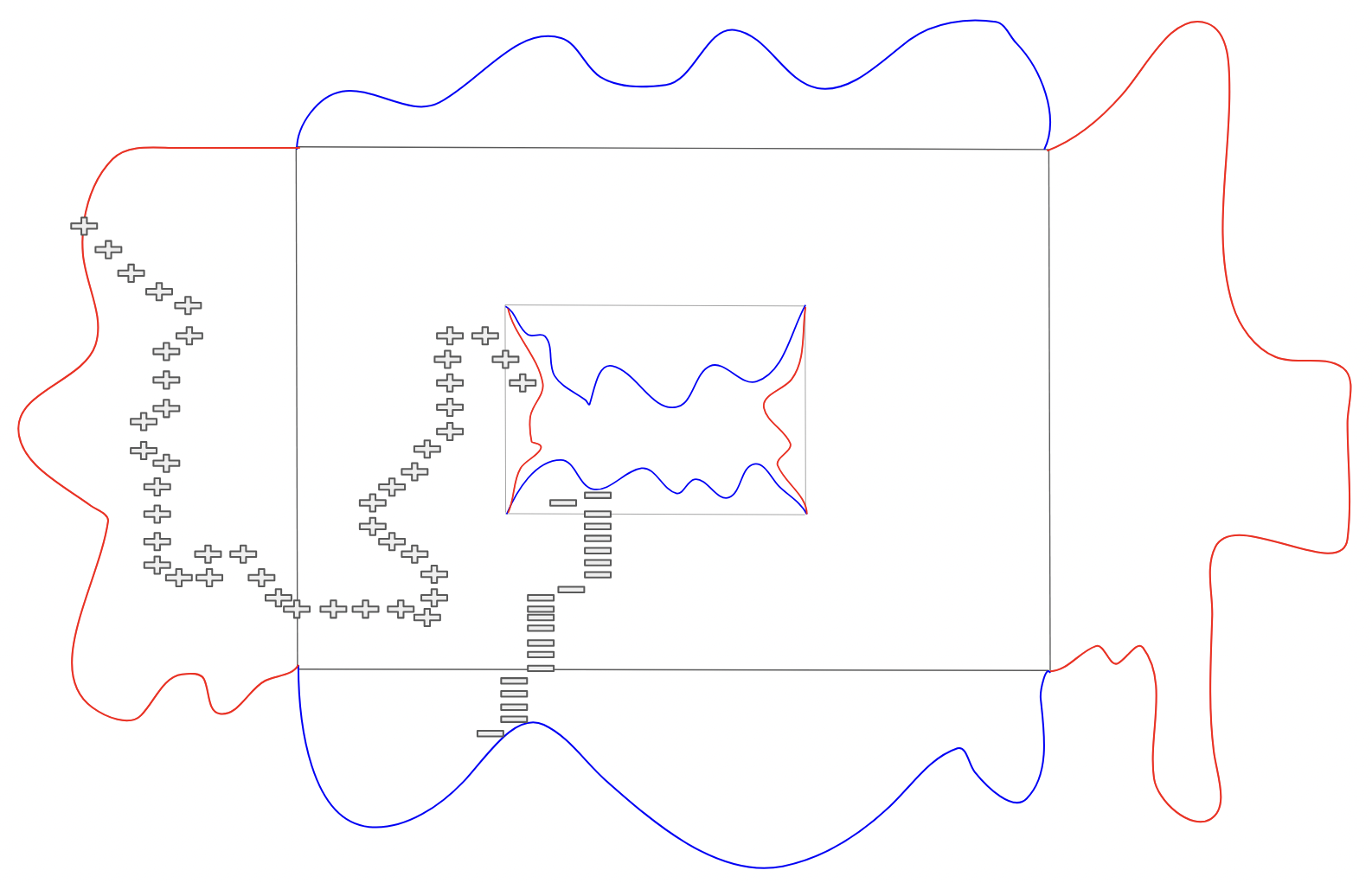}
\end{align*}
\caption{\textit{A depiction of the connected components associated with $+$ and $-$ between the primal and dual petals of $\mathscr{F}_{\mathrm{in}}$ and $\mathscr{F}_{\mathrm{out}}$ depicted in blue and red, respectively.}}
\end{figure}

\begin{align*}
\equiv     {\underset{x \in V {\tiny \big( \textbf{Z}^2 \big)}}{\sum}}   \big(  \textbf{P} \cdot \textbf{P}^+_{t^{\prime}}    \big)  \big[  \mathscr{C} {\tiny \big( x , t^{\prime} , \omega_{-}  \big)}  \big| \mu^{\prime}   \big]       ,
\end{align*}

\begin{align*}
=  \underset{x     \cap \omega_{-} {\tiny \big( t \big)} \neq \emptyset : \{  \omega_{-} {\tiny \big( t \big)  }  \overset{-}{\longleftrightarrow } \mathscr{P}^1_{\mathrm{out}} \}  }{\underset{x \in V {\tiny \big( \textbf{Z}^2 \big)}}{\sum}}   \big(  \textbf{P} \cdot \textbf{P}^+_{t^{\prime}}    \big)  \big[              \textit{Site $x$ obstructs the connected component so that} \\ \textit{$\{  \omega_{-} {\tiny \big( t \big)  }  \overset{-}{\longleftrightarrow} \mathscr{P}^1_{\mathrm{out}} \}$ but $\{  \omega_{-} {\tiny \big( t^{\prime} \big)  }  \overset{-}{\not\longleftrightarrow } \mathscr{P}^1_{\mathrm{out}} \}$}                                                               \big| \mu^{\prime}                  \big] \end{align*}

 \begin{align*} +  \underset{x     \cap \omega_{-} {\tiny \big( t \big)} \neq \emptyset : \{  \omega_{-} {\tiny \big( t \big)}  \overset{-}{\longleftrightarrow} \mathscr{P}^3_{\mathrm{out}} \}  }{\underset{x \in V {\tiny \big( \textbf{Z}^2 \big)}}{\sum}}   \big(  \textbf{P} \cdot \textbf{P}^+_{t^{\prime}}    \big)  \big[                \textit{Site $x$ obstructs the connected component so that} \\ \textit{$\{  \omega_{-} {\tiny \big( t \big)  }  \overset{-}{\longleftrightarrow } \mathscr{P}^3_{\mathrm{out}} \}$ but $\{  \omega_{-} {\tiny \big( t^{\prime} \big)  }  \overset{-}{\not\longleftrightarrow} \mathscr{P}^3_{\mathrm{out}} \}$}                                                                \big| \mu^{\prime}                   \big]                   
\end{align*}

 \begin{align*} +  \underset{x     \cap \omega_{-} {\tiny \big( t \big)} \neq \emptyset : \{  \omega_{-} {\tiny \big( t \big)}  \overset{-}{\longleftrightarrow } \mathscr{P}^3_{\mathrm{out}} \}  }{\underset{x \in V {\tiny \big( \textbf{Z}^2 \big)}}{\sum}}   \big(  \textbf{P} \cdot \textbf{P}^+_{t^{\prime}}    \big)  \bigg[                \textit{Site $x$ obstructs the connected component so that} \\ \textit{$\{  \big(  \mathscr{P}^{\prime} \big)^1_{\mathrm{out}}   \underset{\omega_{-} {\tiny \big( t \big)  }  }{\overset{-}{\longleftrightarrow}} \mathscr{P}^1_{\mathrm{out}} \}$, $\{  \big( \mathscr{P}^{\prime} \big)^3_{\mathrm{in}} \underset{\omega_{-} {\tiny \big( t \big)  }  }{\overset{-}{\longleftrightarrow}} \mathscr{P}^3_{\mathrm{out}} \}$ but} \\ \\ \textit{$\{  \big(  \mathscr{P}^{\prime} \big)^1_{\mathrm{out}}  \underset{\omega_{-} {\tiny \big( t^{\prime} \big)  }  }{\overset{-}{\not\longleftrightarrow} } \mathscr{P}^1_{\mathrm{out}} \}, \{  \big(  \mathscr{P}^{\prime}\big)^3_{\mathrm{out}}  \underset{\omega_{-} {\tiny \big( t^{\prime} \big)  }  }{\overset{-}{\not\longleftrightarrow} }  \mathscr{P}^3_{\mathrm{out}} \}   $ }   \big| \mu^{\prime}           \bigg]     .                   
\end{align*}

}

\noindent Equipped with the above formulation of pivotality dependent upon the number of updates of $\lambda$ between $t$ and $t^{\prime}$ for crossing events between primal and dual petals of ${\tiny \big( \mathscr{F}_{\mathrm{in}} , \mathscr{F}_{\mathrm{out}} \big)}$ to compare the change in the probability of the event,
 
 {\small
 
 \begin{align*}
    \mathscr{C} {\tiny \big( x , t , \omega_{-} \big) }    \equiv \big\{ \textit{Site $x^{\prime}$ for which $\big\{  \omega_{-} {\tiny \big( t^{\prime} \big)  }  \overset{-}{\not\longleftrightarrow } \mathscr{P}^1_{\mathrm{out}}\big\}$, and/or $\{  \omega_{-} {\tiny \big( t^{\prime} \big)  }  \overset{-}{\not\longleftrightarrow} \mathscr{P}^3_{\mathrm{out}} \}$, and/or} \\ \\ \textit{$\{  \big(  \mathscr{P}^{\prime} \big)^1_{\mathrm{out}}  \underset{\omega_{-} {\tiny \big( t^{\prime} \big)  }  }{\overset{-}{\not\longleftrightarrow} } \mathscr{P}^1_{\mathrm{out}} \},$ $\{  \big(  \mathscr{P}^{\prime}\big)^3_{\mathrm{out}}  \underset{\omega_{-} {\tiny \big( t^{\prime} \big)  }  }{\overset{-}{\not\longleftrightarrow} }  \mathscr{P}^3_{\mathrm{out}} \}   $}   \big\}   ,
 \end{align*} 
 
 }

 \noindent with that of the superposition provided above for $C{\tiny \big( x, t^{\prime} , w_{-} \big)}$, introduce the following properties of the \textit{time-dependent} connectivity event for ${\tiny \big( \mathscr{F}_{\mathrm{in}} , \mathscr{F}_{\mathrm{out}} \big)}$, $H {\tiny \big( t , t^{\prime} \big)}$, for which:

 {\small 
 
 \begin{itemize}
 \item[$\bullet$] \textbf{1}: \textit{There does not exist a $+$ connected component which is $t$-pivotal for $-$ connected components between dual petals of $\mathscr{F}_{\mathrm{in}}$ and $\mathscr{F}_{\mathrm{out}}$}. One has that,

 \begin{align*}
   \big(  \textbf{P} \cdot \textbf{P}^+_{t^{\prime}}    \big)   \bigg[        \lambda : \lambda \text{ } \textit{updates a configuration for which $C {\tiny \big( t \big)}$ occurs with positive probability but for wh-} \\  \textit{ich there does not exist a $\omega_{+} {\tiny \big( t^{\prime} \big)}$ where           $\omega_{+} {\tiny \big( t^{\prime} \big)} = \omega_{+} {\tiny \big( t \big)}  \cdot \textbf{1} \big\{  \lambda \text{ } \textit{has support over ${\tiny \big[ t , t^{\prime} \big]}$}$}       \big\}  \textit{as stated}   \\ \textit{for which $C {\tiny \big( t \big)}$ occurs with positive probability}    \big| \mu^{\prime}      \bigg] = 1 .  
 \end{align*}

\noindent We denote the above event for which the probability equals one as $\mathscr{E}_1$.

\begin{figure}
\begin{align*}
\includegraphics[width=0.6\columnwidth]{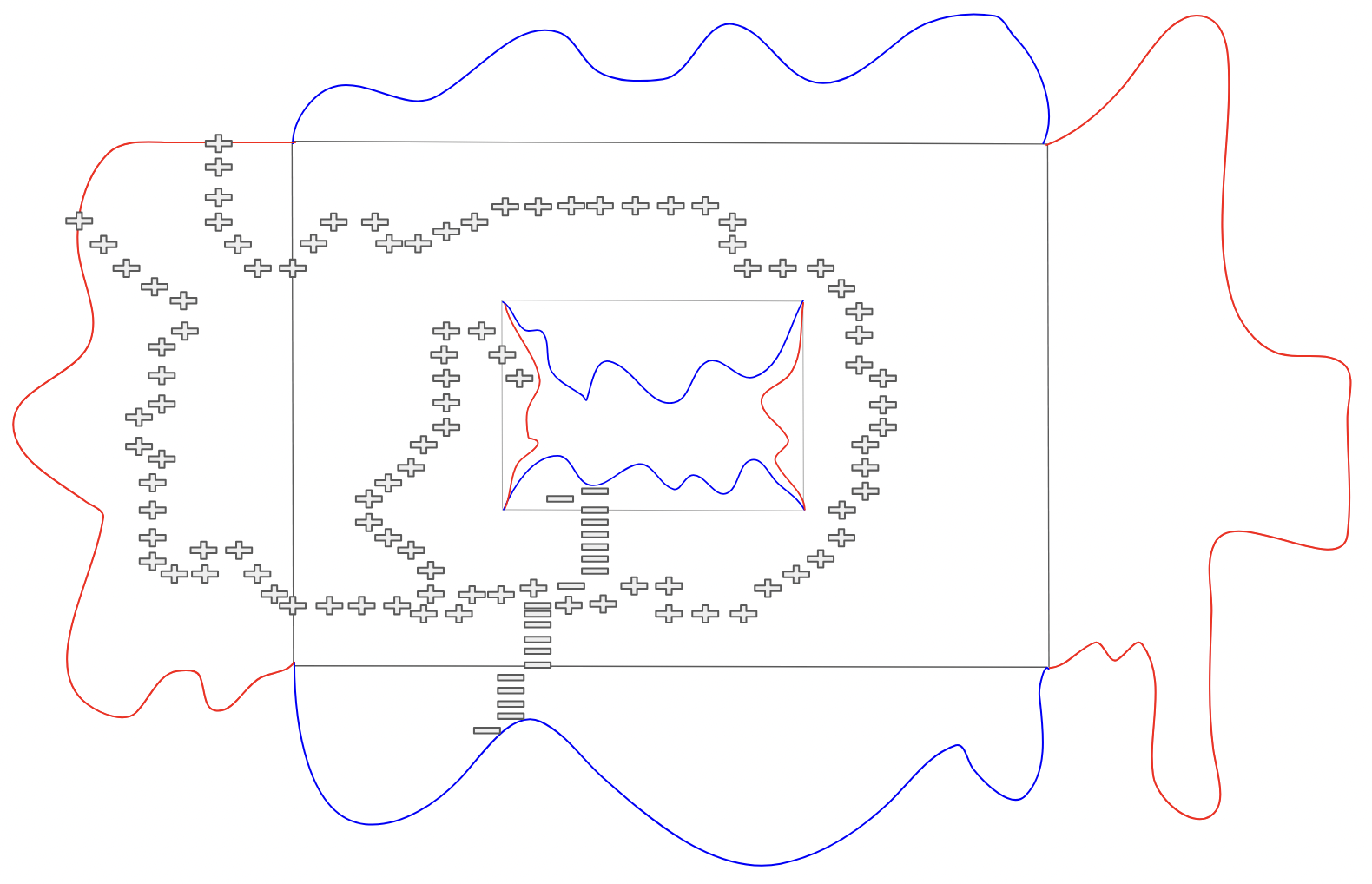}
\end{align*}
\caption{\textit{The notion of time-dependent, 't', pivotality for obtaining crossing probability estimates on $H \equiv H {\tiny \big( t , t^{\prime} \big)}$ formalized below is intricately dependent upon the update rule. In particular, as depicted above given the $+$ and $-$ connected components of two bootstrap percolation configurations $\omega_+$ and $\omega_-$ can not only change with respect to the ticks of a clock at which $\lambda$ activates a vertex which previously had a '$-1$' label but also completely alter the geometry of $+$ connected components. Such connected components are essential to maintain as they connect primal petals of ${\tiny \big( \mathscr{F}_{\mathrm{in}} , \mathscr{F}_{\mathrm{out}} \big)}$. In comparison to the $+$ connected components between the primal petals of ${\tiny \big( \mathscr{F}_{\mathrm{in}} , \mathscr{F}_{\mathrm{out}} \big)}$ a site which previously had a '$-1$' label can emerge to obstruct vertices which previously constituted $-$ connected components connecting dual petals of ${\tiny \big( \mathscr{F}_{\mathrm{in}} , \mathscr{F}_{\mathrm{out}} \big)}$.}}
\end{figure}  

\bigskip 
 
 \item[$\bullet$] \textbf{2}: \textit{Sites over $\textbf{Z}^2$ which are flipped from a '$-1$' label to a '$+1$' label by $t^{\prime}$ can be spatially translated away from $-$ connected components between dual petals}. Denote,

 {\small \begin{align*}
    \textbf{Z}^2   \supsetneq     \mathscr{V}_1 \equiv     \mathscr{F}_{\mathrm{out}} \cap \mathscr{F}^c_{\mathrm{in}} \cap      \omega_{+} {\tiny \big( t \big)} \cap \omega_{-} {\tiny \big( t \big)}      \cap \textbf{Z}^2  , 
 \end{align*} }

 \noindent corresponding to the subvolume of $\textbf{Z}^2$ which is bounded by the connected components between primal and dual petals of ${\tiny \big( \mathscr{F}_{\mathrm{in}}, \mathscr{F}_{\mathrm{out}} \big)}$ as well as the bootstrap percolation configurations $\omega_{+}$, $\omega_{-}$, respectively. One has that,

 {\small \begin{align*}
   \big(  \textbf{P} \cdot \textbf{P}^+_{t^{\prime}}    \big)   \bigg[  \lambda , \tau_x {\tiny \big( \cdot \big)} , x \in V {\tiny \big(} \textbf{Z}^2 {\tiny \big)} :                \big\{  \lambda {\tiny \big( \sigma \big)} = + 1 \text{ } \textit{at $t^{\prime}$}  \big\} ,  \big\{  \lambda {\tiny \big( \sigma \big)} = - 1 \text{ } \textit{at $t$}  \big\}  , \big\{    \big\{ \tau_x {\tiny \big( \sigma \big) } \cdot \textbf{1} \big\{ \sigma = + 1 \text{ } \textit{at} \\ \textit{$t^{\prime}$} \big\}  \big\}      \cap \mathscr{V}_1 \neq \emptyset   \big\}    \big| \mu^{\prime}       \bigg]  = 1 . 
 \end{align*} } 

\begin{figure}
\begin{align*}
\includegraphics[width=1.1\columnwidth]{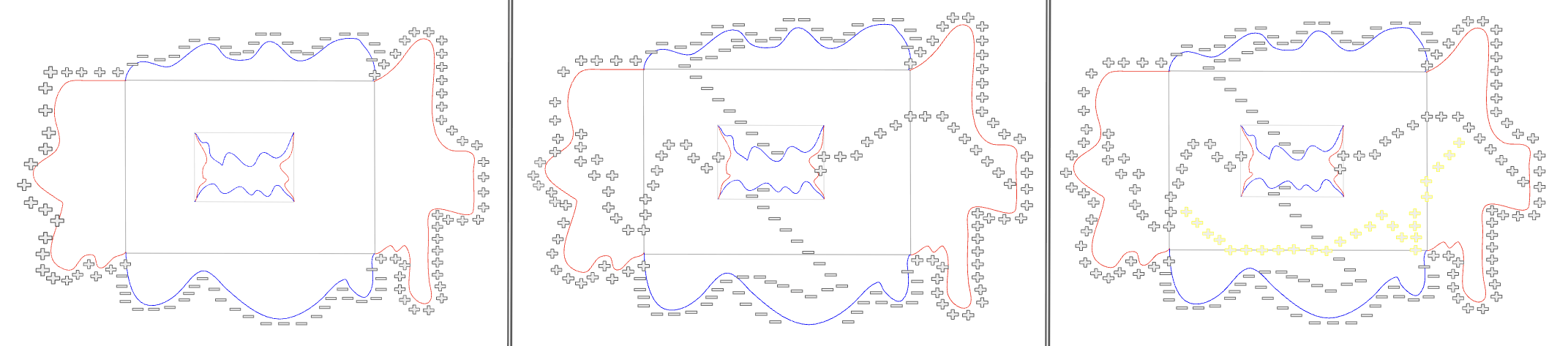}
\end{align*}
\caption{\textit{(LEFTMOST PANEL): The bootstrap percolation configurations for which boundary conditions are encoded through $+$ and $-$ spins situated along the boundaries of the primal and dual petals of the outer flower domain will be analyzed. (MIDDLE PANEL): The bootstrap percolation configurations at some time $t>0$ for which a crossing between the primal and dual petals simultaneously occurs. Maintaining the distribution of $+$ and $-$ connected components inspite of updates from $\lambda$, as related to the five properties described of $H {\tiny \big( t , t^{\prime} \big)}$, is crucial. (RIGHTMOST PANEL): The bootstrap percolation configurations for which an additional $+$ connected component emerges and obstructs a $-$ connected component at time $t^{\prime}>0$ which previously connected the dual petals of $\mathscr{F}_{\mathrm{in}}$ with those of $\mathscr{F}_{\mathrm{out}}$ at $t$. }}
\end{figure}

\noindent We denote the above event for which the probability equals one as $\mathscr{E}_2$.

  \bigskip

  \item[$\bullet$] \textbf{3}: \textit{There exists a temporal cutoff after which all sites over $\textbf{Z}^2$ of the bootstrap percolation configuration are activated (ie, have been flipped to a '$+1$' label from $\lambda$, or are infected by a collection of neighbors), after which the associated probability of having dual petals from $\mathscr{F}_{\mathrm{in}}$ connected to those of $\mathscr{F}_{\mathrm{out}}$ is no longer possible.} Introduce,

{\small

\begin{align*}
       T \equiv \mathrm{inf} \big\{ t , \Lambda \subsetneq \textbf{Z}^2  : \textit{all sites enclosed within $\mathscr{F}^c_{\mathrm{in}} \cap \Lambda \cap \mathscr{F}_{\mathrm{out}}$ have a '$+1$' label}         \big\}          ,
\end{align*}

}

\noindent corresponding to the time for which all of the sites of a bootstrap percolation configuration enclosed within the above finite volume consists of sites with '$+1$' labels. Given the choice of such a time, for any times beyond $T$, 

{\small

\begin{align*}
     \underset{T \longrightarrow + \infty}{\mathrm{lim}}    \big(  \textbf{P} \cdot \textbf{P}^+_T    \big)   \big[ \omega_- {\tiny \big( T \big)} : \big\{          \big(  \mathscr{P}^{\prime} \big)^1_{\mathrm{in}}     \underset{\omega_- {\tiny \big(T \big)}}{\overset{-}{\longleftrightarrow}}       \big(  \mathscr{P}^{\prime} \big)^1_{\mathrm{out}}       \big\} , \big\{        \big(  \mathscr{P}^{\prime} \big)^3_{\mathrm{in}}  \underset{\omega_- {\tiny \big( T \big)}}{\overset{-}{\longleftrightarrow}}      \big(  \mathscr{P}^{\prime} \big)^3_{\mathrm{out}}         \big\}                       \big| \mu^{\prime}    \big]   = 0   .
\end{align*}

}

\noindent To circumvent degeneracies of the above form for crossing probabilities which could arise for ill-posed times in which a giant macroscopic connected component of infected sites forms introduce,

\bigskip   

{\small

\begin{align*}
    \bigg\{   \frac{    \big(  \textbf{P} \cdot \textbf{P}^+_T    \big)   \big[ \omega_- {\tiny \big( T_1  \big)} : \big\{          \big(  \mathscr{P}^{\prime} \big)^1_{\mathrm{in}}     \underset{\omega_- {\tiny \big( T_1  \big)}}{\overset{-}{\longleftrightarrow}}       \big(  \mathscr{P}^{\prime} \big)^1_{\mathrm{out}}       \big\} , \big\{        \big(  \mathscr{P}^{\prime} \big)^3_{\mathrm{in}}  \underset{\omega_- {\tiny \big( T_1  \big)}}{\overset{-}{\longleftrightarrow}}      \big(  \mathscr{P}^{\prime} \big)^3_{\mathrm{out}}         \big\}                        \big| \mu^{\prime}   \big] }{  \big(  \textbf{P} \cdot \textbf{P}^+_T    \big)  \big[ \omega_- {\tiny \big( T_2  \big)} : \big\{          \big(  \mathscr{P}^{\prime} \big)^1_{\mathrm{in}}     \underset{\omega_- {\tiny \big( T_2  \big)}}{\overset{-}{\longleftrightarrow}}       \big(  \mathscr{P}^{\prime} \big)^1_{\mathrm{out}}       \big\} , \big\{        \big(  \mathscr{P}^{\prime} \big)^3_{\mathrm{in}}  \underset{\omega_- {\tiny \big( T_2  \big)}}{\overset{-}{\longleftrightarrow}}      \big(  \mathscr{P}^{\prime} \big)^3_{\mathrm{out}}         \big\}                \big| \mu^{\prime}           \big] } \bigg\}_{T_1 > T_2 \geq 0 }  ,
\end{align*}

}

\noindent corresponding to a sequence of probabilities at the times $T_1, T_2$ (in fact, one can choose these times relative to those which are obtained in the Aizenman-Grimmett formalism used to define the connectivity events stated in \textbf{Definition} \textit{35}). Simply put, one is interested in determining how the number of updates dictated by $\lambda$ within ${\tiny \big[ T_2, T_1 \big]}$ would impact the geometrical arrangements of $-$ connected components. To make more precise how many clock ticks are required so that the aforementioned probability for which the dual petals of $\mathscr{F}_{\mathrm{in}}$ and $\mathscr{F}_{\mathrm{out}}$ are no longer connected through a bootstrap percolation configuration with $-$ labels below we formalize the \textit{cascade} property. Intuitively, this property formalizes how vertices that are not necessarily flipped from a '$-1$' label to a '$+1$' label can nevertheless be activated from the state of countably many neighboring sites.

\bigskip

\item[$\bullet$] \textbf{4}: \textit{The cascade property of dynamical elliptic percolation under the bootstrap}. A site over $\textbf{Z}^2$ which is not activated by $t^{\prime}$, ie not within a clock tick for which $\lambda$ is activated from the piecewise definition,

{\small \[
     {\tiny \lambda \big( \tau_x \big( \sigma_t \big)    \big) }   \equiv \left\{\!\begin{array}{ll@{}>{{}}l}
      \big\{ {\tiny \lambda \big( \tau_x \big( \sigma_t \big)    \big) = \lambda \big( \sigma_t - x    \big) = +  1   } \big\} \Longleftrightarrow   \big\{  {\tiny \sigma_t \equiv -1  }      \big\}   , \\ \\     \big\{ {\tiny \lambda \big( \tau_x \big( \sigma_t \big)    \big) = \lambda \big( \sigma_t - x    \big) = + 1   } \big\} \Longleftrightarrow   \big\{  {\tiny \sigma_t \equiv  + 1   }      \big\}       .  
\end{array}\right.
\]}

\bigskip 

\noindent provided in \textbf{Definition} \textit{17} can still become activated under the following conditions:

{\small \[
\left\{\!\begin{array}{ll@{}>{{}}l}      \big(  \textbf{P} \cdot \textbf{P}^+_{t^{\prime}}    \big)     \big[   x \in \mathscr{V}_1 : \textit{$x$ is never directly flipped by $\lambda$ from a '$-1$' to a '$+1$' label for $\mathcal{T} \in {\tiny \big[ t , t^{\prime} \big]}$}                                                      \big]
                       ,  \\ \\ \Bigg\Updownarrow   \\  \\   \big(  \textbf{P} \cdot \textbf{P}^+_{t^{\prime}}    \big)    \big[     x \in \mathscr{V}_1 : \textit{$x$ is flipped to a '$+1$' label from a '$-1$' label if all of it four neighbors} \\ \textit{are activated for $\mathcal{T} \in {\tiny \big[ t , t^{\prime} \big]}$}                         \big] .       
\end{array}\right.
\]}

\bigskip

\item[$\bullet$] \textbf{5}: \textit{Simultaneously incorporating constraints between the temporal cutoff, in which a giant connected component of activated vertices emerges with probability one (as stated in \textbf{3}), and the cascading property (as stated in \textbf{4})}. One has that,

{\small

\begin{align*}
    \big(  \textbf{P} \cdot \textbf{P}^+_{t^{\prime}}    \big) \bigg[  \lambda , \Sigma \in H {\tiny \big( t , t^{\prime} \big)}: \big\{ t^{\prime} \text{ }  \textit{is sufficiently large so that $\lambda {\tiny \big( \Sigma \big)} \neq +1$} \big\}  ,  \big\{                \sigma \equiv \omega_{1,+} {\tiny \big( t^{\prime} \big)} \cup  \omega_{2,+} {\tiny \big( t^{\prime} \big)}   \\ \cup \omega_{1,-} {\tiny \big( t^{\prime} \big)}    \cup \omega_{2,-} {\tiny \big( t^{\prime} \big)}                \big\}   \big| \mu^{\prime}     \bigg]            ,
\end{align*}

}

\noindent in which the probability of sampling a configuration with support over ${\tiny \big( \mathscr{F}_{\mathrm{in}}, \mathscr{F}_{\mathrm{out}} \big)}$ occurs with strictly positive probability; we denote the above event as $\mathscr{E}_3$.

\bigskip

  \end{itemize}
 
 }

 \noindent To demonstrate that the desired sequence of inequalities provided in the statement of \textbf{Lemma} \textit{3.3.1.1.1} holds denote $\Sigma^{\prime} {\tiny \big( t \big)}  \equiv    \big\{  \sigma \in V {\tiny \big(} \textbf{Z}^2 {\tiny \big)} :   \sigma \text{ } \text{is updated by } \lambda \text{ at } t  , \sigma \equiv -1  \text{ } \text{for } t^{\prime} < t  \big\}$, from which one considers the conditional probability of $ H {\tiny \big( t , t^{\prime} \big)}       $,

 {\small
 
 \begin{align*}
      \big(  \textbf{P} \cdot \textbf{P}^+_{t^{\prime}}    \big) \bigg[         H {\tiny \big( t , \mathscr{T} \big)}             \big|   {\tiny \big( \mathscr{F}_{\mathrm{in}} , \mathscr{F}_{\mathrm{out}} \big)} \text{ } \textit{exists after being revealed through the modified OSSS inequality} \\  \textit{from \textbf{Definition \textit{31},}} \text{ }    \big(  {\tiny \big( \omega_+\big)_{[\mathscr{T}]}  ,  \big( \omega_- \big)_{[\mathscr{T}]}        } \big)    \text{ } \textit{on} \text{ } \mathscr{F}_{\mathrm{in}}                      \big| \mu^{\prime}                                 \bigg]                      ,
 \end{align*}

 }

 \noindent where $\mathscr{T} \equiv \mathrm{sup} \big\{    t > 0 : t < t^{\prime} < T ,                   \underset{t }{\mathrm{sup}}  \big\{  \mathrm{diam}   {\tiny \big(     \Sigma^{\prime} {\tiny \big( 0 \big)}    ,   \Sigma^{\prime} {\tiny \big( t \big)}           \big)}   \big\}     \leq R                     \big\} $. Denoting,

\begin{figure}
\begin{align*}
\includegraphics[width=0.8\columnwidth]{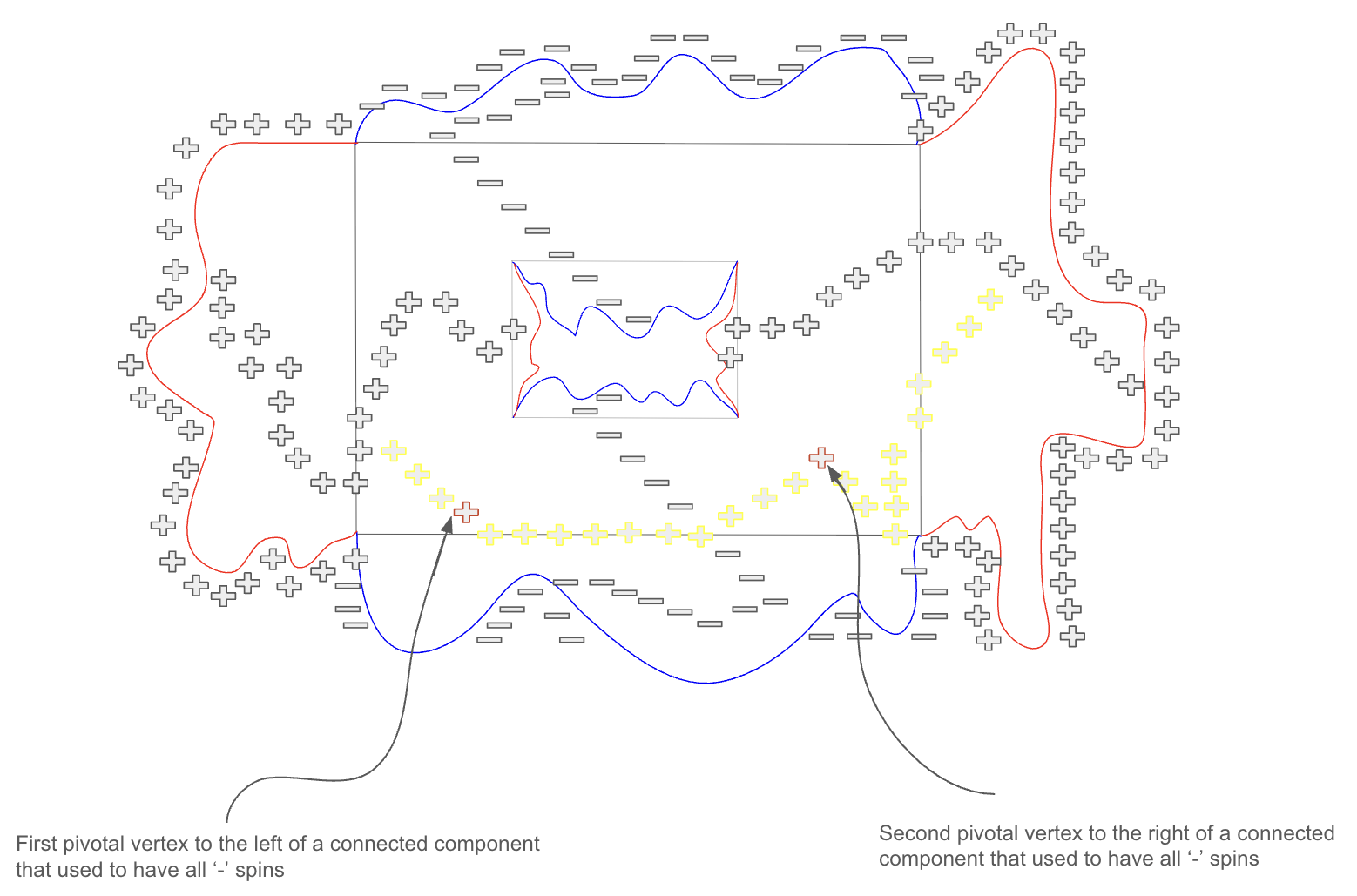}
\end{align*}
\caption{\textit{A depiction of pivotal sites to the left and right of a connected component that previously consisted of only $-$ signs. Quantifying the time at which an update rule can flip a site, and whether this event coult trigger another vertex subsequently flipping to a '$+1$' label after, is essential for connectivity events in double-petal flower domains.}}
\end{figure}

 {\small
 
 \begin{align*}
       \mathscr{H} \equiv \frac{\underset{t+1 \leq T_1 \leq \mathscr{T}}{\sum}      H {\tiny \big( t , T_1  \big)}      }{    \underset{t+1 \leq T_1 \leq t^{\prime}}{\sum}    H {\tiny \big( t , T_1  \big)}            }    , \end{align*}

       \begin{align*} \Lambda {\tiny \big( \lambda , r , R  , \omega_- , t \big)}    \equiv \big\{ \lambda \text{ }  \textit{does not flip any spins with '$-1$' labels which are within a distance $r \leq R$ of $\omega_- {\tiny \big( t\big)}$}      \big\} , 
 \end{align*}

       \begin{align*} \Lambda {\tiny \big( \lambda , r , R   , t \big)}    \equiv \big\{ \lambda \text{ }  \textit{does not flip any spins with '$-1$' labels}      \big\} , 
 \end{align*}

 }

 \noindent for short observe,

 {\small
 
 \begin{align*}
        \frac{\textbf{P}  \big[   H {\tiny \big( t , \mathscr{T} \big)}   \big| \mu^{\prime}    \big]      }{\textbf{P}     \big[  H {\tiny \big( t , t^{\prime} \big)}  \big| \mu^{\prime}  \big]    }   =   \frac{\underset{t+1 \leq T_1 \leq \mathscr{T}}{\sum} \textbf{P}  \big[   H {\tiny \big( t , T_1  \big)}    \big| \mu^{\prime}   \big]      }{ \underset{t+1 \leq T_1 \leq t^{\prime}}{\sum} \textbf{P}     \big[  H {\tiny \big( t , T_1  \big)}   \big| \mu^{\prime} \big]    }  =  \frac{\textbf{P}  \bigg[  \underset{t+1 \leq T_1 \leq \mathscr{T}}{\sum}   H {\tiny \big( t , T_1  \big)}  \bigg| \mu^{\prime}     \bigg]      }{  \textbf{P}     \bigg[ \underset{t+1 \leq T_1 \leq t^{\prime}}{\sum}   H {\tiny \big( t , T_1  \big)} \bigg| \mu^{\prime}   \bigg]    }   \gtrsim         \textbf{P}  \big[   \mathscr{H} \big| \mu^{\prime}   \big]      \end{align*}

             \begin{align*}    \gtrsim    \textbf{P} \bigg[   \mathscr{H}    \cdot \frac{\textbf{1} \bigg\{    \Lambda {\tiny \big( \lambda , r , R  , \omega_- , t \big)}  \Longrightarrow \bigg\{ \textit{$\big\{  \big(     \mathscr{P}^{\prime}    \big)^1_{\mathrm{in}}   \overset{-}{\underset{\omega_{1,-} ( t )}{\longleftrightarrow}}           \big(      \mathscr{P}^{\prime}    \big)^1_{\mathrm{out}} \big\}   $, or   }     \textit{$\big\{  \big(     \mathscr{P}^{\prime}    \big)^2_{\mathrm{in}}   \overset{-}{\underset{\omega_{2,-} ( t )}{\longleftrightarrow}}       \dots  $   }        }{\textbf{1} \bigg\{   \Lambda {\tiny \big( \lambda , r , R   , t \big)}   \Longrightarrow \bigg\{    \textit{$\big\{  \big(     \mathscr{P}^{\prime}    \big)^1_{\mathrm{in}}   \overset{-}{\underset{\omega_{1,-} ( t^{\prime} )}{\not\longleftrightarrow}}           \big(      \mathscr{P}^{\prime}    \big)^1_{\mathrm{out}} \big\}   $, }     \textit{$\big\{  \big(     \mathscr{P}^{\prime}    \big)^2_{\mathrm{in}}   \overset{-}{\underset{\omega_{2,-} ( t^{\prime} )}{\not\longleftrightarrow}}$}   \textit{$          \big(      \mathscr{P}^{\prime}    \big)^2_{\mathrm{out}} \big\}   $, or $\dots$}                   }  \end{align*}

             \begin{align*}
               \frac{\dots     \big(      \mathscr{P}^{\prime}    \big)^2_{\mathrm{out}} \big\} \big\}    \bigg\}   \bigg\}  }{\dots \textit{$\big\{  \big(     \mathscr{P}^{\prime}    \big)^1_{\mathrm{in}}   \overset{-}{\underset{\omega_{2,-} ( t^{\prime} )}{\not\longleftrightarrow}}          \big(      \mathscr{P}^{\prime}    \big)^2_{\mathrm{out}} \big\}   \bigg\}        \bigg\} $}}   \bigg| \mu^{\prime}    \bigg] 
             \end{align*}

     \begin{align*} 
        \gtrsim      \textbf{P} \bigg[   \mathscr{H}              \cdot \textbf{1} \bigg\{                       \frac{\# \big\{   \omega_- \big( t \big) :             \textit{$\big\{  \big(     \mathscr{P}^{\prime}    \big)^1_{\mathrm{in}}   \overset{-}{\underset{\omega_{1,-} ( t )}{\longleftrightarrow}}           \big(      \mathscr{P}^{\prime}    \big)^1_{\mathrm{out}} \big\}   $, or $\big\{  \big(     \mathscr{P}^{\prime}    \big)^2_{\mathrm{in}} $  $\dots$}             }{\# \big\{  \omega_- \big( t^{\prime} \big) :     \textit{$\big\{  \big(     \mathscr{P}^{\prime}    \big)^1_{\mathrm{in}}   \overset{-}{\underset{\omega_{1,-} ( t^{\prime} )}{\not\longleftrightarrow}}           \big(      \mathscr{P}^{\prime}    \big)^1_{\mathrm{out}} \big\}   $, }     \textit{$\big\{  \big(     \mathscr{P}^{\prime}    \big)^2_{\mathrm{in}} $} \textit{$          \textit{$  \overset{-}{\underset{\omega_{2,-} ( t^{\prime} )}{\not\longleftrightarrow}}  $}    $}   \textit{$          \big(      \mathscr{P}^{\prime}    \big)^2_{\mathrm{out}} \big\}   $, or $\dots$}   }                 \end{align*}

 \begin{align*} \frac{     \textit{$ \dots$ $  \overset{-}{\underset{\omega_{2,-} ( t )}{\longleftrightarrow}}           \big(      \mathscr{P}^{\prime}    \big)^2_{\mathrm{out}} \big\}   $   }     \big\} }{\textit{$\dots$ $\big\{  \big(     \mathscr{P}^{\prime}    \big)^1_{\mathrm{in}}   \overset{-}{\underset{\omega_{2,-} ( t^{\prime} )}{\not\longleftrightarrow}}           \big(      \mathscr{P}^{\prime}    \big)^2_{\mathrm{out}} \big\}   \big\}  $}     }     \bigg\}    \bigg| \mu^{\prime}        \bigg]                             
 \end{align*} 

\begin{align*}
          \gtrsim      \textbf{P} \bigg[         \mathscr{H}              \cdot \textbf{1} \bigg\{                       \frac{\# \big\{                                   0 \leq t \leq \mathscr{T} : \lambda \big(    \sigma_{\rho, t } {\tiny \big( x \big)}     \big) = + 1 ,             \textit{$\big\{  \big(     \mathscr{P}^{\prime}    \big)^1_{\mathrm{in}}   \overset{-}{\underset{\omega_{1,-} ( t )}{\longleftrightarrow}}        $ $\dots$}                              }{ \# \big\{                                                              0 \leq t \leq t^{\prime} : \lambda \big(    \sigma_{\rho, t } {\tiny \big( x \big)}     \big) = + 1 ,        \textit{$\big\{  \big(     \mathscr{P}^{\prime}    \big)^1_{\mathrm{in}}   \overset{-}{\underset{\omega_{1,-} ( t^{\prime} )}{\not\longleftrightarrow}}$}          \textit{$\dots$ } }                 \end{align*}
 
 \begin{align*}  \frac{   \textit{$ \dots          \big(      \mathscr{P}^{\prime}    \big)^1_{\mathrm{out}} \big\}   $, or   }      \textit{   $\big\{  \big(     \mathscr{P}^{\prime}    \big)^2_{\mathrm{in}}   \overset{-}{\underset{\omega_{2,-} ( t )}{\longleftrightarrow}}           \big(      \mathscr{P}^{\prime}    \big)^2_{\mathrm{out}} \big\}   $   }     \big\}      }{\textit{$                                \dots     \textit{$           \big(      \mathscr{P}^{\prime}    \big)^1_{\mathrm{out}} \big\}   $, }          \big\{  \big(     \mathscr{P}^{\prime}    \big)^2_{\mathrm{in}}     \overset{-}{\underset{\omega_{2,-} ( t^{\prime} )}{\not\longleftrightarrow}}            \big(      \mathscr{P}^{\prime}    \big)^2_{\mathrm{out}} \big\}   $, or} \textit{$\big\{  \big(     \mathscr{P}^{\prime}    \big)^1_{\mathrm{in}}   \overset{-}{\underset{\omega_{2,-} ( t^{\prime} )}{\not\longleftrightarrow}}           \big(      \mathscr{P}^{\prime}    \big)^2_{\mathrm{out}} \big\}   $}      \big\} }     \bigg\}     \bigg| \mu^{\prime}       \bigg]                             
 \end{align*}

 \begin{align*}
          \gtrsim      \textbf{P} \bigg[         \mathscr{H}      \cdot   \underset{1 \leq T^{\prime} \leq t_1}{\underset{1 \leq T \leq \mathscr{T} }{\prod}}      \textbf{1} \bigg\{                       \frac{\# \big\{                                  T : \lambda \big(    \sigma_{\rho, t } {\tiny \big( x \big)}     \big) = + 1 ,             \textit{$\big\{  \big(     \mathscr{P}^{\prime}    \big)^1_{\mathrm{in}}   \overset{-}{\underset{\omega_{1,-} ( t )}{\longleftrightarrow}}        $ \textit{$         \big(      \mathscr{P}^{\prime}    \big)^1_{\mathrm{out}} \big\}   $},     $\dots$}                              }{ \# \big\{                                                            T^{\prime} : \lambda \big(    \sigma_{\rho, t } {\tiny \big( x \big)}     \big) = + 1 ,        \textit{$\big\{  \big(     \mathscr{P}^{\prime}    \big)^1_{\mathrm{in}}   \overset{-}{\underset{\omega_{1,-} ( t^{\prime} )}{\not\longleftrightarrow}}$}       \textit{$           \big(      \mathscr{P}^{\prime}    \big)^1_{\mathrm{out}} \big\}   $, }     \textit{$\dots$ } }                 \end{align*}
 
 \begin{align*} \frac{       \textit{$\dots$ or                                                  $\big\{  \big(     \mathscr{P}^{\prime}    \big)^2_{\mathrm{in}}   \overset{-}{\underset{\omega_{2,-} ( t )}{\longleftrightarrow}}           \big(      \mathscr{P}^{\prime}    \big)^2_{\mathrm{out}} \big\}   $   }     \big\}      }{\textit{$                                \dots   \big\{  \big(     \mathscr{P}^{\prime}    \big)^2_{\mathrm{in}}     \overset{-}{\underset{\omega_{2,-} ( t^{\prime} )}{\not\longleftrightarrow}}            \big(      \mathscr{P}^{\prime}    \big)^2_{\mathrm{out}} \big\}   $, or } \textit{$\big\{  \big(     \mathscr{P}^{\prime}    \big)^1_{\mathrm{in}}   \overset{-}{\underset{\omega_{2,-} ( t^{\prime} )}{\not\longleftrightarrow}}           \big(      \mathscr{P}^{\prime}    \big)^2_{\mathrm{out}} \big\}   $}      \big\} }     \bigg\}    \bigg| \mu^{\prime}        \bigg]                 
       \gtrsim   C    ,
\end{align*}

 }

 \noindent where $C \equiv C \big( \mathscr{T}^{\prime}_1 , t_1 , {\tiny \big| }  \Sigma {\tiny \big( 0 \big)} {\tiny\big| } , {\tiny\big| }  \Sigma {\tiny \big( \mathscr{T}  \big)} {\tiny\big| }  , {\tiny\big| } \Sigma {\tiny \big( t_1 \big)} {\tiny\big| }  \big) =   \frac{\mathscr{T}^{\prime}}{t_1}      \times {{\tiny \big| }  \Sigma {\tiny \big( 0 \big)} {\tiny\big|^2}} \big/ \big\{ {{\tiny \big| }  \Sigma {\tiny \big( \mathscr{T} \big)} {\tiny\big|} \cdot {\tiny\big|}  \Sigma {\tiny \big( t_1  \big)} {\tiny\big|}   \big\} }   > 0$. Conditionally upon the existence of a graphical representation $\mu^{\prime}$ for which the $D_i$ are set to zero one is interested in the computation of the Radon-Nikodym derivatives,

\begin{itemize}

\item[$\bullet$] \textbf{(1)} \textit{First order Radon-Nikodym derivative of $H {\tiny \big( t , \mathscr{T} \big)}$ relative to $H {\tiny \big( t , t^{\prime} \big)}$ conditioned on $\mu^{\prime}$.} One has that, 

{\small 
\begin{align*}
         \mathscr{I}_1 \equiv     \frac{\big(  \textbf{P} \cdot \textbf{P}^+_{t^{\prime}}     \big)    \big[   H {\tiny \big( t , \mathscr{T} \big)} \big| \mu^{\prime}     \big]      }{\big(  \textbf{P} \cdot \textbf{P}^+_{t^{\prime}}     \big)    \big[  H {\tiny \big( t , t^{\prime} \big)} \big| \mu^{\prime}    \big]    }                                      . \end{align*}

\item[$\bullet$] \textbf{(2)} \textit{Mixed second order Radon-Nikodym derivative of the dependence between $H {\tiny \big( t , \mathscr{T} \big)}$ and $\rho$ relative to $H {\tiny \big( t , t^{\prime} \big)}$ conditioned on $\mu^{\prime}$.} One has that,

  \begin{align*}    \mathscr{I}_2 \equiv   \frac{     \frac{\mathrm{d}}{\mathrm{d } \rho } \big\{   \big(  \textbf{P} \cdot \textbf{P}^+_{t^{\prime}}     \big)   \big[   H {\tiny \big( t , \mathscr{T} \big)} \big| \mu^{\prime}     \big]    \big\}   }{\big(  \textbf{P} \cdot \textbf{P}^+_{t^{\prime}}     \big)   \big[  H {\tiny \big( t , t^{\prime} \big)} \big| \mu^{\prime}    \big]    }                                      .  \end{align*}

\item[$\bullet$] \textbf{(3)} \textit{Mixed third order Radon-Nikodym derivative of the dependence between $H {\tiny \big( t , \mathscr{T} \big)}$ and ${\tiny \big( \rho , t \big)}$ relative to $H {\tiny \big( t , t^{\prime} \big)}$ conditioned on $\mu^{\prime}$.} One has that, 
  
  \begin{align*}     \mathscr{I}_3 \equiv     \frac{ \frac{\mathrm{d}}{\mathrm{d } t }    \big\{ \frac{\mathrm{d}}{\mathrm{d } \rho } \big\{   \big(  \textbf{P} \cdot \textbf{P}^+_{t^{\prime}}     \big)     \big[   H {\tiny \big( t , \mathscr{T} \big)} \big| \mu^{\prime}     \big]    \big\}  \big\}  }{\big(  \textbf{P} \cdot \textbf{P}^+_{t^{\prime}}     \big)      \big[  H {\tiny \big( t , t^{\prime} \big)} \big| \mu^{\prime}    \big]    }                                       .
\end{align*}

\item[$\bullet$] \textbf{(4)} \textit{Mixed second order Radon-Nikodym derivative of $H {\tiny \big( t , \mathscr{T} \big)}$ and ${\tiny \big( \rho , t \big)}$ relative to the dependence of $H {\tiny \big( t , t^{\prime} \big)}$ with $\rho$ conditioned on $\mu^{\prime}$.} One has that, 

 \begin{align*}     \mathscr{I}_4 \equiv    \frac{     \big(  \textbf{P} \cdot \textbf{P}^+_{t^{\prime}}     \big)     \big[   H {\tiny \big( t , \mathscr{T} \big)} \big| \mu^{\prime}     \big]   }{    \frac{\mathrm{d}}{\mathrm{d } \rho } \big\{        \big(  \textbf{P} \cdot \textbf{P}^+_{t^{\prime}}     \big)        \big[  H {\tiny \big( t , t^{\prime} \big)} \big| \mu^{\prime}    \big]  \big\}   }                                       .
\end{align*}

\item[$\bullet$] \textbf{(5)} \textit{Mixed third order Radon-Nikodym derivative of $H {\tiny \big( t , \mathscr{T} \big)}$ and ${\tiny \big( \rho , t \big)}$ relative to the dependence of $H {\tiny \big( t , t^{\prime} \big)}$ with ${\tiny \big( \rho , t \big)}$ conditioned on $\mu^{\prime}$.} One has that,

  \begin{align*}     \mathscr{I}_5 \equiv    \frac{     \big(  \textbf{P} \cdot \textbf{P}^+_{t^{\prime}}     \big)    \big[   H {\tiny \big( t , \mathscr{T} \big)} \big| \mu^{\prime}     \big]   }{    \frac{\mathrm{d}}{\mathrm{d } t }    \big\{ \frac{\mathrm{d}}{\mathrm{d } \rho } \big\{         \big(  \textbf{P} \cdot \textbf{P}^+_{t^{\prime}}     \big)      \big[  H {\tiny \big( t , t^{\prime} \big)} \big| \mu^{\prime}    \big]  \big\} \big\}   }                            .
\end{align*}

\item[$\bullet$] \textbf{(6)} \textit{Mixed third order Radon-Nikodym derivative of the dependence of $H {\tiny \big( t , \mathscr{T} \big)}$ and ${\tiny \big( \rho , t \big)}$ with $\rho$ relative to the dependence of $H {\tiny \big( t , t^{\prime} \big)}$ with ${\tiny \big( \rho , t \big)}$ conditioned on $\mu^{\prime}$.} One has that,

  \begin{align*}     \mathscr{I}_6 \equiv     \frac{   \frac{\mathrm{d}}{\mathrm{d } \rho } \big\{   \big(  \textbf{P} \cdot \textbf{P}^+_{t^{\prime}}     \big)     \big[   H {\tiny \big( t , \mathscr{T} \big)} \big| \mu^{\prime}     \big]  \big\}  }{    \frac{\mathrm{d}}{\mathrm{d } t }    \big\{ \frac{\mathrm{d}}{\mathrm{d } \rho } \big\{         \big(  \textbf{P} \cdot \textbf{P}^+_{t^{\prime}}     \big)     \big[  H {\tiny \big( t , t^{\prime} \big)} \big| \mu^{\prime}    \big]  \big\} \big\}   }                                      . 
\end{align*}

\item[$\bullet$] \textbf{(7)} \textit{Mixed third order Radon-Nikodym derivative of the dependence of $H {\tiny \big( t , \mathscr{T} \big)}$ and ${\tiny \big( \rho , t \big)}$ with ${\tiny \big( \rho , t \big)}$ relative to the dependence of $H {\tiny \big( t , t^{\prime} \big)}$ with ${\tiny \big( \rho , t \big)}$ conditioned on $\mu^{\prime}$.} One has that,

\begin{align*}     \mathscr{I}_7 \equiv    \frac{  \frac{\mathrm{d}}{\mathrm{d } t }    \big\{    \frac{\mathrm{d}}{\mathrm{d } \rho } \big\{   \big(  \textbf{P} \cdot \textbf{P}^+_{t^{\prime}}     \big)     \big[   H {\tiny \big( t , \mathscr{T} \big)} \big| \mu^{\prime}     \big]  \big\} \big\}  }{    \frac{\mathrm{d}}{\mathrm{d } t }    \big\{ \frac{\mathrm{d}}{\mathrm{d } \rho } \big\{         \big(  \textbf{P} \cdot \textbf{P}^+_{t^{\prime}}     \big)      \big[  H {\tiny \big( t , t^{\prime} \big)} \big| \mu^{\prime}    \big]  \big\} \big\}   } .                                 
\end{align*}

}

\end{itemize}

\noindent corresponding to the first, and second order derivatives with to $\rho$ and $t$. Enforcing conditioning on the probabilities of $C {\tiny \big( t  \big)}$ $C {\tiny \big( t , t^{\prime}  \big)}$ on $\mu^{\prime}$ is related to the following statement:

{\small

}

\bigskip

\noindent \textbf{Claim} (\textit{connectivity events between primal petals of the double-petal flower domain do not induce pivotal spins for which connectivity events between dual petals of the double-petal flower domain fail to occur, from changes to $-$ connected components between $\mathscr{F}_{\mathrm{in}}$ and $\mathscr{F}_{\mathrm{out}}$ before $\mathscr{T}$, given the following three sets of conditions}). Related to the objects provided in the statement of the previous \textbf{Lemma} above, one considers the following:

\begin{itemize}

\item[$\bullet$] \textbf{1}: \textit{The ratio of the probabilities of $C {\tiny \big( t, t^{\prime} \big)}$ and $C {\tiny \big( t \big)}$ occurring is not only dependent upon the number of updates up to $t^{\prime}$ but also upon the change in the number of connected components as stated through the mixing property of the bootstrap percolation probability measure}. The up to constants lower bound,

  {\small

 \begin{align*}
      \frac{  \textbf{P}_{t^{\prime}} {\tiny \big[  C {\tiny \big( t, t^{\prime} \big)}  \big]}   }{   \textbf{P}_{t^{\prime}} {\tiny \big[      C {\tiny \big( t \big)}   \big]}      }  \gtrsim      \#  \big\{ \textit{updates} : \lambda \text{ } \textit{updates a spin of a bootstrap percolation configuration that} \\ \textit{does not already have a '$+1$' label between $t$ and $t^{\prime}$}               \big\}             ,
 \end{align*}

 }

\noindent implies,

{\small

\begin{align*}
   \frac{   \big(  \textbf{P} \cdot \textbf{P}^+_{t^{\prime}}     \big)      \big[    {\tiny          C \big( t , t^{\prime} \big)            \big| \mu^{\prime}     }     \big]    }{ \big(  \textbf{P} \cdot \textbf{P}^+_{t^{\prime}}    \big)  \big[    {\tiny          C \big( t \big)      \big| \mu^{\prime}           }     \big]      }   \gtrsim    \big(  \textbf{P} \cdot \textbf{P}^+_{t^{\prime}}     \big)      \big[    {\tiny          C \big( t , t^{\prime} \big)    }       {\tiny \big| }   \mu^{\prime}          \big]  . 
\end{align*}

}

    \item[$\bullet$] \textbf{2}: \textit{The ratio of the derivative of the probabilities of $C {\tiny \big( t, t^{\prime} \big)}$ and $C {\tiny \big( t \big)}$ occurring, given the fact that $\sigma_{\rho} \equiv \textbf{1} \big\{ U < \rho \big\} - \textbf{1} \big\{ U \geq \rho \big\}$ for a uniformly distributed random variable $U \equiv U^x$ corresponding to each site, is related to the number of updates over ${\tiny \big[ t, t^{\prime} \big]}$}. The up to constants lower bound,

  {\small

 \begin{align*}
      \frac{ \frac{\mathrm{d}}{\mathrm{d} \rho} \big\{   \big(  \textbf{P} \cdot \textbf{P}^+_{t^{\prime}}     \big)   {\tiny \big[  C {\tiny \big( t, t^{\prime} \big)}  \big| \mu^{\prime} \big]}       \big\}     }{\frac{\mathrm{d}}{\mathrm{d} \rho}  \big\{ \textbf{P}_{t^{\prime}} {\tiny \big[      C {\tiny \big( t \big)}  \big| \mu^{\prime}  \big]}        \big\}     }  \gtrsim        \big(  \textbf{P} \cdot \textbf{P}^+_{t^{\prime}}     \big)      \big[    {\tiny          C \big( t , t^{\prime} \big)    }       {\tiny \big| }   \mu^{\prime}          \big]        .
 \end{align*}

 }

\noindent implies,

{\small

\begin{align*}
    \frac{ \frac{\mathrm{d}}{\mathrm{d} \rho} \big\{    \big(  \textbf{P} \cdot \textbf{P}^+_{t^{\prime}}     \big)      \big[    {\tiny          C \big( t , t^{\prime} \big)            \big| \mu^{\prime}     }     \big]           \big\}     }{\frac{\mathrm{d}}{\mathrm{d} \rho}  \big\{ \big(  \textbf{P} \cdot \textbf{P}^+_{t^{\prime}}    \big)  \big[    {\tiny          C \big( t \big)         \big| \mu^{\prime}        }     \big]       \big\}     }  \gtrsim   \big(  \textbf{P} \cdot \textbf{P}^+_{t^{\prime}}     \big)      \big[    {\tiny          C \big( t , t^{\prime} \big)    }       {\tiny \big| }   \mu^{\prime}          \big]    . 
\end{align*}

}

\item[$\bullet$] \textbf{3}: \textit{The ratio of the second order derivatives of the probabilities of $C {\tiny \big( t, t^{\prime} \big)}$ and $C {\tiny \big( t \big)}$ occurring is not only dependent upon the previously obtained estimate for the derivative with respect to $\rho$ but also upon time}. The up to constants lower bound,

  {\small

 \begin{align*}
       \frac{ \frac{\mathrm{d}}{\mathrm{d} t}  \big\{ \frac{\mathrm{d}}{\mathrm{d} \rho} \big\{      \textbf{P}_{t^{\prime}} {\tiny \big[      C {\tiny \big( t \big)}   \big| \mu^{\prime} \big]}      \big\}   \big\}   }{\frac{\mathrm{d}}{\mathrm{d} t}  \big\{ \frac{\mathrm{d}}{\mathrm{d} \rho} \big\{    \big(  \textbf{P} \cdot \textbf{P}^+_{t^{\prime}}     \big)    {\tiny \big[  C {\tiny \big( t, t^{\prime} \big)} \big| \mu^{\prime}  \big]}   \big\}   \big\}      }  \gtrsim      \big(  \textbf{P} \cdot \textbf{P}^+_{t^{\prime}}     \big)      \big[    {\tiny          C \big( t , t^{\prime} \big)    }        {\tiny \big| }   \mu^{\prime}          \big]          .
 \end{align*}

 }

\noindent implies,

{\small

\begin{align*}
    \frac{ \frac{\mathrm{d}}{\mathrm{d} t}  \big\{ \frac{\mathrm{d}}{\mathrm{d} \rho} \big\{    \big(  \textbf{P} \cdot \textbf{P}^+_{t^{\prime}}     \big)      \big[    {\tiny          C \big( t , t^{\prime} \big)              \big| \mu^{\prime}   }     \big]           \big\}   \big\}   }{ \frac{\mathrm{d}}{\mathrm{d} t}   \big\{ \frac{\mathrm{d}}{\mathrm{d} \rho}  \big\{ \big(  \textbf{P} \cdot \textbf{P}^+_{t^{\prime}}    \big)  \big[    {\tiny          C \big( t \big)            \big| \mu^{\prime}     }     \big]       \big\}  \big\}    }  \gtrsim      \big(  \textbf{P} \cdot \textbf{P}^+_{t^{\prime}}     \big)      \big[    {\tiny          C \big( t , t^{\prime} \big)    }        {\tiny \big| }   \mu^{\prime}          \big]    . 
\end{align*}

}

\end{itemize}

\begin{figure}[H]
\begin{center}
\includegraphics[width=0.7\columnwidth]{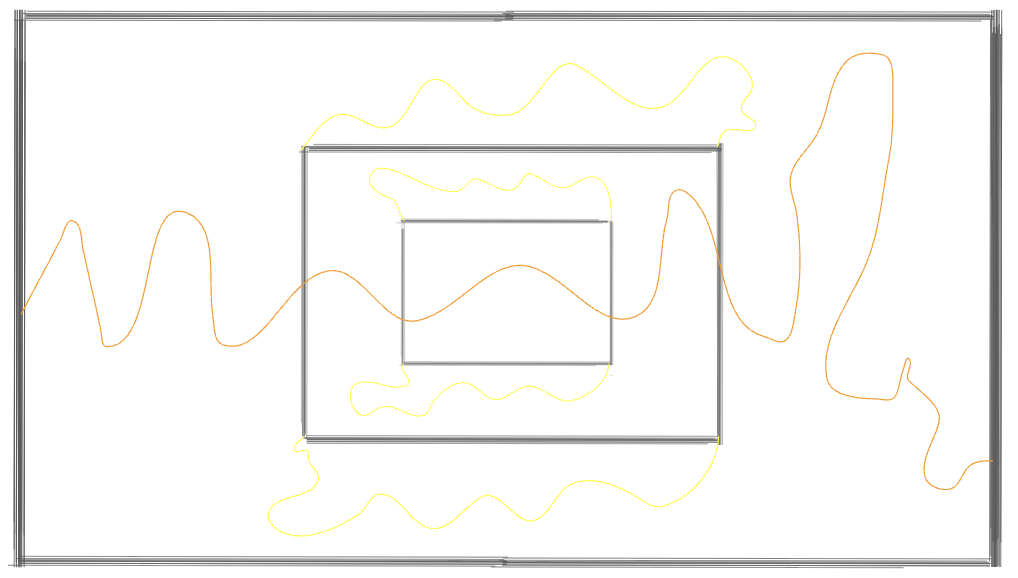}
\end{center}
\caption{\textit{A depiction of the dual petals (highlighted in yellow) of two outer flower domains that are spatially embedded in each other, in addition to a macroscopic connected component (highlighted in orange) which prevents a connectivity event between the dual petals from occurring. The arguments provided above demonstrate several conditions for which $+$ and $-$ connected components can maintain favorable geometric properties conducive to the occurrence of crossing events despite incorporating dependencies from updates of $\lambda$.}}
\end{figure}

\noindent Before demonstrating that the desired claim holds we demonstrate how the estimates for the above Radon-Nikodym derivatives can be used to obtain the desired estimates for \textbf{(1)}-\textbf{(7)} provided above.

\bigskip 

\noindent Denote the double-petal flower domain so that the outer petals $\mathcal{P}^1_{\mathrm{out}}, \big(\mathcal{P}^1_{\mathrm{out}} \big)^{\prime}, \mathcal{P}^2_{\mathrm{out}}, \big(\mathcal{P}^2_{\mathrm{out}} \big)^{\prime}$, are contained within the interior of $\mathscr{F}_{\mathrm{out}}$ while the inner petals $\mathcal{P}^1_{\mathrm{in}}, \big(\mathcal{P}^1_{\mathrm{in}} \big)^{\prime}, \mathcal{P}^2_{\mathrm{in}}, \big(\mathcal{P}^2_{\mathrm{in}} \big)^{\prime}$, are contained within the intersection of $\mathscr{F}^c_{\mathrm{in}}$ with $\mathscr{F}_{\mathrm{out}}$. Necessarily the fact that the primal (resp. dual) petals, $\mathcal{P}^1_{\mathrm{out}}, \mathcal{P}^2_{\mathrm{out}}$ (resp. $\big(\mathcal{P}^1_{\mathrm{out}} \big)^{\prime}, \big(\mathcal{P}^2_{\mathrm{out}} \big)^{\prime}$) are situated outside of the primal (resp. dual) petals, $\mathscr{P}^1_{\mathrm{in}}, \mathscr{P}^3_{\mathrm{in}}$ (resp. $\big( \mathscr{P}^1_{\mathrm{in}} \big)^{\prime}, \big( \mathscr{P}^3_{\mathrm{in}}\big)^{\prime}$) of $\mathscr{F}_{\mathrm{in}}$ and inside of the primal (resp. dual) petals,  $\mathscr{P}^1_{\mathrm{out}}, \mathscr{P}^3_{\mathrm{out}}$ (resp. $\big( \mathscr{P}^1_{\mathrm{out}} \big)^{\prime}, \big( \mathscr{P}^3_{\mathrm{out}}\big)^{\prime}$) of $\mathscr{F}_{\mathrm{out}}$ implies,

 {\small
 
\begin{align*}
    \big(  \textbf{P} \cdot \textbf{P}^+_{t^{\prime}}     \big)   \big[   H {\tiny \big( t , \mathscr{T} \big)} \big| \mu^{\prime}     \big]   \gtrsim    \big(  \textbf{P} \cdot \textbf{P}^+_{t^{\prime}}     \big)   \big[   H {\tiny \big( t , \mathscr{T}_1  \big)} \big| \mu^{\prime}     \big]  \cdot  \big(  \textbf{P} \cdot \textbf{P}^+_{t^{\prime}}     \big)   \big[   H {\tiny \big( \mathscr{T}_2  , \mathscr{T} \big)}   {\tiny \big| }  \mu^{\prime}     \big]  \\ \equiv      \big(  \textbf{P} \cdot \textbf{P}^+_{t^{\prime}}     \big)   \big[   H {\tiny \big( t , \mathscr{T}_1  {\tiny \big( \mathscr{F}_{\mathrm{in}} \big)} \big)} \big| \mu^{\prime}     \big]  \cdot  \big(  \textbf{P} \cdot \textbf{P}^+_{t^{\prime}}     \big)   \big[   H {\tiny \big( \mathscr{T}_2  {\tiny \big( \mathscr{F}_{\mathrm{in}} \big)}    , \mathscr{T}  {\tiny \big( \mathscr{F}_{\mathrm{out}} \big)}   \big)}   {\tiny \big| }  \mu^{\prime}     \big]    ,
\end{align*}

 }

\noindent for the stopping times,

{\small

\begin{align*}
\mathscr{T}_1 \equiv \underset{t < \mathscr{T} < T}{\mathrm{inf}} \big\{ t :  \mathrm{Rev}_t  {\tiny \big\{ }  v : v \in      \mathcal{P}^1_{\mathrm{in}} \cup \mathcal{P}^2_{\mathrm{in}}, \text{ } \textit{or } v \in {\tiny \big(} \mathcal{P}^1_{\mathrm{in}} {\tiny\big)}^{\prime} \cup  {\tiny \big( } \mathcal{P}^2_{\mathrm{in}} {\tiny\big)}^{\prime}   {\tiny \big\} }  \text{ } \textit{with strictly positive probability} \big\} ,  \end{align*}

  \begin{align*} \mathscr{T}_2 \equiv \underset{  t  < T}{\mathrm{inf}} \big\{ t :  \mathrm{Rev}_t  {\tiny \big\{ } v : v \in       \mathcal{P}^1_{\mathrm{out}} \cup  \mathcal{P}^2_{\mathrm{out}}, \text{ } \textit{or } v \in {\tiny \big( } \mathcal{P}^1_{\mathrm{out}} {\tiny \big)}^{\prime} \cup  {\tiny \big( }\mathcal{P}^2_{\mathrm{out}} {\tiny \big)}^{\prime}  {\tiny \big\}}  \text{ } \textit{with strictly positive probability}   \big\} 
\end{align*}
}

\noindent associated with the exploration (and hence revealment) of the primal (resp. dual) petals of $\mathscr{F}_{\mathrm{in}}$ and of $\mathscr{F}_{\mathrm{out}}$. By construction of,

{\small
\begin{align*}
\bigg(  \big(     \mathcal{P}^1_{\mathrm{out}}, \big(\mathcal{P}^1_{\mathrm{out}} \big)^{\prime}, \mathcal{P}^2_{\mathrm{out}}, \big(\mathcal{P}^2_{\mathrm{out}} \big)^{\prime}     \big) , \big(   \mathcal{P}^1_{\mathrm{in}}, \big(\mathcal{P}^1_{\mathrm{in}} \big)^{\prime}, \mathcal{P}^2_{\mathrm{in}}, \big(\mathcal{P}^2_{\mathrm{in}} \big)^{\prime}       \big)   \bigg) \equiv \big( \mathcal{F}_{\mathrm{out}}  , \mathcal{F}_{\mathrm{in}} \big) , 
\end{align*}
}

\noindent one has,

{\small

\begin{align*}
\big(  \textbf{P} \cdot \textbf{P}^+_{t^{\prime}}     \big)   \big[   H {\tiny \big( t , \mathscr{T} \big)} \big| \mu^{\prime}     \big]           \gtrsim  \big(  \textbf{P} \cdot \textbf{P}^+_{t^{\prime}}     \big)    \big[   H {\tiny \big( t , t^{\prime} \big)} \big| \mu^{\prime}     \big]   \cdot  \big(  \textbf{P} \cdot \textbf{P}^+_{t^{\prime}}     \big)     \big[   H {\tiny \big( t^{\prime} , \mathscr{T} \big)}   {\tiny \big| }  \mu^{\prime}     \big]  \gtrsim                                                      \big(  \textbf{P} \cdot \textbf{P}^+_{t^{\prime}}     \big)     \big[   H {\tiny \big( t , t^{\prime} \big)} {\tiny \big| }  \mu^{\prime}     \big] \\ \equiv                                 \big(  \textbf{P} \cdot \textbf{P}^+_{t^{\prime}}     \big)     \big[   H {\tiny \big( t {\tiny \big( \mathscr{F}_{\mathrm{in}} \big)} , t^{\prime} {\tiny \big( \mathscr{F}_{\mathrm{out}} \big)} \big)} {\tiny \big| }  \mu^{\prime}     \big]  ,
\end{align*}

}

\noindent corresponding to $\textbf{(1)}$,

{\small

\begin{align*}
      \frac{\mathrm{d}}{\mathrm{d } \rho } \big\{    \big(  \textbf{P} \cdot \textbf{P}^+_{t^{\prime}}     \big)   \big[   H {\tiny \big( t , \mathscr{T} \big)} \big| \mu^{\prime}     \big]    \big\}        \gtrsim        \frac{\mathrm{d}}{\mathrm{d } \rho } \big\{   \big(  \textbf{P} \cdot \textbf{P}^+_{t^{\prime}}     \big)   \big[   H {\tiny \big( t , t^{\prime} \big)} \big| \mu^{\prime}     \big]    \big\}           \cdot       \big(  \textbf{P} \cdot \textbf{P}^+_{t^{\prime}}     \big)    \big[   H {\tiny \big( t^{\prime} , \mathscr{T} \big)} \big| \mu^{\prime}     \big]      \end{align*}

 \begin{align*} \gtrsim    \big(  \textbf{P} \cdot \textbf{P}^+_{t^{\prime}}     \big)     \big[        H {\tiny \big( t , t^{\prime} \big)}     {\tiny \big| }   \mu^{\prime}  \big] \equiv                                 \big(  \textbf{P} \cdot \textbf{P}^+_{t^{\prime}}     \big)     \big[   H {\tiny \big( t {\tiny \big( \mathscr{F}_{\mathrm{in}} \big)} , t^{\prime} {\tiny \big( \mathscr{F}_{\mathrm{out}} \big)} \big)} {\tiny \big| }  \mu^{\prime}     \big]    ,
\end{align*}

}

\noindent corresponding to $\textbf{(2)}$, 

{\small

\begin{align*}
     \frac{\mathrm{d}}{\mathrm{d } t }    \big\{ \frac{\mathrm{d}}{\mathrm{d } \rho } \big\{   \big(  \textbf{P} \cdot \textbf{P}^+_{t^{\prime}}     \big)   \big[   H {\tiny \big( t , \mathscr{T} \big)} \big| \mu^{\prime}     \big]    \big\}  \big\}     \gtrsim      \frac{\mathrm{d}}{\mathrm{d } t }    \big\{ \frac{\mathrm{d}}{\mathrm{d } \rho } \big\{   \big(  \textbf{P} \cdot \textbf{P}^+_{t^{\prime}}     \big)   \big[   H {\tiny \big( t , t^{\prime} \big)} \big| \mu^{\prime}     \big]    \big\}  \big\}   \cdot      \big(  \textbf{P} \cdot \textbf{P}^+_{t^{\prime}}     \big)    \big[   H {\tiny \big( t^{\prime} , \mathscr{T} \big)} \big| \mu^{\prime}     \big]           \end{align*}

 \begin{align*} \gtrsim     \big(  \textbf{P} \cdot \textbf{P}^+_{t^{\prime}}     \big)     \big[      H {\tiny \big( t , t^{\prime} \big)}     {\tiny \big| }  \mu^{\prime}   \big]  \equiv                                 \big(  \textbf{P} \cdot \textbf{P}^+_{t^{\prime}}     \big)     \big[   H {\tiny \big( t {\tiny \big( \mathscr{F}_{\mathrm{in}} \big)} , t^{\prime} {\tiny \big( \mathscr{F}_{\mathrm{out}} \big)} \big)} {\tiny \big| }  \mu^{\prime}     \big]    ,
\end{align*}

}

\noindent corresponding to $\textbf{(3)}$,  

{\small

\begin{align*}
     \big(  \textbf{P} \cdot \textbf{P}^+_{t^{\prime}}     \big)    \big[   H {\tiny \big( t , \mathscr{T} \big)} \big| \mu^{\prime}     \big]      \gtrsim  \big(  \textbf{P} \cdot \textbf{P}^+_{t^{\prime}}     \big)   \big[   H {\tiny \big( t , t^{\prime} \big)} \big| \mu^{\prime}     \big]  \cdot   \big(  \textbf{P} \cdot \textbf{P}^+_{t^{\prime}}     \big)    \big[   H {\tiny \big( t^{\prime} , \mathscr{T} \big)} \big| \mu^{\prime}     \big]   \gtrsim      \big(  \textbf{P} \cdot \textbf{P}^+_{t^{\prime}}     \big)     \big[    H {\tiny \big( t , t^{\prime} \big)}     {\tiny \big| }   \mu^{\prime}  \big]  \\ \equiv                                 \big(  \textbf{P} \cdot \textbf{P}^+_{t^{\prime}}     \big)     \big[   H {\tiny \big( t {\tiny \big( \mathscr{F}_{\mathrm{in}} \big)} , t^{\prime} {\tiny \big( \mathscr{F}_{\mathrm{out}} \big)} \big)} {\tiny \big| }  \mu^{\prime}     \big]   ,
\end{align*}

}

\noindent corresponding to $\textbf{(4)}$, 

{\small

\begin{align*}
\big(  \textbf{P} \cdot \textbf{P}^+_{t^{\prime}}     \big)    \big[   H {\tiny \big( t , \mathscr{T} \big)} \big| \mu^{\prime}     \big]    \gtrsim   \big(  \textbf{P} \cdot \textbf{P}^+_{t^{\prime}}     \big)    \big[   H {\tiny \big( t , t^{\prime} \big)} \big| \mu^{\prime}     \big]  \cdot   \big(  \textbf{P} \cdot \textbf{P}^+_{t^{\prime}}     \big)   \big[   H {\tiny \big( t^{\prime} , \mathscr{T} \big)} \big| \mu^{\prime}     \big]    \gtrsim      \big(  \textbf{P} \cdot \textbf{P}^+_{t^{\prime}}     \big)     \big[   H {\tiny \big( t , t^{\prime} \big)}    {\tiny \big| }   \mu^{\prime}    \big] \\ \equiv                                 \big(  \textbf{P} \cdot \textbf{P}^+_{t^{\prime}}     \big)     \big[   H {\tiny \big( t {\tiny \big( \mathscr{F}_{\mathrm{in}} \big)} , t^{\prime} {\tiny \big( \mathscr{F}_{\mathrm{out}} \big)} \big)} {\tiny \big| }  \mu^{\prime}     \big]   ,
\end{align*}

}

\noindent corresponding to $\textbf{(5)}$, 

{\small

\begin{align*}
      \frac{\mathrm{d}}{\mathrm{d } \rho } \big\{   \big(  \textbf{P} \cdot \textbf{P}^+_{t^{\prime}}     \big)    \big[   H {\tiny \big( t , \mathscr{T} \big)} \big| \mu^{\prime}     \big]  \big\}    \gtrsim      \big(  \textbf{P} \cdot \textbf{P}^+_{t^{\prime}}     \big)     \big[     H {\tiny \big( t , \mathscr{T} \big)}     {\tiny \big| }   \mu^{\prime}  \big]  \equiv \big(  \textbf{P} \cdot \textbf{P}^+_{t^{\prime}}     \big)     \big[     H {\tiny \big( t {\tiny \big( \mathscr{F}_{\mathrm{in}} \big)} , \mathscr{T} {\tiny \big( \mathscr{F}_{\mathrm{out}} \big)} \big)}     {\tiny \big| }   \mu^{\prime}  \big]    ,
\end{align*}

}

\noindent corresponding to $\textbf{(6)}$ and,

{\small

\begin{align*}
        \frac{\mathrm{d}}{\mathrm{d } t }    \big\{    \frac{\mathrm{d}}{\mathrm{d } \rho } \big\{   \big(  \textbf{P} \cdot \textbf{P}^+_{t^{\prime}}     \big)    \big[   H {\tiny \big( t , \mathscr{T} \big)} \big| \mu^{\prime}     \big]  \big\} \big\}    \gtrsim      \big(  \textbf{P} \cdot \textbf{P}^+_{t^{\prime}}     \big)     \big[   H {\tiny \big( t , \mathscr{T} \big)}       {\tiny \big| }  \mu^{\prime}   \big]   \equiv \big(  \textbf{P} \cdot \textbf{P}^+_{t^{\prime}}     \big)     \big[     H {\tiny \big( t {\tiny \big( \mathscr{F}_{\mathrm{in}} \big)} , \mathscr{T} {\tiny \big( \mathscr{F}_{\mathrm{out}} \big)} \big)}     {\tiny \big| }   \mu^{\prime}  \big]  ,
\end{align*}

}

\noindent corresponding to $\textbf{(7)}$.

\bigskip 

\noindent \textit{Proof of Claim}. To demonstrate that each of the three above to constants lower bounds holds by direct computation observe,

{\small

\begin{align*}
   \frac{   \big(  \textbf{P} \cdot \textbf{P}^+_{t^{\prime}}     \big)      \big[    {\tiny          C \big( t , t^{\prime} \big)              \big| \mu^{\prime}   }     \big]    }{ \big(  \textbf{P} \cdot \textbf{P}^+_{t^{\prime}}    \big)  \big[    {\tiny          C \big( t \big)       \big| \mu^{\prime}         }     \big]      }   \gtrsim   \frac{ \textbf{P}^+_{t^{\prime}}     \big[    {\tiny          C \big( t , t^{\prime} \big)       \big| \mu^{\prime}         }     \big]         }{ \textbf{P}^+_{t}   \big[    {\tiny          C \big( t \big)       \big| \mu^{\prime}         }     \big]       }         -  \frac{ \textbf{P}^+_{t}    \big[    {\tiny          C \big( t  \big)    \big| \mu^{\prime}            }     \big]         }{  \textbf{P}^+_{t^{\prime}} \big[    {\tiny          C \big( t , t^{\prime}  \big)     \big| \mu^{\prime}           }     \big]      }      \gtrsim            \frac{ \textbf{P}^+_{t^{\prime}}     \big[    {\tiny          C \big( t , t^{\prime} \big)      \big| \mu^{\prime}          }     \big]         }{ \textbf{P}^+_{t}   \big[    {\tiny          C \big( t \big)    \big| \mu^{\prime}            }     \big]       }   \end{align*}

 \begin{align*} -   \frac{ \textbf{P}^+_{t}    \big[    {\tiny          C \big( t \big)        \big| \mu^{\prime}        }     \big]         }{  \textbf{P}^+_{t}   \big[    {\tiny          C \big( t \big)    \big| \mu^{\prime}            }     \big]       }     \gtrsim                                              \textbf{P}^+_{t}    \big[    {\tiny          C \big( t , t^{\prime} \big)     }           {\tiny \big| }  \mu^{\prime}      \big]    
\end{align*}

}

\noindent corresponding to the first estimate,

{\small

\begin{align*}
    \frac{ \frac{\mathrm{d}}{\mathrm{d} \rho} \big\{    \big(  \textbf{P} \cdot \textbf{P}^+_{t^{\prime}}     \big)      \big[    {\tiny          C \big( t , t^{\prime} \big)              \big| \mu^{\prime}   }     \big]           \big\}     }{\frac{\mathrm{d}}{\mathrm{d} \rho}  \big\{ \big(  \textbf{P} \cdot \textbf{P}^+_{t^{\prime}}    \big)  \big[    {\tiny          C \big( t \big)         \big| \mu^{\prime}        }     \big]       \big\}     }  \gtrsim    \frac{ \frac{\mathrm{d}}{\mathrm{d} \rho} \big\{  \textbf{P}^+_{t^{\prime}}     \big[    {\tiny          C \big( t , t^{\prime} \big)           \big| \mu^{\prime}     }     \big]      \big\}    }{ \frac{\mathrm{d}}{\mathrm{d} \rho}  \big\{ \textbf{P}^+_{t^{\prime}} \big[    {\tiny          C \big( t , t^{\prime}  \big)      \big| \mu^{\prime}          }     \big]   - \textbf{P}^+_{t}   \big[    {\tiny          C \big( t \big)         \big| \mu^{\prime}       }     \big]   \big\}     }  \end{align*}

 \begin{align*} -  \frac{  \frac{\mathrm{d}}{\mathrm{d} \rho} \big\{ \textbf{P}^+_{t}    \big[     {\tiny          C \big( t \big)    \big| \mu^{\prime}            }        \big]       \big\}   }{ \frac{\mathrm{d}}{\mathrm{d} \rho}  \big\{ \textbf{P}^+_{t^{\prime}} \big[    {\tiny          C \big( t , t^{\prime}  \big)      \big| \mu^{\prime}          }     \big]   - \textbf{P}^+_{t}   \big[    {\tiny          C \big( t \big)         \big| \mu^{\prime}       }     \big]   \big\}      }            \end{align*}
    
    \begin{align*} \gtrsim   \frac{ \frac{\mathrm{d}}{\mathrm{d} \rho} \big\{  \textbf{P}^+_{t^{\prime}}     \big[    {\tiny          C \big( t , t^{\prime} \big)  \big| \mu^{\prime}              }     \big]      \big\}    }{ \frac{\mathrm{d}}{\mathrm{d} \rho}  \big\{ \textbf{P}^+_{t^{\prime}} \big[    {\tiny          C \big( t , t^{\prime}  \big)                \big| \mu^{\prime} }     \big]   - \textbf{P}^+_{t}   \big[    {\tiny          C \big( t \big)    \big| \mu^{\prime}            }     \big]   \big\}     }  -  \frac{  \frac{\mathrm{d}}{\mathrm{d} \rho} \big\{ \textbf{P}^+_{t}    \big[    {\tiny          C \big( t  \big)    \big| \mu^{\prime}            }     \big]       \big\}   }{  \frac{\mathrm{d}}{\mathrm{d} \rho}  \big\{ \textbf{P}^+_{t^{\prime}} \big[    {\tiny          C \big( t , t^{\prime} \big)      \big| \mu^{\prime}          }     \big]   - \textbf{P}^+_{t}   \big[    {\tiny          C \big( t \big)       \big| \mu^{\prime}          }     \big]      \big\}  }           
\end{align*} 

 \begin{align*}    \gtrsim              \frac{   \textbf{P}^+_{t^{\prime}}     \big[  \frac{\mathrm{d}}{\mathrm{d} \rho}   {\tiny          C \big( t , t^{\prime} \big)       \big| \mu^{\prime}         }     \big]        }{ \frac{\mathrm{d}}{\mathrm{d} \rho}  \big\{ \textbf{P}^+_{t^{\prime}} \big[    {\tiny          C \big( t , t^{\prime}  \big)     \big| \mu^{\prime}           }     \big]   - \textbf{P}^+_{t}   \big[    {\tiny          C \big( t \big)        \big| \mu^{\prime}        }     \big]   \big\}     }  -  \frac{  \textbf{P}^+_{t}    \big[   \frac{\mathrm{d}}{\mathrm{d} \rho}   {\tiny          C \big( t  \big)      \big| \mu^{\prime}            }     \big]       }{  \frac{\mathrm{d}}{\mathrm{d} \rho}  \big\{ \textbf{P}^+_{t^{\prime}} \big[    {\tiny          C \big( t , t^{\prime} \big)     \big| \mu^{\prime}           }     \big]   - \textbf{P}^+_{t}   \big[    {\tiny          C \big( t \big)      \big| \mu^{\prime}           }     \big]      \big\}  }                                                             
\end{align*}

 \begin{align*}    \gtrsim              \frac{   \textbf{P}^+_{t^{\prime}}     \big[  \frac{\mathrm{d}}{\mathrm{d} \rho}   {\tiny          C \big( t , t^{\prime} \big)       \big| \mu^{\prime}         }     \big]        }{ \frac{\mathrm{d}}{\mathrm{d} \rho}  \big\{ \textbf{P}^+_{t^{\prime}} \big[    {\tiny          C \big( t , t^{\prime}  \big)     \big| \mu^{\prime}           }     \big]    \big\}     }  -  \frac{  \textbf{P}^+_{t}    \big[   \frac{\mathrm{d}}{\mathrm{d} \rho}   {\tiny          C \big( t  \big)      \big| \mu^{\prime}            }     \big]       }{  \frac{\mathrm{d}}{\mathrm{d} \rho}  \big\{ \textbf{P}^+_{t^{\prime}} \big[    {\tiny          C \big( t , t^{\prime} \big)     \big| \mu^{\prime}           }     \big]       \big\}  }     \gtrsim     \textbf{P}^+_{t}   \big[    {\tiny          C \big( t \big)      \big| \mu^{\prime}           }     \big]             , 
\end{align*}

}

\noindent corresponding to the second estimate and, 

{\small

\begin{align*}
    \frac{ \frac{\mathrm{d}}{\mathrm{d} t}  \big\{ \frac{\mathrm{d}}{\mathrm{d} \rho} \big\{    \big(  \textbf{P} \cdot \textbf{P}^+_{t^{\prime}}     \big)      \big[    {\tiny          C \big( t , t^{\prime} \big)             \big| \mu^{\prime}    }     \big]           \big\}   \big\}   }{ \frac{\mathrm{d}}{\mathrm{d} t}   \big\{ \frac{\mathrm{d}}{\mathrm{d} \rho}  \big\{ \big(  \textbf{P} \cdot \textbf{P}^+_{t^{\prime}}    \big)  \big[    {\tiny          C \big( t \big)        \big| \mu^{\prime}         }     \big]       \big\}  \big\}    }  \gtrsim       \frac{ \frac{\mathrm{d}}{\mathrm{d} t}  \big\{  \frac{\mathrm{d}}{\mathrm{d} \rho} \big\{  \textbf{P}^+_{t^{\prime}}     \big[    {\tiny          C \big( t , t^{\prime} \big)              \big| \mu^{\prime}  }     \big]      \big\}  \big\}   }{ \frac{\mathrm{d}}{\mathrm{d} t}  \big\{ \frac{\mathrm{d}}{\mathrm{d} \rho}  \big\{ \textbf{P}^+_{t^{\prime}} \big[    {\tiny          C \big( t \big)      \big| \mu^{\prime}          }     \big]   - \textbf{P}^+_{t}   \big[    {\tiny          C \big( t \big)        \big| \mu^{\prime}         }     \big]   \big\}   \big\}   }  -  \frac{  \frac{\mathrm{d}}{\mathrm{d} t}  \big\{  \frac{\mathrm{d}}{\mathrm{d} \rho} \big\{ \textbf{P}^+_{t}    \big[    {\tiny          C \big( t , t^{\prime} \big)     \big| \mu^{\prime}           }     \big]       \big\}  \big\}  }{  \frac{\mathrm{d}}{\mathrm{d} t}  \big\{  \frac{\mathrm{d}}{\mathrm{d} \rho}  \big\{ \textbf{P}^+_{t^{\prime}} \big[   {\tiny          C \big( t \big)    \big| \mu^{\prime}            }        \big]    \big\} \big\}  }   \end{align*}

   \begin{align*} \gtrsim   \frac{ \frac{\mathrm{d}}{\mathrm{d} t}  \big\{  \frac{\mathrm{d}}{\mathrm{d} \rho} \big\{  \textbf{P}^+_{t^{\prime}}     \big[    {\tiny          C \big( t , t^{\prime} \big)     \big| \mu^{\prime}            }     \big]      \big\}  \big\}   }{ \frac{\mathrm{d}}{\mathrm{d} t}  \big\{ \frac{\mathrm{d}}{\mathrm{d} \rho}  \big\{ \textbf{P}^+_{t^{\prime}} \big[    {\tiny          C \big( t \big)     \big| \mu^{\prime}           }     \big]   - \textbf{P}^+_{t}   \big[    {\tiny          C \big( t \big)     \big| \mu^{\prime}            }     \big]   \big\}   \big\}   }  -  \frac{  \frac{\mathrm{d}}{\mathrm{d} t}  \big\{  \frac{\mathrm{d}}{\mathrm{d} \rho} \big\{ \textbf{P}^+_{t}    \big[    {\tiny          C \big( t \big)    \big| \mu^{\prime}            }        \big]       \big\}  \big\}  }{  \frac{\mathrm{d}}{\mathrm{d} t}  \big\{  \frac{\mathrm{d}}{\mathrm{d} \rho}  \big\{ \textbf{P}^+_{t^{\prime}} \big[    {\tiny          C \big( t \big)           \big| \mu^{\prime}     }     \big]   - \textbf{P}^+_{t}   \big[    {\tiny          C \big( t \big)   \big| \mu^{\prime}             }     \big]      \big\} \big\}  }  
\end{align*}

   \begin{align*} \gtrsim   \frac{ \frac{\mathrm{d}}{\mathrm{d} t}  \big\{  \frac{\mathrm{d}}{\mathrm{d} \rho} \big\{  \textbf{P}^+_{t^{\prime}}     \big[    {\tiny          C \big( t , t^{\prime} \big)     \big| \mu^{\prime}            }     \big]      \big\}  \big\}   }{ \frac{\mathrm{d}}{\mathrm{d} t}  \big\{ \frac{\mathrm{d}}{\mathrm{d} \rho}  \big\{ \textbf{P}^+_{t^{\prime}} \big[    {\tiny          C \big( t \big)     \big| \mu^{\prime}           }     \big]    \big\}   \big\}   }  -  \frac{  \frac{\mathrm{d}}{\mathrm{d} t}  \big\{  \frac{\mathrm{d}}{\mathrm{d} \rho} \big\{ \textbf{P}^+_{t}    \big[    {\tiny          C \big( t \big)    \big| \mu^{\prime}            }         \big]       \big\}  \big\}  }{  \frac{\mathrm{d}}{\mathrm{d} t}  \big\{  \frac{\mathrm{d}}{\mathrm{d} \rho}  \big\{ \textbf{P}^+_{t^{\prime}} \big[    {\tiny          C \big( t \big)           \big| \mu^{\prime}     }     \big]      \big\} \big\}  }      \gtrsim            \textbf{P}^+_{t}    \big[    {\tiny          C \big( t , t^{\prime} \big)     }           {\tiny \big| } \mu^{\prime}      \big]    .                         
\end{align*}

}

\noindent from which we conclude the argument. \boxed{}

\bigskip

\noindent We demonstrate how the above up to constants estimates for various Radon-Nikodym derivatives can be used to obtain the desired estimate for quasimultiplicativity of crossing probabilities in the bootstrap percolation setting. Denoting,

{\small

\begin{align*}
  P_{1,2}  \equiv  \frac{  \textbf{P}_{t^{\prime}} {\tiny \big[  C {\tiny \big( t, t^{\prime} \big)} \big| \mu^{\prime}   \big]}   }{   \textbf{P}_{t^{\prime}} {\tiny \big[      C {\tiny \big( t \big)}  \big| \mu^{\prime}  \big]}      }    ,
\end{align*}

\begin{align*}
    \mathscr{I} \equiv \underset{1 \leq j \leq 7}{\prod} \mathscr{I}_j    ,
\end{align*} 

\begin{align*}
      \mathscr{I}^{\prime} \equiv     \mathrm{inf}   \underset{1 \leq j \leq 7}{\prod} \mathscr{I}_j       ,
\end{align*}

}

\noindent for short incorporating the previously obtained lower bounds for the Radon-Nikodym derivatives implies the desired lower bound on the mixing rate, as,

{\small \begin{align*}
   \Delta^{\mathrm{EP}} {\tiny \big( r , R \big) } \equiv \Delta_{t} {\tiny \big( r , R \big)}  \gtrsim       P_{1,2} \cdot  \mathscr{I}   \cdot     \textbf{P}^+_{t^{\prime}}     \big[                       C {\tiny \big( t , \mathscr{T} \big) \big| \mu^{\prime} } \big]    \textbf{P}^+_{t^{\prime}}     \big[                     \big( \big(  {\tiny  \big( \mathscr{P}_1 \big)^{\prime}_{\mathrm{in}}}  , \cdots {\tiny \big(  \mathscr{P}_4 \big)^{\prime}_{\mathrm{in}}} \big) , \big(  {\tiny  \big( \mathscr{P}_1 \big)^{\prime}_{\mathrm{out}}}                , \end{align*}

   \begin{align*} \cdots {\tiny \big(  \mathscr{P}_4 \big)^{\prime}_{\mathrm{out}}} \big) \big) \equiv \big( \mathscr{F}_{\mathrm{in}} , \mathscr{F}_{\mathrm{out}} \big)    \text{ } \textit{exists}           \big| \mu^{\prime}           \big] 
\end{align*}

 \begin{align*} \gtrsim         P_{1,2}   \cdot      \mathscr{I}^{\prime}           \cdot   \big(  \textbf{P} \cdot \textbf{P}^+_{t^{\prime}}     \big)   \big[                       C {\tiny \big( t , \mathscr{T} \big)}      \big]    \big(  \textbf{P} \cdot \textbf{P}^+_{t^{\prime}}     \big)   \big[                     \big( \big(  {\tiny  \big( \mathscr{P}_1 \big)^{\prime}_{\mathrm{in}}}  , \cdots {\tiny \big(  \mathscr{P}_4 \big)^{\prime}_{\mathrm{in}}} \big) , \big(  {\tiny  \big( \mathscr{P}_1 \big)^{\prime}_{\mathrm{out}}}          , \cdots {\tiny \big(  \mathscr{P}_4 \big)^{\prime}_{\mathrm{out}}} \big) \big)   \text{ } \textit{exists}                 \big| \mu^{\prime}           \big] \end{align*}

 \begin{align*} \overset{(*)}{\gtrsim}   P_{1,2}  \cdot     \underset{x_2 \in \Lambda_R}{\underset{x_1 \in \Lambda_r}{\sum}} \mathrm{Inf}{\tiny \big[ x_2 , \mathscr{C} {\tiny \big( \mathscr{D} {\tiny \big( R  \big)}  , \lambda \big)}   \big| \mu^{\prime} \big]}    \big/ \mathrm{Inf}{\tiny \big[ x_1   , \mathscr{C} {\tiny \big( \mathscr{D} {\tiny \big( r \big)}  , \lambda \big)}   \big| \mu^{\prime}  \big]}             \cdot      \mathscr{I}^{\prime}             \cdot    \big(  \textbf{P} \cdot \textbf{P}^+_{t^{\prime}}     \big)   \big[                       C {\tiny \big( t , \mathscr{T} \big)}   \big| \mu^{\prime}    \big]                                               
\end{align*} 

\begin{align*} \times   \big(  \textbf{P} \cdot \textbf{P}^+_{t^{\prime}}     \big)   \big[                     \big( \big(  {\tiny  \big( \mathscr{P}_1 \big)^{\prime}_{\mathrm{in}}}  ,                \cdots                        {\tiny \big(  \mathscr{P}_4 \big)^{\prime}_{\mathrm{in}}} \big) ,                        \big(  {\tiny  \big( \mathscr{P}_1 \big)^{\prime}_{\mathrm{out}}}  ,                \cdots {\tiny \big(  \mathscr{P}_4 \big)^{\prime}_{\mathrm{out}}} \big) \big)   \text{ } \textit{exists}      \big| \mu^{\prime}                      \big] \end{align*}

\begin{align*}
 \asymp \big( t^{\prime} \big/ t \big) \cdot     \underset{x_2 \in \Lambda_R}{\underset{x_1 \in \Lambda_r}{\sum}} \mathrm{Inf}{\tiny \big[ x_2 , \mathscr{C} {\tiny \big( \mathscr{D} {\tiny \big( R  \big)}  , \lambda \big)}   \big| \mu^{\prime} \big]}    \big/ \mathrm{Inf}{\tiny \big[ x_1   , \mathscr{C} {\tiny \big( \mathscr{D} {\tiny \big( r \big)}  , \lambda \big)}   \big| \mu^{\prime}  \big]}                                              
\end{align*}

\begin{align*}
 \asymp \big( t^{\prime} \big/ t \big)^{\epsilon} \cdot                \underset{x_2 \in \Lambda_R}{\underset{x_1 \in \Lambda_r}{\sum}} \mathrm{Inf}{\tiny \big[ x_2 , \mathscr{C} {\tiny \big( \mathscr{D} {\tiny \big( R  \big)}  , \lambda \big)}   \big| \mu^{\prime} \big]}    \big/ \mathrm{Inf}{\tiny \big[ x_1   , \mathscr{C} {\tiny \big( \mathscr{D} {\tiny \big( r \big)}  , \lambda \big)}   \big| \mu^{\prime}  \big]}                             
\end{align*}

\begin{align*}
 \asymp \big( R \big/ r \big)^{\epsilon} \cdot  \underset{x_2 \in \Lambda_R}{\underset{x_1 \in \Lambda_r}{\sum}} \mathrm{Inf}{\tiny \big[ x_2 , \mathscr{C} {\tiny \big( \mathscr{D} {\tiny \big( R  \big)}  , \lambda \big)}   \big| \mu^{\prime} \big]}    \big/ \mathrm{Inf}{\tiny \big[ x_1   , \mathscr{C} {\tiny \big( \mathscr{D} {\tiny \big( r \big)}  , \lambda \big)}   \big| \mu^{\prime}  \big]}         
\end{align*}

\begin{align*}
 \equiv  \big( R \big/ r \big)^{\epsilon} \cdot  \underset{i_2 \in \Lambda_R}{\underset{i_1 \in \Lambda_r}{\sum}} \mathrm{Inf}{\tiny \big[ i_2 , \mathscr{C} {\tiny \big( \mathscr{D} {\tiny \big( R  \big)}  , \lambda \big)}   \big| \mu^{\prime} \big]}    \big/ \mathrm{Inf}{\tiny \big[ i_1  , \mathscr{C} {\tiny \big( \mathscr{D} {\tiny \big( r \big)}  , \lambda \big)}   \big| \mu^{\prime}  \big]}         ,
\end{align*}

}

\noindent where in $(*)$ above, we made use of the fact that,

{\small

\begin{align*}
   \bigg\{  P_{1,2}   \cdot      \mathscr{I}^{\prime}           \cdot   \big(  \textbf{P} \cdot \textbf{P}^+_{t^{\prime}}     \big)   \big[                       C {\tiny \big( t , \mathscr{T} \big)}      \big]    \big(  \textbf{P} \cdot \textbf{P}^+_{t^{\prime}}     \big)   \big[                     \big( \big(  {\tiny  \big( \mathscr{P}_1 \big)^{\prime}_{\mathrm{in}}}  , \cdots {\tiny \big(  \mathscr{P}_4 \big)^{\prime}_{\mathrm{in}}} \big) , \big(  {\tiny  \big( \mathscr{P}_1 \big)^{\prime}_{\mathrm{out}}}          , \cdots {\tiny \big(  \mathscr{P}_4 \big)^{\prime}_{\mathrm{out}}} \big) \big)   \text{ } \textit{exists}                      \big| \mu^{\prime}      \big] \bigg\}  \end{align*}
    
 \begin{align*} \bigg/ \bigg\{    P_{1,2}  \cdot     \underset{x_2 \in \Lambda_R}{\underset{x_1 \in \Lambda_r}{\sum}} \mathrm{Inf}{\tiny \big[ x_2 , \mathscr{C} {\tiny \big( \mathscr{D} {\tiny \big( R  \big)}  , \lambda \big)}   \big| \mu^{\prime} \big]}    \big/ \mathrm{Inf}{\tiny \big[ x_1   , \mathscr{C} {\tiny \big( \mathscr{D} {\tiny \big( r \big)}  , \lambda \big)}   \big| \mu^{\prime}  \big]}             \cdot      \mathscr{I}^{\prime}             \cdot    \big(  \textbf{P} \cdot \textbf{P}^+_{t^{\prime}}     \big)   \big[                       C {\tiny \big( t , \mathscr{T} \big)} \big| \mu^{\prime}      \big]                                               
\end{align*} 

\begin{align*} \times   \big(  \textbf{P} \cdot \textbf{P}^+_{t^{\prime}}     \big)   \big[                     \big( \big(  {\tiny  \big( \mathscr{P}_1 \big)^{\prime}_{\mathrm{in}}}  ,                \cdots                        {\tiny \big(  \mathscr{P}_4 \big)^{\prime}_{\mathrm{in}}} \big) ,                        \big(  {\tiny  \big( \mathscr{P}_1 \big)^{\prime}_{\mathrm{out}}}  ,                \cdots {\tiny \big(  \mathscr{P}_4 \big)^{\prime}_{\mathrm{out}}} \big) \big)   \text{ } \textit{exists}          \big| \mu^{\prime}                  \big]  \bigg\}  \gtrsim 1 , 
\end{align*}

}

\noindent from which we conclude the argument for Item (iv). \boxed{}

\bigskip 

\noindent \underline{Item \textbf{(v)}}: \textit{The notion of the mixing interpretation for the dynamical elliptic percolation model under the bootstrap can be related to that of Glauber dynamics of the Ising model independently of a Markov type property.}

\bigskip

\noindent It suffices to argue that suitably defined constants for which the expressions,

{\small \[
\left\{\!\begin{array}{ll@{}>{{}}l} \boxed{1}:   \Delta_{\rho (t )} {\tiny \big( r , R \big)}  \bigg/  \bigg\{    \# \big\{  t :  \textit{at the time $t$, $\lambda$ flips a spin with a '$-1$' label to a '$+1$' label in $A {\tiny \big( \lambda \big)} \cap B {\tiny \big( \lambda \big)} $}           \big\} \\ \\   \cdot \# \big\{ t : \textit{at the time $t$, a newly formed '$+1$' spin connects two connected components that} \\ \\     \textit{were previously disjoint in $A {\tiny \big( \lambda \big)} \cap B {\tiny \big( \lambda \big)} $} \big\}      \cdot     \big| \frac{\textbf{P}^{\pm}_t {\tiny \big[  A {\tiny \big( \lambda \big)} \cap B {\tiny \big( \lambda \big)}  \big| \mu^{\prime}  \big]}}{\textbf{P}^{\pm }_t {\tiny \big[  A {\tiny \big( \lambda \big)}  \big| \mu^{\prime}  \big] } \textbf{P}^{\pm }_t  {\tiny \big[ B {\tiny \big( \lambda \big)}  \big| \mu^{\prime}  \big]}}  -1  \big|  :   A {\tiny \big( \lambda \big)}   \in E {\tiny \big(} \Lambda_r    {\tiny\big)}  ,  B {\tiny \big( \lambda \big)}  \\ \\    \in    E {\tiny \big(} \textbf{Z}^2 \big/  \Lambda_R {\tiny\big)}              \bigg\}   \\ \\ \\  \boxed{2}:    \bigg\{    \# \big\{  t :  \textit{at the time $t$, $\lambda$ flips a spin with a '$-1$' label to a '$+1$' label in $A {\tiny \big( \lambda \big)} \cap B {\tiny \big( \lambda \big)} $}           \big\} \\ \\      \cdot \# \big\{ t : \textit{at the time $t$, a newly formed '$+1$' spin connects two connected components} \\ \\              \textit{that were previously disjoint in $A {\tiny \big( \lambda \big)} \cap B {\tiny \big( \lambda \big)} $} \big\}      \cdot     \big| \frac{\textbf{P}^{\pm}_t {\tiny \big[  A {\tiny \big( \lambda \big)} \cap B {\tiny \big( \lambda \big)}  \big| \mu^{\prime}  \big]}}{\textbf{P}^{\pm }_t {\tiny \big[  A {\tiny \big( \lambda \big)}  \big| \mu^{\prime}  \big] } \textbf{P}^{\pm }_t  {\tiny \big[ B {\tiny \big( \lambda \big)}  \big| \mu^{\prime}  \big]}}  -1  \big|  :   A {\tiny \big( \lambda \big)}  \\ \\  \in E {\tiny \big(} \Lambda_r    {\tiny\big)}  ,   B {\tiny \big( \lambda \big)}   \in    E {\tiny \big(} \textbf{Z}^2 \big/  \Lambda_R {\tiny\big)}              \bigg\} \bigg/    \bigg\{    \# \big\{  t :  \textit{at the time $t$, $\lambda$ flips a spin with a '$-1$' label} \\ \\    \textit{to a '$+1$' label in $A {\tiny \big( \lambda \big)} \cap B {\tiny \big( \lambda \big)}  $}           \big\} \cdot \# \big\{ t :     \textit{at the time $t$, a newly formed '$+1$' spin connects two} \\ \\     \textit{connected components that were previously disjoint in $A {\tiny \big( \lambda \big)} \cap B {\tiny \big( \lambda \big)} $} \big\}      \cdot     \big| \frac{\textbf{P}^{\pm}_t {\tiny \big[ A {\tiny \big( \lambda \big)} \cap B {\tiny \big( \lambda \big)} \big| \mu^{\prime}  \big]}}{\textbf{P}^{\mp }_t {\tiny \big[  A {\tiny \big( \lambda \big)} \big| \mu^{\prime}  \big] } \textbf{P}^{\mp }_t  {\tiny \big[ B {\tiny \big( \lambda \big)}  \big| \mu^{\prime} \big]}} \\ \\              -1  \big|  : A {\tiny \big( \lambda \big)}  \in E {\tiny \big(} \Lambda_r    {\tiny\big)} ,  B  {\tiny \big( \lambda \big)}  \in    E {\tiny \big(} \textbf{Z}^2   \big/  \Lambda_R {\tiny\big)}              \bigg\}                , \\  \\ \\  \boxed{3}:    \bigg\{    \# \big\{  t :  \textit{at the time $t$, $\lambda$ flips a spin with a '$-1$' label to a '$+1$' label in $A {\tiny \big( \lambda \big)} \cap B {\tiny \big( \lambda \big)}  $}           \big\} \cdot \# \big\{ t :     \textit{at the} \\ \\     \textit{time $t$, a newly formed '$+1$' spin connects two connected components that were previously}  \\ \\      \textit{disjoint in $A {\tiny \big( \lambda \big)} \cap B {\tiny \big( \lambda \big)} $} \big\}      \cdot     \big| \frac{\textbf{P}^{\pm}_t {\tiny \big[ A {\tiny \big( \lambda \big)} \cap B {\tiny \big( \lambda \big)} \big| \mu^{\prime}  \big]}}{\textbf{P}^{\mp }_t {\tiny \big[  A {\tiny \big( \lambda \big)} \big| \mu^{\prime}  \big] } \textbf{P}^{\mp }_t  {\tiny \big[ B {\tiny \big( \lambda \big)}  \big| \mu^{\prime} \big]}}  -1  \big|  : A {\tiny \big( \lambda \big)}  \in E {\tiny \big(} \Lambda_r    {\tiny\big)} ,  B  {\tiny \big( \lambda \big)}  \in    E {\tiny \big(} \textbf{Z}^2   \big/  \Lambda_R {\tiny\big)}              \bigg\}  
\\ \\     \bigg/   \bigg\{    \# \big\{  t :  \textit{at the time $t$, a site in which the nondecreasing event $A \cap B$ occurs with positive}  \end{array}\right.
\]}

{\small \[
\left\{\!\begin{array}{ll@{}>{{}}l}     \textit{probability has a '$+1$' label}           \big\}      \cdot     \big| \frac{\textbf{P}^{\pm}_{\rho} {\tiny \big[  A \cap B \big| \mu^{\prime}  \big]}}{\textbf{P}^{\pm }_{\rho} {\tiny \big[  A  \big| \mu^{\prime} \big] } \textbf{P}^{\pm }_{\rho}  {\tiny \big[ B \big| \mu^{\prime} \big]}}  -1  \big|  : A \in E {\tiny \big(} \Lambda_r    {\tiny\big)} ,  B \in    E {\tiny \big(} \textbf{Z}^2 \big/  \Lambda_R {\tiny\big)}                         \bigg\}        , 
\\ \\ \\   \boxed{4}:    \bigg\{    \# \big\{  t :  \textit{at the time $t$, a site in which the nondecreasing event $A \cap B$ occurs with positive} \\ \\      \textit{probability has a '$+1$' label}           \big\}      \cdot     \big| \frac{\textbf{P}^{\pm}_{\rho} {\tiny \big[  A \cap B \big| \mu^{\prime}  \big]}}{\textbf{P}^{\pm }_{\rho} {\tiny \big[  A  \big| \mu^{\prime} \big] } \textbf{P}^{\pm }_{\rho}  {\tiny \big[ B \big| \mu^{\prime} \big]}}  -1  \big|  : A \in E {\tiny \big(} \Lambda_r    {\tiny\big)} ,  B \in    E {\tiny \big(} \textbf{Z}^2 \big/  \Lambda_R {\tiny\big)}                         \bigg\}  \\ \\     \bigg/  \bigg\{    \# \big\{  t :  \textit{at the time $t$, a site in which the nondecreasing event $A \cap B$ occurs with positive pr-} \\ \\  \textit{obability has a '$+1$' label}           \big\}      \cdot     \big| \frac{\textbf{P}^{\pm}_{\rho} {\tiny \big[  A \cap B \big| \mu^{\prime} \big]}}{\textbf{P}^{\mp  }_{\rho} {\tiny \big[  A \big| \mu^{\prime}  \big] } \textbf{P}^{\mp  }_{\rho}  {\tiny \big[ B \big| \mu^{\prime}  \big]}}  -1  \big|  : A \in E {\tiny \big(} \Lambda_r    {\tiny\big)} ,  B \in    E {\tiny \big(} \textbf{Z}^2 \big/  \Lambda_R {\tiny\big)}                         \bigg\}   ,    \\ \\ \\ \boxed{5}:   \bigg\{    \# \big\{  t :  \textit{at the time $t$, a site in which the nondecreasing event $A \cap B$ occurs with positive pr-} \\ \textit{obability has a '$+1$' label}           \big\}      \cdot     \big| \frac{\textbf{P}^{\pm}_{\rho} {\tiny \big[  A \cap B \big| \mu^{\prime} \big]}}{\textbf{P}^{\mp  }_{\rho} {\tiny \big[  A \big| \mu^{\prime}  \big] } \textbf{P}^{\mp  }_{\rho}  {\tiny \big[ B \big| \mu^{\prime}  \big]}}  -1  \big|  : A \in E {\tiny \big(} \Lambda_r    {\tiny\big)} ,  B \in    E {\tiny \big(} \textbf{Z}^2 \big/  \Lambda_R {\tiny\big)}                         \bigg\}  \bigg/    \Delta_{t} {\tiny \big( r , R \big)}      
\end{array}\right.
\]}  

\bigskip

\noindent can be bounded from above and from below hold. To simplify notation, introduce,

{\small \[
\left\{\!\begin{array}{ll@{}>{{}}l}    \boxed{1}:   \Delta_{\rho (t )} {\tiny \big( r , R \big)}  \big/  \big\{ \mathcal{C}_1 \cdot \mathcal{C}_2 \big\}         , \\ \\    \boxed{2}:    \big\{ \mathcal{C}_1 \cdot \mathcal{C}_2 \big\}         \big/     \big\{ \mathcal{C}_3 \cdot \mathcal{C}_4 \big\}        , \\ \\     \boxed{3}:        \big\{ \mathcal{C}_3 \cdot \mathcal{C}_4 \big\}   \big/    \big\{       \mathcal{C}_5 \cdot \mathcal{C}_6       \big\}      ,    \\ \\     \boxed{4}:   \big\{       \mathcal{C}_5 \cdot \mathcal{C}_6       \big\}      \big/   \big\{         \mathcal{C}_5 \cdot \mathcal{C}_7 \big\} , \\ \\   \boxed{5}:    \big\{         \mathcal{C}_5 \cdot \mathcal{C}_7 \big\} \big/   \Delta_{t} {\tiny \big( r , R \big)}   , 
\end{array}\right.
\]}

\noindent for which, related to \boxed{1},

{\small

\begin{align*}
      \Delta_{\rho (t )} {\tiny \big( r , R \big)}  \big/   \Delta_{t} {\tiny \big( r , R \big)}  \asymp    \Delta_{\rho (t )} {\tiny \big( r , R \big)}   \big/ \big\{ \mathcal{C}_3 \cdot \mathcal{C}_4 \big\} \asymp     \Delta_{\rho (t )} {\tiny \big( r , R \big)}   \big/ \big\{ \mathcal{C}_5 \cdot \mathcal{C}_6 \big\}     \asymp    \Delta_{\rho (t )} {\tiny \big( r , R \big)}   \big/ \big\{ \mathcal{C}_5 \cdot \mathcal{C}_7 \big\} \end{align*}

 \begin{align*}  \asymp   \big\{ \mathcal{C}_1 \cdot \mathcal{C}_2 \big\} \big/   \Delta_{t} {\tiny \big( r , R \big)}   \asymp  \big\{ \mathcal{C}_3 \cdot \mathcal{C}_4 \big\}  \big/   \Delta_{t} {\tiny \big( r , R \big)}  \asymp \big\{ \mathcal{C}_5 \cdot \mathcal{C}_6 \big\} \big/   \Delta_{t} {\tiny \big( r , R \big)}  \asymp \big\{ \mathcal{C}_5 \cdot \mathcal{C}_7 \big\}  \big/   \Delta_{t} {\tiny \big( r , R \big)}       , 
\end{align*}

}

 \noindent implies that the first desired constant holds; by direct computation one manipulates,

{\small

\begin{align*}
      \Delta_{\rho (t )} {\tiny \big( r , R \big)}  \big/   \Delta_{t} {\tiny \big( r , R \big)}  \asymp    \frac{\textbf{P}_{\rho (t)} \big[ \textit{crossing up to $R$}   \big]  }{\textbf{P}_{t } \big[ \textit{crossing up to $R$} \big] - \textbf{P}_{t } \big[ \textit{crossing up to $r$}  \big] }   \end{align*}

      \begin{align*}   -  \frac{\textbf{P}_{\rho (t)} \big[ \textit{crossing up to $r$}   \big]   }{\textbf{P}_{t } \big[  \textit{crossing up to $r$}  \big] - \textbf{P}_{t } \big[ \textit{crossing up to $R$}    \big] }    \end{align*}
      
      \begin{align*} \equiv   \frac{\textbf{P}^+_{\rho (t)} \big[ \textit{crossing up to $R$}   \big]  }{\textbf{P}^+_{t } \big[ \textit{crossing up to $R$} \big] - \textbf{P}^+_{t } \big[ \textit{crossing up to $r$}  \big] } -     \frac{\textbf{P}^+_{\rho (t)} \big[ \textit{crossing up to $r$}   \big]   }{\textbf{P}^+_{t } \big[  \textit{crossing up to $r$}  \big] - \textbf{P}^+_{t } \big[ \textit{crossing up to $R$}    \big] }         . 
\end{align*}

}

\bigskip 

\noindent Proceeding one has,

{\small

\begin{align*}
      \frac{\textbf{P}_{\rho (t)} \big[ \textit{crossing up to $R$}   \big]  }{\textbf{P}_{t } \big[ \textit{crossing up to $R$} \big] - \textbf{P}_{t } \big[ \textit{crossing up to $r$}  \big] } -     \frac{\textbf{P}_{\rho (t)} \big[ \textit{crossing up to $r$}   \big]   }{\textbf{P}_{t } \big[  \textit{crossing up to $r$}  \big] - \textbf{P}_{t } \big[ \textit{crossing up to $R$}    \big] }    \end{align*}

\begin{align*}
     \asymp  \frac{\textbf{P}_{\rho (t)} \big[ \textit{crossing up to $R$} \big| \mu^{\prime}  \big]  }{\textbf{P}_{t } \big[ \textit{crossing up to $R$} \big| \mu^{\prime}  \big] - \textbf{P}_{t } \big[ \textit{crossing up to $r$} \big| \mu^{\prime}   \big] } \end{align*}

     \begin{align*} -     \frac{\textbf{P}_{\rho (t)} \big[ \textit{crossing up to $r$} \big| \mu^{\prime}   \big]   }{\textbf{P}_{t } \big[  \textit{crossing up to $r$}  \big| \mu^{\prime}  \big] - \textbf{P}_{t } \big[ \textit{crossing up to $R$}  \big| \mu^{\prime}   \big] }    \end{align*}  

        \begin{align*}
      \asymp          \frac{ \mathrm{Var}_{\rho (t )} \big[     \textit{crossing up to $R$}   \big| \mu^{\prime}     \big] }{\textbf{P}_{t } \big[ \textit{crossing up to $R$} \big] - \textbf{P}_{t } \big[ \textit{crossing up to $r$}  \big] } \end{align*}

      \begin{align*} -     \frac{ \mathrm{Var}_{\rho ( t )}  \big[   \textit{crossing up to $r$}      \big| \mu^{\prime}     \big]   }{\textbf{P}_{t } \big[  \textit{crossing up to $r$}  \big] - \textbf{P}_{t } \big[ \textit{crossing up to $R$}    \big] }                        
      \end{align*}

      \begin{align*}
       \overset{(\mathrm{OSSS}), \text{ }  \textbf{Definition} \text{ } \textit{31}}{\asymp}           \frac{ \mathrm{Inf}_{\rho (t )} \big[     \textit{crossing up to $R$}   \big| \mu^{\prime}     \big] }{\textbf{P}_{t } \big[ \textit{crossing up to $R$} \big] - \textbf{P}_{t } \big[ \textit{crossing up to $r$}  \big] } \end{align*}

       \begin{align*}  \\ -     \frac{ \mathrm{Inf}_{\rho ( t )}  \big[   \textit{crossing up to $r$}      \big| \mu^{\prime}     \big]   }{\textbf{P}_{t } \big[  \textit{crossing up to $r$}  \big] - \textbf{P}_{t } \big[ \textit{crossing up to $R$}    \big] }         
      \end{align*}

         \begin{align*}
      \Bigg\Updownarrow
      \end{align*}

      \begin{align*}
      \left\{\!\begin{array}{ll@{}>{{}}l}        \overset{(\mathrm{OSSS}), \text{ }  \textbf{Definition} \text{ } \textit{31}}{\lesssim}  \frac{ \mathrm{Inf}_{\rho (t )} \big[     \textit{crossing up to $R$}   \big| \mu^{\prime}     \big] }{\textbf{P}_{t } \big[ \textit{crossing up to $R$} \big] - \textbf{P}_{t } \big[ \textit{crossing up to $r$}  \big] } \\  -     \frac{ \mathrm{Inf}_{\rho ( t )}  \big[   \textit{crossing up to $r$}      \big| \mu^{\prime}     \big]   }{\textbf{P}_{t } \big[  \textit{crossing up to $r$}  \big] - \textbf{P}_{t } \big[ \textit{crossing up to $R$}    \big] }       , \\ \\ \\   \gtrsim   \frac{ \mathrm{Inf}_{\rho (t )} \big[     \textit{crossing up to $R$}   \big| \mu^{\prime}     \big] }{\textbf{P}_{t } \big[ \textit{crossing up to $R$} \big] - \textbf{P}_{t } \big[ \textit{crossing up to $r$}  \big] } \\  -     \frac{ \mathrm{Inf}_{\rho ( t )}  \big[   \textit{crossing up to $r$}      \big| \mu^{\prime}     \big]   }{\textbf{P}_{t } \big[  \textit{crossing up to $r$}  \big] - \textbf{P}_{t } \big[ \textit{crossing up to $R$}    \big] }    , 
\end{array}\right. 
      \end{align*}  

        \begin{align*}
      \asymp        \frac{ \mathrm{Var}_{\rho (t )} \big[   \textit{crossing up to $R$}        \big| \mu^{\prime}   \big] }{\mathrm{Var}_t \big[   \textit{crossing up to $R$}      \big| \mu^{\prime}      \big] - \mathrm{Var}_{t}  \big[    \textit{crossing up to $r$}    \big| \mu^{\prime}      \big]  }  \end{align*}

      \begin{align*} -     \frac{ \mathrm{Var}_{\rho (t )}   \big[ \textit{crossing up to $r$}    \big| \mu^{\prime}         \big]   }{\mathrm{Var}_t \big[    \textit{crossing up to $R$}     \big| \mu^{\prime}      \big] - \mathrm{Var}_t \big[   \textit{crossing up to $r$}    \big| \mu^{\prime}       \big]    }                      
      \end{align*}

 \begin{align*}
       \overset{(\mathrm{OSSS}), \text{ }  \textbf{Definition} \text{ } \textit{31}}{\asymp}           \frac{ \mathrm{Inf}_{\rho (t )} \big[   \textit{crossing up to $R$}        \big| \mu^{\prime}   \big] }{\mathrm{Inf}_t \big[   \textit{crossing up to $R$}      \big| \mu^{\prime}      \big] - \mathrm{Inf}_{t}  \big[    \textit{crossing up to $r$}    \big| \mu^{\prime}      \big]  } \end{align*}

       \begin{align*} -     \frac{ \mathrm{Inf}_{\rho (t )}   \big[ \textit{crossing up to $r$}    \big| \mu^{\prime}         \big]   }{\mathrm{Inf}_t \big[    \textit{crossing up to $R$}     \big| \mu^{\prime}      \big] - \mathrm{Inf}_t \big[   \textit{crossing up to $r$}    \big| \mu^{\prime}       \big]    }         
      \end{align*}

      \begin{align*}
      \Bigg\Updownarrow
      \end{align*}

      \begin{align*}
      \left\{\!\begin{array}{ll@{}>{{}}l}      \overset{(\mathrm{OSSS}), \text{ } \textbf{Definition} \text{ } \textit{31}}{\lesssim}    \frac{ \mathrm{Inf}_{\rho (t )} \big[   \textit{crossing up to $R$}        \big| \mu^{\prime}   \big] }{\mathrm{Inf}_t \big[   \textit{crossing up to $R$}      \big| \mu^{\prime}      \big] - \mathrm{Inf}_{t}  \big[    \textit{crossing up to $r$}    \big| \mu^{\prime}      \big]  } \\ -     \frac{ \mathrm{Inf}_{\rho (t )}   \big[ \textit{crossing up to $r$}    \big| \mu^{\prime}         \big]   }{\mathrm{Inf}_t \big[    \textit{crossing up to $R$}     \big| \mu^{\prime}      \big] - \mathrm{Inf}_t \big[   \textit{crossing up to $r$}    \big| \mu^{\prime}       \big]    }             , \\ \\ \\  \gtrsim   \frac{ \mathrm{Inf}_{\rho (t )} \big[   \textit{crossing up to $R$}        \big| \mu^{\prime}   \big] }{\mathrm{Inf}_t \big[   \textit{crossing up to $R$}      \big| \mu^{\prime}      \big] - \mathrm{Inf}_{t}  \big[    \textit{crossing up to $r$}    \big| \mu^{\prime}      \big]  } \\ -     \frac{ \mathrm{Inf}_{\rho (t )}   \big[ \textit{crossing up to $r$}    \big| \mu^{\prime}         \big]   }{\mathrm{Inf}_t \big[    \textit{crossing up to $R$}     \big| \mu^{\prime}      \big] - \mathrm{Inf}_t \big[   \textit{crossing up to $r$}    \big| \mu^{\prime}       \big]    }            , 
\end{array}\right. 
      \end{align*} 
}

{\small  
\begin{align*}
      \asymp    \mathrm{Var}_{\rho (t ) - t }   \big[       \textit{crossing up to $R$}    \big| \mu^{\prime}    \big]      -     \mathrm{Var}_{\rho (t ) - t }   \big[       \textit{crossing up to $R-r$}    \big| \mu^{\prime}    \big]  \end{align*}

   \begin{align*}   -   \mathrm{Var}_{\rho (t ) - t }   \big[       \textit{crossing up to $R-r$}    \big| \mu^{\prime}    \big]   -     \mathrm{Var}_{\rho (t ) - t }   \big[       \textit{crossing up to $r$}    \big| \mu^{\prime}    \big]              
      \end{align*}

      \begin{align*}
  \overset{(\mathrm{OSSS}), \text{ } \textbf{Definition} \text{ } \textit{31}}{\asymp}     \mathrm{Inf}_{\rho (t ) - t }   \big[       \textit{crossing up to $R$}    \big| \mu^{\prime}    \big]      -     \mathrm{Inf}_{\rho (t ) - t }   \big[       \textit{crossing up to $R-r$}    \big| \mu^{\prime}    \big]  \end{align*}

   \begin{align*}   -    \mathrm{Inf}_{\rho (t ) - t }   \big[       \textit{crossing up to $R-r$}    \big| \mu^{\prime}    \big]   -     \mathrm{Inf}_{\rho (t ) - t }   \big[       \textit{crossing up to $r$}    \big| \mu^{\prime}    \big]             
      \end{align*} 

   \begin{align*}
      \Bigg\Updownarrow
      \end{align*}

      \begin{align*}
      \left\{\!\begin{array}{ll@{}>{{}}l}     \overset{(\mathrm{OSSS}),\text{ }   \textbf{Definition} \text{ } \textit{31}}{\lesssim}   \mathrm{Inf}_{\rho (t ) - t }   \big[       \textit{crossing up to $R$}    \big| \mu^{\prime}    \big]      -     \mathrm{Inf}_{\rho (t ) - t }   \big[       \textit{crossing up to $R-r$}    \big| \mu^{\prime}    \big]  \\  -    \mathrm{Inf}_{\rho (t ) - t }   \big[       \textit{crossing up to $R-r$}    \big| \mu^{\prime}    \big]    -     \mathrm{Inf}_{\rho (t ) - t }   \big[       \textit{crossing up to $r$}    \big| \mu^{\prime}    \big]       , \\ \\  \\        \gtrsim    \mathrm{Inf}_{\rho (t ) - t }   \big[       \textit{crossing up to $R$}    \big| \mu^{\prime}    \big]      -     \mathrm{Inf}_{\rho (t ) - t }   \big[       \textit{crossing up to $R-r$}    \big| \mu^{\prime}    \big]  \\  -    \mathrm{Inf}_{\rho (t ) - t }   \big[       \textit{crossing up to $R-r$}    \big| \mu^{\prime}    \big]    -     \mathrm{Inf}_{\rho (t ) - t }   \big[       \textit{crossing up to $r$}    \big| \mu^{\prime}    \big]      , 
\end{array}\right. 
      \end{align*}

      \begin{align*}
      \asymp  \underset{t>0: \rho_2 > \rho (t ) }{\mathrm{inf}} \bigg\{ \mathrm{Var}_{\rho_2  - t }   \big[       \textit{crossing up to $R$}    \big| \mu^{\prime}    \big]      -     \mathrm{Var}_{\rho_2  - t }   \big[       \textit{crossing up to $R-r$}    \big| \mu^{\prime}    \big]      \end{align*}
   }

\begin{tabular}{|l|l|l|} \hline
\parbox[t]{0.6\textwidth}{ 
  \begin{itemize} 
  \item[$\bullet$] \underline{Objects}

 \bigskip

\bigskip 
 
    \item[$\bullet$] $(1) \equiv \underset{i \in V ( \Lambda_{\underline{\chi}})}{\sum }  \bigg\{  { \frac{\mathrm{d}}{\mathrm{d} t}   \mathrm{Inf} {\tiny \big[ \underline{\chi}  , \mathcal{A}  \big| \mu^{\prime} \big]}  } \big/ { \frac{\mathrm{d}}{\mathrm{d} t}  \mathrm{Inf} {\tiny \big[ i  , \mathcal{A}   \big| \mu^{\prime} \big]}  } \bigg\}     $ $ \bigg/              \mathrm{Inf} {\tiny \big[ }  {\tiny \big| \mu^{\prime} \big]}   $

   \bigskip

      \item[$\bullet$]  $(2) \equiv    \underset{i \in V ( \Lambda_{\textbf{L}})}{\sum }  \bigg\{  { \frac{\mathrm{d}}{\mathrm{d} t}   \mathrm{Inf} {\tiny \big[ } \textbf{L}  {\tiny , \mathcal{A}  \big| \mu^{\prime} \big]}  } \big/ { \frac{\mathrm{d}}{\mathrm{d} t}  \mathrm{Inf} {\tiny \big[ i  , \mathcal{A}  \big| \mu^{\prime} \big]}  } \bigg\}  $ $ \bigg/              \mathrm{Inf} {\tiny \big[ }  {\tiny \big| \mu^{\prime} \big]}         $

\bigskip

         \item[$\bullet$] 
 $(3) \equiv  \underset{V ( \Lambda_{R^{\prime}} ) \supset V ( \Lambda_{\textbf{L}} ) \supset V ( \Lambda_{\underline{\chi}})}{\underset{i \in V ( \Lambda_{R^{\prime}})}{\sum }}  \bigg\{ \bigg\{ \frac{\mathrm{d}}{\mathrm{d} t}  \big\{       {\mathrm{Inf} {\tiny \big[ } \underline{\chi}  {\tiny , \mathcal{A}  \big| \mu^{\prime} \big]}  } \big\} \bigg\}^2 $ $ \bigg/     { \frac{\mathrm{d}}{\mathrm{d} t}  \mathrm{Inf} {\tiny \big[ i  , \mathcal{A}  \big| \mu^{\prime} \big]}  }   \bigg\}         \bigg/       \mathrm{Inf} {\tiny \big[ }  {\tiny \big| \mu^{\prime} \big]}           $

   \bigskip

      \bigskip

    \item[$\bullet$] $(4) \equiv \underset{V ( \Lambda_{R^{\prime}} ) \supset V ( \Lambda_{\textbf{L}} ) \supset V ( \Lambda_{\underline{\chi}})}{\underset{i \in V ( \Lambda_{R^{\prime}})}{\sum }}  \bigg\{ \frac{\mathrm{d}}{\mathrm{d} t}  \big\{       {\mathrm{Inf} {\tiny \big[ \underline{\chi}  , \mathcal{A}  \big| \mu^{\prime} \big]}  } \big\}  $ $ \times  \frac{\mathrm{d}}{\mathrm{d} t}  \big\{ {\mathrm{Inf} {\tiny \big[ } \textbf{L}  {\tiny , \mathcal{A}  \big| \mu^{\prime} \big]}  }                  \big\}  \big/     { \frac{\mathrm{d}}{\mathrm{d} t}  \mathrm{Inf} {\tiny \big[ i  , \mathcal{A}  \big| \mu^{\prime} \big]}  }   \bigg\}         \bigg/       \mathrm{Inf} {\tiny \big[ }  {\tiny \big| \mu^{\prime} \big]}          $

   \end{itemize}
} &  
\parbox[t]{0.4\textwidth}{ 
  \begin{itemize} 

   \item[$\bullet$] \underline{Up to constants estimate} 
   
 \bigskip 

  \bigskip 

  \bigskip 
 
  \bigskip  

   \bigskip
   
 \bigskip

           \bigskip

           \bigskip  

         \item[$\bullet$] $(1) \asymp (2)$

           \bigskip  
   
 \bigskip 

  \bigskip 

  \bigskip 
 
  \bigskip  

   \bigskip
   
 \bigskip

\bigskip 

 \bigskip

\bigskip

 \bigskip

\bigskip

      \item[$\bullet$]   $(3) \asymp (4)$ 

  \end{itemize}
} \\ \hline 
\end{tabular}

\bigskip 
\noindent \textit{Table 8}. A collection of the up to constants estimates used in arguments for \textbf{Theorem} \textit{3.3.1.6}.

 \bigskip

  {\small \begin{align*}  -  \mathrm{Var}_{\rho_2  - t }   \big[       \textit{crossing up to $R-r$}    \big| \mu^{\prime}    \big]   -     \mathrm{Var}_{\rho_2 - t }   \big[       \textit{crossing up to $r$}    \big| \mu^{\prime}    \big]     \bigg\}          
      \end{align*}

      \begin{align*}
      \underset{(\mathrm{OSSS}), \text{ } \textbf{Definition} \text{ } \textit{31}}{\overset{(\rho_2 > \rho(t))}{\asymp}}  \bigg[   \underset{t>0: \rho_2 > \rho (t ) }{\mathrm{inf}} \bigg\{ \mathrm{Inf}_{\rho_2  - t }   \big[       \textit{crossing up to $R$}    \big| \mu^{\prime}    \big]      -     \mathrm{Inf}_{\rho_2  - t }   \big[       \textit{crossing up to $R-r$}    \big| \mu^{\prime}    \big]  \end{align*}

 \begin{align*} -    \mathrm{Inf}_{\rho_2  - t }   \big[       \textit{crossing up to $R-r$}    \big| \mu^{\prime}    \big]   -     \mathrm{Inf}_{\rho_2 - t }   \big[       \textit{crossing up to $r$}    \big| \mu^{\prime}    \big]     \bigg\}          \bigg] 
      \end{align*}

         \begin{align*}
      \Bigg\Updownarrow
      \end{align*}

      \begin{align*}
      \left\{\!\begin{array}{ll@{}>{{}}l}       \overset{(\mathrm{OSSS}), \text{ } \textbf{Definition} \text{ } \textit{31}}{\lesssim}     \underset{t>0: \rho_2 > \rho (t ) }{\mathrm{inf}} \bigg\{ \mathrm{Inf}_{\rho_2  - t }   \big[       \textit{crossing up to $R$}    \big| \mu^{\prime}    \big]   \\    -     \mathrm{Inf}_{\rho_2  - t }   \big[       \textit{crossing up to $R-r$}    \big| \mu^{\prime}    \big]    -    \mathrm{Inf}_{\rho_2  - t }   \big[       \textit{crossing up to $R-r$}    \big| \mu^{\prime}    \big]  \\  -     \mathrm{Inf}_{\rho_2 - t }   \big[       \textit{crossing up to $r$}    \big| \mu^{\prime}    \big]     \bigg\}                    , \\ \\     \\     \gtrsim        \underset{t>0: \rho_2 > \rho (t ) }{\mathrm{inf}} \bigg\{ \mathrm{Inf}_{\rho_2  - t }   \big[       \textit{crossing up to $R$}    \big| \mu^{\prime}    \big]      -     \mathrm{Inf}_{\rho_2  - t }   \big[       \textit{crossing up to $R-r$}    \big| \mu^{\prime}    \big] \\   -    \mathrm{Inf}_{\rho_2  - t }   \big[       \textit{crossing up to $R-r$}    \big| \mu^{\prime}    \big]   -     \mathrm{Inf}_{\rho_2 - t }   \big[       \textit{crossing up to $r$}    \big| \mu^{\prime}    \big]     \bigg\}           , 
\end{array}\right. 
      \end{align*} 

}

{\small  
 \begin{align*}
      \asymp  \underset{t>0: \rho_2 > \rho (t ) }{\mathrm{inf}} \bigg\{ \mathrm{Var}_{\rho_2  - t }   \big[       \textit{crossing up to $R$}    \big| \mu^{\prime}    \big]      -     \mathrm{Var}_{\rho_2  - t }   \big[       \textit{crossing up to $r$}    \big| \mu^{\prime}    \big]   -    \mathrm{Var}_{\rho_2  - t }   \big[       \textit{cros-} \end{align*}

   \begin{align*}  \textit{sing up to $r$}    \big| \mu^{\prime}    \big]   -     \mathrm{Inf}_{\rho_2 - t }   \big[       \textit{crossing up to $r$}    \big| \mu^{\prime}    \big]     \bigg\}          
      \end{align*}

      \begin{align*}
    \overset{(\mathrm{OSSS}), \textbf{Definition} \text{ } \textit{31}}{\asymp}   \underset{t>0: \rho_2 > \rho (t ) }{\mathrm{inf}} \bigg\{ \mathrm{Inf}_{\rho_2  - t }   \big[       \textit{crossing up to $R$}    \big| \mu^{\prime}    \big]      -     \mathrm{Inf}_{\rho_2  - t }   \big[       \textit{crossing up to $r$}    \big| \mu^{\prime}    \big]   \end{align*}

    \begin{align*} -    \mathrm{Inf}_{\rho_2  - t }   \big[       \textit{crossing up to $r$}    \big| \mu^{\prime}    \big]   -     \mathrm{Inf}_{\rho_2 - t }   \big[       \textit{crossing up to $r$}    \big| \mu^{\prime}    \big]     \bigg\}          
      \end{align*}

         \begin{align*}
      \Bigg\Updownarrow
      \end{align*}

\bigskip

      \begin{align*}
      \left\{\!\begin{array}{ll@{}>{{}}l}       \overset{(\mathrm{OSSS}),\text{ }  \textbf{Definition} \text{ } \textit{31}}{\lesssim}  \underset{t>0: \rho_2 > \rho (t ) }{\mathrm{inf}} \bigg\{ \mathrm{Inf}_{\rho_2  - t }   \big[       \textit{crossing up to $R$}    \big| \mu^{\prime}    \big]      -     \mathrm{Inf}_{\rho_2  - t }   \big[       \textit{crossing up to $r$}    \big| \mu^{\prime}    \big]    \\ -   \mathrm{Inf}_{\rho_2  - t }   \big[       \textit{crossing up to $r$}    \big| \mu^{\prime}    \big]   -     \mathrm{Inf}_{\rho_2 - t }   \big[       \textit{crossing up to $r$}    \big| \mu^{\prime}    \big]     \bigg\}              , \\ \\ \\   \gtrsim \underset{t>0: \rho_2 > \rho (t ) }{\mathrm{inf}} \bigg\{ \mathrm{Inf}_{\rho_2  - t }   \big[       \textit{crossing up to $R$}    \big| \mu^{\prime}    \big]      -     \mathrm{Inf}_{\rho_2  - t }   \big[       \textit{crossing up to $r$}    \big| \mu^{\prime}    \big]   -    \mathrm{Inf}_{\rho_2  - t }   \big[       \textit{crossing} \\  \textit{up to $r$}    \big| \mu^{\prime}    \big]   -     \mathrm{Inf}_{\rho_2 - t }   \big[       \textit{crossing up to $r$}    \big| \mu^{\prime}    \big]     \bigg\}         , 
\end{array}\right.         . 
      \end{align*}

}

\bigskip

\noindent As a result,

 {\small
 
 \begin{align*}
     \Delta_{\rho (t )} {\tiny \big( r , R \big)}   \big/ \big\{ \mathcal{C}_3 \cdot \mathcal{C}_4 \big\} \asymp  \big\{  \mathrm{Inf}_{\rho (t )} \big[   \textit{crossing up to $R$}        \big| \mu^{\prime}   \big]  -  \mathrm{Inf}_{\rho (t )}   \big[ \textit{crossing up to $r$}    \big| \mu^{\prime}         \big]   \big\} \big/    \big\{ \mathcal{C}_3 \cdot \mathcal{C}_4 \big\} \end{align*}

            \begin{align*}  \asymp                     \underset{t>0: \rho_2 > \rho (t ) }{\mathrm{inf}} \bigg\{ \mathrm{Inf}_{\rho_2  - t }   \big[       \textit{crossing up to $R$}    \big| \mu^{\prime}    \big] \big/    \big\{ \mathcal{C}_3 \cdot \mathcal{C}_4 \big\}    -     \mathrm{Inf}_{\rho_2  - t }   \big[       \textit{crossing up to $r$}    \big| \mu^{\prime}    \big] \big/    \big\{ \mathcal{C}_3 \cdot \mathcal{C}_4 \big\}    \end{align*}
   }

   {\small 
   \begin{align*} -    \mathrm{Inf}_{\rho_2  - t }   \big[       \textit{crossing up to $r$}    \big| \mu^{\prime}    \big]  \big/    \big\{ \mathcal{C}_3 \cdot \mathcal{C}_4 \big\}   -     \mathrm{Inf}_{\rho_2 - t }   \big[       \textit{crossing up to $r$}    \big| \mu^{\prime}    \big]   \big/    \big\{ \mathcal{C}_3 \cdot \mathcal{C}_4 \big\}    \bigg\}          
 \end{align*} 

 \begin{align*}  \asymp                     \underset{t>0: \rho_2 > \rho (t ) }{\mathrm{inf}} \bigg\{ \mathrm{Inf}_{\rho_2  - t }   \big[       \textit{crossing up to $R$}    \big| \mu^{\prime}    \big] \big/    \big\{ \mathcal{C}_5 \cdot \mathcal{C}_6 \big\}    -     \mathrm{Inf}_{\rho_2  - t }   \big[       \textit{crossing up to $r$}    \big| \mu^{\prime}    \big] \big/    \big\{ \mathcal{C}_5 \cdot \mathcal{C}_6 \big\}   \end{align*}

   \begin{align*}   -    \mathrm{Inf}_{\rho_2  - t }   \big[       \textit{crossing up to $r$}    \big| \mu^{\prime}    \big]  \big/    \big\{ \mathcal{C}_5 \cdot \mathcal{C}_6 \big\}   -     \mathrm{Inf}_{\rho_2 - t }   \big[       \textit{crossing up to $r$}    \big| \mu^{\prime}    \big]   \big/    \big\{ \mathcal{C}_5 \cdot \mathcal{C}_6 \big\}    \bigg\}          
 \end{align*}

 \begin{align*}  \asymp                     \underset{t>0: \rho_2 > \rho (t ) }{\mathrm{inf}} \bigg\{ \mathrm{Inf}_{\rho_2  - t }   \big[       \textit{crossing up to $R$}    \big| \mu^{\prime}    \big] \big/    \big\{ \mathcal{C}_5 \cdot \mathcal{C}_7 \big\}    -     \mathrm{Inf}_{\rho_2  - t }   \big[       \textit{crossing up to $r$}    \big| \mu^{\prime}    \big] \big/    \big\{ \mathcal{C}_5 \cdot \mathcal{C}_7 \big\}  \end{align*}

   \begin{align*}   -    \mathrm{Inf}_{\rho_2  - t }   \big[       \textit{crossing up to $r$}    \big| \mu^{\prime}    \big]  \big/    \big\{ \mathcal{C}_5 \cdot \mathcal{C}_7 \big\}   -     \mathrm{Inf}_{\rho_2 - t }   \big[       \textit{crossing up to $r$}    \big| \mu^{\prime}    \big]   \big/    \big\{ \mathcal{C}_5 \cdot \mathcal{C}_7 \big\}    \bigg\}          
 \end{align*}  

 \begin{align*}
 \asymp  \big\{  \mathrm{Inf}_{\rho (t )} \big[   \textit{crossing up to $R$}        \big| \mu^{\prime}   \big]  -  \mathrm{Inf}_{\rho (t )}   \big[ \textit{crossing up to $r$}    \big| \mu^{\prime}         \big]   \big\} \big/    \big\{ \mathcal{C}_5 \cdot \mathcal{C}_6 \big\}  
 \end{align*}

 \begin{align*}
 \asymp  \big\{  \mathrm{Inf}_{\rho (t )} \big[   \textit{crossing up to $R$}        \big| \mu^{\prime}   \big]  -  \mathrm{Inf}_{\rho (t )}   \big[ \textit{crossing up to $r$}    \big| \mu^{\prime}         \big]   \big\} \big/    \big\{ \mathcal{C}_5 \cdot \mathcal{C}_7 \big\}  .
 \end{align*}

 }

\noindent Performing similar manipulations such as those provided above for the influence term associated with Glauber dynamics of the Ising model provides similar conclusions, in which,

{\small

\begin{align*}
\big\{ \Delta_{\rho (t )} {\tiny \big( r , R \big)} \big/ \Delta_{t} {\tiny \big( r , R \big)}   \asymp 1 \big\}   \Longrightarrow \big\{ \Delta_{\rho (t )} {\tiny \big( r , R \big)}  \asymp \Delta_{t} {\tiny \big( r , R \big)}  \big\}  , 
\end{align*} 

}

\noindent for the influence term associated with the dynamical elliptic percolation model under the bootstrap, from which we conclude the argument for Item (v). \boxed{}

 \bigskip

\subsection{Theorem \textit{3.3.1.6} (the derivative of a nondecreasing event for the bootstrap percolation model in terms of the homogenized influence)}

\noindent \textit{Proof of Theorem 3.3.1.6}. Suppose $\mathcal{A} \in {\tiny \big\{ A , A_{\sigma} \big\}}$. To establish that $\textbf{(i)}$ and $\textbf{(ii)}$ simultaneously hold it suffices to prove that estimates of the form,

{\small

\begin{align*} 
  \big( \textbf{P} \cdot \textbf{P}_{t^{\prime}} \big)   {\tiny \big[ T < + \infty  \big]   }  \bigg/ \bigg(    \underset{i \in V ( \Lambda_{\underline{\chi}})}{\sum }  \bigg\{  { \frac{\mathrm{d}}{\mathrm{d} t}   \mathrm{Inf} {\tiny \big[ \underline{\chi}  , \mathcal{A}  \big| \mu^{\prime} \big]}  } \big/ { \frac{\mathrm{d}}{\mathrm{d} t}  \mathrm{Inf} {\tiny \big[ i  , \mathcal{A}  \big| \mu^{\prime} \big]}  } \bigg\}  +  \underset{V ( \Lambda_{\textbf{L}} ) \supset V ( \Lambda_{\underline{\chi}})}{\underset{i \in V ( \Lambda_{\textbf{L}})}{\sum }}  \bigg\{  { \frac{\mathrm{d}}{\mathrm{d} t}   \mathrm{Inf} {\tiny \big[ } \textbf{L} {\tiny , \mathcal{A}  \big| \mu^{\prime} \big]}  } \end{align*}

 \begin{align*} \big/ { \frac{\mathrm{d}}{\mathrm{d} t}  \mathrm{Inf} {\tiny \big[ i  , \mathcal{A}   \big| \mu^{\prime} \big]}  } \bigg\}    +  \underset{V ( \Lambda_{R^{\prime}} ) \supset V ( \Lambda_{\textbf{L}} ) \supset V ( \Lambda_{\underline{\chi}})}{\underset{i \in V ( \Lambda_{R^{\prime}})}{\sum }}  \bigg\{ \frac{\mathrm{d}}{\mathrm{d} t}  \big\{       {\mathrm{Inf} {\tiny \big[ \underline{\chi}  , \mathcal{A}  \big| \mu^{\prime} \big]}  } \big\}   \frac{\mathrm{d}}{\mathrm{d} t}  \big\{ {\mathrm{Inf} {\tiny \big[ } \textbf{L}  {\tiny , \mathcal{A}  \big| \mu^{\prime} \big]}  }                  \big\}  \end{align*}

   \begin{align*}    \big/     { \frac{\mathrm{d}}{\mathrm{d} t}  \mathrm{Inf} {\tiny \big[ i  , \mathcal{A}  \big| \mu^{\prime} \big]}  }   \bigg\}  \bigg)     
\equiv P_{t^{\prime}} , 
\end{align*}

}

\noindent corresponding to the up to constant estimate associated with the coupling of the probability measure for the bootstrap percolation model above the scale of the correlation length, for which,

 {\small

\begin{align*}
      \big( \textbf{P} \cdot \textbf{P}_{t^{\prime}} \big)   {\tiny \big[ T < + \infty  \big]   }  \bigg/ 
  \underset{i \in V ( \Lambda_{\underline{\chi}})}{\sum }  \bigg\{  { \frac{\mathrm{d}}{\mathrm{d} t}   \mathrm{Inf} {\tiny \big[ \underline{\chi}  , \mathcal{A}  \big| \mu^{\prime} \big]}  } \big/ { \frac{\mathrm{d}}{\mathrm{d} t}  \mathrm{Inf} {\tiny \big[ i  , \mathcal{A}  \big| \mu^{\prime} \big]}  }  \bigg\}      ,
\end{align*}

\begin{align*}
      \big( \textbf{P} \cdot \textbf{P}_{t^{\prime}} \big)   {\tiny \big[ T < + \infty  \big]   }  \bigg/ \bigg(  \underset{i \in V ( \Lambda_{\underline{\chi}})}{\sum }   \bigg\{ { \frac{\mathrm{d}}{\mathrm{d} t}   \mathrm{Inf} {\tiny \big[ \underline{\chi}  , \mathcal{A}  \big| \mu^{\prime} \big]}  } \big/ { \frac{\mathrm{d}}{\mathrm{d} t}  \mathrm{Inf} {\tiny \big[ i  , \mathcal{A}  \big| \mu^{\prime} \big]}  }  \bigg\} +  \underset{V ( \Lambda_{\textbf{L}} ) \supset V ( \Lambda_{\underline{\chi}})}{\underset{i \in V ( \Lambda_{\textbf{L}})}{\sum }} \bigg\{   { \frac{\mathrm{d}}{\mathrm{d} t}   \mathrm{Inf} {\tiny \big[} \textbf{L} {\tiny , \mathcal{A}  \big| \mu^{\prime} \big]}  } \end{align*}

 \begin{align*} \big/ { \frac{\mathrm{d}}{\mathrm{d} t}  \mathrm{Inf} {\tiny \big[ i  , \mathcal{A}  \big| \mu^{\prime} \big]}  }   \bigg\}  \bigg)    ,
\end{align*}

}

\noindent respectively, can also be inferred to hold. By direct computation above $\textbf{L}$, 

 {\small

\begin{align*}
    P_{t^{\prime}}     
\end{align*}

\begin{align*}
   \\  \overset{\big(\textit{the coupling} \text{ } (\textbf{P } \cdot \textbf{P}) \big)}{\asymp}     \bigg(   \underset{i \in \Lambda_{\textbf{L}}}{\mathrm{sup}} \textbf{P}  {\tiny \big[    i   ,   \mathcal{A}              \big| \mu^{\prime} \big]}    \bigg)       \bigg/ \end{align*}

    \begin{align*} 
    \bigg(    \underset{i \in V ( \Lambda_{\underline{\chi}})}{\sum }  \bigg\{  { \frac{\mathrm{d}}{\mathrm{d} t}   \mathrm{Inf} {\tiny \big[ \underline{\chi}  , \mathcal{A}  \big| \mu^{\prime} \big]}  } \big/ { \frac{\mathrm{d}}{\mathrm{d} t}  \mathrm{Inf} {\tiny \big[ i  , \mathcal{A}  \big| \mu^{\prime} \big]}  } \bigg\}  +  \underset{V ( \Lambda_{\textbf{L}} ) \supset V ( \Lambda_{\underline{\chi}})}{\underset{i \in V ( \Lambda_{\textbf{L}})}{\sum }}  \bigg\{  { \frac{\mathrm{d}}{\mathrm{d} t}   \mathrm{Inf} {\tiny \big[ } \textbf{L} {\tiny , \mathcal{A}  \big| \mu^{\prime} \big]}  } \big/ { \frac{\mathrm{d}}{\mathrm{d} t}  \mathrm{Inf} {\tiny \big[ i  , \mathcal{A}  \big| \mu^{\prime} \big]}  } \bigg\}     \end{align*}

   \begin{align*}   +  \underset{V ( \Lambda_{R^{\prime}} ) \supset V ( \Lambda_{\textbf{L}} ) \supset V ( \Lambda_{\underline{\chi}})}{\underset{i \in V ( \Lambda_{R^{\prime}})}{\sum }}  \bigg\{ \frac{\mathrm{d}}{\mathrm{d} t}  \big\{       {\mathrm{Inf} {\tiny \big[ \underline{\chi}  , \mathcal{A}  \big| \mu^{\prime} \big]}  } \big\}   \frac{\mathrm{d}}{\mathrm{d} t}  \big\{ {\mathrm{Inf} {\tiny \big[ } \textbf{L}  {\tiny , \mathcal{A} \big| \mu^{\prime} \big]}  }                  \big\}  \big/     { \frac{\mathrm{d}}{\mathrm{d} t}  \mathrm{Inf} {\tiny \big[ i  , \mathcal{A}  \big| \mu^{\prime} \big]}  }   \bigg\}  \bigg)     
\end{align*}

\begin{align*}
      \\   \overset{(\textit{Linearity} )}{\asymp }    \bigg(     \underset{i \in \Lambda_{\textbf{L}}}{\mathrm{sup}}    \textbf{P}  {\tiny \big[        i     ,   \mathcal{A}    \big| \mu^{\prime} \big]}                \bigg)     \bigg/               
\end{align*}

   \begin{align*} 
    \bigg(    \underset{i \in V ( \Lambda_{\underline{\chi}})}{\sum }  \bigg\{  { \frac{\mathrm{d}}{\mathrm{d} t}   \mathrm{Inf} {\tiny \big[ \underline{\chi}  , \mathcal{A}   \big| \mu^{\prime} \big]}  } \big/ { \frac{\mathrm{d}}{\mathrm{d} t}  \mathrm{Inf} {\tiny \big[ i  , \mathcal{A}  \big| \mu^{\prime} \big]}  } \bigg\}  +  \underset{V ( \Lambda_{\textbf{L}} ) \supset V ( \Lambda_{\underline{\chi}})}{\underset{i \in V ( \Lambda_{\textbf{L}})}{\sum }}  \bigg\{  { \frac{\mathrm{d}}{\mathrm{d} t}   \mathrm{Inf} {\tiny \big[ } \textbf{L} {\tiny , \mathcal{A}  \big| \mu^{\prime} \big]}  } \big/ { \frac{\mathrm{d}}{\mathrm{d} t}  \mathrm{Inf} {\tiny \big[ i  , \mathcal{A}  \big| \mu^{\prime} \big]}  } \bigg\}     \end{align*}

   \begin{align*}   +  \underset{V ( \Lambda_{R^{\prime}} ) \supset V ( \Lambda_{\textbf{L}} ) \supset V ( \Lambda_{\underline{\chi}})}{\underset{i \in V ( \Lambda_{R^{\prime}})}{\sum }}  \bigg\{ \frac{\mathrm{d}}{\mathrm{d} t}  \big\{       {\mathrm{Inf} {\tiny \big[ \underline{\chi}  , \mathcal{A}  \big| \mu^{\prime} \big]}  } \big\}   \frac{\mathrm{d}}{\mathrm{d} t}  \big\{ {\mathrm{Inf} {\tiny \big[ } \textbf{L}  {\tiny , \mathcal{A}  \big| \mu^{\prime} \big]}  }                  \big\}  \big/     { \frac{\mathrm{d}}{\mathrm{d} t}  \mathrm{Inf} {\tiny \big[ i  , \mathcal{A}  \big| \mu^{\prime} \big]}  }   \bigg\}  \bigg)     
\end{align*}

\begin{align*}
      -   \bigg(     \underset{i \in \Lambda_{\textbf{L}}}{\mathrm{sup}}    \textbf{P}  {\tiny \big[   i   ,   \mathcal{A}   \big| \mu^{\prime}  \big]}               \bigg)     \bigg/         
\end{align*} 

   \begin{align*} 
    \bigg(    \underset{i \in V ( \Lambda_{\underline{\chi}})}{\sum }  \bigg\{  { \frac{\mathrm{d}}{\mathrm{d} t}   \mathrm{Inf} {\tiny \big[ \underline{\chi}  , \mathcal{A}   \big| \mu^{\prime} \big]}  } \big/ { \frac{\mathrm{d}}{\mathrm{d} t}  \mathrm{Inf} {\tiny \big[ i  , \mathcal{A}  \big| \mu^{\prime} \big]}  } \bigg\}  +  \underset{V ( \Lambda_{\textbf{L}} ) \supset V ( \Lambda_{\underline{\chi}})}{\underset{i \in V ( \Lambda_{\textbf{L}})}{\sum }}  \bigg\{  { \frac{\mathrm{d}}{\mathrm{d} t}   \mathrm{Inf} {\tiny \big[ } \textbf{L} {\tiny , \mathcal{A}  \big| \mu^{\prime} \big]}  } \big/ { \frac{\mathrm{d}}{\mathrm{d} t}  \mathrm{Inf} {\tiny \big[ i  , \mathcal{A}  \big| \mu^{\prime} \big]}  } \bigg\}     \end{align*}

   \begin{align*}   +  \underset{V ( \Lambda_{R^{\prime}} ) \supset V ( \Lambda_{\textbf{L}} ) \supset V ( \Lambda_{\underline{\chi}})}{\underset{i \in V ( \Lambda_{R^{\prime}})}{\sum }}  \bigg\{ \frac{\mathrm{d}}{\mathrm{d} t}  \big\{       {\mathrm{Inf} {\tiny \big[ \underline{\chi}  , \mathcal{A}  \big| \mu^{\prime} \big]}  } \big\}   \frac{\mathrm{d}}{\mathrm{d} t}  \big\{ {\mathrm{Inf} {\tiny \big[ } \textbf{L}  {\tiny , \mathcal{A}  \big| \mu^{\prime} \big]}  }                  \big\}  \big/     { \frac{\mathrm{d}}{\mathrm{d} t}  \mathrm{Inf} {\tiny \big[ i  , \mathcal{A}  \big| \mu^{\prime} \big]}  }   \bigg\}  \bigg)     
\end{align*}

\begin{align*}
\\  \overset{(\textit{Linearity} )}{\asymp }                  \bigg\{       \underset{i \in V ( \Lambda_{\underline{\chi}})}{\sum }  \bigg\{  { \frac{\mathrm{d}}{\mathrm{d} t}   \mathrm{Inf} {\tiny \big[ \underline{\chi}  , \mathcal{A}  \big| \mu^{\prime} \big]}  } \big/ { \frac{\mathrm{d}}{\mathrm{d} t}  \mathrm{Inf} {\tiny \big[ i  , \mathcal{A}  \big| \mu^{\prime} \big]}  } \bigg\}     \bigg/   \underset{i \in \Lambda_{\textbf{L}}}{\mathrm{sup}}    \textbf{P}  {\tiny \big[  i   ,   \mathcal{A}   \big| \mu^{\prime} \big]}         
+ \underset{V ( \Lambda_{\textbf{L}} ) \supset V ( \Lambda_{\underline{\chi}})}{\underset{i \in V ( \Lambda_{\textbf{L}})}{\sum }}  \bigg\{  { \frac{\mathrm{d}}{\mathrm{d} t}   \mathrm{Inf} {\tiny \big[ } \textbf{L} {\tiny , \mathcal{A}  \big| \mu^{\prime} \big]}  }  \end{align*}

  \begin{align*} \big/ { \frac{\mathrm{d}}{\mathrm{d} t}  \mathrm{Inf} {\tiny \big[ i  , \mathcal{A}  \big| \mu^{\prime} \big]}  } \bigg\}   \bigg/    \underset{i \in \Lambda_{\textbf{L}}}{\mathrm{sup}}   \textbf{P}  {\tiny \big[     i           ,   \mathcal{A}   \big| \mu^{\prime}  \big]}        
\end{align*}

\begin{align*}
     +    \underset{V ( \Lambda_{R^{\prime}} ) \supset V ( \Lambda_{\textbf{L}} ) \supset V ( \Lambda_{\underline{\chi}})}{\underset{i \in V ( \Lambda_{R^{\prime}})}{\sum }}  \bigg\{ \frac{\mathrm{d}}{\mathrm{d} t}  \big\{       {\mathrm{Inf} {\tiny \big[ \underline{\chi}  , \mathcal{A}  \big| \mu^{\prime} \big]}  } \big\}   \frac{\mathrm{d}}{\mathrm{d} t}  \big\{ {\mathrm{Inf} {\tiny \big[ } \textbf{L}  {\tiny , \mathcal{A}  \big| \mu^{\prime} \big]}  }                  \big\}  \big/     { \frac{\mathrm{d}}{\mathrm{d} t}  \mathrm{Inf} {\tiny \big[ i  , \mathcal{A} \big| \mu^{\prime} \big]}  }   \bigg\}       \bigg/      \underset{i \in \Lambda_{\textbf{L}}}{\mathrm{sup}}   \textbf{P}  {\tiny \big[ i       ,   \mathcal{A}   \big| \mu^{\prime}           \big]}          \bigg\}^{-1}
\end{align*}

\begin{align*}
 \\ -               \bigg\{        \underset{i \in V ( \Lambda_{\underline{\chi}})}{\sum }  \bigg\{  { \frac{\mathrm{d}}{\mathrm{d} t}   \mathrm{Inf} {\tiny \big[ \underline{\chi}  , \mathcal{A}  \big| \mu^{\prime} \big]}  } \big/ { \frac{\mathrm{d}}{\mathrm{d} t}  \mathrm{Inf} {\tiny \big[ i  , \mathcal{A}  \big| \mu^{\prime} \big]}  } \bigg\}                \bigg/     \underset{i \in \Lambda_{\textbf{L}}}{\mathrm{sup}}  \textbf{P}  {\tiny \big[    i               ,   \mathcal{A}   \big| \mu^{\prime}          \big]}  
+      \underset{V ( \Lambda_{\textbf{L}} ) \supset V ( \Lambda_{\underline{\chi}})}{\underset{i \in V ( \Lambda_{\textbf{L}})}{\sum }}  \bigg\{  { \frac{\mathrm{d}}{\mathrm{d} t}   \mathrm{Inf} {\tiny \big[ } \textbf{L} {\tiny , \mathcal{A}  \big| \mu^{\prime} \big]}  }    \end{align*}

   \begin{align*}  \big/ { \frac{\mathrm{d}}{\mathrm{d} t}  \mathrm{Inf} {\tiny \big[ i  , \mathcal{A}  \big| \mu^{\prime} \big]}  } \bigg\} \bigg/     \underset{i \in \Lambda_{\textbf{L}}}{\mathrm{sup}}  \textbf{P}  {\tiny \big[      i   ,   \mathcal{A}   \big| \mu^{\prime}         \big]}     
\end{align*}

\begin{align*}
 \underset{V ( \Lambda_{R^{\prime}} ) \supset V ( \Lambda_{\textbf{L}} ) \supset V ( \Lambda_{\underline{\chi}})}{\underset{i \in V ( \Lambda_{R^{\prime}})}{\sum }}  \bigg\{ \frac{\mathrm{d}}{\mathrm{d} t}  \big\{       {\mathrm{Inf} {\tiny \big[ \underline{\chi}  , \mathcal{A}  \big| \mu^{\prime} \big]}  } \big\}   \frac{\mathrm{d}}{\mathrm{d} t}  \big\{ {\mathrm{Inf} {\tiny \big[ } \textbf{L}  {\tiny , \mathcal{A}  \big| \mu^{\prime} \big]}  }                  \big\}  \big/     { \frac{\mathrm{d}}{\mathrm{d} t}  \mathrm{Inf} {\tiny \big[ i  , \mathcal{A}  \big| \mu^{\prime} \big]}  }   \bigg\}         \bigg/     \underset{i \in \Lambda_{\textbf{L}}}{\mathrm{sup}}    \textbf{P}  {\tiny \big[ i     ,   \mathcal{A}   \big| \mu^{\prime}         \big]}          \bigg\}^{-1} .  \\ \tag{$3.3.1.6.1$}
\end{align*} 

 \noindent Proceeding, due to the fact that the probabilities above can be related to a homogenization of the influence one has,

\begin{align*}
(3.3.1.6.1)
\end{align*} 

\begin{align*}
 \asymp    \bigg\{       \underset{i \in V ( \Lambda_{\underline{\chi}})}{\sum }  \bigg\{  { \frac{\mathrm{d}}{\mathrm{d} t}   \mathrm{Inf} {\tiny \big[ \underline{\chi}  , \mathcal{A}  \big| \mu^{\prime} \big]}  } \big/ { \frac{\mathrm{d}}{\mathrm{d} t}  \mathrm{Inf} {\tiny \big[ i  , \mathcal{A}  \big| \mu^{\prime} \big]}  } \bigg\}     \bigg/     \underset{i \in \Lambda_{\textbf{L}}}{\mathrm{sup}}             \mathrm{Inf} {\tiny \big[ } i ,   \mathcal{A}  {\tiny   \big| \mu^{\prime}    \big]}             
+ \underset{V ( \Lambda_{\textbf{L}} ) \supset V ( \Lambda_{\underline{\chi}})}{\underset{i \in V ( \Lambda_{\textbf{L}})}{\sum }}  \bigg\{  { \frac{\mathrm{d}}{\mathrm{d} t}   \mathrm{Inf} {\tiny \big[ } \textbf{L} {\tiny , \mathcal{A}  \big| \mu^{\prime} \big]}  }  \end{align*}

 \begin{align*}  \big/ { \frac{\mathrm{d}}{\mathrm{d} t}  \mathrm{Inf} {\tiny \big[ i  , \mathcal{A}  \big| \mu^{\prime} \big]}  } \bigg\}   \bigg/      \underset{i \in \Lambda_{\textbf{L}}}{\mathrm{sup}}            \mathrm{Inf} {\tiny \big[ }  i ,   \mathcal{A}  {\tiny   \big| \mu^{\prime}    \big]}      
\end{align*}

\begin{align*}
     +    \underset{V ( \Lambda_{R^{\prime}} ) \supset V ( \Lambda_{\textbf{L}} ) \supset V ( \Lambda_{\underline{\chi}})}{\underset{i \in V ( \Lambda_{R^{\prime}})}{\sum }}  \bigg\{ \frac{\mathrm{d}}{\mathrm{d} t}  \big\{       {\mathrm{Inf} {\tiny \big[ \underline{\chi}  , \mathcal{A}  \big| \mu^{\prime} \big]}  } \big\}   \frac{\mathrm{d}}{\mathrm{d} t}  \big\{ {\mathrm{Inf} {\tiny \big[ } \textbf{L}  {\tiny , \mathcal{A}  \big| \mu^{\prime} \big]}  }                  \big\}  \big/     { \frac{\mathrm{d}}{\mathrm{d} t}  \mathrm{Inf} {\tiny \big[ i  , \mathcal{A}  \big| \mu^{\prime} \big]}  }   \bigg\}       \bigg/          \underset{i \in \Lambda_{\textbf{L}}}{\mathrm{sup}}    \mathrm{Inf} {\tiny \big[ } i ,   \mathcal{A}  {\tiny   \big| \mu^{\prime}    \big]}           \bigg\}^{-1}
\end{align*}

\begin{align*}
 \\ -               \bigg\{        \underset{i \in V ( \Lambda_{\underline{\chi}})}{\sum }  \bigg\{  { \frac{\mathrm{d}}{\mathrm{d} t}   \mathrm{Inf} {\tiny \big[ \underline{\chi}  , \mathcal{A}  \big| \mu^{\prime} \big]}  } \big/ { \frac{\mathrm{d}}{\mathrm{d} t}  \mathrm{Inf} {\tiny \big[ i  , \mathcal{A} \big| \mu^{\prime} \big]}  } \bigg\}                \bigg/    \underset{i \in \Lambda_{\textbf{L}}}{\mathrm{sup}}     \mathrm{Inf} {\tiny \big[ } i ,   \mathcal{A}  {\tiny   \big| \mu^{\prime}    \big]}        
+      \underset{V ( \Lambda_{\textbf{L}} ) \supset V ( \Lambda_{\underline{\chi}})}{\underset{i \in V ( \Lambda_{\textbf{L}})}{\sum }}  \bigg\{  { \frac{\mathrm{d}}{\mathrm{d} t}   \mathrm{Inf} {\tiny \big[ } \textbf{L} {\tiny , \mathcal{A}  \big| \mu^{\prime} \big]}  }  \end{align*}

    \begin{align*} \big/ { \frac{\mathrm{d}}{\mathrm{d} t}  \mathrm{Inf} {\tiny \big[ i  , \mathcal{A}   \big| \mu^{\prime} \big]}  } \bigg\}  \bigg/     \underset{i \in \Lambda_{\textbf{L}}}{\mathrm{sup}}      \mathrm{Inf} {\tiny \big[ } i ,   \mathcal{A}  {\tiny   \big| \mu^{\prime}    \big]}      
\end{align*}

\begin{align*}
  + \underset{V ( \Lambda_{R^{\prime}} ) \supset V ( \Lambda_{\textbf{L}} ) \supset V ( \Lambda_{\underline{\chi}})}{\underset{i \in V ( \Lambda_{R^{\prime}})}{\sum }}  \bigg\{ \frac{\mathrm{d}}{\mathrm{d} t}  \big\{       {\mathrm{Inf} {\tiny \big[ \underline{\chi}  , \mathcal{A} \big| \mu^{\prime} \big]}  } \big\}   \frac{\mathrm{d}}{\mathrm{d} t}  \big\{ {\mathrm{Inf} {\tiny \big[ } \textbf{L}  {\tiny , \mathcal{A} \big| \mu^{\prime} \big]}  }                  \big\}  \big/     { \frac{\mathrm{d}}{\mathrm{d} t}  \mathrm{Inf} {\tiny \big[ i  , \mathcal{A}  \big| \mu^{\prime} \big]}  }   \bigg\}     \end{align*}

\begin{align*}     \bigg/      \underset{i \in \Lambda_{\textbf{L}}}{\mathrm{sup}}   \mathrm{Inf} {\tiny \big[ } i ,   \mathcal{A}  {\tiny   \big| \mu^{\prime}    \big]}            \bigg\}^{-1}
\end{align*} 
  
 \begin{align*}
 \\ \asymp   \bigg\{       \underset{i \in V ( \Lambda_{\underline{\chi}})}{\sum }  \bigg\{  { \frac{\mathrm{d}}{\mathrm{d} t}   \mathrm{Inf} {\tiny \big[ \underline{\chi}  , \mathcal{A}  \big| \mu^{\prime} \big]}  } \big/ { \frac{\mathrm{d}}{\mathrm{d} t}  \mathrm{Inf} {\tiny \big[ i  , \mathcal{A}  \big| \mu^{\prime} \big]}  } \bigg\}     \bigg/       \underset{i \in \Lambda_{\textbf{L}}}{\mathrm{sup}}         \mathrm{Inf} {\tiny \big[ } i ,   \mathcal{A}  {\tiny   \big| \mu^{\prime}    \big]}            
+ \underset{V ( \Lambda_{\textbf{L}} ) \supset V ( \Lambda_{\underline{\chi}})}{\underset{i \in V ( \Lambda_{\textbf{L}})}{\sum }}  \bigg\{  { \frac{\mathrm{d}}{\mathrm{d} t}   \mathrm{Inf} {\tiny \big[ } \textbf{L} {\tiny , \mathcal{A}  \big| \mu^{\prime} \big]}  } \end{align*}

\begin{align*}  \big/ { \frac{\mathrm{d}}{\mathrm{d} t}  \mathrm{Inf} {\tiny \big[ i  , \mathcal{A}  \big| \mu^{\prime} \big]}  } \bigg\}    \bigg/        \underset{i \in \Lambda_{\textbf{L}}}{\mathrm{sup}}     \mathrm{Inf} {\tiny \big[ } i ,   \mathcal{A}  {\tiny   \big| \mu^{\prime}    \big]}      
\end{align*}

\begin{align*}
     +    \underset{V ( \Lambda_{R^{\prime}} ) \supset V ( \Lambda_{\textbf{L}} ) \supset V ( \Lambda_{\underline{\chi}})}{\underset{i \in V ( \Lambda_{R^{\prime}})}{\sum }}  \bigg\{ \frac{\mathrm{d}}{\mathrm{d} t}  \big\{       {\mathrm{Inf} {\tiny \big[ \underline{\chi}  , \mathcal{A}  \big| \mu^{\prime} \big]}  } \big\}   \frac{\mathrm{d}}{\mathrm{d} t}  \big\{ {\mathrm{Inf} {\tiny \big[ } \textbf{L}  {\tiny , \mathcal{A}  \big| \mu^{\prime} \big]}  }                  \big\}  \big/     { \frac{\mathrm{d}}{\mathrm{d} t}  \mathrm{Inf} {\tiny \big[ i  , \mathcal{A}  \big| \mu^{\prime} \big]}  }   \bigg\}       \bigg/         \underset{i \in \Lambda_{\textbf{L}}}{\mathrm{sup}}     \mathrm{Inf} {\tiny \big[ } i ,   \mathcal{A}  {\tiny   \big| \mu^{\prime}    \big]}         
\end{align*}

\begin{align*}
 \\ -                   \underset{i \in V ( \Lambda_{\underline{\chi}})}{\sum }  \bigg\{  { \frac{\mathrm{d}}{\mathrm{d} t}   \mathrm{Inf} {\tiny \big[ \underline{\chi}  , \mathcal{A}  \big| \mu^{\prime} \big]}  } \big/ { \frac{\mathrm{d}}{\mathrm{d} t}  \mathrm{Inf} {\tiny \big[ i  , \mathcal{A}  \big| \mu^{\prime} \big]}  } \bigg\}                \bigg/     \underset{i \in \Lambda_{\textbf{L}}}{\mathrm{sup}}   \mathrm{Inf} {\tiny \big[ } i  ,   \mathcal{A}  {\tiny   \big| \mu^{\prime}    \big]}         
 -       \underset{V ( \Lambda_{\textbf{L}} ) \supset V ( \Lambda_{\underline{\chi}})}{\underset{i \in V ( \Lambda_{\textbf{L}})}{\sum }}  \bigg\{  { \frac{\mathrm{d}}{\mathrm{d} t}   \mathrm{Inf} {\tiny \big[ } \textbf{L} {\tiny , \mathcal{A}  \big| \mu^{\prime} \big]}  }   \end{align*}

    \begin{align*} \big/ { \frac{\mathrm{d}}{\mathrm{d} t}  \mathrm{Inf} {\tiny \big[ i  , \mathcal{A} \big| \mu^{\prime} \big]}  } \bigg\}  \bigg/      \underset{i \in \Lambda_{\textbf{L}}}{\mathrm{sup}}     \mathrm{Inf} {\tiny \big[ } i ,   \mathcal{A}  {\tiny   \big| \mu^{\prime}    \big]}      
\end{align*}

\begin{align*}
 -  \underset{V ( \Lambda_{R^{\prime}} ) \supset V ( \Lambda_{\textbf{L}} ) \supset V ( \Lambda_{\underline{\chi}})}{\underset{i \in V ( \Lambda_{R^{\prime}})}{\sum }}  \bigg\{ \frac{\mathrm{d}}{\mathrm{d} t}  \big\{       {\mathrm{Inf} {\tiny \big[ \underline{\chi}  , \mathcal{A}  \big| \mu^{\prime} \big]}  } \big\}   \frac{\mathrm{d}}{\mathrm{d} t}  \big\{ {\mathrm{Inf} {\tiny \big[ } \textbf{L}  {\tiny , \mathcal{A}  \big| \mu^{\prime} \big]}  }                  \big\}  \big/     { \frac{\mathrm{d}}{\mathrm{d} t}  \mathrm{Inf} {\tiny \big[ i  , \mathcal{A}  \big| \mu^{\prime} \big]}  }   \bigg\}         \bigg/     \underset{i \in \Lambda_{\textbf{L}}}{\mathrm{sup}}    \mathrm{Inf} {\tiny \big[ } i  ,   \mathcal{A}  {\tiny   \big| \mu^{\prime}    \big]}               \bigg\}^{-1} .  \\ \tag{$3.3.1.6.2$} 
\end{align*}

\noindent Proceeding, to obtain the desired up to constants estimate, observe,

\begin{align*}
(3.3.1.6.2)
\end{align*}

\begin{align*}
 \asymp   \bigg\{       \underset{i \in V ( \Lambda_{\underline{\chi}})}{\sum }  \bigg\{  { \frac{\mathrm{d}}{\mathrm{d} t}   \mathrm{Inf} {\tiny \big[ \underline{\chi}  , \mathcal{A}  \big| \mu^{\prime} \big]}  } \big/ { \frac{\mathrm{d}}{\mathrm{d} t}  \mathrm{Inf} {\tiny \big[ i  , \mathcal{A}  \big| \mu^{\prime} \big]}  } \bigg\}     \bigg/    \underset{i \in \Lambda_{\textbf{L}}}{\mathrm{sup}}           \mathrm{Inf} {\tiny \big[ } i  ,   \mathcal{A}  {\tiny   \big| \mu^{\prime}    \big]}   \bigg\}^{-1}        
+ \bigg\{  \underset{V ( \Lambda_{\textbf{L}} ) \supset V ( \Lambda_{\underline{\chi}})}{\underset{i \in V ( \Lambda_{\textbf{L}})}{\sum }}  \bigg\{  { \frac{\mathrm{d}}{\mathrm{d} t}   \mathrm{Inf} {\tiny \big[ } \textbf{L} {\tiny , \mathcal{A}  \big| \mu^{\prime} \big]}  }   \end{align*}

 \begin{align*} \big/ { \frac{\mathrm{d}}{\mathrm{d} t}  \mathrm{Inf} {\tiny \big[ i  , \mathcal{A}  \big| \mu^{\prime} \big]}  } \bigg\}   \bigg/          \underset{i \in \Lambda_{\textbf{L}}}{\mathrm{sup}}     \mathrm{Inf} {\tiny \big[ } i ,   \mathcal{A}  {\tiny   \big| \mu^{\prime}    \big]}     \bigg\}^{-1}   
\end{align*}

\begin{align*}
     +  \bigg\{   \underset{V ( \Lambda_{R^{\prime}} ) \supset V ( \Lambda_{\textbf{L}} ) \supset V ( \Lambda_{\underline{\chi}})}{\underset{i \in V ( \Lambda_{R^{\prime}})}{\sum }}  \bigg\{ \frac{\mathrm{d}}{\mathrm{d} t}  \big\{       {\mathrm{Inf} {\tiny \big[ \underline{\chi}  , \mathcal{A}  \big| \mu^{\prime} \big]}  } \big\}   \frac{\mathrm{d}}{\mathrm{d} t}  \big\{ {\mathrm{Inf} {\tiny \big[ } \textbf{L}  {\tiny , \mathcal{A}  \big| \mu^{\prime} \big]}  }                  \big\}  \big/     { \frac{\mathrm{d}}{\mathrm{d} t}  \mathrm{Inf} {\tiny \big[ i  , \mathcal{A}  \big| \mu^{\prime} \big]}  }   \bigg\}       \bigg/        \underset{i \in \Lambda_{\textbf{L}}}{\mathrm{sup}}      \mathrm{Inf} {\tiny \big[ } i  ,   \mathcal{A}  {\tiny   \big| \mu^{\prime}    \big]}    \bigg\}^{-1}            
\end{align*}

\begin{align*}
 \\ -       \bigg\{             \underset{i \in V ( \Lambda_{\underline{\chi}})}{\sum }  \bigg\{  { \frac{\mathrm{d}}{\mathrm{d} t}   \mathrm{Inf} {\tiny \big[ \underline{\chi}  , \mathcal{A}   \big| \mu^{\prime} \big]}  } \big/ { \frac{\mathrm{d}}{\mathrm{d} t}  \mathrm{Inf} {\tiny \big[ i  , \mathcal{A}  \big| \mu^{\prime} \big]}  } \bigg\}                \bigg/   \underset{i \in \Lambda_{\textbf{L}}}{\mathrm{sup}}     \mathrm{Inf} {\tiny \big[ } i ,   \mathcal{A}  {\tiny   \big| \mu^{\prime}    \big]}   \bigg\}^{-1}      
 -   \bigg\{     \underset{V ( \Lambda_{\textbf{L}} ) \supset V ( \Lambda_{\underline{\chi}})}{\underset{i \in V ( \Lambda_{\textbf{L}})}{\sum }}  \bigg\{  { \frac{\mathrm{d}}{\mathrm{d} t}   \mathrm{Inf} {\tiny \big[ } \textbf{L} {\tiny , \mathcal{A}  \big| \mu^{\prime} \big]}  }   \end{align*}

 \begin{align*}   \big/ { \frac{\mathrm{d}}{\mathrm{d} t}  \mathrm{Inf} {\tiny \big[ i  , \mathcal{A}  \big| \mu^{\prime} \big]}  } \bigg\}   \bigg/    \underset{i \in \Lambda_{\textbf{L}}}{\mathrm{sup}}     \mathrm{Inf} {\tiny \big[ } i ,   \mathcal{A}  {\tiny   \big| \mu^{\prime}    \big]}    \bigg\}^{-1} 
\end{align*}

\begin{align*}
 - \bigg\{  \underset{V ( \Lambda_{R^{\prime}} ) \supset V ( \Lambda_{\textbf{L}} ) \supset V ( \Lambda_{\underline{\chi}})}{\underset{i \in V ( \Lambda_{R^{\prime}})}{\sum }}  \bigg\{ \frac{\mathrm{d}}{\mathrm{d} t}  \big\{       {\mathrm{Inf} {\tiny \big[ \underline{\chi}  , \mathcal{A}  \big| \mu^{\prime} \big]}  } \big\}   \frac{\mathrm{d}}{\mathrm{d} t}  \big\{ {\mathrm{Inf} {\tiny \big[ } \textbf{L}  {\tiny , \mathcal{A}  \big| \mu^{\prime} \big]}  }                  \big\}  \end{align*}

 \begin{align*}      \big/     { \frac{\mathrm{d}}{\mathrm{d} t}  \mathrm{Inf} {\tiny \big[ i  , \mathcal{A}  \big| \mu^{\prime} \big]}  }   \bigg\}      \bigg/     \underset{i \in \Lambda_{\textbf{L}}}{\mathrm{sup}}   \mathrm{Inf} {\tiny \big[ } i ,   \mathcal{A}  {\tiny   \big| \mu^{\prime}    \big]}              \bigg\}^{-1}
 \end{align*}

 \begin{align*}
 \\ \asymp   \bigg\{       \underset{i \in V ( \Lambda_{\textbf{L}})}{\sum }  \bigg\{  { \frac{\mathrm{d}}{\mathrm{d} t}   \mathrm{Inf} {\tiny \big[ } \textbf{L}  {\tiny , \mathcal{A}  \big| \mu^{\prime} \big]}  } \big/ { \frac{\mathrm{d}}{\mathrm{d} t}  \mathrm{Inf} {\tiny \big[ i  , \mathcal{A}  \big| \mu^{\prime} \big]}  } \bigg\}     \bigg/       \underset{i \in \Lambda_{\textbf{L}}}{\mathrm{sup}}           \mathrm{Inf} {\tiny \big[ } i ,   \mathcal{A}  {\tiny   \big| \mu^{\prime}    \big]}     \bigg\}^{-1}        
+ \bigg\{  \underset{V ( \Lambda_{\textbf{L}} ) \supset V ( \Lambda_{\underline{\chi}})}{\underset{i \in V ( \Lambda_{\textbf{L}})}{\sum }}  \bigg\{  { \frac{\mathrm{d}}{\mathrm{d} t}   \mathrm{Inf} {\tiny \big[ } \textbf{L} {\tiny , \mathcal{A}  \big| \mu^{\prime} \big]}  }  \end{align*}

    \begin{align*}  \big/ { \frac{\mathrm{d}}{\mathrm{d} t}  \mathrm{Inf} {\tiny \big[ i  , \mathcal{A}  \big| \mu^{\prime} \big]}  } \bigg\}      \bigg/      \underset{i \in \Lambda_{\textbf{L}}}{\mathrm{sup}}      \mathrm{Inf} {\tiny \big[ } i ,   \mathcal{A}  {\tiny   \big| \mu^{\prime}    \big]}    \bigg\}^{-1}   
\end{align*}

\begin{align*}
     +  \bigg\{   \underset{V ( \Lambda_{R^{\prime}} ) \supset V ( \Lambda_{\textbf{L}} ) \supset V ( \Lambda_{\underline{\chi}})}{\underset{i \in V ( \Lambda_{R^{\prime}})}{\sum }}  \bigg\{  \bigg\{ \frac{\mathrm{d}}{\mathrm{d} t}  \big\{ {\mathrm{Inf} {\tiny \big[ } \textbf{L}  {\tiny , \mathcal{A}  \big| \mu^{\prime} \big]}  }                  \big\} \bigg\}^2  \bigg/     { \frac{\mathrm{d}}{\mathrm{d} t}  \mathrm{Inf} {\tiny \big[ i  , \mathcal{A}  \big| \mu^{\prime} \big]}  }   \bigg\}       \bigg/   \underset{i \in \Lambda_{\textbf{L}}}{\mathrm{sup}}       \mathrm{Inf} {\tiny \big[ } i ,   \mathcal{A}  {\tiny   \big| \mu^{\prime}    \big]}   \bigg\}^{-1}            
\end{align*} 
}

 \bigskip 

\begin{tabular}{|l|l|l|} \hline
\parbox[t]{0.5\textwidth}{ 
  \begin{itemize} 
  \item[$\bullet$] \underline{Objects}

 \bigskip

\bigskip 
 
    \item[$\bullet$] $ (1) \equiv        \underset{i \in V ( \textbf{Z}^2)}{\underset{R \leq R^{\prime} <  \underline{\chi}}{\sum}}   R^{\prime} \cdot    \bigg\{      \frac{ \frac{\mathrm{d}}{\mathrm{d} t}  \mathrm{Inf} {\tiny \big[ R^{\prime}  , \mathcal{A}   \big| \mu^{\prime} \big]}  }{ \frac{\mathrm{d}}{\mathrm{d} t}  \mathrm{Inf} {\tiny \big[ i  , \mathcal{A}   \big| \mu^{\prime} \big]}  }      \bigg\}  $ $  \bigg/    \bigg(  \underset{1 \leq R^{\prime\prime\prime} \leq R^{\prime\prime}}{\sum}       \frac{\mathrm{d}}{\mathrm{d} t} \bigg\{   \frac{\mathrm{d}}{\mathrm{d} \rho }        \mathrm{Inf} {\tiny \big[ } {\tiny          \big| \mu^{\prime}           \big] }       \bigg\}        \bigg) $

   \bigskip

      \item[$\bullet$]  $ (2) \equiv      \underset{i \in V ( \textbf{Z}^2)}{\underset{R \leq R^{\prime} <  \underline{\chi}}{\sum}}   R^{\prime} \cdot    \bigg\{      \frac{ \frac{\mathrm{d}}{\mathrm{d} t}  \mathrm{Inf} {\tiny \big[ R^{\prime}  , \mathcal{A}   \big| \mu^{\prime} \big]}  }{ \frac{\mathrm{d}}{\mathrm{d} t}  \mathrm{Inf} {\tiny \big[ i  , \mathcal{A}   \big| \mu^{\prime} \big]} \times \frac{\mathrm{d}}{\mathrm{d} t} \big\{   \frac{\mathrm{d}}{\mathrm{d} \rho }        \mathrm{Inf} {\tiny \big[ } {\tiny       \big| \mu^{\prime}      \big] } \big\}       }      \bigg\}          $

   \end{itemize}
} &  
\parbox[t]{0.4\textwidth}{ 
  \begin{itemize} 

   \item[$\bullet$] \underline{Up to constants estimate} 
   
 \bigskip 

  \bigskip

    \bigskip

 \bigskip 

  \bigskip  

   \bigskip

   \bigskip 

    \bigskip

   \bigskip  

      \item[$\bullet$] $(1) \asymp (2) $

  \end{itemize}
} \\ \hline 
\end{tabular}

\bigskip 
\noindent \textit{Table 9}. A collection of the up to constants estimates used in arguments for \textbf{Corollary} \textit{3.3.1.1}.

{\small 
\begin{align*}
 \\ -       \bigg\{             \underset{i \in V ( \Lambda_{\underline{\chi}})}{\sum }  \bigg\{  { \frac{\mathrm{d}}{\mathrm{d} t}   \mathrm{Inf} {\tiny \big[ \underline{\chi}  , \mathcal{A}  \big| \mu^{\prime} \big]}  } \big/ { \frac{\mathrm{d}}{\mathrm{d} t}  \mathrm{Inf} {\tiny \big[ i  , \mathcal{A}  \big| \mu^{\prime} \big]}  } \bigg\}                \bigg/    \underset{i \in \Lambda_{\textbf{L}}}{\mathrm{sup}}     \mathrm{Inf} {\tiny \big[ } i  ,   \mathcal{A}  {\tiny   \big| \mu^{\prime}    \big]}   \bigg\}^{-1}      
 -   \bigg\{     \underset{V ( \Lambda_{\textbf{L}} ) \supset V ( \Lambda_{\underline{\chi}})}{\underset{i \in V ( \Lambda_{\textbf{L}})}{\sum }}  \bigg\{  { \frac{\mathrm{d}}{\mathrm{d} t}   \mathrm{Inf} {\tiny \big[ } \textbf{L} {\tiny , \mathcal{A}  \big| \mu^{\prime} \big]}  }  \end{align*}

    \begin{align*}  \big/ { \frac{\mathrm{d}}{\mathrm{d} t}  \mathrm{Inf} {\tiny \big[ i  , \mathcal{A}  \big| \mu^{\prime} \big]}  } \bigg\}  \bigg/      \underset{i \in \Lambda_{\textbf{L}}}{\mathrm{sup}}     \mathrm{Inf} {\tiny \big[ } i ,   \mathcal{A}  {\tiny   \big| \mu^{\prime}    \big]}     \bigg\}^{-1} 
\end{align*}

\begin{align*}
 - \bigg\{  \underset{V ( \Lambda_{R^{\prime}} ) \supset V ( \Lambda_{\textbf{L}} ) \supset V ( \Lambda_{\underline{\chi}})}{\underset{i \in V ( \Lambda_{R^{\prime}})}{\sum }}  \bigg\{ \bigg\{ \frac{\mathrm{d}}{\mathrm{d} t}  \big\{       {\mathrm{Inf} {\tiny \big[ \underline{\chi}  , A  \big| \mu^{\prime} \big]}  } \big\} \bigg\}^2 \bigg/     { \frac{\mathrm{d}}{\mathrm{d} t}  \mathrm{Inf} {\tiny \big[ i  , A  \big| \mu^{\prime} \big]}  }   \bigg\}         \bigg/   \underset{i \in \Lambda_{\textbf{L}}}{\mathrm{sup}}         \mathrm{Inf} {\tiny \big[ } i ,   \mathcal{A}  {\tiny   \big| \mu^{\prime}    \big]}          \bigg\}^{-1}
 \end{align*}

  \begin{align*}
               \\ \asymp         C \big( t , \rho , \rho_c , R^{\prime} \big)                     +     C \big( t , \rho , \rho_c , R^{\prime} \big)   +     C \big( t , \rho , \rho_c , R^{\prime} \big)           +      C \big( t , \rho , \rho_c , R^{\prime} \big)    +  C \big( t , \rho , \rho_c , R^{\prime} \big)      +  C \big( t , \rho , \rho_c , R^{\prime} \big)      
               \end{align*}

  \begin{align*}
               \\ \asymp         C \big( t , \rho , \rho_c , R^{\prime} \big)                  ,   
               \end{align*}

}

\noindent as,

{\small

\begin{align*}
    0   \lesssim   \mathrm{Inf} {\tiny \big[} 0 , \mathcal{A} {\tiny \big| \mu^{\prime} \big] }   \lesssim   \mathrm{Inf} {\tiny \big[} \underline{\chi} , \mathcal{A}  {\tiny \big| \mu^{\prime} \big] }  \lesssim   \mathrm{Inf} {\tiny \big[} \textbf{L} , \mathcal{A}  {\tiny \big| \mu^{\prime} \big] }    ,
\end{align*}

\begin{align*}
\Bigg\Updownarrow
\end{align*}

\begin{align*}
     0   \lesssim   \mathrm{Inf} {\tiny \big[} 0 , \mathcal{A}  {\tiny \big| \mu^{\prime} \big] }   \lesssim   \underset{1 \leq R {\tiny \big( \underline{\chi}  \big) } \leq \underline{\chi}}{\sum} \mathrm{Inf} {\tiny \big[} R {\tiny \big( \underline{\chi}  \big) }, \mathcal{A}  {\tiny \big| \mu^{\prime} \big] }  \lesssim   \underset{1 \leq R {\tiny \big( \textbf{L}  \big) } \leq \underline{\chi}}{\sum}  \mathrm{Inf} {\tiny \big[} R {\tiny \big(}  \textbf{L} {\tiny \big) } , \mathcal{A}  {\tiny \big| \mu^{\prime} \big] }       ,
\end{align*}

\begin{align*}
\Bigg\Updownarrow
\end{align*}

\begin{align*}
    \mathrm{Inf} {\tiny \big[ } \textbf{L}  , \mathcal{A}  {\tiny \big| \mu^{\prime} \big] }        -   \underset{i \in \Lambda_{\underline{\chi}}}{\bigcup }  \mathrm{Inf} {\tiny \big[ } i , \mathcal{A}  {\tiny \big| \mu^{\prime} \big] }    \gtrsim     \mathrm{Inf} {\tiny \big[ } \underline{\chi}  , \mathcal{A}  {\tiny \big| \mu^{\prime} \big] }        -   \underset{i \in \Lambda_{\underline{\chi}}}{\bigcup }  \mathrm{Inf} {\tiny \big[ } i , \mathcal{A}  {\tiny \big| \mu^{\prime} \big] }                   ,
\end{align*}

}

\noindent from which we conclude the argument. \boxed{}

\subsection{{Corollary} \textit{3.3.1.1} (the relationship between the derivative of a nondecreasing event and the characteristic length, and also with the correlation length)}

\noindent \textit{Proof of Corollary 3.3.1.1}. Suppose $\mathcal{A} \in {\tiny \big\{ A , A_{\sigma} \big\}}$. To establish that $\textbf{(i)}$ and $\textbf{(ii)}$ simultaneously hold it suffices to prove that estimates of the form,

{\small \begin{align*}
            \bigg(  \underset{1 \leq R^{\prime\prime\prime} \leq R^{\prime\prime}}{\sum}       \frac{\mathrm{d}}{\mathrm{d} t} \bigg\{   \frac{\mathrm{d}}{\mathrm{d} \rho }      \textbf{P}_{t} {\tiny \big[  \mathcal{A}  {\tiny \big( R^{\prime\prime\prime} \big) } \big]}            \bigg\}        \bigg)  \bigg/ \bigg(   R^2 \cdot     \frac{\mathrm{d}}{\mathrm{d} t} \bigg\{         \mathrm{Inf} {\tiny \big[ i , \mathcal{A}   \big| \mu^{\prime} \big]}     \bigg\}     +            \underset{i \in V ( \textbf{Z}^2)}{\underset{R \leq R^{\prime} <  \underline{\chi}}{\sum}}   R^{\prime} \cdot    \bigg\{      \frac{ \frac{\mathrm{d}}{\mathrm{d} t}  \mathrm{Inf} {\tiny \big[ R^{\prime}  , \mathcal{A}   \big| \mu^{\prime} \big]}  }{ \frac{\mathrm{d}}{\mathrm{d} t}  \mathrm{Inf} {\tiny \big[ i  , \mathcal{A}  \big| \mu^{\prime} \big]}  }      \bigg\}      \end{align*}

       \begin{align*} +    \underset{i \in V ( \textbf{Z}^2)}{\underset{\underline{\chi}  \leq R^{\prime} \leq \textbf{L} }{\sum}} R^{\prime} \cdot             \bigg\{      \frac{ \frac{\mathrm{d}}{\mathrm{d} t}  \mathrm{Inf} {\tiny \big[ R^{\prime}  , \mathcal{A}   \big| \mu^{\prime} \big]}  }{ \frac{\mathrm{d}}{\mathrm{d} t}  \mathrm{Inf} {\tiny \big[ i  , \mathcal{A}   \big| \mu^{\prime} \big]}  }      \bigg\}           +   \underset{i \in V ( \textbf{Z}^2 )}{\underset{\textbf{L} < R^{\prime} \leq R^{\prime\prime}}{\sum}}          R^{\prime} \cdot     \frac{\mathrm{d}}{\mathrm{d} t} \bigg\{       {\mathrm{Inf} {\tiny \big[ R^{\prime}  , \mathcal{A}   \big| \mu^{\prime} \big]}  } \bigg\} \cdot  \frac{\mathrm{d}}{\mathrm{d} t}  \bigg\{ {\mathrm{Inf} {\tiny \big[ i  , \mathcal{A}   \big| \mu^{\prime} \big]}  }                  \bigg\}   \bigg)   .  
\end{align*}

\begin{align*}
  \equiv    P^{\prime}_{t^{\prime}}   ,
\end{align*}

}

\begin{figure}
\begin{center}
\includegraphics[width=0.8\columnwidth]{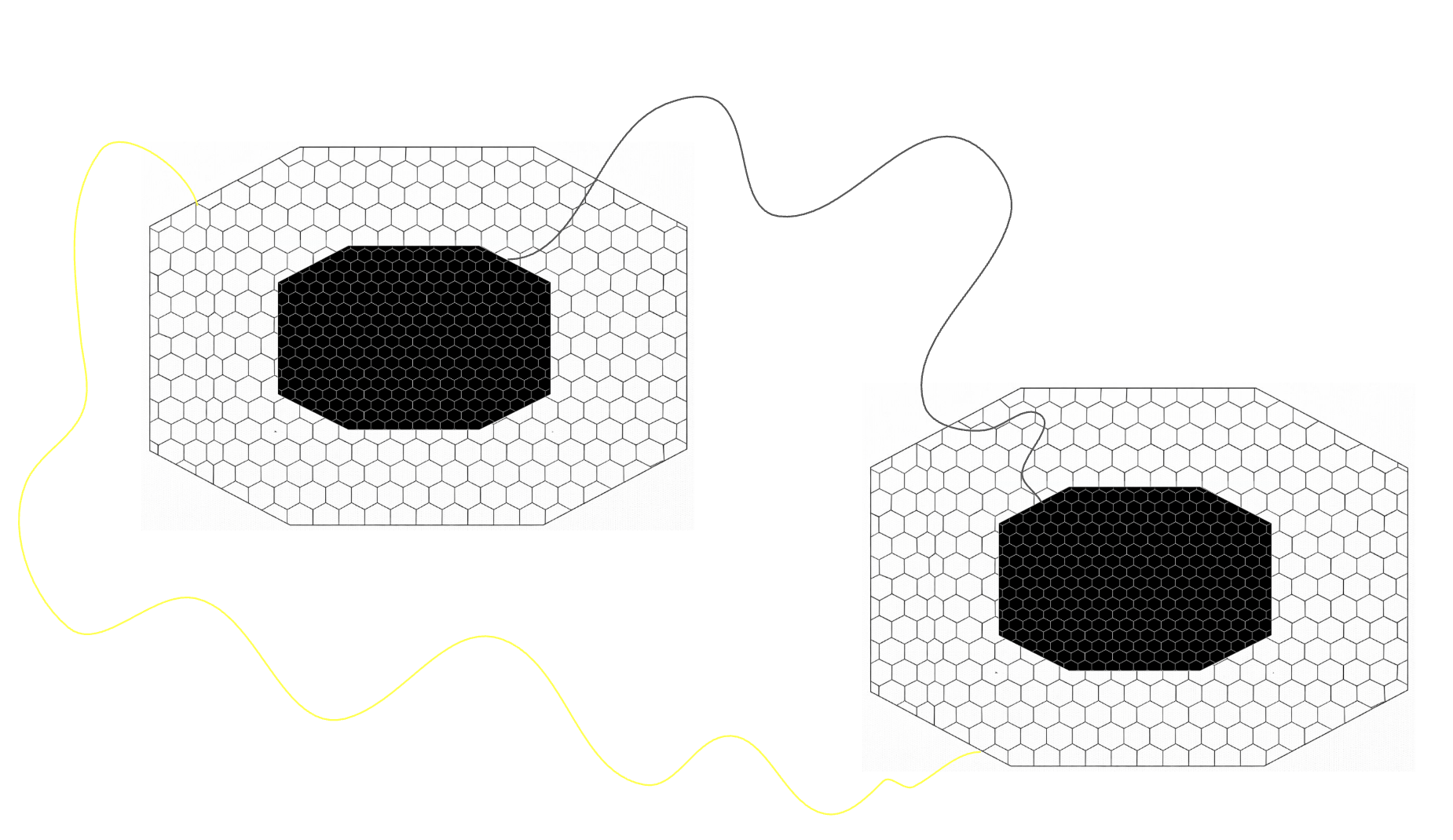}
\end{center}
\caption{\textit{A depiction of the connected components (colored in black and yellow, respectively), between the primal and dual petals of two disjoint annuli domains for the hexagonal lattice, which is related to the arguments provided for the square lattice for the bootstrap percolation model.}}
\end{figure}

\noindent corresponding to the up to constant estimate for the derivative of a nondecreasing event above the scale of the correlation length, for which,

{\small \begin{align*}
     \bigg( \underset{1 \leq R^{\prime\prime} \leq \underline{\chi}}{\sum}       \frac{\mathrm{d}}{\mathrm{d} t} \bigg\{   \frac{\mathrm{d}}{\mathrm{d} \rho }      \textbf{P}_{t} {\tiny \big[  \mathcal{A}  {\tiny \big( R^{\prime\prime} \big) } \big]}            \bigg\}      \bigg)    \bigg/ \bigg(   R^2 \cdot   \frac{\mathrm{d}}{\mathrm{d} t} \bigg\{    \mathrm{Inf} {\tiny \big[ i , \mathcal{A}  \big| \mu^{\prime} \big]}    \bigg\}    +          \underset{i \in V ( \textbf{Z}^2)}{\underset{R \leq R^{\prime} \leq \underline{\chi}}{\sum}}   R^{\prime} \cdot  \bigg\{   \frac{ \frac{\mathrm{d}}{\mathrm{d} t}   \mathrm{Inf} {\tiny \big[ R^{\prime}  , \mathcal{A}  \big| \mu^{\prime} \big]}  }{ \frac{\mathrm{d}}{\mathrm{d} t}  \mathrm{Inf} {\tiny \big[ i  , \mathcal{A}   \big| \mu^{\prime} \big]}  }      \bigg\}       \bigg)   , 
\end{align*}

\begin{align*}
    \bigg(         \underset{1 \leq R^{\prime\prime} \leq \textbf{L}}{\sum}       \frac{\mathrm{d}}{\mathrm{d} t} \bigg\{   \frac{\mathrm{d}}{\mathrm{d} \rho }      \textbf{P}_{t} {\tiny \big[  \mathcal{A} {\tiny \big( R^{\prime\prime} \big) } \big]}            \bigg\}  \bigg)          \bigg/ \bigg(  R^2 \cdot   \frac{\mathrm{d}}{\mathrm{d} t} \bigg\{      \mathrm{Inf} {\tiny \big[ i , \mathcal{A}  \big| \mu^{\prime} \big]} \bigg\}  +          \underset{i \in V ( \textbf{Z}^2)}{\underset{R \leq R^{\prime} <  \underline{\chi}}{\sum}}   R^{\prime} \cdot   \bigg\{      \frac{ \frac{\mathrm{d}}{\mathrm{d} t}   \mathrm{Inf} {\tiny \big[ R^{\prime}  , \mathcal{A}  \big| \mu^{\prime} \big]}  }{ \frac{\mathrm{d}}{\mathrm{d} t}  \mathrm{Inf} {\tiny \big[ i  , \mathcal{A}  \big| \mu^{\prime} \big]}  }      \bigg\}  \end{align*}
       }

 {\small       \begin{align*}  +    \underset{i \in V ( \textbf{Z}^2)}{\underset{\underline{\chi}  \leq R^{\prime} \leq \textbf{L}}{\sum}} R^{\prime}  \cdot              \bigg\{      \frac{ \frac{\mathrm{d}}{\mathrm{d} t}  \mathrm{Inf} {\tiny \big[ R^{\prime}  , \mathcal{A}  \big| \mu^{\prime} \big]}  }{ \frac{\mathrm{d}}{\mathrm{d} t}  \mathrm{Inf} {\tiny \big[ i  , \mathcal{A}  \big| \mu^{\prime} \big]}  }      \bigg\}  \bigg)    , 
\end{align*}

}

\noindent below the characteristic length and up to the scale of the correlation length, respectively, can also be inferred to hold. By direct computation above $\textbf{L}$, 

 {\small

\begin{align*}
    P^{\prime}_{t^{\prime}}     
\end{align*}

}

\bigskip

\begin{tabular}{|l|l|l|} \hline
\parbox[t]{0.5\textwidth}{ 
  \begin{itemize} 
  \item[$\bullet$] \underline{Objects}

 \bigskip

\bigskip 
 
    \item[$\bullet$] $ (1) \equiv R^{\prime} \cdot   \bigg\{      \frac{ \frac{\mathrm{d}}{\mathrm{d} t}  \mathrm{Inf} {\tiny \big[ R^{\prime}  , \mathcal{A}  \big| \mu^{\prime} \big]}  }{ \frac{\mathrm{d}}{\mathrm{d} t}  \mathrm{Inf} {\tiny \big[ i  , \mathcal{A}  \big| \mu^{\prime} \big]}  }      \bigg\}      \bigg/       \frac{\mathrm{d}}{\mathrm{d} t} \bigg\{   \frac{\mathrm{d}}{\mathrm{d} \rho }      \mathrm{Inf} {\tiny \big[     R       , \mathcal{A}                           \big| \mu^{\prime}                  \big]}     \bigg\}  $

   \bigskip

      \item[$\bullet$]  $  (2) \equiv   R^{\prime} \cdot   \bigg\{      \frac{ \frac{\mathrm{d}}{\mathrm{d} t}  \mathrm{Inf} {\tiny \big[ R^{\prime}  , \mathcal{A}  \big| \mu^{\prime} \big]}  }{ \frac{\mathrm{d}}{\mathrm{d} t}  \mathrm{Inf} {\tiny \big[ i  , \mathcal{A}  \big| \mu^{\prime} \big]} \times \frac{\mathrm{d}}{\mathrm{d} t} \big\{   \frac{\mathrm{d}}{\mathrm{d} \rho }      \mathrm{Inf} {\tiny \big[           R  , \mathcal{A}    \big| \mu^{\prime}        \big]}     \big\}    }      \bigg\}          $

\bigskip

         \item[$\bullet$] $ (3) \equiv  R^{\prime}   \cdot      \bigg\{      \frac{ \frac{\mathrm{d}}{\mathrm{d} t}  \mathrm{Inf} {\tiny \big[ R^{\prime}  , \mathcal{A}  \big| \mu^{\prime} \big]}  }{ \frac{\mathrm{d}}{\mathrm{d} t}  \mathrm{Inf} {\tiny \big[ i  , \mathcal{A}  \big| \mu^{\prime} \big]}  }      \bigg\}         \bigg/      \frac{\mathrm{d}}{\mathrm{d} t} \bigg\{   \frac{\mathrm{d}}{\mathrm{d} \rho }      \mathrm{Inf} {\tiny \big[              R , \mathcal{A}      \big| \mu^{\prime}  \big]}     \bigg\}          $

   \bigskip

      \item[$\bullet$] $ (4) \equiv R^{\prime} \cdot               \bigg\{      \frac{ \frac{\mathrm{d}}{\mathrm{d} t}  \mathrm{Inf} {\tiny \big[ R^{\prime}  , \mathcal{A}  \big| \mu^{\prime} \big]}  }{ \frac{\mathrm{d}}{\mathrm{d} t}  \mathrm{Inf} {\tiny \big[ i  , \mathcal{A}  \big| \mu^{\prime} \big]}  \times   \frac{\mathrm{d}}{\mathrm{d} t}  \big\{ \frac{\mathrm{d}}{\mathrm{d} \rho }      \mathrm{Inf} {\tiny \big[   R  , \mathcal{A}  \big| \mu^{\prime} \big]}  \big\}   }      \bigg\}    $

   \end{itemize}
} &  
\parbox[t]{0.4\textwidth}{ 
  \begin{itemize} 

   \item[$\bullet$] \underline{Up to constants estimate} 
   
 \bigskip 

    \bigskip 

        \bigskip 

         \bigskip 

  \bigskip 
   \item[$\bullet$] $(1) \asymp (2) $

   \bigskip

   \bigskip

\bigskip 

   \bigskip 
            
 \bigskip

   \bigskip

      \item[$\bullet$] $(3) \asymp (4) $ 

  \end{itemize}
} \\ \hline 
\end{tabular}

\bigskip 
\noindent \textit{Table 10}. A collection of the up to constants estimates used in arguments for \textbf{Proposition} \textit{3.3.1.1}.

\bigskip

\begin{tabular}{|l|l|l|} \hline
\parbox[t]{0.6\textwidth}{ 
  \begin{itemize} 
  \item[$\bullet$] \underline{Objects}

 \bigskip

\bigskip 
 
    \item[$\bullet$] $ (1) \equiv  \bigg|   \mathrm{log} \bigg[    \frac{\Delta_{\rho ( t )} {\tiny \big( R \big)}}{\Delta_{\rho_c ( t )}  {\tiny \big( R \big)} }     \bigg]          \bigg|    \bigg/          \mathcal{C}_2 \bigg(  \int_0^{t} \int_{\rho_c}^{\rho}                \underset{i \in V ( \textbf{Z}^2)}{\underset{1 \leq i \leq R}{\sum}}   i \cdot   \frac{\mathrm{d}}{\mathrm{d} t} \bigg\{    \mathrm{Inf} {\tiny \big[ i  , \mathcal{A}  \big| \mu^{\prime} \big]}    \bigg\}   \bigg) $

   \bigskip

\item[$\bullet$] $ (2) \equiv \big| \mathrm{log} \big[  \Delta_{\rho ( t )} {\tiny \big( R \big)} \big] \big|    \bigg/   \bigg(  \int_0^{t} \int_{\rho_c}^{\rho}                \underset{i \in V ( \textbf{Z}^2)}{\underset{1 \leq i \leq R}{\sum}}   i \cdot   \frac{\mathrm{d}}{\mathrm{d} t} \bigg\{    \mathrm{Inf} {\tiny \big[ i  , \mathcal{A}  \big| \mu^{\prime} \big]}    \bigg\}   \bigg) 
   $

   \bigskip 

      \item[$\bullet$]  $ (3) \equiv   \bigg|   \mathrm{log} \bigg[    \frac{\Delta_{\rho ( t )} {\tiny \big( R \big)}}{\Delta_{\rho_c ( t )}  {\tiny \big( R \big)} }     \bigg]          \bigg|      \bigg/  \bigg( \mathcal{C}_2  \times    \int_0^{t} \int_{\rho_c}^{\rho}             \underset{i \in V ( \textbf{Z}^2)}{\underset{R \leq R^{\prime} <  \underline{\chi}}{\sum}}   R^{\prime} \cdot    \bigg\{      \frac{ \frac{\mathrm{d}}{\mathrm{d} t}  \mathrm{Inf} {\tiny \big[ R^{\prime}  , \mathcal{A}  \big| \mu^{\prime} \big]}  }{ \frac{\mathrm{d}}{\mathrm{d} t}  \mathrm{Inf} {\tiny \big[ i  , \mathcal{A}  \big| \mu^{\prime} \big]}  }      \bigg\} \bigg)   $

         \bigskip

         \item[$\bullet$] $  (4) \equiv \big| \mathrm{log} \big[  \Delta_{\rho ( t )} {\tiny \big( R \big)} \big] \big|          \bigg/     \bigg(  \int_0^{t} \int_{\rho_c}^{\rho}                \underset{i \in V ( \textbf{Z}^2)}{\underset{\underline{\chi}  \leq R^{\prime} \leq \textbf{L} }{\sum}} R^{\prime} \cdot               \bigg\{      \frac{\frac{\mathrm{d}}{\mathrm{d} t}  \mathrm{Inf} {\tiny \big[ R^{\prime}  , \mathcal{A}  \big| \mu^{\prime} \big]}  }{ \frac{\mathrm{d}}{\mathrm{d} t}  \mathrm{Inf} {\tiny \big[ i  , \mathcal{A}  \big| \mu^{\prime} \big]}  }      \bigg\}   \bigg)   
  $

   \bigskip

      \item[$\bullet$]  $ (5) \equiv   \bigg|   \mathrm{log} \bigg[    \frac{\Delta_{\rho ( t )} {\tiny \big( R \big)}}{\Delta_{\rho_c ( t )}  {\tiny \big( R \big)} }     \bigg]          \bigg|      \bigg/  \bigg( \mathcal{C}_2  \times   \int_0^{t} \int_{\rho_c}^{\rho}  
  \underset{i \in V ( \textbf{Z}^2 )}{\underset{\textbf{L} < R^{\prime} \leq R^{\prime\prime}}{\sum}}          R^{\prime} \cdot     \frac{\mathrm{d}}{\mathrm{d} t} \bigg\{       {\mathrm{Inf} {\tiny \big[ R^{\prime}  , \mathcal{A}   \big| \mu^{\prime} \big]}  } \bigg\} \cdot \frac{\mathrm{d}}{\mathrm{d} t}  \bigg\{ {\mathrm{Inf} {\tiny \big[ i  , \mathcal{A}  \big| \mu^{\prime} \big]}  }                  \bigg\}  \bigg)   $

      \bigskip

      \item[$\bullet$] $(6) \equiv   \big| \mathrm{log} \big[  \Delta_{\rho ( t )} {\tiny \big( R \big)} \big] \big|      \bigg/   \bigg(      \int_0^{t} \int_{\rho_c}^{\rho}  
  \underset{i \in V ( \textbf{Z}^2 )}{\underset{\textbf{L} < R^{\prime} \leq R^{\prime\prime}}{\sum}}          R^{\prime}$ $\cdot \frac{\mathrm{d}}{\mathrm{d} t} \bigg\{       {\mathrm{Inf} {\tiny \big[ R^{\prime}  , \mathcal{A}  \big| \mu^{\prime} \big]}  } \bigg\}  \bigg) $

   \end{itemize}
} &  
\parbox[t]{0.35\textwidth}{ 
  \begin{itemize} 

   \item[$\bullet$] \underline{Up to constants estimate}

 \bigskip

 \bigskip 

  \bigskip 

 \bigskip 

  \bigskip 

  \bigskip 

   \bigskip 

  \bigskip  

   \bigskip

      \item[$\bullet$] $(1) \asymp (2) $

         \bigskip 

  \bigskip 

   \bigskip 

  \bigskip 

   \bigskip 

  \bigskip

   \bigskip

    \bigskip 

  \bigskip  

   \bigskip 

  \bigskip  

      \item[$\bullet$] $(3) \asymp (4) $

    \bigskip 

      \bigskip 

        \bigskip 

        \bigskip 

      \bigskip 

        \bigskip

      \bigskip 

        \bigskip 

        \bigskip 

      \bigskip 

        \bigskip  

              \bigskip

     \item[$\bullet$] $(5) \asymp (6) $

  \end{itemize}
} \\ \hline 
\end{tabular}

\bigskip 
\noindent \textit{Table 11}. A collection of the up to constants estimates used in arguments for \textbf{Proposition} \textit{3.3.1.2}.  
   \bigskip

\begin{tabular}{|l|l|l|} \hline
\parbox[t]{0.6\textwidth}{ 
  \begin{itemize} 
  \item[$\bullet$] \underline{Objects}

 \bigskip

\bigskip 
 
    \item[$\bullet$] $ (1) \equiv  \int_0^{t} \int_{\rho_c}^{\rho}   \bigg[        \underset{i \in V ( \textbf{Z}^2)}{\underset{1 \leq i \leq R}{\sum}}   \bigg\{ i \cdot   \frac{\mathrm{d}}{\mathrm{d} t} \bigg\{    \mathrm{Inf} {\tiny \big[ i , \mathcal{A}  \big| \mu^{\prime} \big]}    \bigg\}   \bigg/     \big| \mathrm{log}  \big[ {\Delta_{\rho } {\tiny \big( R \big)}}    \big]           \big| \bigg]     $

   \bigskip

\item[$\bullet$] $(2) \equiv \int_0^{t} \int_{\rho_c}^{\rho}   \bigg[        \underset{i \in V ( \textbf{Z}^2)}{\underset{1 \leq i \leq R}{\sum}}   \bigg\{ i \cdot   \frac{\mathrm{d}}{\mathrm{d} t} \bigg\{    \mathrm{Inf} {\tiny \big[ i , \mathcal{A}  \big| \mu^{\prime} \big]}    \bigg\}   \bigg/     \big| \mathrm{log}  \big[ {\Delta_{\rho } {\tiny \big( R \big)}}    \big]           \big| \bigg\}        $

\bigskip 

\item[$\bullet$] $ (3) \equiv \int_0^{t} \int_{\rho_c}^{\rho}     \bigg[     \underset{i \in V ( \textbf{Z}^2)}{\underset{1 \leq i \leq R}{\sum}}   \bigg\{        i \cdot    \underset{i \in V ( \textbf{Z}^2)}{\underset{1 \leq i \leq R}{\sum}}     \frac{\mathrm{d}}{\mathrm{d} t} \bigg\{    \mathrm{Inf} {\tiny \big[ i , \mathcal{A}  \big| \mu^{\prime} \big]}    \bigg\}     \bigg/     \big|  \mathrm{log}  \big[ {\Delta_{\rho ( t )} {\tiny \big( R \big)}}    \big]            \big|      \bigg\}         \bigg]   
   $

   \bigskip

      \bigskip

\item[$\bullet$] $(4) \equiv \int_0^{t} \int_{\rho_c}^{\rho}   \bigg[     \underset{i \in V ( \textbf{Z}^2)}{\underset{1 \leq i \leq R}{\sum}}   \bigg\{ i \cdot   \frac{\mathrm{d}}{\mathrm{d} t} \bigg\{    \mathrm{Inf} {\tiny \big[ i , \mathcal{A}  \big| \mu^{\prime} \big]}    \bigg\}     \bigg/     \big|  \mathrm{log}  \big[ {\Delta_{\rho ( t )} {\tiny \big( R \big)}}    \big]            \big|   \bigg\}         \bigg]     $

\bigskip 

\bigskip 

      \item[$\bullet$]  $ (5) \equiv  \int_0^{t} \int_{\rho_c}^{\rho}  \bigg[   \underset{i \in V ( \textbf{Z}^2 )}{\underset{\textbf{L} < R^{\prime} \leq R^{\prime\prime}}{\sum}}          R^{\prime} \cdot     \frac{\mathrm{d}}{\mathrm{d} t} \bigg\{       {\mathrm{Inf} {\tiny \big[ R^{\prime}  , \mathcal{A}  \big| \mu^{\prime} \big]}  } \bigg\}  \cdot \frac{\mathrm{d}}{\mathrm{d} t}  \bigg\{ {\mathrm{Inf} {\tiny \big[ i  , \mathcal{A}  \big| \mu^{\prime} \big]}  }                  \bigg\}                      \bigg/    \big|   \mathrm{log} \big[ {\Delta_{\rho ( t )} {\tiny \big( R \big)}}    \big]          \big|  \bigg]   $

\bigskip

         \bigskip

         \item[$\bullet$] $  (6) \equiv   \int_0^{t} \int_{\rho_c}^{\rho}  \bigg[    \underset{i \in V ( \textbf{Z}^2 )}{\underset{\textbf{L} < R^{\prime} \leq R^{\prime\prime}}{\sum}}          R^{\prime} \cdot     \frac{\mathrm{d}}{\mathrm{d} t} \bigg\{       {\mathrm{Inf} {\tiny \big[ R^{\prime}  , \mathcal{A}  \big| \mu^{\prime} \big]}  } \bigg\}  \cdot \frac{\mathrm{d}}{\mathrm{d} t}  \bigg\{ {\mathrm{Inf} {\tiny \big[ i  , \mathcal{A}  \big| \mu^{\prime} \big]}  }                  \bigg\}                      \bigg/    \big|   \mathrm{log} \big[ {\Delta_{\rho } {\tiny \big( R \big)}}    \big]          \big|         \bigg]     
  $

   \end{itemize}
} &  
\parbox[t]{0.35\textwidth}{ 
  \begin{itemize} 

   \item[$\bullet$] \underline{Up to constants estimate}

 \bigskip

 \bigskip 

  \bigskip 

 \bigskip 

  \bigskip 

  \bigskip 

   \bigskip 

  \bigskip  

   \bigskip

      \item[$\bullet$] $(1) \asymp (2) $

         \bigskip 

  \bigskip 

   \bigskip 

  \bigskip 

   \bigskip 

  \bigskip

   \bigskip

    \bigskip 

  \bigskip  

   \bigskip 

  \bigskip

  \bigskip 

  \bigskip   

      \item[$\bullet$] $(3) \asymp (4) $

    \bigskip 

      \bigskip 

        \bigskip 

        \bigskip 

      \bigskip 

        \bigskip

      \bigskip 

        \bigskip 

        \bigskip 

      \bigskip 

        \bigskip  

              \bigskip   

              \bigskip

     \item[$\bullet$] $(5) \asymp (6) $

  \end{itemize}
} \\ \hline 
\end{tabular}

\bigskip 
\noindent \textit{Table 12}. A collection of the up to constants estimates used in arguments for \textbf{Proposition} \textit{3.3.1.2}.

\bigskip

{\small 

\begin{align*}
  \\    \overset{(\textit{Linearity} )}{\asymp }      \bigg\{        R^2 \cdot     \frac{\mathrm{d}}{\mathrm{d} t} \bigg\{         \mathrm{Inf} {\tiny \big[ i , \mathcal{A}  \big| \mu^{\prime} \big]}     \bigg\}              \bigg/   \bigg(  \underset{1 \leq R^{\prime\prime\prime} \leq R^{\prime\prime}}{\sum}       \frac{\mathrm{d}}{\mathrm{d} t} \bigg\{   \frac{\mathrm{d}}{\mathrm{d} \rho }      \textbf{P}_{t} {\tiny \big[  \mathcal{A} {\tiny \big( R^{\prime\prime\prime} \big) } \big]}            \bigg\}        \bigg)  +            \underset{i \in V ( \textbf{Z}^2)}{\underset{R \leq R^{\prime} <  \underline{\chi}}{\sum}}   R^{\prime}  \end{align*}

 \begin{align*}  \times     \bigg\{      \frac{ \frac{\mathrm{d}}{\mathrm{d} t}  \mathrm{Inf} {\tiny \big[ R^{\prime}  , \mathcal{A}  \big| \mu^{\prime} \big]}  }{ \frac{\mathrm{d}}{\mathrm{d} t}  \mathrm{Inf} {\tiny \big[ i  , \mathcal{A}  \big| \mu^{\prime} \big]}  }      \bigg\}          \bigg/ \bigg(  \underset{1 \leq R^{\prime\prime\prime} \leq R^{\prime\prime}}{\sum}       \frac{\mathrm{d}}{\mathrm{d} t} \bigg\{   \frac{\mathrm{d}}{\mathrm{d} \rho }      \textbf{P}_{t} {\tiny \big[  \mathcal{A} {\tiny \big( R^{\prime\prime\prime} \big) } \big]}            \bigg\}        \bigg) 
   +  \underset{i \in V ( \textbf{Z}^2 )}{\underset{\textbf{L} < R^{\prime} \leq R^{\prime\prime}}{\sum}}          R^{\prime} \cdot     \frac{\mathrm{d}}{\mathrm{d} t} \bigg\{       {\mathrm{Inf} {\tiny \big[ R^{\prime}  , \mathcal{A}  \big| \mu^{\prime} \big]}  } \bigg\}  \end{align*}

 \begin{align*} \times   \frac{\mathrm{d}}{\mathrm{d} t}  \bigg\{ {\mathrm{Inf} {\tiny \big[ i  , \mathcal{A}  \big| \mu^{\prime} \big]}  }                  \bigg\}   \bigg/     \bigg(  \underset{1 \leq R^{\prime\prime\prime} \leq R^{\prime\prime}}{\sum}       \frac{\mathrm{d}}{\mathrm{d} t} \bigg\{   \frac{\mathrm{d}}{\mathrm{d} \rho }      \textbf{P}_{t} {\tiny \big[  \mathcal{A} {\tiny \big( R^{\prime\prime\prime} \big) } \big]}            \bigg\}        \bigg)    \bigg\}^{-1}
\end{align*} 

}

{\small  
 \begin{align*}
      \\   \asymp  \bigg\{        R^2 \cdot     \frac{\mathrm{d}}{\mathrm{d} t} \bigg\{         \mathrm{Inf} {\tiny \big[ i , \mathcal{A} \big| \mu^{\prime} \big]}     \bigg\}              \bigg/   \bigg(  \underset{1 \leq R^{\prime\prime\prime} \leq R^{\prime\prime}}{\sum}       \frac{\mathrm{d}}{\mathrm{d} t} \bigg\{   \frac{\mathrm{d}}{\mathrm{d} \rho }     \mathrm{Inf} {\tiny \big[ }  R^{\prime\prime\prime} ,    \mathcal{A}  {\tiny   \big| \mu^{\prime}  }   {\tiny \big] }  \bigg\}        \bigg) +            \underset{i \in V ( \textbf{Z}^2)}{\underset{R \leq R^{\prime} <  \underline{\chi}}{\sum}}   R^{\prime} \cdot    \bigg\{      \frac{ \frac{\mathrm{d}}{\mathrm{d} t}  \mathrm{Inf} {\tiny \big[ R^{\prime}  , \mathcal{A}  \big| \mu^{\prime} \big]}  }{ \frac{\mathrm{d}}{\mathrm{d} t}  \mathrm{Inf} {\tiny \big[ i  , \mathcal{A}   \big| \mu^{\prime} \big]}  }      \bigg\}      \end{align*}

    \begin{align*} \bigg/    \bigg(  \underset{1 \leq R^{\prime\prime\prime} \leq R^{\prime\prime}}{\sum}       \frac{\mathrm{d}}{\mathrm{d} t} \bigg\{   \frac{\mathrm{d}}{\mathrm{d} \rho }        \mathrm{Inf} {\tiny \big[ }  R^{\prime\prime\prime} ,   \mathcal{A}  {\tiny   \big| \mu^{\prime}  }    {\tiny  \big] }       \bigg\}        \bigg) 
\end{align*} }

{\small

\begin{align*}
   +  \underset{i \in V ( \textbf{Z}^2 )}{\underset{\textbf{L} < R^{\prime} \leq R^{\prime\prime}}{\sum}}          R^{\prime} \cdot     \frac{\mathrm{d}}{\mathrm{d} t} \bigg\{       {\mathrm{Inf} {\tiny \big[ R^{\prime}  , \mathcal{A}   \big| \mu^{\prime} \big]}  } \bigg\} \cdot  \frac{\mathrm{d}}{\mathrm{d} t}  \bigg\{ {\mathrm{Inf} {\tiny \big[ i  , \mathcal{A}   \big| \mu^{\prime} \big]}  }                  \bigg\}  \bigg/     \bigg(  \underset{1 \leq R^{\prime\prime\prime} \leq R^{\prime\prime}}{\sum}       \frac{\mathrm{d}}{\mathrm{d} t} \bigg\{   \frac{\mathrm{d}}{\mathrm{d} \rho }      \mathrm{Inf} {\tiny \big[ } R^{\prime\prime\prime} , \mathcal{A}   {\tiny   \big| \mu^{\prime}  }   {\tiny  \big] }             \bigg\}        \bigg)    \bigg\}^{-1}
\end{align*}

\begin{align*}
\\ \asymp    \bigg\{        R^2 \cdot     \frac{\mathrm{d}}{\mathrm{d} t} \bigg\{         \mathrm{Inf} {\tiny \big[ i , \mathcal{A}  \big| \mu^{\prime} \big]}     \bigg\}              \bigg/   \bigg(  \underset{1 \leq R^{\prime\prime\prime} \leq R^{\prime\prime}}{\sum}       \frac{\mathrm{d}}{\mathrm{d} t} \bigg\{   \frac{\mathrm{d}}{\mathrm{d} \rho }     \mathrm{Inf} {\tiny \big[ } R^{\prime\prime\prime} , \mathcal{A}  {\tiny   \big| \mu^{\prime}  }    {\tiny \big] }  \bigg\}        \bigg) \bigg\}^{-1}  +      \bigg\{       \underset{i \in V ( \textbf{Z}^2)}{\underset{R \leq R^{\prime} <  \underline{\chi}}{\sum}}   R^{\prime} \end{align*}

 \begin{align*} \times \bigg\{      \frac{ \frac{\mathrm{d}}{\mathrm{d} t}  \mathrm{Inf} {\tiny \big[ R^{\prime}  , A  \big| \mu^{\prime} \big]}  }{ \frac{\mathrm{d}}{\mathrm{d} t}  \mathrm{Inf} {\tiny \big[ i  , \mathcal{A}   \big| \mu^{\prime} \big]}  }      \bigg\}     \bigg/    \bigg(  \underset{1 \leq R^{\prime\prime\prime} \leq R^{\prime\prime}}{\sum}       \frac{\mathrm{d}}{\mathrm{d} t} \bigg\{   \frac{\mathrm{d}}{\mathrm{d} \rho }        \mathrm{Inf} {\tiny \big[ } R^{\prime\prime\prime} , \mathcal{A}  {\tiny \big| \mu^{\prime}  \big] }       \bigg\}        \bigg) \bigg\}^{-1}
\end{align*}

}

{\small 

\begin{align*}
   +  \bigg\{  \underset{i \in V ( \textbf{Z}^2 )}{\underset{\textbf{L} < R^{\prime} \leq R^{\prime\prime}}{\sum}}          R^{\prime} \cdot     \frac{\mathrm{d}}{\mathrm{d} t} \bigg\{       {\mathrm{Inf} {\tiny \big[ R^{\prime}  , \mathcal{A}   \big| \mu^{\prime} \big]}  } \bigg\} \cdot  \frac{\mathrm{d}}{\mathrm{d} t}  \bigg\{ {\mathrm{Inf} {\tiny \big[ i  , \mathcal{A}  \big| \mu^{\prime} \big]}  }                  \bigg\}   \bigg/     \bigg(  \underset{1 \leq R^{\prime\prime\prime} \leq R^{\prime\prime}}{\sum}       \frac{\mathrm{d}}{\mathrm{d} t} \bigg\{   \frac{\mathrm{d}}{\mathrm{d} \rho }      \mathrm{Inf} {\tiny \big[ } R^{\prime\prime\prime}  , \mathcal{A}  {\tiny   \big| \mu^{\prime}  }    {\tiny \big] }             \bigg\}        \bigg)    \bigg\}^{-1}          
\end{align*}

\begin{align*}
\\ \asymp   \bigg\{        R^2 \cdot     \frac{\mathrm{d}}{\mathrm{d} t} \bigg\{         \mathrm{Inf} {\tiny \big[ i , \mathcal{A}  \big| \mu^{\prime} \big]}     \bigg\}              \bigg/   \bigg(  \underset{1 \leq R^{\prime\prime\prime} \leq R^{\prime\prime}}{\sum}       \frac{\mathrm{d}}{\mathrm{d} t} \bigg\{   \frac{\mathrm{d}}{\mathrm{d} \rho }     \mathrm{Inf} {\tiny \big[ } R^{\prime\prime\prime}  , \mathcal{A}  {\tiny   \big| \mu^{\prime}  }    {\tiny   \big] }  \bigg\}        \bigg) \bigg\}^{-1}  +      \bigg\{       \underset{i \in V ( \textbf{Z}^2)}{\underset{R \leq R^{\prime} <  \underline{\chi}}{\sum}}   R^{\prime} \end{align*}

 \begin{align*} \times     \bigg\{      \frac{ \frac{\mathrm{d}}{\mathrm{d} t}  \mathrm{Inf} {\tiny \big[ R^{\prime}  , \mathcal{A}  \big| \mu^{\prime} \big]}  }{ \frac{\mathrm{d}}{\mathrm{d} t}  \mathrm{Inf} {\tiny \big[ i  , \mathcal{A}  \big| \mu^{\prime} \big]}  }      \bigg\}      \bigg/    \bigg(  \underset{1 \leq R^{\prime\prime\prime} \leq R^{\prime\prime}}{\sum}       \frac{\mathrm{d}}{\mathrm{d} t} \bigg\{   \frac{\mathrm{d}}{\mathrm{d} \rho }        \mathrm{Inf} {\tiny \big[ } R^{\prime\prime\prime}   , \mathcal{A}  {\tiny   \big| \mu^{\prime}  }    {\tiny  \big] }       \bigg\}        \bigg) \bigg\}^{-1}
\end{align*}

\begin{align*}
   +  \bigg\{  \underset{i \in V ( \textbf{Z}^2 )}{\underset{\textbf{L} < R^{\prime} \leq R^{\prime\prime}}{\sum}}          R^{\prime} \cdot     \frac{\mathrm{d}}{\mathrm{d} t} \bigg\{       {\mathrm{Inf} {\tiny \big[ R^{\prime}  , \mathcal{A}  \big| \mu^{\prime} \big]}  } \bigg\} \cdot  \frac{\mathrm{d}}{\mathrm{d} t}  \bigg\{ {\mathrm{Inf} {\tiny \big[ i  , \mathcal{A}  \big| \mu^{\prime} \big]}  }                  \bigg\}   \bigg/     \bigg(  \underset{1 \leq R^{\prime\prime\prime} \leq R^{\prime\prime}}{\sum}       \frac{\mathrm{d}}{\mathrm{d} t} \bigg\{   \frac{\mathrm{d}}{\mathrm{d} \rho }      \mathrm{Inf} {\tiny \big[ } R^{\prime\prime\prime}  ,  \mathcal{A}  {\tiny   \big| \mu^{\prime}  }   {\tiny  \big] }             \bigg\}        \bigg)    \bigg\}^{-1}    . \\   \tag{$3.3.1.1.1$}    
\end{align*}  

}

\noindent Proceeding, to obtain the desired up to constants estimate, observe,

{\small \begin{align*}
(3.3.1.1.1)
\end{align*}

\begin{align*}
 \asymp   \bigg\{        R^2 \cdot     \frac{\mathrm{d}}{\mathrm{d} t} \bigg\{         \mathrm{Inf} {\tiny \big[ i , \mathcal{A}  \big| \mu^{\prime} \big]}     \bigg\}              \bigg/   \bigg(  \underset{1 \leq R^{\prime\prime\prime} \leq R^{\prime\prime}}{\sum}       \frac{\mathrm{d}}{\mathrm{d} t} \bigg\{   \frac{\mathrm{d}}{\mathrm{d} \rho }     \mathrm{Inf} {\tiny \big[ } R^{\prime\prime\prime}   , \mathcal{A}  {\tiny   \big| \mu^{\prime}  }    {\tiny \big] }  \bigg\}        \bigg) \bigg\}^{-1} +      \bigg\{       \underset{i \in V ( \textbf{Z}^2)}{\underset{R \leq R^{\prime} <  \underline{\chi}}{\sum}}   R^{\prime} \end{align*}

}

 {\small 
   \begin{align*} \times \bigg\{      \frac{ \frac{\mathrm{d}}{\mathrm{d} t}  \mathrm{Inf} {\tiny \big[ R^{\prime}  , \mathcal{A}  \big| \mu^{\prime} \big]}  }{ \frac{\mathrm{d}}{\mathrm{d} t}  \mathrm{Inf} {\tiny \big[ i  , \mathcal{A}  \big| \mu^{\prime} \big]} \times \frac{\mathrm{d}}{\mathrm{d} t} \big\{   \frac{\mathrm{d}}{\mathrm{d} \rho }        \mathrm{Inf} {\tiny \big[ } R^{\prime} , \mathcal{A}  {\tiny   \big| \mu^{\prime}  }   {\tiny \big] } \big\}       }      \bigg\}          \bigg\}^{-1}
\end{align*}
}

{\small 
\begin{align*}
  \\  +  \bigg\{  \underset{i \in V ( \textbf{Z}^2 )}{\underset{\textbf{L} < R^{\prime} \leq R^{\prime\prime}}{\sum}}          R^{\prime} \cdot     \frac{\mathrm{d}}{\mathrm{d} t} \bigg\{       {\mathrm{Inf} {\tiny \big[ R^{\prime}  , \mathcal{A}  \big| \mu^{\prime} \big]}  } \bigg\} \cdot  \frac{\mathrm{d}}{\mathrm{d} t}  \bigg\{ {\mathrm{Inf} {\tiny \big[ i  , \mathcal{A}  \big| \mu^{\prime} \big]}  }                  \bigg\} \bigg/     \bigg(  \underset{1 \leq R^{\prime\prime\prime} \leq R^{\prime\prime}}{\sum}       \frac{\mathrm{d}}{\mathrm{d} t} \bigg\{   \frac{\mathrm{d}}{\mathrm{d} \rho }      \mathrm{Inf} {\tiny \big[ } R^{\prime\prime\prime} ,   \mathcal{A}  {\tiny   \big| \mu^{\prime}  }    {\tiny \big] }             \bigg\}        \bigg)    \bigg\}^{-1}     
\end{align*}  
}

{\small 
\begin{align*}
\\ \asymp      \big( R^{\prime\prime} \big)^{-2} \bigg[ \bigg\{    \frac{\mathrm{d}}{\mathrm{d} t} \bigg\{         \mathrm{Inf} {\tiny \big[ i , \mathcal{A}  \big| \mu^{\prime} \big]}     \bigg\}              \bigg/   \bigg(  \underset{1 \leq R^{\prime\prime\prime} \leq R^{\prime\prime}}{\sum}       \frac{\mathrm{d}}{\mathrm{d} t} \bigg\{   \frac{\mathrm{d}}{\mathrm{d} \rho }     \mathrm{Inf} {\tiny \big[ } , \mathcal{A}  {\tiny   \big| \mu^{\prime}  }   {\tiny \big] }  \bigg\}        \bigg) \bigg\}^{-1}  \end{align*} 

 \begin{align*} \\   +      \bigg\{       \underset{i \in V ( \textbf{Z}^2)}{\underset{R \leq R^{\prime} <  \underline{\chi}}{\sum}}         \frac{ \frac{\mathrm{d}}{\mathrm{d} t}  \mathrm{Inf} {\tiny \big[ R^{\prime}  , \mathcal{A}  \big| \mu^{\prime} \big]}  }{ \frac{\mathrm{d}}{\mathrm{d} t}  \mathrm{Inf} {\tiny \big[ i  , \mathcal{A}  \big| \mu^{\prime} \big]} \times \frac{\mathrm{d}}{\mathrm{d} t} \big\{   \frac{\mathrm{d}}{\mathrm{d} \rho }        \mathrm{Inf} {\tiny \big[ }  R^{\prime\prime\prime}  , \mathcal{A}  {\tiny   \big| \mu^{\prime}  }   {\tiny  \big] } \big\}       }         \bigg\}^{-1}
\end{align*}

\begin{align*}
 \\   +  \bigg\{  \underset{i \in V ( \textbf{Z}^2 )}{\underset{\textbf{L} < R^{\prime} \leq R^{\prime\prime}}{\sum}}            \frac{\mathrm{d}}{\mathrm{d} t} \bigg\{       {\mathrm{Inf} {\tiny \big[ R^{\prime}  , \mathcal{A}  \big| \mu^{\prime} \big]}  } \bigg\} \cdot  \frac{\mathrm{d}}{\mathrm{d} t}  \bigg\{ {\mathrm{Inf} {\tiny \big[ i  , \mathcal{A}  \big| \mu^{\prime} \big]}  }                  \bigg\}    \bigg/     \bigg(  \underset{1 \leq R^{\prime\prime\prime} \leq R^{\prime\prime}}{\sum}       \frac{\mathrm{d}}{\mathrm{d} t} \bigg\{   \frac{\mathrm{d}}{\mathrm{d} \rho }      \mathrm{Inf} {\tiny \big[ } R^{\prime} , \mathcal{A}  {\tiny   \big| \mu^{\prime}  }    {\tiny \big] }             \bigg\}        \bigg)    \bigg\}^{-1}     \bigg]  
          \end{align*}

}

{\small \begin{align*}
     \\ \asymp    \bigg\{    \frac{\mathrm{d}}{\mathrm{d} t} \bigg\{         \mathrm{Inf} {\tiny \big[ i , \mathcal{A}  \big| \mu^{\prime} \big]}     \bigg\}              \bigg/   \bigg(  \underset{1 \leq R^{\prime\prime\prime} \leq R^{\prime\prime}}{\sum}       \frac{\mathrm{d}}{\mathrm{d} t} \bigg\{   \frac{\mathrm{d}}{\mathrm{d} \rho }     \mathrm{Inf} {\tiny \big[ }  R^{\prime\prime\prime} , \mathcal{A}  {\tiny   \big| \mu^{\prime}  }   {\tiny \big] }  \bigg\}        \bigg) \bigg\}^{-1} \end{align*}

 \begin{align*}     
\\ 
 +      \bigg\{       \underset{i \in V ( \textbf{Z}^2)}{\underset{R \leq R^{\prime} <  \underline{\chi}}{\sum}}         \frac{ \frac{\mathrm{d}}{\mathrm{d} t}  \mathrm{Inf} {\tiny \big[ R^{\prime}  , \mathcal{A} \big| \mu^{\prime} \big]}  }{ \frac{\mathrm{d}}{\mathrm{d} t}  \mathrm{Inf} {\tiny \big[ i  , \mathcal{A}  \big| \mu^{\prime} \big]} \times \frac{\mathrm{d}}{\mathrm{d} t} \big\{   \frac{\mathrm{d}}{\mathrm{d} \rho }        \mathrm{Inf} {\tiny \big[ } R^{\prime} , \mathcal{A}  {\tiny   \big| \mu^{\prime}  }    {\tiny  \big] } \big\}       }         \bigg\}^{-1}
\end{align*}

\begin{align*}
 \\   +  \bigg\{  \underset{i \in V ( \textbf{Z}^2 )}{\underset{\textbf{L} < R^{\prime} \leq R^{\prime\prime}}{\sum}}            \frac{\mathrm{d}}{\mathrm{d} t} \bigg\{       {\mathrm{Inf} {\tiny \big[ R^{\prime}  , \mathcal{A}  \big| \mu^{\prime} \big]}  } \bigg\} \cdot  \frac{\mathrm{d}}{\mathrm{d} t}  \bigg\{ {\mathrm{Inf} {\tiny \big[ i  , \mathcal{A}  \big| \mu^{\prime} \big]}  }                  \bigg\}    \bigg/     \bigg(  \underset{1 \leq R^{\prime\prime\prime} \leq R^{\prime\prime}}{\sum}       \frac{\mathrm{d}}{\mathrm{d} t} \bigg\{   \frac{\mathrm{d}}{\mathrm{d} \rho }      \mathrm{Inf} {\tiny \big[ } R^{\prime\prime\prime} , \mathcal{A}    {\tiny   \big| \mu^{\prime}  }    {\tiny  \big] }             \bigg\}        \bigg)    \bigg\}^{-1}    
          \end{align*}

               \begin{align*}
               \\ \asymp         C \big( t , \rho , \rho_c , R^{\prime} \big)                     +     C \big( t , \rho , \rho_c , R^{\prime} \big)   +     C \big( t , \rho , \rho_c , R^{\prime} \big)        \asymp         C \big( t , \rho , \rho_c , R^{\prime} \big)  , \\ 
               \end{align*}  
 
 }

\noindent from which we conclude the argument. \boxed{}

\subsection{{Proposition} \textit{3.3.1.1} (the covariance structure for the dependent bootstrap percolation model is related to the aforementioned expressions for analyzing the derivative of a nondecreasing event)}

\noindent \textit{Proof of Proposition 3.3.1.1}. Suppose $\mathcal{A} \in {\tiny \big\{ A , A_{\sigma} \big\}}$. To establish that $\textbf{(i)}$ and $\textbf{(ii)}$ simultaneously hold it suffices to prove that estimates of the form,

{\small

\begin{align*}
\bigg[ C^{\prime}_5 {\tiny \big( \eta \big)} \bigg(       R^2 \cdot     \frac{\mathrm{d}}{\mathrm{d} t} \bigg\{         \mathrm{Inf} {\tiny \big[ i , \mathcal{A}  \big| \mu^{\prime} \big]}     \bigg\}     +            \underset{i \in V ( \textbf{Z}^2)}{\underset{R \leq R^{\prime} <  \underline{\chi}}{\sum}}   R^{\prime} \cdot   \frac{\mathrm{d}}{\mathrm{d} t} \bigg\{      \frac{\mathrm{Inf} {\tiny \big[ R^{\prime}  , \mathcal{A}  \big| \mu^{\prime} \big]}  }{\mathrm{Inf} {\tiny \big[ i  , \mathcal{A}  \big| \mu^{\prime} \big]}  }      \bigg\}                +    \underset{i \in V ( \textbf{Z}^2)}{\underset{\underline{\chi}  \leq R^{\prime} \leq \textbf{L} }{\sum}} R^{\prime} \cdot               \bigg\{      \frac{ \frac{\mathrm{d}}{\mathrm{d} t}  \mathrm{Inf} {\tiny \big[ R^{\prime}  , \mathcal{A}  \big| \mu^{\prime} \big]}  }{ \frac{\mathrm{d}}{\mathrm{d} t}  \mathrm{Inf} {\tiny \big[ i  , \mathcal{A}  \big| \mu^{\prime} \big]}  }      \bigg\}   \end{align*}
 
 \begin{align*} +   \underset{i \in V ( \textbf{Z}^2 )}{\underset{\textbf{L} < R^{\prime} \leq R^{\prime\prime}}{\sum}}          R^{\prime} \cdot     \frac{\mathrm{d}}{\mathrm{d} t} \bigg\{       {\mathrm{Inf} {\tiny \big[ R^{\prime}  , \mathcal{A}  \big| \mu^{\prime} \big]}  } \bigg\}  \cdot \frac{\mathrm{d}}{\mathrm{d} t}  \bigg\{ {\mathrm{Inf} {\tiny \big[ i  , \mathcal{A}  \big| \mu^{\prime} \big]}  }                  \bigg\}     \bigg)  \bigg] \bigg/  \bigg(   \underset{1 \leq R^{\prime\prime\prime} \leq R^{\prime\prime}}{\sum}       \frac{\mathrm{d}}{\mathrm{d} t} \bigg\{   \frac{\mathrm{d}}{\mathrm{d} \rho }      \textbf{P}_{t} {\tiny \big[  \mathcal{A} {\tiny \big( R^{\prime\prime\prime} \big) } \big]}            \bigg\}  \bigg)       \end{align*}
  
  \begin{align*}
  \equiv    P^{\prime\prime}_{t^{\prime},1}   ,
\end{align*}

 \begin{align*}   \bigg(   \underset{1 \leq R^{\prime\prime\prime} \leq R^{\prime\prime}}{\sum}       \frac{\mathrm{d}}{\mathrm{d} t} \bigg\{   \frac{\mathrm{d}}{\mathrm{d} \rho }      \textbf{P}_{t} {\tiny \big[  \mathcal{A} {\tiny \big( R^{\prime\prime\prime} \big) } \big]}            \bigg\}  \bigg) \bigg/ \bigg[    C^{\prime}_6 {\tiny \big( \eta \big)} \bigg(    \underset{i \in V ( \textbf{Z}^2)}{\underset{1 \leq i \leq R}{\sum}}   i \cdot   \frac{\mathrm{d}}{\mathrm{d} t} \bigg\{    \mathrm{Inf} {\tiny \big[ i , \mathcal{A}  \big| \mu^{\prime} \big]}    \bigg\}   +               \underset{i \in V ( \textbf{Z}^2)}{\underset{R \leq R^{\prime} <  \underline{\chi}}{\sum}}   R^{\prime} \end{align*}

  \begin{align*} \times \bigg\{      \frac{ \frac{\mathrm{d}}{\mathrm{d} t}  \mathrm{Inf} {\tiny \big[ R^{\prime}  , \mathcal{A}  \big| \mu^{\prime} \big]}  }{ \frac{\mathrm{d}}{\mathrm{d} t}  \mathrm{Inf} {\tiny \big[ i  , \mathcal{A}  \big| \mu^{\prime} \big]}  }      \bigg\}              \end{align*}
  }

  {\small 
  \begin{align*} +    \underset{i \in V ( \textbf{Z}^2)}{\underset{\underline{\chi}  \leq R^{\prime} \leq \textbf{L} }{\sum}} R^{\prime} \cdot               \bigg\{      \frac{ \frac{\mathrm{d}}{\mathrm{d} t}  \mathrm{Inf} {\tiny \big[ R^{\prime}  , \mathcal{A}  \big| \mu^{\prime} \big]}  }{ \frac{\mathrm{d}}{\mathrm{d} t}  \mathrm{Inf} {\tiny \big[ i  , \mathcal{A}  \big| \mu^{\prime} \big]}  }      \bigg\}       +   \underset{i \in V ( \textbf{Z}^2 )}{\underset{\textbf{L} < R^{\prime} \leq R^{\prime\prime}}{\sum}}          R^{\prime} \cdot     \frac{\mathrm{d}}{\mathrm{d} t} \bigg\{       {\mathrm{Inf} {\tiny \big[ R^{\prime}  , \mathcal{A}  \big| \mu^{\prime} \big]}  }  \bigg\} \cdot  \frac{\mathrm{d}}{\mathrm{d} t}  \bigg\{ {\mathrm{Inf} {\tiny \big[ i  , \mathcal{A}  \big| \mu^{\prime} \big]}  }                  \bigg\}                     \bigg)  \bigg]    
\end{align*} 

  \begin{align*}
  \equiv    P^{\prime\prime}_{t^{\prime},2}   ,
\end{align*}

}   
 
\noindent corresponding to the up to constant estimate for the derivative of a nondecreasing event above the scale of the correlation length, for which,

 {\small

  \begin{align*}
 \bigg[ C^{\prime}_1 {\tiny \big( \eta \big)}  \bigg(       R^2 \cdot   \frac{\mathrm{d}}{\mathrm{d} t} \bigg\{    \mathrm{Inf} {\tiny \big[ i , \mathcal{A}  \big| \mu^{\prime} \big]}    \bigg\}    +          \underset{i \in V ( \textbf{Z}^2)}{\underset{R \leq R^{\prime} \leq \underline{\chi}}{\sum}}   R^{\prime} \cdot  \bigg\{   \frac{ \frac{\mathrm{d}}{\mathrm{d} t} \mathrm{Inf} {\tiny \big[ R^{\prime}  , \mathcal{A}  \big| \mu^{\prime} \big]}  }{ \frac{\mathrm{d}}{\mathrm{d} t}  \mathrm{Inf} {\tiny \big[ i  , \mathcal{A}  \big| \mu^{\prime} \big]}  }      \bigg\}      \bigg)   \bigg]   \bigg/ \bigg(       \underset{1 \leq R^{\prime\prime} \leq \underline{\chi}}{\sum}       \frac{\mathrm{d}}{\mathrm{d} t} \bigg\{   \frac{\mathrm{d}}{\mathrm{d} \rho }      \textbf{P}_{t} {\tiny \big[  \mathcal{A} {\tiny \big( R^{\prime\prime} \big) } \big]}            \bigg\} \bigg) ,  \end{align*}

      \begin{align*}
 \bigg(    \underset{1 \leq R^{\prime\prime} \leq \underline{\chi}}{\sum}       \frac{\mathrm{d}}{\mathrm{d} t} \bigg\{   \frac{\mathrm{d}}{\mathrm{d} \rho }      \textbf{P}_{t} {\tiny \big[  \mathcal{A} {\tiny \big( R^{\prime\prime} \big) } \big]}            \bigg\} \bigg) \bigg/   \bigg[ C^{\prime}_2 {\tiny \big( \eta \big)} \bigg(        \underset{i \in V ( \textbf{Z}^2)}{\underset{1 \leq i \leq R}{\sum}}   i \cdot   \frac{\mathrm{d}}{\mathrm{d} t} \bigg\{    \mathrm{Inf} {\tiny \big[ i , \mathcal{A}  \big| \mu^{\prime} \big]}    \bigg\}   +          \underset{i \in V ( \textbf{Z}^2)}{\underset{R \leq R^{\prime} \leq \underline{\chi}}{\sum}}   R^{\prime} \end{align*}

  \begin{align*} \times    \bigg\{   \frac{ \frac{\mathrm{d}}{\mathrm{d} t}  \mathrm{Inf} {\tiny \big[ R^{\prime}  , \mathcal{A}  \big| \mu^{\prime} \big]}  }{ \frac{\mathrm{d}}{\mathrm{d} t}  \mathrm{Inf} {\tiny \big[ i  , \mathcal{A}  \big| \mu^{\prime} \big]}  }      \bigg\}           \bigg)   \bigg]   ,  
   \end{align*} 
    
}

\noindent holds below the characteristic length and, 

{\small

\begin{align*}
 \bigg[ C^{\prime}_3  {\tiny \big( \eta \big)}  \bigg(       R^2 \cdot   \frac{\mathrm{d}}{\mathrm{d} t} \bigg\{      \mathrm{Inf} {\tiny \big[ i , \mathcal{A}  \big| \mu^{\prime} \big]} \bigg\}  +          \underset{i \in V ( \textbf{Z}^2)}{\underset{R \leq R^{\prime} <  \underline{\chi}}{\sum}}   R^{\prime} \cdot   \bigg\{      \frac{ \frac{\mathrm{d}}{\mathrm{d} t}  \mathrm{Inf} {\tiny \big[ R^{\prime}  , \mathcal{A}  \big| \mu^{\prime} \big]}  }{ \frac{\mathrm{d}}{\mathrm{d} t}  \mathrm{Inf} {\tiny \big[ i  , \mathcal{A}  \big| \mu^{\prime} \big]}  }      \bigg\}   +          \underset{i \in V ( \textbf{Z}^2)}{\underset{\underline{\chi}  \leq R^{\prime} \leq \textbf{L}}{\sum}} R^{\prime} \end{align*}

  \begin{align*}  \times               \bigg\{      \frac{ \frac{\mathrm{d}}{\mathrm{d} t}  \mathrm{Inf} {\tiny \big[ R^{\prime}  , \mathcal{A}  \big| \mu^{\prime} \big]}  }{ \frac{\mathrm{d}}{\mathrm{d} t}  \mathrm{Inf} {\tiny \big[ i  , \mathcal{A}  \big| \mu^{\prime} \big]}  }      \bigg\}       \bigg) \bigg]   \bigg/ \bigg(  \underset{1 \leq R^{\prime\prime} \leq \textbf{L}}{\sum}       \frac{\mathrm{d}}{\mathrm{d} t} \bigg\{   \frac{\mathrm{d}}{\mathrm{d} \rho }      \textbf{P}_{t} {\tiny \big[  \mathcal{A} {\tiny \big( R^{\prime\prime} \big) } \big]}            \bigg\}        \bigg) ,  \end{align*}

  \begin{align*}  \bigg(  \underset{1 \leq R^{\prime\prime} \leq \textbf{L}}{\sum}       \frac{\mathrm{d}}{\mathrm{d} t} \bigg\{   \frac{\mathrm{d}}{\mathrm{d} \rho }      \textbf{P}_{t} {\tiny \big[  \mathcal{A} {\tiny \big( R^{\prime\prime} \big) } \big]}            \bigg\}       \bigg) \bigg/ \bigg[      C^{\prime}_4  {\tiny \big( \eta \big)} \bigg(   \underset{i \in V ( \textbf{Z}^2)}{\underset{1 \leq i \leq R}{\sum}}   i \cdot   \frac{\mathrm{d}}{\mathrm{d} t} \bigg\{    \mathrm{Inf} {\tiny \big[ i , \mathcal{A}  \big| \mu^{\prime} \big]}    \bigg\}       +     \underset{i \in V ( \textbf{Z}^2)}{\underset{R \leq R^{\prime} <  \underline{\chi}}{\sum}}   R^{\prime} \end{align*}

  \begin{align*}  \times     \bigg\{      \frac{ \frac{\mathrm{d}}{\mathrm{d} t}  \mathrm{Inf} {\tiny \big[ R^{\prime}  , \mathcal{A}  \big| \mu^{\prime} \big]}  }{ \frac{\mathrm{d}}{\mathrm{d} t}  \mathrm{Inf} {\tiny \big[ i  , \mathcal{A}  \big| \mu^{\prime} \big]}  }      \bigg\}     +          \underset{i \in V ( \textbf{Z}^2)}{\underset{\underline{\chi}  \leq R^{\prime} \leq \textbf{L}}{\sum}} R^{\prime} \cdot              \bigg\{      \frac{ \frac{\mathrm{d}}{\mathrm{d} t}  \mathrm{Inf} {\tiny \big[ R^{\prime}  , \mathcal{A}  \big| \mu^{\prime} \big]}  }{ \frac{\mathrm{d}}{\mathrm{d} t}  \mathrm{Inf} {\tiny \big[ i  , \mathcal{A}  \big| \mu^{\prime} \big]}  }      \bigg\}    \bigg)    \bigg]  , 
\end{align*}

}

\noindent holds up to the scale of the correlation length, respectively, can be inferred. By direct computation above $\textbf{L}$,  

    {\small

   \begin{align*}
   P^{\prime\prime}_{t^{\prime},1}   ,
\end{align*}

 \begin{align*}
      \\   \asymp  C^{\prime}_5 {\tiny \big( \eta \big)} \bigg(       R^2 \cdot     \frac{\mathrm{d}}{\mathrm{d} t} \bigg\{         \mathrm{Inf} {\tiny \big[ i , \mathcal{A}  \big| \mu^{\prime} \big]}     \bigg\}    \bigg) \bigg/  \bigg(   \underset{1 \leq R^{\prime\prime\prime} \leq R^{\prime\prime}}{\sum}       \frac{\mathrm{d}}{\mathrm{d} t} \bigg\{   \frac{\mathrm{d}}{\mathrm{d} \rho }      \textbf{P}_{t} {\tiny \big[  \mathcal{A} {\tiny \big( R^{\prime\prime\prime} \big) } \big]}            \bigg\}  \bigg)  
 +  C^{\prime}_5 {\tiny \big( \eta \big)} \times      \underset{i \in V ( \textbf{Z}^2)}{\underset{R \leq R^{\prime} <  \underline{\chi}}{\sum}}   R^{\prime}            \end{align*} 
 
}

{\small

 \begin{align*}  \times   \frac{\mathrm{d}}{\mathrm{d} t} \bigg\{      \frac{\mathrm{Inf} {\tiny \big[ R^{\prime}  , \mathcal{A}  \big| \mu^{\prime} \big]}  }{\mathrm{Inf} {\tiny \big[ i  , \mathcal{A}   \big| \mu^{\prime} \big]}  }      \bigg\}     \bigg/  \bigg(   \underset{1 \leq R^{\prime\prime\prime} \leq R^{\prime\prime}}{\sum}       \frac{\mathrm{d}}{\mathrm{d} t} \bigg\{   \frac{\mathrm{d}}{\mathrm{d} \rho }      \textbf{P}_{t} {\tiny \big[  \mathcal{A} {\tiny \big( R^{\prime\prime\prime} \big) } \big]}            \bigg\}  \bigg)  
 \end{align*}

}

{\small 
  \begin{align*}
 +  C^{\prime}_5 {\tiny \big( \eta \big)}               \times         \underset{i \in V ( \textbf{Z}^2)}{\underset{\underline{\chi}  \leq R^{\prime} \leq \textbf{L} }{\sum}} R^{\prime} \cdot               \bigg\{      \frac{ \frac{\mathrm{d}}{\mathrm{d} t}  \mathrm{Inf} {\tiny \big[ R^{\prime}  , \mathcal{A}  \big| \mu^{\prime} \big]}  }{ \frac{\mathrm{d}}{\mathrm{d} t}  \mathrm{Inf} {\tiny \big[ i  , \mathcal{A}  \big| \mu^{\prime} \big]}  }      \bigg\}                   \bigg/  \bigg(   \underset{1 \leq R^{\prime\prime\prime} \leq R^{\prime\prime}}{\sum}       \frac{\mathrm{d}}{\mathrm{d} t} \bigg\{   \frac{\mathrm{d}}{\mathrm{d} \rho }      \textbf{P}_{t} {\tiny \big[  \mathcal{A}  {\tiny \big( R^{\prime\prime\prime} \big) } \big]}            \bigg\}  \bigg)  
 +  C^{\prime}_5 {\tiny \big( \eta \big)}   \times             \underset{i \in V ( \textbf{Z}^2 )}{\underset{\textbf{L} < R^{\prime} \leq R^{\prime\prime}}{\sum}}          R^{\prime}   \end{align*}

 \begin{align*}     \times     \frac{\mathrm{d}}{\mathrm{d} t} \bigg\{       {\mathrm{Inf} {\tiny \big[ R^{\prime}  , \mathcal{A}  \big| \mu^{\prime} \big]}  } \bigg\}  \cdot \frac{\mathrm{d}}{\mathrm{d} t}  \bigg\{ {\mathrm{Inf} {\tiny \big[ i  , \mathcal{A}  \big| \mu^{\prime} \big]}  }     \bigg\}      \bigg/  \bigg(   \underset{1 \leq R^{\prime\prime\prime} \leq R^{\prime\prime}}{\sum}       \frac{\mathrm{d}}{\mathrm{d} t} \bigg\{   \frac{\mathrm{d}}{\mathrm{d} \rho }      \textbf{P}_{t} {\tiny \big[  \mathcal{A} {\tiny \big( R^{\prime\prime\prime} \big) } \big]}            \bigg\}  \bigg)  
 \end{align*}

 \begin{align*}
      \\   \asymp        C^{\prime}_5 {\tiny \big( \eta \big)} \bigg(       R^2 \cdot     \frac{\mathrm{d}}{\mathrm{d} t} \bigg\{         \mathrm{Inf} {\tiny \big[ i , \mathcal{A}  \big| \mu^{\prime} \big]}     \bigg\}    \bigg) \bigg/  \bigg(   \underset{1 \leq R^{\prime\prime\prime} \leq R^{\prime\prime}}{\sum}       \frac{\mathrm{d}}{\mathrm{d} t} \bigg\{   \frac{\mathrm{d}}{\mathrm{d} \rho }      \textbf{P}_{t} {\tiny \big[  \mathcal{A} {\tiny \big( R^{\prime\prime\prime} \big) } \big]}            \bigg\}  \bigg)        
 +  C^{\prime}_5 {\tiny \big( \eta \big)} \times      \underset{i \in V ( \textbf{Z}^2)}{\underset{R \leq R^{\prime} <  \underline{\chi}}{\sum}}   R^{\prime} 
 \end{align*}

 \begin{align*} \times   \frac{\mathrm{d}}{\mathrm{d} t} \bigg\{      \frac{\mathrm{Inf} {\tiny \big[ R^{\prime}  , \mathcal{A} \big| \mu^{\prime} \big]}  }{\mathrm{Inf} {\tiny \big[ i  , \mathcal{A}  \big| \mu^{\prime} \big]}  }      \bigg\}          \bigg/  \bigg(   \underset{1 \leq R^{\prime\prime\prime} \leq R^{\prime\prime}}{\sum}       \frac{\mathrm{d}}{\mathrm{d} t} \bigg\{   \frac{\mathrm{d}}{\mathrm{d} \rho }      \textbf{P}_{t} {\tiny \big[  \mathcal{A} {\tiny \big( R^{\prime\prime\prime} \big) } \big]}            \bigg\}  \bigg)  
 \end{align*}

  \begin{align*}
 +  C^{\prime}_5 {\tiny \big( \eta \big)}               \times         \underset{i \in V ( \textbf{Z}^2)}{\underset{\underline{\chi}  \leq R^{\prime} \leq \textbf{L} }{\sum}} R^{\prime} \cdot               \bigg\{      \frac{ \frac{\mathrm{d}}{\mathrm{d} t}  \mathrm{Inf} {\tiny \big[ R^{\prime}  , \mathcal{A}  \big| \mu^{\prime} \big]}  }{ \frac{\mathrm{d}}{\mathrm{d} t}  \mathrm{Inf} {\tiny \big[ i  , \mathcal{A}  \big| \mu^{\prime} \big]}  }      \bigg\}                   \bigg/  \bigg(   \underset{1 \leq R^{\prime\prime\prime} \leq R^{\prime\prime}}{\sum}       \frac{\mathrm{d}}{\mathrm{d} t} \bigg\{   \frac{\mathrm{d}}{\mathrm{d} \rho }      \textbf{P}_{t} {\tiny \big[  \mathcal{A} {\tiny \big( R^{\prime\prime\prime} \big) } \big]}            \bigg\}  \bigg)  
 +  C^{\prime}_5 {\tiny \big( \eta \big)}      \end{align*}

}

{\small

 \begin{align*}            \times    \underset{i \in V ( \textbf{Z}^2 )}{\underset{\textbf{L} < R^{\prime} \leq R^{\prime\prime}}{\sum}}          R^{\prime} \cdot     \frac{\mathrm{d}}{\mathrm{d} t} \bigg\{       {\mathrm{Inf} {\tiny \big[ R^{\prime} }  }  
 {\tiny , \mathcal{A}  \big| \mu^{\prime} \big] }  \bigg\} \times  \frac{\mathrm{d}}{\mathrm{d} t}  \bigg\{ {\mathrm{Inf} {\tiny \big[ i  , \mathcal{A}  \big| \mu^{\prime} \big]}  }     \bigg\}      \bigg/  \bigg(   \underset{1 \leq R^{\prime\prime\prime} \leq R^{\prime\prime}}{\sum}       \frac{\mathrm{d}}{\mathrm{d} t} \bigg\{   \frac{\mathrm{d}}{\mathrm{d} \rho }      \textbf{P}_{t} {\tiny \big[  \mathcal{A} {\tiny \big( R^{\prime\prime\prime} \big) } \big]}            \bigg\}  \bigg)  
 \end{align*}  }

{\small 
\begin{align*}
\\ \asymp     C^{\prime}_5 {\tiny \big( \eta \big)} \bigg(       R^2 \cdot     \frac{\mathrm{d}}{\mathrm{d} t} \bigg\{         \mathrm{Inf} {\tiny \big[ i , \mathcal{A}  \big| \mu^{\prime} \big]}     \bigg\}    \bigg) \bigg/  \bigg(   \underset{1 \leq R^{\prime\prime\prime} \leq R^{\prime\prime}}{\sum}       \frac{\mathrm{d}}{\mathrm{d} t} \bigg\{   \frac{\mathrm{d}}{\mathrm{d} \rho }      \mathrm{Inf} {\tiny \big[}   R^{\prime\prime\prime}    , \mathcal{A}  {\tiny   \big| \mu^{\prime}  }       {\tiny \big]}          \bigg\}  \bigg)     
 +  C^{\prime}_5 {\tiny \big( \eta \big)}
 \end{align*}

 \begin{align*} 
 \times      \underset{i \in V ( \textbf{Z}^2)}{\underset{R \leq R^{\prime} <  \underline{\chi}}{\sum}}   R^{\prime} \cdot   \frac{\mathrm{d}}{\mathrm{d} t} \bigg\{      \frac{\mathrm{Inf} {\tiny \big[ R^{\prime}  , \mathcal{A}   \big| \mu^{\prime} \big]}  }{\mathrm{Inf} {\tiny \big[ i  , \mathcal{A}  \big| \mu^{\prime} \big]}  }      \bigg\}                           
 \end{align*}

 \begin{align*}   \bigg/  \bigg(   \underset{1 \leq R^{\prime\prime\prime} \leq R^{\prime\prime}}{\sum}       \frac{\mathrm{d}}{\mathrm{d} t} \bigg\{   \frac{\mathrm{d}}{\mathrm{d} \rho }     \mathrm{Inf} {\tiny \big[} R^{\prime\prime\prime}    ,   \mathcal{A}  {\tiny   \big| \mu^{\prime}  }       {\tiny \big]}            \bigg\}  \bigg)  
 +  C^{\prime}_5 {\tiny \big( \eta \big)}               \times         \underset{i \in V ( \textbf{Z}^2)}{\underset{\underline{\chi}  \leq R^{\prime} \leq \textbf{L} }{\sum}} R^{\prime} \cdot               \bigg\{      \frac{ \frac{\mathrm{d}}{\mathrm{d} t}  \mathrm{Inf} {\tiny \big[ R^{\prime}  , \mathcal{A}   \big| \mu^{\prime} \big]}  }{ \frac{\mathrm{d}}{\mathrm{d} t}  \mathrm{Inf} {\tiny \big[ i  , \mathcal{A}   \big| \mu^{\prime} \big]}  }      \bigg\}          \end{align*}

} 

{\small

   \begin{align*} \bigg/  \bigg(   \underset{1 \leq R^{\prime\prime\prime} \leq R^{\prime\prime}}{\sum}       \frac{\mathrm{d}}{\mathrm{d} t} \bigg\{   \frac{\mathrm{d}}{\mathrm{d} \rho }     \mathrm{Inf} {\tiny \big[}   R^{\prime\prime\prime}           , \mathcal{A} {\tiny \big| \mu^{\prime} } {\tiny \big]}           \bigg\}  \bigg)  
 \end{align*}

}

{\small

 \begin{align*}
 +  C^{\prime}_5 {\tiny \big( \eta \big)}               \times    \underset{i \in V ( \textbf{Z}^2 )}{\underset{\textbf{L} < R^{\prime} \leq R^{\prime\prime}}{\sum}}          R^{\prime} \cdot     \frac{\mathrm{d}}{\mathrm{d} t} \bigg\{       {\mathrm{Inf} {\tiny \big[ R^{\prime}  , \mathcal{A}  \big| \mu^{\prime} \big]}  } \bigg\}  \cdot \frac{\mathrm{d}}{\mathrm{d} t}  \bigg\{ {\mathrm{Inf} {\tiny \big[ i  , \mathcal{A}   \big| \mu^{\prime} \big]}  }     \bigg\}      \bigg/  \bigg(   \underset{1 \leq R^{\prime\prime\prime} \leq R^{\prime\prime}}{\sum}       \frac{\mathrm{d}}{\mathrm{d} t} \bigg\{   \frac{\mathrm{d}}{\mathrm{d} \rho }      \mathrm{Inf} {\tiny \big[}   R^{\prime\prime\prime}      \end{align*}

\begin{align*} , \mathcal{A} {\tiny \big| \mu^{\prime} } {\tiny \big]}           \bigg\}  \bigg)  
 \end{align*}

 \begin{align*}
 \\ \asymp      C^{\prime}_5 {\tiny \big( \eta \big)} \bigg(       R^2 \cdot     \frac{\mathrm{d}}{\mathrm{d} t} \bigg\{         \mathrm{Inf} {\tiny \big[ i , \mathcal{A}   \big| \mu^{\prime} \big]}     \bigg\}    \bigg) \bigg/  \bigg(   \underset{1 \leq R^{\prime\prime\prime} \leq R^{\prime\prime}}{\sum}       \frac{\mathrm{d}}{\mathrm{d} t} \bigg\{   \frac{\mathrm{d}}{\mathrm{d} \rho }       \mathrm{Inf} {\tiny \big[}   R^{\prime\prime\prime}           , \mathcal{A} {\tiny \big| \mu^{\prime} } {\tiny \big]}        \bigg\}  \bigg)                    
 \end{align*}

 \begin{align*}
 +  C^{\prime}_5 {\tiny \big( \eta \big)} \times      \underset{i \in V ( \textbf{Z}^2)}{\underset{R \leq R^{\prime} <  \underline{\chi}}{\sum}}   R^{\prime} \cdot   \frac{\mathrm{d}}{\mathrm{d} t} \bigg\{      \frac{\mathrm{Inf} {\tiny \big[ R^{\prime}  , \mathcal{A}  \big| \mu^{\prime} \big]}  }{\mathrm{Inf} {\tiny \big[ i  , \mathcal{A}   \big| \mu^{\prime} \big]} \times   \frac{\mathrm{d}}{\mathrm{d} \rho }       \mathrm{Inf} {\tiny \big[} R^{\prime}           , \mathcal{A} {\tiny \big| \mu^{\prime} } {\tiny \big]}     }      \bigg\}   
 +  C^{\prime}_5 {\tiny \big( \eta \big)}               \times         \underset{i \in V ( \textbf{Z}^2)}{\underset{\underline{\chi}  \leq R^{\prime} \leq \textbf{L} }{\sum}} R^{\prime} \end{align*}

 \begin{align*} \times \bigg\{      \frac{ \frac{\mathrm{d}}{\mathrm{d} t}  \mathrm{Inf} {\tiny \big[ R^{\prime}  , \mathcal{A}  \big| \mu^{\prime} \big]}  }{ \frac{\mathrm{d}}{\mathrm{d} t}  \mathrm{Inf} {\tiny \big[ i  , \mathcal{A}  \big| \mu^{\prime} \big]} \times \frac{\mathrm{d}}{\mathrm{d} \rho }     \mathrm{Inf} {\tiny \big[}        R^{\prime}    , \mathcal{A} {\tiny \big| \mu^{\prime} } {\tiny \big]}      }      \bigg\}     \end{align*}

 \begin{align*}
 +  C^{\prime}_5 {\tiny \big( \eta \big)}               \times    \underset{i \in V ( \textbf{Z}^2 )}{\underset{\textbf{L} < R^{\prime} \leq R^{\prime\prime}}{\sum}}          R^{\prime} \cdot     \frac{\mathrm{d}}{\mathrm{d} t} \bigg\{       {\mathrm{Inf} {\tiny \big[ R^{\prime}  , \mathcal{A}  \big| \mu^{\prime} \big]}  } \bigg\}  \cdot \frac{\mathrm{d}}{\mathrm{d} t}  \bigg\{ {\mathrm{Inf} {\tiny \big[ i  , \mathcal{A}  \big| \mu^{\prime} \big]}  }     \bigg\}      \bigg/    \frac{\mathrm{d}}{\mathrm{d} t} \bigg\{   \frac{\mathrm{d}}{\mathrm{d} \rho }     \mathrm{Inf} {\tiny \big[}  R^{\prime}          , \mathcal{A} {\tiny \big| \mu^{\prime} } {\tiny \big]}       \bigg\} 
 \end{align*}

}

{\small

\begin{align*}
\\ \asymp   \bigg(       R^2 \cdot     \frac{\mathrm{d}}{\mathrm{d} t} \bigg\{         \mathrm{Inf} {\tiny \big[ i , \mathcal{A}  \big| \mu^{\prime} \big]}     \bigg\}    \bigg) \bigg/  \bigg(   \underset{1 \leq R^{\prime\prime\prime} \leq R^{\prime\prime}}{\sum}       \frac{\mathrm{d}}{\mathrm{d} t} \bigg\{   \frac{\mathrm{d}}{\mathrm{d} \rho }      \mathrm{Inf} {\tiny \big[    }            R^{\prime\prime\prime}   , \mathcal{A} {\tiny \big| \mu^{\prime} }   {\tiny \big]}          \bigg\}  \bigg)                    
 +     \underset{i \in V ( \textbf{Z}^2)}{\underset{R \leq R^{\prime} <  \underline{\chi}}{\sum}}   R^{\prime}               
 \end{align*}

  \begin{align*}
\times   \frac{\mathrm{d}}{\mathrm{d} t} \bigg\{      \frac{\mathrm{Inf} {\tiny \big[ R^{\prime}  , \mathcal{A}  \big| \mu^{\prime} \big]}  }{\mathrm{Inf} {\tiny \big[ i  , \mathcal{A}  \big| \mu^{\prime} \big]} \times   \frac{\mathrm{d}}{\mathrm{d} \rho }      \mathrm{Inf} {\tiny \big[}    R^{\prime}        , \mathcal{A} {\tiny \big| \mu^{\prime} } {\tiny \big]}      }      \bigg\}    +      \underset{i \in V ( \textbf{Z}^2)}{\underset{\underline{\chi}  \leq R^{\prime} \leq \textbf{L} }{\sum}} R^{\prime} \cdot               \bigg\{      \frac{ \frac{\mathrm{d}}{\mathrm{d} t}  \mathrm{Inf} {\tiny \big[ R^{\prime}  , \mathcal{A}  \big| \mu^{\prime} \big]}  }{ \frac{\mathrm{d}}{\mathrm{d} t}  \mathrm{Inf} {\tiny \big[ i  , \mathcal{A}  \big| \mu^{\prime} \big]} \times \frac{\mathrm{d}}{\mathrm{d} \rho }     \mathrm{Inf} {\tiny \big[}  R^{\prime}          , \mathcal{A} {\tiny \big| \mu^{\prime} } {\tiny \big]}     }      \bigg\}                  
 \end{align*}

 \begin{align*}
 +    \underset{i \in V ( \textbf{Z}^2 )}{\underset{\textbf{L} < R^{\prime} \leq R^{\prime\prime}}{\sum}}          R^{\prime} \cdot     \frac{\mathrm{d}}{\mathrm{d} t} \bigg\{       {\mathrm{Inf} {\tiny \big[ R^{\prime}  , \mathcal{A}  \big| \mu^{\prime} \big]}  } \bigg\}  \cdot \frac{\mathrm{d}}{\mathrm{d} t}  \bigg\{ {\mathrm{Inf} {\tiny \big[ i  , \mathcal{A}  \big| \mu^{\prime} \big]}  }     \bigg\}      \bigg/    \frac{\mathrm{d}}{\mathrm{d} t} \bigg\{   \frac{\mathrm{d}}{\mathrm{d} \rho }      \mathrm{Inf} {\tiny \big[}   R^{\prime}          , \mathcal{A} {\tiny \big| \mu^{\prime} } {\tiny \big]}         \bigg\} 
 \end{align*}  

  }

\noindent Relatedly,

{\small

\begin{align*}
\\ \asymp     \bigg(       R^2 \cdot     \frac{\mathrm{d}}{\mathrm{d} t} \bigg\{         \mathrm{Inf} {\tiny \big[ i , \mathcal{A}  \big| \mu^{\prime} \big]}     \bigg\}    \bigg) \bigg/  \bigg(   \underset{1 \leq R^{\prime\prime\prime} \leq R^{\prime\prime}}{\sum}       \frac{\mathrm{d}}{\mathrm{d} t} \bigg\{   \frac{\mathrm{d}}{\mathrm{d} \rho }      \mathrm{Inf} {\tiny \big[}      R^{\prime\prime\prime}        , \mathcal{A} {\tiny \big| \mu^{\prime} } {\tiny \big]}          \bigg\}  \bigg)                    
 +     \underset{i \in V ( \textbf{Z}^2)}{\underset{R \leq R^{\prime} <  \underline{\chi}}{\sum}}   R^{\prime} \cdot   \frac{\mathrm{d}}{\mathrm{d} t} \bigg\{      {\mathrm{Inf} {\tiny \big[ R^{\prime}  , \mathcal{A}  \big| \mu^{\prime} \big]}  } \bigg/          
 \end{align*}  

}

 {\small \begin{align*}
 \big\{ {\mathrm{Inf} {\tiny \big[ i  , \mathcal{A}  \big| \mu^{\prime} \big]}    }         \times   \frac{\mathrm{d}}{\mathrm{d} \rho }      \mathrm{Inf} {\tiny \big[}       R^{\prime}     , \mathcal{A} {\tiny \big| \mu^{\prime} } {\tiny \big]}     \big\} \bigg\}     +      \underset{i \in V ( \textbf{Z}^2)}{\underset{\underline{\chi}  \leq R^{\prime} \leq \textbf{L} }{\sum}} R^{\prime} \cdot               \bigg\{      \frac{ \frac{\mathrm{d}}{\mathrm{d} t}  \mathrm{Inf} {\tiny \big[ R^{\prime}  , \mathcal{A}  \big| \mu^{\prime} \big]}  }{ \frac{\mathrm{d}}{\mathrm{d} t}  \mathrm{Inf} {\tiny \big[ i  , \mathcal{A}  \big| \mu^{\prime} \big]} \times \frac{\mathrm{d}}{\mathrm{d} \rho }        \mathrm{Inf} {\tiny \big[}      R^{\prime}       , \mathcal{A} {\tiny \big| \mu^{\prime} } {\tiny \big]}     }      \bigg\}                  
 \end{align*}

 \begin{align*}
 +    \underset{i \in V ( \textbf{Z}^2 )}{\underset{\textbf{L} < R^{\prime} \leq R^{\prime\prime}}{\sum}}          R^{\prime} \cdot     \frac{\mathrm{d}}{\mathrm{d} t} \bigg\{       {\mathrm{Inf} {\tiny \big[ R^{\prime}  , \mathcal{A}  \big| \mu^{\prime} \big]}  } \bigg\}  \cdot \frac{\mathrm{d}}{\mathrm{d} t}  \bigg\{ {\mathrm{Inf} {\tiny \big[ i  , \mathcal{A}  \big| \mu^{\prime} \big]}  }     \bigg\}      \bigg/    \frac{\mathrm{d}}{\mathrm{d} t} \bigg\{   \frac{\mathrm{d}}{\mathrm{d} \rho }      \mathrm{Inf} {\tiny \big[     R^{\prime}   \big| \mu^{\prime}   \big]}         \bigg\} 
 \end{align*}

}

{\small     \begin{align*}
     \asymp       P^{\prime\prime}_{t^{\prime},2}   ,
\end{align*}

 \begin{align*}
      \\    \overset{(\textit{Linearity} )}{\asymp }      \bigg\{      C^{\prime}_6 {\tiny \big( \eta \big)} \bigg(    \underset{i \in V ( \textbf{Z}^2)}{\underset{1 \leq i \leq R}{\sum}}   i \cdot   \frac{\mathrm{d}}{\mathrm{d} t} \bigg\{    \mathrm{Inf} {\tiny \big[ i , \mathcal{A}  \big| \mu^{\prime} \big]}    \bigg\}  \bigg)     \bigg/  \bigg(   \underset{1 \leq R^{\prime\prime\prime} \leq R^{\prime\prime}}{\sum}       \frac{\mathrm{d}}{\mathrm{d} t} \bigg\{   \frac{\mathrm{d}}{\mathrm{d} \rho }      \textbf{P}_{t} {\tiny \big[  \mathcal{A} {\tiny \big( R^{\prime\prime\prime} \big) } \big]}            \bigg\}  \bigg) 
 \end{align*}

\begin{align*}
        +     C^{\prime}_6 {\tiny \big( \eta \big)}  \times      \underset{i \in V ( \textbf{Z}^2)}{\underset{R \leq R^{\prime} <  \underline{\chi}}{\sum}}   R^{\prime} \cdot   \bigg\{      \frac{ \frac{\mathrm{d}}{\mathrm{d} t}  \mathrm{Inf} {\tiny \big[ R^{\prime}  , \mathcal{A}  \big| \mu^{\prime} \big]}  }{ \frac{\mathrm{d}}{\mathrm{d} t}  \mathrm{Inf} {\tiny \big[ i  , \mathcal{A}  \big| \mu^{\prime} \big]}  }      \bigg\}      \bigg/  \bigg(   \underset{1 \leq R^{\prime\prime\prime} \leq R^{\prime\prime}}{\sum}       \frac{\mathrm{d}}{\mathrm{d} t} \bigg\{   \frac{\mathrm{d}}{\mathrm{d} \rho }      \textbf{P}_{t} {\tiny \big[  \mathcal{A} {\tiny \big( R^{\prime\prime\prime} \big) } \big]}            \bigg\}  \bigg)  \end{align*}

\begin{align*}
        +     C^{\prime}_6 {\tiny \big( \eta \big)}  \times    \underset{i \in V ( \textbf{Z}^2)}{\underset{\underline{\chi}  \leq R^{\prime} \leq \textbf{L} }{\sum}} R^{\prime} \cdot               \bigg\{      \frac{ \frac{\mathrm{d}}{\mathrm{d} t}  \mathrm{Inf} {\tiny \big[ R^{\prime}  , \mathcal{A}  \big| \mu^{\prime} \big]}  }{ \frac{\mathrm{d}}{\mathrm{d} t}  \mathrm{Inf} {\tiny \big[ i  , \mathcal{A}   \big| \mu^{\prime} \big]}  }      \bigg\}         \bigg/  \bigg(   \underset{1 \leq R^{\prime\prime\prime} \leq R^{\prime\prime}}{\sum}       \frac{\mathrm{d}}{\mathrm{d} t} \bigg\{   \frac{\mathrm{d}}{\mathrm{d} \rho }      \textbf{P}_{t} {\tiny \big[  \mathcal{A} {\tiny \big( R^{\prime\prime\prime} \big) } \big]}            \bigg\}  \bigg)  \end{align*}

}

   {\small

 \begin{align*}
 +        C^{\prime}_6 {\tiny \big( \eta \big)}  \times      \underset{i \in V ( \textbf{Z}^2 )}{\underset{\textbf{L} < R^{\prime} \leq R^{\prime\prime}}{\sum}}          R^{\prime} \cdot     \frac{\mathrm{d}}{\mathrm{d} t} \bigg\{       {\mathrm{Inf} {\tiny \big[ R^{\prime}  , \mathcal{A}  \big| \mu^{\prime} \big]}  }  \bigg\} \cdot  \frac{\mathrm{d}}{\mathrm{d} t}  \bigg\{ {\mathrm{Inf} {\tiny \big[ i  , \mathcal{A}  \big| \mu^{\prime} \big]}  }                  \bigg\}                      \end{align*}

   \begin{align*} \bigg/  \bigg(   \underset{1 \leq R^{\prime\prime\prime} \leq R^{\prime\prime}}{\sum}       \frac{\mathrm{d}}{\mathrm{d} t} \bigg\{   \frac{\mathrm{d}}{\mathrm{d} \rho }      \textbf{P}_{t} {\tiny \big[  \mathcal{A}  {\tiny \big( R^{\prime\prime\prime} \big) } \big]}            \bigg\}  \bigg)  \bigg\}^{-1}
 \end{align*}

   } 

{\small

 \begin{align*}
      \\   \asymp   \bigg\{      C^{\prime}_6 {\tiny \big( \eta \big)} \bigg(    \underset{i \in V ( \textbf{Z}^2)}{\underset{1 \leq i \leq R}{\sum}}   i \cdot   \frac{\mathrm{d}}{\mathrm{d} t} \bigg\{    \mathrm{Inf} {\tiny \big[ i , \mathcal{A}   \big| \mu^{\prime} \big]}    \bigg\}  \bigg)     \bigg/  \bigg(   \underset{1 \leq R^{\prime\prime\prime} \leq R^{\prime\prime}}{\sum}       \frac{\mathrm{d}}{\mathrm{d} t} \bigg\{   \frac{\mathrm{d}}{\mathrm{d} \rho }        \mathrm{Inf} {\tiny \big[}         R^{\prime\prime\prime}     , \mathcal{A} {\tiny \big| \mu^{\prime} } {\tiny \big]}        \bigg\}  \bigg) 
 \end{align*}

\begin{align*}
        +     C^{\prime}_6 {\tiny \big( \eta \big)}  \times      \underset{i \in V ( \textbf{Z}^2)}{\underset{R \leq R^{\prime} <  \underline{\chi}}{\sum}}   R^{\prime} \cdot   \bigg\{      \frac{ \frac{\mathrm{d}}{\mathrm{d} t}  \mathrm{Inf} {\tiny \big[ R^{\prime}  , \mathcal{A}   \big| \mu^{\prime} \big]}  }{ \frac{\mathrm{d}}{\mathrm{d} t}  \mathrm{Inf} {\tiny \big[ i  , \mathcal{A}  \big| \mu^{\prime} \big]}  }      \bigg\}      \bigg/  \bigg(   \underset{1 \leq R^{\prime\prime\prime} \leq R^{\prime\prime}}{\sum}       \frac{\mathrm{d}}{\mathrm{d} t} \bigg\{   \frac{\mathrm{d}}{\mathrm{d} \rho }         \mathrm{Inf} {\tiny \big[}          R^{\prime\prime\prime}    , \mathcal{A} {\tiny \big| \mu^{\prime} } {\tiny \big]}           \bigg\}  \bigg)  \end{align*}

\begin{align*}
        +     C^{\prime}_6 {\tiny \big( \eta \big)}  \times    \underset{i \in V ( \textbf{Z}^2)}{\underset{\underline{\chi}  \leq R^{\prime} \leq \textbf{L} }{\sum}} R^{\prime} \cdot               \bigg\{      \frac{ \frac{\mathrm{d}}{\mathrm{d} t}  \mathrm{Inf} {\tiny \big[ R^{\prime}  , \mathcal{A}  \big| \mu^{\prime} \big]}  }{ \frac{\mathrm{d}}{\mathrm{d} t}  \mathrm{Inf} {\tiny \big[ i  , \mathcal{A}  \big| \mu^{\prime} \big]}  }      \bigg\}         \bigg/  \bigg(   \underset{1 \leq R^{\prime\prime\prime} \leq R^{\prime\prime}}{\sum}       \frac{\mathrm{d}}{\mathrm{d} t} \bigg\{   \frac{\mathrm{d}}{\mathrm{d} \rho }       \mathrm{Inf} {\tiny \big[}          R^{\prime\prime\prime}    , \mathcal{A} {\tiny \big| \mu^{\prime} } {\tiny \big]}       \bigg\}  \bigg)  \end{align*}

}

{\small

 \begin{align*}
 +        C^{\prime}_6 {\tiny \big( \eta \big)}  \times      \underset{i \in V ( \textbf{Z}^2 )}{\underset{\textbf{L} < R^{\prime} \leq R^{\prime\prime}}{\sum}}          R^{\prime} \cdot     \frac{\mathrm{d}}{\mathrm{d} t} \bigg\{       {\mathrm{Inf} {\tiny \big[ R^{\prime}  , \mathcal{A}  \big| \mu^{\prime} \big]}  }  \bigg\} \cdot  \frac{\mathrm{d}}{\mathrm{d} t}  \bigg\{ {\mathrm{Inf} {\tiny \big[ i  , \mathcal{A}  \big| \mu^{\prime} \big]}  }                  \bigg\}                         \bigg/  \bigg(   \underset{1 \leq R^{\prime\prime\prime} \leq R^{\prime\prime}}{\sum}       \frac{\mathrm{d}}{\mathrm{d} t} \bigg\{   \frac{\mathrm{d}}{\mathrm{d} \rho }        \mathrm{Inf} {\tiny \big[}         R^{\prime\prime\prime}     , 
 \end{align*}
 
 \begin{align*} 
 \mathcal{A} {\tiny \big| \mu^{\prime} } {\tiny \big]}        \bigg\}  \bigg)  \bigg\}^{-1}
 \end{align*}  

\begin{align*}
\\ \asymp      \bigg\{      C^{\prime}_6 {\tiny \big( \eta \big)} \bigg(    \underset{i \in V ( \textbf{Z}^2)}{\underset{1 \leq i \leq R}{\sum}}   i \cdot   \frac{\mathrm{d}}{\mathrm{d} t} \bigg\{    \mathrm{Inf} {\tiny \big[ i , \mathcal{A}  \big| \mu^{\prime} \big]}    \bigg\}  \bigg)     \bigg/  \bigg(   \underset{1 \leq R^{\prime\prime\prime} \leq R^{\prime\prime}}{\sum}       \frac{\mathrm{d}}{\mathrm{d} t} \bigg\{   \frac{\mathrm{d}}{\mathrm{d} \rho }       \mathrm{Inf} {\tiny \big[}   R^{\prime\prime\prime}           , \mathcal{A} {\tiny \big| \mu^{\prime} } {\tiny \big]}          \bigg\}  \bigg) \bigg\}^{-1}
 \end{align*}

}

{\small \begin{align*}
        +  \bigg\{    C^{\prime}_6 {\tiny \big( \eta \big)}  \times      \underset{i \in V ( \textbf{Z}^2)}{\underset{R \leq R^{\prime} <  \underline{\chi}}{\sum}}   R^{\prime} \cdot   \bigg\{      \frac{ \frac{\mathrm{d}}{\mathrm{d} t}  \mathrm{Inf} {\tiny \big[ R^{\prime}  , \mathcal{A}   \big| \mu^{\prime} \big]}  }{ \frac{\mathrm{d}}{\mathrm{d} t}  \mathrm{Inf} {\tiny \big[ i  , \mathcal{A}  \big| \mu^{\prime} \big]}  }      \bigg\}      \bigg/  \bigg(   \underset{1 \leq R^{\prime\prime\prime} \leq R^{\prime\prime}}{\sum}       \frac{\mathrm{d}}{\mathrm{d} t} \bigg\{   \frac{\mathrm{d}}{\mathrm{d} \rho }          \mathrm{Inf} {\tiny \big[}         R^{\prime\prime\prime}     , \mathcal{A} {\tiny \big| \mu^{\prime} } {\tiny \big]}               \bigg\}  \bigg)  \bigg\}^{-1}  \end{align*}

\begin{align*}
        +  \bigg\{    C^{\prime}_6 {\tiny \big( \eta \big)}  \times    \underset{i \in V ( \textbf{Z}^2)}{\underset{\underline{\chi}  \leq R^{\prime} \leq \textbf{L} }{\sum}} R^{\prime} \cdot               \bigg\{      \frac{ \frac{\mathrm{d}}{\mathrm{d} t}  \mathrm{Inf} {\tiny \big[ R^{\prime}  , \mathcal{A}  \big| \mu^{\prime} \big]}  }{ \frac{\mathrm{d}}{\mathrm{d} t}  \mathrm{Inf} {\tiny \big[ i  , \mathcal{A}  \big| \mu^{\prime} \big]}  }      \bigg\}         \bigg/  \bigg(   \underset{1 \leq R^{\prime\prime\prime} \leq R^{\prime\prime}}{\sum}       \frac{\mathrm{d}}{\mathrm{d} t} \bigg\{   \frac{\mathrm{d}}{\mathrm{d} \rho }         \mathrm{Inf} {\tiny \big[}         R^{\prime\prime\prime}     , \mathcal{A} {\tiny \big| \mu^{\prime} } {\tiny \big]}      \bigg\}  \bigg)  \bigg\}^{-1}         \end{align*}

 \begin{align*}
 +      \bigg\{   C^{\prime}_6 {\tiny \big( \eta \big)}  \times      \underset{i \in V ( \textbf{Z}^2 )}{\underset{\textbf{L} < R^{\prime} \leq R^{\prime\prime}}{\sum}}          R^{\prime} \cdot     \frac{\mathrm{d}}{\mathrm{d} t} \bigg\{       {\mathrm{Inf} {\tiny \big[ R^{\prime}  , \mathcal{A}  \big| \mu^{\prime} \big]}  }  \bigg\} \cdot  \frac{\mathrm{d}}{\mathrm{d} t}  \bigg\{ {\mathrm{Inf} {\tiny \big[ i  , \mathcal{A}  \big| \mu^{\prime} \big]}  }                  \bigg\}                         \bigg/  \bigg(   \underset{1 \leq R^{\prime\prime\prime} \leq R^{\prime\prime}}{\sum}       \frac{\mathrm{d}}{\mathrm{d} t} \bigg\{   \frac{\mathrm{d}}{\mathrm{d} \rho }        \mathrm{Inf} {\tiny \big[}   R^{\prime\prime\prime}           , 
 \end{align*}

 \begin{align*} 
 \mathcal{A} {\tiny \big| \mu^{\prime} } {\tiny \big]}      \bigg\}  \bigg)  \bigg\}^{-1}       \end{align*}

\begin{align*}
\\ \asymp      \bigg\{      C^{\prime}_6 {\tiny \big( \eta \big)} \bigg(    \underset{i \in V ( \textbf{Z}^2)}{\underset{1 \leq i \leq R}{\sum}}   i \cdot   \frac{\mathrm{d}}{\mathrm{d} t} \bigg\{    \mathrm{Inf} {\tiny \big[ i , \mathcal{A}  \big| \mu^{\prime} \big]}    \bigg\}  \bigg)     \bigg/     \frac{\mathrm{d}}{\mathrm{d} t} \bigg\{   \frac{\mathrm{d}}{\mathrm{d} \rho }        \mathrm{Inf} {\tiny \big[}   R          , \mathcal{A} {\tiny \big| \mu^{\prime} } {\tiny \big]}             \bigg\}^{-1}
        +  \bigg\{    C^{\prime}_6 {\tiny \big( \eta \big)} \times       \underset{i \in V ( \textbf{Z}^2)}{\underset{R \leq R^{\prime} <  \underline{\chi}}{\sum}}   R^{\prime} \end{align*}

   \begin{align*} \times \bigg\{      \frac{ \frac{\mathrm{d}}{\mathrm{d} t}  \mathrm{Inf} {\tiny \big[ R^{\prime}  , \mathcal{A}  \big| \mu^{\prime} \big]}  }{ \frac{\mathrm{d}}{\mathrm{d} t}  \mathrm{Inf} {\tiny \big[ i  , \mathcal{A}  \big| \mu^{\prime} \big]}  }      \bigg\}   \bigg/       \frac{\mathrm{d}}{\mathrm{d} t} \bigg\{   \frac{\mathrm{d}}{\mathrm{d} \rho }           \mathrm{Inf} {\tiny \big[}    R^{\prime\prime\prime}          , \mathcal{A} {\tiny \big| \mu^{\prime} } {\tiny \big]}       \bigg\}      \bigg\}^{-1}  \end{align*}

\begin{align*}
        +  \bigg\{    C^{\prime}_6 {\tiny \big( \eta \big)}  \times    \underset{i \in V ( \textbf{Z}^2)}{\underset{\underline{\chi}  \leq R^{\prime} \leq \textbf{L} }{\sum}} R^{\prime} \cdot               \bigg\{      \frac{ \frac{\mathrm{d}}{\mathrm{d} t}  \mathrm{Inf} {\tiny \big[ R^{\prime}  , \mathcal{A}  \big| \mu^{\prime} \big]}  }{ \frac{\mathrm{d}}{\mathrm{d} t}  \mathrm{Inf} {\tiny \big[ i  , \mathcal{A}  \big| \mu^{\prime} \big]}  }      \bigg\}         \bigg/      \frac{\mathrm{d}}{\mathrm{d} t} \bigg\{   \frac{\mathrm{d}}{\mathrm{d} \rho }           \mathrm{Inf} {\tiny \big[}      R^{\prime}       , \mathcal{A} {\tiny \big| \mu^{\prime} } {\tiny \big]}   \bigg\} \bigg\}^{-1}         \end{align*}

 \begin{align*}
 +      \bigg\{   C^{\prime}_6 {\tiny \big( \eta \big)}  \times      \underset{i \in V ( \textbf{Z}^2 )}{\underset{\textbf{L} < R^{\prime} \leq R^{\prime\prime}}{\sum}}          R^{\prime} \cdot     \frac{\mathrm{d}}{\mathrm{d} t} \bigg\{       {\mathrm{Inf} {\tiny \big[ R^{\prime}  , \mathcal{A}  \big| \mu^{\prime} \big]}  }  \bigg\} \cdot  \frac{\mathrm{d}}{\mathrm{d} t}  \bigg\{ {\mathrm{Inf} {\tiny \big[ i  , \mathcal{A}  \big| \mu^{\prime} \big]}  }                  \bigg\}                         \bigg/    \frac{\mathrm{d}}{\mathrm{d} t} \bigg\{   \frac{\mathrm{d}}{\mathrm{d} \rho }         \mathrm{Inf} {\tiny \big[}   R^{\prime}            , \mathcal{A} {\tiny \big| \mu^{\prime} } {\tiny \big]}    \bigg\}     \bigg\}^{-1}       
\end{align*}

\begin{align*}
\\ \asymp    \bigg\{    \bigg(    \underset{i \in V ( \textbf{Z}^2)}{\underset{1 \leq i \leq R}{\sum}}   i \cdot   \frac{\mathrm{d}}{\mathrm{d} t} \bigg\{    \mathrm{Inf} {\tiny \big[ i , \mathcal{A}  \big| \mu^{\prime} \big]}    \bigg\}  \bigg)     \bigg/     \frac{\mathrm{d}}{\mathrm{d} t} \bigg\{   \frac{\mathrm{d}}{\mathrm{d} \rho }      \mathrm{Inf} {\tiny \big[}    R         , \mathcal{A} {\tiny \big| \mu^{\prime} } {\tiny \big]}            \bigg\}  \bigg\}^{-1}
        +  \bigg\{        \underset{i \in V ( \textbf{Z}^2)}{\underset{R \leq R^{\prime} <  \underline{\chi}}{\sum}}   R^{\prime} \cdot   \bigg\{      \frac{ \frac{\mathrm{d}}{\mathrm{d} t}  \mathrm{Inf} {\tiny \big[ R^{\prime}  , \mathcal{A}  \big| \mu^{\prime} \big]}  }{ \frac{\mathrm{d}}{\mathrm{d} t}  \mathrm{Inf} {\tiny \big[ i  , \mathcal{A}  \big| \mu^{\prime} \big]}  }      \bigg\}  \end{align*}
     }

   {\small
   
    \begin{align*} \bigg/       \frac{\mathrm{d}}{\mathrm{d} t} \bigg\{   \frac{\mathrm{d}}{\mathrm{d} \rho }           \mathrm{Inf} {\tiny \big[}           R^{\prime} , \mathcal{A} {\tiny \big| \mu^{\prime} } {\tiny \big]}      \bigg\}       \bigg\}^{-1}  \end{align*}

\begin{align*}
        +  \bigg\{   \underset{i \in V ( \textbf{Z}^2)}{\underset{\underline{\chi}  \leq R^{\prime} \leq \textbf{L} }{\sum}} R^{\prime} \cdot               \bigg\{      \frac{ \frac{\mathrm{d}}{\mathrm{d} t}  \mathrm{Inf} {\tiny \big[ R^{\prime}  , \mathcal{A}   \big| \mu^{\prime} \big]}  }{ \frac{\mathrm{d}}{\mathrm{d} t}  \mathrm{Inf} {\tiny \big[ i  , \mathcal{A}  \big| \mu^{\prime} \big]}  }      \bigg\}         \bigg/      \frac{\mathrm{d}}{\mathrm{d} t} \bigg\{   \frac{\mathrm{d}}{\mathrm{d} \rho }      \mathrm{Inf} {\tiny \big[}        R^{\prime}    , \mathcal{A} {\tiny \big| \mu^{\prime} } {\tiny \big]}   \big\}   \bigg\}     \bigg\}^{-1}    
 +    \bigg\{       \underset{i \in V ( \textbf{Z}^2 )}{\underset{\textbf{L} < R^{\prime} \leq R^{\prime\prime}}{\sum}}          R^{\prime} \end{align*}

    \begin{align*} 
    \times \frac{\mathrm{d}}{\mathrm{d} t} \bigg\{       {\mathrm{Inf} {\tiny \big[ R^{\prime}  , \mathcal{A}  \big| \mu^{\prime} \big]}  }  \bigg\} \cdot  \frac{\mathrm{d}}{\mathrm{d} t}  \bigg\{ {\mathrm{Inf} {\tiny \big[ i  , \mathcal{A}   \big| \mu^{\prime} \big]}  }                  \bigg\}                      \bigg/    \frac{\mathrm{d}}{\mathrm{d} t} \bigg\{   \frac{\mathrm{d}}{\mathrm{d} \rho }     \mathrm{Inf} {\tiny \big[}     R^{\prime}       , \mathcal{A} {\tiny \big| \mu^{\prime} } {\tiny \big]}   \big\}    \bigg\}      \bigg\}^{-1}       
\end{align*}

   }

   {\small

\begin{align*}
\\ \asymp    \bigg\{    \bigg(    \underset{i \in V ( \textbf{Z}^2)}{\underset{1 \leq i \leq R}{\sum}}   i \cdot   \frac{\mathrm{d}}{\mathrm{d} t} \bigg\{    \mathrm{Inf} {\tiny \big[}          i   , \mathcal{A} {\tiny \big| \mu^{\prime} } {\tiny \big]}   \big\}     \bigg\}  \bigg)     \bigg/     \frac{\mathrm{d}}{\mathrm{d} t} \bigg\{   \frac{\mathrm{d}}{\mathrm{d} \rho }    \mathrm{Inf} {\tiny \big[}    R         , \mathcal{A} {\tiny \big| \mu^{\prime} } {\tiny \big]}   \big\}           \bigg\}    \bigg\}^{-1}
        +  \bigg\{        \underset{i \in V ( \textbf{Z}^2)}{\underset{R \leq R^{\prime} <  \underline{\chi}}{\sum}}   R^{\prime} \end{align*}

    \begin{align*} \times \bigg\{      \frac{ \frac{\mathrm{d}}{\mathrm{d} t}  \mathrm{Inf} {\tiny \big[ R^{\prime}  , \mathcal{A}   \big| \mu^{\prime} \big]}  }{ \frac{\mathrm{d}}{\mathrm{d} t}  \mathrm{Inf} {\tiny \big[ i  , \mathcal{A}  \big| \mu^{\prime} \big]} \times \frac{\mathrm{d}}{\mathrm{d} t} \big\{   \frac{\mathrm{d}}{\mathrm{d} \rho }      \mathrm{Inf} {\tiny \big[}       R^{\prime}     , \mathcal{A} {\tiny \big| \mu^{\prime} } {\tiny \big]}   \big\}      \big\}    }      \bigg\}            \bigg\}^{-1}  \end{align*}

\begin{align*}
        +  \bigg\{   \underset{i \in V ( \textbf{Z}^2)}{\underset{\underline{\chi}  \leq R^{\prime} \leq \textbf{L} }{\sum}} R^{\prime} \cdot               \bigg\{      \frac{ \frac{\mathrm{d}}{\mathrm{d} t}  \mathrm{Inf} {\tiny \big[ R^{\prime}  , \mathcal{A}   \big| \mu^{\prime} \big]}  }{ \frac{\mathrm{d}}{\mathrm{d} t}  \mathrm{Inf} {\tiny \big[ i  , \mathcal{A}   \big| \mu^{\prime} \big]}  \times   \frac{\mathrm{d}}{\mathrm{d} t}  \big\{ \frac{\mathrm{d}}{\mathrm{d} \rho }        \mathrm{Inf} {\tiny \big[}        R^{\prime}    , \mathcal{A} {\tiny \big| \mu^{\prime} } {\tiny \big]}   \big\}   }      \bigg\}         \bigg\}^{-1}         
 +       \bigg\{    \underset{i \in V ( \textbf{Z}^2 )}{\underset{\textbf{L} < R^{\prime} \leq R^{\prime\prime}}{\sum}}          R^{\prime} \end{align*}

    \begin{align*} \times \frac{\mathrm{d}}{\mathrm{d} t} \bigg\{       {\mathrm{Inf} {\tiny \big[ R^{\prime}  , \mathcal{A}  \big| \mu^{\prime} \big]}  }  \bigg\} \cdot  \frac{\mathrm{d}}{\mathrm{d} t}  \bigg\{ {\mathrm{Inf} {\tiny \big[ i  , \mathcal{A}   \big| \mu^{\prime} \big]}  }                  \bigg\}              \bigg/    \frac{\mathrm{d}}{\mathrm{d} t} \bigg\{   \frac{\mathrm{d}}{\mathrm{d} \rho }       \mathrm{Inf} {\tiny \big[}           R^{\prime} , \mathcal{A} {\tiny \big| \mu^{\prime} } {\tiny \big]}      \bigg\}     \bigg\}^{-1}       
\end{align*}    

\begin{align*}
\\ \asymp        C \big( t , \rho , \rho_c , R^{\prime} \big)   +    C \big( t , \rho , \rho_c , R^{\prime} \big)   +    C \big( t , \rho , \rho_c , R^{\prime} \big)     \asymp      C \big( t , \rho , \rho_c , R^{\prime} \big)   , \\ 
\end{align*}

 }

\noindent from which we conclude the argument. \boxed{}

\subsection{{Proposition} \textit{3.3.1.2} (the natural logarithm of the ratio of the mixing rates for the dependent bootstrap percolation model at $\rho \big( t \big)$, when compared to $\rho_c \big( t \big)$ at criticality, is related to the aforementioned covariance structure)}

\noindent \textit{Proof of Proposition 3.3.1.2}. Suppose $\mathcal{A} \in {\tiny \big\{ A , A_{\sigma} \big\}}$. To establish that $\textbf{(i)}$ and $\textbf{(ii)}$ simultaneously hold it suffices to prove that estimates of the form,

{\small

\begin{align*}
\bigg[ \mathcal{C}_1 \bigg(  \int_0^{t} \int_{\rho_c}^{\rho} \bigg[          \underset{i \in V ( \textbf{Z}^2)}{\underset{1 \leq i \leq R}{\sum}}   i \cdot   \frac{\mathrm{d}}{\mathrm{d} t} \bigg\{    \mathrm{Inf} {\tiny \big[ i , \mathcal{A}   \big| \mu^{\prime} \big]}    \bigg\}   +               \underset{i \in V ( \textbf{Z}^2)}{\underset{R \leq R^{\prime} <  \underline{\chi}}{\sum}}   R^{\prime} \cdot \bigg\{      \frac{ \frac{\mathrm{d}}{\mathrm{d} t}  \mathrm{Inf} {\tiny \big[ R^{\prime}  , \mathcal{A}  \big| \mu^{\prime} \big]}  }{ \frac{\mathrm{d}}{\mathrm{d} t}  \mathrm{Inf} {\tiny \big[ i  , \mathcal{A}  \big| \mu^{\prime} \big]}  }      \bigg\}                +    \underset{i \in V ( \textbf{Z}^2)}{\underset{\underline{\chi}  \leq R^{\prime} \leq \textbf{L} }{\sum}} R^{\prime} \end{align*}

             \begin{align*} \times     \bigg\{      \frac{ \frac{\mathrm{d}}{\mathrm{d} t}  \mathrm{Inf} {\tiny \big[ R^{\prime}  , \mathcal{A}  \big| \mu^{\prime} \big]}  }{ \frac{\mathrm{d}}{\mathrm{d} t}  \mathrm{Inf} {\tiny \big[ i  , \mathcal{A}  \big| \mu^{\prime} \big]}  }      \bigg\}      \end{align*}

 \begin{align*} +   \underset{i \in V ( \textbf{Z}^2 )}{\underset{\textbf{L} < R^{\prime} \leq R^{\prime\prime}}{\sum}}          R^{\prime} \cdot     \frac{\mathrm{d}}{\mathrm{d} t} \bigg\{       {\mathrm{Inf} {\tiny \big[ R^{\prime}  , \mathcal{A}  \big| \mu^{\prime} \big]}  } \bigg\}  \cdot \frac{\mathrm{d}}{\mathrm{d} t}  \bigg\{ {\mathrm{Inf} {\tiny \big[ i  , \mathcal{A}  \big| \mu^{\prime} \big]}  }                  \bigg\}                                   \bigg]                \bigg) \bigg] \bigg/    \bigg|   \mathrm{log} \bigg[    \frac{\Delta_{\rho ( t )} {\tiny \big( R \big)}}{\Delta_{\rho_c ( t )}  {\tiny \big( R \big)} }     \bigg]          \bigg|  \end{align*}

  \begin{align*}
  \equiv    P^{\prime\prime\prime}_{t^{\prime},1}   ,
\end{align*}

{\small

 \begin{align*}  \bigg|   \mathrm{log} \bigg[    \frac{\Delta_{\rho ( t )} {\tiny \big( R \big)}}{\Delta_{\rho_c ( t )}  {\tiny \big( R \big)} }     \bigg]          \bigg|    \bigg/   \bigg[         \mathcal{C}_2 \bigg(  \int_0^{t} \int_{\rho_c}^{\rho}         \bigg[         \underset{i \in V ( \textbf{Z}^2)}{\underset{1 \leq i \leq R}{\sum}}   i \cdot   \frac{\mathrm{d}}{\mathrm{d} t} \bigg\{    \mathrm{Inf} {\tiny \big[ i  , \mathcal{A}  \big| \mu^{\prime} \big]}    \bigg\} \end{align*}
 
 }

{\small  \begin{align*}   +               \underset{i \in V ( \textbf{Z}^2)}{\underset{R \leq R^{\prime} <  \underline{\chi}}{\sum}}   R^{\prime} \cdot    \bigg\{      \frac{ \frac{\mathrm{d}}{\mathrm{d} t}  \mathrm{Inf} {\tiny \big[ R^{\prime}  , \mathcal{A}  \big| \mu^{\prime} \big]}  }{ \frac{\mathrm{d}}{\mathrm{d} t}  \mathrm{Inf} {\tiny \big[ i  , \mathcal{A}  \big| \mu^{\prime} \big]}  }      \bigg\}                +    \underset{i \in V ( \textbf{Z}^2)}{\underset{\underline{\chi}  \leq R^{\prime} \leq \textbf{L} }{\sum}} R^{\prime} \cdot               \bigg\{      \frac{\frac{\mathrm{d}}{\mathrm{d} t}  \mathrm{Inf} {\tiny \big[ R^{\prime}  , \mathcal{A}  \big| \mu^{\prime} \big]}  }{ \frac{\mathrm{d}}{\mathrm{d} t}  \mathrm{Inf} {\tiny \big[ i  , \mathcal{A}  \big| \mu^{\prime} \big]}  }      \bigg\}            +   \underset{i \in V ( \textbf{Z}^2 )}{\underset{\textbf{L} < R^{\prime} \leq R^{\prime\prime}}{\sum}}          R^{\prime}     \end{align*}

 \begin{align*} \times  \frac{\mathrm{d}}{\mathrm{d} t} \bigg\{       {\mathrm{Inf} {\tiny \big[ R^{\prime}  , \mathcal{A}  \big| \mu^{\prime} \big]}  } \bigg\}   \frac{\mathrm{d}}{\mathrm{d} t}  \bigg\{ {\mathrm{Inf} {\tiny \big[ i  , \mathcal{A}  \big| \mu^{\prime} \big]}  }                  \bigg\}                                     \bigg]            \bigg)  \bigg]  
\end{align*}

  \begin{align*}
  \equiv    P^{\prime\prime\prime}_{t^{\prime},2}   ,
\end{align*}

}

\noindent corresponding to the up to constant estimate for the covariance function of the bootstrap percolation model for which,

{\small 

\begin{align*}
  \bigg[  C^{\prime\prime}_1             \bigg(     \underset{i \in V ( \textbf{Z}^2)}{\underset{1 \leq i \leq R}{\sum}}   i \cdot   \frac{\mathrm{d}}{\mathrm{d} t} \bigg\{    \mathrm{Inf} {\tiny \big[ i , \mathcal{A}  \big| \mu^{\prime} \big]}    \bigg\}    +          \underset{i \in V ( \textbf{Z}^2)}{\underset{R \leq R^{\prime} \leq \underline{\chi}}{\sum}}   R^{\prime} \cdot  \bigg\{   \frac{ \frac{\mathrm{d}}{\mathrm{d} t}  \mathrm{Inf} {\tiny \big[ R^{\prime}  , \mathcal{A}  \big| \mu^{\prime} \big]}  }{ \frac{\mathrm{d}}{\mathrm{d} t}  \mathrm{Inf} {\tiny \big[ i  , \mathcal{A}  \big| \mu^{\prime} \big]}  }      \bigg\}     \bigg)   \bigg] \end{align*}

 \begin{align*} \bigg/    \bigg|        \frac{\mathrm{d}}{\mathrm{d} t} \bigg\{   \frac{\mathrm{d}}{\mathrm{d} \rho }      \mathrm{Cov}_{t} {\tiny \big[    \sigma_{\rho,x_1 } {\tiny \big( t  \big)} , \sigma_{\rho,x_2 } {\tiny \big( t  \big)}      \big]}            \bigg\}          \bigg|, \\   \end{align*}

}

{\small \begin{align*}
   \bigg|        \frac{\mathrm{d}}{\mathrm{d} t} \bigg\{   \frac{\mathrm{d}}{\mathrm{d} \rho }      \mathrm{Cov}_{t} {\tiny \big[    \sigma_{\rho,x_1 } {\tiny \big( t  \big)} , \sigma_{\rho,x_2 } {\tiny \big( t  \big)}      \big]}            \bigg\}          \bigg|  \bigg/            \bigg[ C^{\prime\prime}_2 \bigg(       \underset{i \in V ( \textbf{Z}^2)}{\underset{1 \leq i \leq R}{\sum}}   i \cdot   \frac{\mathrm{d}}{\mathrm{d} t} \bigg\{    \mathrm{Inf} {\tiny \big[ i , \mathcal{A}  \big| \mu^{\prime} \big]}    \bigg\}   +          \underset{i \in V ( \textbf{Z}^2)}{\underset{R \leq R^{\prime} \leq \underline{\chi}}{\sum}}   R^{\prime} \end{align*}

 \begin{align*} \times  \bigg\{   \frac{ \frac{\mathrm{d}}{\mathrm{d} t}  \mathrm{Inf} {\tiny \big[ R^{\prime}  , \mathcal{A}  \big| \mu^{\prime} \big]}  }{ \frac{\mathrm{d}}{\mathrm{d} t}  \mathrm{Inf} {\tiny \big[ i  , \mathcal{A}  \big| \mu^{\prime} \big]}  }      \bigg\}           \bigg)    \bigg]         ,   
\end{align*}  

} 

\noindent holds below the characteristic length and,

{\small

\begin{align*}
 \bigg[  C^{\prime\prime\prime\prime}_1 \bigg(      \underset{i \in V ( \textbf{Z}^2)}{\underset{1 \leq i \leq R}{\sum}}   i \cdot   \frac{\mathrm{d}}{\mathrm{d} t} \bigg\{    \mathrm{Inf} {\tiny \big[ i , \mathcal{A}  \big| \mu^{\prime} \big]}    \bigg\}   +               \underset{i \in V ( \textbf{Z}^2)}{\underset{R \leq R^{\prime} <  \underline{\chi}}{\sum}}   R^{\prime} \cdot   \bigg\{      \frac{ \frac{\mathrm{d}}{\mathrm{d} t}  \mathrm{Inf} {\tiny \big[ R^{\prime}  , \mathcal{A}  \big| \mu^{\prime} \big]}  }{ \frac{\mathrm{d}}{\mathrm{d} t}  \mathrm{Inf} {\tiny \big[ i  , \mathcal{A}  \big| \mu^{\prime} \big]}  }      \bigg\}                +    \underset{i \in V ( \textbf{Z}^2)}{\underset{\underline{\chi}  \leq R^{\prime} \leq \textbf{L} }{\sum}} R^{\prime} \cdot              \bigg\{      \frac{\frac{\mathrm{d}}{\mathrm{d} t}  \mathrm{Inf} {\tiny \big[ R^{\prime}  , \mathcal{A}  \big| \mu^{\prime} \big]}  }{ \frac{\mathrm{d}}{\mathrm{d} t}  \mathrm{Inf} {\tiny \big[ i  , \mathcal{A}  \big| \mu^{\prime} \big]}  }      \bigg\}       \end{align*}

  \begin{align*}  +   \underset{i \in V ( \textbf{Z}^2 )}{\underset{\textbf{L} < R^{\prime} \leq R^{\prime\prime}}{\sum}}          R^{\prime} \cdot     \frac{\mathrm{d}}{\mathrm{d} t} \bigg\{       {\mathrm{Inf} {\tiny \big[ R^{\prime}  , \mathcal{A}  \big| \mu^{\prime} \big]}  } \bigg\}  \cdot \frac{\mathrm{d}}{\mathrm{d} t}  \bigg\{  {\mathrm{Inf} {\tiny \big[ i  , \mathcal{A}  \big| \mu^{\prime} \big]}  }                  \bigg\}                               \bigg)   \bigg] \bigg/   \bigg|        \frac{\mathrm{d}}{\mathrm{d} t} \bigg\{   \frac{\mathrm{d}}{\mathrm{d} \rho }      \mathrm{Cov}_{t} {\tiny \big[    \sigma_{\rho,x_1 } {\tiny \big( t  \big)}  , \sigma_{\rho,x_2 } {\tiny \big( t  \big)}         \big]}            \bigg\}          \bigg|  ,     \end{align*}

  \begin{align*}    \bigg[  \bigg|        \frac{\mathrm{d}}{\mathrm{d} t} \bigg\{   \frac{\mathrm{d}}{\mathrm{d} \rho }      \mathrm{Cov}_{t} {\tiny \big[   \sigma_{\rho,x_1 } {\tiny \big( t  \big)}  , \sigma_{\rho,x_2 } {\tiny \big( t  \big)}      \big]}            \bigg\}          \bigg|  \bigg] \bigg/ \bigg[           C^{\prime\prime\prime}_2 \bigg(       \underset{i \in V ( \textbf{Z}^2)}{\underset{1 \leq i \leq R}{\sum}}   i \cdot   \frac{\mathrm{d}}{\mathrm{d} t} \bigg\{    \mathrm{Inf} {\tiny \big[ i , \mathcal{A}  \big| \mu^{\prime} \big]}    \bigg\}    +     \underset{i \in V ( \textbf{Z}^2)}{\underset{R \leq R^{\prime} <  \underline{\chi}}{\sum}}   R^{\prime}  \end{align*}

  \begin{align*}  \times \bigg\{      \frac{ \frac{\mathrm{d}}{\mathrm{d} t}  \mathrm{Inf} {\tiny \big[ R^{\prime}  , \mathcal{A} \big| \mu^{\prime} \big]}  }{ \frac{\mathrm{d}}{\mathrm{d} t}  \mathrm{Inf} {\tiny \big[ i  , \mathcal{A}  \big| \mu^{\prime} \big]}  }      \bigg\}    +          \underset{i \in V ( \textbf{Z}^2)}{\underset{\underline{\chi}  \leq R^{\prime} \leq \textbf{L}}{\sum}} R^{\prime} \cdot             \bigg\{      \frac{ \frac{\mathrm{d}}{\mathrm{d} t}  \mathrm{Inf} {\tiny \big[ R^{\prime}  , \mathcal{A}  \big| \mu^{\prime} \big]}  }{ \frac{\mathrm{d}}{\mathrm{d} t}  \mathrm{Inf} {\tiny \big[ i  , \mathcal{A}  \big| \mu^{\prime} \big]}  }      \bigg\}             \bigg)  \bigg]   ,   
\end{align*}

 }  

\noindent holds up to the scale of the correlation length, respectively, can be inferred. Under the observation that, $\big\{   P^{\prime\prime\prime}_{t^{\prime},1} ,    P^{\prime\prime\prime}_{t^{\prime},2} \text{ } \textit{hold} \big\} \Longleftrightarrow   \big\{  \mathcal{P}^{\prime\prime\prime}_{t^{\prime},1} ,    \mathcal{P}^{\prime\prime\prime}_{t^{\prime},2} \text{ } \textit{hold} \big\}$, where,

{\small \[
     \left\{\!\begin{array}{ll@{}>{{}}l}
\bigg[ \mathcal{C}_1 \bigg(  \int_0^{t} \int_{\rho_c}^{\rho} \bigg[          \underset{i \in V ( \textbf{Z}^2)}{\underset{1 \leq i \leq R}{\sum}}   i \cdot   \frac{\mathrm{d}}{\mathrm{d} t} \bigg\{    \mathrm{Inf} {\tiny \big[ i , \mathcal{A}  \big| \mu^{\prime} \big]}    \bigg\}   +               \underset{i \in V ( \textbf{Z}^2)}{\underset{R \leq R^{\prime} <  \underline{\chi}}{\sum}}   R^{\prime} \cdot \bigg\{      \frac{ \frac{\mathrm{d}}{\mathrm{d} t}  \mathrm{Inf} {\tiny \big[ R^{\prime}  , \mathcal{A}  \big| \mu^{\prime} \big]}  }{ \frac{\mathrm{d}}{\mathrm{d} t}  \mathrm{Inf} {\tiny \big[ i  , \mathcal{A}  \big| \mu^{\prime} \big]}  }      \bigg\}                +    \underset{i \in V ( \textbf{Z}^2)}{\underset{\underline{\chi}  \leq R^{\prime} \leq \textbf{L} }{\sum}} R^{\prime}                
 \\ \\  \times \bigg\{      \frac{ \frac{\mathrm{d}}{\mathrm{d} t}  \mathrm{Inf} {\tiny \big[ R^{\prime}  , \mathcal{A}  \big| \mu^{\prime} \big]}  }{ \frac{\mathrm{d}}{\mathrm{d} t}  \mathrm{Inf} {\tiny \big[ i  , \mathcal{A}  \big| \mu^{\prime} \big]}  }      \bigg\}  +   \underset{i \in V ( \textbf{Z}^2 )}{\underset{\textbf{L} < R^{\prime} \leq R^{\prime\prime}}{\sum}}          R^{\prime} \cdot     \frac{\mathrm{d}}{\mathrm{d} t} \bigg\{       {\mathrm{Inf} {\tiny \big[ R^{\prime}  , \mathcal{A}  \big| \mu^{\prime} \big]}  } \bigg\}  \cdot \frac{\mathrm{d}}{\mathrm{d} t}  \bigg\{ {\mathrm{Inf} {\tiny \big[ i  , \mathcal{A}  \big| \mu^{\prime} \big]}  }                  \bigg\}                                   \bigg]                \bigg) + \bigg| \mathrm{log} \big[ \Delta_{\rho_c ( t )}  {\tiny \big( R \big)}  \big] \bigg|  \bigg] \bigg) \bigg] \\ \\  \bigg/    \bigg|   \mathrm{log} \big[    {\Delta_{\rho ( t )} {\tiny \big( R \big)}}     \big]          \bigg| \\ \\ \equiv    \mathcal{P}^{\prime\prime\prime}_{t^{\prime},1} ,     \\ \\    \bigg|   \mathrm{log} \big[    {\Delta_{\rho ( t )} {\tiny \big( R \big)}}     \big]          \bigg|    \bigg/ \bigg[  \bigg| \mathrm{log} \big[ \Delta_{\rho_c ( t )}  {\tiny \big( R \big)} \big] \bigg|  +  \mathcal{C}_2 \bigg(  \int_0^{t} \int_{\rho_c}^{\rho}         \bigg[         \mathcal{C}_2 \bigg(  \int_0^{t} \int_{\rho_c}^{\rho}         \bigg[         \underset{i \in V ( \textbf{Z}^2)}{\underset{1 \leq i \leq R}{\sum}}   i \cdot   \frac{\mathrm{d}}{\mathrm{d} t} \bigg\{    \mathrm{Inf} {\tiny \big[ i  , \mathcal{A}  \big| \mu^{\prime} \big]}    \bigg\} 
\\ \\ 
  \underset{i \in V ( \textbf{Z}^2)}{\underset{R \leq R^{\prime} <  \underline{\chi}}{\sum}}   R^{\prime} \cdot    \bigg\{      \frac{ \frac{\mathrm{d}}{\mathrm{d} t}  \mathrm{Inf} {\tiny \big[ R^{\prime}  , \mathcal{A}  \big| \mu^{\prime} \big]}  }{ \frac{\mathrm{d}}{\mathrm{d} t}  \mathrm{Inf} {\tiny \big[ i  , \mathcal{A}  \big| \mu^{\prime} \big]}  }      \bigg\}                +    \underset{i \in V ( \textbf{Z}^2)}{\underset{\underline{\chi}  \leq R^{\prime} \leq \textbf{L} }{\sum}} R^{\prime} \cdot               \bigg\{      \frac{\frac{\mathrm{d}}{\mathrm{d} t}  \mathrm{Inf} {\tiny \big[ R^{\prime}  ,\mathcal{A}   \big| \mu^{\prime} \big]}  }{ \frac{\mathrm{d}}{\mathrm{d} t}  \mathrm{Inf} {\tiny \big[ i  , \mathcal{A}  \big| \mu^{\prime} \big]}  }      \bigg\}            +   \underset{i \in V ( \textbf{Z}^2 )}{\underset{\textbf{L} < R^{\prime} \leq R^{\prime\prime}}{\sum}}          R^{\prime} \cdot     \frac{\mathrm{d}}{\mathrm{d} t} \bigg\{       {\mathrm{Inf} {\tiny \big[ R^{\prime}  , \mathcal{A}  \big| \mu^{\prime} \big]}  } \bigg\} \\ \\    
  \times  \frac{\mathrm{d}}{\mathrm{d} t}  \bigg\{ {\mathrm{Inf} {\tiny \big[ i  , \mathcal{A}  \big| \mu^{\prime} \big]}  }                  \bigg\}                                     \bigg]            \bigg)    \bigg]      \\ \\  \equiv   \mathcal{P}^{\prime\prime\prime}_{t^{\prime},2} ,   \end{array}\right.  
\]
 
 }

 


\noindent are equivalent conditions for proving that the desired statement hold by direct computation above $\textbf{L}$,

 {\small

   \begin{align*}
   \mathcal{P}^{\prime\prime\prime}_{t^{\prime},1}   ,
\end{align*}

 \begin{align*}
    \\    \overset{(\textit{Linearity} )}{\asymp }         \mathcal{C}_1 \bigg(  \int_0^{t} \int_{\rho_c}^{\rho}          \underset{i \in V ( \textbf{Z}^2)}{\underset{1 \leq i \leq R}{\sum}}   i \cdot   \frac{\mathrm{d}}{\mathrm{d} t} \bigg\{    \mathrm{Inf} {\tiny \big[ i , \mathcal{A}  \big| \mu^{\prime} \big]}    \bigg\}  \bigg) \bigg/     \bigg|   \mathrm{log} \bigg[    \frac{\Delta_{\rho ( t )} {\tiny \big( R \big)}}{\Delta_{\rho_c ( t )}  {\tiny \big( R \big)} }     \bigg]          \bigg|  +    \mathcal{C}_1  \times    \underset{i \in V ( \textbf{Z}^2)}{\underset{R \leq R^{\prime} <  \underline{\chi}}{\sum}}   R^{\prime} \end{align*}

    \begin{align*} \times \bigg\{      \frac{ \frac{\mathrm{d}}{\mathrm{d} t}  \mathrm{Inf} {\tiny \big[ R^{\prime}  , \mathcal{A}  \big| \mu^{\prime} \big]}  }{ \frac{\mathrm{d}}{\mathrm{d} t}  \mathrm{Inf} {\tiny \big[ i  , \mathcal{A}  \big| \mu^{\prime} \big]}  }      \bigg\}  \bigg/     \bigg|   \mathrm{log} \bigg[    \frac{\Delta_{\rho ( t )} {\tiny \big( R \big)}}{\Delta_{\rho_c ( t )}  {\tiny \big( R \big)} }     \bigg]          \bigg|           
 \end{align*}

 \begin{align*}
+     \mathcal{C}_1  \times     \underset{i \in V ( \textbf{Z}^2 )}{\underset{\textbf{L} < R^{\prime} \leq R^{\prime\prime}}{\sum}}          R^{\prime} \cdot     \frac{\mathrm{d}}{\mathrm{d} t} \bigg\{       {\mathrm{Inf} {\tiny \big[ R^{\prime}  , \mathcal{A}  \big| \mu^{\prime} \big]}  } \bigg\}  \cdot \frac{\mathrm{d}}{\mathrm{d} t}  \bigg\{ {\mathrm{Inf} {\tiny \big[ i  , \mathcal{A}  \big| \mu^{\prime} \big]}  }                  \bigg\}             \bigg/    \bigg|   \mathrm{log} \bigg[    \frac{\Delta_{\rho ( t )} {\tiny \big( R \big)}}{\Delta_{\rho_c ( t )}  {\tiny \big( R \big)} }     \bigg]          \bigg|                                        
\end{align*}

\begin{align*}
   \\  \asymp         \mathcal{C}_1 \bigg(  \int_0^{t} \int_{\rho_c}^{\rho}           \underset{i \in V ( \textbf{Z}^2)}{\underset{1 \leq i \leq R}{\sum}}   i \cdot   \frac{\mathrm{d}}{\mathrm{d} t} \bigg\{    \mathrm{Inf} {\tiny \big[ i , \mathcal{A}  \big| \mu^{\prime} \big]}    \bigg\}  \bigg) \bigg/     \big| \mathrm{log}  \big[ {\Delta_{\rho ( t )} {\tiny \big( R \big)}}    \big]           \big|  +    \mathcal{C}_1  \times    \underset{i \in V ( \textbf{Z}^2)}{\underset{R \leq R^{\prime} <  \underline{\chi}}{\sum}}   R^{\prime}                     \end{align*}

  \begin{align*} \times \bigg\{      \frac{ \frac{\mathrm{d}}{\mathrm{d} t}  \mathrm{Inf} {\tiny \big[ R^{\prime}  , \mathcal{A}  \big| \mu^{\prime} \big]}  }{ \frac{\mathrm{d}}{\mathrm{d} t}  \mathrm{Inf} {\tiny \big[ i  , \mathcal{A}  \big| \mu^{\prime} \big]}  }      \bigg\}  \bigg/     \big|  \mathrm{log}  \big[ {\Delta_{\rho ( t )} {\tiny \big( R \big)}}    \big]            \big|           
 \end{align*}

 \begin{align*}
+     \mathcal{C}_1  \times     \underset{i \in V ( \textbf{Z}^2 )}{\underset{\textbf{L} < R^{\prime} \leq R^{\prime\prime}}{\sum}}          R^{\prime} \cdot     \frac{\mathrm{d}}{\mathrm{d} t} \bigg\{       {\mathrm{Inf} {\tiny \big[ R^{\prime}  , \mathcal{A}  \big| \mu^{\prime} \big]}  } \bigg\}  \cdot \frac{\mathrm{d}}{\mathrm{d} t}  \bigg\{ {\mathrm{Inf} {\tiny \big[ i  , \mathcal{A}  \big| \mu^{\prime} \big]}  }                  \bigg\}             \bigg/    \big|   \mathrm{log} \big[ {\Delta_{\rho ( t )} {\tiny \big( R \big)}}    \big]          \big|                                        
\end{align*}

\begin{align*}
\\ \asymp \int_0^{t} \int_{\rho_c}^{\rho}           \underset{i \in V ( \textbf{Z}^2)}{\underset{1 \leq i \leq R}{\sum}}   i \cdot   \frac{\mathrm{d}}{\mathrm{d} t} \bigg\{    \mathrm{Inf} {\tiny \big[ i , \mathcal{A}  \big| \mu^{\prime} \big]}    \bigg\}   \bigg/     \big| \mathrm{log}  \big[ {\Delta_{\rho ( t )} {\tiny \big( R \big)}}    \big]           \big|  +     \int_0^{t} \int_{\rho_c}^{\rho}           \underset{i \in V ( \textbf{Z}^2)}{\underset{1 \leq i \leq R}{\sum}}   i \cdot   \frac{\mathrm{d}}{\mathrm{d} t} \bigg\{    \mathrm{Inf} {\tiny \big[ i , \mathcal{A}  \big| \mu^{\prime} \big]}    \bigg\}  \end{align*}

   \begin{align*}     \bigg/     \big|  \mathrm{log}  \big[ {\Delta_{\rho ( t )} {\tiny \big( R \big)}}    \big]            \big|           
 \end{align*}

 \begin{align*}
+        \underset{i \in V ( \textbf{Z}^2 )}{\underset{\textbf{L} < R^{\prime} \leq R^{\prime\prime}}{\sum}}          R^{\prime} \cdot     \frac{\mathrm{d}}{\mathrm{d} t} \bigg\{       {\mathrm{Inf} {\tiny \big[ R^{\prime}  , \mathcal{A}  \big| \mu^{\prime} \big]}  } \bigg\}  \cdot \frac{\mathrm{d}}{\mathrm{d} t}  \bigg\{ {\mathrm{Inf} {\tiny \big[ i  , \mathcal{A}  \big| \mu^{\prime} \big]}  }                  \bigg\}                \end{align*}

   \begin{align*}        \bigg/    \big|   \mathrm{log} \big[ {\Delta_{\rho ( t )} {\tiny \big( R \big)}}    \big]          \big|                                        
\end{align*}

\begin{align*}
\\ \asymp  \int_0^{t} \int_{\rho_c}^{\rho}   \bigg[ \bigg(         \underset{i \in V ( \textbf{Z}^2)}{\underset{1 \leq i \leq R}{\sum}}   \bigg\{ i \cdot   \frac{\mathrm{d}}{\mathrm{d} t} \bigg\{    \mathrm{Inf} {\tiny \big[ i , \mathcal{A}  \big| \mu^{\prime} \big]}    \bigg\}   \bigg/     \big| \mathrm{log}  \big[ {\Delta_{\rho } {\tiny \big( R \big)}}    \big]           \big| \bigg)   +   \bigg(          i \cdot   \frac{\mathrm{d}}{\mathrm{d} t} \bigg\{    \mathrm{Inf} {\tiny \big[ i , \mathcal{A}  \big| \mu^{\prime} \big]}    \bigg\}  \end{align*}

   \begin{align*} \bigg/     \big|  \mathrm{log}  \big[ {\Delta_{\rho ( t )} {\tiny \big( R \big)}}    \big]            \big| \bigg)  \bigg\}         \bigg]           
 \end{align*}

 \begin{align*}
+        \underset{i \in V ( \textbf{Z}^2 )}{\underset{\textbf{L} < R^{\prime} \leq R^{\prime\prime}}{\sum}}          R^{\prime} \cdot     \frac{\mathrm{d}}{\mathrm{d} t} \bigg\{       {\mathrm{Inf} {\tiny \big[ R^{\prime}  , \mathcal{A}  \big| \mu^{\prime} \big]}  } \bigg\}  \cdot \frac{\mathrm{d}}{\mathrm{d} t}  \bigg\{ {\mathrm{Inf} {\tiny \big[ i  , \mathcal{A}  \big| \mu^{\prime} \big]}  }                  \bigg\}                      \bigg/    \big|   \mathrm{log} \big[ {\Delta_{\rho ( t )} {\tiny \big( R \big)}}    \big]          \big|                    \end{align*}

\begin{align*}
\\ \asymp  \int_0^{t} \int_{\rho_c}^{\rho}   \bigg[ \bigg(         \underset{i \in V ( \textbf{Z}^2)}{\underset{1 \leq i \leq R}{\sum}}   \bigg\{ i \cdot   \frac{\mathrm{d}}{\mathrm{d} t} \bigg\{    \mathrm{Inf} {\tiny \big[ i , \mathcal{A}  \big| \mu^{\prime} \big]}    \bigg\}   \bigg/     \big| \mathrm{log}  \big[ {\Delta_{\rho } {\tiny \big( R \big)}}    \big]           \big| \bigg) \end{align*}

\begin{align*}   +   \bigg(          i \cdot   \frac{\mathrm{d}}{\mathrm{d} t} \bigg\{    \mathrm{Inf} {\tiny \big[ i , \mathcal{A}  \big| \mu^{\prime} \big]}    \bigg\}     \bigg/     \big|  \mathrm{log}  \big[ {\Delta_{\rho ( t )} {\tiny \big( R \big)}}    \big]            \big| \bigg)  \bigg\}         \bigg]           
 \end{align*}

 \begin{align*}
+     \int_0^{t} \int_{\rho_c}^{\rho}  \bigg[    \underset{i \in V ( \textbf{Z}^2 )}{\underset{\textbf{L} < R^{\prime} \leq R^{\prime\prime}}{\sum}}          R^{\prime} \cdot     \frac{\mathrm{d}}{\mathrm{d} t} \bigg\{       {\mathrm{Inf} {\tiny \big[ R^{\prime}  , \mathcal{A}  \big| \mu^{\prime} \big]}  } \bigg\}  \cdot \frac{\mathrm{d}}{\mathrm{d} t}  \bigg\{ {\mathrm{Inf} {\tiny \big[ i  , \mathcal{A}  \big| \mu^{\prime} \big]}  }                  \bigg\}                      \bigg/    \big|   \mathrm{log} \big[ {\Delta_{\rho } {\tiny \big( R \big)}}    \big]          \big|        \bigg]             \end{align*}

\begin{align*}
\\ \asymp         C \big( t , \rho , \rho_c , R^{\prime} \big)   +    C \big( t , \rho , \rho_c , R^{\prime} \big)                    \asymp    C \big( t , \rho , \rho_c , R^{\prime} \big)   
\end{align*}

}

\noindent Relatedly,

{\small     \begin{align*}
   \mathcal{P}^{\prime\prime\prime}_{t^{\prime},2}   ,
\end{align*}

 \begin{align*}
         \\  \overset{(\textit{Linearity} )}{\asymp }       \bigg|   \mathrm{log} \bigg[    \frac{\Delta_{\rho ( t )} {\tiny \big( R \big)}}{\Delta_{\rho_c ( t )}  {\tiny \big( R \big)} }     \bigg]          \bigg|    \bigg/          \mathcal{C}_2 \bigg(  \int_0^{t} \int_{\rho_c}^{\rho}                \underset{i \in V ( \textbf{Z}^2)}{\underset{1 \leq i \leq R}{\sum}}   i \cdot   \frac{\mathrm{d}}{\mathrm{d} t} \bigg\{    \mathrm{Inf} {\tiny \big[ i  , \mathcal{A}  \big| \mu^{\prime} \big]}    \bigg\}   \bigg)     +      \bigg|   \mathrm{log} \bigg[    \frac{\Delta_{\rho ( t )} {\tiny \big( R \big)}}{\Delta_{\rho_c ( t )}  {\tiny \big( R \big)} }     \bigg]          \bigg|      \bigg/  \mathcal{C}_2  \end{align*}

  \begin{align*} \times    \int_0^{t} \int_{\rho_c}^{\rho}             \underset{i \in V ( \textbf{Z}^2)}{\underset{R \leq R^{\prime} <  \underline{\chi}}{\sum}}   R^{\prime} \cdot    \bigg\{      \frac{ \frac{\mathrm{d}}{\mathrm{d} t}  \mathrm{Inf} {\tiny \big[ R^{\prime}  , \mathcal{A}  \big| \mu^{\prime} \big]}  }{ \frac{\mathrm{d}}{\mathrm{d} t}  \mathrm{Inf} {\tiny \big[ i  , \mathcal{A}  \big| \mu^{\prime} \big]}  }      \bigg\}              +      \bigg|   \mathrm{log} \bigg[    \frac{\Delta_{\rho ( t )} {\tiny \big( R \big)}}{\Delta_{\rho_c ( t )}  {\tiny \big( R \big)} }     \bigg]          \bigg|      \bigg/  \mathcal{C}_2 \end{align*}

  \begin{align*}  \times   \int_0^{t} \int_{\rho_c}^{\rho}                \underset{i \in V ( \textbf{Z}^2)}{\underset{\underline{\chi}  \leq R^{\prime} \leq \textbf{L} }{\sum}} R^{\prime} \cdot               \bigg\{      \frac{\frac{\mathrm{d}}{\mathrm{d} t}  \mathrm{Inf} {\tiny \big[ R^{\prime}  , \mathcal{A}  \big| \mu^{\prime} \big]}  }{ \frac{\mathrm{d}}{\mathrm{d} t}  \mathrm{Inf} {\tiny \big[ i  , \mathcal{A}  \big| \mu^{\prime} \big]}  }      \bigg\}                      
 \end{align*}

   \begin{align*} +      \bigg|   \mathrm{log} \bigg[    \frac{\Delta_{\rho ( t )} {\tiny \big( R \big)}}{\Delta_{\rho_c ( t )}  {\tiny \big( R \big)} }     \bigg]          \bigg|      \bigg/  \mathcal{C}_2  \times   \int_0^{t} \int_{\rho_c}^{\rho}  
  \underset{i \in V ( \textbf{Z}^2 )}{\underset{\textbf{L} < R^{\prime} \leq R^{\prime\prime}}{\sum}}          R^{\prime} \cdot     \frac{\mathrm{d}}{\mathrm{d} t} \bigg\{       {\mathrm{Inf} {\tiny \big[ R^{\prime}  , \mathcal{A}  \big| \mu^{\prime} \big]}  } \bigg\} \cdot \frac{\mathrm{d}}{\mathrm{d} t}  \bigg\{ {\mathrm{Inf} {\tiny \big[ i  , \mathcal{A}  \big| \mu^{\prime} \big]}  }                  \bigg\}              
 \end{align*}

\begin{align*}
  \\   \asymp    \big| \mathrm{log} \big[  \Delta_{\rho ( t )} {\tiny \big( R \big)} \big] \big|    \bigg/    \int_0^{t} \int_{\rho_c}^{\rho}                \underset{i \in V ( \textbf{Z}^2)}{\underset{1 \leq i \leq R}{\sum}}   i \cdot   \frac{\mathrm{d}}{\mathrm{d} t} \bigg\{    \mathrm{Inf} {\tiny \big[ i  , \mathcal{A}  \big| \mu^{\prime} \big]}    \bigg\}   
    +      \big| \mathrm{log} \big[  \Delta_{\rho ( t )} {\tiny \big( R \big)} \big] \big|    \end{align*}

     \begin{align*} \bigg/     \int_0^{t} \int_{\rho_c}^{\rho}             \underset{i \in V ( \textbf{Z}^2)}{\underset{R \leq R^{\prime} <  \underline{\chi}}{\sum}}   R^{\prime} \cdot    \bigg\{      \frac{ \frac{\mathrm{d}}{\mathrm{d} t}  \mathrm{Inf} {\tiny \big[ R^{\prime}  , \mathcal{A}  \big| \mu^{\prime} \big]}  }{ \frac{\mathrm{d}}{\mathrm{d} t}  \mathrm{Inf} {\tiny \big[ i  , \mathcal{A}   \big| \mu^{\prime} \big]}  }      \bigg\}                     
\end{align*}   

\begin{align*}
    +      \big| \mathrm{log} \big[  \Delta_{\rho ( t )} {\tiny \big( R \big)} \big] \big|          \bigg/      \int_0^{t} \int_{\rho_c}^{\rho}                \underset{i \in V ( \textbf{Z}^2)}{\underset{\underline{\chi}  \leq R^{\prime} \leq \textbf{L} }{\sum}} R^{\prime} \cdot               \bigg\{      \frac{\frac{\mathrm{d}}{\mathrm{d} t}  \mathrm{Inf} {\tiny \big[ R^{\prime}  , \mathcal{A}  \big| \mu^{\prime} \big]}  }{ \frac{\mathrm{d}}{\mathrm{d} t}  \mathrm{Inf} {\tiny \big[ i  , \mathcal{A}  \big| \mu^{\prime} \big]}  }      \bigg\}     
    +     \big| \mathrm{log} \big[  \Delta_{\rho ( t )} {\tiny \big( R \big)} \big] \big|           \end{align*}

     \begin{align*}  \bigg/     \int_0^{t} \int_{\rho_c}^{\rho}  
  \underset{i \in V ( \textbf{Z}^2 )}{\underset{\textbf{L} < R^{\prime} \leq R^{\prime\prime}}{\sum}}          R^{\prime} \frac{\mathrm{d}}{\mathrm{d} t} \bigg\{       {\mathrm{Inf} {\tiny \big[ R^{\prime}  , \mathcal{A}  \big| \mu^{\prime} \big]}  } \bigg\}   \frac{\mathrm{d}}{\mathrm{d} t}  \bigg\{ {\mathrm{Inf} {\tiny \big[ i  , \mathcal{A}  \big| \mu^{\prime} \big]}  }                  \bigg\}                  
\end{align*}

\begin{align*}
\\ \asymp      \int_0^{t} \int_{\rho_c}^{\rho}  \bigg\{                \big| \mathrm{log} \big[  \Delta_{\rho } {\tiny \big( R \big)} \big] \big|    \bigg/  \bigg[             \underset{i \in V ( \textbf{Z}^2)}{\underset{1 \leq i \leq R}{\sum}}   i \cdot   \frac{\mathrm{d}}{\mathrm{d} t} \bigg\{    \mathrm{Inf} {\tiny \big[ i  , \mathcal{A}  \big| \mu^{\prime} \big]}    \bigg\}   
    +                   \underset{i \in V ( \textbf{Z}^2)}{\underset{R \leq R^{\prime} <  \underline{\chi}}{\sum}}   R^{\prime} \cdot    \bigg\{      \frac{ \frac{\mathrm{d}}{\mathrm{d} t}  \mathrm{Inf} {\tiny \big[ R^{\prime}  , \mathcal{A}  \big| \mu^{\prime} \big]}  }{ \frac{\mathrm{d}}{\mathrm{d} t}  \mathrm{Inf} {\tiny \big[ i  , \mathcal{A}  \big| \mu^{\prime} \big]}  }      \bigg\}                     
\end{align*}   

\begin{align*}
    +                      \underset{i \in V ( \textbf{Z}^2)}{\underset{\underline{\chi}  \leq R^{\prime} \leq \textbf{L} }{\sum}} R^{\prime} \cdot               \bigg\{      \frac{\frac{\mathrm{d}}{\mathrm{d} t}  \mathrm{Inf} {\tiny \big[ R^{\prime}  , \mathcal{A}  \big| \mu^{\prime} \big]}  }{ \frac{\mathrm{d}}{\mathrm{d} t}  \mathrm{Inf} {\tiny \big[ i  , \mathcal{A}  \big| \mu^{\prime} \big]}  }      \bigg\}     
    +     
  \underset{i \in V ( \textbf{Z}^2 )}{\underset{\textbf{L} < R^{\prime} \leq R^{\prime\prime}}{\sum}}          R^{\prime} \frac{\mathrm{d}}{\mathrm{d} t} \bigg\{       {\mathrm{Inf} {\tiny \big[ R^{\prime}  , \mathcal{A}  \big| \mu^{\prime} \big]}  } \bigg\} \frac{\mathrm{d}}{\mathrm{d} t}  \bigg\{ {\mathrm{Inf} {\tiny \big[ i  , \mathcal{A}  \big| \mu^{\prime} \big]}  }                                 \bigg\}    \bigg]    \end{align*}

\begin{align*}
\asymp \int_0^{t} \int_{\rho_c}^{\rho}  \bigg\{                \big| \mathrm{log} \big[  \Delta_{\rho } {\tiny \big( R \big)} \big] \big|    \bigg/  \bigg[          C \big( t , \rho , \rho_c , R^{\prime} \big)  +    C \big( t , \rho , \rho_c , R^{\prime} \big)  +    C \big( t , \rho , \rho_c , R^{\prime} \big)         \bigg]    \bigg\} 
\end{align*}

\begin{align*}
\asymp \int_0^{t} \int_{\rho_c}^{\rho}  \bigg\{                \big| \mathrm{log} \big[  \Delta_{\rho } {\tiny \big( R \big)} \big] \big|    \bigg/        C \big( t , \rho , \rho_c , R^{\prime} \big)        \bigg\} 
\end{align*}

\begin{align*}
\\ \asymp       C \big( t , \rho , \rho_c , R^{\prime} \big)  , 
\end{align*}

}

\noindent from which we conclude the argument. \boxed{}

\subsection{Corollary \textit{3.3.2.6} (an application of the arguments presented \textbf{Theorem} \textit{3.3.1.6} to Glauber dynamics of the Ising model)}

\noindent \textit{Proof of Corollary 3.3.2.6}. Adapting the argument provided above, as appearing in \textbf{Theorem} \textit{3.3.1.6} to Glauber dynamics of the Ising model given the observations provided for the dynamical elliptic percolation model under the bootstrap, yields the desired result from which we conclude the argument. \boxed{}

\subsection{Proposition \textit{3.3.2.1} (an application of the arguments presented \textbf{Corollary} \textit{3.3.1.1} to Glauber dynamics of the Ising model)}

\noindent \textit{Proof of Proposition 3.3.2.1}. Adapting the argument provided above, as appearing in \textbf{Corollary} \textit{3.3.1.1} to Glauber dynamics of the Ising model given the observations provided for the dynamical elliptic percolation model under the bootstrap, yields the desired result from which we conclude the argument. \boxed{}

\subsection{Proposition \textit{3.3.2.2} (an application of the arguments presented \textbf{Proposition} \textit{3.3.1.2} to Glauber dynamics of the Ising model)}

\noindent \textit{Proof of Proposition 3.3.2.2}. Adapting the argument provided above, as appearing in \textbf{Proposition} \textit{3.3.1.2} to Glauber dynamics of the Ising model given the observations provided for the dynamical elliptic percolation model under the bootstrap, yields the desired result from which we conclude the argument. \boxed{}

\subsection{Proposition \textit{3.3.1.4} (the mixing property of the dynamical elliptic percolation model under the bootstrap, conditionally upon a $\mu^{\prime}$)}

\noindent \textit{Proof of Proposition 3.3.1.4}. Fix $C_{\mathrm{EP}}, C^{\prime}_{\mathrm{EP}}>0$. Observe,

\begin{align*}
  \frac{\big|  \textbf{P}^{\xi_1}_t {\tiny \big[  A \big| \mu^{\prime} \big]} -  \textbf{P}^{\xi_2}_t {\tiny \big[  A \big| \mu^{\prime}  \big]}     \big|}{\textbf{P}^{\xi_1}_t {\tiny \big[  A  \big| \mu^{\prime} \big]}  } =   \frac{\big|  \textbf{P}^{\xi_1}_t {\tiny \big[  A \big| \mu^{\prime} \big]} -  \textbf{P}^{\xi_2}_t {\tiny \big[  A \big| \mu^{\prime}  \big]}     \big|}{\big| \textbf{P}^{\xi_1}_t {\tiny \big[  A  \big| \mu^{\prime} \big]}  \big| }   = \bigg| \frac{ \textbf{P}^{\xi_1}_t {\tiny \big[  A \big| \mu^{\prime} \big]} -  \textbf{P}^{\xi_2}_t {\tiny \big[  A \big| \mu^{\prime}  \big]}    }{ \textbf{P}^{\xi_1}_t {\tiny \big[  A  \big| \mu^{\prime} \big]} } \bigg| 
\end{align*}

\begin{align*}
    =    \bigg| \frac{ \textbf{P}^{\xi_1}_t {\tiny \big[  A \big| \mu^{\prime} \big]}   }{ \textbf{P}^{\xi_1}_t {\tiny \big[  A  \big| \mu^{\prime} \big]} } - \frac{  \textbf{P}^{\xi_2}_t {\tiny \big[  A \big| \mu^{\prime}  \big]}    }{ \textbf{P}^{\xi_1}_t {\tiny \big[  A  \big| \mu^{\prime} \big]} }   \bigg|       
\end{align*}

\begin{align*}
    \leq  \bigg| \frac{ \textbf{P}^{\xi_1}_t {\tiny \big[  A \big| \mu^{\prime} \big]}   }{ \textbf{P}^{\xi_1}_t {\tiny \big[  A  \big| \mu^{\prime} \big]} } \bigg| - \bigg| \frac{  \textbf{P}^{\xi_2}_t {\tiny \big[  A \big| \mu^{\prime}  \big]}    }{ \textbf{P}^{\xi_1}_t {\tiny \big[  A  \big| \mu^{\prime} \big]} }   \bigg|       
\end{align*}  

\begin{align*}
 \leq  C_{\mathrm{EP}} \cdot      \# \big\{  t :  \textit{at the time $t$, $\lambda$ flips a spin with a '$-1$' label to a '$+1$' label in $A$}           \big\}   \cdot \# \big\{ t :   \\                 \textit{at the  time $t$, a newly formed '$+1$' spin connects two connected components} \\ \textit{that were previously disjoint in $A$}    \big\} ,
\end{align*}

}

\noindent corresponds to the first desired inequality for $\textbf{P}_t {\tiny \big[ \cdot \big]}$. Along similar lines,

{\small 
\begin{align*}
    \frac{\big| \textbf{P}^{\xi_1}_t {\tiny \big[  A \cap B \big| \mu^{\prime} \big]}      -    \textbf{P}^{\xi_1}_t {\tiny \big[  A \big| \mu^{\prime}  \big]} \cdot \textbf{P}^{\xi_1}_t {\tiny \big[  B \big| \mu^{\prime}   \big]}     \big|  }{\textbf{P}^{\xi_1}_t {\tiny \big[  A \big| \mu^{\prime}  \big]} \cdot  \textbf{P}^{\xi_1}_t {\tiny \big[  B \big| \mu^{\prime}  \big]}   } =   \frac{\big| \textbf{P}^{\xi_1}_t {\tiny \big[  A \cap B \big| \mu^{\prime} \big]}      -    \textbf{P}^{\xi_1}_t {\tiny \big[  A \big| \mu^{\prime}  \big]} \cdot \textbf{P}^{\xi_1}_t {\tiny \big[  B \big| \mu^{\prime}   \big]}     \big|  }{ \big| \textbf{P}^{\xi_1}_t {\tiny \big[  A \big| \mu^{\prime}  \big]} \cdot  \textbf{P}^{\xi_1}_t {\tiny \big[  B \big| \mu^{\prime}  \big]} \big|    }  \end{align*}

  \begin{align*}  = \bigg| \frac{\textbf{P}^{\xi_1}_t {\tiny \big[  A \cap B \big| \mu^{\prime} \big]}      -    \textbf{P}^{\xi_1}_t {\tiny \big[  A \big| \mu^{\prime}  \big]} \cdot \textbf{P}^{\xi_1}_t {\tiny \big[  B \big| \mu^{\prime}   \big]}     }{  \textbf{P}^{\xi_1}_t {\tiny \big[  A \big| \mu^{\prime}  \big]} \cdot  \textbf{P}^{\xi_1}_t {\tiny \big[  B \big| \mu^{\prime}  \big]}     } \bigg|          
\end{align*}

\begin{align*}
    =   \bigg| \frac{\textbf{P}^{\xi_1}_t {\tiny \big[  A \cap B \big| \mu^{\prime} \big]}        }{  \textbf{P}^{\xi_1}_t {\tiny \big[  A \big| \mu^{\prime}  \big]} \cdot  \textbf{P}^{\xi_1}_t {\tiny \big[  B \big| \mu^{\prime}  \big]}     }  - \frac{   \textbf{P}^{\xi_1}_t {\tiny \big[  A \big| \mu^{\prime}  \big]} \cdot \textbf{P}^{\xi_1}_t {\tiny \big[  B \big| \mu^{\prime}   \big]}     }{  \textbf{P}^{\xi_1}_t {\tiny \big[  A \big| \mu^{\prime}  \big]} \cdot  \textbf{P}^{\xi_1}_t {\tiny \big[  B \big| \mu^{\prime}  \big]}     }  \bigg|                
\end{align*}

\begin{align*}
    \leq    \bigg| \frac{\textbf{P}^{\xi_1}_t {\tiny \big[  A \cap B \big| \mu^{\prime} \big]}        }{  \textbf{P}^{\xi_1}_t {\tiny \big[  A \big| \mu^{\prime}  \big]} \cdot  \textbf{P}^{\xi_1}_t {\tiny \big[  B \big| \mu^{\prime}  \big]}     }   \bigg| -   \bigg| \frac{   \textbf{P}^{\xi_1}_t {\tiny \big[  A \big| \mu^{\prime}  \big]} \cdot \textbf{P}^{\xi_1}_t {\tiny \big[  B \big| \mu^{\prime}   \big]}     }{  \textbf{P}^{\xi_1}_t {\tiny \big[  A \big| \mu^{\prime}  \big]} \cdot  \textbf{P}^{\xi_1}_t {\tiny \big[  B \big| \mu^{\prime}  \big]}     }  \bigg|                
\end{align*}

 \begin{align*}
 \leq   C^{\prime}_{\mathrm{EP}} \cdot \# \big\{  t :  \textit{at the time $t$, $\lambda$ flips a spin with a '$-1$' label to a '$+1$' label}
   \\ 
 \textit{in $A \cap B$}           \big\}   \cdot \# \big\{ t : \textit{at the time $t$, a newly formed '$+1$' spin connects} \\ \textit{two connected components that were previously disjoint in $A \cap B$} \big\}       ,
\end{align*}

 } 

 \noindent corresponds to the second desired inequality for $\textbf{P}_t {\tiny \big[ \cdot \big]}$, from which we conclude the argument. \boxed{}

\subsection{Corollary \textit{3.3.2.7} (the mixing property associated with Glauber dynamics of the Ising model)}

\noindent \textit{Proof of Corollary 3.3.2.7}. Adapt the arguments presented above for the bootstrap percolation model to the probability measure underlying Glauber dynamics of the Ising model, from which one obtains the two desired inequalities, from which we conclude the argument. \boxed{}

\subsection{Proposition \textit{3.3.1.5} (various estimates on the one, two and four-arm events which are either independent or dependent upon $\sigma$)}

\noindent \textit{Proof of Proposition 3.3.1.5}. By direct computation, related to the first up to the constants estimate on $\pi_1$,

{\small

\begin{align*}
     \pi^1_t {\tiny \big( R \big)} \equiv  \pi^{1,+}_t {\tiny \big( R \big)}   \end{align*}}

 \noindent from the following observations one has that,

{\small

\begin{align*}
 \Delta^{\xi,1}_t  {\tiny \big( R \big)}   \overset{(\textbf{Definition} \text{ } \textit{42})}{\asymp}   \Delta^{\xi^{\prime},1}_t  {\tiny \big( R \big)}   \asymp    \Delta^+_t  {\tiny \big( R \big)}   \asymp    \pi^1_t {\tiny \big( R \big)}  \asymp    \Delta^+_t  {\tiny \big( R \big)}   + \textbf{P}_t {\tiny \big[} \textit{1-arm crossing up to scale $r$} {\tiny \big] }      \end{align*}

 \begin{align*}        \asymp   \Delta^+_t  {\tiny \big( R \big)}   + \textbf{P}_t {\tiny \big[} \textit{1-arm crossing up to scale $R$} {\tiny \big] }     \asymp \mathrm{Var}_t {\tiny \big[}  \textit{1-arm crossing up to scale $R$}     {\tiny \big| \mu^{\prime} \big]}  \end{align*}

 \begin{align*}    + \textbf{P}_t {\tiny \big[} \textit{1-arm crossing up to scale $R$} {\tiny \big] }    \end{align*}

 \begin{align*}    \overset{(\mathrm{OSSS}), \text{ }  \textbf{Definition} \text{ } \textit{31}}{\asymp}   \mathrm{Inf}_t {\tiny \big[}  \textit{1-arm crossing up to scale $R$}     {\tiny \big| \mu^{\prime} \big]}  + \textbf{P}_t {\tiny \big[} \textit{1-arm crossing up to scale $R$} {\tiny \big] }                          \end{align*}

 \begin{align*}
 \Bigg\Updownarrow
 \end{align*}

\begin{align*}
          \left\{\!\begin{array}{ll@{}>{{}}l}
        \overset{(\mathrm{OSSS}), \text{ }  \textbf{Definition} \text{ } \textit{31}}{ \lesssim  }     \mathrm{Inf}_t {\tiny \big[}  \textit{1-arm crossing up to scale $R$}     {\tiny \big| \mu^{\prime} \big]}                                                                      ,  \\ \\ \big\{  \gtrsim                  \mathrm{Inf}_t {\tiny \big[}  \textit{1-arm crossing up to scale $R$}     {\tiny \big| \mu^{\prime} \big]}       \big\} \Longleftrightarrow \big\{     \mathrm{Var}_t {\tiny \big[}  \textit{1-arm crossing up to scale $R$}     {\tiny \big| \mu^{\prime} \big]} \\  \\  \gtrsim     \mathrm{Var}_t {\tiny \big[}  \textit{1-arm crossing up to scale $R$}     {\tiny \big| \mu^{\prime} \big]}                  \big\}  \Longleftrightarrow   \big\{    \mathrm{Inf}_t {\tiny \big[}  \textit{1-arm crossing up to scale $R$}     {\tiny \big| \mu^{\prime} \big]}     \\ \\ \gtrsim     \mathrm{Var}_t {\tiny \big[}  \textit{1-arm crossing up to scale $R$}     {\tiny \big| \mu^{\prime} \big]}                  \big\}                                                        ,   
\end{array}\right.   
\end{align*}

 \begin{align*}   \asymp \big( R \big/ r \big) \cdot \big\{    \mathrm{Inf}_t {\tiny \big[}  \textit{1-arm crossing up to scale $R$}     {\tiny \big| \mu^{\prime} \big]}  + \textbf{P}_t {\tiny \big[} \textit{1-arm crossing up to scale $R$} {\tiny \big] }            \big\}    \end{align*}

 \begin{align*}       \overset{(\textbf{Proposition} \text{ } \textit{3.3.2.2})}{\asymp}                      C_{\mathrm{EP}}  \cdot   \big( R \big/ r \big) \cdot \big\{    \mathrm{Inf}_t {\tiny \big[}  \textit{1-arm crossing up to scale $R$}     {\tiny \big| \mu^{\prime} \big]}  + \textbf{P}_t {\tiny \big[} \textit{1-arm crossing up to scale $R$} {\tiny \big] }            \big\}                
\end{align*}

\begin{align*}
\asymp                                       \big( R \big/ r \big)^{ C_{\mathrm{EP}}}      \cdot \big\{    \mathrm{Inf}_t {\tiny \big[}  \textit{1-arm crossing up to scale $R$}     {\tiny \big| \mu^{\prime} \big]}  + \textbf{P}_t {\tiny \big[} \textit{1-arm crossing up to scale $R$} {\tiny \big] }            \big\}      
\end{align*}

\begin{align*}
\overset{(\textbf{Proposition} \text{ } \textit{3.3.2.2})}{\asymp}                                         \big( R \big/ r \big)^{ C_{\mathrm{EP}} \cdot       \# \big\{  t :  \textit{at the time $t$, $\lambda$ flips a spin with a '$-1$' label to a '$+1$' label up to scale $R$}           \big\}   }   \end{align*}

   \begin{align*} \times  \big\{    \mathrm{Inf}_t {\tiny \big[}  \textit{1-arm crossing up to scale $R$}     {\tiny \big| \mu^{\prime} \big]}  + \textbf{P}_t {\tiny \big[} \textit{1-arm crossing up to scale $R$} {\tiny \big] }            \big\}      
\end{align*}

\begin{align*}
\asymp                                       \big( R \big/ r \big)^{ C_{\mathrm{EP}} \cdot       \# \big\{  t :  \textit{at the time $t$, $\lambda$ flips a spin with a '$-1$' label to a '$+1$' label up to scale $R$}           \big\}   }   \end{align*}

   \begin{align*} \times     \mathrm{Inf}_t {\tiny \big[}  \textit{1-arm crossing up to scale $R$}     {\tiny \big| \mu^{\prime} \big]}       . 
\end{align*}

}

\noindent Related to the first up to the constants estimate on $\pi_1$,

{\small

\begin{align*}
     \pi^1_t {\tiny \big( R \big)} \equiv  \pi^{1,+}_t {\tiny \big( R \big)}   \end{align*}}

\noindent for $\pi_2 \equiv   \pi^2_t {\tiny \big( R \big)} \equiv  \pi^{2,+}_t {\tiny \big( R \big)}$ from the following observations one has that,

{\small

\begin{align*}
 \Delta^{\xi,2}_t  {\tiny \big( R \big)}   \overset{(\textbf{Definition} \text{ } \textit{42})}{\asymp}   \Delta^{\xi^{\prime},2}_t  {\tiny \big( R \big)}   \asymp    \Delta^+_t  {\tiny \big( R \big)}   \asymp    \pi^2_t {\tiny \big( R \big)}  \asymp    \Delta^+_t  {\tiny \big( R \big)}   + \textbf{P}_t {\tiny \big[} \textit{2-arm crossing up to scale $r$} {\tiny \big] }           \end{align*}

 \begin{align*}
 \asymp  \Delta^+_t  {\tiny \big( R \big)}
 \end{align*}
 
 \begin{align*}    + \textbf{P}_t {\tiny \big[} \textit{2-arm crossing up to scale $R$} {\tiny \big] }     \asymp \mathrm{Var}_t {\tiny \big[}  \textit{2-arm crossing up to scale $R$}     {\tiny \big| \mu^{\prime} \big]}  \end{align*}

 \begin{align*}    + \textbf{P}_t {\tiny \big[} \textit{2-arm crossing up to scale $R$} {\tiny \big] }    \end{align*}

 \begin{align*}    \overset{(\mathrm{OSSS}), \text{ }  \textbf{Definition} \text{ } \textit{31}}{\asymp}   \mathrm{Inf}_t {\tiny \big[}  \textit{crossing up to scale $R$}     {\tiny \big| \mu^{\prime} \big]}  + \textbf{P}_t {\tiny \big[} \textit{crossing up to scale $R$} {\tiny \big] }                          \end{align*}

 \begin{align*}
 \Bigg\Updownarrow
 \end{align*}

\begin{align*}
          \left\{\!\begin{array}{ll@{}>{{}}l}
        \overset{(\mathrm{OSSS}), \text{ }  \textbf{Definition} \text{ } \textit{31}}{ \lesssim  }     \mathrm{Inf}_t {\tiny \big[}  \textit{2-arm crossing up to scale $R$}     {\tiny \big| \mu^{\prime} \big]}                                                                      ,  \\ \\ \big\{  \gtrsim                  \mathrm{Inf}_t {\tiny \big[}  \textit{2-arm crossing up to scale $R$}     {\tiny \big| \mu^{\prime} \big]}       \big\} \Longleftrightarrow \big\{     \mathrm{Var}_t {\tiny \big[}  \textit{2-arm crossing up to} \\ \\ \textit{scale $R$}     {\tiny \big| \mu^{\prime} \big]}   \gtrsim     \mathrm{Var}_t {\tiny \big[}  \textit{2-arm crossing up to scale $R$}     {\tiny \big| \mu^{\prime} \big]}                  \big\}  \Longleftrightarrow   \big\{    \mathrm{Inf}_t {\tiny \big[}  \textit{2-arm cros} \\ \\    \textit{sing up to scale $R$}     {\tiny \big| \mu^{\prime} \big]}     \gtrsim     \mathrm{Var}_t {\tiny \big[}  \textit{2-arm crossing up to scale $R$}     {\tiny \big| \mu^{\prime} \big]}                  \big\}                                                        ,   
\end{array}\right.   
\end{align*}

 \begin{align*}   \asymp \big( R \big/ r \big) \cdot \big\{    \mathrm{Inf}_t {\tiny \big[}  \textit{2-arm crossing up to scale $R$}     {\tiny \big| \mu^{\prime} \big]}  + \textbf{P}_t {\tiny \big[} \textit{2-arm crossing up to scale $R$} {\tiny \big] }            \big\}    \end{align*}

 \begin{align*}       \overset{(\textbf{Proposition} \text{ } \textit{3.3.2.2})}{\asymp}                      C_{\mathrm{EP}}  \cdot   \big( R \big/ r \big) \cdot \big\{    \mathrm{Inf}_t {\tiny \big[}  \textit{2-arm crossing up to scale $R$}     {\tiny \big| \mu^{\prime} \big]}  + \textbf{P}_t {\tiny \big[} \textit{2-arm cros-} \end{align*} 
 
 \begin{align*} \textit{sing up to scale $R$} {\tiny \big] }            \big\}                
\end{align*}

\begin{align*}
\asymp                                       \big( R \big/ r \big)^{ C_{\mathrm{EP}}}      \cdot \big\{    \mathrm{Inf}_t {\tiny \big[}  \textit{2-arm crossing up to scale $R$}     {\tiny \big| \mu^{\prime} \big]}  + \textbf{P}_t {\tiny \big[} \textit{2-arm crossing up to scale $R$} {\tiny \big] }            \big\}      
\end{align*}

\begin{align*}
\overset{(\textbf{Proposition} \text{ } \textit{3.3.2.2})}{\asymp}                                       \bigg(   \big( R \big/ r \big)^{ C_{\mathrm{EP}} \cdot       \# \big\{  t :  \textit{at the time $t$, $\lambda$ flips a spin with a '$-1$' label to a '$+1$' label up to scale $R$}           \big\}  \dots  }   \end{align*}

   \begin{align*}  \dots \times  \# \big\{ t : \textit{at the time $t$, a newly formed '$+1$' spin connects two connected components} \\ \textit{that were previously disjoint in $A \cap B$} \big\}   \bigg) \cdot  \big\{    \mathrm{Inf}_t {\tiny \big[}  \textit{2-arm crossing up to scale $R$}     {\tiny \big| \mu^{\prime} \big]}  \end{align*}

   \begin{align*} + \textbf{P}_t {\tiny \big[} \textit{2-arm crossing up to scale $R$} {\tiny \big] }            \big\}      
\end{align*}

\begin{align*}
\asymp                                     \bigg(   \big( R \big/ r \big)^{ C_{\mathrm{EP}} \cdot       \# \big\{  t :  \textit{at the time $t$, $\lambda$ flips a spin with a '$-1$' label to a '$+1$' label up to scale $R$}           \big\}  \dots  }   \end{align*}

   \begin{align*}  \dots \times  \# \big\{ t : \textit{at the time $t$, a newly formed '$+1$' spin connects two connected components} \\ \textit{that were previously disjoint in $A \cap B$} \big\}   \bigg) \cdot    \mathrm{Inf}_t {\tiny \big[}  \textit{2-arm crossing up to scale $R$}     {\tiny \big| \mu^{\prime} \big]} .  \end{align*}

}


\noindent Lastly, before demonstrating how the above up to constants estimates for the 1-arm and 2-arm events can be used to conclude that various estimates hold depending upon the pattern $\sigma$, for,

{\small \begin{align*}
  \pi^4_t {\tiny \big( R \big)}  \equiv  \pi^{4,+}_t {\tiny \big( R \big)}    
\end{align*}  }

\noindent with the following observations, from which one has that, 

{\small \begin{align*}
   \pi^{\mathrm{EP}}_{4,t}  {\tiny \big( r , R \big) } \equiv  \pi^{4}_t   {\tiny \big( r , R \big) } ,  \end{align*} }

 \noindent satisfies,

{\small \begin{align*}
  \Delta^{\xi,1}_t  {\tiny \big( R \big)}    \cdot  \Delta^{\xi,2}_t  {\tiny \big( R \big)}   \overset{(\textbf{Definition} \text{ } \textit{42})}{\asymp}   \Delta^{\xi^{\prime},1}_t  {\tiny \big( R \big)}    \cdot \Delta^{\xi^{\prime},2}_t  {\tiny \big( R \big)}     \asymp   \pi^{4}_t   {\tiny \big( r , R \big) }   \asymp     \pi^{1}_t   {\tiny \big( r , R \big) }  \cdot   \pi^{2}_t   {\tiny \big( r , R \big) }             \end{align*}

  \begin{align*}
   \overset{(\mathrm{OSSS}), \text{ }  \textbf{Definition} \text{ } \textit{31}}{\asymp}   \end{align*}

   \begin{align*} \bigg\{    \big( R \big/ r \big)^{ C_{\mathrm{EP}} \cdot       \# \big\{  t :  \textit{at the time $t$, $\lambda$ flips a spin with a '$-1$' label to a '$+1$' label up to scale $R$}           \big\}   }   \end{align*}

   \begin{align*} \times     \mathrm{Inf}_t {\tiny \big[}  \textit{1-arm crossing up to scale $R$}     {\tiny \big| \mu^{\prime} \big]}  \bigg\}  
\end{align*}

\begin{align*}
\times \bigg\{      \bigg(   \big( R \big/ r \big)^{ C_{\mathrm{EP}} \cdot       \# \big\{  t :  \textit{at the time $t$, $\lambda$ flips a spin with a '$-1$' label to a '$+1$' label up to scale $R$}           \big\}  \dots  }   \end{align*}

   \begin{align*}  \dots \times  \# \big\{ t : \textit{at the time $t$, a newly formed '$+1$' spin connects two connected components} \\ \textit{that were previously disjoint in $A \cap B$} \big\}   \bigg) \cdot     \mathrm{Inf}_t {\tiny \big[}  \textit{2-arm crossing up to scale $R$}     {\tiny \big| \mu^{\prime} \big]}      \bigg\} 
\end{align*}

     \begin{align*}
 \Bigg\Updownarrow
 \end{align*}

\begin{align*}
          \left\{\!\begin{array}{ll@{}>{{}}l}
         \overset{(\mathrm{OSSS}), \text{ }  \textbf{Definition} \text{ } \textit{31}}{\lesssim   }              \mathrm{Inf}_t {\tiny \big[}  \textit{1-arm crossing up to scale $R$}     {\tiny \big| \mu^{\prime} \big]}     \cdot   \mathrm{Inf}_t {\tiny \big[}  \textit{2-arm crossing up to scale $R$}     {\tiny \big| \mu^{\prime} \big]}                             ,  \\ \\                   \big\{  \gtrsim                  \mathrm{Inf}_t {\tiny \big[}  \textit{1-arm crossing up to scale $R$}     {\tiny \big| \mu^{\prime} \big]}  \cdot  \mathrm{Inf}_t {\tiny \big[}  \textit{2-arm crossing up to scale $R$}     {\tiny \big| \mu^{\prime} \big]}       \big\} \\ \\ \Longleftrightarrow \big\{     \mathrm{Var}_t {\tiny \big[}  \textit{1-arm crossing up to scale $R$}     {\tiny \big| \mu^{\prime} \big]}  \cdot  \mathrm{Var}_t {\tiny \big[}  \textit{2-arm crossing up to scale $R$}     {\tiny \big| \mu^{\prime} \big]}  \\   \\ \gtrsim     \mathrm{Var}_t {\tiny \big[}  \textit{1-arm crossing up to scale $R$}     {\tiny \big| \mu^{\prime} \big]}  \cdot  \mathrm{Var}_t {\tiny \big[}  \textit{2-arm crossing up to scale $R$}     {\tiny \big| \mu^{\prime} \big]}                  \big\}  \\ \\ \Longleftrightarrow   \big\{    \mathrm{Inf}_t {\tiny \big[}  \textit{1-arm crossing up to scale $R$}     {\tiny \big| \mu^{\prime} \big]}  \cdot    \mathrm{Inf}_t {\tiny \big[}  \textit{2-arm crossing up to scale $R$}     {\tiny \big| \mu^{\prime} \big]}  \\    \\ \gtrsim     \mathrm{Var}_t {\tiny \big[}  \textit{1-arm crossing up to scale $R$}     {\tiny \big| \mu^{\prime} \big]} \cdot  \mathrm{Var}_t {\tiny \big[}  \textit{2-arm crossing up to scale $R$}     {\tiny \big| \mu^{\prime} \big]}                   \big\}                                                       ,   
\end{array}\right. 
\end{align*}

\begin{align*}
      \\   \asymp  \bigg(    \big( R \big/ r \big)^{2 \cdot C_{\mathrm{EP}} \cdot       \# \big\{  t :  \textit{at the time $t$, $\lambda$ flips a spin with a '$-1$' label to a '$+1$' label up to scale $R$}           \big\}   }                \bigg)     \end{align*}

 \begin{align*} \times \mathrm{Inf}_t {\tiny \big[}  \textit{1-arm crossing up to scale $R$}     {\tiny \big| \mu^{\prime} \big]}     \cdot  \mathrm{Inf}_t {\tiny \big[}  \textit{2-arm crossing up to scale $R$}     {\tiny \big| \mu^{\prime} \big]}        
\end{align*}

\begin{align*}
        \asymp   \bigg(   \big( R \big/ r \big)^{ C_{\mathrm{EP}} \cdot       \# \big\{  t :  \textit{at the time $t$, $\lambda$ flips a spin with a '$-1$' label to a '$+1$' label up to scale $R$}           \big\}  \dots  }   \end{align*}

   \begin{align*}  \dots \times  \# \big\{ t : \textit{at the time $t$, a newly formed '$+1$' spin connects two connected components} \\ \textit{that were previously disjoint in $A \cap B$} \big\}   \bigg)     \cdot \mathrm{Inf}_t {\tiny \big[}  \textit{1-arm crossing up to scale $R$}     {\tiny \big| \mu^{\prime} \big]}     \end{align*}

 \begin{align*} \times    \mathrm{Inf}_t {\tiny \big[}  \textit{2-arm crossing up to scale $R$}     {\tiny \big| \mu^{\prime} \big]}     
\end{align*}

\begin{align*}
         \asymp  \bigg(   \big( R \big/ r \big)^{ 2 \cdot ( C^{\prime}_{\mathrm{EP}} - C_{\mathrm{EP}} )  \cdot       \# \big\{  t :  \textit{at the time $t$, $\lambda$ flips a spin with a '$-1$' label to a '$+1$' label up to scale $R$}           \big\}  \dots  }   \end{align*}

   \begin{align*}  \dots \times  \# \big\{ t : \textit{at the time $t$, a newly formed '$+1$' spin connects two connected components} \\ \textit{that were previously disjoint in $A \cap B$} \big\}   \bigg)       \cdot \mathrm{Inf}_t {\tiny \big[}  \textit{1-arm crossing up to scale $R$}     {\tiny \big| \mu^{\prime} \big]}     \end{align*}

 \begin{align*} \times    \mathrm{Inf}_t {\tiny \big[}  \textit{2-arm crossing up to scale $R$}     {\tiny \big| \mu^{\prime} \big]}     
\end{align*}

\begin{align*}
         \asymp  \bigg(   \big( R \big/ r \big)^{ 2 \cdot ( C^{\prime}_{\mathrm{EP}} + C_{\mathrm{EP}} )  \cdot       \# \big\{  t :  \textit{at the time $t$, $\lambda$ flips a spin with a '$-1$' label to a '$+1$' label up to scale $R$}           \big\}  \dots  }   \end{align*}

   \begin{align*}  \dots \times  \# \big\{ t : \textit{at the time $t$, a newly formed '$+1$' spin connects two connected components} \\ \textit{that were previously disjoint in $A \cap B$} \big\}   \bigg)       \cdot \mathrm{Inf}_t {\tiny \big[}  \textit{1-arm crossing up to scale $R$}     {\tiny \big| \mu^{\prime} \big]}     \end{align*}

 \begin{align*} \times    \mathrm{Inf}_t {\tiny \big[}  \textit{2-arm crossing up to scale $R$}     {\tiny \big| \mu^{\prime} \big]}     
\end{align*}

\begin{align*}
       \\  \asymp     \bigg(   \big( R \big/ r \big)^{ 2 \cdot C_{\mathrm{EP}} \cdot       \# \big\{  t :  \textit{at the time $t$, $\lambda$ flips a spin with a '$-1$' label to a '$+1$' label up to scale $R$}           \big\}  \dots  }   \end{align*}

   \begin{align*}  \dots \times  \# \big\{ t : \textit{at the time $t$, a newly formed '$+1$' spin connects two connected components} \\ \textit{that were previously disjoint in $A \cap B$} \big\}   \bigg)   \cdot \mathrm{Inf}_t {\tiny \big[}  \textit{1-arm crossing up to scale $R$}     {\tiny \big| \mu^{\prime} \big]}     \end{align*}

 \begin{align*} \times    \mathrm{Inf}_t {\tiny \big[}  \textit{2-arm crossing up to scale $R$}     {\tiny \big| \mu^{\prime} \big]}     
\end{align*}

\begin{align*}
       \\  \asymp    \bigg(   \big( R \big/ r \big)^{ 2 \cdot C^{\prime}_{\mathrm{EP}} \cdot       \# \big\{  t :  \textit{at the time $t$, $\lambda$ flips a spin with a '$-1$' label to a '$+1$' label up to scale $R$}           \big\}  \dots  }   \end{align*}

   \begin{align*}  \dots \times  \# \big\{ t : \textit{at the time $t$, a newly formed '$+1$' spin connects two connected components} \\ \textit{that were previously disjoint in $A \cap B$} \big\}   \bigg)     \cdot \mathrm{Inf}_t {\tiny \big[}  \textit{1-arm crossing up to scale $R$}     {\tiny \big| \mu^{\prime} \big]}     \end{align*}

 \begin{align*} \times    \mathrm{Inf}_t {\tiny \big[}  \textit{2-arm crossing up to scale $R$}     {\tiny \big| \mu^{\prime} \big]}     
\end{align*}

  }

  \noindent For the arm events,

{\small

\begin{align*}
    \pi^1_t {\tiny \big(\sigma,  R \big)} \equiv  \pi^{1,+}_t {\tiny \big(\sigma,  R \big)}    , \\ \\        \pi^2_t {\tiny \big(\sigma,  R \big)}   \equiv   \pi^{2,+}_t {\tiny \big(\sigma,  R \big)}      , \\ \\    \pi^4_t {\tiny \big(\sigma,  R \big)}   \equiv   \pi^{4,+}_t {\tiny \big(\sigma,  R \big)}   , 
\end{align*}

}

  \noindent dependent upon $\sigma$ the three up to constants estimates for $\pi_1$, $\pi_2$ and $\pi_4$ obtained above imply,

{\small

\begin{align*}
     \pi^1_t {\tiny \big(\sigma,  R \big)}  \overset{(\mathrm{OSSS}), \text{ }  \textbf{Definition} \text{ } \textit{31}}{\asymp}   \end{align*}

  \begin{align*}  \big( R \big/ r \big)^{ C_{\mathrm{EP}} \cdot       \# \big\{  t :  \textit{at the time $t$, $\lambda$ flips a spin with a '$-1$' label to a '$+1$' label up to scale $R$ for the pattern $\sigma$}           \big\}   }                 \end{align*}

  \begin{align*} \times \mathrm{Inf}_t {\tiny \big[}  \textit{1-arm $\sigma$ crossing up to scale $R$}     {\tiny \big| \mu^{\prime} \big]}   ,
  \end{align*}

 \begin{align*}
 \Bigg\Updownarrow
 \end{align*}

\begin{align*}
          \left\{\!\begin{array}{ll@{}>{{}}l}
        \overset{(\mathrm{OSSS}), \text{ }  \textbf{Definition} \text{ } \textit{31}}{ \lesssim  }     \mathrm{Inf}_t {\tiny \big[}  \textit{1-arm $\sigma$ crossing up to scale $R$}     {\tiny \big| \mu^{\prime} \big]}                                                                      ,  \\ \\ \big\{  \gtrsim                  \mathrm{Inf}_t {\tiny \big[}  \textit{1-arm $\sigma$ crossing up to scale $R$}     {\tiny \big| \mu^{\prime} \big]}       \big\} \Longleftrightarrow \big\{     \mathrm{Var}_t {\tiny \big[}  \textit{1-arm $\sigma$ crossing up to scale $R$}     {\tiny \big| \mu^{\prime} \big]} \\  \\  \gtrsim     \mathrm{Var}_t {\tiny \big[}  \textit{1-arm $\sigma$ crossing up to scale $R$}     {\tiny \big| \mu^{\prime} \big]}                  \big\}  \Longleftrightarrow   \big\{    \mathrm{Inf}_t {\tiny \big[}  \textit{1-arm $\sigma$ crossing up to scale $R$}     {\tiny \big| \mu^{\prime} \big]}     \\ \\ \gtrsim     \mathrm{Var}_t {\tiny \big[}  \textit{1-arm $\sigma$ crossing up to scale $R$}     {\tiny \big| \mu^{\prime} \big]}                  \big\}                                                        ,   
\end{array}\right.  . 
\end{align*}  

} 

\bigskip 

\noindent corresponding to the first desired estimate which depends upon $\sigma$,

{\small

\begin{align*}
     \pi^1_t {\tiny \big(\sigma,  R \big)}  \overset{(\mathrm{OSSS}), \text{ }  \textbf{Definition} \text{ } \textit{31}}{\asymp}   \end{align*}

  \begin{align*}  \big( R \big/ r \big)^{ C_{\mathrm{EP}} \cdot       \# \big\{  t :  \textit{at the time $t$, $\lambda$ flips a spin with a '$-1$' label to a '$+1$' label up to scale $R$ for the pattern $\sigma$}           \big\}   }                 \end{align*}

  \begin{align*} \times \mathrm{Inf}_t {\tiny \big[}  \textit{2-arm $\sigma$ crossing up to scale $R$}     {\tiny \big| \mu^{\prime} \big]}   ,
  \end{align*}

 \begin{align*}
 \Bigg\Updownarrow
 \end{align*}

\begin{align*}
          \left\{\!\begin{array}{ll@{}>{{}}l}
        \overset{(\mathrm{OSSS}), \text{ }  \textbf{Definition} \text{ } \textit{31}}{ \lesssim  }     \mathrm{Inf}_t {\tiny \big[}  \textit{2-arm $\sigma$ crossing up to scale $R$}     {\tiny \big| \mu^{\prime} \big]}                                                                      ,  \\ \\ \big\{  \gtrsim                  \mathrm{Inf}_t {\tiny \big[}  \textit{2-arm $\sigma$ crossing up to scale $R$}     {\tiny \big| \mu^{\prime} \big]}       \big\} \Longleftrightarrow \big\{     \mathrm{Var}_t {\tiny \big[}  \textit{2-arm $\sigma$ crossing up to scale $R$}     {\tiny \big| \mu^{\prime} \big]} \\  \\  \gtrsim     \mathrm{Var}_t {\tiny \big[}  \textit{2-arm $\sigma$ crossing up to scale $R$}     {\tiny \big| \mu^{\prime} \big]}                  \big\}  \Longleftrightarrow   \big\{    \mathrm{Inf}_t {\tiny \big[}  \textit{2-arm $\sigma$ crossing up to scale $R$}     {\tiny \big| \mu^{\prime} \big]}     \\ \\ \gtrsim     \mathrm{Var}_t {\tiny \big[}  \textit{2-arm $\sigma$ crossing up to scale $R$}     {\tiny \big| \mu^{\prime} \big]}                  \big\}                                                        ,   
\end{array}\right.  . 
\end{align*}  

}

\bigskip  

\noindent corresponding to the second desired estimate which depends upon $\sigma$ and,

{\small

\begin{align*}
           \pi^4_t {\tiny \big(\sigma,  R \big)}   \equiv   \pi^{4,+}_t {\tiny \big(\sigma,  R \big)}     \overset{(\mathrm{OSSS}), \text{ }  \textbf{Definition} \text{ } \textit{31}}{\asymp}     
\end{align*}

  \begin{align*}  \big( R \big/ r \big)^{ C_{\mathrm{EP}} \cdot       \# \big\{  t :  \textit{at the time $t$, $\lambda$ flips a spin with a '$-1$' label to a '$+1$' label up to scale $R$ for the pattern $\sigma$}           \big\}   }                 \end{align*}

  \begin{align*} \times \mathrm{Inf}_t {\tiny \big[}  \textit{1-arm $\sigma$ crossing up to scale $R$}     {\tiny \big| \mu^{\prime} \big]}  \cdot \mathrm{Inf}_t {\tiny \big[}  \textit{2-arm $\sigma$ crossing up to scale $R$}     {\tiny \big| \mu^{\prime} \big]}   ,
  \end{align*}

 \begin{align*}
 \Bigg\Updownarrow
 \end{align*}

\begin{align*}
          \left\{\!\begin{array}{ll@{}>{{}}l}
         \overset{(\mathrm{OSSS}), \text{ }  \textbf{Definition} \text{ } \textit{31}}{\lesssim   }              \mathrm{Inf}_t {\tiny \big[}  \textit{1-arm $\sigma$ crossing up to scale $R$}     {\tiny \big| \mu^{\prime} \big]}     \cdot   \mathrm{Inf}_t {\tiny \big[}  \textit{2-arm $\sigma$ crossing up to scale $R$}     {\tiny \big| \mu^{\prime} \big]}                             ,  \\ \\                   \big\{  \gtrsim                  \mathrm{Inf}_t {\tiny \big[}  \textit{1-arm $\sigma$ crossing up to scale $R$}     {\tiny \big| \mu^{\prime} \big]}  \cdot  \mathrm{Inf}_t {\tiny \big[}  \textit{2-arm $\sigma$ crossing up to scale $R$}     {\tiny \big| \mu^{\prime} \big]}       \big\} \\ \\ \Longleftrightarrow \big\{     \mathrm{Var}_t {\tiny \big[}  \textit{1-arm $\sigma$ crossing up to scale $R$}     {\tiny \big| \mu^{\prime} \big]}  \cdot  \mathrm{Var}_t {\tiny \big[}  \textit{2-arm $\sigma$ crossing up to scale $R$}     {\tiny \big| \mu^{\prime} \big]}  \\   \\ \gtrsim     \mathrm{Var}_t {\tiny \big[}  \textit{1-arm $\sigma$ crossing up to scale $R$}     {\tiny \big| \mu^{\prime} \big]}  \cdot  \mathrm{Var}_t {\tiny \big[}  \textit{2-arm $\sigma$ crossing up to scale $R$}     {\tiny \big| \mu^{\prime} \big]}                  \big\}  \\ \\ \Longleftrightarrow   \big\{    \mathrm{Inf}_t {\tiny \big[}  \textit{1-arm $\sigma$ crossing up to scale $R$}     {\tiny \big| \mu^{\prime} \big]}  \cdot    \mathrm{Inf}_t {\tiny \big[}  \textit{2-arm $\sigma$ crossing up to scale $R$}     {\tiny \big| \mu^{\prime} \big]}  \\    \\ \gtrsim     \mathrm{Var}_t {\tiny \big[}  \textit{1-arm $\sigma$ crossing up to scale $R$}     {\tiny \big| \mu^{\prime} \big]} \cdot  \mathrm{Var}_t {\tiny \big[}  \textit{2-arm $\sigma$ crossing up to scale $R$}     {\tiny \big| \mu^{\prime} \big]}                   \big\}                                                       ,   
\end{array}\right. 
\end{align*}  
}

\bigskip 

\noindent 
\noindent corresponding to the third desired estimate which depends upon $\sigma$, respectively. Putting together each of the above up to constants estimates implies the remaining desired up to constants estimates, from which we conclude the argument. \boxed{}

\subsection{Proposition \textit{3.3.2.3} (corresponding up to constants estimates for the one-arm, four-arm and related events)}

\noindent \textit{Proof of Proposition 3.3.2.3}. Adapting the above arguments for the dynamical elliptic percolation model under the bootstrap to Glauber dynamics of the Ising model, in light of the absence of $\lambda$, implies the desired up to constants estimates, from which we conclude the argument. \boxed{}

\subsection{Lemma \textit{3.3.1.1}  (an alternative to the ratio of partition functions in the planar Random-Cluster model can be extended to an up to constants estimate for the bootstrap percolation model)}

\noindent \textit{Proof of Lemma 3.3.1.1}. Write,

{\small

\begin{align*}
  \textbf{P}^{\mathrm{mix}^{\prime}}_{t , \mathscr{D}}  {\tiny \big[   \mathscr{C} {\tiny \big( \mathscr{D} , \lambda^{\prime} \big) \big| \mu^{\prime}}      \big]} \asymp   \end{align*}

                   \begin{align*} \\ \frac{ 1              }{   \mathrm{exp} \bigg[    J \cdot \underset{v \sim u}{\sum}  \sigma {\tiny \big( v \big)}               \bigg]       }  \asymp  \frac{ 1              }{   \mathrm{exp} \bigg[  \big|    J - J^{\prime} \big|  \cdot \underset{v \sim u}{\sum}  \sigma {\tiny \big( v \big)}               \bigg]       }     \asymp  \frac{ 1              }{   \mathrm{exp} \bigg[ \mathrm{sup} \big\{ J , J^{\prime} \big\} \cdot \underset{v \sim u}{\sum}  \sigma {\tiny \big( v \big)}               \bigg]       }   \end{align*}

\begin{align*}  \\   \asymp  \frac{ 1              }{   \mathrm{exp} \bigg[ \mathrm{sup} \big\{ J , J^{\prime} \big\} \cdot \underset{v \sim u}{\sum}  \sigma {\tiny \big( v \big)}               \bigg]       }          
\asymp    \frac{ 1              }{   \mathrm{exp} \bigg[ \mathrm{sup} \big\{ J , J^{\prime} \big\} \cdot \bigg( \underset{v \sim u}{\sum}  \sigma {\tiny \big( v \big)}          -  \underset{v \sim u}{\sum}  \sigma^{\prime} {\tiny \big( v \big)}    \bigg)   \bigg]       }       \end{align*} 

\begin{align*}   \\  \asymp      \frac{   \mathrm{exp} \bigg[    J \cdot   \sigma^{\prime} {\tiny \big( u \big)} \cdot \underset{v \sim u}{\sum}  \sigma {\tiny \big( v \big)}  \bigg]                                }{   \mathrm{exp} \bigg[ \mathrm{sup} \big\{ J , J^{\prime} \big\} \cdot \bigg( \underset{v \sim u}{\sum}  \sigma {\tiny \big( v \big)}          -  \underset{v \sim u}{\sum}  \sigma^{\prime} {\tiny \big( v \big)}    \bigg)   \bigg]       }    \end{align*}

 \begin{align*}     
\asymp    \frac{   \mathrm{exp} \bigg[   \mathrm{sup} \big\{ J , J^{\prime} \big\}  \cdot \bigg(   \sigma^{\prime} {\tiny \big( u \big)} \cdot \underset{v \sim u}{\sum}  \sigma {\tiny \big( v \big)} -  \sigma^{\prime} {\tiny \big( u \big)} \cdot \underset{v \sim u}{\sum}  \sigma^{\prime} {\tiny \big( v \big)}   \bigg)  \bigg]                                }{   \mathrm{exp} \bigg[ \mathrm{sup} \big\{ J , J^{\prime} \big\} \cdot \bigg( \underset{v \sim u}{\sum}  \sigma {\tiny \big( v \big)}          -  \underset{v \sim u}{\sum}  \sigma^{\prime} {\tiny \big( v \big)}    \bigg)   \bigg]       }                      
\end{align*}

 \begin{align*}
 \\ \asymp     \frac{    \mathrm{exp} \bigg[   \mathrm{sup} \big\{ J , J^{\prime} \big\}  \cdot \bigg(   \sigma^{\prime} {\tiny \big( u \big)} \cdot \underset{v \sim u}{\sum}  \sigma {\tiny \big( v \big)} -  \sigma^{\prime} {\tiny \big( u \big)} \cdot \underset{v \sim u}{\sum}  \sigma^{\prime} {\tiny \big( v \big)}   \bigg)  \bigg]      }{   \mathrm{exp} \bigg[ \mathrm{sup} \big\{ J , J^{\prime} \big\} \cdot \bigg( \underset{v \sim u}{\sum}  \sigma {\tiny \big( v \big)}          -  \underset{v \sim u}{\sum}  \sigma^{\prime} {\tiny \big( v \big)}    \bigg)   \bigg]       }             
 \end{align*}

 \begin{align*}
   + \frac{          \mathrm{exp} \bigg[  -  \mathrm{sup} \big\{ J , J^{\prime} \big\}  \cdot \bigg(   \sigma^{\prime} {\tiny \big( u \big)} \cdot \underset{v \sim u}{\sum}  \sigma {\tiny \big( v \big)} -  \sigma^{\prime} {\tiny \big( u \big)} \cdot \underset{v \sim u}{\sum}  \sigma^{\prime} {\tiny \big( v \big)}   \bigg)  \bigg]             }{   \mathrm{exp} \bigg[ \mathrm{sup} \big\{ J , J^{\prime} \big\} \cdot \bigg( \underset{v \sim u}{\sum}  \sigma {\tiny \big( v \big)}          -  \underset{v \sim u}{\sum}  \sigma^{\prime} {\tiny \big( v \big)}    \bigg)   \bigg]       }             
 \end{align*}

 \begin{align*}
 \\ \asymp     \frac{    \mathrm{exp} \bigg[   J  J^{\prime}  \cdot \bigg(   \sigma^{\prime} {\tiny \big( u \big)} \cdot \underset{v \sim u}{\sum}  \sigma {\tiny \big( v \big)} -  \sigma^{\prime} {\tiny \big( u \big)} \cdot \underset{v \sim u}{\sum}  \sigma^{\prime} {\tiny \big( v \big)}   \bigg)  \bigg]    }{   \mathrm{exp} \bigg[  J  J^{\prime} \cdot \bigg( \underset{v \sim u}{\sum}  \sigma {\tiny \big( v \big)}          -  \underset{v \sim u}{\sum}  \sigma^{\prime} {\tiny \big( v \big)}    \bigg)   \bigg]       }             
 \end{align*}

 \begin{align*}
+    \frac{    \mathrm{exp} \bigg[  -  J  J^{\prime}  \cdot \bigg(   \sigma^{\prime} {\tiny \big( u \big)} \cdot \underset{v \sim u}{\sum}  \sigma {\tiny \big( v \big)} -  \sigma^{\prime} {\tiny \big( u \big)} \cdot \underset{v \sim u}{\sum}  \sigma^{\prime} {\tiny \big( v \big)}   \bigg)  \bigg]             }{   \mathrm{exp} \bigg[  J  J^{\prime} \cdot \bigg( \underset{v \sim u}{\sum}  \sigma {\tiny \big( v \big)}          -  \underset{v \sim u}{\sum}  \sigma^{\prime} {\tiny \big( v \big)}    \bigg)   \bigg]       }             
 \end{align*}

\begin{align*}
 \\  \asymp    \frac{ \Lambda_1  \cdot                        \textbf{P}^{\mathrm{mix}}_{t, \mathscr{D}} {\tiny \big[   \mathscr{C} {\tiny \big( \mathscr{D}, \lambda \big) \big| \mu^{\prime}}      \big]} }{  \big[  \Lambda_2 - \Lambda_1    \big] \cdot                   \textbf{P}^{\mathrm{mix}}_{t, \mathscr{D}} {\tiny \big[  \mathscr{C} {\tiny \big( \mathscr{D}  , \lambda \big) \big| \mu^{\prime} }       \big]} + \textbf{P}^{\mathrm{mix}}_{t, \mathscr{D}} {\tiny \big[  \mathscr{C} {\tiny \big( \mathscr{D}  , \lambda \big) \big| \mu^{\prime} }       \big]}  }   \end{align*}

\begin{align*} \asymp    \frac{ \Lambda_1  \cdot                        \textbf{P}^{\mathrm{mix}}_{t, \mathscr{D}} {\tiny \big[   \mathscr{C} {\tiny \big( \mathscr{D}, \lambda \big)}      \big]} }{  \big[  \Lambda_2 - \Lambda_1    \big] \cdot                   \textbf{P}^{\mathrm{mix}}_{t, \mathscr{D}} {\tiny \big[  \mathscr{C} {\tiny \big( \mathscr{D}  , \lambda \big)}       \big]} + \textbf{P}^{\mathrm{mix}}_{t, \mathscr{D}} {\tiny \big[  \mathscr{C} {\tiny \big( \mathscr{D}  , \lambda \big)}       \big]}  } ,    
\end{align*}

}

\bigskip 

 \noindent from which we conclude the argument, as,

{\small

\begin{align*}
    \bigg\{      \frac{    \mathrm{exp} \bigg[   J  J^{\prime}  \cdot \bigg(   \sigma^{\prime} {\tiny \big( u \big)} \cdot \underset{v \sim u}{\sum}  \sigma {\tiny \big( v \big)} -  \sigma^{\prime} {\tiny \big( u \big)} \cdot \underset{v \sim u}{\sum}  \sigma^{\prime} {\tiny \big( v \big)}   \bigg)  \bigg]      +    \mathrm{exp} \bigg[  -  J  J^{\prime}  \cdot \bigg(   \sigma^{\prime} {\tiny \big( u \big)} \cdot \underset{v \sim u}{\sum}  \sigma {\tiny \big( v \big)} -  \sigma^{\prime} {\tiny \big( u \big)} \cdot \underset{v \sim u}{\sum}  \sigma^{\prime} {\tiny \big( v \big)}   \bigg)  \bigg]             }{   \mathrm{exp} \bigg[  J  J^{\prime} \cdot \bigg( \underset{v \sim u}{\sum}  \sigma {\tiny \big( v \big)}          -  \underset{v \sim u}{\sum}  \sigma^{\prime} {\tiny \big( v \big)}    \bigg)   \bigg]       }    \end{align*}

     \begin{align*}              \\ \asymp \frac{ \Lambda_1  \cdot                        \textbf{P}^{\mathrm{mix}}_{t, \mathscr{D}} {\tiny \big[   \mathscr{C} {\tiny \big( \mathscr{D}, \lambda \big)}      \big]} }{  \big[  \Lambda_2 - \Lambda_1    \big] \cdot                   \textbf{P}^{\mathrm{mix}}_{t, \mathscr{D}} {\tiny \big[  \mathscr{C} {\tiny \big( \mathscr{D}  , \lambda \big)}       \big]} + \textbf{P}^{\mathrm{mix}}_{t, \mathscr{D}} {\tiny \big[  \mathscr{C} {\tiny \big( \mathscr{D}  , \lambda \big)}       \big]}  }  \bigg\} \Longleftrightarrow \bigg\{            \frac{\mathrm{exp} \bigg[   J  J^{\prime}  \cdot \bigg(   \sigma^{\prime} {\tiny \big( u \big)} \cdot \underset{v \sim u}{\sum}  \sigma {\tiny \big( v \big)} -  \sigma^{\prime} {\tiny \big( u \big)} \cdot \underset{v \sim u}{\sum}  \sigma^{\prime} {\tiny \big( v \big)}   \bigg)  \bigg]    \cdots}{\cdots   }                         \end{align*}

 \begin{align*} \\ \frac{\cdots        +    \mathrm{exp} \bigg[ -   J  J^{\prime}  \cdot \bigg(   \sigma^{\prime} {\tiny \big( u \big)} \cdot \underset{v \sim u}{\sum}  \sigma {\tiny \big( v \big)} -  \sigma^{\prime} {\tiny \big( u \big)} \cdot \underset{v \sim u}{\sum}  \sigma^{\prime} {\tiny \big( v \big)}   \bigg)  \bigg]        }{\cdots   \mathrm{exp} \bigg[   J  J^{\prime} \cdot \bigg( \underset{v \sim u}{\sum}  \sigma {\tiny \big( v \big)}          -  \underset{v \sim u}{\sum}  \sigma^{\prime} {\tiny \big( v \big)}    \bigg)   \bigg]       }\bigg/ \bigg\{                           \frac{ \Lambda_1  \cdot                        \textbf{P}^{\mathrm{mix}}_{t, \mathscr{D}} {\tiny \big[   \mathscr{C} {\tiny \big( \mathscr{D}, \lambda \big)}      \big]} }{  \big[  \Lambda_2 - \Lambda_1    \big] \cdot                   \textbf{P}^{\mathrm{mix}}_{t, \mathscr{D}} {\tiny \big[  \mathscr{C} {\tiny \big( \mathscr{D}  , \lambda \big)}       \big]} + \textbf{P}^{\mathrm{mix}}_{t, \mathscr{D}} {\tiny \big[  \mathscr{C} {\tiny \big( \mathscr{D}  , \lambda \big)}       \big]}  }       \bigg\}  \end{align*}

  \begin{align*} \gtrsim 1 \bigg\} ,  \end{align*}

}

 \bigskip 
 
 \noindent given the objects defined in the statement of \textbf{Lemma} \textit{3.3.1.1}. \boxed{}

\subsection{Corollary \textit{3.3.2.8} (the up to constants estimate for Glauber dynamics of the Ising model from its stationary distribution)}

 \noindent \textit{Proof of Corollary 3.3.2.8}. Under the interpretation of Glauber dynamics of the Ising model as a Markov chain (ie, a continuous time Markov process), under a strictly positive instance of time for some $t>0$, as well as beyond $t>0$ one has that,

 {\small

\begin{align*}
\textbf{P}^{\mathrm{mix}^{\prime}}_{\rho, \mathscr{D}}  {\tiny \big[   \mathscr{C} {\tiny \big( \mathscr{D}  \big) \big| \mu^{\prime} }      \big]}           \asymp  \frac{ 1              }{   \mathrm{exp} \bigg[    J \cdot \underset{v \sim u}{\sum}  \sigma {\tiny \big( v \big)}               \bigg]       }    \asymp    \frac{ 1              }{   \mathrm{exp} \bigg[    J \cdot \underset{v \sim u}{\sum}  \sigma {\tiny \big( v \big)}               \bigg]    +  \mathrm{exp} \bigg[    -    J \cdot \underset{v \sim u}{\sum}  \sigma {\tiny \big( v \big)}                        \bigg]    }   \end{align*}
       
         \begin{align*} \\ \asymp        \frac{    \mathrm{exp} \bigg[    J \cdot   \sigma^{\prime} {\tiny \big( u \big)} \cdot \underset{v \sim u}{\sum}  \sigma {\tiny \big( v \big)}  \bigg]                  }{   \mathrm{exp} \bigg[    J \cdot \underset{v \sim u}{\sum}  \sigma {\tiny \big( v \big)}               \bigg]    +  \mathrm{exp} \bigg[    -    J \cdot \underset{v \sim u}{\sum}  \sigma {\tiny \big( v \big)}                        \bigg]    }     \asymp    {\tiny \frac{1}{\big| V \big| } }     \cdot   \frac{    \mathrm{exp} \bigg[    J \cdot   \sigma^{\prime} {\tiny \big( u \big)} \cdot \underset{v \sim u}{\sum}  \sigma {\tiny \big( v \big)}  \bigg]                  }{   \mathrm{exp} \bigg[    J \cdot \underset{v \sim u}{\sum}  \sigma {\tiny \big( v \big)}               \bigg]    +  \mathrm{exp} \bigg[    -    J \cdot \underset{v \sim u}{\sum}  \sigma {\tiny \big( v \big)}                        \bigg]    }                \end{align*}

         \begin{align*}
      \asymp  \frac{ 1}{ {\tiny \frac{1}{\big| V \big| } }  }     \cdot   \frac{    \mathrm{exp} \bigg[    J \cdot   \sigma^{\prime} {\tiny \big( u \big)} \cdot \underset{v \sim u}{\sum}  \sigma {\tiny \big( v \big)}  \bigg]                  }{   \mathrm{exp} \bigg[    J \cdot \underset{v \sim u}{\sum}  \sigma {\tiny \big( v \big)}               \bigg]    +  \mathrm{exp} \bigg[    -    J \cdot \underset{v \sim u}{\sum}  \sigma {\tiny \big( v \big)}                        \bigg]    }               \asymp  \frac{ {\tiny \frac{1}{\big| V \big| } } }{ {\tiny \frac{1}{\big| V \big| } }  }     \cdot   \frac{    \mathrm{exp} \bigg[    J \cdot   \sigma^{\prime} {\tiny \big( u \big)} \cdot \underset{v \sim u}{\sum}  \sigma {\tiny \big( v \big)}  \bigg]                  }{   \mathrm{exp} \bigg[    J \cdot \underset{v \sim u}{\sum}  \sigma {\tiny \big( v \big)}               \bigg]    +  \mathrm{exp} \bigg[    -    J \cdot \underset{v \sim u}{\sum}  \sigma {\tiny \big( v \big)}                        \bigg]    }            
         \end{align*}

 \begin{align*}
     \\  \asymp     \frac{  {\tiny \frac{1}{\big| V \big| } } \cdot  \mathrm{exp} \bigg[    J \cdot   \sigma^{\prime} {\tiny \big( u \big)} \cdot \underset{v \sim u}{\sum}  \sigma {\tiny \big( v \big)}  \bigg]                   }{ {\tiny \frac{1}{\big| V \big| } } \cdot  \bigg\{  \mathrm{exp} \bigg[    J \cdot \underset{v \sim u}{\sum}  \sigma {\tiny \big( v \big)}               \bigg]       +  \mathrm{exp} \bigg[    -    J \cdot \underset{v \sim u}{\sum}  \sigma {\tiny \big( v \big)}                        \bigg]   \bigg\}     }     \asymp     \frac{   \mathrm{exp} \bigg[    J \cdot   \sigma^{\prime} {\tiny \big( u \big)} \cdot \underset{v \sim u}{\sum}  \sigma {\tiny \big( v \big)}  \bigg]                   }{ \bigg\{  \mathrm{exp} \bigg[    J \cdot \underset{v \sim u}{\sum}  \sigma {\tiny \big( v \big)}               \bigg]       +  \mathrm{exp} \bigg[    -    J \cdot \underset{v \sim u}{\sum}  \sigma {\tiny \big( v \big)}                        \bigg]   \bigg\}     } \end{align*}

        \begin{align*} \\  \asymp    \frac{                        \textbf{P}^{\mathrm{mix}}_{\rho, \mathscr{D}} {\tiny \big[   \mathscr{C} {\tiny \big( \mathscr{D}  \big) } \big| \mu^{\prime}      \big]} }{                    \textbf{P}^{\mathrm{mix}}_{\rho, \mathscr{D}} {\tiny \big[  \mathscr{C} {\tiny \big( \mathscr{D}  \big)}       \big| \mu^{\prime}  \big]} + \textbf{P}^{\mathrm{mix}}_{\rho, \mathscr{D}} {\tiny \big[  \mathscr{C} {\tiny \big( \mathscr{D}  \big)} \big| \mu^{\prime}        \big]}  }    \asymp    \frac{                        \textbf{P}^{\mathrm{mix}}_{\rho, \mathscr{D}} {\tiny \big[   \mathscr{C} {\tiny \big( \mathscr{D}  \big)}      \big]} }{                    \textbf{P}^{\mathrm{mix}}_{\rho, \mathscr{D}} {\tiny \big[  \mathscr{C} {\tiny \big( \mathscr{D}  \big)}       \big]} + \textbf{P}^{\mathrm{mix}}_{\rho, \mathscr{D}} {\tiny \big[  \mathscr{C} {\tiny \big( \mathscr{D}  \big)}       \big]}  }                         \asymp     \rho \big/ \rho_c {\tiny \big( t \big)}        ,
 \end{align*}

 }

\bigskip

\noindent and hence for which, 

{\small

\begin{align*}
  \bigg\{   {\tiny \frac{1}{\big| V \big| } } \cdot  \bigg\{  \mathrm{exp} \bigg[    J \cdot \underset{v \sim u}{\sum}  \sigma {\tiny \big( v \big)}               \bigg]       +  \mathrm{exp} \bigg[    -    J \cdot \underset{v \sim u}{\sum}  \sigma {\tiny \big( v \big)}                        \bigg]  \asymp    \frac{                        \textbf{P}^{\mathrm{mix}}_{\rho, \mathscr{D}} {\tiny \big[   \mathscr{C} {\tiny \big( \mathscr{D}  \big)}      \big]} }{                    \textbf{P}^{\mathrm{mix}}_{\rho, \mathscr{D}} {\tiny \big[  \mathscr{C} {\tiny \big( \mathscr{D}  \big)}       \big]} + \textbf{P}^{\mathrm{mix}}_{\rho, \mathscr{D}} {\tiny \big[  \mathscr{C} {\tiny \big( \mathscr{D}  \big)}       \big]}  }   \bigg\}             \bigg\}  \end{align*}

  \begin{align*} \Longleftrightarrow \bigg\{   { {\tiny \frac{1}{\big| V \big| } } \cdot  \bigg\{  \mathrm{exp} \bigg[    J \cdot \underset{v \sim u}{\sum}  \sigma {\tiny \big( v \big)}               \bigg]       +  \mathrm{exp} \bigg[    -    J \cdot \underset{v \sim u}{\sum}  \sigma {\tiny \big( v \big)}                        \bigg]  } \bigg\}  \bigg/ \bigg\{ { \frac{                        \textbf{P}^{\mathrm{mix}}_{\rho, \mathscr{D}} {\tiny \big[   \mathscr{C} {\tiny \big( \mathscr{D}  \big)}      \big]} }{                    \textbf{P}^{\mathrm{mix}}_{\rho, \mathscr{D}} {\tiny \big[  \mathscr{C} {\tiny \big( \mathscr{D}  \big)}       \big]} + \textbf{P}^{\mathrm{mix}}_{\rho, \mathscr{D}} {\tiny \big[  \mathscr{C} {\tiny \big( \mathscr{D}  \big)}       \big]}  }  } \bigg\}    \gtrsim 1  \bigg\}     
\end{align*} 

\begin{align*}   \Longleftrightarrow \bigg\{    {                     \bigg[   \frac{\textbf{P}^{\mathrm{mix}}_{t, \mathscr{D}} {\tiny \big[   \mathscr{C} {\tiny \big( \mathscr{D}, \lambda \big) \big| \mu^{\prime}}      \big]}}{\textbf{P}^{\mathrm{mix}}_{t, \mathscr{D}} {\tiny \big[   \mathscr{C} {\tiny \big( \mathscr{D}, \lambda \big)      \big]}} }} \bigg] \bigg/ \bigg[ {              \frac{\textbf{P}^{\mathrm{mix}}_{t, \mathscr{D}} {\tiny \big[  \mathscr{C} {\tiny \big( \mathscr{D}  , \lambda \big) \big| \mu^{\prime} }       \big]} + \textbf{P}^{\mathrm{mix}}_{t, \mathscr{D}} {\tiny \big[  \mathscr{C} {\tiny \big( \mathscr{D}  , \lambda \big) \big| \mu^{\prime} }       \big]}}{\textbf{P}^{\mathrm{mix}}_{t, \mathscr{D}} {\tiny \big[  \mathscr{C} {\tiny \big( \mathscr{D}  , \lambda \big) }       \big]} + \textbf{P}^{\mathrm{mix}}_{t, \mathscr{D}} {\tiny \big[  \mathscr{C} {\tiny \big( \mathscr{D}  , \lambda \big) }       \big]}}  }    \bigg]         \gtrsim 1 \bigg\}               ,
\end{align*}  

}

 \noindent in the above iff correspondence, from which we conclude the argument. \boxed{}

\subsection{Theorem \textit{3.3.1.7} (RSW for dynamical elliptic percolation under the bootstrap)}

\noindent \textit{Proof of Theorem 3.3.1.7}. Directly adapting the argument obtained by Duminil-Copin and Manolescu in [11] (specifically, \textbf{Theorem} \textit{2.1} in \textit{2.2}) in light of the previous arguments and observations provided above for $\textbf{P}_t {\tiny \big[ \cdot \big]}$ yields the desired result, from which we conclude the argument. \boxed{}

 \subsection{Corollary \textit{3.3.2.5} (RSW for Glauber dynamics of the Ising model)}

 \noindent \textit{Proof of Corollary 3.3.2.5}. Adapting the arguments above for $\textbf{P}_{\rho} {\tiny \big[ \cdot \big]}$, as opposed to the objects introduced for defining the bootstrap percolation model for $\textbf{P}_{t} {\tiny \big[ \cdot \big]}$, implies the desired result from which we conclude the argument. \boxed{}

\subsection{Theorem \textit{3.3.1.8} (boosting pairs of boundary conditions exist with good probability for dynamical elliptic percolation under the bootstrap)}

\noindent \textit{Proof of Theorem 3.3.1.8}. Recall the various objects associated with flower domains, as introduced previously in the argument of Item (iv) in \textbf{Theorem} \textit{3.3.1.1}. Under the assumption that there exists $j>i>0$, corresponding to two independent clock ticks for which an inner primal petal is connected to an outer primal petal with strictly positive probability at $i$ but not at $j$ we make use of the ratio of probability measures obtained above for a boosting pair of boundary conditions. That is, write,

{\small

\begin{align*}
  \big\{   \textbf{P}_t \big[ \mathscr{P}^1_{\mathrm{in}}   \overset{+}{\longleftrightarrow}      \mathscr{P}^1_{\mathrm{out}}   \big]   > 0  \big\}     \Longleftrightarrow     \big\{   \textbf{P}_t \big[ \big( \mathscr{P}^1\big)^{\prime}_{\mathrm{in}}   \overset{+}{\longleftrightarrow}      \big( \mathscr{P}^1 \big)^{\prime}_{\mathrm{out}}   \big]   > 0  \big\}        ,
\end{align*}

}

\noindent corresponding to the connectivity events between the primal and dual petals of an inner and outer flower domain at $t$, and,

{\small

\begin{align*}
  \big\{   \textbf{P}_{t^{\prime}} \big[ \mathscr{P}^1_{\mathrm{in}}   \overset{+}{\longleftrightarrow}      \mathscr{P}^1_{\mathrm{out}}   \big]   > 0  \big\}     \Longleftrightarrow     \big\{   \textbf{P}_{t^{\prime}}  \big[ \big( \mathscr{P}^1\big)^{\prime}_{\mathrm{in}}   \overset{+}{\longleftrightarrow}      \big( \mathscr{P}^1 \big)^{\prime}_{\mathrm{out}}   \big]   > 0  \big\}        ,
\end{align*}

}

\noindent corresponding to the connectivity events between the primal and dual petals of an inner and outer flower domain at $t^{\prime}$. Under the coupling of $\textbf{P}$,

{\small

\begin{align*}
 \big\{   \big( \textbf{P} \cdot   \textbf{P}_t \big)  \big[ \mathscr{P}^1_{\mathrm{in}}   \overset{+}{\longleftrightarrow}      \mathscr{P}^1_{\mathrm{out}}   \big]   > 0         \big\}     \Longleftrightarrow     \big\{     \big( \textbf{P} \cdot  \textbf{P}_t \big)  \big[ \big( \mathscr{P}^1\big)^{\prime}_{\mathrm{in}}   \overset{+}{\longleftrightarrow}      \big( \mathscr{P}^1 \big)^{\prime}_{\mathrm{out}}   \big]   > 0                                \big\}   ,
\end{align*}

\begin{align*}
 \big\{     \big( \textbf{P} \cdot  \textbf{P}_{t^{\prime}} \big)  \big[ \mathscr{P}^1_{\mathrm{in}}   \overset{+}{\longleftrightarrow}      \mathscr{P}^1_{\mathrm{out}}   \big]   > 0           \big\}     \Longleftrightarrow     \big\{      \big( \textbf{P} \cdot \textbf{P}_{t^{\prime}} \big)  \big[ \big( \mathscr{P}^1\big)^{\prime}_{\mathrm{in}}   \overset{+}{\longleftrightarrow}      \big( \mathscr{P}^1 \big)^{\prime}_{\mathrm{out}}   \big]   > 0            \big\}   . 
\end{align*}

}

\noindent With the modified OSSS inequality conditionally upon a thinned graphical representation $\mu^{\prime}$, \textbf{Definition} \textit{31},

{\small

\begin{align*}
     \frac{   \big( \textbf{P} \cdot  \textbf{P}_{t^{\prime}} \big)  \big[ \mathscr{P}^1_{\mathrm{in}}   \overset{+}{\longleftrightarrow}      \mathscr{P}^1_{\mathrm{out}}   \big]}{  \big( \textbf{P} \cdot  \textbf{P}_{t^{\prime}} \big)  \big[ \mathscr{P}^1_{\mathrm{in}}   \overset{+}{\longleftrightarrow}      \mathscr{P}^1_{\mathrm{out}}   \big] }   \longleftrightarrow    \frac{   \big( \textbf{P} \cdot  \textbf{P}_{t^{\prime}} \big)  \big[          \big( \mathscr{P}^1\big)^{\prime}_{\mathrm{in}}   \overset{+}{\longleftrightarrow}      \big( \mathscr{P}^1 \big)^{\prime}_{\mathrm{out}}           \big]}{  \big( \textbf{P} \cdot  \textbf{P}_{t^{\prime}} \big)  \big[  \big( \mathscr{P}^1\big)^{\prime}_{\mathrm{in}}   \overset{+}{\longleftrightarrow}      \big( \mathscr{P}^1 \big)^{\prime}_{\mathrm{out}}   \big] }   \end{align*}

 \begin{align*} =      \underset{\mathscr{F}: \mathscr{F}^c \cap \mathscr{F}_{\mathrm{out}} \supsetneq   \mathscr{F}_{\mathrm{in}}  }{\sum}      \frac{   \big( \textbf{P} \cdot  \textbf{P}_{t^{\prime}} \big)  \big[          \big( \mathscr{P}^1\big)^{\prime}_{\mathrm{in}}  \big|_{\mathscr{F}}    \overset{+}{\longleftrightarrow}      \big( \mathscr{P}^1 \big)^{\prime}_{\mathrm{out}} \big|_{\mathscr{F}}           \big]}{  \big( \textbf{P} \cdot  \textbf{P}_{t^{\prime}}  \big)  \big[  \big( \mathscr{P}^1\big)^{\prime}_{\mathrm{in}} \big|_{\mathscr{F}}     \overset{+}{\longleftrightarrow}      \big( \mathscr{P}^1 \big)^{\prime}_{\mathrm{out}} \big|_{\mathscr{F}}     \big] }           
\end{align*}

\begin{align*}
       \asymp      \underset{\mathscr{F}: \mathscr{F}^c \cap \mathscr{F}_{\mathrm{out}} \supsetneq   \mathscr{F}_{\mathrm{in}}  }{\sum}      \frac{   \big( \textbf{P} \cdot  \textbf{P}_{t^{\prime}} \big)  \big[          \big( \mathscr{P}^1\big)^{\prime}_{\mathrm{in}}  \big|_{\mathscr{F}}    \overset{+}{\longleftrightarrow}      \big( \mathscr{P}^1 \big)^{\prime}_{\mathrm{out}} \big|_{\mathscr{F}}      \big| \mu^{\prime}       \big]}{  \big( \textbf{P} \cdot  \textbf{P}_{t^{\prime}}  \big)  \big[  \big( \mathscr{P}^1\big)^{\prime}_{\mathrm{in}} \big|_{\mathscr{F}}     \overset{+}{\longleftrightarrow}      \big( \mathscr{P}^1 \big)^{\prime}_{\mathrm{out}} \big|_{\mathscr{F}}   \big| \mu^{\prime}  \big] }               , 
\end{align*}

}

 \bigskip

\noindent from which one has that,

{\small

\begin{align*}
        \underset{\mathscr{F}: \mathscr{F}^c \cap \mathscr{F}_{\mathrm{out}} \supsetneq   \mathscr{F}_{\mathrm{in}}  }{\sum}      \frac{   \big( \textbf{P} \cdot  \textbf{P}_{t^{\prime}} \big)  \big[          \big( \mathscr{P}^1\big)^{\prime}_{\mathrm{in}}  \big|_{\mathscr{F}}    \overset{+}{\longleftrightarrow}      \big( \mathscr{P}^1 \big)^{\prime}_{\mathrm{out}} \big|_{\mathscr{F}}      \big| \mu^{\prime}       \big]}{  \big( \textbf{P} \cdot  \textbf{P}_{t^{\prime}}  \big)  \big[  \big( \mathscr{P}^1\big)^{\prime}_{\mathrm{in}} \big|_{\mathscr{F}}     \overset{+}{\longleftrightarrow}      \big( \mathscr{P}^1 \big)^{\prime}_{\mathrm{out}} \big|_{\mathscr{F}}   \big| \mu^{\prime}  \big] } \end{align*}

  \begin{align*} \\ \overset{\big(0 < t^{\prime\prime} < t ^{\prime}\big)}{\asymp}          \underset{\mathscr{F}: \mathscr{F}^c \cap \mathscr{F}_{\mathrm{out}} \supsetneq   \mathscr{F}_{\mathrm{in}}  }{\sum}  \bigg\{     \frac{ \textbf{P}_{t^{\prime\prime}} \big[          \big( \mathscr{P}^1\big)^{\prime}_{\mathrm{in}}  \big|_{\mathscr{F}}    \overset{+}{\longleftrightarrow}      \big( \mathscr{P}^1 \big)^{\prime}_{\mathrm{out}} \big|_{\mathscr{F}}      \big| \mu^{\prime}      \big]  }{  \big( \textbf{P} \cdot  \textbf{P}_{t^{\prime}}  \big)  \big[  \big( \mathscr{P}^1\big)^{\prime}_{\mathrm{in}} \big|_{\mathscr{F}}     \overset{+}{\longleftrightarrow}      \big( \mathscr{P}^1 \big)^{\prime}_{\mathrm{out}} \big|_{\mathscr{F}}   \big| \mu^{\prime}  \big] } \end{align*}

 \begin{align*} - \frac{ \textbf{P}_{t^{\prime}} \big[          \big( \mathscr{P}^1\big)^{\prime}_{\mathrm{in}}  \big|_{\mathscr{F}}    \overset{+}{\longleftrightarrow}      \big( \mathscr{P}^1 \big)^{\prime}_{\mathrm{out}} \big|_{\mathscr{F}}      \big| \mu^{\prime}         \big]  }{  \big( \textbf{P} \cdot  \textbf{P}_{t^{\prime}}  \big)  \big[  \big( \mathscr{P}^1\big)^{\prime}_{\mathrm{in}} \big|_{\mathscr{F}}     \overset{+}{\longleftrightarrow}      \big( \mathscr{P}^1 \big)^{\prime}_{\mathrm{out}} \big|_{\mathscr{F}}   \big| \mu^{\prime}  \big] }   \bigg\}        
\end{align*}

\begin{align*}
      \\   \asymp       \underset{\mathscr{F}: \mathscr{F}^c \cap \mathscr{F}_{\mathrm{out}} \supsetneq   \mathscr{F}_{\mathrm{in}}  }{\sum}  \bigg\{     \frac{ \textbf{P}_{t^{\prime\prime}} \big[          \big( \mathscr{P}^1\big)^{\prime}_{\mathrm{in}}  \big|_{\mathscr{F}}    \overset{+}{\longleftrightarrow}      \big( \mathscr{P}^1 \big)^{\prime}_{\mathrm{out}} \big|_{\mathscr{F}}      \big| \mu^{\prime}      \big]  }{   \textbf{P}_{0} \big[          \big( \mathscr{P}^1\big)^{\prime}_{\mathrm{in}}  \big|_{\mathscr{F}}    \overset{+}{\longleftrightarrow}      \big( \mathscr{P}^1 \big)^{\prime}_{\mathrm{out}} \big|_{\mathscr{F}}      \big| \mu^{\prime}         \big]    }   - \frac{ \textbf{P}_{t^{\prime}} \big[          \big( \mathscr{P}^1\big)^{\prime}_{\mathrm{in}}  \big|_{\mathscr{F}}    \overset{+}{\longleftrightarrow}      \big( \mathscr{P}^1 \big)^{\prime}_{\mathrm{out}} \big|_{\mathscr{F}}      \big| \mu^{\prime}         \big]  }{  \textbf{P}_{0} \big[          \big( \mathscr{P}^1\big)^{\prime}_{\mathrm{in}}  \big|_{\mathscr{F}}    \overset{+}{\longleftrightarrow}      \big( \mathscr{P}^1 \big)^{\prime}_{\mathrm{out}} \big|_{\mathscr{F}}      \big| \mu^{\prime}         \big]   }   \bigg\}        
\end{align*}

\begin{align*}
\\ \asymp      \underset{\mathscr{F}: \mathscr{F}^c \cap \mathscr{F}_{\mathrm{out}} \supsetneq   \mathscr{F}_{\mathrm{in}}  }{\sum}     \frac{ \textbf{P}_{t^{\prime\prime}} \big[          \big( \mathscr{P}^1\big)^{\prime}_{\mathrm{in}}  \big|_{\mathscr{F}}    \overset{+}{\longleftrightarrow}      \big( \mathscr{P}^1 \big)^{\prime}_{\mathrm{out}} \big|_{\mathscr{F}}      \big| \mu^{\prime}      \big]  }{   \textbf{P}_{0} \big[          \big( \mathscr{P}^1\big)^{\prime}_{\mathrm{in}}  \big|_{\mathscr{F}}    \overset{+}{\longleftrightarrow}      \big( \mathscr{P}^1 \big)^{\prime}_{\mathrm{out}} \big|_{\mathscr{F}}      \big| \mu^{\prime}         \big]    } -   \underset{\mathscr{F}: \mathscr{F}^c \cap \mathscr{F}_{\mathrm{out}} \supsetneq   \mathscr{F}_{\mathrm{in}}  }{\sum}   \frac{ \textbf{P}_{t^{\prime}} \big[          \big( \mathscr{P}^1\big)^{\prime}_{\mathrm{in}}  \big|_{\mathscr{F}}    \overset{+}{\longleftrightarrow}   \cdots   }{  \textbf{P}_{0} \big[          \big( \mathscr{P}^1\big)^{\prime}_{\mathrm{in}}  \big|_{\mathscr{F}}    \overset{+}{\longleftrightarrow}      \cdots   } 
\end{align*}

\begin{align*}
\\ \frac{ \cdots      \big( \mathscr{P}^1 \big)^{\prime}_{\mathrm{out}} \big|_{\mathscr{F}}      \big| \mu^{\prime}         \big]   }{ \cdots \big( \mathscr{P}^1 \big)^{\prime}_{\mathrm{out}} \big|_{\mathscr{F}}      \big| \mu^{\prime}         \big]   }  
\end{align*}

\begin{align*}
\\ \asymp       \underset{\mathscr{F}: \mathscr{F}^c \cap \mathscr{F}_{\mathrm{out}} \supsetneq   \mathscr{F}_{\mathrm{in}}  }{\sum}           \bigg\{     \underset{t^{\prime\prime}\geq t_j}{\underset{i>0}{\underset{j> i^{\prime}>i}{\mathrm{inf}}}}              \bigg(    \textbf{P}_{t_j} \big[                \big( \mathscr{P}^1\big)^{\prime}_{\mathrm{in}}  \big|_{\mathscr{F}}    \overset{+}{\longleftrightarrow}      \big( \mathscr{P}^1 \big)^{\prime}_{\mathrm{out}} \big|_{\mathscr{F}}      \big| \mu^{\prime}               \big]    \cdot      \textbf{1} \big\{   \textbf{P}_{t_j} \big[                \big( \mathscr{P}^1\big)^{\prime}_{\mathrm{in}}  \big|_{\mathscr{F}}    \overset{+}{\longleftrightarrow}   \big( \mathscr{P}^1 \big)^{\prime}_{\mathrm{out}}      \end{align*}

 \begin{align*}     \big|_{\mathscr{F}}      \big| \mu^{\prime}               \big]            \neq 0   \big\}       ,      \textbf{P}_{t_i} \big[     \big( \mathscr{P}^1\big)^{\prime}_{\mathrm{in}}  \big|_{\mathscr{F}}    \overset{+}{\longleftrightarrow}      \big( \mathscr{P}^1 \big)^{\prime}_{\mathrm{out}} \big|_{\mathscr{F}}      \big| \mu^{\prime}                              \big]      \bigg)              \bigg\}                            
\end{align*}

\begin{align*}
-  \underset{\mathscr{F}: \mathscr{F}^c \cap \mathscr{F}_{\mathrm{out}} \supsetneq   \mathscr{F}_{\mathrm{in}}  }{\sum}                       \bigg\{     \underset{t^{\prime}\geq t_j}{\underset{i>0}{\underset{j> i^{\prime}>i}{\mathrm{inf}}}}           \bigg(   \textbf{P}_{t_j} \big[                \big( \mathscr{P}^1\big)^{\prime}_{\mathrm{in}}  \big|_{\mathscr{F}}    \overset{+}{\longleftrightarrow}      \big( \mathscr{P}^1 \big)^{\prime}_{\mathrm{out}} \big|_{\mathscr{F}}      \big| \mu^{\prime}               \big]    \cdot      \textbf{1} \big\{   \textbf{P}_{t_j} \big[                \big( \mathscr{P}^1\big)^{\prime}_{\mathrm{in}}  \big|_{\mathscr{F}}    \overset{+}{\longleftrightarrow}      \big( \mathscr{P}^1 \big)^{\prime}_{\mathrm{out}} \big|_{\mathscr{F}}    \end{align*}

 \begin{align*}        \big| \mu^{\prime}               \big]            \neq 0   \big\}       ,        \textbf{P}_{t_i} \big[     \big( \mathscr{P}^1\big)^{\prime}_{\mathrm{in}}  \big|_{\mathscr{F}}    \overset{+}{\longleftrightarrow}      \big( \mathscr{P}^1 \big)^{\prime}_{\mathrm{out}} \big|_{\mathscr{F}}      \big| \mu^{\prime}                              \big]      \bigg)              \bigg\}                            
\end{align*}

\begin{align*}
\\ \asymp   \underset{\mathscr{F}: \mathscr{F}^c \cap \mathscr{F}_{\mathrm{out}} \supsetneq   \mathscr{F}_{\mathrm{in}}  }{\sum}                   \bigg\{   {\underset{t^{\prime\prime}\geq t_j}{\underset{i>0}{\underset{j> i^{\prime}>i}{\mathrm{inf}}}}}              \bigg(   \textbf{P}_{t_j} \big[                \big( \mathscr{P}^1\big)^{\prime}_{\mathrm{in}}  \big|_{\mathscr{F}}    \overset{+}{\longleftrightarrow}      \big( \mathscr{P}^1 \big)^{\prime}_{\mathrm{out}} \big|_{\mathscr{F}}      \big| \mu^{\prime}               \big]    \cdot      \textbf{1} \big\{   \textbf{P}_{t_j} \big[                \big( \mathscr{P}^1\big)^{\prime}_{\mathrm{in}}  \big|_{\mathscr{F}}    \overset{+}{\longleftrightarrow}    \end{align*}

 \begin{align*}     \big( \mathscr{P}^1 \big)^{\prime}_{\mathrm{out}}      \big|_{\mathscr{F}}      \big| \mu^{\prime}               \big]            \neq 0   \big\}  \end{align*}

  \begin{align*} -                                     \textbf{P}_{t^{\prime}} \big[                \big( \mathscr{P}^1\big)^{\prime}_{\mathrm{in}}  \big|_{\mathscr{F}}    \overset{+}{\longleftrightarrow}      \big( \mathscr{P}^1 \big)^{\prime}_{\mathrm{out}} \big|_{\mathscr{F}}      \big| \mu^{\prime}               \big]    \cdot      \textbf{1} \big\{   \textbf{P}_{t^{\prime}} \big[                \big( \mathscr{P}^1\big)^{\prime}_{\mathrm{in}}  \big|_{\mathscr{F}}    \overset{+}{\longleftrightarrow}      \big( \mathscr{P}^1 \big)^{\prime}_{\mathrm{out}} \big|_{\mathscr{F}}        \big| \mu^{\prime}               \big]            \neq 0   \big\}       ,  \end{align*}

 \begin{align*}         \textbf{P}_{0} \big[     \big( \mathscr{P}^1\big)^{\prime}_{\mathrm{in}}  \big|_{\mathscr{F}}    \overset{+}{\longleftrightarrow}          \big( \mathscr{P}^1 \big)^{\prime}_{\mathrm{out}} \big|_{\mathscr{F}}      \big| \mu^{\prime}                              \big]      \bigg)                                   \bigg\}  .                          
\end{align*}  }

\noindent Proceeding, further consolidating terms provided in the above infimum over $j,i^{\prime},i$ implies,

{\small \begin{align*}
 \asymp   \underset{\mathscr{F}: \mathscr{F}^c \cap \mathscr{F}_{\mathrm{out}} \supsetneq   \mathscr{F}_{\mathrm{in}}  }{\sum}                   \bigg\{   {\underset{t^{\prime\prime}\geq t_j}{\underset{i>0}{\underset{j> i^{\prime}>i}{\mathrm{inf}}}}}              \bigg(   \textbf{P}_{t_j} \big[                \big( \mathscr{P}^1\big)^{\prime}_{\mathrm{in}}  \big|_{\mathscr{F}}    \overset{+}{\longleftrightarrow}      \big( \mathscr{P}^1 \big)^{\prime}_{\mathrm{out}} \big|_{\mathscr{F}}      \big| \mu^{\prime}               \big]  \cdot     \textbf{P}_{t^{\prime}} \big[                \big( \mathscr{P}^1\big)^{\prime}_{\mathrm{in}}  \big|_{\mathscr{F}}    \overset{+}{\longleftrightarrow}      \big( \mathscr{P}^1 \big)^{\prime}_{\mathrm{out}} \big|_{\mathscr{F}}        \end{align*}

 \begin{align*}    \big| \mu^{\prime}               \big]    \times         \textbf{1} \big\{   \textbf{P}_{t_j} \big[                \big( \mathscr{P}^1\big)^{\prime}_{\mathrm{in}}  \big|_{\mathscr{F}}    \overset{+}{\longleftrightarrow}   \big( \mathscr{P}^1 \big)^{\prime}_{\mathrm{out}}      \big|_{\mathscr{F}}      \big| \mu^{\prime}               \big] \cdot  \textbf{P}_{t^{\prime}} \big[                \big( \mathscr{P}^1\big)^{\prime}_{\mathrm{in}}  \big|_{\mathscr{F}}    \overset{+}{\longleftrightarrow}      \end{align*}

  \begin{align*}                                 \big( \mathscr{P}^1 \big)^{\prime}_{\mathrm{out}} \big|_{\mathscr{F}}        \big| \mu^{\prime}               \big]               \neq 0   \big\}            ,        \textbf{P}_{0} \big[     \big( \mathscr{P}^1\big)^{\prime}_{\mathrm{in}}  \big|_{\mathscr{F}}    \overset{+}{\longleftrightarrow}      \big( \mathscr{P}^1 \big)^{\prime}_{\mathrm{out}} \big|_{\mathscr{F}}      \big| \mu^{\prime}                              \big]      \bigg)                                   \bigg\}                           
\end{align*}

\begin{align*}
\\ \asymp     \underset{\mathscr{F}: \mathscr{F}^c \cap \mathscr{F}_{\mathrm{out}} \supsetneq   \mathscr{F}_{\mathrm{in}}  }{\sum}                   \bigg\{  {\underset{t^{\prime\prime}\geq t_j}{\underset{i>0}{\underset{j> i^{\prime}>i}{\mathrm{inf}}}}}              \bigg(   \textbf{P}_{t_j} \big[  \textit{Crossing event across a quad of size $R$} {\tiny \big| \mu^{\prime}  }         \big]  \cdot     \textbf{P}_{t^{\prime}} \big[   \textit{Crossing event}     \end{align*}

 \begin{align*}  \textit{across a quad of size $R$} {\tiny \big| \mu^{\prime}   }    \big]  \cdot         \textbf{1} \big\{   \textbf{P}_{t_j} \big[   \textit{Crossing event across a quad of size $R$} {\tiny \big| \mu^{\prime}   }        \big] \cdot  \textbf{P}_{t^{\prime}} \big[                 \textit{Cros-} \end{align*}

 \begin{align*}                              \textit{sing event across a quad of size $R$} {\tiny \big| \mu^{\prime}   }    \big] \neq 0 \big\} ,       \textbf{P}_{0} \big[    \textit{Crossing event acr-}     \end{align*}

 \begin{align*}  \textit{oss a quad of size $R$}    {\tiny \big| \mu^{\prime}   }                            \big]      \bigg)                                                                                                  \bigg\}         
\end{align*}

\begin{align*}
\\ \asymp     \underset{\mathscr{F}: \mathscr{F}^c \cap \mathscr{F}_{\mathrm{out}} \supsetneq   \mathscr{F}_{\mathrm{in}}  }{\sum}                   \bigg\{  {\underset{t^{\prime\prime}\geq t_j}{\underset{i>0}{\underset{j> i^{\prime}>i}{\mathrm{inf}}}}}              \bigg(   \textbf{P}_{t_j} \big[  \textit{Crossing event across a quad of size $R$} {\tiny \big| \mu^{\prime}  }         \big] \big/     \textbf{P}_{t^{\prime}} \big[   \textit{Crossing event acr-}     \end{align*}

 \begin{align*}  \textit{oss a quad of size $R$} {\tiny \big| \mu^{\prime}   }    \big]  \cdot         \textbf{1} \big\{   \textbf{P}_{t_j} \big[   \textit{Crossing event across a quad of size $R$} {\tiny \big| \mu^{\prime}   }        \big] \big/  \textbf{P}_{t^{\prime}} \big[                 \textit{Cros-} \end{align*}

 \begin{align*}                              \textit{sing event across a quad of size $R$} {\tiny \big| \mu^{\prime}   }    \big] \neq 0 \big\} ,       \textbf{P}_{0} \big[    \textit{Crossing event acr-}     \end{align*}

 \begin{align*}  \textit{oss a quad of size $R$}    {\tiny \big| \mu^{\prime}   }                            \big]      \bigg)                                                                                                  \bigg\}                                                      
\end{align*}

\begin{align*}
\\ \asymp   \underset{\mathscr{F}: \mathscr{F}^c \cap \mathscr{F}_{\mathrm{out}} \supsetneq   \mathscr{F}_{\mathrm{in}}  }{\sum}                   \bigg\{     \textbf{P}_{t_j} \big[  \textit{Crossing event across a quad of size $R$} {\tiny \big| \mu^{\prime}  }         \big] \big/     \textbf{P}_{t^{\prime}} \big[   \textit{Crossing event acr-}     \end{align*}

 \begin{align*}  \textit{oss a quad of size $R$} {\tiny \big| \mu^{\prime}   }    \big]  \cdot         \textbf{1} \big\{   \textbf{P}_{t_j} \big[   \textit{Crossing event across a quad of size $R$} {\tiny \big| \mu^{\prime}   }        \big] \big/  \textbf{P}_{t^{\prime}} \big[                 \textit{Cros-} \end{align*}

 \begin{align*}                              \textit{sing event across a quad of size $R$} {\tiny \big| \mu^{\prime}   }    \big] \neq 0 \big\} +       \textbf{P}_{0} \big[    \textit{Crossing event acr-}     \end{align*}

 \begin{align*}  \textit{oss a quad of size $R$}    {\tiny \big| \mu^{\prime}   }                            \big]                                    \bigg\}                                                                                                 
\end{align*}

\begin{align*}
\\ \asymp   \underset{\mathscr{F}: \mathscr{F}^c \cap \mathscr{F}_{\mathrm{out}} \supsetneq   \mathscr{F}_{\mathrm{in}}  }{\sum}                   \bigg\{     \textbf{P}_{t_j} \big[  \textit{Crossing event across a quad of size $R$} {\tiny \big| \mu^{\prime}  }         \big] \big/     \textbf{P}_{t^{\prime}} \big[   \textit{Crossing event acr-}     \end{align*}

 \begin{align*}  \textit{oss a quad of size $R$} {\tiny \big| \mu^{\prime}   }    \big]  \cdot         \textbf{1} \big\{   \textbf{P}_{t_j} \big[   \textit{Crossing event across a quad of size $R$} {\tiny \big| \mu^{\prime}   }        \big] \big/  \textbf{P}_{t^{\prime}} \big[                 \textit{Cros-} \end{align*}

 \begin{align*}                              \textit{sing event across a quad of size $R$} {\tiny \big| \mu^{\prime}   }    \big] \neq 0 \big\}                                   \bigg\}                                                                                                 
\end{align*}

\begin{align*}
     \asymp  \left\{\!\begin{array}{ll@{}>{{}}l}
       C {\tiny \big( \delta \big)}  \Longleftrightarrow R \leq \underline{\chi}    ,  \\ \\   C {\tiny \big( \delta^{\prime} \big)}  \Longleftrightarrow   \underline{\chi}< R \leq \textbf{L}  , \\ \\           C {\tiny \big( \delta^{\prime\prime} \big)}     \Longleftrightarrow  
R > \textbf{L}  ,  
\end{array}\right.   \asymp             \mathrm{sup} \big\{     C {\tiny \big( \delta \big)}      ,       C {\tiny \big( \delta^{\prime} \big)}   ,  C {\tiny \big( \delta^{\prime\prime} \big)}    \big\}^3     \leq \big\{     C {\tiny \big( \delta \big)}         +    C {\tiny \big( \delta^{\prime} \big)}                       \\     \\    +     C {\tiny \big( \delta^{\prime\prime} \big)}        \big\}^3                   \equiv C  ,  \\ 
\end{align*}

}

\noindent for some strictly positive constant, $C$, provided above. Hence,

{\small

\begin{align*}
      \left\{\!\begin{array}{ll@{}>{{}}l}
             \textbf{P}^{\xi^{\prime}}_{\mathscr{F},t} {\tiny \big[} \textit{Crossing event across a quad of size $R$} {\tiny \big| \mu^{\prime} \big]} \asymp   \textbf{P}^{\xi}_{\mathscr{F},t}  {\tiny \big[} \textit{Crossing event across a quad of size $R$}  {\tiny  \big| \mu^{\prime}   \big]} + \delta  , \\   \\ \textbf{P}^{\xi^{\prime}}_{\mathscr{F},t}  {\tiny \big[}    \textit{Annulus crossing event at scale $R$}     {\tiny  \big| \mu^{\prime}  \big]} \asymp  \textbf{P}^{\xi}_{\mathscr{F},t}  {\tiny \big[}     \textit{Annulus crossing event at scale $R$}   {\tiny  \big| \mu^{\prime}   \big]}  + \delta    ,   
\end{array}\right.    
\end{align*}

\begin{align*}
\Longleftrightarrow R \leq \underline{\chi} , 
\end{align*}

}

{\small

\begin{align*}
      \left\{\!\begin{array}{ll@{}>{{}}l}
           \textbf{P}^{\xi^{\prime}}_t {\tiny \big[} \textit{Crossing event across a quad of size $R$} {\tiny  \big| \mu^{\prime}  \big]} \asymp    \textbf{P}^{\xi}_t {\tiny \big[} \textit{Crossing event across a quad of size $R$} {\tiny  \big| \mu^{\prime}  \big]} + \delta^{\prime}  , \\ \\  \textbf{P}^{\xi^{\prime}}_t {\tiny \big[}        \textit{Annulus crossing event at scale $R$}  {\tiny  \big| \mu^{\prime}  \big]} \asymp   \textbf{P}^{\xi}_t {\tiny \big[}    \textit{Annulus crossing event at scale $R$}   {\tiny  \big| \mu^{\prime}   \big]}  + \delta^{\prime}   ,  
\end{array}\right.    
\end{align*}

\begin{align*}
\Longleftrightarrow   \underline{\chi}< R \leq \textbf{L}, 
\end{align*}

}

{\small

\begin{align*}
      \left\{\!\begin{array}{ll@{}>{{}}l}
             \textbf{P}^{\xi^{\prime}}_t {\tiny \big[} \textit{Crossing event across a quad of size $R$} {\tiny  \big| \mu^{\prime}  \big]} \asymp   \textbf{P}^{\xi}_t {\tiny \big[} \textit{Crossing event across a quad of size $R$} {\tiny  \big| \mu^{\prime}  \big]} + \delta^{\prime\prime}    ,  \\ \\     \textbf{P}^{\xi^{\prime}}_t {\tiny \big[}    \textit{Annulus crossing event at scale $R$}    {\tiny  \big| \mu^{\prime}   \big]} \asymp    \textbf{P}^{\xi}_t {\tiny \big[}     \textit{Annulus crossing event at scale $R$}   {\tiny  \big| \mu^{\prime}   \big]}  + \delta^{\prime\prime}      , 
\end{array}\right.    
\end{align*}

\begin{align*}
\Longleftrightarrow  
R > \textbf{L}, 
\end{align*}

}

\noindent from which we conclude the argument. \boxed{}

 \subsection{ (boosting pairs of boundary conditions for Glauber dynamics of the Ising model)}

  \noindent \textit{Proof of }. Adapting the arguments above for $\textbf{P}_{\rho} {\tiny \big[ \cdot \big]}$, as opposed to the objects introduced for defining the bootstrap percolation model for $\textbf{P}_{t} {\tiny \big[ \cdot \big]}$, implies the desired result from which we conclude the argument. \boxed{}

  \subsection{Lemma \textit{3.3.1.0} ($\eta$-separatedness conditions)}

  \noindent \textit{Proof of Lemma 3.3.1.0}. Directly adapting the argument obtained by Duminil-Copin and Manolescu in [11] (specifically, \textbf{Lemma} \textit{3.2} in \textit{3.1}) in light of the previous arguments and observations provided above yields the desired result, from which we conclude the argument. \boxed{}

\subsection{Corollary \textit{3.3.2.9}}

\noindent \textit{Proof of Corollary 3.3.2.9}. Directly adapting the argument obtained by Duminil-Copin and Manolescu in [11] (specifically, \textbf{Lemma} \textit{3.2} in \textit{3.1}) in light of the previous arguments and observations provided above yields the desired result, from which we conclude the argument. \boxed{}

\subsection{{Proposition} \textit{3.3.1.3} (two properties of the probabilistic coupling underlying the dynamical elliptic percolation model under the bootstrap)}

\noindent \textit{Proof of Proposition 3.3.1.3}. Directly adapting the argument obtained by Duminil-Copin and Manolescu in [11] (specifically, \textbf{Proposition} \textit{2.6} in \textit{2.3}) in light of the previous arguments and observations provided above which have obtained up to constants estimates on the mixing interpretation provided in Item v of \textbf{Theorem} \textit{3.3.1.1} independently of a Markov type property yields the desired result, from which we conclude the argument. \boxed{}

\subsection{Corollary \textit{3.3.2.10}}

\noindent \textit{Proof of Corollary 3.3.2.10}. Directly adapting the argument obtained by Duminil-Copin and Manolescu in [11] (specifically, \textbf{Proposition} \textit{2.6} in \textit{2.3}) in light of the previous arguments and observations provided above which have obtained up to constants estimates on the mixing interpretation provided in Item v of \textbf{Theorem} \textit{3.3.1.1} independently of a Markov type property yields the desired result, from which we conclude the argument. \boxed{}

\subsection{Theorem \textit{3.3.1.2} (scaling relations corresponding to infinite connected components, the susceptibility and mixing rate across various length and time scales)}

\noindent \textit{Proof of Theorem 3.3.1.2}. It suffices to demonstrate that there exists constants for which,

{\small

\begin{align*}
          \left\{\!\begin{array}{ll@{}>{{}}l}
   \textbf{P}_T {\tiny \big[} 0 \overset{+}{\longleftrightarrow} + \infty \big| \mu^{\prime}   {\tiny \big]}    \big/    F_{2,1} {\tiny \big(} T , R_1 , R_2 , R_3 {\tiny \big) }      , \\  \\         \textbf{P}_{T^{\prime}}  {\tiny \big[} 0 \overset{+}{\longleftrightarrow} + \infty  \big| \mu^{\prime}  {\tiny \big]} \big/  F_{3,1} {\tiny \big(} T^{\prime} , R_1 , R_2 , R_3 {\tiny \big) }      , \\  \\  \textbf{P}_{t_c}  {\tiny \big[} 0 \overset{+}{\longleftrightarrow} + \infty  \big| \mu^{\prime}  {\tiny \big]} \big/   F_{4,1} {\tiny \big(} t_c , R_1 , R_2 , R_3 {\tiny \big) }  , \\ \\ \textbf{P}_{T^{\prime\prime}}  {\tiny \big[} 0 \overset{+}{\longleftrightarrow} + \infty \big| \mu^{\prime}  {\tiny \big]}    \big/    F_{5,1} {\tiny \big(} T^{\prime\prime} , R_1 , R_2 , R_3 {\tiny \big) }  ,  \\ \\   \textbf{P}_{T^{\prime\prime\prime}}  {\tiny \big[} 0 \overset{+}{\longleftrightarrow} + \infty \big| \mu^{\prime}  {\tiny \big]}      \big/    F_{6,1} {\tiny \big(} T^{\prime\prime\prime} , R_1 , R_2 , R_3 {\tiny \big) }        ,   
\end{array}\right.  \textit{for $1 \leq R_1 \leq \underline{\chi}$} \asymp 1  , \end{align*} 
  }

  \noindent where,

 {\small \begin{align*}     \left\{\!\begin{array}{ll@{}>{{}}l}
 F_{2,1} {\tiny \big(} T , R_1 , R_2 , R_3 {\tiny \big) }  \equiv     \pi^{\mathrm{EP}}_{T,1} {\tiny \big( \underline{\chi} \big)}  , \\ \\   F_{3,1} {\tiny \big(} T^{\prime} , R_1 , R_2 , R_3 {\tiny \big) }  \equiv \pi^{\mathrm{EP}}_{T^{\prime},1}   {\tiny \big( \underline{\chi} \big)}           , \\    \\ F_{4,1} {\tiny \big(} t_c  , R_1 , R_2 , R_3 {\tiny \big) }  \equiv   \pi^{\mathrm{EP}}_{t_c ,1}   {\tiny \big( \underline{\chi} \big)}      , \\  \\    F_{5,1} {\tiny \big(} T^{\prime\prime} , R_1 , R_2 , R_3 {\tiny \big) }  \equiv \pi^{\mathrm{EP}}_{T^{\prime\prime},1}  {\tiny \big( \underline{\chi} \big)}        ,  \\     \\ F_{6,1} {\tiny \big(} T^{\prime\prime\prime} , R_1 , R_2 , R_3 {\tiny \big) }  \equiv   \pi^{\mathrm{EP}}_{T^{\prime\prime\prime},1}     {\tiny \big( \underline{\chi} \big)}             ,      
\end{array}\right.   \textit{ for $1 \leq R_1 \leq \underline{\chi}$}  , \\ \\ \tag{3.3.1.2.1} 
\end{align*}

}

\noindent from which one has that,

{\small

\begin{align*}
          (3.3.1.2.1) \gtrsim \textbf{P}_t \big[  0 \overset{+}{\longleftrightarrow} \partial \Lambda_{2 \cdot \underline{\chi}} , \textit{Annulus around $\underline{\chi}$}      , \Lambda_{\underline{\chi}}   \overset{+}{\longleftrightarrow}  + \infty   \big| \mu^{\prime} \big]
\end{align*}

\begin{align*}         
\gtrsim   \underset{R \longrightarrow + \infty}{\mathrm{lim}}  \textbf{P}_t \big[  \textit{1-arm event occurs at the scale $R$}      \big| \mu^{\prime}     \big] \equiv    \underset{R \longrightarrow + \infty}{\mathrm{lim}} \pi^{\mathrm{EP}}_{t,1} {\tiny \big( R \big)}             
\end{align*} 

\begin{align*}
\gtrsim     \pi^{\mathrm{EP}}_1 {\tiny \big( \underline{\chi}  \big)}     \gtrsim  1              , 
\end{align*} 

\begin{align*}
          (3.3.1.2.1) 
\lesssim   \pi^{\mathrm{EP}}_1 {\tiny \big( \underline{\chi}  \big)} \lesssim  1                    , 
\end{align*}

}

\noindent corresponding to the first collection of relations;

{\small

\begin{align*}
      \left\{\!\begin{array}{ll@{}>{{}}l}
       \chi_T \big/  F_{2,2} {\tiny \big(} T , R_1 , R_2 , R_3 {\tiny \big) }   , \\  \\ \chi_{T^{\prime}}  \big/ F_{3,2} {\tiny \big(} T^{\prime} , R_1 , R_2 , R_3 {\tiny \big) }    , \\ \\  \chi_{t_c}  \big/   F_{4,2} {\tiny \big(} t_c , R_1 , R_2 , R_3 {\tiny \big) }  , \\ \\  \chi_{T^{\prime\prime}} \big/  F_{5,2} {\tiny \big(} T^{\prime\prime} , R_1 , R_2 , R_3 {\tiny \big) }    ,  \\ \\ \chi_{T^{\prime\prime\prime}}  \big/   F_{6,2} {\tiny \big(} T^{\prime\prime\prime} , R_1 , R_2 , R_3 {\tiny \big) }       ,   
\end{array}\right.  \textit{for $1 \leq R_1 \leq \underline{\chi}$}   \asymp  1 ,  \end{align*} }

 \noindent where, 
 
 {\small \begin{align*} \left\{\!\begin{array}{ll@{}>{{}}l}
     F_{2,2} {\tiny \big(} T , R_1 , R_2 , R_3 {\tiny \big) }   \equiv  {\tiny \big( \underline{\chi} \big)}^{-2} \cdot    \mathrm{Var}_T     \big[    x , \mathscr{C} {\tiny \big(} \textit{distance corresponding to $\underline{\chi}$} {\tiny \big)}  {\tiny \big| \mu^{\prime}     }                         \big]     , \\   \\  F_{3,2} {\tiny \big(} T^{\prime} , R_1 , R_2 , R_3 {\tiny \big) } \equiv  {\tiny \big( \underline{\chi} \big)}^{-2} \cdot         \mathrm{Var}_{T^{\prime}}     \big[    x , \mathscr{C} {\tiny \big(} \textit{distance corresponding to $\underline{\chi}$} {\tiny \big)}  {\tiny \big| \mu^{\prime}     }                         \big]            , \\   \\  F_{4,2} {\tiny \big(} t_c , R_1 , R_2 , R_3 {\tiny \big) }  \equiv  {\tiny \big( \underline{\chi} \big)}^{-2} \cdot            \mathrm{Var}_{t_c }     \big[    x , \mathscr{C} {\tiny \big(} \textit{distance corresponding to $\underline{\chi}$} {\tiny \big)}  {\tiny \big| \mu^{\prime}     }                         \big]        , \\  \\  F_{5,2} {\tiny \big(} T^{\prime\prime} , R_1 , R_2 , R_3 {\tiny \big) }   \equiv  {\tiny \big( \underline{\chi} \big)}^{-2} \cdot        \mathrm{Var}_{T^{\prime\prime}}     \big[    x , \mathscr{C} {\tiny \big(} \textit{distance corresponding to $\underline{\chi}$} {\tiny \big)}  {\tiny \big| \mu^{\prime}     }                         \big]           ,  \\    \\   F_{6,2} {\tiny \big(} T^{\prime\prime\prime} , R_1 , R_2 , R_3 {\tiny \big) }  \equiv   {\tiny \big( \underline{\chi} \big)}^{-2} \cdot           \mathrm{Var}_{T^{\prime\prime\prime}}     \big[    x , \mathscr{C} {\tiny \big(} \textit{distance corresponding to $\underline{\chi}$} {\tiny \big)}  {\tiny \big| \mu^{\prime}     }                         \big]                ,    
\end{array}\right. \end{align*}

 \begin{align*} \textit{for $1 \leq R_1 \leq \underline{\chi}$}    ,   \\ \\ \tag{3.3.1.2.2}  
\end{align*}

}

\noindent from which one has that, 

{\small

\begin{align*}
 (3.3.1.2.2)    \gtrsim  \underset{x,x_1 \in V ( \textbf{Z}^2 ) , x > x_1}{\sum}  \textbf{P}_t \big[       \big\{    0 \overset{+}{\longleftrightarrow} x    , 0 \overset{+}{\not\longleftrightarrow} + \infty             \big\} \text{ } \textit{at $t$}   {\tiny \big| \mu^{\prime}     }                         \big]    \big/  \textbf{P}_{t^{\prime}} \big[                   \big\{    0 \overset{+}{\longleftrightarrow} x_1    , 0 \\  \overset{+}{\not\longleftrightarrow} + \infty             \big\} \text{ } \textit{at $t^{\prime}$}     {\tiny \big| \mu^{\prime}     }       \big]   \\ \equiv     \underset{x,x_1 \in V ( \textbf{Z}^2 ) , x > x_1}{\sum}  \mathrm{Inf}_t  \big[    x , \mathscr{C} {\tiny \big(} \textit{distance corresponding to $\rho_c$} {\tiny \big)}  {\tiny \big| \mu^{\prime}     }                         \big]    \big/  \mathrm{Inf}_{t^{\prime}} \big[                   x_1 , \\    \mathscr{C} {\tiny \big(} \textit{distance corresponding to $\rho$} {\tiny \big)} ,    {\tiny \big| \mu^{\prime}     }       \big]        \\  \overset{(\mathrm{OSSS}), \text{ }  \textbf{Definition} \text{ } \textit{31}}{\gtrsim}    \underset{x,x_1 \in V ( \textbf{Z}^2 ) , x > x_1}{\sum}  \mathrm{Var}_t  \big[    x , \mathscr{C} {\tiny \big(} \textit{distance corresponding to $\rho_c$} {\tiny \big)}  {\tiny \big| \mu^{\prime}     }                         \big]  \\   \big/  \mathrm{Var}_{t^{\prime}} \big[                   x_1 ,     \mathscr{C} {\tiny \big(} \textit{distance corresponding to $\rho$} {\tiny \big)} ,    {\tiny \big| \mu^{\prime}     }       \big]   \end{align*}

 \begin{align*} \gtrsim  \underset{x>x_1}{\mathrm{sup}}   \bigg\{   \mathrm{Var}_t  \big[    x , \mathscr{C} {\tiny \big(} \textit{distance corresponding to $\rho_c$} {\tiny \big)}  {\tiny \big| \mu^{\prime}     }                         \big]       ,     \mathrm{Var}_{t^{\prime}} \big[                   x_1 ,     \mathscr{C} {\tiny \big(} \textit{distance cor-} \\ \textit{responding to $\rho$} {\tiny \big)} ,    {\tiny \big| \mu^{\prime}     }       \big]     \bigg\}  \end{align*}

 \begin{align*}  \gtrsim     \mathrm{Var}_t  \big[    x , \mathscr{C} {\tiny \big(} \textit{distance corresponding to $\rho_c$} {\tiny \big)}  {\tiny \big| \mu^{\prime}     }                         \big]   \cdot     \mathrm{Var}_{t^{\prime}} \big[                   x_1 ,     \mathscr{C} {\tiny \big(} \textit{distance cor-} \\ \textit{responding to $\rho$} {\tiny \big)} ,    {\tiny \big| \mu^{\prime}     }       \big]               , 
\end{align*}

 \begin{align*}  \gtrsim                                 {\tiny \big( \underline{\chi} \big)}^{-2} \cdot  \mathrm{Var}_t  \big[    x , \mathscr{C} {\tiny \big(} \textit{distance corresponding to $\rho_c$} {\tiny \big)}  {\tiny \big| \mu^{\prime}     }                         \big]  \\  \times     \mathrm{Var}_{t^{\prime}} \big[                   x_1 ,     \mathscr{C} {\tiny \big(} \textit{distance corresponding to $\rho$} {\tiny \big)} ,    {\tiny \big| \mu^{\prime}     }       \big]              \end{align*}

 \begin{align*}  \gtrsim                               {\tiny \big( \underline{\chi} \big)}^{-2} \cdot      \mathrm{Var}_t  \big[    x , \mathscr{C} {\tiny \big(} \textit{distance corresponding to $\underline{\chi}$} {\tiny \big)}  {\tiny \big| \mu^{\prime}     }                         \big]            , 
\end{align*}

\begin{align*}
 (3.3.1.2.2)    \lesssim    \textbf{P}_t \big[  \textit{the site $x$ is $t$-pivotal}    \big| \mu^{\prime}   \big] \overset{(\mathrm{OSSS}), \text{ }  \textbf{Definition} \text{ } \textit{31}}{\lesssim }     \mathrm{Inf}_t \big[       x , \mathscr{C} \big( \textit{at distance } \underline{\chi} \big) \big| \mu^{\prime}   \big]      \\      \equiv    \mathrm{Inf}_t \big[       x , \mathscr{C} \big( \underline{\chi} \big) \big| \mu^{\prime}   \big]   \lesssim         {\tiny \big( \underline{\chi} \big)}^{-2} \cdot      \mathrm{Var}_t  \big[    x , \mathscr{C} {\tiny \big(} \textit{distance corresponding to $\underline{\chi}$} {\tiny \big)}  {\tiny \big| \mu^{\prime}     }                         \big]    , 
\end{align*}

}

\noindent corresponding to the second collection of relations;

{\small

\begin{align*}
      \left\{\!\begin{array}{ll@{}>{{}}l}
     \Delta_{T} {\tiny \big(}  R_1 , R_2 , R_3 {\tiny \big) }  \big/  F_{2,3} {\tiny \big(} T , R_1 , R_2 , R_3 {\tiny \big) }     , \\  \\ \Delta_{T^{\prime}} {\tiny \big(}  R_1 , R_2 , R_3 {\tiny \big) }  \big/   F_{3,3} {\tiny \big(} T^{\prime} , R_1 , R_2 , R_3 {\tiny \big) }    , \\ \\ \Delta_{t_c } {\tiny \big(}  R_1 , R_2 , R_3 {\tiny \big) }   \big/ F_{4,3} {\tiny \big(} t_c , R_1 , R_2 , R_3 {\tiny \big) }    , \\  \\ \Delta_{T^{\prime\prime}} {\tiny \big(}  R_1 , R_2 , R_3 {\tiny \big) }      \big/     F_{5,3} {\tiny \big(} T^{\prime\prime} , R_1 , R_2 , R_3 {\tiny \big) }       ,  \\ \\ \Delta_{T^{\prime\prime\prime}} {\tiny \big(}  R_1 , R_2 , R_3 {\tiny \big) }   \big/   F_{6,3} {\tiny \big(} T^{\prime\prime\prime} , R_1 , R_2 , R_3 {\tiny \big) }     ,  
\end{array}\right.  \textit{for $1 \leq R_1 \leq \underline{\chi}$}   \asymp 1  , \end{align*} }

  \noindent where,

  {\small

  \begin{align*} 
  \left\{\!\begin{array}{ll@{}>{{}}l}
        F_{2,3} {\tiny \big(} T , R_1 , R_2 , R_3 {\tiny \big) }      \equiv  \big\{ \chi_{\mathrm{GD}} \big\}^{-2} \cdot       \textbf{P}_{T  } \big[    \textit{Crossing corresponding to $\rho_0$}           {\tiny \big| \mu^{\prime} }  \big]       , \\  \\   F_{3,3} {\tiny \big(} T^{\prime} , R_1 , R_2 , R_3 {\tiny \big) }    \equiv  \big\{ \chi_{\mathrm{GD}} \big\}^{-2} \cdot       \textbf{P}_{T^{\prime}  } \big[    \textit{Crossing corresponding to $\rho_0$}           {\tiny \big| \mu^{\prime} }  \big]             , \\ \\   F_{4,3} {\tiny \big(} t_c  , R_1 , R_2 , R_3 {\tiny \big) }     \equiv      \big\{ \chi_{\mathrm{GD}} \big\}^{-2} \cdot       \textbf{P}_{t_c  } \big[    \textit{Crossing corresponding to $\rho_0$}           {\tiny \big| \mu^{\prime} }  \big]         , \\  \\   F_{5,3} {\tiny \big(} T^{\prime\prime} , R_1 , R_2 , R_3 {\tiny \big) }      \equiv    \big\{ \chi_{\mathrm{GD}} \big\}^{-2} \cdot       \textbf{P}_{T^{\prime\prime}  } \big[    \textit{Crossing corresponding to $\rho_0$}           {\tiny \big| \mu^{\prime} }  \big]           ,  \\  \\      F_{6,3} {\tiny \big(} T^{\prime\prime\prime } , R_1 , R_2 , R_3 {\tiny \big) }        \equiv    \big\{ \chi_{\mathrm{GD}} \big\}^{-2} \cdot       \textbf{P}_{T^{\prime\prime\prime} } \big[    \textit{Crossing corresponding to $\rho_0$}           {\tiny \big| \mu^{\prime} }  \big]              ,     
\end{array}\right.  \textit{for $1 \leq R_1 \leq \underline{\chi}$}    .  \\ \\ \tag{3.3.1.2.3}  
\end{align*}

\noindent from which one has that,

{\small

\begin{align*}
          (3.3.1.2.3)  \gtrsim   \int_0^{t} \int_{\rho_c}^{\rho_0}  \big\{  \textbf{P}_{t } \big[    \textit{Crossing corresponding to $\rho$}           {\tiny \big| \mu^{\prime} }  \big]  -  \textbf{P}_{t } \big[    \textit{Crossing corresponding to $\rho_c$}           {\tiny \big| \mu^{\prime} }  \big] \big\} \\  \equiv    \int_0^{t} \int_{\rho_c}^{\rho}  \Delta^{\mathrm{EP}}_t  {\tiny \big( R \big)}      \\ \gtrsim   \int_0^{t} \int_{\rho_c}^{\rho}  \big\{  \textbf{P}_{t } \big[    \textit{Crossing corresponding to $\rho_0$}           {\tiny \big| \mu^{\prime} }  \big]  -  \textbf{P}_{t } \big[    \textit{Crossing corresponding to $\rho_c$}           {\tiny \big| \mu^{\prime} }  \big] \big\} \\  \equiv    \int_0^{t} \int_{\rho_c}^{\rho}  \Delta^{\mathrm{EP}}_t  {\tiny \big( R \big)}  \\ \gtrsim           \int_0^{t} \int_{\rho_c}^{\rho}   \textbf{P}_{t } \big[    \textit{Crossing corresponding to $\rho_0$}           {\tiny \big| \mu^{\prime} }  \big]  -  \textbf{P}_{t_c  } \big[    \textit{Crossing corresponding to $\rho_c$}           {\tiny \big| \mu^{\prime} }  \big] \\ \gtrsim               \big\{ \chi_{\mathrm{GD}} \big\}^{-2} \cdot       \textbf{P}_{t_c  } \big[    \textit{Crossing corresponding to $\rho_0$}           {\tiny \big| \mu^{\prime} }  \big]                                                , 
\end{align*}

\begin{align*}
          (3.3.1.2.3) \lesssim    \textbf{P}_{t } \big[    \textit{Crossing corresponding to $\rho$}           {\tiny \big| \mu^{\prime} }  \big]  -  \textbf{P}_{t } \big[    \textit{Crossing corresponding to $\rho_c$}           {\tiny \big| \mu^{\prime} }  \big] \\         \lesssim  \textbf{P}_{t  } \big[    \textit{Crossing corresponding to $\rho$}           {\tiny \big| \mu^{\prime} }  \big]  -  \textbf{P}_{t } \big[    \textit{Crossing corresponding to $\rho_0$}           {\tiny \big| \mu^{\prime} }  \big] \\      \lesssim   \textbf{P}_{t  } \big[    \textit{Crossing corresponding to $\rho$}           {\tiny \big| \mu^{\prime} }  \big]  \lesssim  \underline{\chi}^2 \cdot  \textbf{P}_{t  } \big[    \textit{Crossing corresponding to $\rho$}           {\tiny \big| \mu^{\prime} }  \big]             \\ \lesssim   \big\{ \chi_{\mathrm{GD}} \big\}^{-2} \cdot       \textbf{P}_{t_c  } \big[    \textit{Crossing corresponding to $\rho_0$}           {\tiny \big| \mu^{\prime} }  \big]         , 
\end{align*}

}

\noindent corresponding to the third collection of relations, from which we conclude the argument. \boxed{}

\subsection{Corollary \textit{3.3.2.1} (scaling relations corresponding to the emergence of connected components relative to the characteristic and correlation lengths)}

\noindent \textit{Proof of Corollary 3.3.2.1}. It suffices to demonstrate that there exists constants for which,

{\small

\begin{align*}
   \left\{\!\begin{array}{ll@{}>{{}}l}
             \textbf{P}_{\rho_1} {\tiny \big[} 0 \overset{+}{\longleftrightarrow}  R_1 \big| \mu^{\prime}    {\tiny \big]} \big/   G_1 {\tiny \big( }  \rho_1 , R_1 , R_2 , R_3  {\tiny \big)}    , \\   \\     \textbf{P}_{\rho_2} {\tiny \big[} 0 \overset{+}{\longleftrightarrow} R_1  \big| \mu^{\prime}  {\tiny \big]}     \big/      G_2 {\tiny \big( } \rho_2 , R_1 , R_2 , R_3  {\tiny \big)}            , \\  \\    \textbf{P}_{\rho^{\prime}} {\tiny \big[} 0 \overset{+}{\longleftrightarrow} R_1 \big| \mu^{\prime}   {\tiny \big]} \big/   G_3 {\tiny \big( } \rho^{\prime} , R_1  , R_2 , R_3 {\tiny \big)}     , \\   \\               \textbf{P}_{\rho_3} {\tiny \big[} 0 \overset{+}{\longleftrightarrow} R_1 \big| \mu^{\prime}  {\tiny \big]}   \big/ G_4 {\tiny \big( } \rho_3 ,  R_1 , R_2 , R_3  {\tiny \big)}   , \\  \\                \textbf{P}_{\rho_4} {\tiny \big[} 0 \overset{+}{\longleftrightarrow}  R_1 \big| \mu^{\prime} {\tiny \big]}  \big/    G_5 {\tiny \big( }  \rho_4 , R_1 , R_2 , R_3  {\tiny \big)}      ,  
\end{array}\right. \textit{for $1 \leq R_1 < \chi_{\mathrm{GD}}$}   \asymp 1 , \end{align*} } 

\noindent where,

{\small

 \begin{align*} 
 \left\{\!\begin{array}{ll@{}>{{}}l}
       G_1 {\tiny \big( }  \rho_1 , R_1 , R_2 , R_3  {\tiny \big)}    \equiv  \pi^{\mathrm{GD}}_{\rho_1,1}   {\tiny \big( \chi_{\mathrm{GD}}    \big)}  , \\  \\    G_2 {\tiny \big( }  \rho_2 , R_1 , R_2 , R_3  {\tiny \big)}    \equiv  \pi^{\mathrm{GD}}_{\rho_2,1}  {\tiny \big( \chi_{\mathrm{GD}}     \big)}           , \\  \\    G_3 {\tiny \big( }  \rho^{\prime} , R_1 , R_2 , R_3  {\tiny \big)}      \equiv  \pi^{\mathrm{GD}}_{\rho^{\prime} ,1}   {\tiny \big( \chi_{\mathrm{GD}}     \big)}      , \\ \\     G_4 {\tiny \big( }  \rho_3  , R_1 , R_2 , R_3  {\tiny \big)}     \equiv    \pi^{\mathrm{GD}}_{\rho_3,1} {\tiny \big( \chi_{\mathrm{GD}}  \big)}        ,  \\    \\    G_5 {\tiny \big( }  \rho_4 , R_1 , R_2 , R_3  {\tiny \big)}     \equiv      \pi^{\mathrm{GD}}_{\rho_4,1}   {\tiny \big( \chi_{\mathrm{GD}}  \big)}             ,  
\end{array}\right. \textit{for $1 \leq R_1 < \chi_{\mathrm{GD}}$} , \\ \\ \tag{3.3.2.1.1}
\end{align*}

}

\noindent from which one has that,

{\small

\begin{align*}
(3.3.2.1.1) \gtrsim \textbf{P}_{\rho} \big[  0 \overset{+}{\longleftrightarrow} \partial \Lambda_{2 \cdot {\chi_{\mathrm{GD}}}} , \textit{Annulus around ${\chi_{\mathrm{GD}}}$}      , \Lambda_{{\chi_{\mathrm{GD}}}}   \overset{+}{\longleftrightarrow}  + \infty   \big| \mu^{\prime} \big] 
\end{align*}

\begin{align*}    
\gtrsim      \textbf{P}_{\rho} \big[   \textit{1-arm event occurs at the scale $R_1$}       \big] \equiv   \pi^{\mathrm{GD}}_{\rho,1} {\tiny \big( R_1 \big)}              \end{align*} 

\begin{align*}
\gtrsim      \pi^{\mathrm{GD}}_{1} {\tiny \big( \chi_{\mathrm{GD}}  \big)}  \gtrsim    1              , 
\end{align*}  

\begin{align*}
(3.3.2.1.1) 
\lesssim     \pi^{\mathrm{GD}}_{1} {\tiny \big( \chi_{\mathrm{GD}}  \big)}       \lesssim   1        ,
\end{align*}

}

\noindent corresponding to the first collection of relations; 

{\small

\begin{align*}
   \left\{\!\begin{array}{ll@{}>{{}}l}
        \textbf{P}_{\rho_1} {\tiny \big[} 0 \overset{+}{\longleftrightarrow} R_2  \big| \mu^{\prime}  {\tiny \big]}  \big/  G_6 {\tiny \big( }  \rho_1 , R_1 , R_2 , R_3  {\tiny \big)}   , \\ \\  \textbf{P}_{\rho_2} {\tiny \big[} 0 \overset{+}{\longleftrightarrow} R_2  \big| \mu^{\prime}  {\tiny \big]}  \big/         G_7 {\tiny \big( }  \rho_2 , R_1 , R_2 , R_3  {\tiny \big)}             , \\ \\     \textbf{P}_{\rho^{\prime}} {\tiny \big[} 0 \overset{+}{\longleftrightarrow} R_2  \big| \mu^{\prime} {\tiny \big]} \big/   G_8 {\tiny \big( }  \rho^{\prime} , R_1 , R_2 , R_3  {\tiny \big)}      ,  \\   \\          \textbf{P}_{\rho_3} {\tiny \big[} 0 \overset{+}{\longleftrightarrow} R_2 \big| \mu^{\prime}   {\tiny \big]}  \big/   G_9 {\tiny \big( }  \rho_3 , R_1 , R_2 , R_3  {\tiny \big)}    , \\     \\        \textbf{P}_{\rho_4} {\tiny \big[} 0 \overset{+}{\longleftrightarrow} R_2  \big| \mu^{\prime}  {\tiny \big]}  \big/  G_{10} {\tiny \big( }  \rho_4 , R_1 , R_2 , R_3  {\tiny \big)}    ,  
\end{array}\right. \textit{for $\chi_{\mathrm{GD}} \leq R_2 < L_{\mathrm{GD}}$}   \asymp  1 , \end{align*} }

\noindent where,

{\small

\begin{align*} 
\left\{\!\begin{array}{ll@{}>{{}}l}
         G_6 {\tiny \big( }  \rho_1 , R_1 , R_2 , R_3  {\tiny \big)}     \equiv  \pi^{\mathrm{GD}}_{\rho_1,1}     {\tiny \big( {L_{\mathrm{GD}}} \big/ \chi_{\mathrm{GD}}     \big)}  , \\  \\  G_7 {\tiny \big( }  \rho_2  , R_1 , R_2 , R_3  {\tiny \big)}    \equiv  \pi^{\mathrm{GD}}_{\rho_2,1} {\tiny \big( {L_{\mathrm{GD}}} \big/ \chi_{\mathrm{GD}}       \big)}           , \\  \\     G_8 {\tiny \big( }  \rho^{\prime} , R_1 , R_2 , R_3  {\tiny \big)}   \equiv\pi^{\mathrm{GD}}_{\rho^{\prime},1}    {\tiny \big( {L_{\mathrm{GD}}}  \big/ \chi_{\mathrm{GD}}     \big)}      , \\    \\  G_9 {\tiny \big( }  \rho_3 , R_1 , R_2 , R_3  {\tiny \big)}    \equiv \pi^{\mathrm{GD}}_{\rho_3,1}  {\tiny \big( {L_{\mathrm{GD}}} \big/ \chi_{\mathrm{GD}}      \big)}        ,  \\  \\   G_{10} {\tiny \big( }  \rho_4  , R_1 , R_2 , R_3  {\tiny \big)}     \equiv \pi^{\mathrm{GD}}_{\rho_4,1}          {\tiny \big( {L_{\mathrm{GD}}} \big/ \chi_{\mathrm{GD}}      \big)}             ,       
\end{array}\right. 
\end{align*}

\begin{align*}
 \textit{for $\chi_{\mathrm{GD}} \leq R_2 < L_{\mathrm{GD}}$}  , \\ \\ \tag{3.3.2.1.2} 
 \end{align*} 

\noindent from which one has that,

{\small

\begin{align*}
(3.3.2.1.2)  \gtrsim \textbf{P}_{\rho} \big[  0 \overset{+}{\longleftrightarrow} \partial \Lambda_{2 \cdot L_{\mathrm{GD}}} , \textit{Annulus around $ L_{\mathrm{GD}}$}      , \Lambda_{ L_{\mathrm{GD}}}   \overset{+}{\longleftrightarrow}  + \infty   \big| \mu^{\prime} \big] 
\end{align*}

\begin{align*}     \gtrsim      \textbf{P}_{\rho} \big[   \textit{1-arm event occurs at the scale $R_2$}       \big] \equiv   \pi^{\mathrm{GD}}_{\rho,1} {\tiny \big( R_2 \big)}                
\end{align*} 

\begin{align*}
\gtrsim     \pi^{\mathrm{GD}}_{1} {\tiny \big( \chi_{\mathrm{GD}} \cdot L_{\mathrm{GD}}  \big)}           \gtrsim   1     , 
\end{align*}  

\begin{align*}
(3.3.2.1.2) \lesssim      \pi^{\mathrm{GD}}_{1} {\tiny \big( \chi_{\mathrm{GD}} \cdot L_{\mathrm{GD}}  \big)}                \lesssim 1    ,
\end{align*}

}

\noindent corresponding to the second collection of relations;

\begin{align*}
   \left\{\!\begin{array}{ll@{}>{{}}l}
         \textbf{P}_{\rho_1} {\tiny \big[} 0 \overset{+}{\longleftrightarrow} R_3 \big| \mu^{\prime}    {\tiny \big]} \big/     G_{11} {\tiny \big( }  \rho_1 , R_1 , R_2 , R_3  {\tiny \big)}  , \\   \\  \textbf{P}_{\rho_2} {\tiny \big[} 0 \overset{+}{\longleftrightarrow} R_3  \big| \mu^{\prime}    {\tiny \big]}  \big/      G_{12} {\tiny \big( }  \rho_2 , R_1 , R_2 , R_3  {\tiny \big)}            , \\   \\  \textbf{P}_{\rho^{\prime}} {\tiny \big[} 0 \overset{+}{\longleftrightarrow} R_3  \big| \mu^{\prime}  {\tiny \big]} \big/       G_{13} {\tiny \big( }  \rho^{\prime} , R_1 , R_2 , R_3  {\tiny \big)}      ,  \\    \\            \textbf{P}_{\rho_3} {\tiny \big[} 0 \overset{+}{\longleftrightarrow} R_3  \big| \mu^{\prime}   {\tiny \big]}  \big/ G_{14} {\tiny \big( }  \rho_3 , R_1 , R_2 , R_3  {\tiny \big)}      , \\   \\              \textbf{P}_{\rho_4} {\tiny \big[} 0 \overset{+}{\longleftrightarrow} R_3  \big| \mu^{\prime}  {\tiny \big]}  \big/  G_{15} {\tiny \big( }  \rho_4 , R_1 , R_2 , R_3  {\tiny \big)}     ,  
\end{array}\right. \textit{for $R_3 \geq L_{\mathrm{GD}}$}   \asymp 1 ,  \end{align*}
 
 }
 
 \noindent where,

 {\small 
 
 \begin{align*} \left\{\!\begin{array}{ll@{}>{{}}l}
                G_{11} {\tiny \big( }  \rho_1 , R_1 , R_2 , R_3  {\tiny \big)}    \equiv    \pi^{\mathrm{GD}}_{\rho_1,1}   {\tiny \big( \chi_{\mathrm{GD}}    \cdot   {L_{\mathrm{GD}}} \big)}  , \\  \\    G_{12} {\tiny \big( }  \rho_2  , R_1 , R_2 , R_3  {\tiny \big)}  \equiv \pi^{\mathrm{GD}}_{\rho_2,1}  {\tiny \big( \chi_{\mathrm{GD}}    \cdot {L_{\mathrm{GD}}}   \big)}           , \\    \\   G_{13} {\tiny \big( }  \rho^{\prime} , R_1 , R_2 , R_3  {\tiny \big)}  \equiv   \pi^{\mathrm{GD}}_{\rho^{\prime},1 }   {\tiny \big( \chi_{\mathrm{GD}}    \cdot   {L_{\mathrm{GD}}}  \big)}      , \\   \\   G_{14} {\tiny \big( }  \rho_3 , R_1 , R_2 , R_3  {\tiny \big)}     \equiv  \pi^{\mathrm{GD}}_{\rho_3,1 } {\tiny \big( \chi_{\mathrm{GD}}    \cdot    {L_{\mathrm{GD}}}  \big)}        ,  \\    \\     G_{15} {\tiny \big( }  \rho_4  , R_1 , R_2 , R_3  {\tiny \big)}  \equiv      \pi^{\mathrm{GD}}_{\rho_4 , 1 }   {\tiny \big( \chi_{\mathrm{GD}}    \cdot   {L_{\mathrm{GD}}}   \big)}             ,         
\end{array}\right.  \textit{for $R_3 \geq L_{\mathrm{GD}}$} , \\ \\ \tag{3.3.2.1.3}  \end{align*}

}

\noindent from which one has that,

{\small

\begin{align*}
(3.3.2.1.3)  \gtrsim \textbf{P}_{\rho} \big[  0 \overset{+}{\longleftrightarrow} \partial \Lambda_{2 \cdot \chi_{\mathrm{GD}} \cdot L_{\mathrm{GD}}} , \textit{Annulus around $ \chi_{\mathrm{GD}} \cdot  L_{\mathrm{GD}}$}      , \Lambda_{ \chi_{\mathrm{GD}} \cdot  L_{\mathrm{GD}}}   \overset{+}{\longleftrightarrow}  + \infty   \big| \mu^{\prime} \big]  
\end{align*}

\begin{align*}     \gtrsim     \textbf{P}_{\rho} \big[   \textit{1-arm event occurs at the scale $R_3$}       \big] \equiv   \pi^{\mathrm{GD}}_{\rho} {\tiny \big( R_3 \big)}                  
\end{align*} 

\begin{align*}
\gtrsim  \pi^{\mathrm{GD}}_{\rho} {\tiny \big( L_{\mathrm{GD}}  \cdot \chi_{\mathrm{GD}}  \big)}              \gtrsim  1     , 
\end{align*}  

\begin{align*}
(3.3.2.1.3) \lesssim     \pi^{\mathrm{GD}}_{\rho} {\tiny \big( L_{\mathrm{GD}}  \cdot \chi_{\mathrm{GD}}  \big)}                  \lesssim  1        ,
\end{align*}  

}

\noindent corresponding to the third collection of relations, from which we conclude the argument. \boxed{}

\subsection{Theorem \textit{3.3.1.3} (scaling relations corresponding to infinite connected components, the susceptibility and mixing rate across various length and time scales)}

\noindent \textit{Proof of Theorem 3.3.1.3}. It suffices to demonstrate that there exists constants for which,

{\small

\begin{align*}
          \left\{\!\begin{array}{ll@{}>{{}}l}
   \textbf{P}_T {\tiny \big[} 0 \overset{+}{\longleftrightarrow} + \infty {\tiny \big]}     \big/     F_{2,1} {\tiny \big(} T , R_1 , R_2 , R_3 {\tiny \big) }      , \\   \\        \textbf{P}_{T^{\prime}}  {\tiny \big[} 0 \overset{+}{\longleftrightarrow} + \infty {\tiny \big]}    \big/   F_{3,1} {\tiny \big(} T^{\prime} , R_1 , R_2 , R_3 {\tiny \big) }    , \\  \\  \textbf{P}_{t_c}  {\tiny \big[} 0 \overset{+}{\longleftrightarrow} + \infty {\tiny \big]}  \big/   F_{4,1} {\tiny \big(} t_c , R_1 , R_2 , R_3 {\tiny \big) }     , \\ \\  \textbf{P}_{T^{\prime\prime}}  {\tiny \big[} 0 \overset{+}{\longleftrightarrow} + \infty {\tiny \big]}     \big/     F_{5,1} {\tiny \big(} T^{\prime\prime} , R_1 , R_2 , R_3 {\tiny \big) }    ,  \\  \\ \textbf{P}_{T^{\prime\prime\prime}}  {\tiny \big[} 0 \overset{+}{\longleftrightarrow} + \infty {\tiny \big]}     \big/     F_{6,1} {\tiny \big(} T^{\prime\prime\prime} , R_1 , R_2 , R_3 {\tiny \big) }        ,   
\end{array}\right.  \textit{ for $\underline{\chi}  <  R_2 \leq \textbf{L}$}    \asymp  1  , \end{align*} }

  \noindent where,

  {\small \begin{align*} \left\{\!\begin{array}{ll@{}>{{}}l}
       F_{2,1} {\tiny \big(} T , R_1 , R_2 , R_3 {\tiny \big) }    \equiv  \pi^{\mathrm{EP}}_{T,1 }   {\tiny \big(} \textbf{L} \big/ \underline{\chi}  {\tiny \big)}  , \\   \\       F_{3,1} {\tiny \big(} T^{\prime} , R_1 , R_2 , R_3 {\tiny \big) }      \equiv   \pi^{\mathrm{EP}}_{T^{\prime} , 1}  {\tiny \big(} \textbf{L} \big/ \underline{\chi}   {\tiny \big)}         , \\     \\       F_{4,1} {\tiny \big(} t_c  , R_1 , R_2 , R_3 {\tiny \big) }      \equiv  \pi^{\mathrm{EP}}_{ t_c  , 1 }    {\tiny \big(} \textbf{L}  \big/ \underline{\chi}  {\tiny \big)}    , \\  \\       F_{5,1} {\tiny \big(} T^{\prime\prime} , R_1 , R_2 , R_3 {\tiny \big) }     \equiv    \pi^{\mathrm{EP}}_{T^{\prime\prime} , 1 }  {\tiny \big(} \textbf{L}  \big/ \underline{\chi}  {\tiny \big)}        ,  \\     \\     F_{6,1} {\tiny \big(} T^{\prime\prime\prime} , R_1 , R_2 , R_3 {\tiny \big) }           \equiv  \pi^{\mathrm{EP}}_{T^{\prime\prime\prime} , 1 }      {\tiny \big(} \textbf{L}  \big/ \underline{\chi}   {\tiny \big)}             ,         
\end{array}\right.  \textit{ for $\underline{\chi}  <  R_2 \leq \textbf{L}$}    , \\ \\ \tag{3.3.1.3.1}
\end{align*}

}

\noindent from which one has that,

{\small

\begin{align*}
(3.3.1.3.1) \gtrsim \textbf{P}_t \big[  0 \overset{+}{\longleftrightarrow} \partial \Lambda_{2 \cdot \textbf{L}} , \textit{Annulus around $\textbf{L}$}      , \Lambda_{\textbf{L}}   \overset{+}{\longleftrightarrow}  + \infty   \big| \mu^{\prime} \big] 
\end{align*}

\begin{align*}     \gtrsim   \underset{R_1 \longrightarrow + \infty}{\mathrm{lim}}    \textbf{P}_{t} \big[   \textit{1-arm event occurs at the scale $R_1$}       \big] \equiv   \underset{R_1 \longrightarrow + \infty}{\mathrm{lim}}    \pi^{\mathrm{EP}}_{t,1 } {\tiny \big( R_1 \big)}              \end{align*} 

\begin{align*}
                \gtrsim      \pi^{\mathrm{EP}}_{t } {\tiny \big(} \textbf{L} \big/ \underline{\chi}  {\tiny \big)}          \gtrsim       1       , 
\end{align*}

\begin{align*}
(3.3.1.3.1) \lesssim  \pi^{\mathrm{EP}}_{t } {\tiny \big(} \textbf{L} \big/ \underline{\chi}  {\tiny \big)}   \lesssim  1        ,
\end{align*}

}

\noindent corresponding to the first collection of relations;

{\small

\begin{align*}
      \left\{\!\begin{array}{ll@{}>{{}}l}
       \chi_T \big/   F_{2,2} {\tiny \big(} T , R_1 , R_2 , R_3 {\tiny \big) }      , \\ \\  \chi_{T^{\prime}} \big/  F_{3,2} {\tiny \big(} T^{\prime} , R_1 , R_2 , R_3 {\tiny \big) }       , \\ \\ \chi_{t_c}  \big/ F_{4,2} {\tiny \big(} t_c , R_1 , R_2 , R_3 {\tiny \big) }     , \\  \\ \chi_{T^{\prime\prime}} \big/  F_{5,2} {\tiny \big(} T^{\prime\prime} , R_1 , R_2 , R_3 {\tiny \big) }   ,  \\ \\ \chi_{T^{\prime\prime\prime}}  \big/  F_{6,2} {\tiny \big(} T^{\prime\prime\prime} , R_1 , R_2 , R_3 {\tiny \big) }       ,   
\end{array}\right.  \textit{ for $\underline{\chi}  <  R_2 \leq \textbf{L}$}    \asymp  1 , \end{align*}}

 \noindent where,

 {\small

 \begin{align*} \left\{\!\begin{array}{ll@{}>{{}}l}
          F_{2,2} {\tiny \big(} T , R_1 , R_2 , R_3 {\tiny \big) }       \equiv    {\tiny \big(}  \textbf{L} \big/  \underline{\chi}    {\tiny \big)}^2          \cdot \mathrm{Var}_{T}  \big[    x , \mathscr{C} {\tiny \big(} \textit{distance corresponding to $\textbf{L}$} {\tiny \big)}  {\tiny \big| \mu^{\prime}     }                         \big] \\ \times \mathrm{Var}_{T}    \big[    x , \mathscr{C} {\tiny \big(} \textit{distance corresponding to $\underline{\chi}$} {\tiny \big)}  {\tiny \big| \mu^{\prime}     }                         \big]^{-1}                      \\   \\       F_{3,2} {\tiny \big(} T^{\prime} , R_1 , R_2 , R_3 {\tiny \big) }       \equiv {\tiny \big(}  \textbf{L} \big/  \underline{\chi}    {\tiny \big)}^2          \cdot \mathrm{Var}_{T^{\prime}}  \big[    x , \mathscr{C} {\tiny \big(} \textit{distance corresponding to $\textbf{L}$} {\tiny \big)}  {\tiny \big| \mu^{\prime}     }                         \big] \\ \times \mathrm{Var}_{T^{\prime}}    \big[    x , \mathscr{C} {\tiny \big(} \textit{distance corresponding to $\underline{\chi}$} {\tiny \big)}  {\tiny \big| \mu^{\prime}     }                         \big]^{-1}                      , \\     \\    F_{4,2} {\tiny \big(} t_c  , R_1 , R_2 , R_3 {\tiny \big) }       \equiv   {\tiny \big(}  \textbf{L} \big/  \underline{\chi}    {\tiny \big)}^2          \cdot \mathrm{Var}_{t_c }  \big[    x , \mathscr{C} {\tiny \big(} \textit{distance corresponding to $\textbf{L}$} {\tiny \big)}  {\tiny \big| \mu^{\prime}     }                         \big] \\ \times \mathrm{Var}_{t_c }    \big[    x , \mathscr{C} {\tiny \big(} \textit{distance corresponding to $\underline{\chi}$} {\tiny \big)}  {\tiny \big| \mu^{\prime}     }                         \big]^{-1}           ,         ,    \\  \\    F_{5,2} {\tiny \big(} T^{\prime\prime} , R_1 , R_2 , R_3 {\tiny \big) }       \equiv   {\tiny \big(}  \textbf{L} \big/  \underline{\chi}    {\tiny \big)}^2          \cdot \mathrm{Var}_{T^{\prime\prime}}  \big[    x , \mathscr{C} {\tiny \big(} \textit{distance corresponding to $\textbf{L}$} {\tiny \big)}  {\tiny \big| \mu^{\prime}     }                         \big] \\ \times \mathrm{Var}_{T^{\prime\prime}}    \big[    x , \mathscr{C} {\tiny \big(} \textit{distance corresponding to $\underline{\chi}$} {\tiny \big)}  {\tiny \big| \mu^{\prime}     }                         \big]^{-1}              ,  \\     \\    F_{6,2} {\tiny \big(} T^{\prime\prime\prime} , R_1 , R_2 , R_3 {\tiny \big) }      \equiv      {\tiny \big(}  \textbf{L} \big/  \underline{\chi}    {\tiny \big)}^2          \cdot \mathrm{Var}_{T^{\prime\prime\prime}}  \big[    x , \mathscr{C} {\tiny \big(} \textit{distance corresponding to $\textbf{L}$} {\tiny \big)}  {\tiny \big| \mu^{\prime}     }                         \big] \\ \times \mathrm{Var}_{T^{\prime\prime\prime}}    \big[    x , \mathscr{C} {\tiny \big(} \textit{distance corresponding to $\underline{\chi}$} {\tiny \big)}  {\tiny \big| \mu^{\prime}     }                         \big]^{-1}           ,      
\end{array}\right. \end{align*}

\begin{align*} \textit{ for $\underline{\chi}  <  R_2 \leq \textbf{L}$}     , \\ \\ \tag{3.3.1.3.2} 
\end{align*}

}

\noindent from which one has that,

{\small

\begin{align*}
(3.3.1.3.2) \gtrsim    \underset{x,x_1 \in V ( \textbf{Z}^2 ) , x > x_1}{\sum}  \textbf{P}_t \big[       \big\{    0 \overset{+}{\longleftrightarrow} x    , 0 \overset{+}{\not\longleftrightarrow} + \infty             \big\} \text{ } \textit{at $t$}   {\tiny \big| \mu^{\prime}     }                         \big]    \big/  \textbf{P}_{t^{\prime}} \big[                   \big\{    0 \overset{+}{\longleftrightarrow} x_1    , 0 \\  \overset{+}{\not\longleftrightarrow} + \infty             \big\} \text{ } \textit{at $t^{\prime}$}     {\tiny \big| \mu^{\prime}     }       \big]   \\ \equiv     \underset{x,x_1 \in V ( \textbf{Z}^2 ) , x > x_1}{\sum}  \mathrm{Inf}_t  \big[    x , \mathscr{C} {\tiny \big(} \textit{distance corresponding to $\rho_c$} {\tiny \big)}  {\tiny \big| \mu^{\prime}     }                         \big]    \big/  \mathrm{Inf}_{t^{\prime}} \big[                   x_1 , \\    \mathscr{C} {\tiny \big(} \textit{distance corresponding to $\rho$} {\tiny \big)} ,    {\tiny \big| \mu^{\prime}     }       \big]        \\  \overset{(\mathrm{OSSS}), \text{ }  \textbf{Definition} \text{ } \textit{31}}{\gtrsim}    \underset{x,x_1 \in V ( \textbf{Z}^2 ) , x > x_1}{\sum}  \mathrm{Var}_t  \big[    x , \mathscr{C} {\tiny \big(} \textit{distance corresponding to $\rho_c$} {\tiny \big)}  {\tiny \big| \mu^{\prime}     }                         \big]  \\   \big/  \mathrm{Var}_{t^{\prime}} \big[                   x_1 ,     \mathscr{C} {\tiny \big(} \textit{distance corresponding to $\rho$} {\tiny \big)} ,    {\tiny \big| \mu^{\prime}     }       \big]   \end{align*}

 \begin{align*} \gtrsim  \underset{x>x_1}{\mathrm{sup}}   \bigg\{   \mathrm{Var}_t  \big[    x , \mathscr{C} {\tiny \big(} \textit{distance corresponding to $\rho_c$} {\tiny \big)}  {\tiny \big| \mu^{\prime}     }                         \big]       ,     \mathrm{Var}_{t^{\prime}} \big[                   x_1 ,     \mathscr{C} {\tiny \big(} \textit{distance cor-} \\ \textit{responding to $\rho$} {\tiny \big)} ,    {\tiny \big| \mu^{\prime}     }       \big]     \bigg\}     ,
\end{align*}

 \begin{align*}  \gtrsim     \mathrm{Var}_t  \big[    x , \mathscr{C} {\tiny \big(} \textit{distance corresponding to $\rho_c$} {\tiny \big)}  {\tiny \big| \mu^{\prime}     }                         \big]   \cdot     \mathrm{Var}_{t^{\prime}} \big[                   x_1 ,     \mathscr{C} {\tiny \big(} \textit{distance cor-} \\ \textit{responding to $\rho$} {\tiny \big)} ,    {\tiny \big| \mu^{\prime}     }       \big]               , 
\end{align*}

 \begin{align*}  \gtrsim                            {\tiny \big(}  \textbf{L} \big/  \underline{\chi}    {\tiny \big)}^2          \cdot \mathrm{Var}_t  \big[    x , \mathscr{C} {\tiny \big(} \textit{distance corresponding to $\rho_c$} {\tiny \big)}  {\tiny \big| \mu^{\prime}     }                         \big]  \\  \times     \mathrm{Var}_{t^{\prime}} \big[                   x_1 ,     \mathscr{C} {\tiny \big(} \textit{distance corresponding to $\rho$} {\tiny \big)} ,    {\tiny \big| \mu^{\prime}     }       \big]             \end{align*}

 \begin{align*}  \gtrsim                         {\tiny \big(}  \textbf{L} \big/  \underline{\chi}    {\tiny \big)}^2          \cdot \mathrm{Var}_t  \big[    x , \mathscr{C} {\tiny \big(} \textit{distance corresponding to $\textbf{L}$} {\tiny \big)}  {\tiny \big| \mu^{\prime}     }                         \big] \\ \times \mathrm{Var}_t  \big[    x , \mathscr{C} {\tiny \big(} \textit{distance corresponding to $\underline{\chi}$} {\tiny \big)}  {\tiny \big| \mu^{\prime}     }                         \big]^{-1}     ,       \end{align*}

\begin{align*}
(3.3.1.3.2) \lesssim   \textbf{P}_t \big[  \textit{the site $x$ is $t$-pivotal}    \big| \mu^{\prime}   \big] \overset{(\mathrm{OSSS}), \text{ }  \textbf{Definition} \text{ } \textit{31}}{\lesssim }     \mathrm{Inf}_t \big[       x , \mathscr{C} \big( \textit{at distance } \textbf{L} \big) \big| \mu^{\prime}   \big]      \\      \equiv    \mathrm{Inf}_t \big[       x , \mathscr{C} \big( \textbf{L} \big) \big| \mu^{\prime}   \big]   \lesssim         {\tiny \big(}  \textbf{L} \big/ \underline{\chi} {\tiny \big)}^{-2} \cdot      \mathrm{Var}_t  \big[    x , \mathscr{C} {\tiny \big(} \textit{distance corresponding to $\textbf{L}$} {\tiny \big)}  {\tiny \big| \mu^{\prime}     }                         \big]          ,
\end{align*}

}

\noindent corresponding to the second collection of relations;

{\small

\begin{align*}
      \left\{\!\begin{array}{ll@{}>{{}}l}
      \Delta_{T} {\tiny \big(}  R_1 , R_2 , R_3 {\tiny \big) }   \big/  F_{2,3} {\tiny \big(} T , R_1 , R_2 , R_3 {\tiny \big) }    , \\ \\  \Delta_{T^{\prime}} {\tiny \big(}  R_1 , R_2 , R_3 {\tiny \big) } \big/    F_{3,3} {\tiny \big(} T^{\prime} , R_1 , R_2 , R_3 {\tiny \big) }         , \\ \\ \Delta_{t_c } {\tiny \big(}  R_1 , R_2 , R_3 {\tiny \big) } \big/ F_{4,3} {\tiny \big(} t_c , R_1 , R_2 , R_3 {\tiny \big) }     , \\ \\  \Delta_{T^{\prime\prime}} {\tiny \big(}  R_1 , R_2 , R_3 {\tiny \big) }  \big/    F_{5,3} {\tiny \big(} T^{\prime\prime} , R_1 , R_2 , R_3 {\tiny \big) }  ,  \\ \\ \Delta_{T^{\prime\prime\prime}} {\tiny \big(}  R_1 , R_2 , R_3 {\tiny \big) } \big/  F_{6,3} {\tiny \big(} T^{\prime\prime\prime} , R_1 , R_2 , R_3 {\tiny \big) }    ,   
\end{array}\right.  \textit{ for $\underline{\chi}  <  R_2 \leq \textbf{L}$}   \asymp  1  , \end{align*}}

 \noindent where, 
 
 {\small

 \begin{align*} 
    \left\{\!\begin{array}{ll@{}>{{}}l}
         F_{2,3} {\tiny \big(} T , R_1 , R_2 , R_3 {\tiny \big) }  \equiv   \big\{ \textbf{L}  \big/ \underline{\chi}  \big\}^{-2} \cdot                   \textbf{P}_{T  } \big[    \textit{$\mathscr{C} \big( \textbf{L}  \big/ \underline{\chi}   \big) $}           {\tiny \big| \mu^{\prime} }  \big]      ,    \\   \\   F_{3,3} {\tiny \big(} T^{\prime} , R_1 , R_2 , R_3 {\tiny \big) }  \equiv    \big\{ \textbf{L}  \big/ \underline{\chi}   \big\}^{-2} \cdot                   \textbf{P}_{T^{\prime}  } \big[    \textit{$\mathscr{C} \big( \textbf{L}  \big/ \underline{\chi}   \big) $}           {\tiny \big| \mu^{\prime} }  \big]         , \\     \\   F_{4,3} {\tiny \big(} t_c  , R_1 , R_2 , R_3 {\tiny \big) }  \equiv     \big\{ \textbf{L}  \big/ \underline{\chi}   \big\}^{-2} \cdot                   \textbf{P}_{t_c  } \big[    \textit{$\mathscr{C} \big( \textbf{L}  \big/ \underline{\chi}  \big) $}           {\tiny \big| \mu^{\prime} }  \big]              ,       \\  \\   F_{5 ,3} {\tiny \big(} T^{\prime\prime} , R_1 , R_2 , R_3 {\tiny \big) }  \equiv     \big\{ \textbf{L}  \big/ \underline{\chi}  \big\}^{-2} \cdot                   \textbf{P}_{T^{\prime\prime}  } \big[    \textit{$\mathscr{C} \big( \textbf{L}  \big/ \underline{\chi}   \big) $}           {\tiny \big| \mu^{\prime} }  \big]        ,  \\     \\     F_{6,3} {\tiny \big(} T^{\prime\prime\prime} , R_1 , R_2 , R_3 {\tiny \big) }  \equiv      \big\{ \textbf{L}  \big/ \underline{\chi}  \big\}^{-2} \cdot                   \textbf{P}_{T^{\prime\prime\prime}  } \big[    \textit{ $\mathscr{C} \big(\textbf{L}  \big/ \underline{\chi}  \big)$}           {\tiny \big| \mu^{\prime} }  \big]    ,  
\end{array}\right. \textit{ for $\underline{\chi}  <  R_2 \leq \textbf{L}$}    ,  \\ \\ \tag{3.3.1.3.3}  
\end{align*}

}

\noindent from which one has that,

{\small

\begin{align*}
(3.3.1.3.3)  \gtrsim   \int_0^{t} \int_{\rho_c}^{\rho_0}  \big\{  \textbf{P}_{t } \big[    \textit{Crossing corresponding to $\rho$}           {\tiny \big| \mu^{\prime} }  \big]  -  \textbf{P}_{t } \big[    \textit{Crossing corresponding to $\rho_c$}           {\tiny \big| \mu^{\prime} }  \big] \big\} \\  \equiv    \int_0^{t} \int_{\rho_c}^{\rho}  \Delta^{\mathrm{EP}}_t  {\tiny \big( R \big)}      \\ \gtrsim   \int_0^{t} \int_{\rho_c}^{\rho}  \big\{  \textbf{P}_{t } \big[    \textit{Crossing corresponding to $\rho_0$}           {\tiny \big| \mu^{\prime} }  \big]  -  \textbf{P}_{t } \big[    \textit{Crossing corresponding to $\rho_c$}           {\tiny \big| \mu^{\prime} }  \big] \big\} \\  \equiv    \int_0^{t} \int_{\rho_c}^{\rho}  \Delta^{\mathrm{EP}}_t  {\tiny \big( R \big)}  \\ \gtrsim           \int_0^{t} \int_{\rho_c}^{\rho}   \textbf{P}_{t } \big[    \textit{Crossing corresponding to $\rho_0$}           {\tiny \big| \mu^{\prime} }  \big]  -  \textbf{P}_{t_c  } \big[    \textit{Crossing corresponding to $\rho_c$}           {\tiny \big| \mu^{\prime} }  \big] \\ \gtrsim               \big\{\textbf{L}  \big/ \underline{\chi}   \big\}^{-2} \cdot                   \textbf{P}_{t_c  } \big[    \textit{Crossing at the distance $\textbf{L}  \big/ \underline{\chi} $}           {\tiny \big| \mu^{\prime} }  \big]                                                                 ,
\end{align*}

\begin{align*}
(3.3.1.3.3) \lesssim      \textbf{P}_{t } \big[    \textit{Crossing corresponding to $\rho$}           {\tiny \big| \mu^{\prime} }  \big]  -  \textbf{P}_{t } \big[    \textit{Crossing corresponding to $\rho_c$}           {\tiny \big| \mu^{\prime} }  \big] \\         \lesssim  \textbf{P}_{t  } \big[    \textit{Crossing corresponding to $\rho$}           {\tiny \big| \mu^{\prime} }  \big]  -  \textbf{P}_{t } \big[    \textit{Crossing corresponding to $\rho_0$}           {\tiny \big| \mu^{\prime} }  \big] \\      \lesssim   \textbf{P}_{t  } \big[    \textit{Crossing corresponding to $\rho$}           {\tiny \big| \mu^{\prime} }  \big]  \\ \lesssim     \big\{\textbf{L}  \big/ \underline{\chi}   \big\}^{-2} \cdot                   \textbf{P}_{t_c  } \big[    \textit{Crossing at the distance $\textbf{L}  \big/ \underline{\chi} $}           {\tiny \big| \mu^{\prime} }  \big]                                                                           ,
\end{align*}

}

\noindent corresponding to the third collection of relations, from which we conclude the argument. \boxed{}

\subsection{Corollary \textit{3.3.2.2} (scaling relations corresponding to the size of a cluster and the susceptibility)}

\noindent \textit{Proof of Corollary 3.3.2.2}. It suffices to demonstrate that there exists constants for which,

{\small

\begin{align*}
   \left\{\!\begin{array}{ll@{}>{{}}l}
             \textbf{P}_{\rho_1} \big[ \textit{there exists a cluster at scale $R_1$} \big] \big/   G^{\prime}_1 {\tiny \big( }  \rho_1 , R_1 , R_2 , R_3  {\tiny \big)}   , \\ \\          \textbf{P}_{\rho_2} \big[ \textit{there exists a cluster at scale $R_1$} \big] \big/  G^{\prime}_2 {\tiny \big( }  \rho_2 , R_1 , R_2 , R_3  {\tiny \big)}   , \\  \\          \textbf{P}_{\rho^{\prime}} \big[ \textit{there exists a cluster at scale $R_1$} \big] \big/ G^{\prime}_3 {\tiny \big( }  \rho^{\prime} , R_1 , R_2 , R_3  {\tiny \big)}   , \\ \\          \textbf{P}_{\rho_3} \big[ \textit{there exists a cluster at scale $R_1$} \big] \big/   G^{\prime}_4 {\tiny \big( }  \rho_3 , R_1 , R_2 , R_3  {\tiny \big)}     ,  \\   \\                   \textbf{P}_{\rho_4} \big[ \textit{there exists a cluster at scale $R_1$} \big] \big/  G^{\prime}_5 {\tiny \big( }  \rho_4 , R_1 , R_2 , R_3  {\tiny \big)}   ,   
\end{array}\right. \textit{for $1 \leq R_1 < \chi_{\mathrm{GD}}$}  \asymp  1 ,  \end{align*}
 
}

 \noindent where, 
 
 {\small

 \begin{align*} 
 \left\{\!\begin{array}{ll@{}>{{}}l}
         G^{\prime}_1 {\tiny \big( }  \rho_1 , R_1 , R_2 , R_3  {\tiny \big)}    \equiv  \big\{   \chi_{\mathrm{GD}} \big\}^{-2}          \cdot \mathrm{Var}_{\rho_1 } \big[   \mathscr{C} {\tiny \big(}  \chi_{\mathrm{GD}} {\tiny \big)}  {\tiny \big| \mu^{\prime}     }                         \big]      , \\ \\ G^{\prime}_2 {\tiny \big( }  \rho_2  , R_1 , R_2 , R_3  {\tiny \big)}  \equiv  \big\{   \chi_{\mathrm{GD}} \big\}^{-2}          \cdot \mathrm{Var}_{\rho_2 } \big[   \mathscr{C} {\tiny \big(}  \chi_{\mathrm{GD}} {\tiny \big)}  {\tiny \big| \mu^{\prime}     }                         \big]               , \\   \\ G^{\prime}_3 {\tiny \big( }  \rho^{\prime} , R_1 , R_2 , R_3  {\tiny \big)}  \equiv   \big\{   \chi_{\mathrm{GD}} \big\}^{-2}          \cdot \mathrm{Var}_{\rho^{\prime} } \big[   \mathscr{C} {\tiny \big(}  \chi_{\mathrm{GD}} {\tiny \big)}  {\tiny \big| \mu^{\prime}     }                         \big]          , \\   \\   G^{\prime}_4 {\tiny \big( }  \rho_3  , R_1 , R_2 , R_3  {\tiny \big)}  \equiv \big\{   \chi_{\mathrm{GD}} \big\}^{-2}          \cdot \mathrm{Var}_{\rho_3 } \big[   \mathscr{C} {\tiny \big(}  \chi_{\mathrm{GD}} {\tiny \big)}  {\tiny \big| \mu^{\prime}     }                         \big]           ,  \\    \\   G^{\prime}_5 {\tiny \big( }  \rho_4 , R_1 , R_2 , R_3  {\tiny \big)}       \equiv   \big\{   \chi_{\mathrm{GD}} \big\}^{-2}          \cdot \mathrm{Var}_{\rho_4  } \big[   \mathscr{C} {\tiny \big(}  \chi_{\mathrm{GD}} {\tiny \big)}  {\tiny \big| \mu^{\prime}     }                         \big]          ,  
\end{array}\right. \end{align*}

 \begin{align*} \textit{for $1 \leq R_1 < \chi_{\mathrm{GD}}$} ,  \\ \\ \tag{3.3.2.2.1}    
\end{align*}

\noindent from which one has that,

 {\small
 \begin{align*}
 (3.3.2.2.1) \gtrsim     \underset{x,x_1 \in V ( \textbf{Z}^2 ) , x > x_1}{\sum}  \textbf{P}_{\rho} \big[       \big\{    0 \overset{+}{\longleftrightarrow} x    , 0 \overset{+}{\not\longleftrightarrow} + \infty             \big\} \text{ } \textit{at $t$}   {\tiny \big| \mu^{\prime}     }                         \big]    \big/  \textbf{P}_{\rho_c } \big[                   \big\{    0 \overset{+}{\longleftrightarrow} x_1    , 0 \\  \overset{+}{\not\longleftrightarrow} + \infty             \big\} \text{ } \textit{at $t^{\prime}$}     {\tiny \big| \mu^{\prime}     }       \big]   \\ \equiv     \underset{x,x_1 \in V ( \textbf{Z}^2 ) , x > x_1}{\sum}  \mathrm{Inf}_{\rho}  \big[    x , \mathscr{C} {\tiny \big(} \textit{distance corresponding to $\rho_c$} {\tiny \big)}  {\tiny \big| \mu^{\prime}     }                         \big]    \big/  \mathrm{Inf}_{\rho_c} \big[                   x_1 , \\    \mathscr{C} {\tiny \big(} \textit{distance corresponding to $\rho$} {\tiny \big)} ,    {\tiny \big| \mu^{\prime}     }       \big]        \\  \overset{(\mathrm{OSSS}), \text{ }  \textbf{Definition} \text{ } \textit{31}}{\gtrsim}    \underset{x,x_1 \in V ( \textbf{Z}^2 ) , x > x_1}{\sum}  \mathrm{Var}_{\rho}  \big[    x , \mathscr{C} {\tiny \big(} \textit{distance corresponding to $\rho_c$} {\tiny \big)}  {\tiny \big| \mu^{\prime}     }                         \big]  \\   \big/  \mathrm{Var}_{\rho_c } \big[                   x_1 ,     \mathscr{C} {\tiny \big(} \textit{distance corresponding to $\rho$} {\tiny \big)} ,    {\tiny \big| \mu^{\prime}     }       \big]   \end{align*}

 \begin{align*} \gtrsim  \underset{x>x_1}{\mathrm{sup}}   \bigg\{   \mathrm{Var}_{\rho }  \big[    x , \mathscr{C} {\tiny \big(} \textit{distance corresponding to $\rho_c$} {\tiny \big)}  {\tiny \big| \mu^{\prime}     }                         \big]       ,     \mathrm{Var}_{\rho_c } \big[                   x_1 ,     \mathscr{C} {\tiny \big(} \textit{distance cor-} \\ \textit{responding to $\rho$} {\tiny \big)} ,    {\tiny \big| \mu^{\prime}     }       \big]     \bigg\}       \end{align*}

 \begin{align*}  \gtrsim     \mathrm{Var}_t  \big[    x , \mathscr{C} {\tiny \big(} \textit{distance corresponding to $\rho_c$} {\tiny \big)}  {\tiny \big| \mu^{\prime}     }                         \big]   \cdot     \mathrm{Var}_{t^{\prime}} \big[                   x_1 ,     \mathscr{C} {\tiny \big(} \textit{distance cor-} \\ \textit{responding to $\rho$} {\tiny \big)} ,    {\tiny \big| \mu^{\prime}     }       \big]               , 
\end{align*}

 \begin{align*}  \gtrsim                            \big\{   \chi_{\mathrm{GD}} \big\}^{-2}         \cdot \mathrm{Var}_{\rho} \big[    x , \mathscr{C} {\tiny \big(} \textit{distance corresponding to $\rho_c$} {\tiny \big)}  {\tiny \big| \mu^{\prime}     }                         \big]  \\  \times     \mathrm{Var}_{\rho_c } \big[                   x_1 ,     \mathscr{C} {\tiny \big(} \textit{distance corresponding to $\rho$} {\tiny \big)} ,    {\tiny \big| \mu^{\prime}     }       \big]               , 
\end{align*}

 \begin{align*}  \gtrsim                            \big\{   \chi_{\mathrm{GD}} \big\}^{-2}          \cdot \mathrm{Var}_{\rho_c } \big[    x , \mathscr{C} {\tiny \big(} \textit{distance corresponding to $\chi_{\mathrm{GD}}$} {\tiny \big)}  {\tiny \big| \mu^{\prime}     }                         \big]             , 
\end{align*}

    \begin{align*}
 (3.3.2.2.1) \lesssim        \textbf{P}_{\rho} \big[  \textit{the site $x$ is $\rho$-pivotal}    \big| \mu^{\prime}   \big] \overset{(\mathrm{OSSS}), \text{ }  \textbf{Definition} \text{ } \textit{31}}{\lesssim }     \mathrm{Inf}_{\rho} \big[       x , \mathscr{C} \big( \textit{at distance } \chi_{\mathrm{GD}} \big) \big| \mu^{\prime}   \big]      \\      \equiv    \mathrm{Inf}_{\rho} \big[       x , \mathscr{C} \big( \chi_{\mathrm{GD}} \big) \big| \mu^{\prime}   \big]   \lesssim         {\tiny \big( \chi_{\mathrm{GD}} \big)}^{-2} \cdot      \mathrm{Var}_{\rho }  \big[    x , \mathscr{C} {\tiny \big(} \textit{distance corresponding to $\chi_{\mathrm{GD}}$} {\tiny \big)}  {\tiny \big| \mu^{\prime}     }                         \big]         , 
   \end{align*}

   }

\noindent corresponding to the first collection of relations;

\begin{align*}
   \left\{\!\begin{array}{ll@{}>{{}}l}
            \chi_{\rho_1} {\tiny \big(} R_2 {\tiny \big)}  \big/  G^{\prime}_6 {\tiny \big( }  \rho_1 , R_1 , R_2 , R_3  {\tiny \big)}       , \\  \\  \chi_{\rho_2} {\tiny \big(} R_2 {\tiny \big)} \big/    G^{\prime}_7 {\tiny \big( }  \rho_2 , R_1 , R_2 , R_3  {\tiny \big)}  , \\    \\ \chi_{\rho^{\prime}} {\tiny \big(} R_2 {\tiny \big)} \big/  G^{\prime}_8 {\tiny \big( }  \rho^{\prime} , R_1 , R_2 , R_3  {\tiny \big)}   , \\  \\         \chi_{\rho_3} {\tiny \big(} R_2 {\tiny \big)}  \big/  G^{\prime}_9 {\tiny \big( }  \rho_3 , R_1 , R_2 , R_3  {\tiny \big)}    ,  \\    \\                  \chi_{\rho_4} {\tiny \big(} R_2 {\tiny \big)} \big/ G^{\prime}_{10} {\tiny \big( }  \rho_4 , R_1 , R_2 , R_3  {\tiny \big)}     ,   
\end{array}\right. \textit{for $\chi_{\mathrm{GD}} \leq R_2 < L_{\mathrm{GD}}$} \asymp 1  , \end{align*}}

  \noindent where, 
  
  {\small \begin{align*}  \left\{\!\begin{array}{ll@{}>{{}}l}
            G^{\prime}_6 {\tiny \big( }  \rho_1 , R_1 , R_2 , R_3  {\tiny \big)}   \equiv {\tiny \big( {L_{\mathrm{GD}}} \big/ \chi_{\mathrm{GD}}      \big)}             \cdot \mathrm{Var}_{\rho_1} \big[    x , \mathscr{C} {\tiny \big(} \textit{distance corresponding to $L_{\mathrm{GD}} \big/ \chi_{\mathrm{GD}} $} {\tiny \big)}  {\tiny \big| \mu^{\prime}     }                         \big]           \\ \times \mathrm{Var}_{\rho_1} \big[    x , \mathscr{C} {\tiny \big(} \textit{distance corresponding to $L_{\mathrm{GD}} \big/ \chi_{\mathrm{GD}}$} {\tiny \big)}  {\tiny \big| \mu^{\prime}     }                         \big]   , \\  \\      G^{\prime}_7 {\tiny \big( }  \rho_2 , R_1 , R_2 , R_3  {\tiny \big)} \equiv    {\tiny \big( {L_{\mathrm{GD}}} \big/ \chi_{\mathrm{GD}}      \big)}             \cdot \mathrm{Var}_{\rho_2} \big[    x , \mathscr{C} {\tiny \big(} \textit{distance corresponding to $L_{\mathrm{GD}} \big/ \chi_{\mathrm{GD}}$} {\tiny \big)}  {\tiny \big| \mu^{\prime}     }                         \big]           \\ \times \mathrm{Var}_{\rho_2} \big[    x , \mathscr{C} {\tiny \big(} \textit{distance corresponding to $L_{\mathrm{GD}} \big/ \chi_{\mathrm{GD}}$} {\tiny \big)}  {\tiny \big| \mu^{\prime}     }                         \big]      , \\  \\    G^{\prime}_8  {\tiny \big( }  \rho^{\prime} , R_1 , R_2 , R_3  {\tiny \big)}      \equiv     {\tiny \big( {L_{\mathrm{GD}}} \big/ \chi_{\mathrm{GD}}      \big)}             \cdot \mathrm{Var}_{\rho^{\prime}} \big[    x , \mathscr{C} {\tiny \big(} \textit{distance corresponding to $L_{\mathrm{GD}} \big/ \chi_{\mathrm{GD}} $} {\tiny \big)}  {\tiny \big| \mu^{\prime}     }                         \big]           \\ \times \mathrm{Var}_{\rho^{\prime}} \big[    x , \mathscr{C} {\tiny \big(} \textit{distance corresponding to $L_{\mathrm{GD}} \big/ \chi_{\mathrm{GD}} $} {\tiny \big)}  {\tiny \big| \mu^{\prime}     }                         \big]   , \\    \\    G^{\prime}_9 {\tiny \big( }  \rho_3  , R_1 , R_2 , R_3  {\tiny \big)}   \equiv    {\tiny \big( {L_{\mathrm{GD}}} \big/ \chi_{\mathrm{GD}}      \big)}             \cdot \mathrm{Var}_{\rho_3} \big[    x , \mathscr{C} {\tiny \big(} \textit{distance corresponding to $L_{\mathrm{GD}} \big/ \chi_{\mathrm{GD}} $} {\tiny \big)}  {\tiny \big| \mu^{\prime}     }                         \big]           \\ \times \mathrm{Var}_{\rho_3} \big[    x , \mathscr{C} {\tiny \big(} \textit{distance corresponding to $L_{\mathrm{GD}} \big/ \chi_{\mathrm{GD}} $} {\tiny \big)}  {\tiny \big| \mu^{\prime}     }                         \big]     ,  \\  \\        G^{\prime}_{10} {\tiny \big( }  \rho_4  , R_1 , R_2 , R_3  {\tiny \big)}    \equiv        {\tiny \big( {L_{\mathrm{GD}}} \big/ \chi_{\mathrm{GD}}      \big)}             \cdot \mathrm{Var}_{\rho_4} \big[    x , \mathscr{C} {\tiny \big(} \textit{distance corresponding to $L_{\mathrm{GD}} \big/ \chi_{\mathrm{GD}} $} {\tiny \big)}  {\tiny \big| \mu^{\prime}     }                         \big]           \\ \times \mathrm{Var}_{\rho_4} \big[    x , \mathscr{C} {\tiny \big(} \textit{distance corresponding to $L_{\mathrm{GD}} \big/ \chi_{\mathrm{GD}} $} {\tiny \big)}  {\tiny \big| \mu^{\prime}     }                         \big]        ,           
\end{array}\right. \end{align*}

 \begin{align*} \textit{for $\chi_{\mathrm{GD}} \leq R_2 < L_{\mathrm{GD}}$}   , \\ \\ \tag{3.3.2.2.2}
\end{align*}

\noindent from which one has that,

 {\small
 \begin{align*}
 (3.3.2.2.2) \gtrsim     \underset{x,x_1 \in V ( \textbf{Z}^2 ) , x > x_1}{\sum}  \textbf{P}_{\rho} \big[       \big\{    0 \overset{+}{\longleftrightarrow} x    , 0 \overset{+}{\not\longleftrightarrow} + \infty             \big\} \text{ } \textit{at $t$}   {\tiny \big| \mu^{\prime}     }                         \big]    \big/  \textbf{P}_{\rho_c } \big[                   \big\{    0 \overset{+}{\longleftrightarrow} x_1    , 0 \\  \overset{+}{\not\longleftrightarrow} + \infty             \big\} \text{ } \textit{at $t^{\prime}$}     {\tiny \big| \mu^{\prime}     }       \big]   \\ \equiv     \underset{x,x_1 \in V ( \textbf{Z}^2 ) , x > x_1}{\sum}  \mathrm{Inf}_{\rho}  \big[    x , \mathscr{C} {\tiny \big(} \textit{distance corresponding to $\rho_c$} {\tiny \big)}  {\tiny \big| \mu^{\prime}     }                         \big]    \big/  \mathrm{Inf}_{\rho_c} \big[                   x_1 , \\    \mathscr{C} {\tiny \big(} \textit{distance corresponding to $\rho$} {\tiny \big)} ,    {\tiny \big| \mu^{\prime}     }       \big]        \\  \overset{(\mathrm{OSSS}), \text{ }  \textbf{Definition} \text{ } \textit{31}}{\gtrsim}    \underset{x,x_1 \in V ( \textbf{Z}^2 ) , x > x_1}{\sum}  \mathrm{Var}_{\rho}  \big[    x , \mathscr{C} {\tiny \big(} \textit{distance corresponding to $\rho_c$} {\tiny \big)}  {\tiny \big| \mu^{\prime}     }                         \big]  \\   \big/  \mathrm{Var}_{\rho_c } \big[                   x_1 ,     \mathscr{C} {\tiny \big(} \textit{distance corresponding to $\rho$} {\tiny \big)} ,    {\tiny \big| \mu^{\prime}     }       \big]   \end{align*}

 \begin{align*} \gtrsim  \underset{x>x_1}{\mathrm{sup}}   \bigg\{   \mathrm{Var}_{\rho }  \big[    x , \mathscr{C} {\tiny \big(} \textit{distance corresponding to $\rho_c$} {\tiny \big)}  {\tiny \big| \mu^{\prime}     }                         \big]       ,     \mathrm{Var}_{\rho_c } \big[                   x_1 ,     \mathscr{C} {\tiny \big(} \textit{distance cor-} \\ \textit{responding to $\rho$} {\tiny \big)} ,    {\tiny \big| \mu^{\prime}     }       \big]     \bigg\}  \end{align*}

 \begin{align*}  \gtrsim                            {\tiny \big( {L_{\mathrm{GD}}} \big/ \chi_{\mathrm{GD}}      \big)}              \cdot \mathrm{Var}_{\rho} \big[    x , \mathscr{C} {\tiny \big(} \textit{distance corresponding to $\rho_c$} {\tiny \big)}  {\tiny \big| \mu^{\prime}     }                         \big]  \\  \times     \mathrm{Var}_{\rho_c } \big[                   x_1 ,     \mathscr{C} {\tiny \big(} \textit{distance corresponding to $\rho$} {\tiny \big)} ,    {\tiny \big| \mu^{\prime}     }       \big]               , 
\end{align*}

 \begin{align*}  \gtrsim                            {\tiny \big( {L_{\mathrm{GD}}} \big/ \chi_{\mathrm{GD}}      \big)}             \cdot \mathrm{Var}_{\rho} \big[    x , \mathscr{C} {\tiny \big(} \textit{distance corresponding to $\chi_{\mathrm{GD}}$} {\tiny \big)}  {\tiny \big| \mu^{\prime}     }                         \big]           \\ \times \mathrm{Var}_{\rho} \big[    x , \mathscr{C} {\tiny \big(} \textit{distance corresponding to $L_{\mathrm{GD}}$} {\tiny \big)}  {\tiny \big| \mu^{\prime}     }                         \big]     , 
\end{align*}

    \begin{align*}
 (3.3.2.2.2) \lesssim      \textbf{P}_{\rho} \big[  \textit{the site $x$ is $\rho$-pivotal}    \big| \mu^{\prime}   \big] \overset{(\mathrm{OSSS}), \text{ }  \textbf{Definition} \text{ } \textit{31}}{\lesssim }     \mathrm{Inf}_{\rho} \big[       x , \mathscr{C} \big( \textit{at distance } L_{\mathrm{GD}} \big) \big| \mu^{\prime}   \big]      \\      \equiv    \mathrm{Inf}_{\rho} \big[       x , \mathscr{C} \big( L_{\mathrm{GD}} \big) \big| \mu^{\prime}   \big]   \lesssim         {\tiny \big( \underline{\chi} \big)}^{-2} \cdot      \mathrm{Var}_t  \big[    x , \mathscr{C} {\tiny \big(} \textit{distance corresponding to $L_{\mathrm{GD}}$} {\tiny \big)}  {\tiny \big| \mu^{\prime}     }                         \big]        , 
   \end{align*}

   }

\noindent corresponding to the second collection of relations;  

{\small \begin{align*}
   \left\{\!\begin{array}{ll@{}>{{}}l}
              \chi_{\rho_1} {\tiny \big(} R_3 {\tiny \big)} \big/   G^{\prime}_{11} {\tiny \big( }  \rho_1 , R_1 , R_2 , R_3  {\tiny \big)}    , \\ \\   \chi_{\rho_2} {\tiny \big(} R_3 {\tiny \big)} \big/      G^{\prime}_{12} {\tiny \big( }  \rho_2 , R_1 , R_2 , R_3  {\tiny \big)}   , \\  \\  \chi_{\rho^{\prime}} {\tiny \big(} R_3 {\tiny \big)} \big/ G^{\prime}_{13} {\tiny \big( }  \rho^{\prime} , R_1 , R_2 , R_3  {\tiny \big)}     , \\     \\      \chi_{\rho_3} {\tiny \big(} R_3 {\tiny \big)}  \big/  G^{\prime}_{14} {\tiny \big( }  \rho_3 , R_1 , R_2 , R_3  {\tiny \big)}              ,  \\  \\                    \chi_{\rho_4} {\tiny \big(} R_3 {\tiny \big)}    \big/     G^{\prime}_{15} {\tiny \big( }  \rho_4 , R_1 , R_2 , R_3  {\tiny \big)}             ,   
\end{array}\right. \textit{for $R_3 \geq L_{\mathrm{GD}}$} \asymp 1  ,  \end{align*} }

 \noindent where, 
 
 {\small \begin{align*} \left\{\!\begin{array}{ll@{}>{{}}l}
         G^{\prime}_{11} {\tiny \big( }  \rho_1 , R_1 , R_2 , R_3  {\tiny \big)}      \equiv    {\tiny \big( {L_{\mathrm{GD}}} \cdot  \chi_{\mathrm{GD}}      \big)}             \cdot \mathrm{Var}_{\rho_1 } \big[    x , \mathscr{C} {\tiny \big(} \textit{distance corresponding to $\chi_{\mathrm{GD}}$} {\tiny \big)}  {\tiny \big| \mu^{\prime}     }                         \big]           \\ \times \mathrm{Var}_{\rho_1 } \big[    x , \mathscr{C} {\tiny \big(} \textit{distance corresponding to $L_{\mathrm{GD}}$} {\tiny \big)}  {\tiny \big| \mu^{\prime}     }                         \big]      , \\  \\ G^{\prime}_{12} {\tiny \big( }  \rho_2  , R_1 , R_2 , R_3  {\tiny \big)}    \equiv    {\tiny \big( {L_{\mathrm{GD}}} \cdot  \chi_{\mathrm{GD}}      \big)}             \cdot \mathrm{Var}_{\rho_2  } \big[    x , \mathscr{C} {\tiny \big(} \textit{distance corresponding to $\chi_{\mathrm{GD}}$} {\tiny \big)}  {\tiny \big| \mu^{\prime}     }                         \big]           \\ \times \mathrm{Var}_{\rho_2 } \big[    x , \mathscr{C} {\tiny \big(} \textit{distance corresponding to $L_{\mathrm{GD}}$} {\tiny \big)}  {\tiny \big| \mu^{\prime}     }                         \big]           , \\    \\   G^{\prime}_{13} {\tiny \big( }  \rho^{\prime} , R_1 , R_2 , R_3  {\tiny \big)}   \equiv    {\tiny \big( {L_{\mathrm{GD}}} \cdot  \chi_{\mathrm{GD}}      \big)}             \cdot \mathrm{Var}_{\rho^{\prime}} \big[    x , \mathscr{C} {\tiny \big(} \textit{distance corresponding to $\chi_{\mathrm{GD}}$} {\tiny \big)}  {\tiny \big| \mu^{\prime}     }                         \big]           \\ \times \mathrm{Var}_{\rho^{\prime}} \big[    x , \mathscr{C} {\tiny \big(} \textit{distance corresponding to $L_{\mathrm{GD}}$} {\tiny \big)}  {\tiny \big| \mu^{\prime}     }                         \big]         , \\   \\ G^{\prime}_{14} {\tiny \big( }  \rho_3  , R_1 , R_2 , R_3  {\tiny \big)}     \equiv     {\tiny \big( {L_{\mathrm{GD}}} \cdot  \chi_{\mathrm{GD}}      \big)}             \cdot \mathrm{Var}_{\rho_3} \big[    x , \mathscr{C} {\tiny \big(} \textit{distance corresponding to $\chi_{\mathrm{GD}}$} {\tiny \big)}  {\tiny \big| \mu^{\prime}     }                         \big]           \\ \times \mathrm{Var}_{\rho_3 } \big[    x , \mathscr{C} {\tiny \big(} \textit{distance corresponding to $L_{\mathrm{GD}}$} {\tiny \big)}  {\tiny \big| \mu^{\prime}     }                         \big]          ,  \\    \\    G^{\prime}_{15} {\tiny \big( }  \rho_4  , R_1 , R_2 , R_3  {\tiny \big)}       \equiv     {\tiny \big( {L_{\mathrm{GD}}} \cdot  \chi_{\mathrm{GD}}      \big)}             \cdot \mathrm{Var}_{\rho_4 } \big[    x , \mathscr{C} {\tiny \big(} \textit{distance corresponding to $\chi_{\mathrm{GD}}$} {\tiny \big)}  {\tiny \big| \mu^{\prime}     }                         \big]           \\ \times \mathrm{Var}_{\rho_4} \big[    x , \mathscr{C} {\tiny \big(} \textit{distance corresponding to $L_{\mathrm{GD}}$} {\tiny \big)}  {\tiny \big| \mu^{\prime}     }                         \big]    ,          
\end{array}\right. \end{align*}

\begin{align*} \textit{for $R_3 \geq L_{\mathrm{GD}}$} , \\ \\ \tag{3.3.2.2.3}  \end{align*}

} 

\noindent from which one has that,

 {\small
 \begin{align*}
 (3.3.2.2.3) \gtrsim    \underset{x,x_1 \in V ( \textbf{Z}^2 ) , x > x_1}{\sum}  \textbf{P}_{\rho} \big[       \big\{    0 \overset{+}{\longleftrightarrow} x    , 0 \overset{+}{\not\longleftrightarrow} + \infty             \big\} \text{ } \textit{at $t$}   {\tiny \big| \mu^{\prime}     }                         \big]    \big/  \textbf{P}_{\rho_c } \big[                   \big\{    0 \overset{+}{\longleftrightarrow} x_1    , 0 \\  \overset{+}{\not\longleftrightarrow} + \infty             \big\} \text{ } \textit{at $t^{\prime}$}     {\tiny \big| \mu^{\prime}     }       \big]   \\ \equiv     \underset{x,x_1 \in V ( \textbf{Z}^2 ) , x > x_1}{\sum}  \mathrm{Inf}_{\rho}  \big[    x , \mathscr{C} {\tiny \big(} \textit{distance corresponding to $\rho_c$} {\tiny \big)}  {\tiny \big| \mu^{\prime}     }                         \big]    \big/  \mathrm{Inf}_{\rho_c} \big[                   x_1 , \\    \mathscr{C} {\tiny \big(} \textit{distance corresponding to $\rho$} {\tiny \big)} ,    {\tiny \big| \mu^{\prime}     }       \big]        \\  \overset{(\mathrm{OSSS}), \text{ }  \textbf{Definition} \text{ } \textit{31}}{\gtrsim}    \underset{x,x_1 \in V ( \textbf{Z}^2 ) , x > x_1}{\sum}  \mathrm{Var}_{\rho}  \big[    x , \mathscr{C} {\tiny \big(} \textit{distance corresponding to $\rho_c$} {\tiny \big)}  {\tiny \big| \mu^{\prime}     }                         \big]  \\   \big/  \mathrm{Var}_{\rho_c } \big[                   x_1 ,     \mathscr{C} {\tiny \big(} \textit{distance corresponding to $\rho$} {\tiny \big)} ,    {\tiny \big| \mu^{\prime}     }       \big]   \end{align*}

 \begin{align*} \gtrsim  \underset{x>x_1}{\mathrm{sup}}   \bigg\{   \mathrm{Var}_{\rho }  \big[    x , \mathscr{C} {\tiny \big(} \textit{distance corresponding to $\rho_c$} {\tiny \big)}  {\tiny \big| \mu^{\prime}     }                         \big]       ,     \mathrm{Var}_{\rho_c } \big[                   x_1 ,     \mathscr{C} {\tiny \big(} \textit{distance cor-} \\ \textit{responding to $\rho$} {\tiny \big)} ,    {\tiny \big| \mu^{\prime}     }       \big]     \bigg\} 
   \end{align*}

 \begin{align*}  \gtrsim                           {\tiny \big( {L_{\mathrm{GD}}} \cdot  \chi_{\mathrm{GD}}      \big)}             \cdot \mathrm{Var}_{\rho} \big[    x , \mathscr{C} {\tiny \big(} \textit{distance corresponding to $\rho_c$} {\tiny \big)}  {\tiny \big| \mu^{\prime}     }                         \big]  \\  \times     \mathrm{Var}_{\rho_c } \big[                   x_1 ,     \mathscr{C} {\tiny \big(} \textit{distance corresponding to $\rho$} {\tiny \big)} ,    {\tiny \big| \mu^{\prime}     }       \big]               , 
\end{align*}

 \begin{align*}  \gtrsim                            {\tiny \big( {L_{\mathrm{GD}}} \cdot  \chi_{\mathrm{GD}}      \big)}             \cdot \mathrm{Var}_{\rho} \big[    x , \mathscr{C} {\tiny \big(} \textit{distance corresponding to $\chi_{\mathrm{GD}}$} {\tiny \big)}  {\tiny \big| \mu^{\prime}     }                         \big]           \\ \times \mathrm{Var}_{\rho} \big[    x , \mathscr{C} {\tiny \big(} \textit{distance corresponding to $L_{\mathrm{GD}}$} {\tiny \big)}  {\tiny \big| \mu^{\prime}     }                         \big]     , 
\end{align*}

    \begin{align*}
 (3.3.2.2.3) \lesssim                  \textbf{P}_{\rho} \big[  \textit{the site $x$ is $\rho$-pivotal}    \big| \mu^{\prime}   \big] \overset{(\mathrm{OSSS}), \text{ }  \textbf{Definition} \text{ } \textit{31}}{\lesssim }     \mathrm{Inf}_{\rho} \big[       x , \mathscr{C} \big( \textit{at distance } L_{\mathrm{GD}} \cdot \chi_{\mathrm{GD}}  \big) \big| \mu^{\prime}   \big]      \\      \equiv    \mathrm{Inf}_{\rho} \big[       x , \mathscr{C} \big( L_{\mathrm{GD}} \cdot \chi_{\mathrm{GD}}  \big) \big| \mu^{\prime}   \big]   \lesssim         {\tiny \big( L_{\mathrm{GD}} \cdot \chi_{\mathrm{GD}}  \big)}^{-2} \cdot      \mathrm{Var}_t  \big[    x , \mathscr{C} {\tiny \big(} \textit{distance corresponding to $L_{\mathrm{GD}} \cdot \chi_{\mathrm{GD}} $} {\tiny \big)}  {\tiny \big| \mu^{\prime}     }                         \big]      , 
   \end{align*}

   }

\noindent corresponding to the third collection of relations, from which we conclude the argument. \boxed{}

\subsection{Theorem \textit{3.3.1.4} (scaling relations corresponding to infinite connected components, the susceptibility and mixing rate across various length and time scales)}

\noindent \textit{Proof of Theorem 3.3.1.4}. It suffices to demonstrate that there exists constants for which,

{\small

\begin{align*}
          \left\{\!\begin{array}{ll@{}>{{}}l}
 \textbf{P}_T {\tiny \big[} 0 \overset{+}{\longleftrightarrow} + \infty {\tiny \big]}    \big/  F_{2,1} {\tiny \big(} T , R_1 , R_2 , R_3 {\tiny \big) }   , \\  \\         \textbf{P}_{T^{\prime}}  {\tiny \big[} 0 \overset{+}{\longleftrightarrow} + \infty {\tiny \big]} \big/   F_{3,1} {\tiny \big(} T^{\prime} , R_1 , R_2 , R_3 {\tiny \big) }    , \\  \\ \textbf{P}_{t_c}  {\tiny \big[} 0 \overset{+}{\longleftrightarrow} + \infty {\tiny \big]} \big/ F_{4,1} {\tiny \big(} t_c , R_1 , R_2 , R_3 {\tiny \big) }   , \\ \\ \textbf{P}_{T^{\prime\prime}}  {\tiny \big[} 0 \overset{+}{\longleftrightarrow} + \infty {\tiny \big]}  \big/     F_{5,1} {\tiny \big(} T^{\prime\prime} , R_1 , R_2 , R_3 {\tiny \big) }  ,  \\ \\  \textbf{P}_{T^{\prime\prime\prime}}  {\tiny \big[} 0 \overset{+}{\longleftrightarrow} + \infty {\tiny \big]}   \big/   F_{6,1} {\tiny \big(} T^{\prime\prime\prime} , R_1 , R_2 , R_3 {\tiny \big) }         ,   
\end{array}\right.   \textit{ for $\textbf{L} <  R_3  $}   \asymp 1 ,  \end{align*} } 
   
   \noindent where,

   {\small \begin{align*} \left\{\!\begin{array}{ll@{}>{{}}l}
     F_{2,1} {\tiny \big(} T , R_1 , R_2 , R_3 {\tiny \big) }   \equiv   \pi^{\mathrm{EP}}_{T , 1 }  {\tiny \big(} \textbf{L} \cdot \underline{\chi}  {\tiny \big)}  , \\  \\   F_{3,1} {\tiny \big(} T^{\prime} , R_1 , R_2 , R_3 {\tiny \big) }   \equiv   \pi^{\mathrm{EP}}_{T^{\prime} ,1 }  {\tiny \big(} \textbf{L}  \cdot \underline{\chi} {\tiny \big)}         , \\    \\   F_{4,1} {\tiny \big(} t_c  , R_1 , R_2 , R_3 {\tiny \big) }   \equiv  \pi^{\mathrm{EP}}_{t_c,1 }    {\tiny \big(} \textbf{L} \cdot \underline{\chi} {\tiny \big)}    , \\    \\   F_{5,1} {\tiny \big(} T^{\prime\prime} , R_1 , R_2 , R_3 {\tiny \big) }  \equiv  \pi^{\mathrm{EP}}_{T^{\prime\prime} ,1}  {\tiny \big(} \textbf{L} \cdot \underline{\chi} {\tiny \big)}        ,  \\  \\   F_{6,1} {\tiny \big(} T^{\prime\prime\prime} , R_1 , R_2 , R_3 {\tiny \big) }   \equiv     \pi^{\mathrm{EP}}_{T^{\prime\prime\prime} ,1}         {\tiny \big(} \textbf{L} \cdot \underline{\chi} {\tiny \big)}             ,  
\end{array}\right.   \textit{ for $\textbf{L} <  R_3  $} , \\ \\ \tag{3.3.1.4.1}
\end{align*}

}

\noindent from which one has that,

{\small

\begin{align*}
(3.3.1.4.1) \gtrsim \textbf{P}_t \big[  0 \overset{+}{\longleftrightarrow} \partial \Lambda_{2 \cdot \textbf{L} \cdot  \underline{\chi}} , \textit{Annulus around $\textbf{L} \cdot  \underline{\chi}$}      , \Lambda_{\textbf{L} \cdot  \underline{\chi}}   \overset{+}{\longleftrightarrow}  + \infty   \big| \mu^{\prime} \big] 
\end{align*}

\begin{align*}     \gtrsim      \underset{R_1 \longrightarrow + \infty}{\mathrm{lim}}    \textbf{P}_{t} \big[   \textit{1-arm event occurs at the scale $R_1$}       \big] \equiv   \underset{R_1 \longrightarrow + \infty}{\mathrm{lim}}    \pi^{\mathrm{EP}}_{t } {\tiny \big( R_1 \big)}              \end{align*} 

\begin{align*}
\gtrsim     \pi^{\mathrm{EP}}_{t } {\tiny \big(}  \textbf{L} \cdot \underline{\chi}              {\tiny \big)}  \gtrsim  1              , 
\end{align*}   

\begin{align*}
(3.3.1.4.1) \lesssim             \pi^{\mathrm{EP}}_{t } {\tiny \big(}  \textbf{L} \cdot \underline{\chi}              {\tiny \big)}   \lesssim  1        ,
\end{align*}

}

\noindent corresponding to the first collection of relations;

{\small

\begin{align*}
      \left\{\!\begin{array}{ll@{}>{{}}l}
       \chi_T  \big/  F_{2,2} {\tiny \big(} T , R_1 , R_2 , R_3 {\tiny \big) }    , \\  \\ \chi_{T^{\prime}} \big/  F_{3,2} {\tiny \big(} T^{\prime} , R_1 , R_2 , R_3 {\tiny \big) }     , \\ \\ \chi_{t_c} \big/  F_{4,2} {\tiny \big(} t_c , R_1 , R_2 , R_3 {\tiny \big) }       , \\ \\  \chi_{T^{\prime\prime}} \big/    F_{5,2} {\tiny \big(} T^{\prime\prime} , R_1 , R_2 , R_3 {\tiny \big) }    ,  \\ \\ \chi_{T^{\prime\prime\prime}}       \big/    F_{6,2} {\tiny \big(} T^{\prime\prime\prime} , R_1 , R_2 , R_3 {\tiny \big) }     ,   
\end{array}\right.   \textit{ for $\textbf{L} <  R_3  $}    \asymp 1 \end{align*} }

  \noindent where, 
  
  {\small \begin{align*} \left\{\!\begin{array}{ll@{}>{{}}l}
      F_{2,2} {\tiny \big(} T , R_1 , R_2 , R_3 {\tiny \big) }   \equiv   {\tiny \big( {L_{\mathrm{GD}}} \cdot  \chi_{\mathrm{GD}}      \big)}^2               \cdot \mathrm{Var}_{T} \big[    x , \mathscr{C} {\tiny \big(} \textit{At $t^{\prime}$, the distance is $\textbf{L} \cdot \underline{\chi}$} {\tiny \big)}  {\tiny \big| \mu^{\prime}     }                         \big]    , \\  \\  F_{3,2} {\tiny \big(} T^{\prime} , R_1 , R_2 , R_3 {\tiny \big) }  \equiv   {\tiny \big( {L_{\mathrm{GD}}} \cdot  \chi_{\mathrm{GD}}      \big)}^2               \cdot \mathrm{Var}_{T^{\prime}} \big[    x , \mathscr{C} {\tiny \big(} \textit{At $t^{\prime}$, the distance is $\textbf{L} \cdot \underline{\chi}$} {\tiny \big)}  {\tiny \big| \mu^{\prime}     }                         \big]         , \\    \\   F_{4,2} {\tiny \big(} t_c  , R_1 , R_2 , R_3 {\tiny \big) }  \equiv  {\tiny \big( {L_{\mathrm{GD}}} \cdot  \chi_{\mathrm{GD}}      \big)}^2               \cdot \mathrm{Var}_{t_c } \big[    x , \mathscr{C} {\tiny \big(} \textit{At $t^{\prime}$, the distance is $\textbf{L} \cdot \underline{\chi}$} {\tiny \big)}  {\tiny \big| \mu^{\prime}     }                         \big]        , \\    \\  F_{5,2} {\tiny \big(} T^{\prime\prime} , R_1 , R_2 , R_3 {\tiny \big) }  \equiv   {\tiny \big( {L_{\mathrm{GD}}} \cdot  \chi_{\mathrm{GD}}      \big)}^2               \cdot \mathrm{Var}_{T^{\prime\prime}} \big[    x , \mathscr{C} {\tiny \big(} \textit{At $t^{\prime}$, the distance is $\textbf{L} \cdot \underline{\chi}$} {\tiny \big)}  {\tiny \big| \mu^{\prime}     }                         \big]             ,  \\  \\     F_{6,2} {\tiny \big(} T^{\prime\prime\prime} , R_1 , R_2 , R_3 {\tiny \big) }     \equiv   {\tiny \big( {L_{\mathrm{GD}}} \cdot  \chi_{\mathrm{GD}}      \big)}^2               \cdot \mathrm{Var}_{T^{\prime\prime\prime}} \big[    x , \mathscr{C} {\tiny \big(} \textit{At $t^{\prime}$, the distance is $\textbf{L} \cdot \underline{\chi}$} {\tiny \big)}  {\tiny \big| \mu^{\prime}     }                         \big]              ,  
\end{array}\right. \end{align*}

  \begin{align*} \textit{ for $\textbf{L} <  R_3  $} ,   \\ \\ \tag{3.3.1.4.2}  
\end{align*}

}

\noindent from which one has that,

{\small

\begin{align*}
(3.3.1.4.2)  \gtrsim  \underset{x,x_1 \in V ( \textbf{Z}^2 ) , x > x_1}{\sum}  \textbf{P}_t \big[       \big\{    0 \overset{+}{\longleftrightarrow} x    , 0 \overset{+}{\not\longleftrightarrow} + \infty             \big\} \text{ } \textit{at $t$}   {\tiny \big| \mu^{\prime}     }                         \big]    \big/  \textbf{P}_{t^{\prime}} \big[                   \big\{    0 \overset{+}{\longleftrightarrow} x_1    , 0 \\  \overset{+}{\not\longleftrightarrow} + \infty             \big\} \text{ } \textit{at $t^{\prime}$}     {\tiny \big| \mu^{\prime}     }       \big]   \\ \equiv     \underset{x,x_1 \in V ( \textbf{Z}^2 ) , x > x_1}{\sum}  \mathrm{Inf}_t  \big[    x , \mathscr{C} {\tiny \big(} \textit{distance corresponding to $\rho_c$} {\tiny \big)}  {\tiny \big| \mu^{\prime}     }                         \big]    \big/  \mathrm{Inf}_{t^{\prime}} \big[                   x_1 , \\    \mathscr{C} {\tiny \big(} \textit{distance corresponding to $\rho$} {\tiny \big)} ,    {\tiny \big| \mu^{\prime}     }       \big]        \\  \overset{(\mathrm{OSSS}), \text{ }  \textbf{Definition} \text{ } \textit{31}}{\gtrsim}    \underset{x,x_1 \in V ( \textbf{Z}^2 ) , x > x_1}{\sum}  \mathrm{Var}_t  \big[    x , \mathscr{C} {\tiny \big(} \textit{distance corresponding to $\rho_c$} {\tiny \big)}  {\tiny \big| \mu^{\prime}     }                         \big]  \\   \big/  \mathrm{Var}_{t^{\prime}} \big[                   x_1 ,     \mathscr{C} {\tiny \big(} \textit{distance corresponding to $\rho$} {\tiny \big)} ,    {\tiny \big| \mu^{\prime}     }       \big]   \end{align*}

 \begin{align*} \gtrsim  \underset{x>x_1}{\mathrm{sup}}   \bigg\{   \mathrm{Var}_t  \big[    x , \mathscr{C} {\tiny \big(} \textit{distance corresponding to $\rho_c$} {\tiny \big)}  {\tiny \big| \mu^{\prime}     }                         \big]       ,     \mathrm{Var}_{t^{\prime}} \big[                   x_1 ,     \mathscr{C} {\tiny \big(} \textit{distance cor-} \\ \textit{responding to $\rho$} {\tiny \big)} ,    {\tiny \big| \mu^{\prime}     }       \big]     \bigg\}      
\end{align*}

 \begin{align*}  \gtrsim                            {\tiny \big( {L_{\mathrm{GD}}} \cdot  \chi_{\mathrm{GD}}      \big)}              \cdot \mathrm{Var}_{t^{\prime}} \big[    x , \mathscr{C} {\tiny \big(} \textit{distance corresponding to $t^{\prime}$} {\tiny \big)}  {\tiny \big| \mu^{\prime}     }                         \big]  \\  \times     \mathrm{Var}_{t} \big[                   x_1 ,     \mathscr{C} {\tiny \big(} \textit{distance corresponding to $t$} {\tiny \big)} ,    {\tiny \big| \mu^{\prime}     }       \big]               , 
\end{align*}

 \begin{align*}  \gtrsim    {\tiny \big( {L_{\mathrm{GD}}} \cdot  \chi_{\mathrm{GD}}      \big)}^2               \cdot \mathrm{Var}_{t^{\prime}} \big[    x , \mathscr{C} {\tiny \big(} \textit{At $t^{\prime}$, the distance is $\textbf{L} \cdot \underline{\chi}$} {\tiny \big)}  {\tiny \big| \mu^{\prime}     }                         \big]         , 
\end{align*}

\begin{align*}
(3.3.1.4.2) \lesssim       \textbf{P}_{t} \big[  \textit{the site $x$ is $t$-pivotal}    \big| \mu^{\prime}   \big] \overset{(\mathrm{OSSS}), \text{ }  \textbf{Definition} \text{ } \textit{31}}{\lesssim }     \mathrm{Inf}_{t} \big[       x , \mathscr{C} \big( \textit{at distance } L_{\mathrm{GD}} \big) \big| \mu^{\prime}   \big]      \\      \equiv    \mathrm{Inf}_{t} \big[       x , \mathscr{C} \big( L_{\mathrm{GD}} \big) \big| \mu^{\prime}   \big]   \lesssim         {\tiny \big(}  \textbf{L} \cdot \underline{\chi} {\tiny \big)}^{-2} \cdot      \mathrm{Var}_t  \big[    x , \mathscr{C} {\tiny \big(} \textit{distance corresponding to $L_{\mathrm{GD}}$} {\tiny \big)}  {\tiny \big| \mu^{\prime}     }                         \big]         ,
\end{align*}

}

\noindent corresponding to the second collection of relations;

{\small

\begin{align*}
      \left\{\!\begin{array}{ll@{}>{{}}l}
     \Delta_{T} {\tiny \big(}  R_1 , R_2 , R_3 {\tiny \big) }   \big/   F_{2,3} {\tiny \big(} T , R_1 , R_2 , R_3 {\tiny \big) }   , \\ \\  \Delta_{T^{\prime}} {\tiny \big(}  R_1 , R_2 , R_3 {\tiny \big) }  \big/ F_{3,3} {\tiny \big(} T^{\prime} , R_1 , R_2 , R_3 {\tiny \big) }    , \\ \\ \Delta_{t_c } {\tiny \big(}  R_1 , R_2 , R_3 {\tiny \big) }  \big/  F_{4,3} {\tiny \big(} t_c , R_1 , R_2 , R_3 {\tiny \big) }    , \\  \\ \Delta_{T^{\prime\prime}} {\tiny \big(}  R_1 , R_2 , R_3 {\tiny \big) }  \big/     F_{5,3} {\tiny \big(} T^{\prime\prime} , R_1 , R_2 , R_3 {\tiny \big) }  ,  \\ \\ \Delta_{T^{\prime\prime\prime}} {\tiny \big(}  R_1 , R_2 , R_3 {\tiny \big) }  \big/  F_{6,3} {\tiny \big(} T^{\prime\prime\prime} , R_1 , R_2 , R_3 {\tiny \big) }   , 
\end{array}\right.   \textit{ for $\textbf{L} <  R_3  $}    \asymp 1  , \end{align*} } 
  
  \noindent where, 
  
  {\small \begin{align*} \left\{\!\begin{array}{ll@{}>{{}}l}
     F_{2,3} {\tiny \big(} T , R_1 , R_2 , R_3 {\tiny \big) }    \equiv \big\{ \textbf{L} \cdot \underline{\chi} \big\}^{-2} \cdot   \textbf{P}_{T } \big[    \textit{$\mathscr{C} \big(   \textbf{L} \cdot \underline{\chi}     \big)$}           {\tiny \big| \mu^{\prime} }  \big]   , \\  \\   F_{3,3} {\tiny \big(} T^{\prime} , R_1 , R_2 , R_3 {\tiny \big) }   \equiv \big\{ \textbf{L} \cdot \underline{\chi} \big\}^{-2} \cdot   \textbf{P}_{T_1  } \big[    \textit{$\mathscr{C} \big(   \textbf{L} \cdot \underline{\chi}     \big)$}           {\tiny \big| \mu^{\prime} }  \big]           , \\    \\    F_{4,3} {\tiny \big(} t_c  , R_1 , R_2 , R_3 {\tiny \big) }     \equiv  \big\{ \textbf{L} \cdot \underline{\chi} \big\}^{-2} \cdot   \textbf{P}_{t_c  } \big[    \textit{$\mathscr{C} \big(   \textbf{L} \cdot \underline{\chi}     \big)$}           {\tiny \big| \mu^{\prime} }  \big]       , \\    \\  F_{5,3} {\tiny \big(} T^{\prime\prime} , R_1 , R_2 , R_3 {\tiny \big) }    \equiv \big\{ \textbf{L} \cdot \underline{\chi} \big\}^{-2} \cdot   \textbf{P}_{T^{\prime\prime} } \big[    \textit{$\mathscr{C} \big(   \textbf{L} \cdot \underline{\chi}     \big)$}           {\tiny \big| \mu^{\prime} }  \big]       ,  \\  \\       F_{6,3} {\tiny \big(} T^{\prime\prime\prime } , R_1 , R_2 , R_3 {\tiny \big) }       \equiv    \big\{ \textbf{L} \cdot \underline{\chi} \big\}^{-2} \cdot   \textbf{P}_{T^{\prime\prime\prime} } \big[    \textit{$\mathscr{C} \big(   \textbf{L} \cdot \underline{\chi}     \big)$}           {\tiny \big| \mu^{\prime} }  \big]                ,  
\end{array}\right.    \textit{ for $\textbf{L} <  R_3  $} , \\ \\ \tag{3.3.1.4.3} 
\end{align*}

}

  \noindent from which one has that,

{\small

\begin{align*}
(3.3.1.4.3) \gtrsim   \int_0^{t} \int_{\rho_c}^{\rho_0}  \big\{  \textbf{P}_{t } \big[    \textit{Crossing corresponding to $\rho$}           {\tiny \big| \mu^{\prime} }  \big]  -  \textbf{P}_{t } \big[    \textit{Crossing corresponding to $\rho_c$}           {\tiny \big| \mu^{\prime} }  \big] \big\} \\  \equiv    \int_0^{t} \int_{\rho_c}^{\rho}  \Delta^{\mathrm{EP}}_t  {\tiny \big( R \big)}      \\ \gtrsim   \int_0^{t} \int_{\rho_c}^{\rho}  \big\{  \textbf{P}_{t } \big[    \textit{Crossing corresponding to $\rho_0$}           {\tiny \big| \mu^{\prime} }  \big]  -  \textbf{P}_{t } \big[    \textit{Crossing corresponding to $\rho_c$}           {\tiny \big| \mu^{\prime} }  \big] \big\} \\  \equiv    \int_0^{t} \int_{\rho_c}^{\rho}  \Delta^{\mathrm{EP}}_t  {\tiny \big( R \big)}  \\ \gtrsim           \int_0^{t} \int_{\rho_c}^{\rho}   \textbf{P}_{t } \big[    \textit{Crossing corresponding to $\rho_0$}           {\tiny \big| \mu^{\prime} }  \big]  -  \textbf{P}_{t_c  } \big[    \textit{Crossing corresponding to $\rho_c$}           {\tiny \big| \mu^{\prime} }  \big] \\ \gtrsim          \big\{ \textbf{L} \cdot \underline{\chi} \big\}^{-2} \cdot  \textbf{P}_{t_c } \big[    \textit{Crossing corresponding to $\rho_0 $}           {\tiny \big| \mu^{\prime} }  \big] \\    \equiv  \big\{ \textbf{L} \cdot \underline{\chi} \big\}^{-2} \cdot  \textbf{P}_{t_c } \big[    \textit{Crossing at the distance $\textbf{L} \cdot \underline{\chi}$}           {\tiny \big| \mu^{\prime} }  \big]     ,
\end{align*} 

\begin{align*}
(3.3.1.4.3) \lesssim      \textbf{P}_{t } \big[    \textit{Crossing corresponding to $\rho$}           {\tiny \big| \mu^{\prime} }  \big]  -  \textbf{P}_{t } \big[    \textit{Crossing corresponding to $\rho_c$}           {\tiny \big| \mu^{\prime} }  \big] \\         \lesssim  \textbf{P}_{t  } \big[    \textit{Crossing corresponding to $\rho$}           {\tiny \big| \mu^{\prime} }  \big]  -  \textbf{P}_{t } \big[    \textit{Crossing corresponding to $\rho_0$}           {\tiny \big| \mu^{\prime} }  \big] \\      \lesssim   \textbf{P}_{t  } \big[    \textit{Crossing corresponding to $\rho$}           {\tiny \big| \mu^{\prime} }  \big] \\  \lesssim        \big\{ \textbf{L} \cdot \underline{\chi} \big\}^{-2} \cdot  \textbf{P}_{t_c } \big[    \textit{Crossing at the distance $\textbf{L} \cdot \underline{\chi}$}           {\tiny \big| \mu^{\prime} }  \big]          ,
\end{align*}

}

\noindent corresponding to the third collection of relations, from which we conclude the argument. \boxed{}

\subsection{Corollary \textit{3.3.2.3} (scaling relations corresponding to the behavior of the mixing rate)}

\noindent \textit{Proof of Corollary 3.3.2.3}. It suffices to demonstrate that there exists constants for which,

{\small

\begin{align*}
   \left\{\!\begin{array}{ll@{}>{{}}l}
        \big[  \textbf{P}^+_{\rho_1} {\tiny \big[}  \sigma^{\rho_1}_{\tau} {\tiny \big(} R_1 {\tiny \big)}   {\tiny \big]}  -   \textbf{P}^-_{\rho_1} {\tiny \big[}   \sigma^{\rho_1}_{\tau} {\tiny \big(} R_1 {\tiny \big)}    {\tiny \big]}   \big]      \big/    G^{\prime\prime}_1 {\tiny \big( }  \rho_1 , R_1 , R_2 , R_3  {\tiny \big)}        , \\  \\           \big[ \textbf{P}^+_{\rho_2} {\tiny \big[}   \sigma^{\rho_2}_{\tau} {\tiny \big(} R_1 {\tiny \big)}    {\tiny \big]}  -   \textbf{P}^-_{\rho_2} {\tiny \big[}  \sigma^{\rho_2}_{\tau} {\tiny \big(} R_1 {\tiny \big)}    {\tiny \big]} \big]        \big/ G^{\prime\prime}_2 {\tiny \big( }  \rho_2 , R_1 , R_2 , R_3  {\tiny \big)}         , \\ \\   \big[ \textbf{P}^+_{\rho^{\prime}} {\tiny \big[}  \sigma^{\rho^{\prime}}_{\tau} {\tiny \big(} R_1 {\tiny \big)}    {\tiny \big]}  -   \textbf{P}^-_{\rho^{\prime}} {\tiny \big[}  \sigma^{\rho^{\prime}}_{\tau} {\tiny \big(} R_1 {\tiny \big)}     {\tiny \big]} \big]  \big/ G^{\prime\prime}_3 {\tiny \big( }  \rho^{\prime} , R_1 , R_2 , R_3  {\tiny \big)}     , \\   \\  \big[ \textbf{P}^+_{\rho_3} {\tiny \big[}   \sigma^{\rho_3}_{\tau} {\tiny \big(} R_1 {\tiny \big)}   {\tiny \big]}  -   \textbf{P}^-_{\rho_3} {\tiny \big[}  \sigma^{\rho_3}_{\tau} {\tiny \big(} R_1 {\tiny \big)}    {\tiny \big]} \big] \big/    G^{\prime\prime}_4 {\tiny \big( }  \rho_3 , R_1 , R_2 , R_3  {\tiny \big)}   ,  \\ \\      \big[ \textbf{P}^+_{\rho_4} {\tiny \big[}  \sigma^{\rho_4}_{\tau} {\tiny \big(} R_1 {\tiny \big)}    {\tiny \big]}  -   \textbf{P}^-_{\rho_4} {\tiny \big[}  \sigma^{\rho_4}_{\tau} {\tiny \big(} R_1 {\tiny \big)}    {\tiny \big]}       \big] \big/ G^{\prime\prime}_5 {\tiny \big( }  \rho_4 , R_1 , R_2 , R_3  {\tiny \big)}        ,    
\end{array}\right. \textit{for $1 \leq R_1 < \chi_{\mathrm{GD}}$} \asymp 1  , \end{align*} } 

\noindent where,

{\small \begin{align*} \left\{\!\begin{array}{ll@{}>{{}}l}
           G^{\prime\prime}_1 {\tiny \big( }  \rho_1 , R_1 , R_2 , R_3  {\tiny \big)}     \equiv   \big\{ \chi_{\mathrm{GD}} \big\}^{-2} \cdot   \textbf{P}_{\rho_1  } \big[    \textit{Crossing corresponding to $\chi_{\mathrm{GD}}$}           {\tiny \big| \mu^{\prime} }  \big]   , \\  \\   G^{\prime\prime}_2 {\tiny \big( }  \rho_2 , R_1 , R_2 , R_3  {\tiny \big)}    \equiv  \big\{ \chi_{\mathrm{GD}} \big\}^{-2} \cdot   \textbf{P}_{\rho_2  } \big[    \textit{Crossing corresponding to $\chi_{\mathrm{GD}}$}           {\tiny \big| \mu^{\prime} }  \big]          , \\    \\   G^{\prime\prime}_3  {\tiny \big( }  \rho^{\prime} , R_1 , R_2 , R_3  {\tiny \big)}    \equiv   \big\{ \chi_{\mathrm{GD}} \big\}^{-2} \cdot   \textbf{P}_{\rho^{\prime} } \big[    \textit{Crossing corresponding to $\chi_{\mathrm{GD}}$}           {\tiny \big| \mu^{\prime} }  \big]       , \\    \\  G^{\prime\prime}_4 {\tiny \big( }  \rho_3 , R_1 , R_2 , R_3  {\tiny \big)}    \equiv   \big\{ \chi_{\mathrm{GD}} \big\}^{-2} \cdot   \textbf{P}_{\rho_3  } \big[    \textit{Crossing corresponding to $\chi_{\mathrm{GD}}$}           {\tiny \big| \mu^{\prime} }  \big]        ,  \\      \\      G^{\prime\prime}_5 {\tiny \big( }  \rho_4  , R_1 , R_2 , R_3  {\tiny \big)}     \equiv  \big\{ \chi_{\mathrm{GD}} \big\}^{-2} \cdot   \textbf{P}_{\rho_4  } \big[    \textit{Crossing corresponding to $\chi_{\mathrm{GD}}$}           {\tiny \big| \mu^{\prime} }  \big]             ,         
\end{array}\right. \end{align*}

  \begin{align*} \textit{for $1 \leq R_1 < \chi_{\mathrm{GD}}$} , \\ \\ \tag{3.3.2.3.1}
\end{align*}

\noindent from which one has that,

{\small

\begin{align*}
(3.3.2.3.1) \gtrsim  \int_0^{t} \int_{\rho_c}^{\rho_0}  \big\{  \textbf{P}_{\rho } \big[    \textit{Crossing corresponding to $\rho$}           {\tiny \big| \mu^{\prime} }  \big]  -  \textbf{P}_{\rho } \big[    \textit{Crossing corresponding to $\rho_c$}           {\tiny \big| \mu^{\prime} }  \big] \big\} \\  \equiv    \int_0^{t} \int_{\rho_c}^{\rho_0}  \Delta^{\mathrm{GD}}_{\rho}  {\tiny \big( R \big)}     \\ \gtrsim   \int_0^{t} \int_{\rho_c}^{\rho}  \big\{  \textbf{P}_{\rho } \big[    \textit{Crossing corresponding to $\rho_0$}           {\tiny \big| \mu^{\prime} }  \big]  -  \textbf{P}_{\rho } \big[    \textit{Crossing corresponding to $\rho_c$}           {\tiny \big| \mu^{\prime} }  \big] \big\} \\  \equiv    \int_0^{t} \int_{\rho_c}^{\rho}  \Delta^{\mathrm{GD}}_{\rho}  {\tiny \big( R \big)} \\  \gtrsim     \big\{ \chi_{\mathrm{GD}} \big\}^{-2} \cdot   \textbf{P}_{\rho_c } \big[    \textit{Crossing corresponding to $\rho_c$}           {\tiny \big| \mu^{\prime} }  \big]  \\ \equiv    \big\{ \chi_{\mathrm{GD}} \big\}^{-2} \cdot   \textbf{P}_{\rho_c } \big[    \textit{Crossing corresponding to $\chi_{\mathrm{GD}}$}           {\tiny \big| \mu^{\prime} }  \big]   ,
\end{align*}

\begin{align*}
(3.3.2.3.1) \lesssim    \textbf{P}_{\rho } \big[    \textit{Crossing corresponding to $\rho$}           {\tiny \big| \mu^{\prime} }  \big]  -  \textbf{P}_{\rho } \big[    \textit{Crossing corresponding to $\rho_c$}           {\tiny \big| \mu^{\prime} }  \big] \\         \lesssim  \textbf{P}_{\rho } \big[    \textit{Crossing corresponding to $\rho$}           {\tiny \big| \mu^{\prime} }  \big]  -  \textbf{P}_{\rho } \big[    \textit{Crossing corresponding to $\rho_0$}           {\tiny \big| \mu^{\prime} }  \big] \\      \lesssim   \textbf{P}_{\rho } \big[    \textit{Crossing corresponding to $\rho$}           {\tiny \big| \mu^{\prime} }  \big]  \\ \lesssim        \big\{ \chi_{\mathrm{GD}} \big\}^{-2} \cdot   \textbf{P}_{\rho_c } \big[    \textit{Crossing corresponding to $\chi_{\mathrm{GD}}$}           {\tiny \big| \mu^{\prime} }  \big]        ,
\end{align*}

}

\noindent corresponding to the first collection of relations; 

{\small \begin{align*}
   \left\{\!\begin{array}{ll@{}>{{}}l}   \Delta_{\rho_1}  {\tiny \big(} R_2   {\tiny \big)}      \big/  G^{\prime\prime}_6 {\tiny \big( }  \rho_1 , R_1 , R_2 , R_3  {\tiny \big)}                      , \\ \\           \Delta_{\rho_2}  {\tiny \big(} R_2   {\tiny \big)}      \big/        G^{\prime\prime}_7 {\tiny \big( }  \rho_2 , R_1 , R_2 , R_3  {\tiny \big)}                 , \\  \\  \Delta_{\rho^{\prime}}  {\tiny \big(} R_2   {\tiny \big)}  \big/  G^{\prime\prime}_8 {\tiny \big( }  \rho^{\prime} , R_1 , R_2 , R_3  {\tiny \big)}     , \\  \\   \Delta_{\rho_3}  {\tiny \big(} R_2   {\tiny \big)}  \big/   G^{\prime\prime}_9 {\tiny \big( }  \rho_3 , R_1 , R_2 , R_3  {\tiny \big)}                 ,  \\ \\   \Delta_{\rho_4}  {\tiny \big(} R_2   {\tiny \big)}  \big/       G^{\prime\prime}_{10} {\tiny \big( }  \rho_4 , R_1 , R_2 , R_3  {\tiny \big)}            ,       
\end{array}\right. \textit{for $\chi_{\mathrm{GD}} \leq R_2 < L_{\mathrm{GD}}$}    \asymp  1  , \end{align*} } 
 
 \noindent where,

 {\small \begin{align*} \left\{\!\begin{array}{ll@{}>{{}}l}
      G^{\prime\prime}_6 {\tiny \big( }  \rho_1 , R_1 , R_2 , R_3  {\tiny \big)}                    \equiv    \big\{ L_{\mathrm{GD}} \big\}^{-2} \cdot   \textbf{P}_{\rho_1  } \big[    \textit{$\mathscr{C} \big(   L_{\mathrm{GD}} \big)$}           {\tiny \big| \mu^{\prime} }  \big]   , \\  \\ G^{\prime\prime}_7 {\tiny \big( }  \rho_2  , R_1 , R_2 , R_3  {\tiny \big)}                    \equiv      \big\{ L_{\mathrm{GD}} \big\}^{-2} \cdot   \textbf{P}_{\rho_2  } \big[    \textit{$\mathscr{C} \big(   L_{\mathrm{GD}} \big)$}           {\tiny \big| \mu^{\prime} }  \big]         , \\  \\ G^{\prime\prime}_8 {\tiny \big( }  \rho^{\prime} , R_1 , R_2 , R_3  {\tiny \big)}                    \equiv        \big\{ L_{\mathrm{GD}} \big\}^{-2} \cdot   \textbf{P}_{\rho^{\prime} } \big[    \textit{$\mathscr{C} \big(   L_{\mathrm{GD}} \big)$}           {\tiny \big| \mu^{\prime} }  \big]      , \\    \\   G^{\prime\prime}_9 {\tiny \big( }  \rho_3  , R_1 , R_2 , R_3  {\tiny \big)}                   \equiv  \big\{ L_{\mathrm{GD}} \big\}^{-2} \cdot   \textbf{P}_{\rho_3  } \big[    \textit{$\mathscr{C} \big(   L_{\mathrm{GD}} \big)$}           {\tiny \big| \mu^{\prime} }  \big]          ,  \\  \\    G^{\prime\prime}_{10} {\tiny \big( }  \rho_4 , R_1 , R_2 , R_3  {\tiny \big)}                    \equiv      \big\{ L_{\mathrm{GD}}  \big\}^{-2} \cdot   \textbf{P}_{\rho_4  } \big[    \textit{$\mathscr{C} \big(   L_{\mathrm{GD}} \big)$}           {\tiny \big| \mu^{\prime} }  \big]                 ,          
\end{array}\right.  \textit{for $\chi_{\mathrm{GD}} \leq R_2 < L_{\mathrm{GD}}$}   ,  \\ \\ \tag{3.3.2.3.2} 
\end{align*} 

\noindent from which one has that,

{\small

\begin{align*}
(3.3.2.3.2) \gtrsim   \int_0^{t} \int_{\rho_c}^{\rho_0}  \big\{  \textbf{P}_{\rho } \big[    \textit{Crossing corresponding to $\rho$}           {\tiny \big| \mu^{\prime} }  \big]  -  \textbf{P}_{\rho } \big[    \textit{Crossing corresponding to $\rho_c$}           {\tiny \big| \mu^{\prime} }  \big] \big\} \\  \equiv    \int_0^{t} \int_{\rho_c}^{\rho_0}  \Delta^{\mathrm{GD}}_{\rho}  {\tiny \big( R \big)}     \\ \gtrsim   \int_0^{t} \int_{\rho_c}^{\rho}  \big\{  \textbf{P}_{\rho } \big[    \textit{Crossing corresponding to $\rho_0$}           {\tiny \big| \mu^{\prime} }  \big]  -  \textbf{P}_{\rho } \big[    \textit{Crossing corresponding to $\rho_c$}           {\tiny \big| \mu^{\prime} }  \big] \big\} \\  \equiv    \int_0^{t} \int_{\rho_c}^{\rho}  \Delta^{\mathrm{GD}}_{\rho}  {\tiny \big( R \big)} \\   \gtrsim           \int_0^{t} \int_{\rho_c}^{\rho}   \textbf{P}_{\rho } \big[    \textit{Crossing corresponding to $\rho_0$}           {\tiny \big| \mu^{\prime} }  \big]  -  \textbf{P}_{\rho_c  } \big[    \textit{Crossing corresponding to $\rho_c$}           {\tiny \big| \mu^{\prime} }  \big] \\ \gtrsim           \big\{ L_{\mathrm{GD}} \big\}^{-2} \cdot   \textbf{P}_{\rho_c   } \big[    \textit{$\mathscr{C} \big(   L_{\mathrm{GD}} \big)$}     {\tiny \big| \mu^{\prime} }    \big]       ,
\end{align*}

\begin{align*}
(3.3.2.3.2)\lesssim    \textbf{P}_{\rho } \big[    \textit{Crossing corresponding to $\rho$}           {\tiny \big| \mu^{\prime} }  \big]  -  \textbf{P}_{\rho } \big[    \textit{Crossing corresponding to $\rho_c$}           {\tiny \big| \mu^{\prime} }  \big] \\         \lesssim  \textbf{P}_{\rho } \big[    \textit{Crossing corresponding to $\rho$}           {\tiny \big| \mu^{\prime} }  \big]  -  \textbf{P}_{\rho } \big[    \textit{Crossing corresponding to $\rho_0$}           {\tiny \big| \mu^{\prime} }  \big] \\      \lesssim   \textbf{P}_{\rho } \big[    \textit{Crossing corresponding to $\rho$}           {\tiny \big| \mu^{\prime} }  \big]  \\ \lesssim    \big\{ L_{\mathrm{GD}} \big\}^{-2} \cdot   \textbf{P}_{\rho_c   } \big[    \textit{$\mathscr{C} \big(   L_{\mathrm{GD}} \big)$}     {\tiny \big| \mu^{\prime} }   \big]         ,
\end{align*} 

}

\noindent corresponding to the second collection of relations;

{\small \begin{align*}
   \left\{\!\begin{array}{ll@{}>{{}}l}  \Delta_{\rho_1}  {\tiny \big(} R_3   {\tiny \big)}     \big/  G^{\prime\prime}_{11} {\tiny \big( }  \rho_1 , R_1 , R_2 , R_3  {\tiny \big)}                   , \\  \\          \Delta_{\rho_2}  {\tiny \big(} R_3   {\tiny \big)}   \big/      G^{\prime\prime}_{12} {\tiny \big( }  \rho_2 , R_1 , R_2 , R_3  {\tiny \big)}          , \\ \\ \Delta_{\rho^{\prime}}  {\tiny \big(} R_3   {\tiny \big)}   \big/  G^{\prime\prime}_{13} {\tiny \big( }  \rho^{\prime} , R_1 , R_2 , R_3  {\tiny \big)}   , \\  \\    \Delta_{\rho_3}  {\tiny \big(} R_3   {\tiny \big)}   \big/  G^{\prime\prime}_{14} {\tiny \big( }  \rho_3 , R_1 , R_2 , R_3  {\tiny \big)}           ,  \\  \\  \Delta_{\rho_4}  {\tiny \big(} R_3   {\tiny \big)}  \big/     G^{\prime\prime}_{15} {\tiny \big( }  \rho_4 , R_1 , R_2 , R_3  {\tiny \big)}               ,   
\end{array}\right. \textit{for $R_3 \geq L_{\mathrm{GD}}$} \asymp 1 ,  \end{align*} 
 }
 
\noindent where,

 {\small \begin{align*} 
 \left\{\!\begin{array}{ll@{}>{{}}l}
            G^{\prime\prime}_{11} {\tiny \big( }  \rho_1 , R_1 , R_2 , R_3  {\tiny \big)}    \equiv  \big\{ \chi_{\mathrm{GD}} \cdot L_{\mathrm{GD}} \big\}^{-2} \cdot  \textbf{P}_{\rho_1  } \big[    \textit{$ \mathscr{C} \big( \chi_{\mathrm{GD}} \cdot L_{\mathrm{GD}} \big)$}           {\tiny \big| \mu^{\prime} }  \big] , \\  \\  G^{\prime\prime}_{12} {\tiny \big( }  \rho_2  , R_1 , R_2 , R_3  {\tiny \big)}    \equiv  \big\{ \chi_{\mathrm{GD}} \cdot L_{\mathrm{GD}} \big\}^{-2} \cdot  \textbf{P}_{\rho_2  } \big[    \textit{$ \mathscr{C} \big( \chi_{\mathrm{GD}} \cdot L_{\mathrm{GD}} \big)$}           {\tiny \big| \mu^{\prime} }  \big]          , \\    \\    G^{\prime\prime}_{13} {\tiny \big( }  \rho^{\prime} , R_1 , R_2 , R_3  {\tiny \big)}    \equiv    \big\{ \chi_{\mathrm{GD}} \cdot L_{\mathrm{GD}} \big\}^{-2} \cdot  \textbf{P}_{\rho_c   } \big[    \textit{$ \mathscr{C} \big( \chi_{\mathrm{GD}} \cdot L_{\mathrm{GD}} \big)$}           {\tiny \big| \mu^{\prime} }  \big]     , \\   \\  G^{\prime\prime}_{14} {\tiny \big( }  \rho_3 , R_1 , R_2 , R_3  {\tiny \big)}      \equiv   \big\{ \chi_{\mathrm{GD}} \cdot L_{\mathrm{GD}} \big\}^{-2} \cdot  \textbf{P}_{\rho_3   } \big[    \textit{$ \mathscr{C} \big( \chi_{\mathrm{GD}} \cdot L_{\mathrm{GD}} \big)$}           {\tiny \big| \mu^{\prime} }  \big]       ,  \\    \\       G^{\prime\prime}_{15} {\tiny \big( }  \rho_4  , R_1 , R_2 , R_3  {\tiny \big)}    \equiv    \big\{ \chi_{\mathrm{GD}} \cdot L_{\mathrm{GD}} \big\}^{-2} \cdot  \textbf{P}_{\rho_4   } \big[    \textit{$ \mathscr{C} \big( \chi_{\mathrm{GD}} \cdot L_{\mathrm{GD}} \big)$}           {\tiny \big| \mu^{\prime} }  \big]           ,              
\end{array}\right. \textit{for $R_3 \geq L_{\mathrm{GD}}$}  ,  \\ \\ \tag{3.3.2.3.3} \end{align*}

}

\noindent from which one has that,

{\small

\begin{align*}
(3.3.2.3.3) \gtrsim   \int_0^{t} \int_{\rho_c}^{\rho_0}  \big\{  \textbf{P}_{\rho } \big[    \textit{Crossing corresponding to $\rho$}           {\tiny \big| \mu^{\prime} }  \big]  -  \textbf{P}_{\rho } \big[    \textit{Crossing corresponding to $\rho_c$}           {\tiny \big| \mu^{\prime} }  \big] \big\} \\  \equiv    \int_0^{t} \int_{\rho_c}^{\rho_0}  \Delta^{\mathrm{GD}}_{\rho}  {\tiny \big( R \big)}     \\ \gtrsim   \int_0^{t} \int_{\rho_c}^{\rho}  \big\{  \textbf{P}_{\rho } \big[    \textit{Crossing corresponding to $\rho_0$}           {\tiny \big| \mu^{\prime} }  \big]  -  \textbf{P}_{\rho } \big[    \textit{Crossing corresponding to $\rho_c$}           {\tiny \big| \mu^{\prime} }  \big] \big\} \\  \equiv    \int_0^{t} \int_{\rho_c}^{\rho}  \Delta^{\mathrm{GD}}_{\rho}  {\tiny \big( R \big)}  \\   \gtrsim           \int_0^{t} \int_{\rho_c}^{\rho}   \textbf{P}_{\rho } \big[    \textit{Crossing corresponding to $\rho_0$}           {\tiny \big| \mu^{\prime} }  \big]  -  \textbf{P}_{\rho_c  } \big[    \textit{Crossing corresponding to $\rho_c$}           {\tiny \big| \mu^{\prime} }  \big] \\ \gtrsim                      \big\{ \chi_{\mathrm{GD}} \cdot L_{\mathrm{GD}} \big\}^{-2} \cdot  \textbf{P}_{\rho_c  } \big[    \textit{Crossing corresponding to $\rho_0$}           {\tiny \big| \mu^{\prime} }  \big] \end{align*}
 
 \begin{align*} \equiv  \big\{ \chi_{\mathrm{GD}} \cdot L_{\mathrm{GD}} \big\}^{-2} \cdot  \textbf{P}_{\rho_c  } \big[    \textit{Crossing corresponding to the distance $\chi_{\mathrm{GD}} \cdot L_{\mathrm{GD}} $}           {\tiny \big| \mu^{\prime} }  \big]  ,
\end{align*}

\begin{align*}
(3.3.2.3.3)\lesssim   \textbf{P}_{\rho } \big[    \textit{Crossing corresponding to $\rho$}           {\tiny \big| \mu^{\prime} }  \big]  -  \textbf{P}_{\rho } \big[    \textit{Crossing corresponding to $\rho_c$}           {\tiny \big| \mu^{\prime} }  \big] \\         \lesssim  \textbf{P}_{\rho } \big[    \textit{Crossing corresponding to $\rho$}           {\tiny \big| \mu^{\prime} }  \big]  -  \textbf{P}_{\rho } \big[    \textit{Crossing corresponding to $\rho_0$}           {\tiny \big| \mu^{\prime} }  \big] \\      \lesssim   \textbf{P}_{\rho } \big[    \textit{Crossing corresponding to $\rho$}           {\tiny \big| \mu^{\prime} }  \big]  \\  \lesssim       \big\{ \chi_{\mathrm{GD}} \cdot L_{\mathrm{GD}} \big\}^{-2} \cdot  \textbf{P}_{\rho_c  } \big[    \textit{Crossing corresponding to the distance $\chi_{\mathrm{GD}} \cdot L_{\mathrm{GD}} $}           {\tiny \big| \mu^{\prime} }  \big]                 ,
\end{align*} 

}

\noindent corresponding to the third collection of relations, from which we conclude the argument. \boxed{} 

\subsection{Theorem \textit{3.3.1.5} (scaling relations in the presence of an external field)}

\noindent \textit{Proof of Theorem 3.3.1.5}. We directly adapt portions of the argument provided by Duminil-Copin and Manolescu in \textbf{Lemma} \textit{8.5} from [11]; that is, one would like to argue that the connectivity events corresponding to the 1-arm event in the presence of an external field can be used to deduce that the desired expressions for the scaling relations hold in the presence of an external field. Along the lines of previously mentioned remarks provided in \textit{1.2.2}, the fact that we have developed an alternative expression to the derivative obtained for the planar Random-Cluster model by Grimmett, in addition to an associated differential formula in the presence of an external field $h$ implies that one can consider arguments of the following form. First recall,

{\small

\begin{align*}
       \varphi^{\mathrm{EP}} {\tiny \big( n \big)} \equiv   \mathrm{inf} \big\{ r \in \textbf{N}  : r^2 \cdot  \pi^{\mathrm{EP}}_{t,h,1} {\tiny \big(} r {\tiny \big)}    \geq n \big\}      . 
\end{align*} 

}

\noindent Under the assumption,

 {\small

 \begin{align*}
          \textbf{P}^+_{t,h} {\tiny \big[ }               0 \overset{+}{\longleftrightarrow} r              {\tiny \big]}  \asymp \underset{y \in \Lambda_r}{\sum} \textbf{P}^+_{t,h} {\tiny \big[ }               0 \overset{+}{\longleftrightarrow} \partial \Lambda_r    , \omega_{\mathrm{EP}, y \textbf{g}}  = 1          {\tiny \big]}  -   \textbf{P}^+_{t,h} {\tiny \big[ }     0 \overset{+}{\longleftrightarrow} \partial \Lambda_r    {\tiny \big]}  \cdot   \textbf{P}^+_{t,h} {\tiny \big[ } \omega_{\mathrm{EP}, y \textbf{g}}  = 1        {\tiny  \big]}   , 
 \end{align*}

 }
 
 \noindent for some $r>0$ it suffices to demonstrate that there exists constants for which,

{\small

\begin{align*}
   \left\{\!\begin{array}{ll@{}>{{}}l}
         \textbf{P}_T {\tiny \big[}   0 \overset{+}{\longleftrightarrow}  \textbf{g}  {\tiny \big]} \big/    F^{\prime}_1  {\tiny \big(} T , R_1 , R_2 , R_3 {\tiny \big) }  , \\   \\  
         \textbf{P}_{T^{\prime}} {\tiny \big[}   0 \overset{+}{\longleftrightarrow}  \textbf{g}  {\tiny \big]}   \big/  F^{\prime}_2 {\tiny \big(} T^{\prime} , R_1 , R_2 , R_3 {\tiny \big) }    , \\  \\         \textbf{P}_{t_c} {\tiny \big[}   0 \overset{+}{\longleftrightarrow}  \textbf{g}  {\tiny \big]}    \big/   F^{\prime}_3 {\tiny \big(} t_c  , R_1 , R_2 , R_3 {\tiny \big) }      , \\ \\   \textbf{P}_{T^{\prime\prime}} {\tiny \big[}   0 \overset{+}{\longleftrightarrow}  \textbf{g}  {\tiny \big]}  \big/  F^{\prime}_4 {\tiny \big(} T^{\prime\prime} , R_1 , R_2 , R_3 {\tiny \big) }      , \\ \\ \textbf{P}_{T^{\prime\prime\prime}} {\tiny \big[}   0 \overset{+}{\longleftrightarrow}  \textbf{g}  {\tiny \big]}  \big/   F^{\prime}_5 {\tiny \big(} T^{\prime\prime\prime} , R_1 , R_2 , R_3 {\tiny \big) }   ,
\end{array}\right.   \textit{ for $1 \leq R_1 \leq \underline{\chi}$} \asymp  1 ,  \end{align*} } 
 
 \noindent where,

 {\small \begin{align*} \left\{\!\begin{array}{ll@{}>{{}}l}
  F^{\prime}_1  {\tiny \big(} T , R_1 , R_2 , R_3 {\tiny \big) }   \equiv   \pi^{\mathrm{EP}}_{T,1, h} \big(  \varphi^{\mathrm{EP}} {\tiny \big( \underline{\chi}  \big)} \big) \equiv \pi_{T,1, h} \big(  \varphi^{\mathrm{EP}} {\tiny \big( \underline{\chi}  \big)} \big)   , \\   \\  F^{\prime}_2  {\tiny \big(} T^{\prime} , R_1 , R_2 , R_3 {\tiny \big) }  \equiv  \pi^{\mathrm{EP}}_{T^{\prime},1, h} \big(  \varphi^{\mathrm{EP}} {\tiny \big( \underline{\chi}  \big)}    \big)  \equiv  \pi_{T^{\prime},1, h} \big(  \varphi^{\mathrm{EP}} {\tiny \big( \underline{\chi}  \big)}    \big)     , \\   \\ F^{\prime}_3  {\tiny \big(} t_c  , R_1 , R_2 , R_3 {\tiny \big) }    \equiv     \pi^{\mathrm{EP}}_{t_c , 1,h} \big(  \varphi^{\mathrm{EP}} {\tiny \big( \underline{\chi}  \big)}   \big)  \equiv \pi_{t_c , 1,h} \big(  \varphi^{\mathrm{EP}} {\tiny \big( \underline{\chi}  \big)}   \big)  , \\   \\   F^{\prime}_4  {\tiny \big(} T^{\prime\prime}  , R_1 , R_2 , R_3 {\tiny \big) }  \equiv   \pi^{\mathrm{EP}}_{T^{\prime\prime},1,h} \big(  \varphi^{\mathrm{EP}} {\tiny \big( \underline{\chi}  \big)}   \big)  \equiv   \pi_{T^{\prime\prime},1,h} \big(  \varphi^{\mathrm{EP}} {\tiny \big( \underline{\chi}  \big)}   \big)      ,  \\      \\   F^{\prime}_5   {\tiny \big(} T^{\prime\prime\prime} , R_1 , R_2 , R_3 {\tiny \big) }     \equiv   \pi^{\mathrm{EP}}_{T^{\prime\prime\prime},1,h} \big(  \varphi^{\mathrm{EP}} {\tiny \big( \underline{\chi}  \big)}    \big) \equiv \pi_{T^{\prime\prime\prime},1,h} \big(  \varphi^{\mathrm{EP}} {\tiny \big( \underline{\chi}  \big)}    \big)       ,     
\end{array}\right.   \textit{ for $1 \leq R_1 \leq \underline{\chi}$} , \\ \\ \tag{3.3.1.5.1}
\end{align*}

\noindent from which one has that,

{\small

\begin{align*}
     (3.3.1.5.1) \gtrsim  \textbf{P}_{t,h} {\tiny \big[ }           \textit{1-arm event to the distance $R_1$}          {\tiny \big]  } \overset{\big( \textbf{Lemma}\text{ }  \textit{8.5},\text{ } [11]\big)}{\gtrsim} \textbf{P}_{t,h} {\tiny \big[  }          \textit{1-arm event to the dis-} \\ \textit{tance $R_1$}         {\tiny \big] }  + h \cdot   \underset{y \in \Lambda_{R_1}}{\sum}  \textbf{P}_{t,h} {\tiny \big[  }      0 \overset{+}{\longleftrightarrow} y         {\tiny \big] }    \gtrsim  \pi^{\mathrm{EP}}_{t,1,h}   {\tiny \big( R \big)} \\ \equiv  \pi^{\mathrm{EP}}_{t,1,h}  {\tiny \big( \underline{\chi}  \big)}    \gtrsim    \pi^{\mathrm{EP}}_{t,1,h} \big(  \varphi^{\mathrm{EP}} {\tiny \big( \underline{\chi}  \big)}   \big)   , 
\end{align*}

\begin{align*}
     (3.3.1.5.1) \overset{\big( \textbf{Lemma}\text{ }  \textit{8.5}, \text{ }[11]\big)}{\lesssim}     \pi^{\mathrm{EP}}_{t,1,h} {\tiny \big( R \big)}        \equiv   \pi^{\mathrm{EP}}_{t,1,h}  {\tiny \big( \underline{\chi}  \big)}       , 
\end{align*}

}

\noindent corresponding to the first collection of relations; 

{\small \begin{align*}
     \left\{\!\begin{array}{ll@{}>{{}}l}
         \textbf{P}_T {\tiny \big[}   0 \overset{+}{\longleftrightarrow}  \textbf{g}  {\tiny \big]}  \big/    F^{\prime}_6  {\tiny \big(} T , R_1 , R_2 , R_3 {\tiny \big) }   ,   \\  \\ 
         \textbf{P}_{T^{\prime}} {\tiny \big[}   0 \overset{+}{\longleftrightarrow}  \textbf{g}  {\tiny \big]} \big/     F^{\prime}_7 {\tiny \big(} T^{\prime} , R_1 , R_2 , R_3 {\tiny \big) }       , \\      \\     \textbf{P}_{t_c} {\tiny \big[}   0 \overset{+}{\longleftrightarrow}  \textbf{g}  {\tiny \big]}  \big/     F^{\prime}_8 {\tiny \big(} t_c  , R_1 , R_2 , R_3 {\tiny \big) }     , \\   \\ \textbf{P}_{T^{\prime\prime}} {\tiny \big[}   0 \overset{+}{\longleftrightarrow}  \textbf{g}  {\tiny \big]}  \big/  F^{\prime}_9 {\tiny \big(} T^{\prime\prime} , R_1 , R_2 , R_3 {\tiny \big) }   , \\ \\ \textbf{P}_{T^{\prime\prime\prime}} {\tiny \big[}   0 \overset{+}{\longleftrightarrow}  \textbf{g}  {\tiny \big]}  \big/  F^{\prime}_{10} {\tiny \big(} T^{\prime\prime\prime} , R_1 , R_2 , R_3 {\tiny \big) }     ,
\end{array}\right. \textit{ for $\underline{\chi}  <  R_2 \leq \textbf{L}$}      \asymp  1 \end{align*}  } 
 
 \noindent where,

{\small  \begin{align*} \left\{\!\begin{array}{ll@{}>{{}}l}
    F^{\prime}_6  {\tiny \big(} T , R_1 , R_2 , R_3 {\tiny \big) }  \equiv   \pi^{\mathrm{EP}}_{ T ,1,h} \big(  \varphi^{\mathrm{EP}} {\tiny \big(} \textbf{L} \big/  \underline{\chi}  {\tiny \big)}   \big)  \equiv \pi_{ T ,1,h} \big(  \varphi^{\mathrm{EP}} {\tiny \big(} \textbf{L} \big/  \underline{\chi}  {\tiny \big)}   \big)   , \\   \\     F^{\prime}_7  {\tiny \big(} T^{\prime} , R_1 , R_2 , R_3 {\tiny \big) }  \equiv   \pi^{\mathrm{EP}}_{T^{\prime},1 ,h} \big(  \varphi^{\mathrm{EP}} {\tiny \big(} \textbf{L} \big/  \underline{\chi}  {\tiny \big)}   \big) \equiv \pi_{T^{\prime},1 ,h} \big(  \varphi^{\mathrm{EP}} {\tiny \big(} \textbf{L} \big/  \underline{\chi}  {\tiny \big)}   \big)        , \\     \\    F^{\prime}_8  {\tiny \big(} t_c  , R_1 , R_2 , R_3 {\tiny \big) }    \equiv  \pi^{\mathrm{EP}}_{t_c , 1,h} \big(  \varphi^{\mathrm{EP}} {\tiny \big(} \textbf{L} \big/  \underline{\chi}  {\tiny \big)}   \big) \equiv  \pi_{t_c , 1,h} \big(  \varphi^{\mathrm{EP}} {\tiny \big(} \textbf{L} \big/  \underline{\chi}  {\tiny \big)}   \big)     , \\  \\     F^{\prime}_9  {\tiny \big(} T^{\prime\prime} , R_1 , R_2 , R_3 {\tiny \big) }   \equiv \pi^{\mathrm{EP}}_{T^{\prime\prime},1,h} \big(  \varphi^{\mathrm{EP}} {\tiny \big(} \textbf{L} \big/  \underline{\chi}  {\tiny \big)}   \big)  \equiv  \pi_{T^{\prime\prime},1,h} \big(  \varphi^{\mathrm{EP}} {\tiny \big(} \textbf{L} \big/  \underline{\chi}  {\tiny \big)}   \big)   ,  \\     \\   F^{\prime}_{10}  {\tiny \big(} T^{\prime\prime\prime } , R_1 , R_2 , R_3 {\tiny \big) }      \equiv       \pi^{\mathrm{EP}}_{T^{\prime\prime\prime },1, h} \big(  \varphi^{\mathrm{EP}} {\tiny \big(} \textbf{L} \big/  \underline{\chi}  {\tiny \big)}   \big)  \equiv  \pi_{T^{\prime\prime\prime },1, h} \big(  \varphi^{\mathrm{EP}} {\tiny \big(} \textbf{L} \big/  \underline{\chi}  {\tiny \big)}   \big)  ,   
\end{array}\right.   \textit{ for $\underline{\chi}  <  R_2 \leq \textbf{L}$}      ,  \\ \\ \tag{3.3.1.5.2} 
\end{align*} }

\noindent from which one has that,

{\small

\begin{align*}
     (3.3.1.5.2)   \overset{\big( \textbf{Lemma}\text{ }  \textit{8.5}, \text{ }[11]\big)}{\gtrsim }    \pi^{\mathrm{EP}}_{t,1,h}   \big(  \varphi^{\mathrm{EP}} {\tiny \big(} \textbf{L} \big/  \underline{\chi}  {\tiny \big)}   \big)    , 
\end{align*}

\begin{align*}
     (3.3.1.5.2) \overset{\big( \textbf{Lemma}\text{ }  \textit{8.5}, \text{ }[11]\big)}{\lesssim}     \pi^{\mathrm{EP}}_{t,1,h}  {\tiny \big( R \big)}      \equiv   \pi^{\mathrm{EP}}_{t,1,h}   {\tiny \big( \textbf{L} \big/ \underline{\chi} \big)}   \lesssim   \pi^{\mathrm{EP}}_{t,1,h}   \big(  \varphi^{\mathrm{EP}} {\tiny \big(} \textbf{L} \big/  \underline{\chi} {\tiny \big)}   \big)     , 
\end{align*}

}

\noindent corresponding to the second collection of relations;

\begin{align*}
     \left\{\!\begin{array}{ll@{}>{{}}l}
         \textbf{P}_T {\tiny \big[}   0 \overset{+}{\longleftrightarrow}  \textbf{g}  {\tiny \big]} \big/   F^{\prime}_{11}  {\tiny \big(} T , R_1 , R_2 , R_3 {\tiny \big) }   , \\   \\  
         \textbf{P}_{T^{\prime}} {\tiny \big[}   0 \overset{+}{\longleftrightarrow}  \textbf{g}  {\tiny \big]}   \big/    F^{\prime}_{12} {\tiny \big(} T^{\prime} , R_1 , R_2 , R_3 {\tiny \big) }  , \\      \\     \textbf{P}_{t_c} {\tiny \big[}   0 \overset{+}{\longleftrightarrow}  \textbf{g}  {\tiny \big]}   \big/   F^{\prime}_{13} {\tiny \big(} t_c  , R_1 , R_2 , R_3 {\tiny \big) }    , \\   \\ \textbf{P}_{T^{\prime\prime}} {\tiny \big[}   0 \overset{+}{\longleftrightarrow}  \textbf{g}  {\tiny \big]}  \big/ F^{\prime}_{14} {\tiny \big(} T^{\prime\prime} , R_1 , R_2 , R_3 {\tiny \big) }    , \\ \\ \textbf{P}_{T^{\prime\prime\prime}} {\tiny \big[}   0 \overset{+}{\longleftrightarrow}  \textbf{g}  {\tiny \big]}  \big/  F^{\prime}_{15} {\tiny \big(} T^{\prime\prime\prime} , R_1 , R_2 , R_3 {\tiny \big) }      ,
\end{array}\right.  \textit{ for $\textbf{L} <  R_3  $}    \asymp  1  , \end{align*} }

\noindent where,

 {\small \begin{align*} \left\{\!\begin{array}{ll@{}>{{}}l}
         F^{\prime}_{11}  {\tiny \big(} T , R_1 , R_2 , R_3 {\tiny \big) }    \equiv          \pi^{\mathrm{EP}}_{T,1,h}   \big(  \varphi^{\mathrm{EP}} {\tiny \big(} \textbf{L} \cdot  \underline{\chi}  {\tiny \big)}   \big) \equiv   \pi_{T,1,h}   \big(  \varphi^{\mathrm{EP}} {\tiny \big(} \textbf{L} \cdot  \underline{\chi}  {\tiny \big)}   \big)     , \\  \\   F^{\prime}_{12}  {\tiny \big(} T^{\prime} , R_1 , R_2 , R_3 {\tiny \big) }   \equiv          \pi^{\mathrm{EP}}_{T^{\prime},1,h}   \big(  \varphi^{\mathrm{EP}} {\tiny \big(} \textbf{L} \cdot  \underline{\chi}  {\tiny \big)}   \big) \equiv   \pi_{T^{\prime},1,h}   \big(  \varphi^{\mathrm{EP}} {\tiny \big(} \textbf{L} \cdot  \underline{\chi}  {\tiny \big)}   \big)     , \\    \\    F^{\prime}_{13}  {\tiny \big(} t_c  , R_1 , R_2 , R_3 {\tiny \big) }    \equiv          \pi^{\mathrm{EP}}_{t_c,1,h}   \big(  \varphi^{\mathrm{EP}} {\tiny \big(} \textbf{L} \cdot  \underline{\chi}  {\tiny \big)}   \big) \equiv   \pi_{t_c,1,h}   \big(  \varphi^{\mathrm{EP}} {\tiny \big(} \textbf{L} \cdot  \underline{\chi}  {\tiny \big)}   \big)      , \\    \\ F^{\prime}_{14}  {\tiny \big(} T^{\prime\prime}  , R_1 , R_2 , R_3 {\tiny \big) }  \equiv          \pi^{\mathrm{EP}}_{T^{\prime\prime},1,h}   \big(  \varphi^{\mathrm{EP}} {\tiny \big(} \textbf{L} \cdot  \underline{\chi}  {\tiny \big)}   \big) \equiv   \pi_{T^{\prime\prime},1,h}   \big(  \varphi^{\mathrm{EP}} {\tiny \big(} \textbf{L} \cdot  \underline{\chi}  {\tiny \big)}   \big)          ,  \\  \\     F^{\prime}_{15}  {\tiny \big(} T^{\prime\prime\prime}  , R_1 , R_2 , R_3 {\tiny \big) }  \equiv          \pi^{\mathrm{EP}}_{T^{\prime\prime\prime},1,h}   \big(  \varphi^{\mathrm{EP}} {\tiny \big(} \textbf{L} \cdot  \underline{\chi}  {\tiny \big)}   \big) \equiv   \pi_{T^{\prime\prime\prime},1,h}   \big(  \varphi^{\mathrm{EP}} {\tiny \big(} \textbf{L} \cdot  \underline{\chi}  {\tiny \big)}   \big)    ,   
\end{array}\right.   \textit{ for $\textbf{L} <  R_3  $} ,     \\ \\ \tag{3.3.1.5.3}  
\end{align*}

}

\noindent from which one has that,

{\small

\begin{align*}
     (3.3.1.5.3)  \overset{\big( \textbf{Lemma} \text{ } \textit{8.5}, \text{ }[11]\big)}{\gtrsim} \pi^{\mathrm{EP}}_{t,1,h}   \big(  \varphi^{\mathrm{EP}} {\tiny \big(} \textbf{L} \cdot  \underline{\chi}  {\tiny \big)}   \big)    , 
\end{align*}

\begin{align*}
     (3.3.1.5.3) \overset{\big( \textbf{Lemma}\text{ }  \textit{8.5}, \text{ }[11]\big)}{\lesssim}  \pi^{\mathrm{EP}}_{t,1,h}   \big(  \varphi^{\mathrm{EP}} {\tiny \big(} \textbf{L} \cdot  \underline{\chi}  {\tiny \big)}   \big)      , 
\end{align*}

}

\noindent corresponding to the third collection of relations, from which we conclude the argument. \boxed{}

\subsection{Corollary \textit{3.3.2.4} (scaling relations in the presence of an external field)}

\noindent \textit{Proof of Corollary 3.3.2.4}. Straightforwardly one can define counterparts to the above objects introduced for the argument of \textbf{Theorem} \textit{3.3.1.5} by replacing $\textbf{P}^+_{\rho,h} {\tiny \big[ \cdot \big]}$ wherever $\textbf{P}^+_{t,h} {\tiny \big[ \cdot \big]}$ appears. To this end it suffices to demonstrate that there exists constants for which,

{\small

\begin{align*}
   \left\{\!\begin{array}{ll@{}>{{}}l}
          \textbf{P}_{\rho_1} {\tiny \big[}   0 \overset{+}{\longleftrightarrow}  \textbf{g}  {\tiny \big]} \big/  G^{\prime\prime\prime}_1 {\tiny \big( }  \rho_1 , R_1 , R_2 , R_3  {\tiny \big)}  , \\   \\  
         \textbf{P}_{\rho_2} {\tiny \big[}   0 \overset{+}{\longleftrightarrow}  \textbf{g}  {\tiny \big]}  \big/  G^{\prime\prime\prime}_2  {\tiny \big( }  \rho_2 , R_1 , R_2 , R_3  {\tiny \big)} , \\ \\          \textbf{P}_{\rho^{\prime}} {\tiny \big[}   0 \overset{+}{\longleftrightarrow}  \textbf{g}  {\tiny \big]}  \big/ G^{\prime\prime\prime}_3  {\tiny \big( }  \rho^{\prime} , R_1 , R_2 , R_3  {\tiny \big)}    , \\ \\   \textbf{P}_{\rho_3} {\tiny \big[}   0 \overset{+}{\longleftrightarrow}  \textbf{g}  {\tiny \big]} \big/ G^{\prime\prime\prime}_4  {\tiny \big( }  \rho_3 , R_1 , R_2 , R_3  {\tiny \big)}   , \\ \\ \textbf{P}_{\rho_4} {\tiny \big[}   0 \overset{+}{\longleftrightarrow}  \textbf{g}  {\tiny \big]}  \big/ G^{\prime\prime\prime}_5  {\tiny \big( }  \rho_4 , R_1 , R_2 , R_3  {\tiny \big)}    ,
\end{array}\right.   \textit{ for $1 \leq R_1 \leq {\chi_{\mathrm{GD}}}$} \asymp  1 \end{align*}}

 \noindent where, 
 
 {\small \begin{align*} \left\{\!\begin{array}{ll@{}>{{}}l}
          G^{\prime\prime\prime}_1 {\tiny \big( }  \rho_1 , R_1 , R_2 , R_3  {\tiny \big)}     \equiv \pi^{\mathrm{GD}}_{\rho_1 ,1,h}  \big( \varphi^{\mathrm{GD}}   {\tiny \big( \chi_{\mathrm{GD}} \big)}   \big)  \equiv \pi_{\rho_1 ,1,h}  \big( \varphi^{\mathrm{GD}}   {\tiny \big( \chi_{\mathrm{GD}} \big)}   \big)   , \\  \\ G^{\prime\prime\prime}_2 {\tiny \big( }  \rho_2  , R_1 , R_2 , R_3  {\tiny \big)}    \equiv \pi^{\mathrm{GD}}_{\rho_2 ,1,h}  \big( \varphi^{\mathrm{GD}}   {\tiny \big( \chi_{\mathrm{GD}} \big)}   \big)  \equiv \pi_{\rho_2 ,1,h}  \big( \varphi^{\mathrm{GD}}   {\tiny \big( \chi_{\mathrm{GD}} \big)}   \big)    , \\    \\  G^{\prime\prime\prime}_3  {\tiny \big( }  \rho^{\prime} , R_1 , R_2 , R_3  {\tiny \big)}    \equiv \pi^{\mathrm{GD}}_{\rho^{\prime} ,1,h}  \big( \varphi^{\mathrm{GD}}   {\tiny \big( \chi_{\mathrm{GD}} \big)}   \big)  \equiv \pi_{\rho^{\prime} ,1,h}  \big( \varphi^{\mathrm{GD}}   {\tiny \big( \chi_{\mathrm{GD}} \big)}   \big)     , \\   \\ G^{\prime\prime\prime}_4   {\tiny \big( }  \rho_3  , R_1 , R_2 , R_3  {\tiny \big)}    \equiv \pi^{\mathrm{GD}}_{\rho_3 ,1,h}  \big( \varphi^{\mathrm{GD}}   {\tiny \big( \chi_{\mathrm{GD}} \big)}   \big)  \equiv \pi_{\rho_3 ,1,h}  \big( \varphi^{\mathrm{GD}}   {\tiny \big( \chi_{\mathrm{GD}} \big)}   \big) ,  \\    \\    G^{\prime\prime\prime}_5   {\tiny \big( }  \rho_4  , R_1 , R_2 , R_3  {\tiny \big)}   \equiv       \pi^{\mathrm{GD}}_{\rho_4 ,1,h}  \big( \varphi^{\mathrm{GD}}   {\tiny \big( \chi_{\mathrm{GD}} \big)}   \big)   \equiv \pi_{\rho_4 ,1,h}  \big( \varphi^{\mathrm{GD}}   {\tiny \big( \chi_{\mathrm{GD}} \big)}   \big)           ,  
\end{array}\right.  \textit{ for $1 \leq R_1 \leq {\chi_{\mathrm{GD}}}$}  ,  \\ \\ \tag{3.3.2.4.1}
\end{align*}     } 

\noindent from which one has that,

{\small

\begin{align*}
(3.3.2.4.1) \overset{\big( \textbf{Lemma} \text{ } \textit{8.5},\text{ } [11]\big)}{\gtrsim}  \pi^{\mathrm{GD}}_{\rho,1,h}  {\tiny \big( \chi_{\mathrm{GD}} \big)} {\gtrsim}  \pi^{\mathrm{GD}}_{\rho,1,h} \big( \varphi^{\mathrm{GD}}   {\tiny \big( \chi_{\mathrm{GD}} \big)}   \big)  ,
\end{align*}

\begin{align*}
(3.3.2.4.1) \overset{\big( \textbf{Lemma} \textit{8.5}, \text{ }[11]\big)}{\lesssim}   \pi^{\mathrm{GD}}_{\rho ,1,h}  \big( \varphi^{\mathrm{GD}}   {\tiny \big( \chi_{\mathrm{GD}} \big)}   \big)    ,
\end{align*}

}

\noindent corresponding to the first collection of relations;  

\begin{align*}
   \left\{\!\begin{array}{ll@{}>{{}}l}
         \textbf{P}_{\rho_1} {\tiny \big[}   0 \overset{+}{\longleftrightarrow}  \textbf{g}  {\tiny \big]} \big/ G^{\prime\prime\prime}_6 {\tiny \big( }  \rho_1 , R_1 , R_2 , R_3  {\tiny \big)}     ,  \\ \\  
         \textbf{P}_{\rho_2} {\tiny \big[}   0 \overset{+}{\longleftrightarrow}  \textbf{g}  {\tiny \big]}   \big/ G^{\prime\prime\prime}_7   {\tiny \big( }  \rho_2 , R_1 , R_2 , R_3  {\tiny \big)}     , \\ \\          \textbf{P}_{\rho^{\prime}} {\tiny \big[}   0 \overset{+}{\longleftrightarrow}  \textbf{g}  {\tiny \big]}  \big/    G^{\prime\prime\prime}_8  {\tiny \big( }  \rho^{\prime} , R_1 , R_2 , R_3  {\tiny \big)}     , \\  \\  \textbf{P}_{\rho_3} {\tiny \big[}   0 \overset{+}{\longleftrightarrow}  \textbf{g}  {\tiny \big]}   \big/ G^{\prime\prime\prime}_9  {\tiny \big( }  \rho_3 , R_1 , R_2 , R_3  {\tiny \big)}     , \\ \\ \textbf{P}_{\rho_4} {\tiny \big[}   0 \overset{+}{\longleftrightarrow}  \textbf{g}  {\tiny \big]} \big/  G^{\prime\prime\prime}_{10} {\tiny \big( }  \rho_4 , R_1 , R_2 , R_3  {\tiny \big)}  ,
\end{array}\right.   \textit{ for ${\chi}_{\mathrm{GD}}  <  R_2 \leq L_{\mathrm{GD}}$}     \asymp 1 \end{align*} }

 \noindent where,

 {\small \begin{align*} \left\{\!\begin{array}{ll@{}>{{}}l}
       G^{\prime\prime\prime}_6 {\tiny \big( }  \rho_1 , R_1 , R_2 , R_3  {\tiny \big)}      \equiv         \pi^{\mathrm{GD}}_{\rho_1,1,h} \big( \varphi^{\mathrm{GD}} {\tiny \big( L_{\mathrm{GD}} {\tiny \big/ } \chi_{\mathrm{GD}} \big)} \big)   \equiv   \pi_{\rho_1,1,h} \big( \varphi^{\mathrm{GD}} {\tiny \big( L_{\mathrm{GD}} {\tiny \big/ } \chi_{\mathrm{GD}} \big)} \big)        , \\  \\  G^{\prime\prime\prime}_7 {\tiny \big( }  \rho_2  , R_1 , R_2 , R_3  {\tiny \big)} \equiv        \pi^{\mathrm{GD}}_{\rho_2,1,h} \big( \varphi^{\mathrm{GD}} {\tiny \big( L_{\mathrm{GD}} {\tiny \big/ } \chi_{\mathrm{GD}} \big)} \big)   \equiv   \pi_{\rho_2,1,h} \big( \varphi^{\mathrm{GD}} {\tiny \big( L_{\mathrm{GD}} {\tiny \big/ } \chi_{\mathrm{GD}} \big)} \big)                 , \\  \\   G^{\prime\prime\prime}_8  {\tiny \big( }  \rho^{\prime} , R_1 , R_2 , R_3  {\tiny \big)}  \equiv         \pi^{\mathrm{GD}}_{\rho^{\prime},1,h} \big( \varphi^{\mathrm{GD}} {\tiny \big( L_{\mathrm{GD}} {\tiny \big/ } \chi_{\mathrm{GD}} \big)} \big)   \equiv   \pi_{\rho^{\prime},1,h} \big( \varphi^{\mathrm{GD}} {\tiny \big( L_{\mathrm{GD}} {\tiny \big/ } \chi_{\mathrm{GD}} \big)} \big)          , \\    \\  G^{\prime\prime\prime}_9   {\tiny \big( }  \rho_3  , R_1 , R_2 , R_3  {\tiny \big)}    \equiv      \pi^{\mathrm{GD}}_{\rho_3,1,h} \big( \varphi^{\mathrm{GD}} {\tiny \big( L_{\mathrm{GD}} {\tiny \big/ } \chi_{\mathrm{GD}} \big)} \big)   \equiv   \pi_{\rho_3,1,h} \big( \varphi^{\mathrm{GD}} {\tiny \big( L_{\mathrm{GD}} {\tiny \big/ } \chi_{\mathrm{GD}} \big)} \big)             ,  \\  \\     G^{\prime\prime\prime}_{10}   {\tiny \big( }  \rho_4  , R_1 , R_2 , R_3  {\tiny \big)} \equiv       \pi^{\mathrm{GD}}_{\rho_4,1,h} \big( \varphi^{\mathrm{GD}} {\tiny \big( L_{\mathrm{GD}} {\tiny \big/ } \chi_{\mathrm{GD}} \big)} \big)   \equiv   \pi_{\rho_4,1,h} \big( \varphi^{\mathrm{GD}} {\tiny \big( L_{\mathrm{GD}} {\tiny \big/ } \chi_{\mathrm{GD}} \big)} \big)       ,                          
\end{array}\right.  \end{align*}

\begin{align*} \textit{ for ${\chi}_{\mathrm{GD}}  <  R_2 \leq L_{\mathrm{GD}}$}   , \\ \\ \tag{3.3.2.4.2} 
\end{align*}

\noindent from which one has that,

{\small

\begin{align*}
(3.3.2.4.2) \overset{\big( \textbf{Lemma} \text{ } \textit{8.5},\text{ } [11]\big)}{\gtrsim}   \pi^{\mathrm{GD}}_{\rho,1,h}  {\tiny \big( L_{\mathrm{GD}} {\tiny \big/ } \chi_{\mathrm{GD}} \big)}  \gtrsim    \pi^{\mathrm{GD}}_{\rho,1,h} \big( \varphi^{\mathrm{GD}} {\tiny \big( L_{\mathrm{GD}} {\tiny \big/ } \chi_{\mathrm{GD}} \big)} \big)   ,
\end{align*}

\begin{align*}
(3.3.2.4.2) \overset{\big( \textbf{Lemma} \text{ } \textit{8.5}, \text{ }[11]\big)}{\lesssim} \pi^{\mathrm{GD}}_{\rho,1,h}  {\tiny \big( L_{\mathrm{GD}} {\tiny \big/ } \chi_{\mathrm{GD}} \big)}  \lesssim \pi^{\mathrm{GD}}_{\rho,1,h} \big( \varphi^{\mathrm{GD}} {\tiny \big( L_{\mathrm{GD}} {\tiny \big/ } \chi_{\mathrm{GD}} \big)} \big)     ,
\end{align*} 

}

\noindent corresponding to the second collection of relations; 

{\small \begin{align*}
   \left\{\!\begin{array}{ll@{}>{{}}l}
         \textbf{P}_{\rho_1} {\tiny \big[}   0 \overset{+}{\longleftrightarrow}  \textbf{g}  {\tiny \big]} \big/  G^{\prime\prime\prime}_{11}  {\tiny \big( }  \rho_1 , R_1 , R_2 , R_3  {\tiny \big)}   ,   \\  \\ 
         \textbf{P}_{\rho_2} {\tiny \big[}   0 \overset{+}{\longleftrightarrow}  \textbf{g}  {\tiny \big]} \big/  G^{\prime\prime\prime}_{12}  {\tiny \big( }  \rho_2 , R_1 , R_2 , R_3  {\tiny \big)}     , \\ \\          \textbf{P}_{\rho^{\prime}} {\tiny \big[}   0 \overset{+}{\longleftrightarrow}  \textbf{g}  {\tiny \big]}   \big/  G^{\prime\prime\prime}_{13}  {\tiny \big( }  \rho^{\prime} , R_1 , R_2 , R_3  {\tiny \big)}   , \\  \\  \textbf{P}_{\rho_3} {\tiny \big[}   0 \overset{+}{\longleftrightarrow}  \textbf{g}  {\tiny \big]}  \big/  G^{\prime\prime\prime}_{14}  {\tiny \big( }  \rho_3 , R_1 , R_2 , R_3  {\tiny \big)}  , \\ \\ \textbf{P}_{\rho_4} {\tiny \big[}   0 \overset{+}{\longleftrightarrow}  \textbf{g}  {\tiny \big]} \big/  G^{\prime\prime\prime}_{15} {\tiny \big( }  \rho_4 , R_1 , R_2 , R_3  {\tiny \big)}    ,
\end{array}\right.    \textit{for $R_3 \geq L_{\mathrm{GD}}$}  \asymp  1  , \end{align*} }

\noindent where,

 {\small \begin{align*} \left\{\!\begin{array}{ll@{}>{{}}l}
             G^{\prime\prime\prime}_{11}  {\tiny \big( }  \rho_1 , R_1 , R_2 , R_3  {\tiny \big)}  \equiv  \pi^{\mathrm{GD}}_{\rho_1 ,1,h} \big(  \varphi^{\mathrm{GD}} {\tiny \big( \chi_{\mathrm{GD}}  \cdot L_{\mathrm{GD}} \big)}    \big)    \equiv  \pi_{\rho_1 ,1,h} \big(  \varphi^{\mathrm{GD}} {\tiny \big( \chi_{\mathrm{GD}}  \cdot L_{\mathrm{GD}} \big)}    \big)      , \\  \\   G^{\prime\prime\prime}_{12}  {\tiny \big( }  \rho_1 , R_1 , R_2 , R_3  {\tiny \big)}  \equiv  \pi^{\mathrm{GD}}_{\rho_2 ,1,h} \big(  \varphi^{\mathrm{GD}} {\tiny \big( \chi_{\mathrm{GD}}  \cdot L_{\mathrm{GD}} \big)}    \big)    \equiv  \pi_{\rho_2 ,1,h} \big(  \varphi^{\mathrm{GD}} {\tiny \big( \chi_{\mathrm{GD}}  \cdot L_{\mathrm{GD}} \big)}    \big)         , \\    \\   G^{\prime\prime\prime}_{13}  {\tiny \big( }  \rho_1 , R_1 , R_2 , R_3  {\tiny \big)}     \equiv  \pi^{\mathrm{GD}}_{\rho^{\prime} ,1,h} \big(  \varphi^{\mathrm{GD}} {\tiny \big( \chi_{\mathrm{GD}}  \cdot L_{\mathrm{GD}} \big)}    \big)    \equiv  \pi_{\rho^{\prime} ,1,h} \big(  \varphi^{\mathrm{GD}} {\tiny \big( \chi_{\mathrm{GD}}  \cdot L_{\mathrm{GD}} \big)}    \big)          , \\   \\   G^{\prime\prime\prime}_{14}  {\tiny \big( }  \rho_1 , R_1 , R_2 , R_3  {\tiny \big)}  \equiv  \pi^{\mathrm{GD}}_{\rho_3 ,1,h} \big(  \varphi^{\mathrm{GD}} {\tiny \big( \chi_{\mathrm{GD}}  \cdot L_{\mathrm{GD}} \big)}    \big)    \equiv  \pi_{\rho_3 ,1,h} \big(  \varphi^{\mathrm{GD}} {\tiny \big( \chi_{\mathrm{GD}}  \cdot L_{\mathrm{GD}} \big)}    \big)           ,  \\    \\    G^{\prime\prime\prime}_{15}  {\tiny \big( }  \rho_1 , R_1 , R_2 , R_3  {\tiny \big)}   \equiv  \pi^{\mathrm{GD}}_{\rho_4 ,1,h} \big(  \varphi^{\mathrm{GD}} {\tiny \big( \chi_{\mathrm{GD}}  \cdot L_{\mathrm{GD}} \big)}    \big)    \equiv  \pi_{\rho_4 ,1,h} \big(  \varphi^{\mathrm{GD}} {\tiny \big( \chi_{\mathrm{GD}}  \cdot L_{\mathrm{GD}} \big)}    \big)      ,                 
\end{array}\right. \end{align*}
   
   \begin{align*} \textit{for $R_3 \geq L_{\mathrm{GD}}$} , \\ \\ \tag{3.3.2.4.3}  
\end{align*}

}

\noindent from which one has that,

{\small

\begin{align*}
(3.3.2.4.3) \overset{\big( \textbf{Lemma} \text{ } \textit{8.5},\text{ } [11]\big)}{\gtrsim}   \pi^{\mathrm{GD}}_{\rho,1,h}  {\tiny \big( \chi_{\mathrm{GD}}  \cdot L_{\mathrm{GD}} \big)}  {\gtrsim}   \pi^{\mathrm{GD}}_{\rho,1,h} \big(  \varphi^{\mathrm{GD}} {\tiny \big( \chi_{\mathrm{GD}}  \cdot L_{\mathrm{GD}} \big)}    \big) ,
\end{align*}

\begin{align*}
(3.3.2.4.3) \overset{\big( \textbf{Lemma} \text{ } \textit{8.5}, \text{ }[11]\big)}{\lesssim}   \pi^{\mathrm{GD}}_{\rho,1,h}  {\tiny \big( \chi_{\mathrm{GD}}  \cdot L_{\mathrm{GD}} \big)} \lesssim \pi^{\mathrm{GD}}_{\rho,1,h} \big(  \varphi^{\mathrm{GD}} {\tiny \big( \chi_{\mathrm{GD}}  \cdot L_{\mathrm{GD}} \big)}    \big)   ,
\end{align*}

}

\noindent corresponding to the third collection of relations, from which we conclude the argument. \boxed{}

\begin{figure}
\begin{center}
\includegraphics[width=0.8\columnwidth]{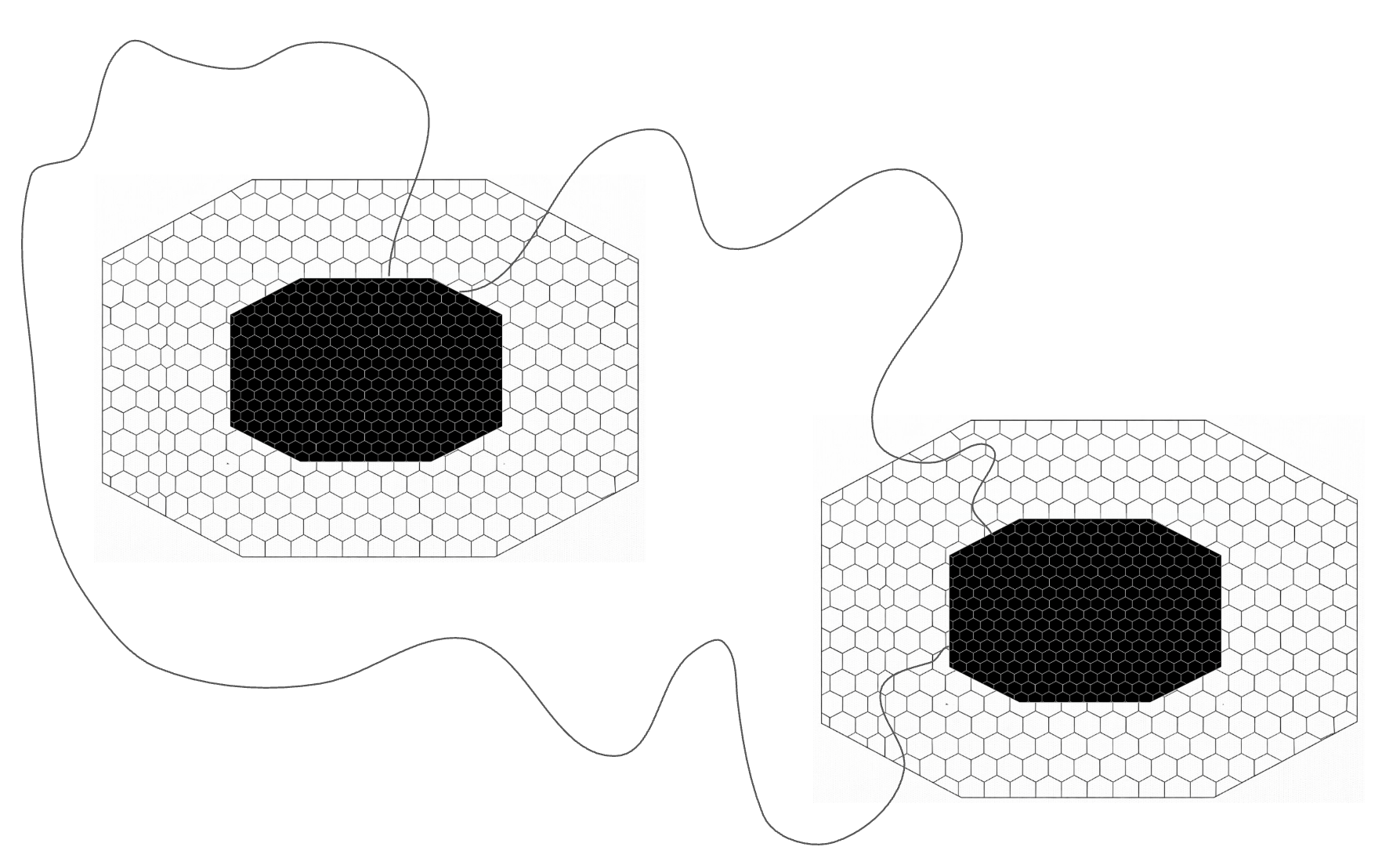}
\end{center}
\caption{\textit{A depiction of two connectivity events betwen primal petals of an inner flower domain; such events were considered in this work to formulate how the notion of dependencies impact various macoscopic behaviors which are ultimately related to scaling relations in the critical and near-critical regimes of two new models of interest.}}
\end{figure}  

\section{Conclusion}

\noindent In this paper we demonstrated how time dependencies can be used to consider implications of results previously obtained by Duminil-Copin and Manolescu for scaling relations of the planar Random-Cluster model, [11]. Prompted by a recent question of Alves, Amir, Baldasso and Teixeira, [1], the authors were interested in determining whether the bootstrap percolation model that they examined, which shares connections with time behaviors of Glauber dynamics of the Ising model, could be interpreted through a similar perspective. Importantly, while some similarities between the scaling relations exist (vaguely speaking, that there exists crossing events whose behaviors can be quantitatively expressed in the near, and at, critical regimes), the impact of the update rule, lack of parafermionic observable and several related observations emphasized throughout the paper shape a different set of relations underlying scaling relations for the dynamical elliptic percolation model under the bootstrap and hence, for Glauber dynamics of the Ising model. To accomodate specific characteristics of these two models we discussed, at length, not only how the breakdown of an equivalence between the correlation and characteristic lengths implies that a broader collection of scaling relations is expected to hold, but also how these relations are dependent upon connections between the derivative of a nondecreasing event and the time-dependent influence term apearing in the OSSS inequality. To circumvent points of the argument presented by Duminil-Copin and Manolescu which make use of the Spatial Markov property for the planar Random-Cluster model we instead performed several manipulations to obtain the desired up to constants estimates. Such manipulations serve a great role in obtaining other main results underlying the scaling relations for each of the two models of interest considered in this work.

\section{Acknowledgments}

The author began reading the Duminil-Copin, Manolescu reference for scaling relations around the middle, or end, of the summer of 2023. Later he discovered the paper due to Alves, Amir, Baldasso and Teixeira earlier this year, which lead to this paper after having consulted, several times (within the first few months of this year), Manolescu's summary of the scaling relations paper from a previous recording of the Percolation Today online seminar which is available on YouTube. The general points of discussion of this online seminar were helpful in characterizing how discontinuity appears in the phase transition of the planar Random-Cluster model. However, formulating arguments for dependent percolation models (such as the bootstrap percolation model examined in this work) is beyond the scope of the comments provided in the Percolation Today seminar provided by Manolescu (in particular that seminar makes no mention of the graphical representation as there is no modification introduced to the OSSS inequality that is associated with the revealment procedure of percolation configurations for the FK-Ising model). To further build upon previously explored methods in the literature, in this work the author developed several arguments underlying time-dependent defects that can arise in flower domains for bootstrap percolation; the estimates on such crossing probabilities in single and double petal flower domains were then related to up to constants estimates for the derivatives of nondecreasing events conditioned on thinned graphical representations appearing for both the bootstrap percolation model and for Glauber dynamics of the Ising model. The author also consulted a few of Teixeira's presentations at various online seminars on YouTube, however the perspective of those talks largely focuses on the renormalization group formalism. This direction of research could be of interest to further explore in upcoming work at the interface between Mathematical Physics, Statistical Physics and Probability theory.

\section{References}

\noindent [1] Alves, A., Amir, G., Baldasso, R., Teixeira, A. Percolation phase transition on planar spin systems. Ann. Inst. H. Poincare Probab. Statist. \textbf{60}(4): 2549-2580 (2024). DOI: 10.1214/23-AIHP1410.

\bigskip

\noindent [2] Aoun, Y., Dober, M., Glazman, A. Phase Diagram of the Ashkin–Teller Model. Commun. Math. Phys. 405, 37 (2024). https://doi.org/10.1007/s00220-023-04925-0.

\bigskip

\noindent [3] Belov, P.A. The limit shape of the height function in the six-vertex model with
domain-wall boundary conditions. IOP Publishing Ltd, Journal of Physics 1697,
012086 (2020) https://doi.org/10.1088/1742-6596/1697/1/012086.

\bigskip

\noindent [4] Bogoliubov, N., Malyshev, C. The partition function of the four-vertex model in
inhomogeneous external field and trace statistics. J. Phys. A: Math. Theor. \textbf{52},
495002 (2020) https://doi.org/10.1088/1751-8121/ab526e.

\bigskip

\noindent [5] Di Francesco, P. Twenty vertex model and domino tilings of the aztec triangle.
The Electronic Journal of Combinatorics \textbf{28}, 4 (2021) https://doi.org/10.37236/
10227.

\bigskip

\noindent [6] Duminil-Copin, H. Parafermionic observables and their applications to planar statistical physics models. \textit{Ensaois Matematicos} \textbf{25}: 1-371 (2013). https://www.unige.ch/~duminil/publi/parafermion.pdf. 

\bigskip

\noindent [7] Duminil-Copin, H. Parafermionic observables and their applications. \textit{AMP Bulletin} (2015). https://www.unige.ch/~duminil/publi/2015IAMPbulletin.pdf.

\bigskip

\noindent [8] Duminil-Copin, H. Sharp threshold phenomena in statistical physics. \textit{Japanese Journal of Mathematics} \textbf{14}: 1-25 (2019). https://www.unige.ch/~duminil/publi/2018Takagi.pdf.

\bigskip

\noindent [9] Duminil-Copin, H., Glazman, A., Peled, R. and Spinka, Y. (2021). Macroscopic Loops in
the Loop O(n) model at Nienhuis’ Critical Point, J. Eur. Math. Soc. 23: 315-347.

\bigskip

\noindent [10] Duminil-Copin, H., Hongler, C. \& Nolin, P. Connection probabilities and RSW-type bounds for the FK Ising Model. \textit{Communications on Pure and Applied Mathematics} \textbf{64}(9): 1165-1198 (2011). https://www.unige.ch/~duminil/publi/RussoSeymourWelsh.pdf.

\bigskip

\noindent [11] Duminil-Copin, H., Manolescu, I. Planar Random-Cluster model: scaling relations. \textit{Forum of Mathematics, Pi}. \textbf{10}: 1-83 (2022). https://doi.org/fmp.2022.16.

\bigskip

\noindent [12] Duminil-Copin, H., Manolescu, I. \& Tassion, V. Planar Random-Cluster model: fractal properties of the critical phase. \textit{Probability Theory and Related Fields} \textbf{181}: 401-449 (2020).  https://www.unige.ch/~duminil/publi/2020criticalFK.pdf.

\bigskip

\noindent [13] Duminil-Copin, H. \& Smirnov, S. Conformal invariance of lattice models. \textit{Lecture Notes} (2012). https://www.unige.ch/~smirnov/papers/clay-j.pdf.

\bigskip

\noindent [14] Duminil-Copin, H. \& Smirnov, S. The convective constant of the honeycomb lattice equals $\sqrt{2+\sqrt{2}}$. \textit{Annals of Mathematics} \textbf{175}(3): 1653-1665 (2012). https://www.unige.ch/~smirnov/papers/saw-j.pdf.

\bigskip

\noindent [15] Duminil-Copin, H., Sidoravicius, V. \& Tassion, V. Continuity of the phase transition for planar Random-Cluster and Potts models for $1 \leq q \leq 4$. \textit{Communications in Mathematical Physics} \textbf{349}: 47-107 (2017). https://www.unige.ch/~duminil/publi/pottsPhaseTransition.pdf.

\bigskip

\noindent [16] Duminil-Copin, H. \& Tassion, V. Renormalization of crossing probabilities in the planar Random-Cluster model. \textit{Moscow Mathematical Journal} \textit{20} (4): 711-740. https://www.unige.ch/~duminil/publi/2019renormalizationCrossings.pdf.

\bigskip

\noindent [17] Duminil-Copin, H., Karrila, A., Manolescu, I., Oulamara, M. Delocalization of
the height function of the six-vertex model. Journal of the European Mathematical Society 26, 11 (2024) https://doi.org/10.4171/JEMS/1436.

\bigskip

\noindent [18] Duminil-Copin, H., Krachun, D., Kozlowski, K., Manolescu, I., Tikhonovskaya,
T. On the free energy of the six-vetex model. Communications in Mathematical
Physics 395, 1383–1430 (2022) https://doi.org/10.1007/s00220-022-04459-x.

\bigskip

\noindent [19] Duminil-Copin, H., Hongler, C., Nolin, P. Connection probabilities and RSW-type
bounds for the fk ising model. Communications on Pure and Applied Mathematics 64, 9 (2011) https://doi.org/10.1002/cpa.20370.

\bigskip

\noindent [20] Duminil-Copin, H., Garban, C., Pete, G. The Near-Critical Planar FK-Ising Model. Commun. Math. Phys. 326, 1–35 (2014). https://doi.org/10.1007/s00220-013-1857-0.

\bigskip

\noindent [21] Duminil-Copin, H. Sixty years of percolation. Proceedings of the International Congress of Mathematicians (ICM 2018): 2829-2856 (2019). $\mathrm{https://doi.org/10.1142/9789813272880 0162}$.

\bigskip

\noindent [22] Duminil-Copin, H., Garban, C., Tassion, V. Long-range models in 1D revisited. Ann. Inst. H. Poincaré Probab. Statist. \textbf{60} (1): 232-241 (February 2024). DOI: 10.1214/22-AIHP1355.

\bigskip

\noindent [23] Gorbunov, V., Korff, C., Stroppel, C. Yang-baxter algebras, convolutional alge-
bras, and grassmannians. Russian Math Surveys 75, 791–842 (2020) https://doi.
org/10.1070/RM9959.

\bigskip

\noindent [24] Kesten, H. and Zhang, Y. Strict inequalities for some critical exponents in two-dimensional percolation. \textit{Journal of Statistical Physics} \textbf{46}(5–6): 1031–1055 (1987). https://doi.org/10.1007/BF01011155.

\bigskip

\noindent [25] Lieb, E. The residual entropy of square ice. Phys. Rev. 162, 162–172 (1967)
https://doi.org/10.1103/PhysRev.162.162.

\bigskip

\noindent [26] Pauling, L. The structure and entropy of ice and of other crystals with some
randomness of atomic arrangement. J. Am. Chem. Soc. 57, 2680 (1935) https:
//doi.org/10.1021/ja01315a102.

\bigskip

\noindent [27] Pfister, C., Velenik, Y. Random-Cluster representation of the ashkin-teller model.
Journal of Statistical Physics 88, 1295–1331 (1997) https://doi.org/10.1007/
BF02732435.

\bigskip

\noindent [28] Rigas, P. Renormalization of crossing probabilities in the dilute Potts model. arXiv: 2111.10979 (2021). Submitted, undergoing revisions. https://doi.org/10.48550/arXiv.2111.10979. 

\bigskip

\noindent [29] Rigas, P. Correlation length lower bound for the random-field Potts model with the greedy lattice animal. Math. Notes \textbf{120}: 150-156 (2026). https://doi.org/10.1134/S0001434625602461. 

\bigskip

\noindent [30] Rigas, P. A computation of the covariance between two linear statistics for the Jellium model. To appear in Mathematical Notes (2027).

\bigskip

\noindent [31] Rigas, P. Intertwining vectors, and Boltzmann weight matrices, of a Solid-on-Solid model from the 20-vertex model. Int. J. Mod. Phys. B. \textbf{40}(25): 2650241 (2026). https://doi.org/10.1142/S0217979226502413.

\bigskip

\noindent [32] Rigas, P. Operator formalism for discretely holomorphic parafermions of the two-color Ashkin-Teller, loop O(1), staggered eight-vertex, odd eight-vertex, and abelian sandpile models. arXiv:2310.08212, Submitted. 
https://doi.org/10.48550/arXiv.2310.08212.

\bigskip

\noindent [33] Rigas, P. From logarithmic delocalization of the six-vertex height function under sloped boundary conditions to weakened crossing probability estimates for the Ashkin-Teller, generalized Random-Cluster, and $\big(q_{\sigma},q_{\tau}\big)$-cubic models (2024). Submitted. 
https://doi.org/10.48550/arXiv.2211.14934.

\bigskip

\noindent [34] Rigas, P. Phase transition for the long-range Ising model in lower dimensions, for $d < \alpha \leq d +1$, with a Peierls argument. Int. J. Mod. Phys. B. \textbf{40}(19): 2630005 (2026). https://doi.org/10.1142/S0217979226300057.

\bigskip

\noindent [35] Rigas, P. Eigenvalue attraction in real matrix models of open Quantum systems, Biophysical systems, and Parity-Time symmetric materials. Biophys. Rev. Lett. \textbf{21}(3): 131-171 (2026). https://doi.org/10.1142/S1793048026310028.

\bigskip

\noindent [36] Russo, L.: A note on percolation. Zeitschrift fur Wahrscheinlichkeitstheorie und
Verwandte Gebiete 43, 39–48 (1978) https://doi.org/10.1007/BF00535274.

\bigskip

\noindent [37] Seymour, P., Welsh, D.: Percolation probabilities on the square lattice.
Annals Discrete Math 3, 227–245 (1978) https://doi.org/10.1016/S0167-5060(08)
70509-0.

\bigskip

\noindent [38] Teixeira, A. Percolation and local isoperimetric inequalities. Probab. Theory Relat. Fields 165, 963–984 (2016). https://doi.org/10.1007/s00440-015-0653-5.

\bigskip

\noindent [39] Teixeira, A. On the uniqueness of the infinite cluster of the vacant set of random interlacements. Ann. Appl. Probab. 19(1): 454-466 (February 2009). DOI: 10.1214/08-AAP547.

\bigskip

\noindent [40] Teixeira, A. Interlacement percolation on transient weighted graphs. Electron. J. Probab. 14: 1604-1627 (2009). DOI: 10.1214/EJP.v14-670.

\bigskip

\noindent [41] Teixeira, A. On the size of a finite vacant cluster of random interlacements with small intensity. Probab. Theory Relat. Fields 150, 529–574 (2011). https://doi.org/10.1007/s00440-010-0283-x.

\bigskip

\noindent [42] Teixeira, A., Windisch, D. On the fragmentation of a torus by random walk. Commun. Pure. Appl. Math. \textbf{64}(12): 1599-1646 (2011). https://doi.org/10.1002.cpa.20382.


\end{document}